\documentclass[11pt,a4paper]{article}

\usepackage[T1]{fontenc}
\usepackage[utf8]{inputenc}
\usepackage{lmodern}
\usepackage[top=26mm,bottom=26mm,left=25mm,right=25mm,headheight=14pt,headsep=12pt]{geometry}
\usepackage{amsmath,amsthm,amssymb,booktabs,mathtools}
\usepackage{microtype,xcolor,tikz,caption,fancyhdr,needspace}
\usepackage[explicit]{titlesec}
\definecolor{navy}{gray}{0}
\definecolor{sea}{gray}{0.06}
\definecolor{grayblue}{gray}{0.25}
\definecolor{links}{gray}{0}

\usepackage[bookmarksopen=true,bookmarksopenlevel=1,hidelinks,bookmarksnumbered=true,pdfdisplaydoctitle=true]{hyperref}
\hypersetup{pdftitle={A generalized P\'olya\textendash{}Szeg\H{o} principle for simple polygons},
  pdfsubject={A polygonal comparison principle for Robin energies and quadratic stability},
  pdfkeywords={Robin Laplacian, p-Laplacian, polygonal isoperimetry, torsional rigidity, conformal radius},
  pdfauthor={Hedong Wang}}
\pdfglyphtounicode{integraldisplay}{222B}
\pdfglyphtounicode{integraltext}{222B}
\pdfglyphtounicode{summationdisplay}{2211}
\pdfglyphtounicode{summationtext}{2211}
\pdfglyphtounicode{productdisplay}{220F}
\pdfglyphtounicode{producttext}{220F}
\pdfglyphtounicode{uniondisplay}{22C3}
\pdfglyphtounicode{uniontext}{22C3}
\pdfglyphtounicode{parenleftbig}{0028}
\pdfglyphtounicode{parenleftBig}{0028}
\pdfglyphtounicode{parenleftbigg}{0028}
\pdfglyphtounicode{parenleftBigg}{0028}
\pdfglyphtounicode{parenrightbig}{0029}
\pdfglyphtounicode{parenrightBig}{0029}
\pdfglyphtounicode{parenrightbigg}{0029}
\pdfglyphtounicode{parenrightBigg}{0029}
\pdfglyphtounicode{bracketleftbig}{005B}
\pdfglyphtounicode{bracketleftBig}{005B}
\pdfglyphtounicode{bracketleftbigg}{005B}
\pdfglyphtounicode{bracketleftBigg}{005B}
\pdfglyphtounicode{bracketrightbig}{005D}
\pdfglyphtounicode{bracketrightBig}{005D}
\pdfglyphtounicode{bracketrightbigg}{005D}
\pdfglyphtounicode{bracketrightBigg}{005D}
\pdfglyphtounicode{braceleftbig}{007B}
\pdfglyphtounicode{braceleftBig}{007B}
\pdfglyphtounicode{braceleftbigg}{007B}
\pdfglyphtounicode{braceleftBigg}{007B}
\pdfglyphtounicode{bracerightbig}{007D}
\pdfglyphtounicode{bracerightBig}{007D}
\pdfglyphtounicode{bracerightbigg}{007D}
\pdfglyphtounicode{bracerightBigg}{007D}
\pdfglyphtounicode{radicalbig}{221A}
\pdfglyphtounicode{radicalBig}{221A}
\pdfglyphtounicode{radicalbigg}{221A}
\pdfglyphtounicode{radicalBigg}{221A}
\pdfglyphtounicode{hatwide}{0302}
\pdfglyphtounicode{tildewide}{0303}
\pdfglyphtounicode{tildewider}{0303}
\pdfglyphtounicode{vextendsingle}{007C}
\pdfglyphtounicode{mapsto}{21A6}
\titleformat{\section}{\large\bfseries}{\thesection.}{.5em}{#1}
\titleformat{\subsection}{\normalsize\bfseries}{\thesubsection.}{.5em}{#1}
\titleformat{\subsubsection}{\normalsize\itshape}{\thesubsubsection.}{.5em}{#1}
\titleformat{\paragraph}[runin]{\normalfont\itshape}{}{0pt}{#1}
\titlespacing*{\section}{0pt}{15pt plus 3pt minus 1pt}{7pt}
\titlespacing*{\subsection}{0pt}{11pt plus 2pt minus 1pt}{4pt}
\titlespacing*{\subsubsection}{0pt}{8pt plus 2pt minus 1pt}{4pt}
\titlespacing*{\paragraph}{0pt}{6pt plus 1pt}{.55em}
\newtheorem{mainthm}{Theorem}

\newtheorem{theorem}{Theorem}[section]
\newtheorem{lemma}[theorem]{Lemma}
\newtheorem{prop}[theorem]{Proposition}
\newtheorem{corollary}[theorem]{Corollary}

\newtheorem{jointall}{Theorem}

\numberwithin{equation}{section}
\newcommand{\av}{\operatorname{avg}}
\newcommand{\dd}{\,d}
\newcommand{\RR}{\mathcal R}
\newcommand{\EE}{\mathcal E}
\newcommand{\tr}{\operatorname{tr}}
\newcommand{\arxivref}[1]{\href{https://arxiv.org/abs/#1}{arXiv:#1}}
\AtBeginDocument{\setlength{\abovedisplayskip}{8pt plus 2pt minus 4pt}%
  \setlength{\belowdisplayskip}{8pt plus 2pt minus 4pt}%
  \setlength{\abovedisplayshortskip}{3pt plus 1pt}%
  \setlength{\belowdisplayshortskip}{5pt plus 1pt}}
\allowdisplaybreaks[1]
\colorlet{ink}{black}\colorlet{rust}{black}\colorlet{warm}{black}
\newtheorem{auxlemma}[theorem]{Lemma}
\newcommand{\division}[2]{\clearpage\thispagestyle{plain}%
 \phantomsection\addcontentsline{toc}{part}{\texorpdfstring{#1\quad #2}{#1. #2}}%
 \begin{center}\large\bfseries Part #1. #2\end{center}\nobreak}

\newcommand{\Sfun}{S_{p,q}}
\title{A generalized P\'olya--Szeg\H{o} principle for simple polygons}
\author{Hedong Wang\\[3pt]\normalsize\itshape Georgetown University}
\date{}
\begin{document}
\pdfbookmark[0]{Title and abstract}{front}
\maketitle

\begin{abstract}
Among simple polygons with at most $n$ sides ($n\ge3$) and prescribed area or perimeter, the regular $n$-gon uniquely minimizes the first eigenvalue and maximizes torsional rigidity, up to congruence. We prove this for every positive Robin parameter and for Dirichlet boundary conditions, allowing nonconvex polygons. For Robin Sobolev quotients of orders $1\le q\le 2$, we prove quadratic stability uniformly in $q$ and in the Robin parameter. For the Dirichlet $p$-Laplacian we prove comparison and stability for $1<p<\infty$ and $1\le q\le p$.

Let $P$ be such a polygon and $R$ the regular $n$-gon with the same area or perimeter. For each nonnegative $u\in H^1(P)$ we find a single nonnegative $v\in H^1(R)$ such that
\[
 \int_R|\nabla v|^2\le\int_P|\nabla u|^2,\qquad
 \int_{\partial R}v^2\le\int_{\partial P}u^2,\qquad
 \int_R F(v)\ge\int_P F(u)
\]
for every $F$ in a class defined by differential inequalities. At equal area, $\langle v\rangle_q\ge\langle u\rangle_q$ for all power means of orders $-\infty\le q\le2$. The proof uses mixed boundary problems on triangles, convexity in the opening angle and separation of convex sets.

A second choice of $v$ preserves the $L^2$ norm. At equal area it satisfies $\langle v\rangle_q\ge\langle u\rangle_q$ for $q<2$ and $\langle v\rangle_q\le\langle u\rangle_q$ for $2<q\le5$. If $u$ is nonconstant and $P$ and $R$ are not congruent, a third choice with the same $L^2$ norm strictly decreases the Dirichlet integral and $\int u^p$ for $p=3,4,5$.

For the Robin or Dirichlet Laplacian $A_V$ on $V=P,R$, we prove $\langle1,(A_P+\tau)^{-s}1\rangle\le\langle1,(A_R+\tau)^{-s}1\rangle$ for $0<s\le1$ and $\tau>-\lambda_1(A_R)$. We also bound the areas of inner parallel sets and the Cheeger constant. For convex polygons we compare integral means of the derivative of a conformal map from the disk and obtain remainders in the conformal radius inequalities.
\end{abstract}
\medskip
\noindent{\small\emph{2020 Mathematics Subject Classification.} Primary 35P15, 49Q10. Secondary 35J25, 35R11, 52A40.\par
\par}
\clearpage
\pdfbookmark[0]{Contents}{contents}
\begingroup\small
\tableofcontents
\endgroup

\division{I}{Mixed triangles and polygonal inequalities}
\section{Introduction}\label{art:intro}

P\'olya and Szeg\H{o}~\cite{PS} conjectured that among polygons with a given number of sides and a given area the regular polygon minimizes the first Dirichlet eigenvalue and maximizes the torsional rigidity. Bogosel, Bucur and Fragal\`a~\cite{BBF} proved the torsion inequality, and Li~\cite{Li} proved the eigenvalue inequality. In our earlier paper~\cite{Wang} we proved the corresponding inequality for a family of Sobolev quotients that contains these two cases. In this paper we consider the Robin boundary condition with an arbitrary positive parameter. Under this condition neither the first eigenvalue nor the torsional rigidity is monotone with respect to inclusion, and Bucur and Fragal\`a~\cite[\S1]{BFh} noted in 2017 that no polygonal inequality was known for either of them, even for triangles. Moreover, a dilation changes the Robin parameter, so the comparison does not reduce to one for a scale-invariant functional.

Let $P\subset\mathbb R^2$ be the bounded open region enclosed by a simple closed polygonal curve. We count maximal straight sides, so that inserting points in a side does not change their number. For $\alpha>0$ and $1\le q<\infty$ we consider
\begin{equation}\label{art:quotient}
 \Lambda_{q,\alpha}(P)=
 \inf_{0\ne u\in H^1(P)}
 \frac{\displaystyle\int_P|\nabla u|^2\dd X+\alpha\int_{\partial P}u^2\dd s}
      {\displaystyle\left(\int_P|u|^q\dd X\right)^{2/q}}.
\end{equation}
The boundary value is the Sobolev trace. We normalize the function by a mean, which also gives a meaning to exponents below one. Let $\av_P$ denote integration over $P$ divided by $|P|$. For a positive function $v$ on $P$ put
\[
 \langle v\rangle_q=\big(\av_P v^q\big)^{1/q}\quad(q\ne0),\qquad
 \langle v\rangle_0=\exp\big(\av_P\log v\big),\qquad
 \langle v\rangle_{-\infty}=\operatorname{ess\,inf}v ,
\]
and for $-\infty\le q\le2$ define
\begin{equation}\label{art:mean}
 \overline\Lambda_{q,\alpha}(P)=\inf\left\{
 \frac1{|P|}\Big(\int_P|\nabla v|^2+\alpha\int_{\partial P}v^2\Big):\
 0<v\in H^1(P),\ \langle v\rangle_q=1\right\}.
\end{equation}
For $1\le q\le2$ this is $|P|^{2/q-1}\Lambda_{q,\alpha}(P)$. We write $R_n$ for a regular $n$-gon of the prescribed area.

\begin{mainthm}[Fixed area]\label{art:A}
Let $n\ge3$, $\alpha>0$ and $-\infty\le q\le2$. Every simple polygon $P$ with at most $n$ sides satisfies
\[
 \overline\Lambda_{q,\alpha}(P)\ge\overline\Lambda_{q,\alpha}(R_n),
 \qquad |R_n|=|P|.
\]
Equality holds if and only if $P$ is congruent to $R_n$.
\end{mainthm}

The polygon $P$ need not be convex. For $1\le q\le2$ the theorem says that $\Lambda_{q,\alpha}(P)\ge\Lambda_{q,\alpha}(R_n)$. For $q=2$, \eqref{art:quotient} is the first eigenvalue of $-\Delta$ with $\partial_\nu u+\alpha u=0$. For $q=1$ its reciprocal is the Robin torsional rigidity $\int_P u$, where $-\Delta u=1$ with the same boundary condition. Indeed, the weak equation makes $\int_P v$ the energy inner product of $u$ and $v$, and one may replace $v$ by $|v|$. Thus the theorem contains eigenvalue minimization and torsion maximization. For $q=1$ the inequality is also proved in the recent preprint of Chen, Cheng and Yang~\cite[Theorem~1.1]{CCY}. At $q=-\infty$ every competitor is at least one almost everywhere. Its trace is also at least one, since taking the trace commutes with truncation at one. The constant one therefore minimizes the energy. Hence
\[
 \overline\Lambda_{-\infty,\alpha}(P)=\alpha\,|\partial P|/|P| ,
\]
and the theorem is the polygonal isoperimetric inequality. Since $\langle v\rangle_q$ is nondecreasing in $q$, the value $\overline\Lambda_{q,\alpha}(P)$ is nonincreasing in $q$, and it is continuous at $q=-\infty$ (Proposition~\ref{src:low}). Theorem~\ref{art:A} therefore joins the isoperimetric inequality to the Faber--Krahn inequality for the first Robin eigenvalue by a monotone family. Theorem~\ref{art:E} gives the comparison at fixed perimeter for the same exponents.

For $-\infty<q\le1$ the minimizer solves $-\Delta u=\lambda u^{q-1}$ with $\lambda>0$, and the right side is nonincreasing in $u$. We first treat nonincreasing sources with a finite limit at zero. For $q<1$ the power $u^{q-1}$ is singular at zero. Lemma~\ref{src:trunc} shows how to modify the source near zero while preserving the infimum in the associated variational problem on each fixed domain. We call $\psi\colon(0,\infty)\to[0,\infty)$ an \emph{admissible source} if for some $0<\bar v\le\infty$ it is positive, nonincreasing and $C^2$ on $(0,\bar v)$, has a finite limit $\psi(0+)$, and satisfies
\begin{equation}\label{src:cond}
 v\psi''(v)-4\psi'(v)+8\psi(v)/v\ge0\qquad(0<v<\bar v).
\end{equation}
If $\bar v<\infty$, we also require that $\psi$ vanishes on $[\bar v,\infty)$ and is locally Lipschitz on $(0,\infty)$.

\begin{theorem}[Nonincreasing sources]\label{src:main}
Let $\psi$ be an admissible source and $F(v)=\int_0^v\psi$. For $\alpha>0$ and a simple polygon $P$ let
\begin{equation}\label{src:J}
 J_\psi(P)=\min_{0\le v\in H^1(P)}\left\{\int_P|\nabla v|^2+\alpha\int_{\partial P}v^2-2\int_PF(v)\right\}.
\end{equation}
Let $n\ge3$, let $P$ have at most $n$ sides, and let $R$ be the regular $n$-gon with the same area or the same perimeter as $P$. Then $J_\psi(P)\ge J_\psi(R)$, with equality if and only if $P$ is congruent to $R$.
\end{theorem}

The minimizer in \eqref{src:J} solves $-\Delta u=\psi(u)$ with the Robin condition. Condition \eqref{src:cond} holds if $\psi$ is convex, since then every term is nonnegative. It also holds for $\psi(v)=(1-v^p)_+$ with $0<p\le5$, for which the equation reduces to $-\Delta u+u^p=1$. Indeed, testing the weak equation with $(u-1)_+$ gives $\int_P|\nabla(u-1)_+|^2+\alpha\int_{\partial P}u(u-1)_+=0$, so $u\le1$. Other examples are $e^{-v}$ and $(1+v)^{-p}$ with $p>0$. For $\psi(v)=(1-\tau v)_+$ with $\tau\ge0$ one has $J_\psi(P)=-\int_Pu$, where $-\Delta u+\tau u=1$. For general sources the theorem compares the minima of the energy, not the integrals of the solutions.

\paragraph{One comparison function for a family of integrals.}
Write $\mathcal F$ for the functions $F(t)=\int_0^t\psi(r)\dd r$ with $\psi$ admissible as above. In particular $F(0)=0$. The normalization matters when the areas differ. Put
\[
 G_D(w)=\int_D|\nabla w|^2,\qquad B_D(w)=\int_{\partial D}w^2 .
\]
We can choose a comparison function before specifying the source or the Robin parameter.

\begin{theorem}[Polygonal comparison principle]\label{joint:main}
Let $P$ be a simple polygon with at most $n$ sides, $n\ge3$, and $R$ a regular $n$-gon of the same area or the same perimeter. For each nonnegative $u\in H^1(P)$ there is a single nonnegative $v\in H^1(R)$ satisfying
\[
 G_R(v)\le G_P(u),\qquad B_R(v)\le B_P(u),\qquad
 \int_R F(v)\ge\int_P F(u)\quad\text{for every }F\in\mathcal F.
\]
At equal area the same $v$ satisfies
\[
 \int_R(t-v)_+^2\le\int_P(t-u)_+^2\quad(t>0),\qquad
 \langle v\rangle_q\ge\langle u\rangle_q\quad(-\infty\le q\le1).
\]
At equal perimeter, writing $\ell=(|R|/|P|)^{1/2}\ge1$, one can strengthen the first and third bounds to
\[
 G_R(v)\le\ell^{-1}G_P(u),\qquad
 \int_R F(v)\ge\ell^{3/2}\int_P F(u)\quad(F\in\mathcal F)
\]
while keeping $B_R(v)\le B_P(u)$.
\end{theorem}

For a nonnegative function we set the geometric mean equal to zero if its logarithm has integral $-\infty$, and a mean of negative order equal to zero if the corresponding integral of a negative power is infinite. If $u$ vanishes on $\partial P$, then $v$ vanishes on $\partial R$, since $B_R(v)\le B_P(u)$. Theorem~\ref{art:F} gives a quantitative comparison for each fixed order between one and two, with a comparison function that may depend on the order.

To compare the minima in Theorem~\ref{src:main}, take $u$ to be a minimizer on $P$ and use $v$ as a test function on $R$. Conversely, Section~\ref{joint:proof} derives Theorem~\ref{joint:main} from the comparison of minima at equal area for all admissible sources and all $\alpha>0$. The case of equality in Theorem~\ref{src:main} also uses the geometry of the partition.

\paragraph{Means of all orders up to two.}
Write $\mathcal F_*$ for the class obtained from $\mathcal F$ by requiring $\psi(r)/r$ to be nonincreasing in place of $\psi(r)$, with the other conditions unchanged. In particular \eqref{src:cond} is retained, and $F(0)=0$. The functions $F(\sqrt{x})$ are concave. Examples of sources whose primitives belong to $\mathcal F_*$ are $r^{q-1}$ for $1\le q\le2$, $1+kr$ for $k\ge0$, and the truncated logistic source $r(a-r)_+$ for $a>0$.

Theorem~\ref{bal:main} gives a generalized P\'olya--Szeg\H{o} principle in which a single comparison function $v$ works for every order in Theorem~\ref{art:A}. For $1<q\le2$ the source $r^{q-1}$ increases, but $r^{q-1}/r$ is nonincreasing. This is the reason for the change in the source condition.

\begin{jointall}[Simultaneous polygonal comparison]\label{bal:main}
Let $n\ge3$. Let $P$ be a simple polygon with at most $n$ sides, and $R$ a regular $n$-gon of equal area or equal perimeter. For every nonnegative $u\in H^1(P)$ there is a single nonnegative $v\in H^1(R)$ satisfying
\begin{equation}\label{bal:joint}
 G_R(v)\le G_P(u),\quad B_R(v)\le B_P(u),\quad
 \int_R F(v)\ge\int_P F(u)\quad\text{for every }F\in\mathcal F_* .
\end{equation}
At equal area this $v$ satisfies $\langle v\rangle_q\ge\langle u\rangle_q$ for every $-\infty\le q\le2$. At equal perimeter the right sides of the first and third bounds in \eqref{bal:joint} can be multiplied by $\ell^{-1}$ and $\ell$, respectively, where $\ell=(|R|/|P|)^{1/2}$. If $u$ has zero trace, so does $v$. For strictly positive $C^2$ sources on $[0,\infty)$ satisfying \eqref{src:cond} and $r\psi'(r)<\psi(r)$ for $r>0$, bounded together with their first two derivatives, $J_\psi(P)\ge J_\psi(R)$ for every $\alpha>0$, with equality precisely for congruent polygons.
\end{jointall}

Theorem~\ref{mass:exact} gives a second choice of the comparison function, for which $\int_Rv^2=\int_Pu^2$. At equal area the inequality for power means reverses as $q$ passes through two and holds in the reverse direction up to $q=5$. To force equality at $q=2$, we impose both inequalities for the integral of the square in the separation argument.

Theorem~\ref{bal:main} implies the inequalities in Theorems~\ref{art:A} and~\ref{src:main} by inserting $v$ in the corresponding quotient or functional. If $u$ changes sign, one first replaces $u$ by $|u|$.

Sections~\ref{bal:sec} and~\ref{polar:sec} prove Theorem~\ref{bal:main}. For each triangle we add $\mu$ times its area to the minimum energy and maximize the sum over all dilations. The same $\mu$ is used for every cell, so the added terms sum to $\mu|P|$ when evaluated at the sizes in the partition. On isosceles triangles the optimized value is convex in the opening angle. The proof uses Theorem~\ref{tb:main} on the base and the two monotonicity statements in \eqref{polar:order}. The partition gives a lower bound on each opening in terms of the energy assigned to that cell. The separation argument in Section~\ref{joint:proof} then gives a single $v$ for all sources. The direct proof of Theorem~\ref{art:A} gives the quantitative estimates below.

\subsection{A mixed problem and the area at fixed mean energy}

For a finite Robin parameter the two terms in the numerator of \eqref{art:quotient} acquire different factors under a dilation by $l$. Equivalently,
\begin{equation}\label{art:scale}
 \Lambda_{q,\alpha}(lP)=l^{-4/q}\Lambda_{q,l\alpha}(P).
\end{equation}
Consequently, a comparison of triangles of different areas has to keep track of the change of the boundary condition in the chosen units.

For $1\le q\le2$, uniqueness implies that the positive minimizer on $R_n$ has the symmetries of $R_n$. On each of the $n$ central triangles it therefore satisfies the Robin condition on the outer side and the Neumann condition on the two sides through the center. This leads to the following mixed problem.

On a convex polygon $D$ designate one side $\Gamma$ as the base and put
\[
 H(D)=
 \inf_{\substack{v\in H^1(D)\\ \av_D|v|^q=1}}
 \frac{\displaystyle\int_D|\nabla v|^2+\alpha\int_\Gamma v^2}{|D|},
 \qquad \av_D F=\frac1{|D|}\int_D F .
\]
We call $H(D)$ the \emph{mean energy} of $D$. It is the least energy per unit area among functions for which $|v|^q$ has average one. For $q=2$ it is the first eigenvalue of the mixed problem, and for $q=1$ it is $|D|$ divided by the mixed torsional rigidity. The Robin condition is imposed only on $\Gamma$. The other sides carry the Neumann condition, and we call them \emph{free}. If $\theta_1,\theta_2$ are the interior angles at the endpoints of $\Gamma$, the \emph{opening angle} of $D$, or \emph{opening} for short, is $h=\pi-\theta_1-\theta_2$. For a triangle this is the angle opposite $\Gamma$. Let $I(h,a)$ be the isosceles triangle of opening $h$ and area $a$ with the opposite side as base. For $Z>0$ let $a_Z(h)$ be the area at which the isosceles triangle of opening $h$ has mean energy $Z$, that is, $H(I(h,a_Z(h)))=Z$. The mean energy is strictly decreasing from infinity to zero as the area increases at fixed shape, so $a_Z$ is well defined.

\begin{mainthm}[Mixed comparison]\label{art:B}
Fix $\alpha>0$ and $1\le q\le2$. Every convex polygon with designated base and opening $0<h<\pi$ satisfies
\[
 H(D)\ge H(I(h,|D|)).
\]
Equality requires congruence preserving the designated base. For every $Z>0$, the function $a_Z$ is $C^2$ on $(0,\pi)$ and, with $t=\tan(h/2)$,
\begin{equation}\label{art:curv}
 a_Z'(h)>0,\qquad
 \frac{a_Z''(h)}{a_Z(h)}\ge c_0\max\{t,t^2\},
\end{equation}
where $c_0>0$ is an absolute constant.
\end{mainthm}

For $1\le q\le2$ Theorem~\ref{art:A} follows from Theorem~\ref{art:B} by a subdivision into cells. Let $P$ have area $A$, and put $\gamma=2\pi/n$ and $Z=H(I(\gamma,A/n))$. Suppose that $P$ is cut into convex cells $V_i$ with bases on $\partial P$. If $H(V_i)\ge Z$ for every $i$, Jensen's inequality for $x^{2/q}$ gives $\Lambda_{q,\alpha}(P)\ge ZA^{1-2/q}$, with equality for the central triangles of $R_n$. By Theorem~\ref{art:B} it suffices that $|V_i|\le a_Z(h_i)$, where $h_i$ is the opening of $V_i$. Our partition bounds the area of each cell by an affine function of its opening, so we need an affine function that lies below $a_Z$ and agrees with it at $\gamma$. Since $a_Z$ is convex, the tangent line at $\gamma$ has this property. It takes the form $A(h-b_*)/(2\pi-nb_*)$ with $0<b_*\le\gamma-\sin\gamma$. The partition lemmas of our earlier paper \cite[Lemmas 4.1 and 4.3]{Wang} give cells whose areas are at most the value of this tangent line at their openings. The argument covers $n=3$, where $\gamma$ is obtuse.

The proof of Theorem~\ref{src:main} uses the same subdivision. We fix $0<c<2\sup_{v\ge0}F(v)$, put $\Psi(v)=2F(v)-c$, and replace the area at fixed mean energy by the largest area at which the energy
\[
 \int_D\big(|\nabla v|^2-\Psi(v)\big)+\alpha\int_\Gamma v^2
\]
of a cell $D$ of given shape is nonnegative for all $v\ge0$. We call it the critical area. Among the triangles with a given opening the isosceles one has the smallest critical area, and this area is a strictly convex function of the opening. These statements are proved in Sections~\ref{part:skew} and~\ref{src:sec}. For $-\infty<q\le1$ we use the following potentials in Theorem~\ref{art:A}. For $q\ne0$ we take $\Psi(v)=Z(\frac2q(v^q-1)+1)$ with $Z>0$, and we take $\Psi(v)=Z(2\log v+1)$ for $q=0$. For $q<1$ the source is unbounded at zero, so we first truncate it as in Lemma~\ref{src:trunc}. The positive lower bound for the minimizers allows us to remove the truncation.

For fixed $D$, $H(D)/\alpha\to|\Gamma|/|D|$ as $\alpha\downarrow0$. On an isosceles triangle of altitude $\ell$ this limit is $2/\ell$. Thus if $Z(\alpha)/\alpha\to z>0$, strict monotonicity in the altitude gives $a_{Z(\alpha)}(h)\to(2/z)^2\tan(h/2)$ for each fixed $h$. The tangent to this limiting profile at $\gamma$ has intercept $b_*=\gamma-\sin\gamma$, and the argument reduces to the polygonal isoperimetric inequality.

\subsection{Quantitative results}

We first estimate the increase of the quotient when fewer sides are used. For fixed $\alpha>0$ and $1\le q\le2$, we write $F_j$ for the value of \eqref{art:quotient} on the regular $j$-gon, using either a common area or a common perimeter. All logarithms are natural.

\begin{mainthm}[Side counts]\label{art:C}
For $1\le q\le2$, under either constraint the values $F_j$ admit a strictly decreasing interpolation with strictly convex logarithm on $[3,\infty)$. If $3\le k<n$, then
\begin{equation}\label{art:sharpcount}
 \frac{F_k}{F_n}\ge
       \left(\frac{F_{n-1}}{F_n}\right)^{n-k},
 \qquad\text{with equality exactly when }k=n-1.
\end{equation}
There are absolute constants $0<c<C$ such that for polygons of the same area
\begin{equation}\label{art:gap}
 c\,(k^{-3}-n^{-3})
 \ \le\
 \inf_{\alpha>0,\ 1\le q\le2}
 \log\frac{\Lambda_{q,\alpha}(R_k)}{\Lambda_{q,\alpha}(R_n)}
 \ \le\ C(k^{-3}-n^{-3}).
\end{equation}
\end{mainthm}

The factor $F_{n-1}/F_n$ is optimal. In particular, $F_k-F_n\ge(n-k)(F_{n-1}-F_n)$. By Theorem~\ref{art:A} and the fixed-perimeter result below, the lower bounds apply with any simple polygon of at most $k$ sides in the numerator at the prescribed area or perimeter. The upper estimate in \eqref{art:gap} is for the infimum. Thus at fixed area the least relative gap for one missing side is of order $n^{-4}$. The corresponding comparison with a disk has order $k^{-3}$ (Corollary~\ref{art:disk}). Theorem~\ref{art:H} gives the leading term of the relative gap, uniformly in $n>k$. Since $\log(1+x)=x+O(x^2)$ as $x\to0$, the same leading term holds for the logarithm in \eqref{art:gap}. Equation~\eqref{ag:common} gives the optimal limiting coefficient.

For an $n$-gon $P$ of area $A$ with vertices $v_i$ in cyclic order, let $v_i^*$ be the vertices of $R_n$. Define
\begin{equation}\label{art:distance}
 d(P)=\min\left\{1,\
 \inf_{\Phi,\sigma}\left(\frac1{nA}\sum_{i=1}^n
 |v_i-\Phi(v_{\sigma(i)}^*)|^2\right)^{1/2}\right\}.
\end{equation}
Here $\Phi$ ranges over Euclidean isometries and $\sigma$ over cyclic shifts and reversals. If $P$ has fewer than $n$ sides, we set $d(P)=1$. Because of the truncation $d(P)$ stays bounded when $P$ has long thin parts. Write $\Delta(P)=\Lambda_{q,\alpha}(P)/\Lambda_{q,\alpha}(R_n)-1$.

\begin{mainthm}[Stability at fixed area]\label{art:D}
For each $n\ge3$ there exists $c_n>0$ such that, under the assumptions of Theorem~\ref{art:A} and for $1\le q\le2$,
\[
 c_n d(P)^2\le\Delta(P),\qquad
 \Delta(P)\le 2C_nd(P)^2
 \quad\text{if }d(P)\le\frac1{8\sqrt{nC_n}},
 \quad C_n=\frac{2n}{\sin(2\pi/n)} .
\]
Both estimates are uniform in $A,\alpha,q$ and also hold for the relative deficits of perimeter and of the Dirichlet quotient, obtained by taking $H^1_0$ in \eqref{art:quotient}. The exponent two is optimal.
\end{mainthm}

In particular, for fixed $n$, if the relative deficit tends to zero, then eventually there are exactly $n$ vertices and the polygons are strictly convex. This remains true for varying exponents and for Robin parameters tending to zero or infinity. Theorem~\ref{art:G} below determines the order of the best lower constant.

With a perimeter constraint the comparison holds for all $q\le2$, and one can take a constant independent of $n$ as well. Write $\mathfrak h(P,R)=\inf_\Phi d_H(\overline P,\Phi(\overline R))$, where $d_H$ denotes Hausdorff distance.

\begin{mainthm}[Fixed perimeter]\label{art:E}
Let $P$ be a simple polygon with at most $n$ sides and perimeter $L$, and let $R=R_{n,L}$ be the regular $n$-gon with the same perimeter. For $\alpha>0$ and $-\infty\le q\le2$,
\[
 \frac{\overline\Lambda_{q,\alpha}(P)}{\overline\Lambda_{q,\alpha}(R)}
 \ge\left(\frac{|R|}{|P|}\right)^{1/2}
 \ge1+\frac{\mathfrak h(P,R)^2}{2L^2}.
\]
In particular, for $1\le q\le2$,
\[
 \frac{\Lambda_{q,\alpha}(P)}{\Lambda_{q,\alpha}(R)}
 \ge \left(\frac{|R|}{|P|}\right)^{2/q-1/2}
 \ge 1+\left(\frac2q-\frac12\right)
              \frac{\mathfrak h(P,R)^2}{L^2}.
\]
Equality in the comparison of the two quotients occurs only for congruent polygons. The power two of the distance is optimal. For the Dirichlet quotient both occurrences of $2/q-1/2$ may be replaced by $2/q$.
\end{mainthm}

\subsection{Consequences for polygonal conjectures}\label{art:questions}

Write $\lambda_\alpha$ and $T_\alpha$ for the first Robin eigenvalue and the torsional rigidity, respectively.

\begin{corollary}[Robin Faber--Krahn and Saint--Venant inequalities]\label{art:robin-endpoints}
Let $\alpha>0$ and let $P$ be a simple polygon with at most $n$ sides. If $R$ is regular with $n$ sides and has the same area or the same perimeter as $P$, then
\[
 \lambda_\alpha(P)\ge\lambda_\alpha(R),\qquad T_\alpha(P)\le T_\alpha(R).
\]
Equality in either inequality characterizes $R$ up to congruence. Among regular polygons subject to either constraint, $\lambda_\alpha$ decreases strictly and $T_\alpha$ increases strictly with the number of sides.
\end{corollary}
\begin{proof}
We use $q=2$ and $q=1$ in Theorems~\ref{art:A} and~\ref{art:E}, taking reciprocals at $q=1$. A regular $j$-gon is an admissible competitor with fewer than $j+1$ sides. Both inequalities are then strict.
\end{proof}

\paragraph{The first eigenvalue for positive Robin parameters.}
For $\alpha>0$, the comparison of $\lambda_\alpha$ at fixed area answers the question about polygons with at most $n$ sides posed just before Conjecture~1.3 in the AIM problem list~\cite{AIM}. For $n=3$ it gives the minimum in part~(1) of the conjecture of Lotoreichik and Lu, also formulated in \cite[Conjecture~1]{KLV}.

\paragraph{Flow in polygonal channels.}
Keady and Wiwatanapataphee~\cite[Appendices A.1.2 and A.2]{KW} use $u+\beta\partial_\nu u=0$. For $\beta>0$ we take $\alpha=1/\beta$. At fixed pressure gradient and viscosity the steady flow rate is a positive multiple of $T_\alpha$, by the Poisson equation for the velocity. Thus the equilateral triangle and the square uniquely maximize the flow rate and minimize the first eigenvalue in their respective area classes. This includes the triangle eigenvalue question attributed there to Laugesen and Siudeja. The last assertion of Corollary~\ref{art:robin-endpoints} answers both questions about successive regular polygons. The case $\beta=0$ is the Dirichlet problem, which is included in the next corollary.

\begin{corollary}[P\'olya--Szeg\H{o} polygonal inequalities]\label{art:dirichlet-endpoints}
Let $\Lambda_q^{\mathrm D}$ denote \eqref{art:quotient} restricted to $H^1_0$. For the same polygons and constraints as above, $\Lambda_q^{\mathrm D}(P)\ge\Lambda_q^{\mathrm D}(R)$ for $1\le q\le2$, with equality only up to congruence. In particular, $R$ uniquely minimizes the first Dirichlet eigenvalue and maximizes Dirichlet torsional rigidity. The quotient decreases strictly along regular polygons under either constraint.
\end{corollary}
\begin{proof}
On each fixed polygon the limit as $\alpha\to\infty$ is $\Lambda_q^{\mathrm D}$ by the compactness argument of Section~\ref{art:two}. At fixed area Theorem~\ref{art:D} retains the lower bound $c_n d(P)^2$ for the relative deficit in this limit. At fixed perimeter we use Theorem~\ref{art:E}. Taking $n=j+1$ and $P$ regular with $j$ sides again gives strict decrease.
\end{proof}

At fixed area the endpoints recover the two classical problems of P\'olya and Szeg\H{o}~\cite{PS}. We proved the comparison on the entire interval in \cite[Theorem~1.1]{Wang}.

\paragraph{Monotonicity along regular polygons.}
Let $\lambda_j$ be the first Dirichlet eigenvalue of the regular $j$-gon of a fixed area. Antunes and Freitas~\cite[Conjecture~3.2]{AF} conjectured that $\lambda_j$ and $\lambda_j/\lambda_{j+1}$ decrease in $j$, see also \cite[pp.~2--3]{Nitsch}. Both statements were proved by Dahne, G\'omez-Serrano and Pech-Alberich~\cite[Theorem~1.1]{DGP}. Theorem~\ref{art:C} gives strict decrease of the quotients and of their successive ratios for every finite positive Robin parameter and every $1\le q\le2$.

\subsection{Related results}

For the unrestricted shape problem at fixed volume, Bucur and Giacomini~\cite[Theorem 1.1]{BG} prove the ball inequality for the Robin quotient on the full interval $1\le q\le2$. In dimension $N$ and for $2<q<2N/(N-1)$ the ball inequality is known in a slightly weaker form, see the introduction of~\cite{BGN}. In the plane the upper end of this range is $q=4$. A sharp quantitative form with the squared Fraenkel asymmetry is due to Brasco, De Philippis and Velichkov~\cite{BDV} for the Dirichlet quotient and to Bucur, Ferone, Nitsch and Trombetti~\cite[Theorem~1.1]{BFNT} for the first Robin eigenvalue, where the constant depends on the Robin parameter and the volume. In Theorem~\ref{art:D} the regular polygon takes the place of the ball, and the constant depends only on $n$. For polygons and the Dirichlet condition, we proved quantitative estimates at fixed area and at fixed perimeter in \cite[Theorems 6.1--6.2 and 6.4]{Wang}. The proof there compares cells with mixed boundary conditions and uses that the resulting scale invariant function of the angle is strictly convex \cite[Lemma 2.1 and Theorem A]{Wang}. With a finite Robin parameter the problem is no longer scale invariant, and Theorem~\ref{art:B} replaces this function by the family $a_Z$, one function for each value $Z$ of the mean energy. For the endpoints see also Bogosel, Bucur and Fragal\`a~\cite[Theorem 1]{BBF} on torsion and Li~\cite[Theorem 1.1]{Li} on the first eigenvalue. The area--angle partition in \cite{BBF} draws on the method based on logarithmic capacity developed by Solynin and Zalgaller~\cite{SZ}, as explained in \cite[\S1]{BBF}. The construction of cells by weighted distances to the sides and the optimization of a cap inside a triangle occur in \cite[Theorems 2, 5 and 7]{BBF}. In Section~\ref{art:partition} we use the partition of \cite{Wang} and include a direct proof of the required area estimate following Li~\cite[Lemma 5.1]{Li}.

For Dirichlet torsional rigidity, we gave a sharp linear correction for missing sides in \cite[p.\ 13]{Wang}. For the first Dirichlet eigenvalue at fixed area, Li~\cite[Theorems 1.1 and 6.2]{Li} obtained the optimal linear correction for fewer sides and log-convexity of an interpolation on $[4,\infty)$. In Section~\ref{art:interpolation} we differentiate the Robin quotient at fixed area and at fixed perimeter. The two derivatives differ from the variation at fixed mean energy used to prove Theorem~\ref{art:B}.

For positive Robin parameters, Gui, Hu, Li and Yang~\cite[Theorems 1.1 and 1.4]{GHLY} obtained a quantitative torsion comparison for tangential polygons and monotonicity along regular polygons. Carbotti, Cito and Pallara~\cite[Theorem 2.18]{CPP} treat existence and side counts for the first eigenvalue on generalized polygons. For triangles, Davies~\cite[Theorem 1.1(1)]{Davies} reports a computer-assisted argument, which we do not use.

Two contemporaneous preprints address the exponents $q=2$ and $q=1$. Chen and Cheng~\cite[Theorem 1.1 and Corollary 1.3]{CC} prove strict monotonicity of the first Robin eigenvalue along regular polygons at fixed area or perimeter for each nonzero Robin parameter. Their analysis of mixed problems on right triangles gives directional inequalities and transverse power concavity \cite[Lemmas 4.1--4.2 and Proposition 5.1]{CC}. We derive the corresponding estimates for the minimizer itself for $\alpha>0$ and every $1\le q\le2$.

Chen, Cheng and Yang~\cite[Theorem 1.1]{CCY} prove the case $q=1$ of Theorem~\ref{art:A}. For a fixed opening angle they compare triangles \cite[Theorem~4.1, p.~12]{CCY} and convex polygonal caps \cite[Theorem~6.2, p.~19]{CCY}. They prove strict concavity of mixed torsional rigidity along the path $a=Ah/(2\pi)$ \cite[Theorem~3.1, p.~6]{CCY}. Here we hold the \emph{mean energy} fixed. Even at $q=1$ this means fixing $a/T_\alpha$, where $T_\alpha$ is the mixed torsional rigidity. Thus our area is $a_Z(h)$ from \eqref{art:curv}, determined by $a_Z(h)/T_\alpha=Z$. Proposition~\ref{ccy:fail} shows why the concavity in the angle used in \cite[(7.4), p.~24]{CCY} cannot be carried over to the entire power family along their area path.

Under a Robin condition log-concavity is not automatic. It can fail for a positive Robin ground state even on a convex polyhedron, as shown by Andrews, Clutterbuck and Hauer~\cite[Theorem 1.2]{ACH}. For smooth uniformly convex domains and sufficiently large Robin parameter see Crasta and Fragal\`a~\cite[Theorems 1.1--1.2]{CF}. Theorem~\ref{pc:result} shows that a power or the logarithm of the minimizer is concave on acute triangles with the Robin condition on one side, and on right triangles with the Robin condition on one leg, when the other two sides carry the Neumann condition. Reflection gives the same conclusion on isosceles triangles of every opening with the Robin condition on the base, and on regular polygons (Corollary~\ref{art:concave}).

\paragraph{Side counts.}
The coefficient in Theorem~\ref{art:D} is constrained by a single test polygon. For $n\ge4$ the regular $(n-1)$-gon has distance one in \eqref{art:distance}, so the relative gap
\[
 g_n(q,\alpha,A)=
 \frac{\Lambda_{q,\alpha}(R_{n-1})}{\Lambda_{q,\alpha}(R_n)}-1
\]
is an upper bound for the best coefficient at these parameters. Theorem~\ref{art:G} shows that the best uniform coefficient has order $n^{-4}$. The scale of the smallest gap depends on how far apart the two side counts are. Write $R=\sqrt{A/\pi}$ for the equal-area disk radius. For the adjacent pair $n-1,n$,
\[
 \inf_{\alpha>0,\,1\le q\le2}g_n(q,\alpha,A)
   =\frac{4G(a_1)}{(n-1)^4}+O(n^{-5}),\qquad
 2<a_1<3.
\]
Here $G$ and its unique minimizer $a_1$ are given in Section~\ref{ag:intro}. Theorem~\ref{art:H} also allows arbitrary pairs $k<n$, including comparison with the disk. The optimal size of $\alpha R/k$ is determined by the behavior of the minimizer near the base of a thin mixed triangle. For adjacent side counts the difference of the two energies is as small as the error terms in their expansions. We therefore estimate the derivative of the energy with respect to the angle.

\paragraph{Inner parallel sets, fractional powers and nonlinear energies.}
Theorem~\ref{art:T} bounds the areas of the inner parallel sets in terms of the number of convex vertices. By counting the convex corners of every component of an inner parallel set we obtain a remainder term that involves the inradius and the set of points whose nearest boundary point is a reflex vertex. The same remainder improves the bound for the Cheeger constant in Theorem~\ref{pq:cheeger}. For a bound on the torsional rigidity in terms of the number of convex vertices see~\cite[Theorem~20.2]{Wang}.

Let $A_{\alpha,P}$ be the Robin Laplacian on $P$ and $\lambda_1^\alpha(P)$ its first eigenvalue. Theorem~\ref{fr:pot} proves $\langle1,(A_{\alpha,P}+\tau)^{-1}1\rangle\le\langle1,(A_{\alpha,R}+\tau)^{-1}1\rangle$ for every real $\tau>-\lambda_1^\alpha(R)$. In the Dirichlet case, equality forces every interior edge of the partition into cells to lie on an axis of symmetry of $P$, and this implies that $P$ is congruent to $R$. For $0<s<1$ we integrate the resolvent inequality at $\tau+t$ against a positive multiple of $t^{-s}\dd t$ for $t>0$. This gives the inequality of Theorem~\ref{art:O} for $0<s<1$ and, for all admissible $\tau$, the comparison in Corollary~\ref{fr:all}. The endpoint $s=1$ is the resolvent inequality itself. Estimates for the derivative of the resolvent in $\tau$, uniform in $\alpha$, extend the stability estimate to exponents $1<s\le1+\delta_n$ and to small $\tau$ of either sign in Theorem~\ref{fr:shifts}.

Section~\ref{mass:sec} minimizes the Robin or Dirichlet energy of $w\ge0$ subject to $\|w\|_2=1$ and $\int_Vw\ge c\sqrt{|V|}$. Formula~\eqref{mass:sup} expresses this minimum for $0\le c<1$ in terms of the resolvent. It leads to a comparison for quotients with a weight depending on $(\int_Vw)^2/(|V|\int_Vw^2)$ in Corollary~\ref{mass:weight}.

At a prescribed positive $L^2$ norm, Theorem~\ref{mass:poly} compares the energies with the additional term $\int_V W(w)$, where $W(r)=\sum_{p=3}^5 b_pr^p$ and the $b_p$ are nonnegative and not all zero. In the Dirichlet case we use reflection for a semilinear equation. Varying the weights gives the simultaneous inequalities in Theorem~\ref{joint5:main}. The statement there treats constant functions and functions with zero trace separately. Corollary~\ref{joint5:cost} treats nondecreasing functions of the five integrals and gives a strict comparison for strictly increasing functions when the infimum on $P$ is attained.

\paragraph{General gradient exponents.}
For a gradient exponent $1<p<\infty$ the Dirichlet comparison and a quadratic stability estimate hold for $1\le q\le p$, uniformly for $p$ in compact subintervals of $(1,\infty)$ (Theorems~\ref{art:Q} and~\ref{art:R}). The proof uses the partition of Section~\ref{part:cells}, a regularization of the mixed equation and an argument on the order of the boundary values of two solutions. In particular, $q=p$ gives the first $p$-eigenvalue and $q=1$ gives $p$-torsion. Theorem~\ref{art:S} gives, for each fixed pair $p,q$, the leading term of the difference between the regular $n$-gon and the disk, and of the gain from one additional side. Theorem~\ref{pq:turns} shows that for a polygon with $k$ convex vertices the relative deficit with respect to the disk is at least a constant times $k^{-3}$, and that this power is optimal.

\paragraph{Conformal geometry.}
For convex polygons, Section~\ref{conf:sec} compares the integral means of the normalized conformal derivative on each interior circle, for $-n\le p\le n$, $p\ne0$. The proof works with the measure on the unit circle that assigns to each prevertex the exterior angle at the corresponding vertex divided by $2\pi$. It also yields explicit remainders in the bounds for the conformal radius in terms of the area and the perimeter. That the regular $n$-gon has the largest conformal radius among all $n$-gons of given area is a theorem of Solynin~\cite{Sol}.

\subsection{Strategy of the proof}\label{mo:outline}

Sections~\ref{part:foundations} and~\ref{part:cells} contain the preliminaries and the subdivision of the polygon into cells. Two facts about triangles remain to be proved. The first is that the isosceles triangle has the least mean energy when the opening and the area are fixed. We differentiate the mean energy with respect to the ratio of the two legs. The derivative is an integral over the base whose weight changes sign, so we compare the values of the minimizer $u$ at points symmetric about the midpoint of the base. This needs an ordering of these values and an estimate of the second derivative of $-\log u$ along the base. Section~\ref{part:skew} obtains the second derivative estimate from the maximum principle, applied to an expression in the Hessian of $-\log u$. The ordering is proved by reflection. To justify the reflection we follow the signs of the derivatives of $u$ under rotations whose centers move along the line of the longer leg. When the apex angle is obtuse we also need the leading term of such a derivative at the apex.

The second statement is the strict convexity of the area as a function of the opening. For $q\le1$, and for every nonincreasing source, it follows from a convexity property of the energy. We describe an isosceles triangle by the square $m$ of its altitude and the square $n$ of half its base. After transfer to a fixed triangle, the energy per unit area is jointly convex in the function and in $(m,n)$, so the triangles whose least energy is nonpositive form a convex set in the $(m,n)$ plane. Its supporting lines give lower bounds for the area that hold for all openings and are attained at the point of contact. The convexity of the area then requires only an upper bound for the fraction of the energy that comes from the derivative parallel to the base. This is done in Section~\ref{src:sec}, which proves Theorem~\ref{src:main} and Theorem~\ref{art:A} for $q\le1$. In Section~\ref{joint:proof} we pass from the inequality between the minima to Theorem~\ref{joint:main} by separation and weak compactness. The proof allows sums of sources with different cutoffs.

For $1<q\le2$ the source $u^{q-1}$ increases in $u$ and the energy is not jointly convex. Sections~\ref{pc:state}--\ref{gc:all} treat this case. The formula for $a_Z''$ contains a negative term, which comes from the change of the minimizer when the triangle changes. Sections~\ref{pc:state} and~\ref{an:response} bound this term by means of a weighted Bochner identity, using that a power or the logarithm of the minimizer is concave. It then remains to bound the fraction of the energy that comes from the derivative parallel to the base. For $h\le\pi/2$ this is done in Section~\ref{part:curvature}, by differential inequalities for averages over segments parallel to the base. For $h>\pi/2$ these bounds are not sufficient. Section~\ref{gc:all} first improves the estimate of the negative term and then bounds the remaining integrals. Section~\ref{part:end} combines the results and proves Theorems~\ref{art:B} and~\ref{art:A} and then Theorem~\ref{art:C}. The order of the gap in \eqref{art:gap} comes from a boundary layer near the base of a thin triangle (Section~\ref{hp:layer}).

Sections~\ref{art:two} and~\ref{art:vertices} prove Theorem~\ref{art:D}. The proof uses a lower bound in terms of both base angles of a cell, which controls the vertices of the polygon. To show that no mass is lost when the exponent tends to two, we compare the boundary values of the minimizers on the two sides of each cut. Section~\ref{art:perimeter} proves Theorem~\ref{art:E}. Section~\ref{new:paired} treats the two energy constraints together.

\subsection{Organization of the paper}\label{guide:roadmap}

The arguments for powers and for general primitives use the same partition and the same comparison of triangles at fixed opening in Sections~\ref{part:cells} and~\ref{part:skew}. For powers, Section~\ref{part:end} assembles the estimates at fixed mean energy. For general primitives, Sections~\ref{bal:sec} and~\ref{polar:sec} use a Lagrange multiplier for the area that is common to all cells, optimize over dilations, and then apply the separation argument of Section~\ref{joint:proof}.

Sections~\ref{un:thin}--\ref{un:recover} determine the order of the stability constant in the number of sides, and Sections~\ref{tr:state}--\ref{ag:min} give the asymptotics of the gap between two side counts. Sections~\ref{pq:first}--\ref{sec:disk-limit} treat the Dirichlet problem for the $p$-Laplacian. These sections use only Sections~\ref{part:foundations}--\ref{new:paired}.

Throughout the paper, two polygons are regarded as equal if they are congruent. The number of sides is the number of maximal straight segments of the boundary. In Sections~\ref{fr:spec} and~\ref{mass:sec} the value $\alpha=\infty$ denotes the Dirichlet condition. The conformal comparison of Section~\ref{conf:sec} assumes convexity.

\section{Normalization, minimizers and the reduction}\label{part:foundations}

\subsection{Mean energies and the supporting line}
Unless otherwise specified, domains are connected polygonal interiors, and boundary integrals are taken with respect to arclength. If $\Gamma$ is a designated side of $D$, let
\[
 Q_D(v)=\int_D|\nabla v|^2+\alpha\int_\Gamma v^2,\qquad
 H(D)=\inf_{\av_D |v|^q=1}\frac{Q_D(v)}{|D|}.
\]
Here $\av_D$ is integration divided by $|D|$. We also use the same normalization with $\Gamma=\partial D$ when indicated, which changes the original quotient by the factor $|D|^{2/q-1}$. For a fixed cell shape $\Delta$, we write $H_\Delta(a)$ for $H$ at area $a$. Dilation by a length factor $l$ multiplies the two mean energy terms by $l^{-2}$ and $l^{-1}$, respectively. Positivity of the minimum therefore makes $H_\Delta(a)$ continuous and strictly decreasing from infinity to zero. The Robin parameter $\alpha$ stays fixed. When rescaled coordinates are also in use, we call the original length units \emph{physical}.

Write $I(h,a)$ for an isosceles triangle of area $a$ with apex opening $h$ opposite the designated base. Given $Z>0$ we define
\[
 H(I(h,a_Z(h)))=Z,\qquad
 K_\gamma(h)=a_Z(\gamma)+a_Z'(\gamma)(h-\gamma).
\]
Here and below derivatives in $h$ use radians and fixed $\alpha,q,Z$. The two geometric facts needed for $n\ge3$ will be
\begin{align}
 &a'_Z(h)>0,\quad a_Z''(h)>0\quad(0<h<\pi),\label{T:convex}\\
 &0<|D|\le K_\gamma(h)\ \Longrightarrow\ H(D)\ge Z\qquad
 (0<\gamma<\pi,\ 0<h<\pi),\label{T:all}
\end{align}
where $D$ in \eqref{T:all} is any triangle with opening $h$ and equality requires the reference $I(\gamma,a_Z(\gamma))$ with its base.

For later use we note that $a_Z(0+)=0$. To see this, let $\ell$ be the altitude and $t=\tan(h/2)$. The constant test function gives $Z\le2\alpha/\ell$ and $a_Z=t\ell^2$. For $0<\gamma<\pi$, \eqref{T:convex} will give
\[
 b_*=\gamma-\frac{a_Z(\gamma)}{a_Z'(\gamma)}>0.
\]
The first variation \eqref{N} also gives $b_*\le\gamma-\sin\gamma$. To see the lower bound, we use $a_Z(0+)=0$ and the strict increase of $a_Z'$ to get
\[
 a_Z(\gamma)=\int_0^\gamma a_Z'(h)\dd h<\gamma a_Z'(\gamma).
\]
For the upper bound, \eqref{N} with $0\le2r<1$ gives $a_Z(\gamma)/a_Z'(\gamma)=\sin\gamma/(1-2r)\ge\sin\gamma$.

\subsection{The positive minimizer and comparison}
The form $Q_D$ is coercive on $H^1(D)$ by compactness and the nonzero length of $\Gamma$. Indeed, a normalized sequence with gradient and trace tending to zero would converge to a constant with zero trace. Compactness in $L^q$ gives a minimizer, which we may replace by its absolute value. For $q>1$ we use the Euler equation, and for $q=1$ equivalently impose a positive signed integral, since $\int |v|\ge|\int v|$ and taking absolute values preserves energy. With any positive normalization the resulting minimizer satisfies, with $\rho=q-1$ and $\epsilon=2-q$,
\begin{equation}\label{found:state}
 Q_D(u,v)=\lambda\int_D u^\rho v,\qquad
 \lambda=Q_D(u)/\int_Du^q .
\end{equation}
The bilinear notation denotes polarization. The source is constant for $\rho=0$. Positivity holds in the interior by the strong minimum principle, and on each open side by Hopf's boundary point lemma and the homogeneous boundary condition. Here one may use interior elliptic regularity and boundary regularity along a straight side. In particular, after a smooth exponential change near the side the Neumann condition can be reflected, with an $L^2$ right side at first and arbitrary finite integrability after one bootstrap in dimension two.

At a vertex one can choose a vector $a$ with $a\cdot\nu$ equal to the Robin parameter on each incident edge (zero on a free edge), since their normals are independent. Redundant straight vertices are omitted. The change $V=e^{a\cdot X}u$ has zero normal derivative there and satisfies locally
\[
 -\operatorname{div}(e^{-2a\cdot X}\nabla V)
 =e^{-2a\cdot X}(|a|^2 V+\lambda e^{\epsilon a\cdot X} V^\rho)\ge0.
\]
On the circular arc of a small sector $V$ has a positive minimum $c$. The test function $(c-V)_+$, extended by zero outside the sector, gives $V\ge c$ inside. Thus for a fixed polygon and a fixed finite Robin parameter the minimizer has a positive essential lower bound. Only convex cells will require differentiability up to vertices.

Testing \eqref{found:state} with $v^2/u$ and completing the square gives the \emph{ground state representation}, an integrated form of Picone's identity,
\begin{equation}\label{gst}
 Q_D(v)-\lambda\int_D u^{-\epsilon}v^2
 =\int_D u^2|\nabla(v/u)|^2 .
\end{equation}
We use bounded test functions first, then truncation. For the minimizers that we differentiate, $u$ has bounded gradient. In general one obtains the inequality and the null-space assertion already by retaining the square on compact interior subsets and taking limits. The inequality also holds for a positive supersolution. For $\rho<1$ a nonnegative subsolution $v$ with the same $\lambda$ cannot exceed $u$. On $v>u$,
$v^\rho-u^\rho<u^{\rho-1}(v-u)$. We test the difference by $(v-u)_+$ and apply \eqref{gst}. The same proof works if the boundary inequalities include a Dirichlet part on which $v\le u$, with the test function zero there. Comparing after scaling to a common equation coefficient gives uniqueness at any fixed positive normalization. For $\rho=1$ simplicity follows from the null space in \eqref{gst}. In particular, the minimizer has the symmetries of the domain and of the boundary conditions.

\subsection{Regularity at the vertices that move}\label{art:regularity}
The shape arguments below need the following regularity. On a convex corner of opening $\omega<\pi$ the function $V=e^{a\cdot X}u$ just defined is $H^2$, is $C^{1,\eta}$ for some $\eta>0$, and $D^2V=O(r^{\eta-1})$ at distance $r$ from the vertex. If $\omega<\pi/2$ the second derivatives extend continuously to the vertex. The same regularity holds for $u$. The following sector proof uses the elementary Neumann expansion and the usual interior estimates on disks.

We cut off $V$ radially in a sector of fixed radius, vanishing near the arc. The resulting Poisson right side is in $L^2$, with zero Neumann data on the radial edges and zero Dirichlet data on the arc. We first approximate the right side by finite cosine sums in $\theta$ of frequencies $j\pi/\omega$, $j\ge0$, with smooth radial coefficients supported away from the origin and arc. For these problems the separated solutions are smooth away from the origin and, near it, a constant plus a finite sum of modes $r^{j\pi/\omega}\cos(j\pi\theta/\omega)$, $j\ge1$. The singular radial powers and logarithm are excluded by finite energy. For such a solution $w$ we integrate
\[
 (\Delta w)^2-|D^2 w|^2
 =\operatorname{div}\big((\Delta w)\nabla w-D^2 w\nabla w\big).
\]
The straight sides contribute zero, the arc contributes its curvature times $(\partial_\nu w)^2$, and the small inner circle contributes $O(r^{2\pi/\omega-2})$. Consequently, $\|D^2w\|_2\le\|\Delta w\|_2$. We apply this to differences and pass to the limit by coercivity, which also gives a uniform local $H^2$ estimate for nearby nondegenerate triangles, including a limiting right angle. The other local estimates are on disks and half-disks. After affine pullback, bounded $H^2$ norms give compactness in $C^0$.

In a smaller sector we write $\Delta V=f$. The lower order terms and the plane Sobolev embeddings now give $f\in L^p$ for any finite $p$. Let $E(R)$ denote the $L^2$ norm of $\nabla V$ in the sector of radius $R$. We replace $V$ there by its harmonic extension with the same arc values and free radial edges. The extension has gradient norm at most $E(R)$ and its gradient norm on the sector of radius $R/2$ is at most $2^{-\pi/\omega}E(R)$, by the orthogonal cosine expansion. The difference, zero on the arc, has gradient norm at most $C R^{2-2/p}\|f\|_p$ by the energy identity and scaled Poincar\'e inequality. Thus
\[
 E(R/2)\le 2^{-\pi/\omega} E(R)+ C R^{2-2/p}\|f\|_p.
\]
Iteration gives $E(R)=O(R^{1+\eta})$ for any $1+\eta<\min(\pi/\omega,2-2/p)$. On an annulus of size $R$, we rescale and apply the interior Poisson estimate, reflecting evenly across a straight Neumann edge as needed. The rescaled $W^{2,p}$ estimate after subtracting a local mean and the embedding into $C^{1,\eta}$ give
\[
 \sup|\nabla V|+R^\eta[\nabla V]_\eta
 \le C\big(R^{-1} E(2R)+R^{1-2/p}\|f\|_p\big)
 =O(R^\eta).
\]
The oscillation term with a local mean is controlled by the two-dimensional $H^1$ embedding on a fixed disk. Thus $\nabla V$ extends by zero and $f$ is H\"older, using strict positivity. The scaled interior Schauder estimate gives $|D^2V|=O(R^{\eta-1})$. For an acute corner we subtract $f(0)r^2/4$, which leaves the Neumann data on the two rays unchanged. The remainder has Laplacian $O(r^\eta)$, so the forcing in the recurrence becomes $O(R^{2+\eta})$. The same argument gives gradient norm $O(R^{2+\eta'})$ and pointwise Hessian $O(R^{\eta'})$ for the remainder, with $0<\eta'<\min(\eta,\pi/\omega-2)$. This proves the vertex assertions. For the power sources considered here the solution is smooth on the open edges, by positivity and the constant boundary coefficient on each edge. For a $C^2$ source on the range of $u$, the same argument gives $C^{3,\theta}$ regularity locally up to each open edge for $0<\theta<1$.

\subsection{Parameter differentiation}
For a differentiable family of nondegenerate affine images of a fixed triangle we pull the problem back to the fixed triangle and fix the integral of $u^q$ there, which we call the $q$-mass. After division by the constant area Jacobian, the energy is a positive quadratic form with the same parameter regularity as the family of maps. The minimizer depends continuously in $H^1$ by compactness and uniqueness, and the preceding estimates give continuity in $C^0$ by subsequences. The first derivative of the minimum is the partial derivative of the form at the minimizer, by testing each of two neighboring problems with the minimizer of the other.

For a twice differentiable form family the normalized minimizer has a first derivative in $H^1$. Indeed, the linearization on the mass tangent space is the polarized form of
\[
 Q_D(v)-\rho\lambda\int_D u^{-\epsilon}v^2.
\]
It is coercive there by \eqref{gst}, compactness and simplicity. The differential of the constraint does not vanish at the minimizer. Hence the linearized system for the minimizer and the Lagrange multiplier, which consists of the equation and the constraint, has a bounded inverse. We subtract the two equations and the two constraints. For a nonnegative perturbed minimizer $u+h$ the remainders in the powers $\rho,q$ after the linear terms are bounded in $L^2$ by $C\|h\|_{L^4}^2$, using the positive lower bound for $u$ and splitting at $|h|=u/2$. Thus the inverse first bounds the changes of the minimizer and of the Lagrange multiplier by a constant times the parameter increment, after absorbing the small terms. Division by the increment then gives the asserted derivative and the differentiated equation. The same arguments give continuity of these derivatives, since the powers are evaluated at nearby uniformly positive minimizers. The formulas apply on the even subspace if all shapes and data preserve the reflection. The derivative in length at fixed opening is strictly negative by the first variation and the scaling powers, so $a_Z$ is twice continuously differentiable on $(0,\pi)$.

\subsection{Critical areas}\label{crit:sec}
Let $\psi$ be an admissible source, see \eqref{src:cond}, and $F(v)=\int_0^v\psi$. Instead of the area at fixed mean energy we shall use the largest area at which a certain energy is nonnegative.

Let $0<c<2\sup F$ and $\Psi(v)=2F(v)-c$ for $v\ge0$. Then $\Psi'=2\psi$, and $\Psi$ is concave and nondecreasing. It is negative at zero, positive at some point, and grows at most linearly. If $\bar v<\infty$, it is constant on $[\bar v,\infty)$. Let $D$ be a convex cell with base $\Gamma$, or a simple polygon with $\Gamma=\partial D$. For $0\le v\in H^1(D)$ put
\[
 E_\Psi(D,v)=\int_D\big(|\nabla v|^2-\Psi(v)\big)+\alpha\int_\Gamma v^2 .
\]
Let $D_a$ be the dilate of $D$ of area $a$. The \emph{critical area} $\mathcal A_\Psi(D)$ is the supremum of the numbers $a>0$ such that $E_\Psi(D_a,v)\ge0$ for all $v\ge0$. It depends only on the shape of $D$.

\begin{lemma}\label{crit:basic}
\begin{enumerate}
\item[(i)] The energy $E_\Psi(D,\cdot)$ has a unique minimizer $u$. It has a positive lower bound, satisfies $u<\bar v$ in the interior of $D$, and solves
\begin{equation}\label{crit:eq}
 -\Delta u=\psi(u)\ \text{ in }D,\qquad \partial_\nu u+\alpha u=0\ \text{ on }\Gamma,
\end{equation}
with the Neumann condition on the free sides of a cell. If $D$ is a convex cell, then $u<\bar v$ on $\overline D$.
\item[(ii)] One has $0<\mathcal A_\Psi(D)<\infty$. The least value of $E_\Psi(D,\cdot)$ is positive if $|D|<\mathcal A_\Psi(D)$, zero if $|D|=\mathcal A_\Psi(D)$ and negative if $|D|>\mathcal A_\Psi(D)$.
\end{enumerate}
\end{lemma}
\begin{proof}
(i) We extend $\Psi$ to $v<0$ by $-c+2\psi(0+)v$. The energy is then strictly convex and coercive on $H^1(D)$, since $\Psi$ is concave and grows at most linearly. It has a unique minimizer $u$. It does not increase if $v$ is replaced by its positive part or by $\min\{v,\bar v\}$, so $0\le u\le\bar v$ and \eqref{crit:eq} holds. Since $\psi(0+)>0$, the function $u$ is not identically zero. The proof of positivity in Section~\ref{part:foundations} uses only that the right side is nonnegative, so $u$ has a positive lower bound. On convex cells the regularity proof of Section~\ref{art:regularity} applies, because $\psi$ is locally Lipschitz on $(0,\infty)$.

Let $\bar v<\infty$ and $w=\bar v-u\ge0$. Since $\psi(\bar v)=0$, there is a constant $M$ with $\psi(u)\le Mw$, and hence $-\Delta w+Mw\ge0$. On $\Gamma$ we have $\partial_\nu w=\alpha u>0$, so $w$ is not identically zero. The strong maximum principle and even reflection in the free sides give $w>0$ in the interior and on the open free sides. Let $D$ be a convex cell. Near a common vertex of two free sides, testing with a positive part shows that $w$ is at least a small positive multiple of the modified Bessel function $I_0(\sqrt M r)$, where $r$ is the distance to the vertex. This function satisfies $\Delta I_0(\sqrt Mr)=MI_0(\sqrt Mr)$ and the Neumann condition on the two sides. Suppose finally that $w$ vanishes at a point of the closed base. There $\nabla w\cdot\nu=\alpha\bar v>0$, where $\nu$ is the outward normal of the base. At an endpoint of the base $\nabla w$ is parallel to the adjacent free side by the Neumann condition. Thus $w$ would be negative at some points of $D$ or of this side close to the given point, a contradiction.

(ii) Let $|D|=1$. In the coordinates of $D$ we have
\[
 a^{-1}E_\Psi(D_a,v)=a^{-1}\int_D|\nabla v|^2+\alpha a^{-1/2}\int_\Gamma v^2-\int_D\Psi(v).
\]
For $v\ne0$ this is strictly decreasing in $a$, since the gradient and the trace do not both vanish. Let $e(a)$ be its minimum over $v\ge0$. The minimizers are not zero by (i), so $e$ is strictly decreasing. It is continuous, because the minimizers are bounded in $H^1(D)$ for $a$ in a compact subset of $(0,\infty)$. There is a constant $C$ with $\Psi(v)\le Cv^2$. By coercivity $e(a)>0$ for small $a$. For large $a$ the constant functions $v$ with $\Psi(v)>0$ show that $e(a)<0$. This proves (ii).
\end{proof}

We write $a_\Psi(h)$ for the critical area of the isosceles triangle of opening $h$.

\section{From mixed triangles to simple polygons}\label{part:cells}
We prove here that \eqref{T:convex}--\eqref{T:all} and the two bounds on $b_*$ imply Theorem~\ref{art:A} for $1\le q\le2$ and $n\ge3$. The later proofs of these results are independent of this section.

\subsection{Reduction of convex cells to triangles}\label{art:variation}
We use the variation of the free vertices of a polygonal cap. For the Dirichlet torsion problem see Bogosel, Bucur and Fragal\`a~\cite[Proposition 21 and Theorem 22]{BBF}, and for Robin torsion see Chen, Cheng and Yang~\cite[Theorem 5.3 and Proposition 6.5]{CCY}. We vary the minimizer and the vertices jointly. This allows us to apply the argument to the entire interval of exponents and to an area prescribed as a function of two angles. The second variation in the position of a single free vertex is a quadratic form of zero trace, and hence nonnegative on some line. If there are two free vertices, the corresponding directions span a plane, which contains a nonzero direction satisfying the one linear constraint on the area.

For a convex cell $Q$ with designated base let $\theta=(\theta_1,\theta_2)$ consist of the angles at the ends of the base in their boundary order. Put $g(Q)=\pi-\theta_1-\theta_2$. A point of
\[
 \Theta=\{(\theta_1,\theta_2):\theta_i>0,\ \theta_1+\theta_2<\pi\}
\]
gives a positive opening.

\begin{lemma}[Prescribed area]\label{art:prescribed}
Suppose $U\in C^2(\Theta)$ is convex, bounded above and nonincreasing in each variable. Assume that $U$ takes some positive value and that $U(\theta)>0$ implies $\pi-\theta_1-\theta_2>b_0$ for a fixed $b_0>0$. For any $N\ge3$ the minimum of
\[
 H_Q(U(\theta))
 \qquad(\theta\in\Theta,\ U(\theta)>0)
\]
over convex cells with at most $N$ vertices exists and is attained only by triangles. Here $H_Q(a)$ is the mixed mean energy of the cell scaled to area $a$.
\end{lemma}

\begin{proof}
We normalize the base to $[0,1]\times\{0\}$, with the cell above it, and put $S=|Q|$. With this normalization, let $c=U(\theta)/S$. Write $G$ for the Dirichlet integral and $B$ for the integral of the square over the base. We minimize
\[
 \frac{G(v)+\alpha\sqrt c\, B(v)}
 {U(\theta)(\av_Q |v|^q)^{2/q}}.
\]
The admissible set contains a triangle since any pair in $\Theta$ occurs as its base angles.

\paragraph{Compactness.}
Let $\theta_1,\theta_2$ be the base angles. We call the two sides next to the base the \emph{flanks}. The rays along them form a triangle that contains $Q$ and has area at most $\frac14\cot(g(Q)/2)$, by maximizing $\sin\theta_1\sin\theta_2$ at fixed sum. Here the area of the containing triangle is
\[
 \frac{\sin\theta_1\sin\theta_2}{2\sin(\theta_1+\theta_2)}
 =\frac{\cos(\theta_1-\theta_2)+\cos g(Q)}{4\sin g(Q)}
 \le\frac{1+\cos g(Q)}{4\sin g(Q)}=\frac14\cot\frac{g(Q)}2 .
\]
The height of $Q$ is at most $2S$, since $Q$ contains the triangle spanned by the base and a highest point.

We choose $d$ of least absolute value in $[-\cot\theta_2,\cot\theta_1]$. Then $|d|\le\max(0,\cot b_0)$. This is clear if $d=0$. Otherwise, one base angle is obtuse, say $\theta_1$, and $|d|=\cot(\pi-\theta_1)<\cot b_0$ because $\pi-\theta_1=\theta_2+g(Q)>b_0$. The points of $Q$ satisfy $y\cot\theta_1\le x\le1-y\cot\theta_2$, so $0\le x-dy\le1$. Thus each point $(x,y)$ projects into the base at $(x-dy,0)$ along a segment in $\overline Q$. Let such a fiber start at $(x_0,0)$ and have height $Y_0\le2S$. The fundamental theorem and Cauchy--Schwarz give, for $0<y<Y_0$,
\[
 v(x_0+dy,y)^2\le2v(x_0,0)^2+
 2Y_0(1+d^2)\int_0^{Y_0}|\nabla v(x_0+d\eta,\eta)|^2\dd\eta .
\]
The map $(x_0,y)\mapsto(x_0+dy,y)$ preserves area. Integration in $y$ and then in $x_0$ gives, with $C$ depending only on $b_0$,
\[
 \int_Q v^2\le C(SB(v)+S^2G(v)).
\]
With $\av_Q|v|^q=1$, the left is at least $S$ by Jensen's inequality, and therefore $1\le C(B(v)+SG(v))$. Either $2CS\,G(v)\ge1$ or $2C\,B(v)\ge1$. The mean energy of $Q$ at area $U$ is the minimum of $(G(v)+\alpha\sqrt c\,B(v))/U$ with $c=U/S$. Thus, after increasing $C$,
\[
 H_Q(U)\ge C^{-1}\min\{1/(US),\alpha/\sqrt{US}\}.
\]
On a minimizing sequence the product $US$ is bounded below by this estimate. The function $U$ is bounded above by assumption, and $S\le\frac14\cot(b_0/2)$ by the area of the containing triangle. Hence $S$ and $U$ are bounded away from zero as well. The projection bound and height bound give a uniform diameter bound. We extract vertex and angle limits, merging redundant vertices. The limit has positive area, and the base cannot extend past either endpoint since the horizontal overhang at height $y$ is at most $y\max(0,\cot b_0)$. The limiting flanks of the containing triangles still bound the cell. Each base angle in the limit is positive and at most the respective limiting angle. Thus the value of $U$ there is at least the limit of the prescribed areas.

The bounded convex sets in this sequence eventually contain a common ball, by convergence to a convex set of nonempty interior, which gives uniformly bounded $H^1$ extension operators to a common box. For example, from the center of the ball the radial functions are bounded above and below and uniformly Lipschitz, by the supporting lines at boundary points. We map a unit disk to each cell by radial scaling, and use the same radial factor on the surrounding annulus. These maps and their inverses are uniformly Lipschitz. We reflect on a fixed annulus of the disk and cut off before the outer edge. The extensions of the minimizers consequently have weakly convergent $H^1$ and strongly convergent $L^2$ subsequences, with strongly convergent $L^2$ traces on the fixed base. The domains converge in measure, so the mass passes to the limit. Lower semicontinuity on compact interior subdomains, then exhaustion, bounds the energy at the limiting area from above by the limiting infimum of energies. Scaling to the prescribed area can only lower the energy, which proves attainment.

\paragraph{An integrand with fixed coefficients.}
Let $z$ be the minimum and normalize its minimizer by $\int_Q u^q=S$. By the definition of $z$ we have $G(v)+\alpha\sqrt c\,B(v)\ge zcS(\av_Q|v|^q)^{2/q}$ for every admissible cell and every test function. The supporting line $t^{2/q}\ge1+(2/q)(t-1)$ gives
\[
 \mathcal D(Q,v)=zc\left[\frac2q\int_Q|v|^q+(1-2/q)S\right]
          -G(v)-\alpha\sqrt c\,B(v)\le0,
\]
with equality at $(Q,u)$. Suppose at least two vertices off the base remain. We keep the base fixed and move all other vertices linearly with arbitrary velocities, interpolated on each edge. Strict convexity at the retained vertices and $U(\theta)>0$ permit small changes of either sign. We use a fixed extension of $u$ to the moving domain. Set
\[
 U_0=zS-\frac{\alpha B(u)}{2\sqrt c},\qquad
 f=zc\big[(2/q)|u|^q+1-2/q\big]-|\nabla u|^2-U_0c/S.
\]
Here $U_0=G(u)/c+\alpha B(u)/(2\sqrt c)>0$ by the value of the functional. Fix the coefficients at their values for the maximizing cell and let $I$ be the integral of $f$ over the moving cell. With primes denoting shape differentiation,
\[
 0=\mathcal D'= I'+(U_0/S)U',\qquad
 \mathcal D''=I''+(U_0/S)U''\quad\text{if }U'/U=S'/S .
\]
Indeed, the partial derivative in $c$ is $U_0$ at the function attaining the maximum. The constraint is $c'=0$ and then $c''=(U''-cS'')/S$.

On each counterclockwise edge let $\tau,\nu$ be its tangent and exterior normal. Write $V_\tau,V_\nu$ for the components of the velocity. Differentiating the integral over the moving cell gives
\begin{align*}
 I'&=\sum_e\int_e f V_\nu,\\
 I''&=\sum_e\left([f V_\tau V_\nu]_{\partial e}
 -2\int_e f V_\tau\partial_\tau V_\nu
 +\int_e(\partial_\nu f)V_\nu^2\right).
\end{align*}
Differentiating the normal times arclength contributes
$f(V_\nu\partial_\tau V_\tau-V_\tau\partial_\tau V_\nu)$, and the tangential derivative of $f$ is then integrated by parts. Every moving open edge has $u_\nu=u_{\tau\nu}=0$, hence $\partial_\nu f=0$.

The estimates of Section~\ref{part:foundations} justify these derivatives also near a moving vertex. We extend the remainder after its linear Taylor polynomial into a narrow sector across each side, using $3w(r,-\theta)-2w(r,-2\theta)$ in local polar angles, then an angular cutoff away from the edge. This preserves $C^1$ matching and the bounds $O(r^{1+\eta}),O(r^\eta),O(r^{\eta-1})$ on the remainder and its first two derivatives. The normal derivative of the density agrees across an open Neumann edge since the mixed derivative agrees and $u_\nu=0$. On a piece of length $O(|t|)$ at a moving tip, the density difference after displacement $tV$ is $O(|t|^\eta)$, hence negligible after division by $t$ and integration. On the rest the difference quotients have integrable bound $Cr^{\eta-1}$.

\paragraph{The quadratic form on vertex velocities.}
At a free vertex $i$ let $\eta_i$ be the piecewise linear hat function. Stationarity gives
\[
 \sum_{e\ni i}\nu_e\int_e f\eta_i=-(U_0/S)\nabla_i U .
\]
The gradient on the right is zero unless the vertex is adjacent to the base. In that case it is parallel to the normal of the corresponding flank, since an edge direction is unchanged on moving its endpoint along that edge. The two incident normals are independent. Thus every edge with both endpoints free has zero moments against both hats. The middle integral in $I''$ vanishes on it because $V_\tau$ is affine and $\partial_\tau V_\nu$ constant. On a flank this integral is a multiple of the product of the tangential and normal velocities of its one moving endpoint.

Every remaining term of $I''$ is a trace-free quadratic form on one vertex velocity. To see this, let $W$ be the velocity of a free vertex. On a flank $e$ of length $L$ that ends at this vertex, the velocity at distance $\varsigma$ from the fixed base endpoint is $(\varsigma/L)W$, so
\[
 \int_e fV_\tau\partial_\tau V_\nu
 =\frac{(W\cdot\tau)(W\cdot\nu)}{L^2}\int_0^L\varsigma f\dd\varsigma .
\]
The terms at the endpoints of the edges are multiples of $(W\cdot\tau_e)(W\cdot\nu_e)$ for the two edges $e$ at the vertex. The form $(W\cdot\tau)(W\cdot\nu)$ has zero trace since $\tau$ and $\nu$ are orthogonal. No term contains the velocities of two different vertices. For the area term,
\[
 U''=\sum_{i=1}^2 U_i\theta_i''+
                 (\theta')^\top D^2U\,\theta' .
\]
The first sum has the same block structure. The vertices move along straight lines, so $\theta_i''$ is the Hessian of a direction angle applied twice to the velocity of the moving endpoint of the flank, and a direction angle is a harmonic function of this endpoint. The second term is nonnegative. Each block of $I''+(U_0/S)\sum U_i\theta_i''$ is trace-free, so its two eigenvalues are opposite and there is a line on which the form is nonnegative. There are at least two such lines, belonging to different vertices. The form is nonnegative on their direct sum, because it has no mixed terms. This direct sum meets the single constraint $c'=0$ in a nonzero direction. Since $U_0>0$, this direction gives $\mathcal D''\ge0$, hence equality at the joint maximum.

We now vary the function by $\xi\psi$ supported near a compact subinterval of an open moving edge. The joint second differential in the displacement and $\xi$ is negative semidefinite. Its mixed term must vanish along the direction just found, hence
\[
 0=2\sum_e\int_e V_\nu\big(zc\,u^{q-1}\psi-u_\tau\partial_\tau\psi\big)
\]
for every such $\psi$. The support avoids the base, and $c'=0$ removed its variation. Thus $(V_\nu u_\tau)'=-zc\,V_\nu u^{q-1}$ on each open moving edge. Some $V_\nu$ is nonzero since no nonzero velocity is tangent to both incident edges. We integrate on a maximal subinterval of strict sign. At either endpoint $V_\nu=0$ or two Neumann edges meet at a free vertex, where $\nabla u=0$. The integral of the derivative vanishes whereas the right side has strict sign, a contradiction. This excludes all nontriangular minimizers.
\end{proof}

We apply Lemma~\ref{art:prescribed} to $U(\theta)=K_\gamma(\pi-\theta_1-\theta_2)$. This affine function is positive precisely when $g(Q)>b_*$. Under \eqref{T:all}, the reference triangle realizes the minimum $Z$. For smaller areas the inequality holds because the mean energy decreases strictly under dilation. As $N$ was arbitrary, \eqref{T:all} with its equality case now holds on every convex cell of positive opening.

\subsection{A partition for polygons with reflex angles}\label{art:partition}
For the intercept $b=b_*$ used below, the required partition follows from \cite[Lemmas 4.1 and 4.3]{Wang}. Indeed, when $k\le n$ and $n\ge4$,
\[
 kb_*\le n(\gamma-\sin\gamma)\le n\gamma^3/6
      =4\pi^3/(3n^2)\le\pi^3/12<\pi .
\]
Thus one may give every side the same weight $b_*$ and take normalized area measure in \cite[Lemma 4.3]{Wang}. The lemma also gives bases on distinct sides of $P$. When $n=3$, we mark all three sides in \cite[Lemma 4.1]{Wang}. Each proper consecutive block has total weight at most $2b_*<\pi$ and available angle at least $\pi$ (for two sides it is $2\pi$ minus their common vertex angle). This verifies the block condition without assuming $3b_*<\pi$.

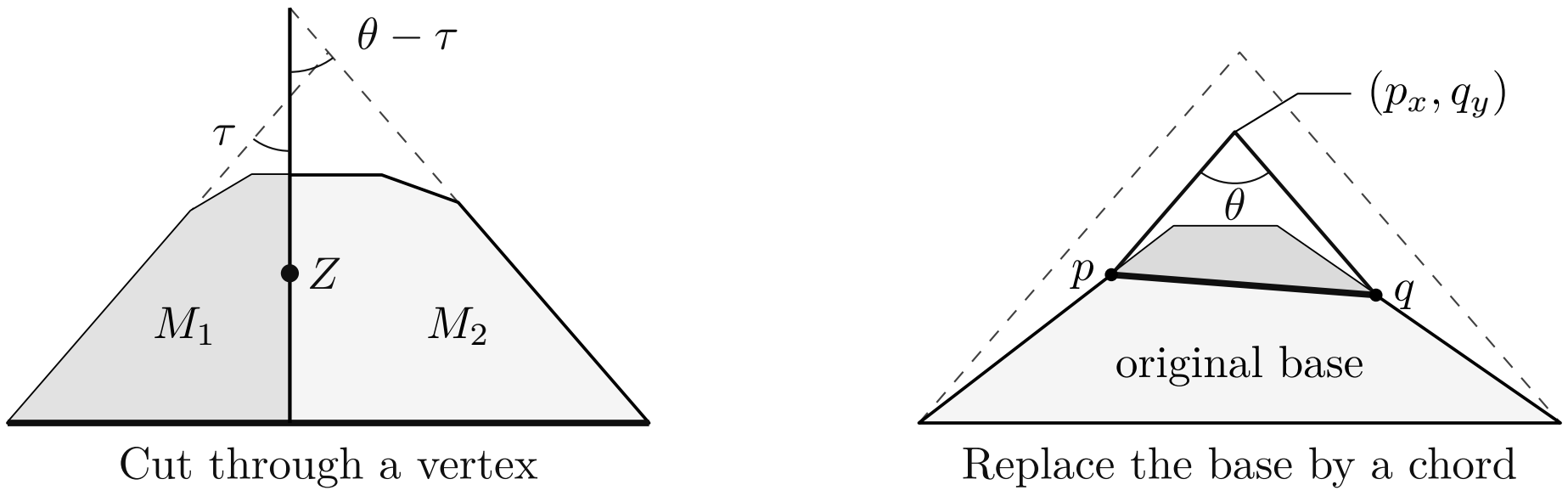
\begin{figure}[htbp]
\centering
\begin{tikzpicture}[x=1.19cm,y=1.11cm,line join=round,
    every node/.style={font=\small},envelope/.style={grayblue,thin,dashed},
    cell/.style={draw=navy,fill=navy!4,line width=.7pt},
    chosen/.style={draw=sea,line width=1.45pt}]
  \begin{scope}
    \coordinate (B) at (2.1,-2.6);
    \coordinate (C) at (-2.1,-2.6);
    \draw[envelope] (C)--(0,0)--(B);
    \draw[envelope] (-.252,.312)--(0,0);
    \draw[cell] (C)--(-.9,-1.114286)--(-.5,-.86)--(.35,-.86)
      --(.85,-1.052381)--(B)--cycle;
    \fill[sea!12] (-2.1,-2.6)--(-.9,-1.114286)--(-.5,-.86)
       --(-.252,-.86)--(-.252,-2.6)--cycle;
    \draw[chosen] (B)--(C);
    \draw[navy,thick] (-.252,.312)--(-.252,-2.6);
    \fill[sea] (-.252,-1.55) circle (2pt) node[right] {$Z$};
    \draw[sea] (-.252,-.312) ++(0,-.38) arc (-90:-128.93:.38);
    \draw[sea] (-.252,.312) ++(0,-.45) arc (-90:-51.07:.45);
    \node[sea] at (-.68,-.58) {$\tau$};
    \node[sea] at (.52,.12) {$\theta-\tau$};
    \node[navy] at (-.94,-1.92) {$M_1$};
    \node[navy] at (.85,-1.92) {$M_2$};
    \node[below,sea] at (0,-2.65) {Cut through a vertex};
  \end{scope}
  \begin{scope}[xshift=7.1cm]
    \draw[envelope] (-2.1,-2.6)--(0,0)--(2.1,-2.6);
    \coordinate (p) at (-.84,-1.56);
    \coordinate (q) at (.8925,-1.703);
    \coordinate (O) at (-.0315,-.559);
    \draw[cell] (-2.1,-2.6)--(-.4305,-1.222)--(.245,-1.222)--(2.1,-2.6)--cycle;
    \fill[sea!15] (p)--(-.4305,-1.222)--(.245,-1.222)--(q)--cycle;
    \draw[sea,thick] (p)--(O)--(q);
    \draw[sea] (O) ++(-.226,-.28) arc (-128.93:-51.07:.36);
    \node[sea] at (-.0315,-1.064) {$\theta$};
    \draw[navy,thin] (O)--(.38,-.29)--(.73,-.29);
    \node[right,navy] at (.72,-.29) {$(p_x,q_y)$};
    \draw[chosen] (p)--(q);
    \fill[navy] (p) circle (1.45pt) node[left] {$p$};
    \fill[navy] (q) circle (1.45pt) node[right] {$q$};
    \node[navy] at (0,-2.2) {original base};
    \node[below,sea] at (0,-2.65) {Replace the base by a chord};
  \end{scope}\end{tikzpicture}
\caption{On the left the cut through a vertex splits the opening into two angles. On the right the shaded piece lies in a triangle with sides parallel to the original flanks. The chord on the polygon boundary becomes its base.}\label{art:fig-cut}
\end{figure}

We give a direct proof under the condition $(k-1)b<\pi$, following Li~\cite[Lemma 5.1, pp.\ 13--15]{Li} and using the chord subdivision of Bogosel, Bucur and Fragal\`a~\cite[Section~6]{BBF}. Figure~\ref{art:fig-cut} illustrates both cuts. We include the counts and the convex case for the stability arguments below.

\begin{lemma}[Polygonal partition]\label{partition}
Let $P$ be a simple polygon with $k\ge3$ sides after removal of flat vertices. Suppose $b>0$ and $(k-1)b<\pi$, and put $c=(2\pi-kb)/|P|$. Up to boundaries, $P$ admits a partition into at most $k(k+1)$ convex polygons $V_i$ of positive area, each with at most $2k$ sides. Each $V_i$ has a whole side on $\partial P$ that can be chosen as its base so that
\[
 g(V_i)\ge b+c|V_i|.
\]
Different bases may lie on the same side of $P$. If $P$ is convex, there are exactly $k$ cells, one based on each entire side of $P$, and all the inequalities are equalities. Near each vertex only the cells of the two incident sides occur in this case.
\end{lemma}
\begin{proof}
We use the $m$ maximal sides $E_i$ of the convex hull, with cyclic indexing. Write $\beta_i$ for the hull angle at the start of $E_i$ and $h_i$ for distance to its supporting line inside the hull. For real $t_i$ assign each interior point to the strict minimum of $e^{t_i}h_i$, ignoring ties. These cells $Q_i$ are convex, since the distances are affine, and have the hull sides as bases. Near a hull vertex only the two incident terms matter. At the start of $E_i$ the angle of its own cell with the base is
\[
 x_i=\phi_i(t_i-t_{i-1}),\qquad
 \phi_i(v)=\arg(e^v+e^{\mathrm i\beta_i})\in(0,\beta_i),
\]
by equality of the two weighted distances. At the opposite endpoint the angle is $\beta_{i+1}-x_{i+1}$. Put
\[
 A(t)=\sum_i(\pi-\beta_{i+1})t_i-
       \sum_i\int_0^{t_i-t_{i-1}}\phi_i(v)\dd v.
\]
The functions $\phi_i$ decrease, so $A$ is convex and $\partial_i A$ is the opening $\alpha_i=\pi-\beta_{i+1}-x_i+x_{i+1}$.

We look for $t$ such that $\alpha_i\ge b+c|P\cap Q_i|$, with an additional $b$ on the right for each polygon vertex in $Q_i$ that is not a hull vertex. The area $|P\cap Q_i|$ is the derivative in $t_i$ of $\int_P\min_j(t_j+\log h_j)$, so this is the condition for a minimum of the function defined below.

For each polygon vertex $Z$ other than a hull vertex let $q_Z(t)=\min_i(t_i+\log h_i(Z))$ if $Z$ is inside the hull, and $q_Z(t)=t_i$ if $Z$ is in the open side $E_i$. We minimize
\[
 A(t)-c\int_P\min_i(t_i+\log h_i(X))\dd X
       -b\sum_i t_i-b\sum_Z q_Z(t).
\]
This is finite, continuous, convex and unchanged by adding a common constant, since $c|P|+bk=2\pi$. The logarithms are locally integrable up to the lines. With $\min t_i=0$ and $T=\max t_i$, the exponential tails of the two limits of $\phi_i$ give
\[
 A(t)=\sum_i(\pi-\beta_{i+1})t_i+
                 \sum_i \beta_i(t_{i-1}-t_i)_++O(1).
\]
We integrate the indicators of the superlevel sets for $0<h<T$. Each cyclic block $L,\ldots,R$ of indices with $t_i>h$ contributes $\sum_{i=L}^R(\pi-\beta_{i+1})+\beta_{R+1}\ge\pi$. In this sum an index $i$ with $t_i>h$ contributes $\pi-\beta_{i+1}$, and the last term comes from $t_R>h\ge t_{R+1}$. The lower bound holds since $\pi-\beta_{R+1}$ and $\beta_{R+1}$ add up to $\pi$ and the other terms are positive. For $0<h<T$ some indices satisfy $t_i>h$ and some do not, so there is at least one such block. Thus $A(t)\ge\pi T-O(1)$. An index with $t_i=0$ bounds the area integral and the terms for strictly interior vertices above by constants. Each of the at most $k-1$ remaining terms lowers the functional by at most $bT$, which proves coercivity on the normalized set and gives a minimizer.

The derivative of the area integral in $t_i$ is $|P\cap Q_i|$ by bounded difference quotients and the zero area of ties. The subgradient of each negative minimum allocates a unit among the minimizing indices. Vertices strictly in $Q_i$ and those in the relative interior of $E_i$ allocate one unit to $i$. Discarding any further allocations, with $d_i$ counting only these two kinds of vertices, gives
\[
 \alpha_i\ge b(1+d_i)+c|P\cap Q_i|.
\]
Hence $\alpha_i>0$. Here and in all subsequent cuts we use closures when discussing boundary points. The two flanks of the cell determine a containing triangle on the same base, of apex angle $\alpha_i$.

We consider any current cell with containing triangle of angle $\theta$, inside area $M=|P\cap Q|$ and vertex count $d\ge1$, satisfying $\theta\ge b(1+d)+cM$. Cut through a counted vertex by a direction strictly between the two directions from the apex toward the ends of the base. Each resulting cell has as base a portion of the old base and lies in a triangle on it. The new angles are $\tau$ and $\theta-\tau$, where $\tau\in(0,\theta)$ measures the direction from the first leg in the original Euclidean metric. In affine coordinates with the apex at zero and the base endpoints at $(1,0),(0,1)$ the direction has two positive components. The line crosses the open base and its intersections with the two coordinate axes, extended if necessary, give the apices. The same is true for a vertex on the open base.

The two inside areas $M_i$ vary continuously with direction, and the two new counts $d_i$ are lower semicontinuous, since counted vertices on a cut disappear from both counts. We have $M_1+M_2=M$, $d_1+d_2\le d-1$. Consider the sets of directions for which the first, respectively the second, new angle is strictly smaller than $b(1+d_i)+cM_i$. They are open, since the areas are continuous and the counts are lower semicontinuous, and they are disjoint, since both inequalities together would give
\[
 \theta<b(2+d_1+d_2)+c(M_1+M_2)\le b(1+d)+cM ,
\]
contrary to the assumption on the cell. The first set contains all small $\tau$ and the second all $\tau$ near $\theta$, because $b>0$. Two nonempty disjoint open sets cannot cover the interval of directions, so a cut preserves both inequalities. We repeat, decreasing the total count until it vanishes.

Finally, the part of $\partial P$ inside each remaining cell consists of disjoint open chords with endpoints on the cell boundary. None ends on the open base, which is on a supporting line of the convex hull and contains no polygon vertex there. They divide the cell into convex pieces, each entirely inside or entirely outside $P$. If the piece next to the base is inside, the base is on $\partial P$ by the support property. For any other piece inside $P$ we choose a chord separating it from the base, by going from an interior point toward the open base and taking the first crossing, avoiding chord endpoints. This chord is a full side of the piece.

Both endpoints of the original base lie in the same closed half-plane bounded by the line of $pq$. The chord cuts off a piece of positive area in the containing triangle, so the apex lies strictly in the opposite half-plane. In the affine coordinates above, the line of $pq$ therefore has equation $ux+vy=1$ with $u,v\ge1$. Label the endpoints so $p_x<q_x$, $p_y>q_y$. For a point $Z$ across the chord in the cell, both segments to the original base endpoints meet the chord by convexity of the closed cell. Hence $Z_x\ge p_x$, $Z_y\ge q_y$. These inequalities and $uZ_x+vZ_y\le1$ put the piece in the triangle with base $pq$ and apex $(p_x,q_y)$, whose legs are parallel to the original ones. The Euclidean angle is therefore still $\theta$, and the opening of the piece is at least $\theta\ge b+c|P\cap Q|\ge b+c|V_i|$. We discard pieces of area zero.

To count the pieces, note that each initial cell is defined by $h_i\ge0$ and the $m-1$ weighted comparisons, which together imply $h_j\ge0$ for all $j$. At most $k-m$ vertices are counted initially. Each cut reduces their total count by at least one, adds one cell and imposes one new half-plane constraint on each child. Before the chord subdivision there are therefore at most $k$ cells with at most $k$ sides each. Each of the $k$ polygon sides cuts a given cell in at most one chord. These chords give at most $k+1$ pieces per cell and at most $k$ additional side constraints per piece.

For convex $P$ no cuts or chords are needed. At each vertex only the two incident distances vanish, giving the asserted adjacency. The openings sum to $2\pi$ and the lower bounds sum to $kb+c|P|=2\pi$, so equality holds throughout.
\end{proof}

\subsection{Summation and rigidity}\label{art:sum}
We adapt the supporting line argument of \cite[Proposition 4.9]{Wang}. Our subdivision uses Lemma~\ref{partition} under $(k-1)b_*<\pi$, which also suffices for triangles.
Fix $n\ge3$, $A=|P|$, $\gamma=2\pi/n$, and choose $Z=H(I(\gamma,A/n))$. The tangent is
\[
 K_\gamma(h)=\frac{A(h-b_*)}{2\pi-nb_*},\qquad
 0<b_*\le\gamma-\sin\gamma .
\]
For $k\le n$ the estimates in Section~\ref{art:partition} give $(k-1)b_*<\pi$, using $2(2\pi/3-\sin(2\pi/3))<\pi$ when $n=3$. We apply Lemma~\ref{partition} with $b=b_*$. Write $a_i=|V_i|$ and $h_i=g(V_i)$. Then
\[
 a_i\le\frac{A(h_i-b_*)}{2\pi-kb_*}\le K_\gamma(h_i),
\]
with the second inequality strict for $k<n$. The first inequality is $h_i\ge b_*+(2\pi-kb_*)a_i/A$, and the second uses $h_i>b_*$. The base interiors are disjoint up to zero length, because adjacent interior points of two cells on the same boundary interval would have to occupy the same side. By the convex cell bound each $V_i$ has mean energy at least $Z$. Put $M_i=\int_{V_i}|v|^q$. Restriction to the cells, homogeneity and Jensen's inequality for $x^{2/q}$ with the weights $a_i/A$ give
\[
 \int_P|\nabla v|^2+\alpha\int_{\partial P}v^2
 \ge Z\sum_i a_i(M_i/a_i)^{2/q}
 \ge ZA^{1-2/q}\left(\int_P |v|^q\right)^{2/q}.
\]
On the regular polygon glue equal reflected copies of the reference minimizer on its central triangles. Their traces match, so this attains the bound.

For equality we use a positive minimizer. All $M_i$ are positive, so each cell must be a reference triangle, $k=n$, and there must be $n$ cells by area. No boundary interval can be omitted from the bases, since the minimizer is positive on the open sides. The perimeter is therefore the perimeter of the regular $n$-gon of area $A$. This reasoning also works for $q=2$, when Jensen has no strictness.

At fixed perimeter $L$ a simple polygon with at most $n$ sides has area at most $L^2/[4n\tan(\pi/n)]$ with equality only for a regular $n$-gon. We pass to the convex hull, which cannot increase the perimeter or decrease area, with strict area increase if the polygon is not convex. Among convex polygons of perimeter $L$ a maximal area is attained by compactness of ordered vertex tuples up to translation, permitting coincidences. We remove redundant vertices, so that $k'\le n$ vertices remain and all exterior angles are positive. At the maximum we vary one vertex, with a Lagrange multiplier for the perimeter. The area gradient is obtained by rotating the vector between the two neighboring vertices by a right angle and dividing by two, and the perimeter gradient is the incoming unit tangent minus the outgoing one. The two gradients are parallel, so the perimeter gradient is also orthogonal to the chord and the two adjacent lengths coincide. If their common length is $l$ and the exterior angle at the vertex is $\delta$, the multiplier has absolute value $(l/2)\cot(\delta/2)$. Hence all exterior angles coincide. The regular $k'$-gon area is strictly increasing with $k'$ at fixed $L$ since $\tan x/x$ increases for $0<x<\pi/2$. This proves rigidity and completes the reduction.

\subsection{Cell areas proportional to the opening}\label{ccy:path}
We compare the preceding summation with the angular argument for torsion in \cite[Theorem~3.1 and (7.4)]{CCY}. Take $1\le q<2$.
Fix $c=A/(2\pi)>0$. Let $I_\theta$ be the isosceles triangle of apex angle
$0<\theta<\pi$, area $S_\theta=c\theta$, base $\Gamma_\theta$ and altitude
$h_\theta=(c\theta\cot(\theta/2))^{1/2}$. Angular variables are in radians unless marked.
Put $r=q/(2-q)$, fix $\beta>0$ and define
\[
 Q_\beta(v)=\int_{I_\theta}|\nabla v|^2+\beta\int_{\Gamma_\theta}v^2,\qquad
 \Lambda(\theta)=\inf_{0\ne v\in H^1(I_\theta)}
 \frac{Q_\beta(v)}{(\int_{I_\theta}|v|^q)^{2/q}}.
\]
Put $F_{q,\beta}(\theta)=\Lambda(\theta)^{-r}$.
For decoupled cells with positive quotients $\Lambda_j$, minimizing over their $q$-masses gives
\[
 \min_{m_j\ge0,\ \sum_jm_j=1}\sum_j\Lambda_j m_j^{2/q}
 =\Big(\sum_j \Lambda_j^{-r}\Big)^{-1/r}.
\]
Indeed the minimizing masses are proportional to $\Lambda_j^{-r}$. Cutting relaxes the matching conditions, so the sum of inverse powers gives an upper bound on the inverse power of the original quotient. For $q=1$ this recovers the sum of mixed torsional rigidities.

\begin{prop}\label{ccy:fail}
For every $4/3<q<2$ and every $\beta>0$, $F_{q,\beta}$ fails to be concave on $(0,\pi)$. More precisely, for $7/4\le q<2$ and $0<\beta h_{120^{\circ}}\le1/100$ one has
\[
 2F_{q,\beta}(95^{\circ})+F_{q,\beta}(170^{\circ})>3F_{q,\beta}(120^{\circ}).
\]
In this latter range there is no affine majorant touching the graph at $120^{\circ}$.
\end{prop}
\begin{proof}
Write $S=S_\theta$ and $h=h_\theta$. Then
\begin{equation}\label{ccy:bounds}
 S\left(\frac{h}{2\beta}\right)^r
 \ \le\ F_{q,\beta}(\theta)\
 \le\ S\left(\frac{h}{\beta}+\frac{h^2}{2}\right)^r .
\end{equation}
The constant test and $|\Gamma_\theta|=2S/h$ give the lower bound.
Place the base at $y=0$ and let $l(x)\le h$ denote the vertical slice length. For $0<y<l(x)$,
Cauchy--Schwarz applied to $v(x,0)+\int_0^y\partial_yv(x,t)\dd t$ gives
\[
 |v(x,y)|^2\le(\beta^{-1}+y)
 \left(\beta|v(x,0)|^2+\int_0^{l(x)}|\partial_yv(x,t)|^2\dd t\right).
\]
Integrating first in $y$ gives $\int v^2\le(h/\beta+h^2/2)Q_\beta(v)$.
The estimate extends by density. Now use $\|v\|_q^2\le S^{2/q-1}\|v\|_2^2$ and $r(2/q-1)=1$.
Now $r>2$ for $q>4/3$. Since $h_{\pi-t}\sim\sqrt{c\pi t/2}$ as $t\downarrow0$, \eqref{ccy:bounds} gives
$F_{q,\beta}(\pi-t)=O(t^{r/2})=o(t)$. A positive concave function tending to zero at $\pi$ lies above the chord from any fixed interior point to $(\pi,0)$, contradicting this decay.

To explain the choice of angles, first consider the limit as the Robin parameter tends to zero.
Normalize the minimizer by $\int_{I_\theta}|u|^q=S$. For each fixed angle,
$Q_\beta(u)\le\beta|\Gamma_\theta|$ as the constant test function shows. As $\beta\downarrow0$, the gradient tends to zero in $L^2$. Poincar\'e's inequality and the normalization give $u\to1$ in $H^1$ for a nonnegative minimizer. The trace theorem gives
$\int_{\Gamma_\theta}u^2\to|\Gamma_\theta|$. Squeezing $Q_\beta(u)/\beta$ between this trace integral and $|\Gamma_\theta|$ yields
\begin{equation}\label{ccy:limit}
 \beta^rF_{q,\beta}(\theta)\ \longrightarrow\
 S_\theta(h_\theta/2)^r=\frac{c^{1+r/2}}{2^r}\,g_r(\theta),
 \qquad g_r(\theta)=\theta[\theta\cot(\theta/2)]^{r/2}.
\end{equation}

For a direct proof for positive Robin parameters we can discard the positive term at $170^{\circ}$.
For the reference triangle use an improved lower bound on its quotient. Write $h_*=h_{120^{\circ}}$ and let $X$ be the position vector measured from its apex.
Then $X\cdot\nu=h_*$ on the base and zero on the legs, and $|X|\le 2h_*$.
The divergence theorem and completion of the square give
\[
 Q_\beta(v)=\int\left|\nabla v+\frac{\beta}{h_*}Xv\right|^2+
 \int\left(\frac{2\beta}{h_*}-\frac{\beta^2|X|^2}{h_*^2}\right)v^2
 \ \ge\ \frac{2\beta}{h_*}(1-2\beta h_*)\int v^2 .
\]
Hence if $0<\beta h_*\le1/100$, H\"older's inequality on the reference triangle
and the constant test function at $95^{\circ}$ give
\[
 \frac{2F_{q,\beta}(95^{\circ})}{3F_{q,\beta}(120^{\circ})}
 \ \ge\ \frac{19}{36}
 \left[(1-2\beta h_*)\frac{h_{95^{\circ}}}{h_*}\right]^r,\qquad
 \frac{h_{95^{\circ}}^2}{h_*^2}=\frac{19}{24}\sqrt3\cot(47.5^{\circ}).
\]
By convexity of $\cot$ on $(0,\pi/2)$, its tangent at $\pi/4$ gives
$\cot(47.5^{\circ})\ge1-\pi/36>115/126$. Thus the squared altitude ratio exceeds
$(19/24)(173/100)(115/126)>5/4$. For $r\ge7$ the lower bound for the quotient of inverse powers exceeds
$(19/36)(2401/2000)^{7/2}>1$. The final comparison is the integer inequality $19^2\,2401^7>36^2\,2000^7$. This proves the strict reversal. An affine majorant touching at the mean would imply the opposite bound by summing its three values.
\end{proof}

The comparison triangles need not glue back into a polygon. This reversal concerns the angular bound on their sum. In the method of this paper one fixes the mean energy $H=S^{2/q-1}\Lambda$ and uses a tangent \emph{below} the convex area function $a_Z(\theta)$ defined by $H=Z$. Jensen then acts on the mass densities $m_j/S_j$ through $x^{2/q}$. Neither step requires concavity in the angle of $F_{q,\beta}$ on $S=c\theta$.

\section{The optimal triangle at a fixed opening}\label{part:skew}

In this section the area and the opening $0<h<\pi$ are fixed, and we compare the triangles $T$ with this area and with opening $h$ opposite the designated base $\Gamma$. Let $\xi$ be the signed logarithm of the ratio of the two leg lengths.

\begin{theorem}\label{sk:main}
Let $\alpha>0$ and $1\le q\le2$. Only the triangle with equal legs minimizes the mean energy $H(T)$. The first derivative of $H$ in $\xi$ is strictly positive for every $\xi>0$, and the second derivative at $\xi=0$ is strictly positive.
\end{theorem}

\begin{prop}\label{src:skew}
Let $\Psi$ be as in Section~\ref{crit:sec}. Only the triangle with equal legs attains the least value of $\min E_\Psi(T,\cdot)$. Every triangle $T$ of opening $h$ satisfies $\mathcal A_\Psi(T)\ge a_\Psi(h)$, with equality only if its two free sides are equal.
\end{prop}

The second assertion of the proposition follows from the first at the area $a_\Psi(h)$. On every triangle of this area and opening with unequal legs the least energy is positive, so its critical area is larger by Lemma~\ref{crit:basic}.

We prove both results together. In both cases the minimizer solves $-\Delta u=\psi(u)$, where $\psi\in C^2(0,\bar v)$ is positive and
\begin{equation}\label{sk:class}
 \frac{\psi(v)}v\ \text{ is nonincreasing},\qquad
 v\psi''(v)-4\psi'(v)+8\psi(v)/v\ge0\qquad(0<v<\bar v).
\end{equation}
For the energy $E_\Psi$ this holds because $\psi$ is an admissible source. For the mean energy we have $\psi(v)=\lambda v^{q-1}$ and $\bar v=\infty$, and the second expression in \eqref{sk:class} is $(q^2-7q+14)\lambda v^{q-2}>0$.

We use the altitude of $T$ as unit length and place the apex at the origin, so that for some $b>|a|$
\[
 T=\{(x,y):0<x<1,\ ax<y<bx\},\quad \Gamma=\partial T\cap\{x=1\},\quad
 m=\frac{a+b}2>0,\quad l=\frac{b-a}2 .
\]
The two legs lie on rays from the origin, and we also refer to them as the two rays. Let $\beta$ be the scaled Robin parameter. The functions $\psi$ and $\Psi$ are multiplied by the square of the length unit, which does not affect \eqref{sk:class}. Let $u$ be the minimizer, normalized by $\av_Tu^q=1$ in the case of the mean energy, and put $f(y)=u(1,y)$. By Section~\ref{part:foundations} and Lemma~\ref{crit:basic} it takes values in a compact subset of $(0,\bar v)$ on $\overline T$. We write
\[
 v=-\log u,\quad P=\nabla v,\quad B=\frac{\psi(u)}u,\quad \chi=\frac{\psi(u)}u-\psi'(u),\quad
 S=\Delta v=B+|P|^2.
\]
Then $B>0$, $\chi\ge0$ and $\nabla B=\chi P$. On the open base $v_x=\beta$, and the normal derivative of $v$ vanishes on the two open legs. By Section~\ref{part:foundations}, $v$ is $C^1$ on the closed triangle and regular off the three vertices, and $P=0$ at the apex. At the vertices we use the continuous extension $B+|P|^2$ of $S$.

By \eqref{shape} below, the derivative of the least energy in $\xi$ is an integral over the base with a weight that is odd about the midpoint. Its sign follows from two properties of $f$, the order of its values at points symmetric about the midpoint and a lower bound for $f''$. If the foot of the altitude lies outside the open base, that is $a\ge0$, both components of the gradient have a sign, and these properties follow quickly (Section~\ref{sk:foot}). The case $a<0$ takes most of this section. At an obtuse opening the gradient may change direction along a leg. We first prove an inequality between the two second derivatives of $v$ on the base, which will allow two rotations to control the sign needed for a reflection.

\subsection{An inequality for the second derivatives on the base}

\begin{theorem}\label{tb:main}
Let $a<0<b$ and $b\ge |a|$, so that the foot of the altitude lies in the open base. The case $a=-b$, in which $m=0$, is included. Assume that $u$ is a positive solution of the mixed problem above with range in a compact subset of $(0,\bar v)$ and source satisfying \eqref{sk:class}. The function
\[
 T_0=2(\beta-v_x)-(1-x)S
\]
is strictly superharmonic inside $T$, vanishes on the base, and is strictly positive on the rest of the closed triangle. On the open base
\begin{equation}\label{src:tr}
 v_{xx}>v_{yy},\qquad 2v_{xx}>v_y^2+M,\qquad M(y)=\beta^2+\frac{\psi(f(y))}{f(y)} .
\end{equation}
\end{theorem}

\begin{proof}
On the base $T_0=0$ and $\partial_xT_0=-2v_{xx}+S=v_{yy}-v_{xx}$. Since $v_{xx}+v_{yy}=S=v_y^2+M$ there, the two inequalities in \eqref{src:tr} are equivalent, and the first one follows from the positivity of $T_0$ and the boundary point lemma. We exclude a minimum of $T_0$ over $\overline T$ in the interior, on the open legs and at the apex.

\paragraph{Superharmonicity.}
Let $D=D^2v$. Since $\Delta v_x=S_x$, we have $\Delta T_0=-(1-x)\Delta S$. From $\nabla B=\chi P$ and $\nabla\chi=(\chi+u\psi''(u))P$ we get
\[
 \Delta B=\chi S+(\chi+u\psi''(u))|P|^2,\qquad
 \Delta|P|^2=2|D|^2+2P\cdot\nabla S=2|D|^2+2\chi|P|^2+4P^\top DP ,
\]
where $|\cdot|$ on matrices denotes the Frobenius norm. Adding these identities we find
\[
 \Delta S=\chi B+\big(u\psi''(u)-4\psi'(u)+4\psi(u)/u\big)|P|^2+2|D+PP^\top|^2-2|P|^4 .
\]
A symmetric $2\times2$ matrix $N$ satisfies $2|N|^2\ge(\tr N)^2$. Hence $2|D+PP^\top|^2\ge(S+|P|^2)^2=(B+2|P|^2)^2$, and \eqref{sk:class} gives
\[
 \Delta S\ge B^2+\chi B+\big(u\psi''(u)-4\psi'(u)+8\psi(u)/u\big)|P|^2+2|P|^4>0 .
\]
Thus no minimum is possible in the interior.

\paragraph{A minimum on a leg.}
At an open leg we use its tangent $\tau$ pointing away from the apex and its outward normal $\nu$. Put
\[
 c=\tau_x>0,\qquad K=v_\tau,\qquad A=v_{\tau\tau},
 \qquad N=v_{\nu\nu},\qquad d=1-x>0.
\]
We have $\nu_x<0$, $P=K\tau$, $v_{\tau\nu}=0$, $S=A+N=B+K^2$ and
\[
 S_\nu=0,\qquad S_\tau=K(\chi+2A).
\]
Since $\partial_\nu v_x=N\nu_x$ and $\partial_\tau v_x=cA$, it follows that
\begin{equation}\label{tb:leg}
 \partial_\nu T_0=\nu_x(A-N),\qquad
 \partial_\tau T_0=c(N-A)-dK(\chi+2A).
\end{equation}
Suppose a global minimum occurs at this point. The boundary point lemma and stationarity on the leg give $\partial_\nu T_0<0$ and $\partial_\tau T_0=0$. By \eqref{tb:leg}, $A>N$, so $2A>S>0$ and $K<0$. Moreover,
\[
 d|K|=c\,\frac{2A-S}{\chi+2A}<c .
\]
Consequently, at this point,
\[
 T_0=2\beta-dB+|K|(2c-d|K|)>2\beta-dB .
\]
We return along the leg to the last zero of $K$ before this point, allowing the apex since the gradient there vanishes. Over the intervening open interval $K<0$, so $B$ is nonincreasing along $\tau$, and $d$ strictly decreases. At the earlier zero $T_0$ equals $2\beta-dB$ evaluated there, strictly smaller than the assumed minimum. This contradiction also covers the case in which the gradient changes direction along a leg.

\paragraph{The apex.}
Both base angles are acute whenever $a<0<b$. The argument below permits equal legs. It uses no strict ordering of the two slopes.
Let $c_0=u(0)$, $S_0=S(0)=\psi(c_0)/c_0>0$ and $\nu=\pi/h>1$. We use polar coordinates with the angle $\theta\in(0,h)$ measured from the lower leg, and let $\omega\in(0,\pi/2)$ be the angle between the lower leg and the $x$ axis. By Section~\ref{art:regularity}, $u-c_0=O(r^{1+\eta})$ for some $\eta>0$. The function $w=u-c_0+\psi(c_0)r^2/4$ satisfies $-\Delta w=\psi(u)-\psi(c_0)=O(r^{1+\eta})$ with the Neumann condition on the legs. Choose $0<\eta'<\eta$ so that no $k\nu$ lies in $(3,3+\eta']$. We claim that
\[
 \nabla w=\sum_{k\ge1,\ k\nu\le3}a_k\nabla\big(r^{k\nu}\cos(k\nu\theta)\big)+O(r^{2+\eta'}).
\]
Indeed, set $t=\log(R/r)$ for a fixed small $R$. The cosine coefficients of $w$ solve
\[
 -w_k''+(k\nu)^2w_k=F_k,\qquad
 |F_k(t)|\le C e^{-(3+\eta)t},
\]
where $F_k$ are the coefficients of $r^2(\psi(u)-\psi(c_0))$. The bound is uniform in $k$. The mean tends to zero, so integrating twice from infinity gives $w_0=O(e^{-(3+\eta)t})$. For $\lambda=k\nu>0$ the solution tending to zero is
\[
 w_k(0)e^{-\lambda t}+
 \frac1{2\lambda}\int_0^\infty
 \big(e^{-\lambda|t-s|}-e^{-\lambda(t+s)}\big)F_k(s)\,\dd s .
\]
For $\lambda\le3$, splitting at $s=t$ gives a multiple of $e^{-\lambda t}$ with an error $O(e^{-(3+\eta)t})$. For $\lambda>3$ the integral term is bounded by
$Ce^{-(3+\eta')t}/(\lambda^2-(3+\eta')^2)$, by integration against $e^{-(3+\eta')s}$. These bounds are summable, as are the boundary terms for $t\ge1$, whose sum over $\lambda>3$ is $O(e^{-(3+\eta')t})$. After removing the displayed harmonic terms the remainder is therefore $O(r^{3+\eta'})$. The annular estimates of Section~\ref{art:regularity}, with even reflection at the legs, give the asserted gradient bound.

For $\rho=k\nu$,
\[
 \partial_x\big(r^\rho\cos(\rho\theta)\big)=\rho r^{\rho-1}\cos\big((\rho-1)\theta+\omega\big),
\]
and this cosine takes both signs on $(0,h)$. Indeed, it is positive at $\theta=0$. At $\theta=h$ its argument is $k\pi-\omega_+$ with $\omega_+=h-\omega\in(0,\pi/2)$. For $k=1$ its value there is negative, and for $k\ge2$ the argument passes through $\pi$. From $v_x=-u_x/u$ and $u_x=-\psi(c_0)x/2+w_x$ we get
\[
 T_0-T_0(0)=\frac2{c_0}\,w_x-(1-x)(S-S_0)+\text{terms of higher order},
\]
because the contributions $-S_0x$ and $S_0x$ of $-2v_x$ and of $-(1-x)S_0$ cancel. Let $\rho=k\nu\le3$ be the smallest exponent with $a_k\ne0$, if there is one. If $\rho<3$, the first term has order $r^{\rho-1}$ and dominates, because $S-S_0=O(r^\rho+r^2+r^{2\rho-2})$, and it is negative in some direction. If $\rho=3$ or there is no such exponent, then $B-S_0=\chi_0S_0r^2/4+o(r^2)$ with $\chi_0=\chi(0)$ and $|P|^2=S_0^2r^2/4+o(r^2)$, so
\[
 T_0-T_0(0)=\frac{6a_k}{c_0}\,r^2\cos(2\theta+\omega)-\frac14(\chi_0+S_0)S_0r^2+o(r^2),
\]
with $a_k=0$ in the second case. This is also negative in some direction.
Hence the minimum of $T_0$ over $\overline T$ is attained only on the closed base, where $T_0=0$.
\end{proof}

\subsubsection{A bound for the vertical derivative}\label{tb:reflection}

The theorem implies $v_x<\beta$ for $x<1$. There is also a bound for the other derivative on the whole triangle,
\begin{equation}\label{tb:ordinate}
   a\beta\le v_y\le b\beta.
\end{equation}
To see this, put $\mathcal L=-\Delta+2P\cdot\nabla+\chi$. The derivative $v_y$ satisfies $\mathcal L v_y=0$, with zero normal derivative on the open base. A positive maximum exceeding $b\beta$ could occur only on the lower leg, since $v_y=bv_x$ on the upper leg, the vertex data are fixed, and $v_y$ is nonconstant. At such a maximum on the lower leg $A=0$ since $v_y=\tau_y K$ there. But then $\partial_\nu v_y=\nu_y N=\nu_y S<0$, contrary to the boundary point lemma. The opposite bound follows by reflecting the coordinates.

\subsection{Reflection and the line through the longer leg}\label{mc:ref}

In this and the next two subsections we return to unequal legs, suppose $a<0$ and put $j=-a$, so that $b>j>0$. Let
\[
 p=v_x,\qquad z=v_y,\qquad
 E=bp-z,\qquad R=yp-xz.
\]
Here $x=1$ is the base, $y=bx$ is called the upper leg, and $y=-jx$ the lower leg. Thus $E$ is the derivative of $v$ in the direction $(b,-1)$ normal to the upper leg, and $-R$ is its derivative along rotations about the apex. Our goal is
\begin{equation}\label{mc:cap}
  f(m-s)>f(m+s)\qquad(0<s<l).
\end{equation}
Differentiation of $\Delta v=B+|\nabla v|^2$ shows that $p,z,E,R$ solve $\mathcal L w=0$, with $\mathcal L$ as in Section~\ref{tb:reflection}. Rotations commute with the ordinary Laplacian, and their linear part contributes zero when paired with two copies of the gradient.

\subsubsection{Two reflection tests}\label{mc:two}
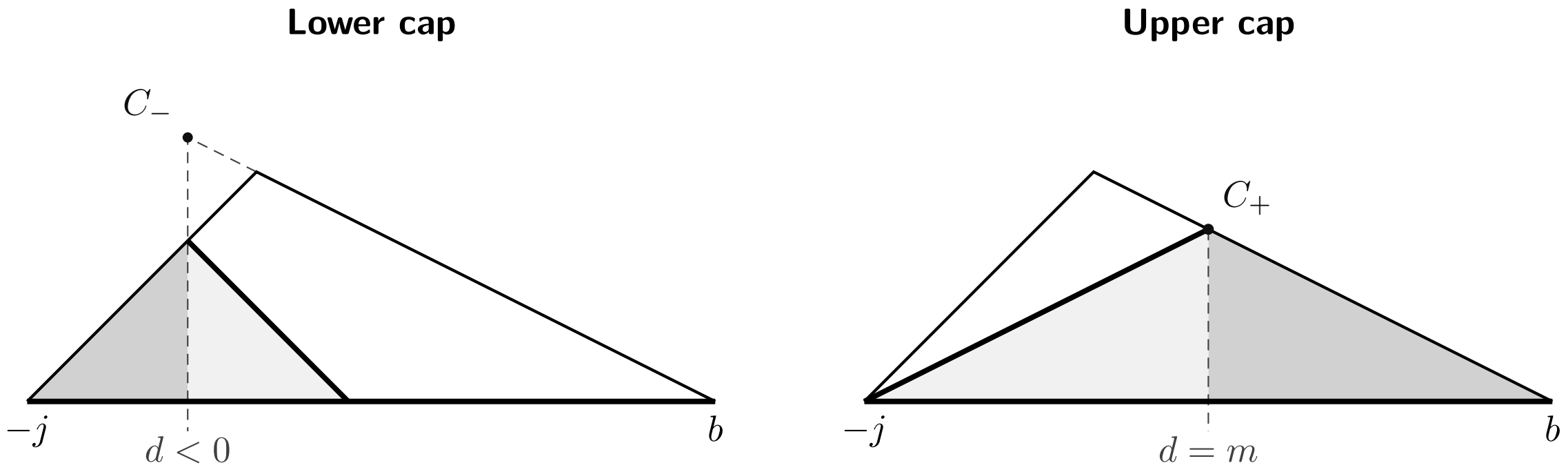
\begin{figure}[htbp]
\centering
\begin{tikzpicture}[x={(0,-2.2cm)},y={(2.2cm,0)},font=\small,
  side/.style={draw=navy,line width=.8pt},
  base/.style={draw=navy,line width=1.5pt},
  cut/.style={draw=grayblue,densely dashed},
  reflected/.style={draw=black,line width=1.45pt}]
\foreach \Y/\L in {0/{Lower cap},3.65/{Upper cap}}{
\begin{scope}[shift={(0,\Y)}]
\node[text=navy,font=\small\sffamily\bfseries] at (-.64,.5) {\L};
\ifdim \Y pt=0pt
  \fill[sea!19] (.3,-.3)--(1,-1)--(1,-.3)--cycle;
  \fill[sea!6] (.3,-.3)--(1,.4)--(1,-.3)--cycle;
  \draw[cut] (0,0)--(-.15,-.3)--(1.13,-.3);
  \draw[reflected] (.3,-.3)--(1,.4);
  \fill[sea] (-.15,-.3) circle (1.4pt) node[above left] {$C_-$};
  \node[below,grayblue] at (1.09,-.3) {$d<0$};
\else
  \fill[sea!19] (.25,.5)--(1,2)--(1,.5)--cycle;
  \fill[sea!6] (.25,.5)--(1,-1)--(1,.5)--cycle;
  \draw[cut] (.25,.5)--(1.13,.5);
  \draw[reflected] (.25,.5)--(1,-1);
  \node[above right,sea] at (.25,.5) {$C_+$};
  \node[below,grayblue] at (1.09,.5) {$d=m$};
\fi
\draw[side] (1,-1)--(0,0)--(1,2);
\draw[base] (1,-1)--(1,2);
\node[below] at (1,-1){$-j$};
\node[below] at (1,2){$b$};
\ifdim \Y pt>0pt \fill[sea] (.25,.5) circle (1.5pt);\fi
\end{scope}}\end{tikzpicture}
\caption{The base is horizontal, with $x$ increasing downwards. The dark region reflects across $y=d$ into the lighter region. The heavy interior segment is the image of the free leg. The centers $C_-$ and $C_+$ have coordinates $(d/b,d)$ for the respective cuts.}\label{art:fig-cap}
\end{figure}

The comparison has two orientations (Figure~\ref{art:fig-cap}). The upper cap $T\cap\{y>d\}$, $m\le d<b$, reflects into $T$ in the line $y=d$, since its image lies above $y=2d-bx\ge-jx$. The lower cap $T\cap\{y<d\}$, $-j<d\le0$, also reflects into $T$, since $2d+jx<bx$ for $x>0$. Sufficient conditions for the reflected function $U(x,y)=u(x,2d-y)$ to be strictly larger than $u$ on the cap are
\begin{align}
 bp+z&>0\quad\text{at } (x,2d-bx),\qquad d/b<x<1
                                      &&\text{(upper)},\label{mc:up}\\
 jp-z&>0\quad\text{at } (x,2d+jx),\qquad -d/j<x<1
                                      &&\text{(lower)}.\label{mc:down}
\end{align}
These inequalities give $\partial_\nu U>0$ on the open leg of the cap, whereas $U$ has unchanged Robin data on the base and equals $u$ at the cut. Let $w=(u-U)_+$, extended by zero off the cap. Where $u>U$ we have $\psi(U)\ge\psi(u)U/u$ by \eqref{sk:class}, so subtraction of the two equations gives
\[
 \int_T|\nabla w|^2+\beta\int_\Gamma w^2\le\int_T\big(\psi(u)-\psi(U)\big)w\le\int_T\frac{\psi(u)}uw^2 .
\]
The difference of the first and the last expression is $\int_Tu^2|\nabla(w/u)|^2$, as in \eqref{gst}. Since $w$ vanishes off the cap, $w=0$. The difference $U-u$ is then nonnegative and nontrivial, and $-\Delta(U-u)+K_0(U-u)\ge0$ with a constant $K_0\ge0$, because $\psi$ is Lipschitz on the range of $u$. It is strictly positive in the cap and on its open base by the strong minimum principle and the boundary point lemma.

At the horizontal cut the outward derivative of $U-u$ is strictly negative. This also holds at the junction with the base, since $e^{\beta x}(U-u)$ has zero normal derivative on the base and can be extended evenly through the base. The extension is a nonnegative supersolution of a linear equation with bounded coefficients, as seen by applying $-\Delta+2\beta\partial_x+K_0$ before reflection. The boundary point lemma on the extended cut gives the assertion. Thus \eqref{mc:up} implies $z(x,d)>0$ for $d/b<x\le1$, and \eqref{mc:down} implies $z(x,d)<0$ for $-d/j<x\le1$.

\subsubsection{The case of a nonobtuse apex}\label{mc:start}

If $jb\le1$ then
\begin{equation}\label{mc:acute}
   p>0,\qquad jp+z\ge0,\qquad E\ge0
      \qquad\text{in }T .
\end{equation}
To prove this, let $P=\nabla v$ and take the orthonormal axes along $(1,-j),(j,1)$ in that order. The unit tangent vectors of both legs from the origin have nonnegative coordinates in this frame, since $jb\le1$. At the base the components of $P$ are nonnegative by \eqref{tb:ordinate}. On a leg $P$ is tangent and $\partial_\nu P$ is normal, so the vector obtained by taking the two componentwise negative parts remains tangent. We test
\[
 -\operatorname{div}(u^2\nabla P)+\chi u^2 P=0
\]
component by component with those parts. The sum of the boundary contributions is zero, so their gradients vanish, and since they are zero on the base they vanish identically. This integration is justified by $P\in H^1\cap L^\infty$ and logarithmic cutoffs at the corners. We obtain $jp+z\ge0$. Use the axes along $(1,b),(b,-1)$ in the same way to get $E\ge0$. Adding yields $p\ge0$ and hence $p>0$ inside by the strong minimum principle. For strict positivity on each open leg we use the component in its tangent direction. This component is nonnegative by the argument just given, applied to the corresponding pair of axes, is positive inside, and has zero normal derivative on that leg, so the boundary point lemma excludes its vanishing there.

Consequently, \eqref{mc:up} holds for $d=m$ by $bp+z=(b-j)p+(jp+z)$, proving \eqref{mc:cap}. We will use the same direction estimates at a right apex to begin a continuation into the obtuse range.

\subsubsection{Rotations about a point on the extension of the upper leg}\label{mc:back}

The sign required in \eqref{mc:up} or \eqref{mc:down} is obtained from the derivative of $v$ along rotations about a point on the line of the upper leg. This derivative solves $\mathcal Lw=0$ and vanishes on the upper leg. We move the center along this line and exclude a first contact on the base by Theorem~\ref{tb:main}.

The following holds at all openings. Assume that $p>0$ along the open lower leg and that
\begin{equation}\label{mc:E}
 E>0\quad\text{in }T\text{ and on the open base}.
\end{equation}
On the lower leg $E=(b+j)p>0$ and on the upper leg $E=0$. Suppose $-j<d\le0$ and $p\ge0$, $z\le0$ on $y=d$. We claim that
\begin{equation}\label{mc:Fk}
 F_k=R+kE=(y+kb)p-(x+k)z>0
 \quad\text{in } T\cap\{y>d\},\qquad k=-d/b.
\end{equation}
The cut assumptions here include the case $d=0$, in which we only need $z\le0$ there, since $F_0=-xz$ on the cut.

To prove this, we first increase the parameter from $k$ to $c\ge k$. The function $F_c$ solves $\mathcal L F_c=0$, vanishes on the upper leg, is nonnegative on the lower leg, and is nonnegative on $y=d$ by $F_c=F_k+(c-k)E$. On the base,
\[
 F_c(1,y)=(y+cb)\beta-(1+c)z(1,y).
\]
By \eqref{tb:ordinate} and the boundary point lemma $z(1,y)<b\beta$ for $-j<y<b$. At $(1,b)$ the Hessian of $v$ is a multiple of the identity. Indeed, the corner is acute, so the Hessian extends continuously by Section~\ref{part:foundations}, and two nonorthogonal edge normals are eigenvectors. Thus $z_y(1,b)=S(1,b)/2>0$. The ratio
\[
   \frac{z(1,y)-\beta y}{b\beta-z(1,y)}
\]
extends continuously to $b$. Hence $F_c\ge0$ on the base segment $d\le y\le b$ for sufficiently large $c$. We take the least such $c\ge k$.

If $c>k$, the maximum of the ratio equals $c$ and it cannot be attained at $d$, where $F_c>0$. At any contact $d<y<b$, the minimum principle gives $F_c\ge0$ in the truncated triangle, with strict inequality inside. At that contact,
\[
 z=(y+cb)\beta/(1+c),\qquad z_y=\beta/(1+c),\qquad
 (F_c)_x=(y+cb)(v_{xx}-v_{yy})>0,
\]
using $z_x=0$, which contradicts the boundary point lemma. If the ratio equals $c$ at $b$, then $z_y(1,b)=\beta/(1+c)$. Near $b$ on the base, $S_y=z(\chi+2z_y)>0$. Hence
\[
 z_y(1,y)<S(1,y)/2<S(1,b)/2=\beta/(1+c)
 \qquad (y<b\text{ close to }b).
\]
Then $F_c(1,y)<F_c(1,b)=0$ there, again a contradiction. Thus $c=k$. The minimum principle proves \eqref{mc:Fk}, with strictness since $F_k$ is nontrivial. Indeed, it is positive on an open lower leg segment when $d<0$. For $d=0$, identity on the upper half would give both $F_0=0$ and $(F_0)_x=y(v_{xx}-v_{yy})>0$ on $0<y<b$ at the base.

\subsection{Continuation through a right angle}\label{mc:path}

Write $\omega_-=\arctan j$ and $\omega_+=\arctan b$. We prove
\begin{equation}\label{mc:zero}
 z(x,0)<0 \qquad(0<x\le1)
\end{equation}
whenever $0<\omega_-<\omega_+<\pi/2$ and $\pi/2\le h=\omega_-+\omega_+<\pi$.

\subsubsection{Starting the continuation}
First let $h=\pi/2$. By \eqref{mc:acute} and the base inequality, $p>0$ away from the apex and \eqref{mc:E} holds, since $E$ is nonnegative and nontrivial, and $E>0$ on the open base by \eqref{tb:ordinate} and $z_x=0$. We move $d$ from $-j$ up to $0$. Near $-j$, $z<0$ on the whole horizontal cut by $z(1,-j)=-j\beta$ and continuity. Whenever $-j<d<0$ and $z\le0$ throughout the cut, \eqref{mc:Fk} gives, on $y=2d+jx$ with $-d/j<x<1$,
\[
 (x+k)(jp-z)=F_k+k(b+j)p>0,\qquad k=-d/b .
\]
Hence \eqref{mc:down} holds, and $z<0$ on the cut including the base endpoint by Section~\ref{mc:two}. The endpoint on the lower leg has $z=-jp<0$ as well. By compactness of each closed cut this is an open and closed continuation on $-j<d<0$. At $d=0$ we get $z\le0$ by continuity and the same argument with $k=0$ gives \eqref{mc:zero}.

\subsubsection{From a weak to a strict inequality}
At any opening on the path we assume that $z(x,0)\le0$ for $0<x\le1$. Then $z<0$ throughout the lower part $y<0$, including the open lower leg. On the base $z_x=0$. On the open lower leg a nonnegative maximum would imply $A=0$ and $\partial_\nu z=\nu_y S<0$ as in the proof of \eqref{tb:ordinate}. Since the apex value is zero and the lower corner value strictly negative, the maximum principle and the boundary point lemma give the assertion, so $p>0$ on the open lower leg. Now $E$ is positive there, zero on the upper leg and positive on the open base, so \eqref{mc:E} holds. We apply \eqref{mc:Fk} with $d=k=0$ to obtain
\begin{equation}\label{mc:R}
 R=yp-xz>0\quad\text{in } T\cap\{y>0\}.
\end{equation}
On $y=jx$ this is $x(jp-z)>0$. By \eqref{mc:down} we obtain \eqref{mc:zero} including $x=1$.

\subsubsection{The leading term at the apex}\label{mc:apex}
The preceding strictness extends the sign on every cut bounded away from the apex. For the remaining point, we use
\[
 G=uR=xu_y-yu_x,\qquad
 -\Delta G=\psi'(u)G.
\]
This equation follows from rotational invariance, and $\psi'(u)$ is bounded. The function $G$ has zero Dirichlet data on both rays and vanishes at the apex. We use polar coordinates $(r,\theta)$ with $\theta$ measured counterclockwise from the lower ray, and put $\nu=\pi/h\in(1,2]$.

\begin{lemma}\label{mc:first}
Fix any one shape on the path. Locally uniformly for nearby shapes in the same range there are an exponent $\mu>\pi/\omega_+$ and a continuous real coefficient $a_1$ such that
\[
 G(r,\theta)=a_1 r^\nu\sin(\nu\theta)+O(r^\mu).
\]
At every shape satisfying the weak inequality of Section~\ref{mc:path}, $a_1>0$.
\end{lemma}

\begin{proof}
The minimizers are unique and bounded in $H^1$ locally uniformly in the two angles, so after affine pullback they depend continuously on the angles in $H^1$. In the case of the mean energy the same is true for $\lambda$. The sector estimates of Section~\ref{part:foundations} give a uniform $C^{1,\eta}$ bound for some $\eta>0$ and convergence in $C^1$, since the angles stay in a compact subinterval of $(0,\pi)$. In particular, near the given shape the minimizers take values in a fixed compact subset of $(0,\bar v)$. In the gradient recurrence one may then use any fixed $1+\eta$ below both the local minimum of the corner frequencies and $2-2/p_0$ for a sufficiently large finite $p_0$. Thus $G$ and $\psi'(u)$ are uniformly bounded.

Since $\omega_+>h/2$ and $\nu\le2$, one can choose constants $\mu,\kappa$ at the chosen shape so that
\[
 \nu<\pi/\omega_+<\mu<2\nu,\qquad
 0<\kappa<\nu,\qquad \kappa+2>\mu.
\]
We shrink the neighborhood so that all these inequalities hold with positive uniform gaps. We have $|G|\le C r^\kappa$. To see this, choose $\kappa'$ strictly between $\kappa$ and the local minimum of $\nu$. The function
\[
   r^\kappa\cos\big(\kappa'(\theta-h/2)\big)
\]
is positive off the vertex, bounded below by a positive constant times $r^\kappa$, and is a supersolution of $-\Delta-\psi'(u)$ on a sufficiently small sector of radius $r_0$. We compare with both signs of $G$ using the circular arc values, with zero data for $G$ on the radial edges. The comparison principle holds by the angular Dirichlet inequality $\int|\nabla w|^2\ge \nu^2 r_0^{-2}\int w^2$ for zero side values. Both functions belong to $H^1$ there, and one vertex is removable in the test by a logarithmic cutoff.

Write $t=\log(r_0/r)$. The sine coefficients $g_i$ of $G$ in the basis $\sin(i\nu\theta)$ solve
\[
 -g_i''+(i\nu)^2g_i=F_i,\qquad
 |F_i(t)|\le C e^{-(\kappa+2)t},
\]
where $F_i$ are the sine coefficients of $r^2\psi'(u)G$. The decaying solution is the sum of $g_i(0)e^{-i\nu t}$ and the integral of $F_i(s)$ against
\[
 \frac{e^{-i\nu|t-s|}-e^{-i\nu(t+s)}}{2i\nu}
 \qquad(0<s<\infty).
\]
Here $i$ is a positive integer. For $i=1$ the result is a continuous coefficient times $e^{-\nu t}$ plus $O(e^{-\mu t})$. Indeed, the coefficient is
\[
 g_1(0)+\int_0^\infty\frac{\sinh(\nu s)}{\nu}F_1(s)\dd s ,
\]
and the two tails from $s>t$ are $O(e^{-(\kappa+2)t})$. Continuity follows by dominated convergence. For $i\ge2$ the integral term has absolute value at most $C e^{-\mu t}/((i\nu)^2-\mu^2)$ by using $e^{-\mu s}$ in the bound on $F_i$. For $t\ge1$ the terms from $g_i(0)$ sum in absolute value to $O(e^{-2\nu t})$, which proves the expansion, uniformly in $\theta$.

Under the weak inequality of Section~\ref{mc:path}, \eqref{mc:R} gives $G>0$ in the upper sector of width $\omega_+$, so $a_1\ge0$. We choose an angular subinterval of that sector, with both ends strictly inside and width $\omega'$ such that $\pi/\omega'<\mu$. Let $\pi/\omega'<\rho<\mu$. The function
\[
 r^\rho\sin\big(\pi(\theta-\theta_0)/\omega'\big)
\]
on that subsector starting at $\theta_0$ is a subsolution of $-\Delta-\psi'(u)$ near the apex, since $(\pi/\omega')^2-\rho^2-r^2\psi'(u)<0$ there. As $G$ is positive on a fixed closed outer arc, comparison with a positive multiple of this function excludes $G=O(r^\mu)$. Hence $a_1>0$.
\end{proof}

\subsubsection{Completion of the continuation}
We take any straight path in the pair of angles $(\omega_-,\omega_+)$ from $(\pi/6,\pi/3)$ to the target pair with $\pi/2\le h<\pi$ and $\omega_-<\omega_+$. We keep the Robin parameter $\beta$, measured with the altitude as unit, fixed, and also $q$ or, in the case of $E_\Psi$, the function $\psi$ in these units. The set of parameters on which $z(x,0)\le0$ for all $0<x\le1$ is closed by continuity and nonempty by the starting argument. It is open by strictness on compact subintervals of $0<x\le1$ and Lemma~\ref{mc:first} near zero. Indeed, $G(x,\omega_-)=-xu(x,0)z(x,0)$ in the polar convention and $\sin(\nu\omega_-)>0$. This proves \eqref{mc:zero} and \eqref{mc:E} throughout. We retain also $p>0$ on the open lower leg.

\subsection{Rotations about a point of the upper leg}\label{mc:forward}

Let $h\ge\pi/2$, $m\le d<b$, and suppose
\begin{equation}\label{mc:d}
 z(x,d)\ge0\qquad (d/b\le x\le1).
\end{equation}
For a center $(c,bc)$ on the upper leg we consider
\[
 D_c=-R+c E=(bc-y)p+(x-c)z,\qquad d/b\le c\le1 .
\]
On $T\cap\{y<d\}$ the function solves $\mathcal L D_c=0$, vanishes on the upper leg, is $(b+j)c p>0$ on the open lower leg and is nonnegative on the cut. For the latter assertion, we use
\[
 D_c(x,d)=(x-d/b)z+(c-d/b)E\ge0
\]
by \eqref{mc:d} and \eqref{mc:E}.

We start at $c=1$, when $D_1(1,y)=(b-y)\beta>0$ for $-j\le y\le d$. Decrease to the least $c\ge d/b$ such that $D_c\ge0$ there. If $c>d/b$, necessarily $c<1$ and there is a contact $-j<y<d$, since both endpoints are strictly positive. At that contact
\[
 z=-\frac{(bc-y)\beta}{1-c},\qquad z_y=\frac{\beta}{1-c},\qquad
 (D_c)_x=(bc-y)(v_{xx}-v_{yy})>0 .
\]
The minimum principle and boundary point lemma give the opposite sign. This proves
\[
 D_{d/b}>0\quad\text{in }T\cap\{y<d\}.
\]
Along $y=2d-bx$, $d/b<x<1$, this function is $(x-d/b)(bp+z)$. These points are interior since $2d\ge b-j>0$. Hence \eqref{mc:up} and the strict inequality $z(x,d)>0$ follow for $d/b<x\le1$.

\paragraph{The endpoint on the upper leg.}
Let $C=(d/b,d)$, the center of this last rotation. We also have $z(C)>0$. Otherwise, $P(C)=0$ by tangency to the leg, and $D_{d/b}=O(|X-C|^2)$ since $C$ is an open side point. The angle at $C$ below the cut and inside $T$ is $\pi-\omega_+>\pi/2$. The function $uD_{d/b}$ is positive there and satisfies the same equation as $G$. We compare it on an angular subsector of width $\omega'\in(\pi/2,\pi-\omega_+)$ with the subsolution from the proof of Lemma~\ref{mc:first}, now with $\pi/\omega'<\rho<2$ and centered at $C$. This gives a lower bound of order $r^\rho$ on an interior ray, a contradiction.

For $d$ sufficiently close to $b$, \eqref{mc:d} holds by $z(1,b)=b\beta>0$. The strict inequalities at every point of the closed cut show that \eqref{mc:d} continues down to $m$ by openness and closedness in $[m,b)$. At $d=m$, the upper cap reflection gives \eqref{mc:cap}, which proves the base comparison at all openings.

\subsection{The derivative in the leg ratio}\label{mc:shape}

Let $\mathfrak m(\xi)$ be $|T|\,H(T)$ in the case of the mean energy and the least value of $E_\Psi(T,\cdot)$ otherwise. In the first case put $\Psi(v)=\frac{2\lambda}qv^q$. For the ratio $e^\xi>1$ of the longer to the shorter leg we have
\begin{equation}\label{sk:coord}
 a=\frac{e^\xi\cos h-1}{e^\xi\sin h},\qquad b=\frac{e^\xi-\cos h}{\sin h},\qquad m=\frac{\sinh\xi}{\sin h}.
\end{equation}
The function $\mathfrak m$ is $C^1$, and
\begin{equation}\label{shape}
 2l\,\mathfrak m'(\xi)=\int_a^b(y-m)\big(f'^2-\beta^2f^2-\Psi(f)\big)\dd y+\beta l\big[bf(b)^2+af(a)^2\big].
\end{equation}
To see this, we keep the current altitude as unit length and apply the linear map with rates $-1/2,1/2$ in the two leg directions, whose exponential has determinant one. For $X=c_a(1,a)+c_b(1,b)$ its velocity is $V(X)=\frac12\big(c_b(1,b)-c_a(1,a)\big)$. On the base $c_a=(b-y)/(2l)$ and $c_b=(y-a)/(2l)$, so the velocity there has normal component $(y-m)/(2l)$ and endpoint tangential components $-a/2,b/2$. We transplant the minimizer with this map, which preserves area and, in the case of the mean energy, also $\int_Tu^q$. The energy--momentum tensor of the volume terms is $(|\nabla u|^2-\Psi(u))I-2\nabla u\otimes\nabla u$. Its divergence is $-2(\Delta u+\psi(u))\nabla u=0$. We integrate by parts and use the side data. On the base $u_x=-\beta f$, and the normal component of this tensor paired with $V$ is
\[
 V_x\big(f'^2-\beta^2f^2-\Psi(f)\big)+2\beta V_yff' .
\]
The change of arclength on the base adds $\beta f^2\partial_yV_y$ to the integrand of the boundary energy. The two tangential contributions add up to $\beta\partial_y(V_y f^2)$. The legs do not contribute, and \eqref{shape} follows from the first variation.

\begin{lemma}\label{sk:compare}
Let $\beta>0$, $a<b$, $m=(a+b)/2>0$ and $l=(b-a)/2$. Let $\psi\ge0$ be a continuous function on an interval in $(0,\infty)$ such that $\psi(v)/v$ is nonincreasing, and let $\Psi'=2\psi$. Let $\varphi>0$ take values in this interval and be $C^1$ on $[a,b]$ and $C^2$ on $(a,b)$ with integrable second derivative. Suppose that $\varphi'(a)=-\beta a\varphi(a)$ and that $\varphi(m+s)\le\varphi(m-s)$ for $0\le s\le l$. Put $A(s)=\varphi(m-s)$ and
\begin{equation}\label{sk:Kdef}
 \mathcal K(s)=(sA'(s))'+\beta^2sA(s)+s\psi(A(s)).
\end{equation}
If $\mathcal K\ge0$ on $(0,l)$, then
\begin{equation}\label{sk:lower}
 \int_a^b(y-m)\big(\varphi'^2-\beta^2\varphi^2-\Psi(\varphi)\big)\dd y+\beta l\big[b\varphi(b)^2+a\varphi(a)^2\big]\ge2\beta lm\,\varphi(b)^2 .
\end{equation}
\end{lemma}
\begin{proof}
Put $C_1(s)=\varphi(m+s)$, and for a function $w$ on $[0,l]$ let
\[
 k(w)=\int_0^ls\big(w'^2-\beta^2w^2-\Psi(w)\big)\dd s-\beta al\,w(l)^2 .
\]
We split the integral in \eqref{sk:lower} at $y=m$ and use $b=-a+2m$. The left side is equal to $k(C_1)-k(A)+2\beta lm\,C_1(l)^2$. We write $C_1=A\varrho$ with $0<\varrho\le1$. Integration by parts gives
\[
 \int_0^lsC_1'^2\dd s=\int_0^lsA^2\varrho'^2\dd s+lA(l)A'(l)\varrho(l)^2-\int_0^lA(sA')'\varrho^2\dd s .
\]
Since $A'(l)=-\varphi'(a)=\beta aA(l)$, the second term on the right cancels the boundary term of $k(C_1)$. The same identity with $\varrho=1$ holds for $A$. Subtracting, we find
\[
 k(C_1)-k(A)=\int_0^lsA^2\varrho'^2+\int_0^l\big[A(sA')'+\beta^2sA^2\big](1-\varrho^2)+\int_0^ls\big(\Psi(A)-\Psi(C_1)\big).
\]
Because $\psi(v)/v$ is nonincreasing,
\[
 \Psi(A)-\Psi(C_1)=2\int_{C_1}^A\psi(v)\dd v\ge\frac{2\psi(A)}A\int_{C_1}^Av\,\dd v=A\psi(A)(1-\varrho^2).
\]
Hence $k(C_1)-k(A)\ge\int_0^lsA^2\varrho'^2+\int_0^lA\mathcal K(1-\varrho^2)\ge0$.
\end{proof}

On the open base $f'=-fv_y$, and the equation gives $f''=-\psi(f)-\beta^2f+fv_{xx}$. For $\varphi=f$ and $A(s)=f(m-s)$ the function \eqref{sk:Kdef} is therefore
\begin{equation}\label{sk:Kbase}
 \mathcal K(s)=A(s)\big(s\,v_{xx}+v_y\big)(1,m-s) .
\end{equation}
Hence it suffices to prove that
\begin{align}
 &f(m+s)\le f(m-s)&&(0<s<l),\label{src:half}\\
 &s\,v_{xx}+v_y\ge0\quad\text{at }(1,m-s)&&(0<s<l).\label{src:K}
\end{align}

\subsubsection{Foot of the altitude in the open base}\label{sk:pairing}
Let $a<0$. Then \eqref{src:half} is \eqref{mc:cap}. Put $g(s)=-v_y(1,m-s)=-A'(s)/A(s)$ and write $M(s)$ for the value of $M$ at $m-s$. By \eqref{src:tr},
\[
 s\,v_{xx}+v_y\ge\frac s2\Big(g^2+M-\frac{2g}s\Big)\quad\text{at }(1,m-s).
\]
The right side is nonnegative if $g(s)\le0$ or $s\sqrt{M(s)}\ge1$. Otherwise let $s_0$ be the last zero of $g$ before $s$, which exists because $g(0)=-v_y(1,m)<0$ by the upper reflection test in Section~\ref{mc:two} at $d=m$, verified in Sections~\ref{mc:start} and~\ref{mc:forward}. On $[s_0,s]$ the function $A$ is nonincreasing, so $M$ is nondecreasing by \eqref{sk:class}. By \eqref{src:tr} we have there $g'=v_{yy}=g^2+M-v_{xx}\le(g^2+M)/2$. We integrate this with the constant $M(s)$ and get
\[
 g(s)\le\sqrt{M(s)}\tan\left(\frac{s\sqrt{M(s)}}2\right)\le\frac{1-\sqrt{1-s^2M(s)}}s ,
\]
where the second inequality follows from $x\le\arcsin x$. The last number is the smaller root of $g^2-2g/s+M(s)$, so \eqref{src:K} holds.

\subsubsection{Foot of the altitude outside the open base}\label{sk:foot}
Let $a\ge0$ and $X=(x,y)$. We show that
\begin{equation}\label{sk:grad}
 -\beta Xu\le\nabla u\le0\quad\text{componentwise}.
\end{equation}
The proof uses only that $\psi$ is $C^1$ and $\psi(v)/v$ is nonincreasing. Let $\mathcal P=-\Delta-\psi'(u)$. Then $\mathcal P\nabla u=0$. On a leg the gradient is tangent and its normal derivative is normal. Taking positive parts componentwise preserves tangency because the ray has nonnegative coordinates. On the base $u_x=-\beta u$ and $u_y$ satisfies the Robin condition. We test with the vector of positive parts and sum the equations. As in \eqref{gst},
\[
 \int_T|\nabla w|^2+\beta\int_\Gamma w^2-\int_T\frac{\psi(u)}uw^2=\int_Tu^2|\nabla(w/u)|^2 ,
\]
and $\psi'(u)\le\psi(u)/u$, so the form of $\mathcal P$ is nonnegative, and it vanishes only on multiples of $u$. The first positive part vanishes on the base, so it is zero. Then the second vanishes on the upper leg, so it is zero as well. This proves $\nabla u\le0$. For $Z=\nabla u+\beta Xu$ one has
\[
 \mathcal PZ=\beta\big(\chi uX-2\nabla u\big)\ge0.
\]
The conditions on the legs are the same. On the base the first component of $Z$ is zero and the second satisfies the Robin condition. Testing with the negative parts gives $Z\ge0$. The test functions are justified by logarithmic cutoffs at the vertices, since $\nabla u$ is bounded and belongs to $H^1$ by Section~\ref{part:foundations}.

It follows that $f'\le0$, which gives \eqref{src:half}, and that $v_y\ge0$. Moreover, $v_x\le\beta x\le\beta$ in $T$, with $v_x=\beta$ on the base. Hence $v_{xx}\ge0$ on the open base, and \eqref{src:K} holds.

\subsubsection{Conclusion}
In both cases Lemma~\ref{sk:compare} and \eqref{shape} give
\begin{equation}\label{derivative}
 \mathfrak m'(\xi)\ge\beta m\,f(b)^2>0\qquad(\xi>0).
\end{equation}
Thus only the triangle with equal legs is a minimizer, which proves Proposition~\ref{src:skew} and the first two assertions of Theorem~\ref{sk:main}. By symmetry $\mathfrak m'(0)=0$. By \eqref{sk:coord}, $m/\xi\to1/\sin h$ as $\xi\to0$, and $\beta$ and $f(b)$ have positive limits. Hence \eqref{derivative} gives a strictly positive second derivative of $H$ at zero. \hfill$\square$

\section{Nonincreasing sources and exponents up to one}\label{src:sec}

In this section $\psi$ is an admissible source, see \eqref{src:cond}, and $F(v)=\int_0^v\psi$. We prove Theorem~\ref{src:main} and the part of Theorem~\ref{art:A} with $q\le1$. The subdivision of the polygon is that of Section~\ref{part:cells}. The area at fixed mean energy is replaced by the critical area of Section~\ref{crit:sec}, and triangles with a given opening are compared by Proposition~\ref{src:skew}. The convexity in the opening has a short proof here, because the energy per unit area is jointly convex in the function and in suitable parameters of the triangle.

\subsection{Convexity in the opening}\label{src:open}

\begin{prop}\label{src:angle}
The function $a_\Psi$ is strictly convex on $(0,\pi)$, $a_\Psi(0+)=0$, and $a_\Psi(h)/\tan(h/2)$ is nonincreasing. For $0<\gamma<\pi$ every supporting line of $a_\Psi$ at $\gamma$ has the form
\begin{equation}\label{crit:line}
 K(h)=p(h-b_*),\qquad p>0,\quad 0<b_*\le\gamma-\sin\gamma .
\end{equation}
\end{prop}

We describe an isosceles triangle by the squares of its altitude and of half its base. In these two variables the minimum energy per unit area is convex, because the normalized functional is jointly convex in the function and the two variables. The triangles with nonpositive least energy therefore form a convex set, and the critical ones lie on its boundary. At each of them a supporting line of this set gives a lower bound for all critical areas, and it remains to compute one second derivative.

\subsubsection{A convex set of triangles}\label{src:joint}
Until the last step of the proof we replace $\psi$ by a positive nonincreasing function $f\in C^1(\mathbb R)$ with bounded derivative and $\Psi$ by $-c+2\int_0^vf$, where we assume that this function is positive at some point. The proof of Lemma~\ref{crit:basic} does not use \eqref{src:cond}, so the lemma holds here with $\bar v=\infty$.

Let $T=\{0<y<x<1\}$. The map $(x,y)\mapsto(\ell x,wy)$ sends $T$ to one half of the isosceles triangle with altitude $\ell$ and base $2w$. In terms of $m=\ell^2$ and $n=w^2$ the energy of this half, divided by $\ell w$, is
\begin{equation}\label{src:F}
 \mathcal F(v;m,n)=\int_T\Big(\frac{v_x^2}m+\frac{v_y^2}n\Big)+\frac{\alpha}{\sqrt m}\int_0^1v(1,y)^2\dd y-\int_T\Psi(v) .
\end{equation}
By symmetry its minimum $e(m,n)$ over $v\in H^1(T)$ has the same sign as the least energy of the isosceles triangle.

\begin{lemma}\label{src:convexset}
The function $\mathcal F$ is convex on $H^1(T)\times(0,\infty)^2$, so $e$ is convex on $(0,\infty)^2$. Let $e(m_0,n_0)=0$ with minimizer $u$, and put $s_0=n_0/m_0$, $b_0=\alpha\sqrt{m_0}$,
\[
 X=\int_Tu_x^2,\quad Y=\frac1{s_0}\int_Tu_y^2,\quad B=\int_0^1u(1,y)^2\dd y,\quad
 D=X+Y+\frac{b_0B}2,\quad r=\frac YD .
\]
If $e(m,n)=0$ and $s=n/m$, then
\begin{equation}\label{src:support}
 \frac m{m_0}\ge\frac1{1-r+rs/s_0} .
\end{equation}
\end{lemma}
\begin{proof}
For $m>0$ the functions $a^2/m$ and $a^2/\sqrt m$ are jointly convex in $(a,m)$. For the second one the determinant of the Hessian is $\frac12a^2m^{-3}$. Since $-\Psi$ is convex, $\mathcal F$ is convex, and so is its minimum over $v$.

The derivative of $\mathcal F$ in $v$ vanishes at $(u;m_0,n_0)$, and its derivatives in $m$ and $n$ are $-(X+b_0B/2)/m_0^2$ and $-Y/(s_0m_0^2)$. By convexity, $\mathcal F(v;m,n)$ is at least
\[
 -\frac{D}{m_0^2}\Big[(1-r)(m-m_0)+\frac r{s_0}(n-n_0)\Big]
\]
for all $v$. If $e(m,n)=0$, the bracket is nonnegative, that is, $m(1-r+rs/s_0)\ge m_0$.
\end{proof}

For an isosceles triangle of opening $h$ we have $s=\tan^2(h/2)$, and its area is $m\sqrt s$. Lemma~\ref{src:convexset} therefore bounds $a_\Psi$ from below by an explicit function. With $t=\tan(h/2)$, $t_0=\tan(h_0/2)$ and $r$ taken at $h_0$,
\begin{equation}\label{src:lowerg}
 a_\Psi(h)\ge\frac{a_\Psi(h_0)}{t_0}\,\frac{t}{1-r+rt^2/t_0^2}\qquad(0<h<\pi),
\end{equation}
with equality at $h=h_0$. Let $g(h)$ be the right side. We use $\dd t/\dd h=(1+t^2)/2$ and find with $s_0=t_0^2$ that
\begin{equation}\label{src:quad}
 \frac{g''(h_0)}{g(h_0)}=\frac{1+s_0}{2s_0}\Big[s_0-(3+5s_0)r+4(1+s_0)r^2\Big].
\end{equation}
The bracket decreases in $r$ for $r\le s_0/(3+4s_0)$ and equals $s_0^2/(3+4s_0)^2$ at the end of this interval. We shall prove that
\begin{equation}\label{src:ratio}
 0<r<\frac{s_0}{3+4s_0}.
\end{equation}
Then $g''(h_0)>\kappa(h_0)\,a_\Psi(h_0)$ with $\kappa(h)=s(1+s)/(2(3+4s)^2)$ and $s=\tan^2(h/2)$.

The energy $e$ is continuous, strictly decreasing in $m$ where $e\le0$, and nonincreasing in $n$. Hence $a_\Psi$ is continuous, and $m=a_\Psi(h)/\tan(h/2)$ is nonincreasing in $h$. Let $J$ be a compact subinterval of $(0,\pi)$ and $\kappa_J=\min_J\kappa\,a_\Psi>0$. If we subtract $\frac12\kappa_Jh^2$ and an affine function from $a_\Psi$, the difference has no local maximum in the interior of $J$, because $g$ is a lower bound with equality at $h_0$ and $g''(h_0)>\kappa_J$. Therefore
\begin{equation}\label{src:bound}
 h\mapsto a_\Psi(h)-\tfrac12\kappa_Jh^2\ \text{ is convex on }J ,
\end{equation}
and $a_\Psi$ is strictly convex.

\subsubsection{The transverse part of the energy}
We prove \eqref{src:ratio} at a fixed critical triangle and write $m,n,s,b$ for $m_0,n_0,s_0,b_0$, and $\ell^2=m$, $t=\sqrt s$. First, $Y>0$, since otherwise $u$ would depend only on $x$, and the Neumann condition on $y=x$ would give $u_x=0$.

\paragraph{Signs of the derivatives.}
Put $U(x,z)=u(x,z/t)$ on $\{0<x<1,\ 0<z<tx\}$. Then $-\Delta U=\ell^2f(U)$, with $U_x=-bU$ on $x=1$ and the Neumann condition on the two rays. The Hessian of $U$ is bounded by Section~\ref{art:regularity}, since two corners are acute and the third one admits an even reflection. With $\mathbf x=(x,z)$, the proof of \eqref{sk:grad} gives $-b\mathbf xU\le\nabla U\le0$ componentwise, since $f(v)/v$ is nonincreasing. The function $G=xU_z-zU_x$ satisfies $-\Delta G=\ell^2f'(U)G$ with $f'\le0$, vanishes on both rays and equals $U_z+bzU\ge0$ on the base. Hence $G\ge0$. In the coordinates of $T$,
\begin{equation}\label{src:signs}
 u_x\le0,\qquad 0\le-u_y\le s\,\frac yx\,(-u_x).
\end{equation}

\paragraph{Flux and transverse energy.}
Let $\langle\cdot\rangle$ be the mean over $0<y<x$ at fixed $x$, and put $\mathcal D=x\,\dd/\dd x$, $\dd\mu=\dd x/x$ and
\[
 F_0=\langle u\rangle,\quad M=x\langle-u_x\rangle,\quad j=F_0-u(x,x)=\langle-yu_y\rangle,\quad Z_0=M/F_0 .
\]
Integration of the equation over $0<y<x$, with the Neumann condition on $y=x$, gives
\[
 \mathcal DM=\ell^2x^2\langle f(u)\rangle,\qquad-\mathcal DF_0=M+j,\qquad M(1)=bF_0(1),\qquad0\le j\le sM .
\]
The last bound follows from \eqref{src:signs}. The mean $\langle f(u)\rangle$ is nondecreasing in $x$, because its derivative is $\langle f'(u)(u_x+\frac yxu_y)\rangle\ge0$. Since $M(0+)=0$,
\begin{equation}\label{src:flux}
 M>0,\qquad a_0:=\mathcal D\log M\ge2,\qquad \mathcal D\log Z_0=a_0+Z_0+j/F_0 .
\end{equation}
In particular, $w_0=Z_0/x$ satisfies $w_0(1)=b$ and $w_0'\ge w_0^2$.

Put $k(x,y)=\frac1y\int_0^yu(x,v)\dd v-u(x,y)$, $W_v=\int_Tk_x^2$ and $W_b=b\int_0^1k(1,y)^2\dd y$. For a function $g$ on $[0,x]$ with means $\bar g_y$ over $[0,y]$, differentiation of $y\bar g_y^2$ gives
\begin{equation}\label{src:running}
 \int_0^x(g(y)-\bar g_y)^2\dd y=\int_0^x(g(y)-\bar g_x)^2\dd y .
\end{equation}
We apply this to $u_x$ at fixed $x$ and to the trace at $x=1$, and obtain $X=W_v+\int_0^1M^2\dd\mu$ and $bB=W_b+M(1)^2/b$. We test the equation with $u-F_0$. Its mean over every slice is zero and $f$ is nonincreasing, so
\[
 Y+W_v+W_b-\int_0^1Mj\,\dd\mu=\ell^2\int_T\big(f(u)-f(F_0)\big)(u-F_0)\le0 .
\]
For $\theta=1$ and $\theta=1/2$ we integrate the square of $k_x+\theta w_0k$ along $y<x<1$. Since $k(y,y)=j(y)$,
\[
 W_v+\theta W_b
 =\int_T\big[(k_x+\theta w_0k)^2+\theta(w_0'-\theta w_0^2)k^2\big]
     +\theta\int_0^1Z_0j^2\,\dd\mu
 \ge\theta\int_0^1Z_0j^2\,\dd\mu .
\]
Together with the Cauchy--Schwarz inequality for $j=\langle-yu_y\rangle$ on slices this gives
\begin{equation}\label{src:two}
 \frac3s\int_0^1j^2\,\dd\mu\le Y
 \le\int_0^1(Mj-Z_0j^2)\,\dd\mu .
\end{equation}

\paragraph{An auxiliary function valid at every opening.}
Let $v=3j/(sM)\in[0,3]$. In the expression below we split the coefficient of $Y$ as $-(6/s+3)+3/s$ and apply \eqref{src:two} to each part. With the bound at $\theta=1/2$ this gives
\begin{align*}
 X+bB/2-(3/s+3)Y
 &\ge \frac{M(1)^2}{2b}+\int_0^1M^2\Pi\,\dd\mu,\\
 \Pi&=(1-v)^2+s\left[-v+\left(\frac23+\frac{7s}{18}\right)Z_0v^2\right].
\end{align*}
The integrand may be negative, and we compensate for this by the derivative of a function that vanishes at zero. Put
\[
 \xi=\frac{2sZ_0}3,\qquad z=\frac1{1+6\xi}\in(0,1),\qquad G=-2sM^2z .
\]
By \eqref{src:flux}, $\mathcal D\log\xi=a_0+\frac32\xi\big(\frac1s+\frac v3\big)$, and $-\mathcal D\log z=(1-z)\,\mathcal D\log\xi$. Since $a_0\ge2$ and $6\xi=(1-z)/z$,
\begin{align*}
 \frac{M^2\Pi-\mathcal DG}{sM^2}
 \ge{}&\frac1s\Big[(1-v)^2+\xi v^2-\tfrac12(1-z)^2\Big]\\
 &+\frac7{72}\,\frac{1-z}z\,v^2-\Big(1+\frac{(1-z)^2}6\Big)v+4z(1+z) .
\end{align*}
The first bracket is at least $\xi/(1+\xi)-\frac12(1-z)^2=\frac{1-z}{1+5z}-\frac12(1-z)^2$, and this is nonnegative because $(1-z)(1+5z)<2$. It remains to show that the second line, which we denote by $q_0(v)$, is positive for $0\le v\le3$.

If $z\le\frac12$, then $q_0$ has no real zero if
\[
 \frac{14}9(1-z^2)-\Big(1+\frac{(1-z)^2}6\Big)^2>0 .
\]
The left side is a concave function of $z\in[0,1]$, and it is positive at $z=0$ and at $z=\frac12$, where it equals $\frac7{36}$ and $\frac76-\frac{625}{576}$. If $z\ge\frac12$, then $q_0$ is decreasing on $[0,3]$, since $6\cdot\frac7{72}<1$, and
\[
 q_0(3)=\frac78\Big(\frac1z-1\Big)-3-\frac{(1-z)^2}2+4z(1+z)
\]
increases in $z$ and equals $\frac34$ at $z=\frac12$.

We have proved $M^2\Pi>\mathcal DG$. Now $G(0+)=0$ and $2sZ_0z=\frac12(1-z)$, so
\[
 \int_0^1M^2\Pi\,\dd\mu+\frac{M(1)^2}{2b}>G(1)+\frac{M(1)^2}{2b}=\frac{M(1)^2}{2b}\,z(1)>0 .
\]
Hence $X+bB/2>(3/s+3)Y$, which is \eqref{src:ratio}.

\paragraph{Passing to the limit in the source.}
We extend $\psi$ to $(-\infty,0]$ by $\psi(0+)$ and approximate it locally uniformly by positive nonincreasing functions $f_i\in C^1(\mathbb R)$ with bounded derivatives. Then $\Psi_i(v)=-c+2\int_0^vf_i$ converges to $\Psi$ locally uniformly on $[0,\infty)$, and we may assume that $|\Psi_i(v)|\le C(1+v)$ with $C$ independent of $i$. Fix an opening $h$. If $a<a_\Psi(h)$, the least energy for $\Psi$ on the isosceles triangle of area $a$ is positive. The minimizers for $\Psi_i$ are bounded in $H^1$, so by compactness the least energy for $\Psi_i$ is positive for large $i$. If $a>a_\Psi(h)$, some function has negative energy for $\Psi$, and hence for $\Psi_i$ if $i$ is large. Thus $a_{\Psi_i}\to a_\Psi$ on $(0,\pi)$. These functions are convex, so the convergence is locally uniform, and $a_\Psi>0$. On a compact interval the constants $\kappa_J$ in \eqref{src:bound} for $\Psi_i$ are therefore bounded below by some $\kappa_0>0$ for large $i$. In the limit $a_\Psi(h)-\kappa_0h^2/2$ is convex there, so $a_\Psi$ is strictly convex. The functions $a_{\Psi_i}(h)/\tan(h/2)$ are nonincreasing, and so is their limit.

A constant $v$ with $\Psi(v)>0$ has nonnegative energy on an isosceles triangle of altitude $\ell$ only if $\ell\le2\alpha v^2/\Psi(v)$. The area is $\ell^2\tan(h/2)$, so $a_\Psi(0+)=0$. Let $K(h)=a_\Psi(\gamma)+p(h-\gamma)$ be a supporting line at $\gamma$. By strict convexity $a_\Psi-K$ is positive except at $\gamma$ and has a positive limit at zero. Hence $K(0)<0$, that is, $p>0$ and $b_*=\gamma-a_\Psi(\gamma)/p>0$. The slope $p$ is at most the right derivative of $a_\Psi$ at $\gamma$, and this is at most $a_\Psi(\gamma)/\sin\gamma$ since $a_\Psi(h)/\tan(h/2)$ is nonincreasing. Thus $b_*\le\gamma-\sin\gamma$. \hfill$\square$

\subsection{Polygons}\label{src:poly}

\begin{prop}\label{crit:main}
Let $n\ge3$. Every simple polygon $P$ with at most $n$ sides satisfies
\[
 \mathcal A_\Psi(P)\ge n\,a_\Psi(2\pi/n),
\]
with equality if and only if $P$ is a regular $n$-gon.
\end{prop}
\begin{proof}
Let $\gamma=2\pi/n$, and let $K$ be a supporting line of $a_\Psi$ at $\gamma$ as in \eqref{crit:line}. We compare convex cells with $K$ and then sum over the cells of a partition.

\paragraph{Convex cells.}
We show that every convex cell $V$ of opening $h>b_*$ satisfies
\begin{equation}\label{crit:cells}
 \mathcal A_\Psi(V)\ge K(h),
\end{equation}
with equality only if $V$ is an isosceles triangle of opening $\gamma$. For triangles this follows from Propositions~\ref{src:skew} and~\ref{src:angle}. Suppose that $\mathcal A_\Psi(V)\le K(h)$ for a convex cell with $N\ge4$ vertices. Let $\mu$ be the infimum of $\mathcal A_\Psi(Q)/K(g(Q))$ over the convex cells $Q$ with at most $N$ vertices and $g(Q)>b_*$. Then $\mu\le1$. We will show that $\mu$ is attained, and only by triangles. This gives $\mu\ge1$ by the case of triangles, so $V$ attains the infimum although it is not a triangle, a contradiction.

We use the notation of the proof of Lemma~\ref{art:prescribed}, with base $[0,1]\times\{0\}$, area $S=|Q|$, gradient energy $G$ and squared base norm $B$. Let $c_1=\mathcal A_\Psi(Q)/S$, and let $u$ be the minimizer on the dilate of $Q$ with area $\mathcal A_\Psi(Q)$, written in the coordinates of $Q$. Its energy is zero by Lemma~\ref{crit:basic}. In the proof of Lemma~\ref{art:prescribed} we obtained $\int_Qv^2\le C(SB(v)+S^2G(v))$ with $C$ depending only on $b_*$. Let $L$ be a constant with $\Psi(v)\le Lv^2$. Then
\[
 G(u)+\alpha\sqrt{c_1}\,B(u)=c_1\int_Q\Psi(u)\le c_1LC\big(SB(u)+S^2G(u)\big),
\]
and $S\mathcal A_\Psi(Q)=c_1S^2\ge\min\{1/(LC),\,\alpha^2/(LC)^2\}$. Along a minimizing sequence $S$ and $\mathcal A_\Psi(Q)$ are bounded above, so they are also bounded away from zero. The functions $u$ are bounded in $H^1$, since $\Psi$ grows at most linearly. The compactness argument for Lemma~\ref{art:prescribed} gives a limiting cell $Q$, for which $K(g(Q))$ is at least the limit of the corresponding values, and this limit is positive because the critical areas are bounded away from zero. By weak lower semicontinuity the limit of the functions $u$ has energy at most zero on the dilate of $Q$ whose area is the limit of the critical areas. By Lemma~\ref{crit:basic} this area is at least $\mathcal A_\Psi(Q)$. Hence the ratio at $Q$ is at most $\mu$, and $\mu$ is attained.

Suppose that $\mu$ is attained by a cell $Q$ that is not a triangle, and let $u$ be the corresponding minimizer. By Lemma~\ref{crit:basic}, $\Psi'(u)=2\psi(u)>0$ on $\overline Q$. We put $U(\theta)=\mu K(\pi-\theta_1-\theta_2)$ and $c_1=U/S$. By the choice of $\mu$, for all cells near $Q$ with at most $N$ vertices and all $v$,
\[
 \mathcal D(Q,v)=c_1\int_Q\Psi(v)-G(v)-\alpha\sqrt{c_1}\,B(v)\le0,
\]
with equality at the given pair $(Q,u)$. Here we define
\[
 U_0=\int_Q\Psi(u)-\frac{\alpha B(u)}{2\sqrt{c_1}}=\frac{G(u)}{c_1}+\frac{\alpha B(u)}{2\sqrt{c_1}}>0,\qquad
 f=c_1\Psi(u)-|\nabla u|^2-U_0c_1/S .
\]
Again $U_0=\partial_{c_1}\mathcal D$, and $\partial_\nu f=0$ on the free edges. The formulas for $I'$ and $I''$ and the argument with trace-free forms in the proof of Lemma~\ref{art:prescribed} apply without change. They give a nonzero velocity of the free vertices with $c_1'=0$ and $\mathcal D''=0$. As before, the mixed second derivative in the shape and the function vanishes along this velocity, so
\[
 (V_\nu u_\tau)'=-\tfrac12\,c_1\,V_\nu\Psi'(u)
\]
on each open moving edge. The right side has a strict sign where $V_\nu\ne0$, and integration over a maximal interval of strict sign gives the same contradiction.

\paragraph{Summation.}
Let $P$ have $k\le n$ sides and suppose that $|P|=\mathcal A_\Psi(P)\le n\,a_\Psi(\gamma)$. Let $u$ be the minimizer of $E_\Psi(P,\cdot)$. Its energy is zero, and it has a positive lower bound. The bound $b_*\le\gamma-\sin\gamma$ gives $(k-1)b_*<\pi$ as in Section~\ref{art:sum}. We apply Lemma~\ref{partition} with $b=b_*$ and write $h_i=g(V_i)$. Since $n\,a_\Psi(\gamma)=p(2\pi-nb_*)$,
\[
 |V_i|\le\frac{|P|(h_i-b_*)}{2\pi-kb_*}\le K(h_i)\le\mathcal A_\Psi(V_i),
\]
and the second inequality is strict unless $k=n$ and $|P|=n\,a_\Psi(\gamma)$. Hence $E_\Psi(V_i,u)\ge0$, with strict inequality if $|V_i|<\mathcal A_\Psi(V_i)$. The bases of the cells are disjoint up to endpoints, so
\[
 0=E_\Psi(P,u)\ge\sum_iE_\Psi(V_i,u)\ge0 .
\]
Therefore all the inequalities for $|V_i|$ are equalities. Thus $k=n$, $|P|=n\,a_\Psi(\gamma)$, and by \eqref{crit:cells} each cell is congruent to the isosceles triangle of opening $\gamma$ and area $a_\Psi(\gamma)$. There are $n$ cells, and their bases cover $\partial P$ since $u>0$ there. The perimeter of $P$ is therefore that of the regular $n$-gon of the same area, and $P$ is regular by the isoperimetric inequality in Section~\ref{art:sum}.

It remains to show that the regular $n$-gon $R$ of area $n\,a_\Psi(\gamma)$ has critical area at most $|R|$. The minimizer on the isosceles triangle of opening $\gamma$ and area $a_\Psi(\gamma)$ has energy zero, and it is symmetric because it is unique. Its copies on the $n$ central triangles of $R$ have equal traces on the common sides and define a function on $R$ with energy zero. The assertion follows from Lemma~\ref{crit:basic}.
\end{proof}

\begin{proof}[Proof of Theorem~\ref{src:main}]
The minimum in \eqref{src:J} is attained, as in the proof of Lemma~\ref{crit:basic}. Let $|P|=|R|$. Since $\psi(0+)>0$, small constants show that $J_\psi(R)<0$. Put $c=-J_\psi(R)/|R|>0$ and $\Psi=2F-c$. If $u$ is the minimizer for $R$, then $c|R|<2\int_RF(u)$ and hence $c<2\sup F$. Thus $\Psi$ is one of the functions considered in this section. The least value of $E_\Psi(R,\cdot)$ is $J_\psi(R)+c|R|=0$, so $\mathcal A_\Psi(R)=|R|$ by Lemma~\ref{crit:basic}. Proposition~\ref{crit:main} gives $\mathcal A_\Psi(P)\ge\mathcal A_\Psi(R)=|P|$, with equality only if $P$ is congruent to $R$. By Lemma~\ref{crit:basic} the least value $J_\psi(P)+c|P|$ of $E_\Psi(P,\cdot)$ is nonnegative, and it is zero only in the case of equality.

Now let $|\partial P|=|\partial R|$, and let $R'$ be the regular $n$-gon of area $|P|$. If $P$ is not congruent to $R$, then $R$ is the dilate of $R'$ by a factor $\ell>1$, by the isoperimetric inequality. We transplant the minimizer for $R'$ to $R$. The three terms of the energy are multiplied by $1,\ell,\ell^2$, so
\[
 J_\psi(R)\le\ell^2J_\psi(R')<J_\psi(R')\le J_\psi(P). \qedhere
\]
\end{proof}

\subsection{Exponents up to one}\label{src:lowq}
Let $D$ be a simple polygon, or a convex cell with base $\Gamma$. For a cell we define the mean energy $H_q(D)$, $-\infty\le q\le1$, by \eqref{art:mean} with $\partial P$ replaced by $\Gamma$, and for a polygon we put $H_q(D)=\overline\Lambda_{q,\alpha}(D)$. For $q=1$ this is the mean energy $H(D)$ of the introduction, and $H_q(D)\ge H_1(D)>0$. If $D$ is dilated by a factor $\ell>1$, the two terms of the energy per unit area are multiplied by $\ell^{-2}$ and $\ell^{-1}$, so $H_q(D)$ is multiplied by a factor in $[\ell^{-2},\ell^{-1}]$. In particular, it is continuous and strictly decreasing in the area at fixed shape. For $Z>0$ let $a_Z(h)$ be the area at which the isosceles triangle of opening $h$ has $H_q=Z$.

\begin{prop}\label{src:low}
\begin{enumerate}
\item[(i)] For every simple polygon $P$ one has $\overline\Lambda_{q,\alpha}(P)\to\alpha|\partial P|/|P|$ as $q\to-\infty$.
\item[(ii)] For $-\infty<q\le1$ and $Z>0$ the function $a_Z$ is strictly convex on $(0,\pi)$, and $a_Z(0+)=0$.
\end{enumerate}
\end{prop}

For $-\infty<q\le1$ and $Z>0$ we put $\psi_q(v)=Zv^{q-1}$ and
\[
 \Psi_q(v)=Z\Big(\frac2q(v^q-1)+1\Big)\quad(q\ne0),\qquad \Psi_0(v)=Z(2\log v+1).
\]
Then $\Psi_q'=2\psi_q$ and $\Psi_q(1)=Z$. For $q<1$ the function $\psi_q$ is unbounded at zero, so we modify it. For $0<\mu<1$ let $\psi_{q,\mu}=\psi_q$ on $[\mu,\infty)$, and let $\psi_{q,\mu}$ be the Taylor polynomial of degree two of $\psi_q$ at $\mu$ on $[0,\mu)$. Put $\Psi_{q,\mu}(v)=\Psi_q(\mu)+2\int_\mu^v\psi_{q,\mu}$. The function $\psi_{q,\mu}$ is $C^2$, positive, nonincreasing and convex, so it is an admissible source with $\bar v=\infty$. Moreover, $\Psi_{q,\mu}(1)=Z>0$ and $\Psi_{q,\mu}(0)\le\Psi_q(\mu)$. As $\mu\to0$ the last number tends to $Z(1-2/q)<0$ if $q>0$ and to $-\infty$ if $q\le0$. Hence for all small $\mu$ the preceding results apply to $\Psi_{q,\mu}$, with $c=-\Psi_{q,\mu}(0)$.

\begin{lemma}\label{src:trunc}
For all sufficiently small $\mu$,
\begin{equation}\label{src:same}
 \inf_{0<v\in H^1(D)}E_{\Psi_q}(D,v)=\min_{0\le v\in H^1(D)}E_{\Psi_{q,\mu}}(D,v).
\end{equation}
If $H_q(D)=Z$, then $|D|=\mathcal A_{\Psi_{q,\mu}}(D)$, and the infimum in the definition of $H_q(D)$ is attained by exactly one function. If $|D|\le\mathcal A_{\Psi_{q,\mu}}(D)$, then $H_q(D)\ge Z$. For isosceles triangles whose openings and areas lie in given compact subsets of $(0,\pi)$ and $(0,\infty)$ the bound on $\mu$ can be chosen uniformly.
\end{lemma}
\begin{proof}
For small $\varepsilon\in(0,Z)$ the solution $w>0$ of $-\Delta w=\varepsilon$ in $D$, with the Robin condition on $\Gamma$ and the Neumann condition on the free sides, satisfies $w\le1$. Let $u$ be the minimizer of $E_{\Psi_{q,\mu}}(D,\cdot)$. Where $u<w$ we have $\psi_{q,\mu}(u)\ge\psi_{q,\mu}(1)=Z>\varepsilon$. We test the difference of the two equations with $(w-u)_+$ and get $u\ge w$. The function $w$ does not depend on $\mu$ and has a positive lower bound. If $\mu$ is smaller than this bound, then $u>\mu$, so $-\Delta u=\psi_q(u)$ and $\Psi_{q,\mu}(u)=\Psi_q(u)$. Since $\Psi_q$ is concave, $E_{\Psi_q}(D,v)\ge E_{\Psi_q}(D,u)$ for every $v>0$ in $H^1(D)$, which is \eqref{src:same}. For the isosceles triangles in the last assertion we choose $\varepsilon$ uniformly. The solutions $w$ depend continuously on the opening and the area by Section~\ref{art:regularity}, so they have a common positive lower bound.

For a positive function $v$ let $x=\av_Dv^q$. If $H_q(D)\ge Z$, then
\[
 \int_D|\nabla v|^2+\alpha\int_\Gamma v^2\ge Z|D|x^{2/q}\ge Z|D|\Big(\frac2q(x-1)+1\Big)=\int_D\Psi_q(v)\qquad(q\ne0),
\]
because $x^{2/q}$ is a convex function of $x>0$. If $x=\infty$, which is possible only for $q<0$, the energy $E_{\Psi_q}(D,v)$ is infinite. For $q=0$ we put $x=\av_D\log v$ and use $e^{2x}\ge2x+1$ in the same way. Here the energy is infinite if $x=-\infty$. Conversely, if $E_{\Psi_q}(D,\cdot)\ge0$, then functions with $\langle v\rangle_q=1$ show that $H_q(D)\ge Z$. Thus the infimum in \eqref{src:same} is nonnegative if and only if $H_q(D)\ge Z$. If $H_q(D)=Z$, it is zero, by a minimizing sequence for $H_q(D)$ with $\langle v\rangle_q=1$. In this case $E_{\Psi_q}(D,u)=0$, so both inequalities in the display are equalities for $v=u$. Since $x^{2/q}$ and $e^{2x}$ are strictly convex, this gives $\langle u\rangle_q=1$, and $u$ attains $H_q(D)$. Every other function attaining it is also a minimizer of $E_{\Psi_q}(D,\cdot)$, and this energy is strictly convex on positive functions. The remaining assertions follow from Lemma~\ref{crit:basic}.
\end{proof}

\begin{proof}[Proof of Proposition~\ref{src:low}]
(i) The constant function one gives $\overline\Lambda_{q,\alpha}(P)\le\alpha|\partial P|/|P|$. For a sequence $q\to-\infty$ take functions $v_q>0$ with $\langle v_q\rangle_q=1$ whose energy per unit area is at most $\overline\Lambda_{q,\alpha}(P)+1/|q|$. They are bounded in $H^1(P)$. Let $v$ be the limit of a subsequence, weakly in $H^1(P)$ and almost everywhere. For fixed $p<0$ and $q<p$ we have $\langle v_q\rangle_p\ge1$, that is, $\av_Pv_q^p\le1$. By Fatou's lemma $\av_Pv^p\le1$. For $p\to-\infty$ this gives $v\ge1$ almost everywhere. The energy is weakly lower semicontinuous, and the energy of $v$ is at least $\alpha|\partial P|$.

(ii) The constant function one shows that the altitude of the isosceles triangle of opening $h$ and area $a_Z(h)$ is at most $2\alpha/Z$. Hence $a_Z(h)\le(2\alpha/Z)^2\tan(h/2)$ and $a_Z(0+)=0$. Since $H_q$ is nonincreasing in $q$, $a_Z(h)$ is at least the corresponding area for $q=1$, which is continuous and positive. Let $J\subset(0,\pi)$ be a compact interval. The areas $a_Z(h)$, $h\in J$, lie in a compact subset of $(0,\infty)$. By Lemma~\ref{src:trunc} there is a $\mu$ such that $a_Z=a_{\Psi_{q,\mu}}$ on $J$, and this function is strictly convex by Proposition~\ref{src:angle}.
\end{proof}

\begin{proof}[Proof of Theorem~\ref{art:A} for $q\le1$]
Let $-\infty<q\le1$ and $|P|=|R_n|$, and put $Z=\overline\Lambda_{q,\alpha}(R_n)$. We choose $\mu$ so small that Lemma~\ref{src:trunc} holds for $P$ and for $R_n$. Then $\mathcal A_{\Psi_{q,\mu}}(R_n)=|R_n|=|P|$. Proposition~\ref{crit:main} gives $\mathcal A_{\Psi_{q,\mu}}(P)\ge|P|$, with equality only if $P$ is congruent to $R_n$. By Lemma~\ref{src:trunc}, $\overline\Lambda_{q,\alpha}(P)\ge Z$, and $\overline\Lambda_{q,\alpha}(P)=Z$ implies equality in the inequality for the critical areas. For $q=-\infty$ the theorem is the isoperimetric inequality in Section~\ref{art:sum}.
\end{proof}

\subsection{One comparison function for all admissible sources}\label{joint:proof}

\paragraph{A separation argument.}
For two fixed polygons $P,R$, consider any family $\mathcal H$ of continuous functions on $[0,\infty)$, each of at most quadratic growth, such that $x\mapsto F(\sqrt{x})$ is concave for each $F\in\mathcal H$. A single comparison function with the first three bounds of Theorem~\ref{joint:main} for $\mathcal H$ exists for every $u$ if and only if
\begin{equation}\label{joint:dual}
 \inf_{0\le w\in H^1(R)}\left(G_R(w)+\alpha B_R(w)-2\int_R F(w)\right)
 \le
 \inf_{0\le w\in H^1(P)}\left(G_P(w)+\alpha B_P(w)-2\int_P F(w)\right)
\end{equation}
for every $\alpha>0$ and every finite nonnegative linear combination $F$ of members of $\mathcal H$. The infima may be extended real numbers. One implication follows by testing.

For the converse take $F_1,\ldots,F_m\in\mathcal H$ and set
\[
 Y_D(w)=\left(G_D(w), B_D(w),-\int_DF_1(w),\ldots,-\int_DF_m(w)\right).
\]
The set of $Y_R(w)+z$ with $w\ge0$ in $H^1(R)$ and $z\in[0,\infty)^{m+2}$ is convex. Indeed, for $0\le t\le1$ take
$w=((1-t)w_0^2+t w_1^2)^{1/2}$. The Sobolev chain rule for the Euclidean norm gives
\[
 |\nabla w|^2\le (1-t)|\nabla w_0|^2+t|\nabla w_1|^2
\]
almost everywhere. The boundary term is affine along this interpolation, and the integrals of $F_i$ are concave. The set is closed as well. Convergent upper bounds on both energies bound the $H^1$ norm by the Poincar\'e inequality with a boundary term. A subsequence converges weakly in $H^1$ and strongly in $L^2$. The latter implies convergence of the integrals by continuity and uniform integrability of the squares. The energies are weakly lower semicontinuous.

If $Y_P(u)$ lay outside the set, strict separation would give a linear functional with infimum on the set strictly greater than its value at $Y_P(u)$. Its coefficients are nonnegative, because the set contains $y+z$ for each of its points $y$ and every $z\ge0$. Adding a sufficiently small positive number to each of its first two coefficients preserves strict separation, since the infimum cannot decrease. Divide by the new first coefficient. The resulting functional on $Y_D(w)$ has the form in \eqref{joint:dual}, which contradicts that inequality.

Finally, the two energy bounds define a weakly compact set of nonnegative functions on $R$. Every integral constraint is weakly closed there by compact embedding. The finite intersection property gives one function for all of $\mathcal H$.

\begin{proof}[Proof of Theorem~\ref{joint:main}]
First take $|R|=|P|$. Each $F\in\mathcal F$ is increasing and concave, so $F(\sqrt{x})$ is concave. To apply \eqref{joint:dual}, we must allow sums of sources with different cutoffs. The sum may fail to be $C^2$ at an interior point of its positivity interval.

Write $\mathcal L\psi=r^2\psi''-4r\psi'+8\psi$. Each admissible source satisfies $\mathcal L\psi\ge0$ in distributions on $(0,\infty)$. At a finite cutoff, local Lipschitz continuity and \eqref{src:cond} bound $\psi''$ from below on the left near the cutoff. The left derivative therefore has a finite nonpositive limit. Its jump to zero contributes a nonnegative atom to $\mathcal L\psi$. In the variable $x=\log r$, the operator becomes $\partial_x^2-5\partial_x+8$. Convolve a finite nonnegative sum of the sources in $x$ with a smooth nonnegative approximate identity of compact support, then add a positive constant tending to zero. The approximants in $r$ are admissible with infinite cutoff. They are uniformly bounded, nonincreasing and converge locally uniformly on $(0,\infty)$.

Their primitives vanishing at zero converge pointwise with a common Lipschitz bound. The minima in \eqref{joint:dual} converge on each fixed polygon. Indeed the common linear growth bound and coercivity bound the minimizers in $H^1$. Strong $L^2$ convergence along a subsequence and the common Lipschitz bound give the lower limit by weak lower semicontinuity. The upper bound for the limit follows by inserting a fixed function in all the functionals. Theorem~\ref{src:main} thus proves \eqref{joint:dual} for all required sums.

The source $(t-r)_+$ has primitive $(t^2-(t-r)_+^2)/2$, so the integral inequality for this primitive gives the bounds for $(t-v)_+^2$. If $t\le\operatorname{ess\,inf}u$, the right side vanishes, whence $v\ge t$ almost everywhere. For finite $q\le1$ take $\psi_\varepsilon(r)=(r+\varepsilon)^{q-1}$. These positive, convex, nonincreasing sources are admissible. At equal area we may subtract the value of each primitive at one. As $\varepsilon\downarrow0$ the resulting integrand tends to $(r^q-1)/q$ for $q\ne0$ and to $\log r$ for $q=0$. Above one it is dominated by $r$. Below one its negative part increases to the limiting negative part. This proves all the mean comparisons, with the inequality for inverse moments reversed because $q<0$.

For equal perimeter let $R'$ be the regular polygon of area $|P|$ and take the equal-area comparison function $v'$ on $R'$. Up to translation $R=\ell R'$, with $\ell\ge1$ by polygonal isoperimetry. Put $v(x)=\ell^{-1/2}v'(x/\ell)$. The gradient and boundary energies acquire factors $\ell^{-1}$ and $1$, respectively. Concavity and $F(0)=0$ give $F(\ell^{-1/2}r)\ge\ell^{-1/2}F(r)$, proving the claimed factor $\ell^{3/2}$ after integration.
\end{proof}

\paragraph{Scope of the comparison.}
At equal area the inequalities for $(t-v)_+^2$ alone imply the integral comparison for every nonnegative nonincreasing \emph{convex} source finite at zero. First they imply $\int_R v\ge\int_P u$ by using the primitive above divided by $t$ and sending $t$ to infinity. Next write
\[
 \psi(r)=\psi(\infty)+\int_{(0,\infty)}(t-r)_+\,\dd\nu(t),
 \qquad \nu=\psi''\ \text{in distributions}.
\]
This follows by integrating the monotone derivative, which tends to zero at infinity. Integrating once more and using Tonelli proves the assertion.

\paragraph{Reduction when $\psi(r)/r$ is nonincreasing.}
Recall that $\mathcal F_*$ is defined as $\mathcal F$ except that $\psi(r)/r$, in place of $\psi(r)$, is required to be nonincreasing. No limit condition at infinity is imposed on this ratio. Thus $\psi$ has at most linear growth, and $F(\sqrt{x})$ is concave since its derivative is $\psi(\sqrt{x})/(2\sqrt{x})$. For a fixed equal-area pair $P,R$ the following assertions are equivalent.
\begin{enumerate}
\item[(a)] The first three inequalities of Theorem~\ref{joint:main} hold simultaneously for $\mathcal F_*$ for every nonnegative $u$.
\item[(b)] Inequality \eqref{joint:dual} holds for every $\alpha>0$ and each individual $F\in\mathcal F_*$ with a strictly positive $C^\infty$ source on $[0,\infty)$, bounded together with its first two derivatives and satisfying $r\psi'(r)<\psi(r)$ for $r>0$.
\end{enumerate}
Theorem~\ref{bal:main} uses this reduction at all parameters for every $n\ge3$.

Indeed (a) implies (b). Assuming (b), let $\psi$ be a finite nonnegative sum of the sources defining $\mathcal F_*$. As in the proof above, $\mathcal L\psi\ge0$ in distributions. For $K>0$ set $g(r)=(1+r/K)^{-1}$. The product $g\psi$ is bounded and has nonincreasing ratio to $r$. Moreover,
\[
 \mathcal L(g\psi)=g\mathcal L\psi+r^2g''\psi+
 r g'(2r\psi'-4\psi)\ge0
\]
since $r\psi'\le\psi$ almost everywhere. The same convolution in $\log r$ followed by addition of a small positive constant preserves the ratio condition, since each positive dilation of the argument does. For each resulting source $p$ the logarithmic derivatives $(r\partial_r)^j p$, $j=1,2$, are bounded by convolution. Translate to $p(r+\varepsilon)$ for $\varepsilon>0$ to bound the ordinary derivatives as well. Writing $x=r+\varepsilon$ and $d=r/x$, we have $r p'(x)\le d p(x)<p(x)$ and
\[
 \mathcal L_r[p(r+\varepsilon)] =
 d^2(\mathcal L p)(x)+8(1-d^2)p(x)-4d(1-d)xp'(x)\ge0 .
\]
At fixed $K$ we may now apply (b), send $\varepsilon$ to zero and remove the convolution and the added constant by the convergence argument above for uniformly bounded sources. As $K\to\infty$ the primitives increase pointwise to the desired sum. The infima of the decreasing functionals converge to the infimum of their pointwise limit, even if it is $-\infty$, by interchanging the two infima. This proves \eqref{joint:dual} for every sum, hence (a).

Once (a) is proved for every equal-area pair, the same dilation as before gives the equal-perimeter version with $\ell$ in place of $\ell^{3/2}$, since $F(\ell^{-1/2}r)\ge\ell^{-1}F(r)$ by concavity in $r^2$. At equal area (a) controls all means through order two with a single function, by using also $\psi(r)=r^{q-1}$ for $1<q\le2$. It gives the inequality in Theorem~\ref{art:A}, but not the case of equality.

For integral kernels the situation is different. For even $n\ge6$ a general polygonal Riesz inequality fails already for some indicators of balls \cite[Theorem~2, (17), pp.~6 and~23]{BBFRiesz}. Indeed a polygon of the same area can have diameter strictly smaller than that of $R$. Let $P$ be such a polygon and take $\operatorname{diam}P<r<\operatorname{diam}R$. The integral of $\mathbf 1_{\{|x-y|<r\}}$ over $P\times P$ is $|P|^2$. Over $R\times R$ it is strictly smaller, since the set of pairs at distance greater than $r$ has positive measure.

\section{Power concavity on acute and right triangles}\label{pc:state}

Here $D$ is an acute triangle with a Robin condition on one side, or a right triangle with a Robin condition on one leg. In either case the other two sides are free. The angular estimates below use the case of a right triangle.
\begin{theorem}\label{pc:result}
On such a triangle $D$, take the positive minimizer $u$ with any normalization. For $1\le q\le2$ write
\[
 e=(2-q)/2,\qquad
 V=\begin{cases}(1-u^e)/e,&e>0,\\ -\log u,&e=0.\end{cases}
\]
Then $D^2V$ is positive definite on the closed triangle. In particular, $-\log u$ has positive definite Hessian.
\end{theorem}

For $e>0$ the equation for $u$ gives
\[
 u^e\Delta V=\lambda u^{2e+q-2}+(1-e)|\nabla V|^2 ,
\]
so the source term is constant exactly for $2e=2-q$.

Write $b_i$ for the Robin parameter on side $\Gamma_i$, so $b_i=0$ on both free edges. We multiply the coefficients by a common factor $\delta$ and continue the assertion from small $\delta$, where $V$ is close to a multiple of a convex quadratic polynomial, to $\delta=1$. We use the equation and regularity of Section~\ref{part:foundations}. If there is a right corner, even reflection in the free leg makes the corner an ordinary point of the Robin edge.

\subsection{The parameter path}

The sector argument also gives the following estimate for the ordinary Neumann problem on our fixed domain. For a weak solution $\Delta f=F$ with zero normal derivative, and $0<\eta<1$,
\begin{equation}\label{pc:N}
 \|f-\av_D f\|_{C^2(\overline D)}\le C(D,\eta)\|F\|_{C^\eta(\overline D)} .
\end{equation}
To see the uniform bound, first control the $H^1$ norm after subtracting the mean by Poincar\'e and the equation. We apply the sector estimates of Section~\ref{part:foundations} to this function. At an acute corner we subtract $F(0)r^2/4$ as above. The remainder Hessian is $O(\|F\|_{C^\eta}r^{\eta'})$ with $\eta'<\min(\eta,\pi/\omega-2)$. At right angles we reflect evenly. Elsewhere we use the interior estimates or the estimates along a straight side. These prove \eqref{pc:N} and continuity up to the vertices.

We fix $q$, replace every coefficient $b_i$ by $\delta b_i$ for $0\le\delta\le1$, and normalize $\av_D u^q=1$. At $\delta=0$ we take $u=1$ and $\lambda=0$. We will prove
\begin{equation}\label{pc:startclaim}
 D^2V_\delta \text{ is continuous in }\delta\text{ in } C^0(\overline D),
 \qquad \delta^{-1}D^2 V_\delta\longrightarrow H_0>0
       \quad(\delta\downarrow0)
\end{equation}
for a constant positive definite matrix $H_0$.

\paragraph{The quadratic function.}
There is a quadratic polynomial $P$ with $\partial_\nu P=b_i$ on side $i$ and $D^2P=H_0>0$. For a triangle, we write $P=a|X|^2/2+l\cdot X$. Choose
\[
 2a=|D|^{-1}\sum_i b_i|\Gamma_i| ,
\]
where $\Gamma_i$ is side $i$. We solve for $l$ at two sides using independence of the normals. The third condition follows by the divergence theorem.

\paragraph{Continuity.}
The positive minimizers converge in $H^1$ as $\delta$ varies. Indeed, the energies are bounded by the constant test function, the fixed mean $L^q$ norm and Poincar\'e control $H^1$, and compactness, uniqueness and convergence of the minima give the assertion. This proof includes $\delta=0$. The Lagrange multipliers, which are the minima of the mean quotients, are continuous. Put $W=W_\delta=\exp(\delta P)u_\delta$. It has homogeneous Neumann data and satisfies
\begin{equation}\label{pc:gauge}
 \Delta W=2\delta\nabla P\cdot\nabla W+
 (\delta\Delta P-\delta^2|\nabla P|^2)W
 -\lambda\exp(2e\delta P)W^{1-2e}.
\end{equation}
The right sides are uniformly bounded in $L^2$, giving uniform $H^2$ bounds as before. As $\delta\to\delta_*$, compactness in $C^0(\overline D)$ and the $H^1$ limit give $W_\delta\to e^{\delta_*P}u_{\delta_*}$ uniformly. Multiplying by $e^{-\delta P}$ gives uniform convergence of $u_\delta$ to $u_{\delta_*}$ and hence local uniform positivity along the parameter path. The $L^p$ bootstrap and sector bounds now give uniform $C^{1,\eta}$ control for some $\eta>0$. By compactness with a smaller H\"older exponent, the right sides in \eqref{pc:gauge} vary continuously in that smaller H\"older norm. We apply \eqref{pc:N} to differences to conclude $C^2$ continuity for $W$, and hence for $u_\delta,V_\delta$.

\paragraph{The first variation at $\delta=0$.}
We integrate $-\Delta u_\delta=\lambda u_\delta^{1-2e}$ and use $u_\delta\to1$. We obtain $\lambda/\delta\to |D|^{-1}\sum_i b_i|\Gamma_i|=\Delta P$, so $\Delta W/\delta\to0$ in a H\"older norm by \eqref{pc:gauge}. By \eqref{pc:N}, $\nabla W=o(\delta)$ in $C^1$. Hence $\nabla u_\delta=-\delta\nabla P+o(\delta)$ in $C^1$, proving \eqref{pc:startclaim}.

\subsection{First contact and the interior equation}\label{pc:contact}

If the main assertion fails, \eqref{pc:startclaim} and compactness give a first parameter $\delta>0$ at which $H=D^2V$ is positive semidefinite throughout the closure, and has a zero eigenvalue somewhere. In what follows $b_i$ denotes the coefficients at this parameter. Put
\[
 c=1-eV=u^e,\quad m=1-e,\quad p=\nabla V,\qquad
 S=\Delta V,\quad K=\det H .
\]
These definitions include $e=0$ with $c=1$. The equations are
\begin{equation}\label{pc:eq}
 c S=\lambda+m|p|^2,\qquad V_\nu=b_i c\quad\text{on side }i .
\end{equation}
Thus $S>0$, so at every zero of $K$ the smaller eigenvalue $w$ is simple, and it is smooth near such a point in the interior or up to an open edge.

\paragraph{A scalar inequality at small $w$.}
At a point near a zero we choose orthonormal coordinates so that $H=\operatorname{diag}(w,S-w)$ there. Differentiating the simple eigenvalue gives
\begin{equation}\label{pc:diff}
 w_j=V_{11j},\qquad
 \Delta w=S_{11}-\frac{2(w_2^2+(S_1-w_1)^2)}{S-2w}.
\end{equation}
To see this, let $e_1$ be the eigenvector of $w$ at the point. For a simple eigenvalue $w_j=\partial_jH_{11}$ and
$w_{jj}=\partial_j^2H_{11}-2(\partial_jH_{12})^2/(S-2w)$. We sum over $j$ and use $\Delta V_{11}=S_{11}$. The squares before substituting for the third derivatives are $V_{121}^2+V_{122}^2$, where $V_{121}=w_2$ and $V_{122}=S_1-w_1$. Two differentiations of \eqref{pc:eq} give
\[
 c S_1=(2m w+e S)p_1,\qquad
 c S_{11}=2m(w^2+p\cdot\nabla w)+ e S w+2e p_1 S_1.
\]
At $w=0$, $\nabla w=0$ the term $2e^2 p_1^2 S/c^2$ in $S_{11}$ cancels the fraction in \eqref{pc:diff}. In a sufficiently small neighborhood $c$ and $S-2w$ are bounded below by positive constants. We thus obtain
\begin{equation}\label{pc:smp}
 \Delta w\le C (w+|\nabla w|).
\end{equation}
The constant is local, and the derivation uses $w\ge0$ and the boundedness of the derivatives. The strong minimum principle and boundary point lemma apply, for example with a bounded drift $-C\nabla w/|\nabla w|$ set to zero when the gradient vanishes.

\paragraph{Strictness in the interior.}
An interior zero would make the zero set open as well as closed, by \eqref{pc:smp}. At every acute vertex we have strict positivity. Indeed, $v=-\log u$ has constant normal derivative on each side, so both incident directions are eigenvectors of its Hessian at the vertex. Since they are neither parallel nor orthogonal, $D^2v=(\Delta v)I/2$ there. Hence
\[
 H=c(D^2v-e\nabla v\otimes\nabla v)\ \ge\
 \tfrac c2(\lambda u^{-2e}+(1-2e)|\nabla v|^2)I>0.
\]
This excludes an identically singular Hessian on a triangle.

\paragraph{A boundary test.}
On an open free side, we use even reflection. A contact there gives an interior contact, which has just been excluded. If the open Robin side contains a zero of $K$, the boundary point lemma in \eqref{pc:smp} now gives
\begin{equation}\label{pc:hopf}
 K_\nu<0,\qquad K_\tau=0.
\end{equation}
Here $K=w(S-w)$ and $K\ge0$. We next show by a local computation that \eqref{pc:hopf} is incompatible with the Robin data.

\subsection{A contact identity on a straight Robin edge}\label{pc:edge}

Suppose that $K$ vanishes at a point of the Robin edge. We take the $x$ axis there to be the outward normal and $y$ the tangent. Rescale lengths so that the Robin parameter is one and multiply $u$ by a positive scalar to have $u=1$ at this point. The operations multiply the Hessian by a positive scalar and leave its signs unchanged. The Lagrange multiplier $\lambda$ in \eqref{pc:eq} is now the rescaled one, still positive. At the point, with $A=V_{xx}$, $D_0=V_{yy}$ and $z=V_y$,
\begin{equation}\label{pc:contactvalues}
 c=1,\quad p=(1,z),\quad
 H=\begin{pmatrix}A&-ez\\-ez&D_0\end{pmatrix},\quad
 A+D_0=S=\lambda+m(1+z^2),\qquad AD_0=e^2z^2 .
\end{equation}
Here $V_x=c$ all along this edge and $V_{xy}=-e V_y$. Differentiating once more and using the trace equation gives
\begin{align}
 (D_0)_x&=-eD_0,\qquad V_{xxy}=S_y-(D_0)_y,\notag\\
 S_x&=2m(A-e z^2)+e S,\qquad
 S_y=z\,[2m(D_0-e)+e S],\label{pc:ds}\\
 K_x&=D_0 S_x-eD_0(A-D_0)+2ez[S_y-(D_0)_y],\notag\\
 K_y&=D_0 S_y+(A-D_0)(D_0)_y-2e^2 zD_0 .\notag
\end{align}

\paragraph{If $e=0$ or $z=0$.}
In either case $AD_0=0$. When $e=0$ we get $K_x=2AD_0=0$, and when $z=0$ we get $K_x=2mAD_0+2eD_0^2\ge0$. Both contradict \eqref{pc:hopf}.

\paragraph{The remaining case.}
Suppose $e>0$, $z\ne0$. Then $A,D_0>0$. They are the two roots of
\[
 T(X)=X^2-S X+e^2z^2 .
\]
Since $e\le m$, $T(m)=-m\lambda+(e^2-m^2)z^2<0$. Hence $A-D_0\ne0$. Substituting $(D_0)_y=D_0(2e^2 z-S_y)/(A-D_0)$ from $K_y=0$ into the formula for $K_x$, and using $z^2=AD_0/e^2$, gives the identity
\begin{equation}\label{pc:identity}
 (A-D_0)K_x=2D_0 S\left[A(A-m)+D_0(mA/e-e)\right].
\end{equation}
If $A>D_0$ then $A>m$ and both terms in brackets are positive. If $A<D_0$ then $D_0>m z^2$ since $T(m z^2)<0$, so $A<e^2/m$ and both terms are negative. Thus $K_x>0$ in both cases, the required contradiction.

At a right angle even reflection in the free leg gives a contact point in the interior of an edge, as above, since the reflected function solves the same equation on a smooth portion of the Robin side. This exhausts the first contacts and proves positive definiteness. Finally, $D^2(-\log u)=u^{-e}D^2 V+e\nabla\log u\otimes\nabla\log u$, which proves Theorem~\ref{pc:result}.

\begin{corollary}\label{art:concave}
Let $u$ be a positive extremal for the full Robin quotient on a regular polygon or for the mixed quotient on an isosceles triangle with the Robin condition only on its base. Then $u^{(2-q)/2}$ is strictly concave for $1\le q<2$, and $\log u$ is strictly concave for $1\le q\le2$.
\end{corollary}
\begin{proof}
By symmetry the restriction to a half of a central triangle of the polygon, or to a half of the isosceles triangle, minimizes the quotient on the right triangle in Theorem~\ref{pc:result}. Any competitor on a half triangle can be extended by successive reflections. The gradients of $u^{(2-q)/2}$, or of $\log u$, match across the reflecting lines by the free boundary condition. The restriction to any line segment therefore has a continuous first derivative that decreases strictly on each of finitely many subsegments. This includes pieces on the reflecting lines by the conclusion on the closure in Theorem~\ref{pc:result}.
\end{proof}

\section{A weighted estimate for the change of the minimizer}\label{an:response}

Differentiating the mixed quotient involves the inverse of its constrained second variation. For the corresponding Dirichlet problem see \cite[Lemma 7.1]{Wang}. Here we estimate this inverse on functionals that include a boundary term, since varying the scale of the triangle changes the Robin parameter.

Let $D$ be as in Theorem~\ref{pc:result}, with the coefficient $b_i$ positive on one side (a leg in the right triangle) and zero on the other two sides. For $1\le q\le2$ we take the positive extremal $u$ of
\[
 Q(v)/\|v\|_q^2,\qquad Q(v)=\int_D|\nabla v|^2+\sum_i b_i\int_{\Gamma_i}v^2 .
\]
The normalization of $u$ is arbitrary. Write $-\Delta u=\lambda u^{q-1}$, let $Q(u,v)$ denote polarization, and set
\begin{align*}
 L(v)&=Q(v)-(q-1)\lambda\int_D u^{q-2}v^2,\qquad
 \mathcal E=\{v\in H^1(D):Q(u,v)=0\},\\
 D_0&=\int_D|\nabla u|^2+\tfrac12\sum_i b_i\int_{\Gamma_i}u^2.
\end{align*}

\begin{theorem}\label{an:resp}
Let $A$ be a real constant symmetric $2$ by $2$ matrix and $a$ real. Suppose the functional
\[
 J(v)=\int_D A\nabla u\cdot\nabla v+a\sum_i b_i\int_{\Gamma_i}uv
\]
satisfies $J(u)=0$. Then
\begin{equation}\label{re:resp}
 \sup_{0\ne v\in\mathcal E}\frac{J(v)^2}{L(v)}
 \le \int_D |(A-aI)\nabla u|^2+\frac{a^2}{q}D_0 .
\end{equation}
When $q=2$ the last term on the right may be omitted.
\end{theorem}

We prove \eqref{re:resp} by Bochner's method for the measure $u^2\dd X$, whose density is log-concave by Theorem~\ref{pc:result}. The two terms on the right correspond to the two terms of the lower bound \eqref{re:coercive}.

\subsection{A weighted identity}\label{re:identity}

Write
\[
 p=-\nabla\log u,\quad S=Dp,\quad f=u^2,\quad g=\lambda u^q,\quad
 e=(2-q)/2,\qquad \delta=(2-q)/q .
\]
Here $\nabla u$ and $p$ are column vectors. On each side $p\cdot\nu=b_i$, so $S\nu$ is normal, since each $b_i$ is constant and $S$ is symmetric. We use
\begin{equation}\label{re:state}
 S\ge0,\quad
 \operatorname{tr} S=g/f+|p|^2,\quad
 \operatorname{div}(fS)=2e\,g p,\quad
 \int_D f\operatorname{tr} S=2D_0 .
\end{equation}
The first fact follows from Theorem~\ref{pc:result}. For $q<2$, strict concavity of $u^e$ gives $S\ge e\,pp^\top$ in particular. The next formula is the equation for $-\log u$ and differentiation gives the divergence identity. Testing the equation for $u$ with $u$ gives $\int_D g=Q(u)$, proving the integral formula.

\subsection{An auxiliary Neumann problem}
We first take a smooth variation $v\in\mathcal E$ vanishing near all vertices. We subtract a constant from $v/u$ so that $\int_D fh=0$, the compatibility condition for the Neumann problem below. Set
\[
 h=v/u-\frac{\int_D u v}{\int_D f},\qquad
 \overline h=\frac{\int_D g h}{\int_D g}.
\]
Since $\int_D g\,v/u=0$, we have $v=u(h-\overline h)$. Solve
\begin{equation}\label{re:neumann}
 -\operatorname{div}(f\nabla\chi)=2f h,\qquad
 \partial_\nu\chi=0 .
\end{equation}
The solution exists up to a constant by $\int_D f h=0$ and bounded positive $f$ with positive minimum. Write
\[
 w=\nabla\chi,\quad H=Dw,\quad t=\operatorname{tr}H,\qquad
 E=Hp-\tfrac12\nabla t.
\]
Then $w$ is tangent and $H\nu$ is normal. We have
\begin{equation}\label{re:E}
 h=p\cdot w-t/2,\qquad
 \nabla h=E+S w,\qquad
 -\operatorname{div}(fH)=2f E.
\end{equation}

For the first identity we divide \eqref{re:neumann} by $2f$ and use $\nabla f=-2fp$. The second is its gradient, since $\nabla(p\cdot w)=Sw+Hp$. For the third, $\operatorname{div}(fH)=H\nabla f+f\nabla t=-2fHp+f\nabla t$.

Here and below, integrations by parts near the corners are carried out after removing small disks about the vertices. We state the regularity that is needed. The arguments on sectors in Section~\ref{part:foundations} give a positive minimizer with bounded gradient and Hessian, smooth on the open sides. For \eqref{re:neumann}, $h$ is constant near each corner. At an acute corner the homogeneous Neumann expansion and rescaling in Section~\ref{part:foundations} apply to $\Delta\chi=2p\cdot\nabla\chi-2h$, giving bounded Hessian and gradient vanishing at the vertex. For a right corner one can first reflect evenly into a disk. The drift is bounded, so local $W^{2,p_0}$ regularity for every finite $p_0$ follows by bootstrapping from $H^1$. The normal component of $\nabla\chi$ vanishes on each reflecting side, so the product of that component with the reflected drift is H\"older across the side. Thus the reflected right side is H\"older and the Hessian bounded. In both cases $E$ is bounded by \eqref{re:E}. In what follows we integrate by parts on the triangle with small disks about the vertices removed, and then let the radii tend to zero. The boundary terms on the small circular arcs are products of bounded functions and contain no third derivatives, so they tend to zero.

\subsection{Removing the constant direction}
In the rest of this section unmarked integrals are over $D$. From $\nabla g=-qgp$ and tangency,
\begin{equation}\label{re:tr}
 \int g h=\tfrac\delta2\int g t,\qquad
 \int f S:H=-2e\int g p\cdot w=-\delta\int g t .
\end{equation}
Here $B:C=\operatorname{tr}(B^\top C)$. For the second equation we use \eqref{re:state} and that $S\nu$ is normal.

We claim
\begin{align}
 L(v)={}&\int f\big(|E|^2+S:H^2\big)
       +\frac{e}{q}\int g\big(\operatorname{tr}(H^2)-e t^2\big)
       -2e\,\overline h^2\int g .\label{re:bochner}
\end{align}
The ground state representation gives
$L(v)=\int f|\nabla h|^2+2e\int g(h-\overline h)^2$.
We derive the entire integration by parts from one tangent vector
field. Define, with matrix products in the indicated order,
\[
 \mathcal X=\tfrac f2\big(H S w+S H w-(S:H)w\big)
                      -fh S w+\tfrac{e}{q}g(Hw-tw).
\]
On every open side, $H$ and $S$ preserve the tangent line and
$w$ lies in that line, so $\mathcal X\cdot\nu=0$.
We have the pointwise identity
\[
 \operatorname{div}\mathcal X
  = f\big(|E|^2+S:H^2-|\nabla h|^2\big)
      +\frac{e}{q}g\big(\operatorname{tr}(H^2)-e t^2\big)-2e g h^2 .
\]
To verify it, use symmetry of third derivatives in the interior:
$D(Sw)=D_w S+SH$ and $D(Hw)=D_w H+H^2$.
The two directional derivatives cancel the derivative of $S:H$
in the first bracket. Its full divergence including $f/2$ is
\[
      -f E\cdot Sw+e g p\cdot Hw+f S:H^2+fh\, S:H ,
\]
by \eqref{re:state}, \eqref{re:neumann} and \eqref{re:E}.
Subtracting $\operatorname{div}(fh S w)$ cancels the last term
and adds $-f\nabla h\cdot Sw-2e g h\,p\cdot w$.
Now $(E+\nabla h)\cdot Sw=|\nabla h|^2-|E|^2$ and
\[
 \operatorname{div}(g(Hw-tw))=
      g\big(\operatorname{tr}(H^2)-t^2\big)-qg\,p\cdot(Hw-tw).
\]
Substitute $p\cdot w=h+t/2$ and $e=1-q/2$ to obtain the identity.
We integrate over the triangle with the small disks removed. The small arcs have vanishing
total length and $\mathcal X$ is bounded by the regularity above.
All terms on the right are integrable, and no pointwise bound for a third
derivative at a vertex is required. Adding back
the mean of $h$ that was subtracted gives \eqref{re:bochner}.
Write $Z=\int f S:H^2$.

\subsection{Completion of the estimate}
Since $e\le1/2$, the middle term in \eqref{re:bochner} is nonnegative in dimension two. By \eqref{re:tr}, \eqref{re:state}, Cauchy--Schwarz and $Q(u)\ge D_0$,
\[
 2e\overline h^2 \int g
   =\frac{e}{2Q(u)}\left(\int f S:H\right)^2
   \le e\,\frac{D_0}{Q(u)}\int f S:H^2\le e Z .
\]
Thus
\begin{equation}\label{re:coercive}
 L(v)\ \ge\ \int f |E|^2+(1-e) Z .
\end{equation}

For a constant symmetric matrix $B$ the definition of $h$ gives
\[
 \int f h\,p^\top Bp=\tfrac12\int f w\cdot\nabla(p^\top Bp)
  =\int f (Bp)\cdot S w .
\]
It follows that $\int B\nabla u\cdot\nabla(uh)=-\int f (Bp)\cdot E$. Now
\[
 J(v)=J(uh)=-\int f\, ((A-aI)p)\cdot E
          -\tfrac a2\int f S:H ,
\]
where the last term is $a Q(u,uh)=a\int gh$. We apply Cauchy--Schwarz with \eqref{re:coercive}. The squared contribution of the last coefficient is bounded by $a^2(2D_0)/(4(1-e))=a^2D_0/q$. At $q=2$ the last functional is zero by \eqref{re:tr}. This proves \eqref{re:resp} for the chosen smooth variations.

Finally, smooth test functions vanishing near the vertices are dense in $H^1(D)$ by smooth approximation and logarithmic cutoffs. To retain the constraint, we subtract a suitable multiple of one fixed smooth interior test function with nonzero $Q(u,\cdot)$. The quadratic forms and $J$ are continuous, and the ground state representation shows $L(v)>0$ on $\mathcal E\setminus\{0\}$. This proves the theorem.

\section{Curvature through a right angle}\label{part:curvature}
This section proves that $a_Z$ is strictly convex on $(0,\pi/2]$. Larger openings are treated in Section~\ref{gc:all}.

\begin{theorem}\label{thm:angle}
For every finite $\alpha,Z>0$ and $1\le q\le2$,
\[
    a'_Z(h)>0,\qquad a''_Z(h)>0 \qquad(0<h\le\pi/2).
\]
Consequently, for any $0<\gamma,h\le\pi/2$ and every triangle $D$ of opening $h$,
\[
 0<|D|\le a_Z(\gamma)+a'_Z(\gamma)(h-\gamma)
 \quad\Longrightarrow\quad H(D)\ge Z.
\]
Equality is possible only for a copy of $I(\gamma,a_Z(\gamma))$ respecting the base.
\end{theorem}

\subsection{The derivatives of the area at fixed mean energy}
We first derive the identity to be estimated. We use the regularity and normalization facts of Section~\ref{part:foundations}, with positivity for each finite Robin parameter.
Set $t=\tan(h/2)$, $s=t^2$, $\ell^2=a_Z(h)/t$, $b=\alpha\ell$, $p=1/b$ and $\rho=q-1$, $\epsilon=1-\rho$. We use the half triangle $T=\{0<y<x<1\}$, in physical coordinates $(\ell x,\ell t y)$. Every integral below is unnormalized. Let
\[
 X(v)=\int_T v_x^2,\quad Y(v)=s^{-1}\int_T v_y^2,\quad
 B(v)=\int_0^1 v(1,y)^2\dd y,\quad Q=X+Y+bB.
\]
We write $X(v,w)$, $Y(v,w)$, $B(v,w)$ and $Q(v,w)$ for the associated bilinear forms. The positive even minimizer, normalized by $u(0,0)=1$, satisfies $Q(u,v)=\lambda\int_T u^\rho v$. Write $\mathcal W=\lambda u^{-\epsilon}$. When the argument is omitted, the forms are evaluated at $u$. Define
\[
 D=X+Y+bB/2,\qquad r=Y/D,\qquad w=(1-s)/(1+s),\qquad
 \mathcal E=\{v:Q(u,v)=0\}.
\]
On $\mathcal E$ we put
\begin{align*}
 L(v)&=Q(v)-\rho\int_T\mathcal W v^2,\qquad
 J(v)=-2r X(u,v)+2(1-r)Y(u,v)-rbB(u,v),\\
 \mathcal R&=\sup_{v\in\mathcal E,\ v\ne0}J(v)^2/L(v).
\end{align*}
For every $0<h<\pi$ the first two derivatives of $a_Z$, with $\alpha,Z,q$ held fixed, are given by
\begin{equation}\label{N}
  \sin h\,a'_Z/a_Z=1-2r,\qquad
  ND=(1-w)D+2wY-r^2 bB-2\mathcal R,\qquad
  N=\sin^2h\,a_Z''/a_Z .
\end{equation}
To derive this, write a dot for $d/d\log t=\sin h\,d/dh$ and, during differentiation, normalize by a fixed $q$-mass $M$ on $T$. Symmetry and reflection identify the isosceles minimum with the one on $T$. Since its physical mean energy $Z$ is fixed,
\[
 \frac{\lambda}{\ell^2}=Z(\av_T u^q)^{2/q-1},\qquad
 2(\dot\ell/\ell)Q=\dot\lambda M=-2Y+(\dot\ell/\ell)bB .
\]
By stationarity, the change of the minimizer does not contribute to the last equality. Since $2Q-bB=2D$, it reads $2D\dot\ell/\ell=-2Y$, so $\dot\ell/\ell=-r$ and $\dot\lambda/\lambda=-2r$. Differentiating $a_Z=t\ell^2$ gives the first identity. It follows that the scaled Robin parameter varies by $\dot b=-rb$.

Denote by $\dot Q,\ddot Q$ the partial derivatives of the quadratic form at fixed test function. On the mass tangent space $\mathcal E$ the differentiated equation is
\[
 L(\dot u,v)=-\dot Q(u,v)-2rQ(u,v)=J(v),
\]
using polarization of $L$. As $\dot u\in\mathcal E$, coercivity gives $\mathcal R=J(\dot u)=L(\dot u)$ by Cauchy--Schwarz. This also holds if the functional vanishes. Consequently,
\[
 (4r^2-2\dot r)Q=\ddot\lambda M
 =\ddot Q(u)+2\dot Q(u,\dot u)=4Y+(r^2-\dot r)bB-2\mathcal R .
\]
Since the dot is $\sin h\,d/dh$, we have $N=(\ddot a_Z-w\dot a_Z)/a_Z$, and the first identity gives $N=(1-2r)^2-2\dot r-w(1-2r)$. To eliminate $\dot r$, we insert $Q=D+bB/2$ in the last display. The terms with $\dot rbB$ cancel and
\[
 -2\dot rD=4rD-4r^2D-r^2bB-2\mathcal R .
\]
Adding $(1-2r)^2D-w(1-2r)D$ we obtain the second identity of \eqref{N}. By homogeneity the identities hold for every normalization of $u$.

We apply Theorem~\ref{an:resp} to the physical half triangle rescaled by $\ell$, with
\[
 A=\operatorname{diag}(-2r,2(1-r)),\qquad a=-r.
\]
All integrated forms acquire the same factor $t$ on changing from $(x,y)$ to $(x,ty)$. This includes $J$ since $b$ is the Robin parameter in the coordinates $(x,ty)$. By definition $J(u)=2Y-2rD$, hence $J(u)=0$. The matrix $A-aI$ is $\operatorname{diag}(-r,2-r)$, so
\begin{align}
 \mathcal R &\le r^2 X+(2-r)^2Y+r^2D/q \notag\\
             &=\big[4r-(3-1/q)r^2\big]D-r^2 bB/2 .\label{re:gain}
\end{align}
For the second line we use $X+Y=D-bB/2$ and $Y=rD$, so the boundary term in \eqref{N} cancels. It remains to control the fraction $r$.
\begin{theorem}\label{re:ratio}
For $0<s\le1$ and all $b>0,\ 1\le q\le2$, we have
\[
 \frac Y{X+Y+bB/2}<\frac{s}{3+9s/2}.
\]
\end{theorem}
From \eqref{N}--\eqref{re:gain} and $2(3-1/q)\ge4$,
\[
 N\ge(1-w)-(8-2w)r+4r^2
    >\frac{s^2(1-s/2)}{(1+s)(3+9s/2)^2}.
\]
Here the quadratic is decreasing up to the stated bound on $r$. In particular, $a_Z''>0$. This strict convexity and Theorem~\ref{sk:main} give the asserted bound by a supporting line. Also $a_Z'>0$. It remains to prove Theorem~\ref{re:ratio}. Near $s=0$ the constant $9/2$ in it could be replaced by any number larger than $13/3$, which is the value at which the terms of order $s^2$ in the lower bound for $N$ cancel. The proof of Theorem~\ref{re:ratio} reduces the estimate to an inequality for functions of $x$ alone, namely the mean of $u$ over the segments parallel to the base, the flux through them, and the difference between this mean and the value of $u$ on the sloping side.

\subsection{Slice identities}\label{ra:slice}

A \emph{slice} of a triangle is its intersection with a line parallel to the base. Put $p=1/b$ and $\epsilon=1-\rho$. By homogeneity we may normalize $u(0,0)=1$. We use the regularity and positivity established in Section~\ref{part:foundations}. The positive minimizer has a positive minimum on the closed triangle, is smooth on the open sides and has bounded Hessian at the two acute corners. The right corner is removed by reflection in the median. For the polarized form the equation gives $Q(u,v)=\lambda\int_T u^\rho v$. The ground state representation is
\[
 Q(v)-\lambda\int_Tu^{\rho-1}v^2
 =\int_T u^2\left(\big|(v/u)_x\big|^2+s^{-1}\big|(v/u)_y\big|^2\right).
\]

Let $\zeta=y/x$, $\sigma_1=-u_x$, $\sigma_2=-u_y/t$. For every $t>0$ we use the direction inequalities
\begin{equation}\label{sign}
 0\le \sigma_1\le bxu,\qquad 0\le \sigma_2\le btyu,\qquad
 \sigma_2/t\le\zeta\sigma_1 .
\end{equation}
In Euclidean coordinates $(x,z)=(x,ty)$ we write $U(x,z)=u(x,z/t)$ and $P_*=-\Delta-\rho\lambda U^{-\epsilon}$. The vector test fields of Section~\ref{sk:foot}, with slopes $0,t$ and Robin parameter $b$, give $-b(x,z)^\top U\le\nabla U\le0$ componentwise. These bounds are invariant under normalization. The rotation derivative $xU_z-zU_x$ solves $P_*v=0$, vanishes on both rays and equals $U_z+bzU\ge0$ on the base. We test with its negative part and use the ground state representation. Its right side vanishes only for multiples of $U$, which are excluded by the zero boundary values of this test function. This gives \eqref{sign} for every $t>0$.

Denote averaging in $\zeta\in[0,1]$ at fixed $x$ by brackets and put
\[
 m=\langle\sigma_1\rangle,\quad
 V=t\langle\zeta\sigma_2\rangle,\quad Y_x=\langle\sigma_2^2\rangle.
\]
Hence $Y_x\ge3V^2/s$.

\begin{lemma}\label{moment}
If $a\in C^1[0,1]$ is nondecreasing with zero mean, then
$\int_0^x a(y/x)\sigma_1(x,y)\dd y\le0$. In particular, $V\le sm/3$.
\end{lemma}
\begin{proof}
The derivative in $x$ of the integral is
\[
 \lambda\int_0^x a(\zeta)u^\rho\dd y+
   \int_0^x \frac{a'(\zeta)}x(\sigma_2/t-\zeta\sigma_1)\dd y .
\]
Indeed, $\partial_x\sigma_1+\partial_y(\sigma_2/t)=\lambda u^\rho$ and tangency cancels the moving endpoint. The first term is nonpositive by opposite monotonicity, and the second by \eqref{sign}. The integral starts at zero. We apply the result to $a(\zeta)=\zeta^2-1/3$ and use \eqref{sign} once more.
\end{proof}

\paragraph{Transverse concavity.}
In physical coordinates $(x,z)$ of this subsection we put $d=-U_{zz}$. We claim $d>0$ in the open half triangle and on its open base. On the sloping side, at the angle $\theta=\arctan t$, the angular derivative $U_\phi=xU_z-zU_x$ vanishes and is nonnegative on the interior side. Thus $U_{\phi\phi}\le0$ there. In polar coordinates with radius $R$ this gives $U_{\nu\nu}\le U_R/R\le0$. The mixed tangent-normal derivative vanishes there. Consequently,
\[
 d=\lambda U^\rho\sin^2\theta-\cos(2\theta)U_{\nu\nu}>0
\]
on the open sloping side, since $0<\theta\le\pi/4$. Moreover,
\[
 P_*d=\lambda\rho(1-\rho)U^{\rho-2} U_z^2\ge0,\qquad
 d_x+bd=0\ \ (x=1),\qquad d_z=0\ \ (z=0).
\]
The last condition follows by reflection. The Hessian is bounded by Section~\ref{part:foundations} since the two nonright corners are acute and the right corner is removed by reflection. With $d_-=\max(-d,0)$ and a cutoff $\eta$ away from the vertices, testing gives a bound $\int d_-^2|\nabla\eta|^2$ on the form of $P_*$ at $\eta d_-$. We take $\eta$ linear in log radius between radii $\delta^2,\delta$ at each corner. The bound tends to zero. By the ground state representation on compact interior subsets, $d_-/U$ is then constant. Since $d_-$ has zero trace on the sloping side, the constant is zero, and strict positivity of $d$ follows from the minimum principle and the boundary point lemma.

\subsubsection{A monotone potential}
On $0<x\le1$ we define
\begin{align}
 F(x)&=\langle u\rangle,\qquad A(x)=\langle u^\rho\rangle,\qquad u_e(x)=u(x,x),\notag\\
 M(x)&=xm(x),\qquad j(x)=F(x)-u_e(x)=xV(x),\qquad
 \nu(x)=\lambda A(x)/F(x).\label{ra:FA}
\end{align}
The expression for $j$ follows by integrating in $y$. The divergence theorem and the derivative of the average give
\begin{equation}\label{ra:system}
 xM'=x^2\nu F,\qquad -xF'=M+j,\qquad F(1)=p M(1),\qquad
 0\le j\le sM/3 .
\end{equation}
Hence $M(x)>0$ for $x>0$, and $M(x)/x^2\to\lambda/2$ as $x\downarrow0$.

\begin{lemma}\label{ra:mono}
For $0<t\le1$, the function $\nu$ is nondecreasing. For every $t>0$, the same potential satisfies the covariance inequality
\[
 \lambda\langle u^\rho(u-F)\rangle\le\nu\langle(u-F)^2\rangle .
\]
\end{lemma}
\begin{proof}
The covariance inequality is equivalent to $F\langle u^{\rho+1}\rangle\le A\langle u^2\rangle$. To prove it, we use the probability measure on a slice with density $u/F$ relative to its uniform measure. Since $\rho\le1$, the functions $u$ and $u^{\rho-1}$ are oppositely ordered, so their covariance in this measure is nonpositive.

For the first assertion,
\[
 -A'=\rho\langle u^{\rho-1}\sigma_1\rangle+(A-u_e^\rho)/x .
\]
By Lemma~\ref{moment} the first term is at most $\rho m\langle u^{\rho-1}\rangle$. For $\rho>0$ transverse concavity gives $u(x,x\zeta)\ge u(x,0)(1-\zeta)$, so
\[
 \rho\langle u^{\rho-1}\rangle\le u(x,0)^{\rho-1}
 \le A/F\le u_e^{\rho-1}.
\]
The bound on the first term is automatic for $\rho=0$. Thus $-A'\le (A/F)[m+(F-u_e)/x]=-(A/F)F'$, proving the monotonicity.
\end{proof}

\subsection{A differential inequality for the flux}

On $(0,1]$ we use the logarithmic derivative $\mathcal D=x\,d/dx$ and write
\[
 Z_0=M/F,\quad a_0=\mathcal D\log M,\quad
 z=\tfrac12(1+s/3)Z_0,\qquad A_0(z)=\frac{2(2+z)}{2+2z+z^2}.
\]
Thus $Z_0$ increases, $Z_0(1)=b$, $a_0=x^2\nu/Z_0$ and
$\mathcal D\log Z_0=a_0+Z_0+j/F$. We claim
\begin{equation}\label{ha:flux}
 a_0\ge A_0(z),\qquad
 (Z_0/x)'\ge \tfrac12(Z_0/x)^2 .
\end{equation}
Lemma~\ref{ra:mono} and \eqref{ra:system} give
\begin{align*}
 2M(x)-\mathcal D M(x)&\le
 \nu(x)\left(2\int_0^x y F(y)\dd y-x^2F(x)\right)\\
 &=\nu(x)\int_0^x y(M+j)(y)\dd y
 \le(1+s/3)\nu(x)\int_0^x y M(y)\dd y .
\end{align*}
Bounding $M(y)$ by $M(x)$ yields $a_0\ge2/(1+z)$. Since $z$ is increasing, we can now use $M(y)\le M(x)(y/x)^{2/(1+z(x))}$, which gives $2-a_0\le 2z a_0/(2+2/(1+z))$, the first claim. As $A_0(z)\ge 2-z\ge 2-Z_0$, we have $a_0+Z_0-1\ge\max(1,Z_0-1)\ge Z_0/2$, proving the other claim.

\subsection{Eliminating the potential}\label{ra:energy}

We use $dy\,dx$ on $T$ and $d\mu_0=dx/x$ on $(0,1]$. Put
\[
 W_v=X-\int M^2\dd\mu_0,\qquad W_b=bB-pM(1)^2,\qquad
 k(x,y)=\frac1y\int_0^y u(x,t')\dd t'-u(x,y).
\]
Here $k(x,x)=j(x)$. We apply \eqref{src:running} to $u$ and $u_x$ at fixed $x$, and to the trace at $x=1$. This gives
\begin{align}
 W_v&=\int_T k_x^2,\qquad W_b=b\int_0^1 k(1,y)^2\dd y,\notag\\
 \int_0^x k(x,y)^2\dd y
    &=\int_0^x(u(x,y)-F(x))^2\dd y\le x j(x)^2/3 .\label{ra:k}
\end{align}
Indeed, $k(x,y)/y=\int_0^1\zeta(-u_y)(x,\zeta y)\dd\zeta$ is nonnegative and nondecreasing in $y$ by transverse concavity.

Testing the equation with $u-F$ and using Lemma~\ref{ra:mono} and \eqref{ra:k} gives
\begin{equation}\label{ra:test}
 Y+\int_T(k_x^2-\nu k^2)+W_b\ \le\ \int M j\dd\mu_0 .
\end{equation}
The longitudinal derivative contributes $W_v-\int Mj\dd\mu_0$ by $-F'=m+j/x$, since $\int_0^x u_x\dd y=-M(x)$ and hence
\[
 \int_Tu_x(u_x-F')=X-\int_0^1M\Big(m+\frac jx\Big)\dd x
 =X-\int M^2\dd\mu_0-\int Mj\dd\mu_0 .
\]
The transverse derivative contributes $Y$, and the base contributes $bB-bF(1)^2=W_b$ because $F(1)=pM(1)$. The right side is at most $\int_0^1x\nu\langle(u-F)^2\rangle\dd x=\int_T\nu k^2$ by Lemma~\ref{ra:mono} and the first part of \eqref{ra:k}. We now put $w=m/F$. By \eqref{ra:system}
\[
 w'=\nu+w^2-\frac w x\left(1-\frac jF\right),\qquad w(1)=b.
\]
We expand $(k_x+wk)^2=k_x^2+w(k^2)_x+w^2k^2$ and integrate the middle term in $x$ from $y$ to $1$. The end $x=1$ gives $w(1)\int_0^1k(1,y)^2\dd y=W_b$, while the end $x=y$ gives $-\int_0^1w(y)j(y)^2\dd y=-\int Z_0j^2\dd\mu_0$ with $Z_0=xw=M/F$. The remaining volume term is $(w^2-w')k^2$, and $w^2-w'=-\nu+(w/x)(1-j/F)$. Completing the square along $y\le x\le1$ in this way gives
\begin{equation}\label{ra:complete}
 \int_T(k_x^2-\nu k^2)+W_b
 =\int_T(k_x+w k)^2+\int Z_0\big[j^2-(1-j/F)\langle k^2\rangle\big]\dd\mu_0 .
\end{equation}
Both \eqref{ra:test} and \eqref{ra:complete} hold for every $t>0$. They use only the covariance inequality of Lemma~\ref{ra:mono}, the identity for the average over a variable interval and the differential equations for $M,F$. When $t\le1$, transverse concavity gives $\langle k^2\rangle\le j^2/3$ in \eqref{ra:k}. Since $0\le j/F\le1$, the last integral in \eqref{ra:complete} is at least
$\int Z_0(2/3+j/(3F))j^2\dd\mu_0$.

Consequently,
\begin{equation}\label{ra:Y}
 Y\le\int \left(Mj-\frac{2M}{3F}j^2\right)\dd\mu_0,\qquad
 Y\ge\frac3s\int j^2\dd\mu_0 .
\end{equation}
The lower bound follows from $j=xV$ and Cauchy--Schwarz on each slice.

We also have
\begin{equation}\label{ra:W}
 W_v+\tfrac12W_b\ge\frac12\int Z_0 j^2\dd\mu_0 .
\end{equation}
Indeed, $w=Z_0/x$ satisfies $w(1)=b$ and $w'\ge w^2/2$ by \eqref{ha:flux}. We integrate the square of $k_x+wk/2$ on each interval $y\le x\le1$. The remaining volume term $(w'/2-w^2/4)k^2$ is nonnegative and the lower boundary contributes $w(y)j(y)^2/2$.

\subsection{Reduction to a scalar inequality}\label{art:multiplier}

Set $v=3j/(sM)\in[0,1]$. Write the term $-(3/s+7/2)Y$ as $-(6/s+7/2)Y+(3/s)Y$. We have $X=\int M^2\dd\mu_0+W_v$ and $bB=W_b+M(1)^2/b$. Moreover, $Mj=sM^2v/3$ and $Mj^2/F=s^2Z_0M^2v^2/9$. Applying the upper and lower bounds of \eqref{ra:Y} in this order and using \eqref{ra:W} gives
\begin{align}
 \mathcal I&=X+bB/2-(3/s+7/2)Y
 \ge\frac{M(1)^2}{2b}+\int M^2 P\dd\mu_0,\notag\\
 P&=(1-v)^2+s\left[-\frac76v+
  \left(\frac49+\frac{17s}{54}\right) Z_0 v^2\right].\label{ha:target}
\end{align}
The integrand may change sign, and we compensate for this by the derivative of a function $G=-sM^2C$ that vanishes at zero. Here $C$ has to exceed $7/24$ at $x=0$, and $sZ_0C$ has to stay below $1/2$ at $x=1$. We use the same rational function as in the flux estimate \eqref{ha:flux}, evaluated at a rescaled argument. Put
\[
 \xi=\frac{2s Z_0}3,\qquad B_0=1+\xi+\xi^2/2,\qquad
 C=\frac16A_0(\xi)=\frac{2+\xi}{6B_0},\qquad G=-sM^2 C .
\]
We will prove $\mathcal D G<M^2P$. Integration with respect to $\dd\mu_0$ then gives $\int M^2P\dd\mu_0>G(1)-G(0+)$. This suffices since $G(0+)=0$ and $sZ_0 C=(1-1/B_0)/2$. Indeed, $Z_0(1)=b$, so $M(1)^2/(2b)+G(1)>0$.

Write $d=1/s\ge1$. In terms of $\xi$ we have $Z_0=3d\xi/2$ and $z=(3d+1)\xi/4$. Define
\[
 E_0=-\xi B_0^2 C'(\xi)=\frac{\xi(2+4\xi+\xi^2)}{12},\qquad
 T_0=2C B_0^2-E_0=\frac{8+10\xi+4\xi^2+\xi^3}{12}.
\]
Since $\mathcal D\log M=a_0$ and $\mathcal D\log\xi=a_0+Z_0(1+sv/3)$, differentiation of $G$ gives
\[
 -\frac{\mathcal DG}{sM^2}=2a_0C+\xi C'(\xi)\big(a_0+Z_0(1+sv/3)\big)
 =\frac{a_0T_0-\frac32\xi(d+v/3)E_0}{B_0^2}.
\]
As $T_0>0$, \eqref{ha:flux} gives
\begin{align}
 \frac{M^2P-\mathcal D G}{sM^2}\ge J(d,\xi,v)
 &:=d(1-v)^2-\frac76 v+
 \left(\frac{2d}3+\frac{17}{36}\right)\xi v^2\notag\\
 &\quad+\frac{A_0(z)T_0-\frac32\xi(d+v/3) E_0}{B_0^2} .\label{ha:J}
\end{align}
At fixed $\xi,v$ the minimum over $d\ge1$ occurs at $d=1$. Indeed,
\[
 1+A'_0(z)=\frac{z^2(z^2+4z+6)}{(2+2z+z^2)^2}\ge0,
\]
so $A'_0(z)\ge-1$ and $(1-v)^2+2\xi v^2/3\ge2\xi/(3+2\xi)$, whence
\[
 \partial_d J\ge
 \frac{\xi(8+6\xi-\xi^3+2\xi^4)}{16(3+2\xi)B_0^2}\ge0 .
\]
For the last sign, if $\xi\ge1/2$ then $2\xi^4-\xi^3\ge0$, while for $0\le\xi<1/2$ we have $8-\xi^3>0$.

At $d=1$ we have $z=\xi$. To exploit $v\le1$, we subtract a nonnegative multiple of $1-v$ before completing the square. Define
\[
 c_0+c_1v+c_2v^2
 =2B_0\left[B_0^2 J(1,\xi,v)-\frac{(2-\xi)^2}{6}(1-v)\right].
\]
Here $c_2=2B_0^3(1+41\xi/36)>0$. Direct multiplication gives
\begin{align*}
 \frac{432}{B_0}(4c_0c_2-c_1^2)
  &=720+1744\xi+1336\xi^2+1984\xi^3+2444\xi^4+1972\xi^5\\
  &\quad+1922\xi^6+2792\xi^7+3052\xi^8+1968\xi^9+738\xi^{10}+123\xi^{11}.
\end{align*}
All coefficients are positive, so $J>0$, giving $\mathcal I>0$ and proving Theorems~\ref{re:ratio} and~\ref{thm:angle}. \hfill$\square$

\subsection{The layer at the base of a thin sector}\label{hp:layer}
For small $t$ the inequality $3Y\le s(X+bB/2)$ is sharp to leading order, because the minimizer is close to a radial function. We now estimate the difference of the two sides. It comes from a layer of width $t$ at the base, where the radial approximation cannot satisfy the Robin condition. The result improves the order of the curvature bound near zero and gives the correct power of the side count in the comparison of consecutive regular polygons. Here and in Section~\ref{hp:count} the letters $c,C$ denote positive absolute constants, which may change from one occurrence to the next.

\begin{lemma}\label{hp:thin}
There is an absolute constant $c_1>0$ such that for $0<t\le1$, $b>0$ and $1\le q\le2$
\[
 X+\frac{bB}2\ge\frac3s\Big(1+c_1\Big(t+\frac1b\Big)\Big)Y .
\]
\end{lemma}

\begin{proof}
Write $M_1=M(1)$, $I_0=\int M^2\dd\mu_0$, $W=W_v+W_b$ with the notation of Section~\ref{ra:energy}. We first show that
\begin{equation}\label{hp:mass}
 x^2 M_1\le M(x)\le8x^2M_1,\qquad I_0\le16M_1^2.
\end{equation}
By \eqref{ra:system}, $M'=\lambda xA$, and $A$ is nonincreasing because $u$ decreases along dilations. Hence $M(x)/x^2$ is nonincreasing, which gives the first inequality. Since $u\le1$, we also have $M(x)\le\lambda x^2/2$. Inserting the test function $1-x^2$ in the inequality that follows from the ground state representation gives $\lambda\le6$, as $u^{\rho-1}\ge1$. Therefore $-F'\le(1+s/3)\lambda x/2\le4x$, so $A\ge F\ge1/2$ on $[0,1/2]$ and $M_1\ge\lambda/16$. This proves the second inequality, and the third follows by integration.

The potential term in \eqref{ra:test} is at most half of $W$. To see this, put $P_0=\int_T\nu k^2$. We have $a_0=x^2\nu/Z_0\le2$ by the monotonicity of $M(x)/x^2$. By \eqref{ra:k} and the square completion preceding \eqref{ra:Y},
\[
 P_0\le\frac13\int a_0 Z_0 j^2\dd\mu_0
 \le\frac23\int Z_0 j^2\dd\mu_0\le W-P_0.
\]
We consider the defect
\[
 E_0=\int_T\left(-u_y-\frac{s y M(x)}{x^2}\right)^2 .
\]
Its cross term is $-2s\int Mj\dd\mu_0$ since $\int_0^x y(-u_y)\dd y=xj$. By \eqref{ra:test},
\[
 E_0=sY-2s\int Mj\dd\mu_0+\frac{s^2}3 I_0
 \le\frac{s^2}3 I_0-sY-sW.
\]
Consequently,
\begin{equation}\label{hp:defect}
 I_0-\frac3sY\ge\frac{3E_0}{s^2}+\frac{3W}{s}.
\end{equation}

If the right side of \eqref{hp:defect} were zero, $u$ would be constant on the slices because $W=0$, and it would have the derivative $-u_y=syM/x^2\ne0$ because $E_0=0$. We use this contradiction quantitatively in the layer $D_t=T\cap\{x>1-t/2\}$. Set $k_0=s y^2 M(x)/(3x^2)$, which is the value of $k$ when $-u_y$ is replaced by $s y M(x)/x^2$. The integral formula for $k$ gives
\[
 |k-k_0|^2\le\frac y3\int_0^y
 \left(-u_y(x,v)-\frac{s v M(x)}{x^2}\right)^2\dd v,\qquad
 \int_{D_t}|k-k_0|^2\le E_0/6 .
\]
Write $\sigma=1/(bt)$. At fixed $y$, Cauchy--Schwarz gives
\[
 k(x,y)^2\le\Big(\frac1b+1-x\Big)\left(b k(1,y)^2+\int_y^1 k_x(v,y)^2\dd v\right).
\]
Integrating first in $x$ on the layer gives $\int_{D_t}k^2\le s(1+\sigma)W$. By \eqref{hp:mass}, $k_0\ge sy^2M_1/3$, and so $\int_{D_t}k_0^2\ge c\,s^2tM_1^2$. Together with \eqref{hp:defect} we get
\[
 c\,s^2tM_1^2\le2\int_{D_t}|k-k_0|^2+2\int_{D_t}k^2\le C(1+\sigma)\big(E_0+sW\big)\le Cs^2(1+\sigma)\Big(I_0-\frac3sY\Big).
\]
Now $X\ge I_0$ and $bB\ge M_1^2/b=\sigma tM_1^2$, so
\[
 X+\frac{bB}2-\frac3sY\ge\Big(\frac c{1+\sigma}+\frac\sigma2\Big)tM_1^2\ge c(1+\sigma)tM_1^2=c\Big(t+\frac1b\Big)M_1^2 .
\]
By \eqref{hp:mass} and \eqref{hp:defect} we have $\frac3sY\le I_0\le16M_1^2$, which completes the proof.
\end{proof}

\paragraph{A common bound for $0<t\le1$.}
Lemma~\ref{hp:thin} and Theorem~\ref{re:ratio} show that there is an absolute constant $c_2\in(0,1]$ with
\begin{equation}\label{hp:bound}
 r\le\frac{s}{3+L},\qquad L=\max\Big\{\frac{9s}2,\ s+\delta\Big\},\quad \delta=c_2\Big(t+\frac1{1+b}\Big)\qquad (0<t\le1).
\end{equation}
In the lower bound on $N$ following Theorem~\ref{re:ratio} we substitute this estimate. It gives
\[
 \frac{a_Z''(h)}{a_Z(h)}\ge
 \frac{(1+s)(6L-26s+2L^2-10sL+4s^2)}{4(3+L)^2}.
\]
The polynomial in parentheses equals $s(1-s/2)\ge s/2$ at $L=9s/2$, and its derivative in $L$ is at least $6$ for $L\ge9s/2$. If $\delta\ge7s$, then $L-9s/2\ge\delta/2$ and the polynomial is at least $3\delta$. Otherwise it is at least $s/2\ge\delta/14$. Since $L$ is bounded, we obtain
\begin{equation}\label{hp:thincurv}
 \frac{a_Z''(h)}{a_Z(h)}\ge c\Big(t+\frac1{1+b}\Big)\qquad(0<h\le\pi/2).
\end{equation}

\section{Curvature beyond a right angle}\label{gc:all}
We now treat openings between $\pi/2$ and $\pi$.

\begin{theorem}\label{gc:mainthm}
For every $\alpha,Z>0$ and $1\le q\le2$, one has $a_Z''(h)>0$ for $\pi/2\le h<\pi$.
\end{theorem}

For wide openings we improve the weighted estimate of Section~\ref{an:response} by adding a vector field tangent to all three sides of the half triangle. The horizontal component of its cross term cancels. To estimate the remaining moments, we keep the value at the corner in a Rellich--Pohozaev identity for the vertical dilation and combine it with bounds on the horizontal flux. The last step uses two polynomials of degree six in one variable.

\subsection{Reduction to the half triangle}\label{gc:response}

In the proof for $\pi/2\le h<\pi$ we use $N=\sin^2h\,a_Z''(h)/a_Z(h)$ and put
\[
 t=\tan(h/2),\qquad s=t^2\ge1,\qquad e=1/s,\qquad
 w=\cos h=\frac{e-1}{e+1}.
\]
We scale lengths by $\ell=\sqrt{a_Z(h)/t}$ and set $b=\alpha\ell$. By symmetry the minimizer $u$ is determined on the right half triangle
\[
 D=\{(x,y):0<x<1,\ 0<y<tx\}.
\]
We use the ordinary Euclidean derivatives in these coordinates. Put $\int=\frac1t\int_D$ and $\int_b=\frac1t\int_{\{x=1\}\cap\partial D}$, both with Euclidean measure. Integrals with explicit limits are ordinary one-dimensional integrals. For the quadratic forms
\[
 X(v)=\int v_x^2,\quad Y(v)=\int v_y^2,\quad B(v)=\int_b v^2,\qquad
 Q(v)=X(v)+Y(v)+bB(v)
\]
omit $u$ when evaluating at $u$ and use two arguments for polarization. We normalize $u(0,0)=1$. The equation is
\[
 Q(u,v)=\lambda\int u^{q-1}v,\quad\lambda>0,
 \qquad D_0=X+Y+bB/2,\qquad r=Y/D_0 .
\]
The two rays have Neumann conditions, and the minimizer is positive on the closure, with bounded Hessian and smooth on the open sides. Put
\[
 P=u^2,\qquad p=-\nabla\log u,\qquad S=Dp .
\]
The logarithmic gradient and its derivative satisfy
\begin{align}
 &S\ge0,\qquad S_{12}\le0,\qquad
 0\le p_2/t\le (y/(tx))p_1\le p_1\le bx,\label{gc:signs}\\
 &p_2(x,0)=0,\qquad p_2(x,tx)=t p_1(x,tx),\qquad
 p_1(1,y)=b,\qquad \int P\tr S=2D_0 .\label{gc:trace}
\end{align}
Positive definiteness of $S$ follows from Theorem~\ref{pc:result}. The direction inequalities \eqref{sign} hold for all $t>0$, as their proofs show. The trace integral follows from $\tr S=\lambda u^{q-2}+|p|^2$. It remains to prove $S_{12}\le0$.

\paragraph{The mixed derivative.}
Let $v=-\log u$, $\epsilon=2-q$, $W=\lambda u^{-\epsilon}$ and $\omega=\arctan t\ge\pi/4$. The mixed derivative is zero on $x=1$ and $y=0$ by the constant normal derivatives. At the two acute corners the Hessian is a multiple of the identity, since the two nonorthogonal side normals are eigenvectors. In the interior, differentiating $\Delta v=W+|\nabla v|^2$ twice and using $(S^2)_{12}=(\tr S)S_{12}$ gives
\[
 (-\Delta+2p\cdot\nabla+2\tr S+\epsilon W)S_{12}
      =-\epsilon^2 W p_1p_2\le0 .
\]
A positive maximum can therefore occur only on the open sloping side. We use the tangent $\tau=(\cos\omega,\sin\omega)$ and the outward normal $\nu=(-\sin\omega,\cos\omega)$. Write $A=v_{\tau\tau}$ and $B_1=v_{\nu\nu}$ there. Since $v_\nu=0$, its two tangential derivatives vanish and $v_{\nu\nu\nu}=\partial_\nu\Delta v=0$. Thus
\[
 S_{12}=\tfrac12\sin(2\omega)(A-B_1),\qquad
 \partial_\nu S_{12}=\cos(2\omega)\partial_\tau B_1 .
\]
At the maximum $A>B_1$, so $A>0$ by the positive trace. Also $\partial_\tau A=\partial_\tau B_1$, whence
\[
 2\partial_\tau B_1=\partial_\tau(\tr S)=(\epsilon W+2A)v_\tau\ge0.
\]
As $\cos(2\omega)\le0$, this contradicts the strictly positive outward derivative required by the boundary point lemma. This proves \eqref{gc:signs}.

We use the tangent space $\EE$ and forms $L,J,\RR$ of Section~\ref{part:curvature}. Equation~\eqref{N} holds with $D_0$ in place of $D$, since the factor $1/t$ in the integrals accounts for the change to $(x,y/t)$ and the Robin parameter $b$ still varies with $h$.

\subsection{A tangential correction}\label{gc:field}

A vector field that is tangent to the three sides gives an identity that can be added to the formula for $J$ before Cauchy--Schwarz is applied. For a $C^1$ function $g$ of $p$ with values in $\mathbb R^2$, let $G=D_p g$. Suppose $g(p(x,y))$ is tangent to each side of $D$. Write $C_0=\operatorname{diag}(-r,2-r)$. For every real $\eta$ we claim
\begin{equation}\label{gc:correct}
 \RR\le\int P |C_0p-\eta g|^2+
 \frac1{2q}\int P\tr\big(S(\eta G-rI)^\top(\eta G-rI)\big) .
\end{equation}

For smooth $v\in\EE$ vanishing near the corners we use $H,E$ from \eqref{re:neumann}--\eqref{re:E} with weight $f=P$. The identities and coercivity of Section~\ref{an:response} give
\begin{equation}\label{gc:J}
 \begin{split}
 L(v)&\ge\int P\left(|E|^2+\tfrac q2\tr(S H^2)\right),\\
 J(v)&=-\int P C_0p\cdot E+\tfrac r2\int P S:H .
 \end{split}
\end{equation}
Here $A:B=\tr(A^\top B)$. Since $H\nu$ is normal on each open side and $D_{(x,y)}g=G S$,
\[
 2\int P g\cdot E=\int P\,H:(G S).
\]
The boundary terms on excised arcs tend to zero by boundedness of the fields and $H$ as in Section~\ref{an:response}. Consequently,
\[
 J(v)=-\int P(C_0p-\eta g)\cdot E
       -\tfrac12\int P\,\tr\big(S(\eta G-rI)^\top H\big).
\]
Cauchy--Schwarz using the matrix seminorm $A\mapsto|A S^{1/2}|$ in Frobenius norm yields \eqref{gc:correct}, also for semidefinite $S$. Smooth functions vanishing near the vertices are dense in the constrained space, as in Section~\ref{an:response}, by logarithmic cutoffs and a correction with one interior test function.

\paragraph{Choice of field.}
In the variables $\zeta$ and $\tau$ below, the sides $y=0$, $x=1$ and $y=tx$ correspond to $\tau=0$, $\zeta=1$ and $\zeta=\tau$, by \eqref{gc:trace}. We choose a cubic polynomial that satisfies the three tangency conditions and whose second component agrees with $p_2$ up to terms of third order. Set
\begin{equation}\label{gc:g}
 \begin{split}
 \zeta&=p_1/b,\qquad \tau=p_2/(bt),\qquad
 0\le\tau\le\zeta\le1,\qquad \chi_0(\tau)=\tau(1+\tau),\\
 g&=\binom{b(1-\zeta)\chi_0(\tau)}{p_2(1-\tau^2)},\qquad
 G=\begin{pmatrix}
  -\chi_0(\tau)&(1-\zeta)(1+2\tau)/t\\
  0&1-3\tau^2
 \end{pmatrix}.
 \end{split}
\end{equation}
On the sloping side $\zeta=\tau$, so $g_2=tg_1$. On $y=0$ we have $g_2=0$ and on $x=1$ we have $g_1=0$. These are the three required tangencies.

\subsection{Integrals over the triangle and along the sloping side}\label{gc:norm}

Let $f=u(x,tx)$, $p_e=p_1(x,tx)$ and $\tau_e=p_e/b$. Define
\[
 Y_j=\int P p_2^2\tau^j,\qquad E_j=\int_0^1 f^2 p_e\tau_e^j\dd x,\qquad
 K_x=\int P p_1 g_1 .
\]
Thus $Y_0=Y$. Since $\partial_x g_1=-\chi_0 S_{11}+G_{12}S_{21}\le0$, integration in $x$ yields
\[
 0\ge \int P\partial_xg_1=2K_x-E_0+E_2,\qquad 0\le K_x\le E_0/2 .
\]
Tangency and $1-\zeta\le1-\tau$ give respectively
\begin{align}
 \int P\tr(G S)&=2\int P p\cdot g=2(K_x+Y-Y_2),\label{gc:cross}\\
 \int P |g|^2&\le(1+e)(Y-2Y_2+Y_4).\label{gc:normg}
\end{align}
We next prove
\begin{equation}\label{gc:Z}
 Z_g:=\int P\tr(S G^\top G)
 \le (2+81e/32)Y-4Y_2+\tfrac{18}5Y_4+
           (5/4+81e/64)E_0 .
\end{equation}
Integrating $\partial_y(p_2\tau^j)$ gives $(j+1)\int P\tau^j S_{22}=2Y_j+E_j$ by \eqref{gc:trace}. Thus the second row of $G$ contributes
\[
 \int P(1-3\tau^2)^2 S_{22}
   =2Y-4Y_2+\tfrac{18}5Y_4+E_0-2E_2+\tfrac95 E_4 .
\]
For the first row we use
\begin{align*}
 \chi_0^2 S_{11}-2\chi_0 G_{12} S_{12}
    &=-\partial_x\big[b(1-\zeta)\chi_0^2\big],\\
 G_{12}^2 S_{22}&\le (81e/64)S_{22}.
\end{align*}
For the second bound we maximize $(1-\tau)(1+2\tau)$ on $[0,1]$. The integral of the first expression against $P$ is at most
\[
 \int_0^1 f^2 b(1-\tau_e)\chi_0(\tau_e)^2\dd x
 =E_1+E_2-E_3-E_4
\]
since $\partial_x P\le0$ and the base term vanishes. The two boundary polynomials sum to
\[
 1+\tau_e-\tau_e^2-\tau_e^3+\tfrac45\tau_e^4\le 5/4 .
\]
Adding $(81e/64)(2Y+E_0)$ gives \eqref{gc:Z}. The estimate on the sloping side includes the mixed term with $S_{12}$.

\subsection{Cancellations in the estimate}\label{wa:cancel}

We take $\eta$ with $0<\eta\le1/3$. In \eqref{gc:correct} increase $1/(2q)$ to $1/2$ before expanding the matrix square. The sum of the two linear terms in $\eta$ is $-2\eta\int P[C_0p\cdot g+r\,p\cdot g]$ by \eqref{gc:cross}, and $C_0+rI=\operatorname{diag}(0,2)$. The terms with $p_1g_1$ therefore cancel, and $\int Pp_2g_2=Y-Y_2$. The sum becomes
\[
 -2\eta\int P C_0p\cdot g
   -\eta r\int P\tr(GS)=-4\eta(Y-Y_2)
\]
by \eqref{gc:cross}. At order zero use $X+Y=D_0-bB/2$ and $\int P\tr S=2D_0$. The sum is
\[
 r^2(X+Y)+4(1-r)Y+r^2D_0
    =(4r-2r^2)D_0-r^2 bB/2 .
\]
At order two \eqref{gc:normg} and \eqref{gc:Z} give the coefficient at most
\[
 (2+145e/64)Y-(4+2e)Y_2
       +(14/5+e)Y_4+(5/8+81e/128)E_0 .
\]
Thus the term $r^2 bB$ in \eqref{N} cancels as well.

We use the parameters
\[
 \eta=\frac1{3(1+e)},\qquad r_*=\frac3{4(3+2e)},\qquad
 a_*=1-2(1+e)r_*^2>0 .
\]
Since $1-w=2/(1+e)$ and $(1+e)w=e-1$, multiplication of \eqref{N} by $(1+e)/2$ gives
\[
 \frac{1+e}2ND_0=D_0-(1-e)Y-(1+e)\Big(\mathcal R+\frac{r^2bB}2\Big).
\]
We insert the estimates of the three orders in $\eta$ for $\mathcal R$ and use $rD_0=Y$. The only remaining term that is quadratic in $r$ is $2(1+e)r^2D_0$. By $2r^2D_0\ge4r_*Y-2r_*^2D_0$ the result is
\begin{equation}\label{wa:H}
 \mathcal H:=\frac{1+e}2\,N D_0
 \ \ge\ a_*D_0-B_0 Y-C_2Y_2-C_4Y_4-D_b E_0,
\end{equation}
where
\begin{align*}
 B_0&=5+3e-(1+e)\big[4r_*+4\eta-(2+145e/64)\eta^2\big],\\
 C_2&=(1+e)\big[4\eta-(4+2e)\eta^2\big],\qquad
 C_4=(1+e)(14/5+e)\eta^2,\\
 D_b&=(1+e)(5/8+81e/128)\eta^2.
\end{align*}
We will use the bounds
\begin{equation}\label{wa:three}
 \frac{B_0}{a_*}\le B_*=\frac{10}3+\frac{47}{16}e,\qquad
 \frac{C_2/2+3C_4/20}{a_*}\le C_*=\frac{47}{80},\qquad
 \frac{D_b}{a_*}\le D_*=\frac2{25}.
\end{equation}
To check them, we multiply the three differences after clearing $a_*$ by $1152$, $28800$, $28800$ respectively, each times $(1+e)(3+2e)^2$. In order, the results are
\begin{align*}
 &288+807e+98e^2-743e^3-288e^4,\\
 &5949-798e-2651e^2+1760e^3,\qquad
 144+975e+1972e^2+1116e^3 .
\end{align*}
For $0\le e\le1$ the first polynomial equals
$288(1-e^4)+e(807-743e^2)+98e^2>0$.
The other two are at least $5949-798-2651=2500$ and $144$, respectively.

\subsection{The flux on a slice}\label{wa:slice}
We keep the coordinates and measure of Section~\ref{gc:response}. Use $\langle\cdot\rangle$ for the mean over $0<y<tx$ at fixed $x$, $\rho=q-1$ and $X_*=X+bB/2$.
Let $\mathcal D=x\,\dd/\dd x$ and put
\begin{align*}
 F&=\langle u\rangle,\quad f=u(x,tx),\quad M=x\langle-u_x\rangle,\quad
 l=f/F,\quad z=1-l,\quad V=\langle u^2\rangle/F^2-1,\\
 Z_0&=M/F,\quad k=sZ_0,\quad a=\mathcal D\log M,\quad
 d=s x p_1(x,tx),\quad m=d/k,\quad \nu=\lambda\langle u^\rho\rangle/F.
\end{align*}
Also $0\le m\le1$ since $Z_0/x$ is the mean of $p_1$ with density proportional to $u$ and $\partial_y p_1=S_{12}\le0$. Integration on the moving slices, with $u_y=t u_x$ on the sloping side $y=tx$, gives
\begin{align}
 \mathcal D M&=x^2\nu F,\quad -\mathcal D F=M+zF,\quad
 -\mathcal D\log f=(1+e)d,\quad M(1)=bF(1),\notag\\
 \mathcal D z&=l\big((1+e)d-Z_0-z\big),\quad
 \mathcal D\log k=a+Z_0+z,\quad
 \mathcal D\log(MF)=a-Z_0-z .\label{fd:sys}
\end{align}
As $x\downarrow0$, $M/x^2\to\lambda u(0,0)^\rho/2$, $a\to2$ and $z,Z_0\to0$. We have
\begin{equation}\label{fd:z}
 0\le z\le k/3,\qquad 0<a\le2 .
\end{equation}
Indeed, $F-f=\langle-y u_y\rangle\le \langle (y^2/x)(-u_x)\rangle\le sM/3$ by opposite ordering of $y^2$ and $p_1 u$. Also $\langle u^\rho\rangle$ is nonincreasing by monotonicity along rays.

In the probability measure with density proportional to $u$ on the slice, $p_1$ and $u^{\rho-1}$ are oppositely ordered. It follows that
\[
 \langle -u_x u^{\rho-1}\rangle\le\frac M{xF}\langle u^\rho\rangle.
\]
Since $f^{\rho-1}\ge\langle u^\rho\rangle/F$, we find
\[
 -\mathcal D\langle u^\rho\rangle
 =\rho x\langle -u_xu^{\rho-1}\rangle+\langle u^\rho\rangle-f^\rho
 \le(Z_0+z)\langle u^\rho\rangle,
 \qquad \mathcal D\nu\ge0 .
\]

\subsubsection{An inverse function}\label{sh:inverse}

For $c>0$ we define $Z(c)=1-c/(\exp c-1)$, which is strictly increasing from $0$ to $1$. We will use
\begin{equation}\label{sh:1d}
 2z+\frac{2z^2}3\le c(z)\le2z+\frac{2z^2}{3(1-z)}
 \qquad (0\le z<1),
\end{equation}
where $c(z)$ is the inverse extended by continuity. Indeed, $Z'=(1-Z)(1-Z/c)$, so
$c'=c/((1-z)(c-z))$. We have $c(z)>z$ for $z>0$. For example, $Z<c$ follows from $\exp c<1/(1-c)$ for $0<c<1$, and is immediate for $c\ge1$.

For each bounding function $D(z)$ in \eqref{sh:1d}, in order, the residual $(1-z)(D-z)D'-D$ equals
\[
 -\frac{8z^3(z+2)}9,\qquad
 \frac{4z^3(2-z)}{9(1-z)^2}.
\]
They have opposite signs on the open interval, and both candidates exceed $z$ there. As the right side of the inverse equation decreases in $c$, a violation would be strictly decreasing from zero on each component of the set where it is positive. This proves \eqref{sh:1d}.

\subsubsection{The logarithmic derivative of the flux}
Put
\[
 J_0(z)=\frac{6-4e}{9}\,z+\frac{z^3}3,\qquad
 T=a+Z_0.
\]
We claim
\begin{equation}\label{wa:flux}
 T\ge 2-J_0(z)+e k/3 .
\end{equation}
The tangent to $\log u$ at the sloping side gives
\[
 F/f\le\int_0^1\exp(d(1-r))\dd r=(\exp d-1)/d
\]
with the usual limiting value at $d=0$. Hence $d\ge c(z)\ge2z+2z^2/3$ by \eqref{sh:1d}. Write $D_e=(1+e)(2z+2z^2/3)-z$. It follows that
\[
 \mathcal D z\ge l(D_e-Z_0).
\]
Set $w_0=z-J_0(z)\ge0$ and $G_0=a+2Z_0/3+J_0(z)-2$. Since $a=x^2\nu/Z_0$ and $\mathcal D\nu\ge0$,
\[
 \mathcal D a\ge a(2-\mathcal D\log Z_0),\qquad
 \mathcal D\log Z_0=2+G_0+Z_0/3+w_0.
\]
As $J_0'>0$, these inequalities yield
\begin{align*}
 \mathcal D G_0+(a-\tfrac23 Z_0)G_0\ \ge\
 &Z_0\left(\tfrac43-\tfrac a3-lJ_0'(z)\right)
       +\tfrac23Z_0(Z_0/3+w_0)\\
 &+lJ_0'(z)D_e-a w_0 .
\end{align*}
On $G_0\le0$ we have $a\le2-J_0$. Also $lJ_0'\le2/3$ since $z(1-z)\le1/4$. Dropping $2Z_0w_0/3$ and using $Z_0=e k\ge3e z$, we can bound the right side below by
\begin{align*}
 &3e z(2/3-lJ_0')+2e^2z^2+lJ_0'D_e-(2-J_0)w_0\\
 &\quad=\frac{z^3(1-z)(z^2+7z+11)}9
 +\frac{e z^2}{27}(38-31z+53z^2-18z^3)\\
 &\qquad\quad+\frac{2e^2z}{81}(18+43z+12z^2)\ \ge0 .
\end{align*}
The integrating factor $\exp\int_1^x(a-2Z_0/3)\dd\log x$ tends to zero at the origin since $a\to2$. Its product with $G_0$ would be nondecreasing from zero on any component of $\{G_0<0\}$, which is impossible. This proves \eqref{wa:flux}.

\subsection{Variance and energy}

Put
\[
 \mathcal I(G)=\int_0^1 MF G\dd\log x,\quad T=a+Z_0,\quad L=l(z+V).
\]
The following slice estimate gives
\begin{equation}\label{fd:v}
 0\le V\le V_*=\frac{z^2}{3(1-z)}.
\end{equation}
We include the proof, since the estimate is used up to the sloping side.
\begin{lemma}\label{fd:var}
Let $f$ be a continuous positive nonincreasing log-concave function on $[0,1]$, with mean $F$, endpoint $f_e=f(1)$ and $\delta=1-f_e/F$. Then
\[
 \frac{f_e}{F}\int_0^1(f-F)^2\dd z
 \le \tfrac13(F-f_e)^2 .
\]
\end{lemma}
\begin{proof}
We normalize $f_e=1$, and suppose $F>1$, since the constant case is immediate. Choose the unique $b_0>0$ with $F=(e^{b_0}-1)/b_0$. Write $f_*(z)=\exp(b_0(1-z))$. The concave function $\log f-\log f_*$ vanishes at 1, so its nonnegative set is an interval containing 1. As the means agree, $f-f_*$ has sign first nonpositive and then nonnegative, allowing equality. Multiplication by the nonincreasing $f+f_*$ and integration give $\int f^2\le\int f_*^2$, so the variance is at most
$F((e^{b_0}+1)/2-F)$.
Dividing by $F^2$ gives the bound $b_0/2-\delta$. Since $b_0=c(\delta)$, the upper bound in \eqref{sh:1d} proves the lemma.
\end{proof}

\subsubsection{A pair of energy estimates}
We claim
\begin{equation}\label{fd:energy}
 2X_*\ge\mathcal I(T(1+V)-L),\qquad Y\le\mathcal I(L).
\end{equation}
Write
\[
 K(x,y)=\frac1y\int_0^y u(x,v)\dd v-u(x,y),\qquad
 \mathcal W=\int K_x^2+\frac b2\int_b K^2,\qquad w_0=Z_0/x .
\]
Then $K(x,tx)=zF$ and $\langle K^2\rangle=F^2 V$ by differentiating $y$ times the square of the running mean. The analogous identity for $u_x$ gives
\[
 X_*=\int_0^1 M^2\dd\log x+bF(1)^2/2+\mathcal W .
\]
On $[0,y]$ the mean $P_*$ of $p_1$ with weight $u$ is at least $w_0$ and at least $p_1(x,y)$ by monotonicity. Thus $-K_x=P_*K+(P_*-p_1(x,y))u\ge w_0 K\ge0$. Since $w_0(1)=b$ and $x^2w_0'=Z_0(T+z-1)$, integration of $2K_x^2\ge-w_0\partial_x(K^2)$ in $x$ gives
\[
 2\mathcal W\ge\mathcal I(z^2+(T+z-1)V).
\]
The sloping side contributes $\int_0^1 w_0 z^2F^2\dd x$. Substituting $bF(1)^2=\mathcal I(a-Z_0-z)$ proves the first bound.

For the second bound we apply \eqref{ra:test} and \eqref{ra:complete} in coordinates $(x,y/t)$. Here $j=Fz$, $1-j/F=l$, $\langle K^2\rangle=F^2V$. Dropping the nonnegative square gives $Y\le\mathcal I(z-z^2+lV)=\mathcal I(L)$.

\subsection{The two moments and the corner term}\label{wa:mom}

Write $p_e=p_1(x,tx)$ and $\tau_e=p_e/b$ as before. Then $m=xp_e/Z_0$ and $\tau_e\le xm$ since $Z_0\le bx^2$ by \eqref{gc:signs}. We have
\[
 E_0=\mathcal I(l^2m).
\]
At fixed $y$, both $u$ and $p_2$ are nonincreasing in $x$. We parametrize such segments by their left endpoints $(x,tx)$. For $j=2,4$ we obtain
\[
 Y_j\le\int_0^1(1-x)f^2 t^2 p_e^2\tau_e^j\dd x
 \le\mathcal I\big(l^2 k m^{j+2}x^{j-1}(1-x)\big).
\]
Estimating the moments jointly, we get
\begin{equation}\label{wa:joint}
 2(C_2Y_2+C_4Y_4)\le a_* C_* \,\mathcal I(l^2 k m^2).
\end{equation}
Indeed, $0\le m\le1$ and by \eqref{wa:three} it suffices that
\[
 x(1-x)(C_2+C_4 x^2)\le C_2/4+3 C_4/40 .
\]
We divide by $C_2>0$. Since $C_4/C_2=(5e+14)/(10(5e+4))\le7/20$, it suffices to check the ratios $0$ and $7/20$. At zero the bound is immediate. At $7/20$ we multiply the difference by $800$ and put $y=x-1/2$. The result is
\[
 280 y^4+280 y^3+800 y^2-70y+7/2>0,
\]
since $y\ge-1/2$ and $660y^2-70y+7/2>0$.

\subsubsection{Vertical dilation and the corner}
Let $Q(u,\varphi)=\int\nabla u\cdot\nabla\varphi+b\int_b u\varphi$. The bounded Hessian allows testing by $y u_y$. Vertical integration gives
\begin{align*}
 2Q(u,yu_y)
 &=2Y-Q+(1+s)\int_0^1 x f^2 p_1(x,tx)^2\dd x+b f(1)^2\\
 &=\frac{2\lambda}q\int_0^1 x f^q\dd x-\frac2q Q .
\end{align*}
At $y=tx$ the squared gradient is $(1+s) f^2p_1(x,tx)^2$ and the factor $tx$ is divided by $t$. At the base $\int_b 2uy u_y=f(1)^2-B$.

We need the sharpened source inequality
\begin{equation}\label{fd:source}
 2f^q-(2-q)\langle u^q\rangle\le q l^2 F\langle u^\rho\rangle .
\end{equation}
For $R=u/F\ge l$ we define $g(R)=(2-q)R^q+q l^2 R^\rho$. On this range
$g''(R)=(2-q)q\rho R^{\rho-2}(R-l^2)\ge0$.
Thus $\langle g(R)\rangle\ge g(1)\ge2l^q$, where the last step is the tangent bound for $(l^2)^{q/2}$. This proves \eqref{fd:source} even at both endpoints.
We obtain the estimate with its endpoint term,
\begin{equation}\label{fd:vir}
 2Y\le\mathcal I\big(l^2[a-(1+e)k m^2]\big)-b f(1)^2 .
\end{equation}

\subsection{Eliminating the derivative on the sloping side}\label{wa:elim}

Let
\[
 \beta=\tfrac{11}{12},\qquad \sigma=\tfrac{15}8,\qquad
 c_*=\beta+\sigma e,\qquad W_*=2B_*-1-2c_* .
\]
Here $\beta$ is a scalar and $B_*-1>c_*$. We apply \eqref{wa:three} and \eqref{wa:joint} to \eqref{wa:H}, with $D_0=X_*+Y$ and $E_0=\mathcal I(l^2m)$, to find
\[
 \frac{2\mathcal H}{a_*}\ge 2X_*-2(B_*-1)Y
     -\mathcal I\big(l^2(C_*k m^2+2D_*m)\big).
\]
We use \eqref{fd:energy} for $2X_*-2(B_*-1-c_*)Y$ and \eqref{fd:vir} for $-2c_*Y$. The result is at least
\begin{align*}
 &\mathcal I\Big[T(1+V)-W_* L
 +l^2\big(-c_*a+[c_*(1+e)-C_*]k m^2-2D_*m\big)\Big]\\
 &\hspace{54mm}{}+c_* b f(1)^2 .
\end{align*}
The last term gives the integral of a total derivative. From \eqref{fd:sys} and $M(1)=bF(1)$,
\[
 b f(1)^2=\mathcal I\Big[l^2\big(T+z-2(1+e)k m\big)\Big].
\]
Indeed, $\mathcal D(MF l^2)$ divided by $MF$ is the displayed integrand. By \eqref{fd:sys} it equals
$l^2(a-Z_0-z)-2l\,\mathcal Dz=l^2\big(a+Z_0+z-2(1+e)d\big)$, and $d=km$. We replace $(c_*-\beta)b f(1)^2$ in this way and drop the positive remainder. Since $a=T-ek$, we get
\begin{align}
 \frac{2\mathcal H}{a_*}>&\ \mathcal I\Big[
 (1+V-\beta l^2)T-W_*L
      +l^2\big(\sigma e z-2D_*m+k M_*\big)\Big],\label{wa:before}\\
 M_*={}&[c_*(1+e)-C_*]m^2-2\sigma e(1+e)m+c_*e.\notag
\end{align}

Put $K=M_*+(1-\beta)e/3$. This quadratic in $m$ has positive leading coefficient and nonpositive discriminant, since
\begin{equation}\label{wa:K}
 -4320\,\operatorname{disc}_m K=e(5372-4525e-450e^2)\ge0 .
\end{equation}
We substitute \eqref{wa:flux} into \eqref{wa:before}. The coefficient of $k$ is now $e(1+V-l^2)/3+l^2 K\ge0$, so we can use $k\ge3z$ from \eqref{fd:z}. Dropping $3z l^2 K$ and using $m\le1$ eliminates the derivative on the sloping side.

\subsection{The last scalar inequality}\label{wa:poly}
Set
\[
 T_*=2-J_0(z)+e z=2-2z/3-z^3/3+13e z/9 .
\]
It suffices to prove
\begin{align}
 R(V,e):={}&(1+V-\beta l^2)T_*-W_*l(z+V)\notag\\
 &{}+l^2\left[(\sigma-1+\beta)e z-2D_*\right]>0
 \qquad(0\le z<1).\label{wa:last}
\end{align}
If $T_*\ge W_*l$, then $T_*\ge1+l$ gives
\[
 R(V,e)\ge l\big[(1-\beta l)(1+l)-2D_* l\big]>0.
\]
The bracket is concave in $l$ and positive at $0,1$. Otherwise, $R$ is decreasing in $V$, so we set $V=z^2/(3l)$ by \eqref{fd:v}. The resulting expression is affine in $e$, and it suffices to consider $e=0,1$.

Write $z=r/(1+r)$ with $r\ge0$ and let
\[
 P_e(r)=900\cdot6^e(1+r)^5 R(z^2/(3l),e)\qquad(e=0,1).
\]
Expanding gives
\begin{align*}
 P_0(r)&=6+118r+418r^2+1531r^3+2100r^4+1450r^5+300r^6,\\
 P_1(r)&=36-442r+508r^2+15211r^3+28650r^4+20475r^5+4400r^6 .
\end{align*}
Both are strictly positive, since $18+18+15000r^3\ge 3(18^2\cdot15000)^{1/3}r\ge500r$. This proves \eqref{wa:last} and hence $\mathcal H>0$. Thus $a_Z''(h)>0$ throughout the wide range. \hfill$\square$

\subsection{A uniform lower bound}\label{wa:margin}
The proof also gives a lower bound that does not depend on the Robin parameter and the exponent. We return to $r=Y/D_0$. In \eqref{wa:H} we dropped the term $2(1+e)D_0(r-r_*)^2$, and in passing to \eqref{wa:before} the term $(a_*B_*-B_0)Y$. The first polynomial after \eqref{wa:three} is positive for $0\le e\le1$, so $a_*B_*-B_0\ge\delta$ with an absolute constant $\delta>0$. If we keep both terms, we get
\[
 N\ge4(r-r_*)^2+\delta r .
\]
Since $r\ge0$ and $r_*\ge3/20$, the right side is at least an absolute constant $c_0>0$. Hence
\begin{equation}\label{wa:all}
 \frac{a_Z''(h)}{a_Z(h)}\ge\frac{c_0}{\sin^2h}\ge\frac{c_0}4\tan^2\frac h2\qquad(\pi/2\le h<\pi).
\end{equation}

\section{The polygon inequality and the gap between side counts}\label{part:end}
We combine the preceding sections to prove Theorem~\ref{art:B} and the part $1\le q\le2$ of Theorem~\ref{art:A}, and then prove Theorem~\ref{art:C}.

Fix $\alpha,Z>0$ and $1\le q\le2$. Theorems~\ref{thm:angle} and \ref{gc:mainthm} give $a_Z''>0$ on $(0,\pi)$. The first derivative is positive up to $\pi/2$ and strictly increasing, proving \eqref{T:convex}. For every $0<\gamma,h<\pi$ we therefore have
\[
 K_\gamma(h)\le a_Z(h)
\]
with equality only at $h=\gamma$. For any triangle $D$ with opening $h$ and $0<|D|\le K_\gamma(h)$, Theorem~\ref{sk:main} and strict decrease of the mean energy in area give
\[
 H(D)\ \ge\ H(I(h,|D|))\ \ge\ H(I(h,a_Z(h)))=Z .
\]
Equality requires $D$ to be isosceles with its designated base, $|D|=a_Z(h)$ and $h=\gamma$. Conversely, equality holds for this reference triangle. This proves \eqref{T:all} at every reference angle, and \eqref{N} gives the intercept bound used in Section~\ref{part:cells}.

We take $\gamma=2\pi/n$ and $Z=H(I(\gamma,|P|/n))$. Section~\ref{part:cells} now proves Theorem~\ref{art:A} for $1\le q\le2$ and every simple polygon of at most $n$ sides, including the equality characterization. \hfill$\square$

\subsection{The mixed comparison and a quantitative tangent bound}
Let $V$ be any convex polygonal cell with designated base and positive opening $h$. The comparison of Section~\ref{part:cells} applies at any reference angle. We choose the reference angle to be $h$ itself and take $Z=H(I(h,|V|))$. This gives
\[
 H(V)\ge H(I(h,|V|))
\]
with equality only for the isosceles triangle with that base designation. Together with \eqref{hp:thincurv} for $h\le\pi/2$ and \eqref{wa:all} for $h\ge\pi/2$ this proves Theorem~\ref{art:B}.

There is also a quantitative bound for comparisons across different openings. Fix $Z$ as before, let $0<\gamma\le2\pi/3$ and put $s_\gamma=\max\{\tan(\gamma/2),\tan^2(\gamma/2)\}$. With an absolute constant $c>0$,
\begin{equation}\label{hp:margin}
 a_Z(h)\ \ge\ K_\gamma(h)+c\,a_Z(\gamma)s_\gamma(h-\gamma)^2\qquad(0<h<\pi).
\end{equation}
Indeed, \eqref{N} gives $(\log a_Z)'\le1/\sin h=(\log\tan(h/2))'$. Since $a_Z$ is increasing, for $x\ge\gamma/2$ we have
\[
 a_Z(x)\ge a_Z(\gamma/2)\ge\frac{\tan(\gamma/4)}{\tan(\gamma/2)}\,a_Z(\gamma)\ge\tfrac13a_Z(\gamma),
\]
and $s_x\ge s_\gamma/9$ in the same way. By \eqref{art:curv} it follows that $a_Z''(x)\ge c\,a_Z(\gamma)s_\gamma$ for $x\ge\gamma/2$. By Taylor's formula $a_Z(h)-K_\gamma(h)$ is the integral of $|x-h|\,a_Z''(x)$ over $x$ between $\gamma$ and $h$. We integrate only between $\gamma$ and $(\gamma+h)/2$, where $x\ge\gamma/2$ and the weight has integral $3(h-\gamma)^2/8$.

If $|V|\le a_Z(h)$, comparison at opening $h$ followed by scaling gives
\begin{equation}\label{hp:scaling}
 H(V)\ge Z\sqrt{a_Z(h)/|V|}.
\end{equation}
Indeed, reducing area by a factor $\mu^2$ with $\mu\ge1$ multiplies the two contributions to mean energy by $\mu^2$ and $\mu$, while preserving the average of $u^q$.

\subsection{The interpolation in the number of sides}\label{art:interpolation}

For a real number $m>2$, we put $h=2\pi/m$, $t=\tan(h/2)$ and $w=\cos h$. If $\ell$ denotes the altitude of the mixed triangle, write
\[
 A=m t\ell^2,\qquad
 F(m)=A^{1-2/q} H(I(h,A/m)).
\]
At integers this is the quotient on the regular polygon, by reflecting the minimizer of the mixed problem. If $\log F$ is convex, the ratios $F(j)/F(j+1)$ decrease in $j$, and \eqref{art:sharpcount} follows. We choose $\ell$ in two ways,
\[
 \ell=\sqrt{A/(mt)}\quad\text{at fixed area }A,\qquad
 \ell=\frac{L}{2mt}\quad\text{at fixed perimeter }L.
\]
For the second choice $A=A(m)$. Both interpolations are $C^2$ by Section~\ref{part:foundations}. We will prove
\begin{equation}\label{art:loggoal}
 (\log F)''(m)>0
 \qquad(m\ge3)\quad\text{under either constraint}.
\end{equation}
For the Dirichlet eigenvalue at fixed area a related interpolation is studied in Li~\cite[Theorem 6.2]{Li}.

We use a dot for $\dd/\dd\log t$ as in Section~\ref{part:curvature}. Define
\[
 \omega=\frac{\sin h}{h},\quad a=\frac{1-\omega}2,\quad
 \mu=-\dot\ell/\ell,\qquad \dot m=-m\omega .
\]
Then $\mu=a,2a$ in the two cases, respectively. In particular,
\begin{equation}\label{art:mulambda}
 \dot\omega=\omega(w-\omega),\qquad
 2\dot a+2a(2\omega-w)=1-w-4a^2=:K_0 .
\end{equation}

We use the forms $X,Y,B,Q$ from Section~\ref{part:curvature}, with $D_0=X+Y+bB/2$ and $r=Y/D_0$ at the current triangle. Set $c=Q/D_0\in[1,2]$. For $Z=H(I(h,A/m))$, strict convexity with $a_Z(0+)=0$ gives $h a_Z'(h)>a_Z(h)$. By \eqref{N}, this is equivalent to
\[
 0\le r<a .
\]
In the fixed coordinates the mixed energy at fixed average of $u^q$ is proportional to $\ell^{-2}Q$. Its logarithmic derivative is
\[
 d=\frac{2\mu X+(2\mu-2)Y+\mu bB}{Q}=\frac{2(\mu-r)}c>0.
\]
The derivative of $\log A$ is zero at fixed area and $-2a$ at fixed perimeter, so $F$ is strictly decreasing in $m$ in both cases.

\paragraph{Second differentiation.}
To bound the change of the minimizer, we replace $J$ of Section~\ref{part:curvature} by the functional
\[
 J_\mu(v)=(-2\mu+d)X(u,v)+(2-2\mu+d)Y(u,v)
                         -(\mu-d)b B(u,v).
\]
Indeed, $J_\mu(u)=0$, and the derivative of the minimizer at fixed mass solves $L(\dot u,v)=J_\mu(v)$ on the mass tangent space. Denote the corresponding supremum of $J_\mu^2/L$ by $\mathcal R_\mu$. Let
\[
 \mathcal L_\mu=c(m\omega)^2\frac{\dd^2}{\dd m^2}\log H(I(h,A/m)).
\]
The differential operator $(m\omega)^2\dd^2/\dd m^2$ takes $f$ to $\ddot f+(2\omega-w)\dot f$. Applying it to the logarithm of the mixed mean energy, we get
\begin{align}
 D_0\mathcal L_\mu
 &=2\dot\mu D_0+4\mu^2 X+4(1-\mu)^2Y+\mu^2 bB
     -2\mathcal R_\mu+Q\big((2\omega-w)d-d^2\big)\notag\\
 &=\big(1-w+\mathcal B_\mu\big)D_0+2wY-\mu^2 bB
     -2\mathcal R_\mu-d^2 Q,\label{art:curvcount}\\
 \mathcal B_a&=0,\qquad \mathcal B_{2a}=K_0-8a r+12a^2 .\notag
\end{align}
The first line is the second variation used for \eqref{N}, now with rates $2\mu,2\mu-2,\mu$ for the three terms of $\ell^{-2}Q$, and the second line uses \eqref{art:mulambda}.

By Theorem~\ref{an:resp}, enlarging $1/q$ to one,
\[
 \mathcal R_\mu\le \mu^2 X+(2-\mu)^2Y+(\mu-d)^2D_0 .
\]
We insert this in \eqref{art:curvcount} and write $X=D_0-Y-bB/2$. The boundary terms cancel, and $d^2Q=cd^2D_0$ with $cd=2(\mu-r)$. Collecting the powers of $\mu-r$ and writing $\Phi(r)=1-w-(8-2w)r+4r^2$, we have
\begin{align}
 \mathcal L_\mu
 &\ge\Phi(r)+\mathcal B_\mu+
    \frac{4(\mu-r)}c\left[2\mu-(c+1+2/c)(\mu-r)\right]\notag\\
 &\ge\Phi(r)+\mathcal B_\mu+\frac{8(\mu-r)}c(2r-\mu),\label{art:plain}
\end{align}
since $c+1+2/c\le4$ on $[1,2]$.

\paragraph{The range $r\le\mu/2$.}
We use $a\le(1-w)/5$ for $0<h\le2\pi/3$. Indeed, $\omega=\int_0^1\cos(v\arccos w)\dd v$ is concave in $w$. For $0<v<1$ its integrand has derivative $v\sin(vh)/\sin h$ increasing in $h$, since $x\cot x$ decreases. Thus $a$ is convex in $w$ and the bound follows at once from the endpoint values at $w=1,-1/2$.

In \eqref{art:plain} we replace $c$ by one in the last term. The resulting quadratic is concave in $r$. At $r=0,\mu/2$ its values are, respectively,
\[
 \begin{array}{c|cc}
        &0&\mu/2\\ \hline
 \mu=a  &1-w-8a^2&1-w-(4-w)a+a^2\\
 \mu=2a &2(1-w)-24a^2&2(1-w)-(8-2w)a+4a^2 .
 \end{array}
\]
All four are positive by the bound on $a$, since $1-w\le3/2$. This finishes the perimeter case, including the normalization factor $A^{1-2/q}$ whose contribution to $(m\omega)^2(\log F)''$ is $(2/q-1)K_0\ge0$.

For fixed area with $r>a/2$, \eqref{art:plain} suffices if $\Phi(r)\ge0$. In particular, this holds for $h\le\pi/2$ by Theorem~\ref{re:ratio} and the calculation following it. It remains to treat $h\in[\pi/2,2\pi/3]$ when $\Phi(r)\le0$.

\subsection{The fixed-area interpolation between three and four sides}\label{art:three}

We use the notation of Section~\ref{gc:all}, in particular $e=1/s\in[1/3,1]$, $\eta=1/(3(1+e))$ and the field in \eqref{gc:g}. We retain more of the weighted identity \eqref{re:bochner}. In the matrix inner product
\[
 (B,C)_S=\int P\tr(S B^\top C)
\]
we have $\|I\|_S^2=2D_0$. Equations \eqref{re:tr}--\eqref{re:bochner} give
\[
 L(v)\ge\int P|E|^2+\|H\|_S^2-\frac{(I,H)_S^2}{4D_0}.
\]
The subtracted coefficient in \eqref{re:bochner} is $(2-q)/(4Q)\le1/(4D_0)$. Only the component parallel to $I$ has lost half its squared norm. Thus the squared dual norm of $H\mapsto(B,H)_S/2$ for the last two terms is at most
\[
 \tfrac14\|B\|_S^2+(I,B)_S^2/(8D_0).
\]

Put $y_j=Y_j/D_0$, $k=K_x/D_0$, $C=k+r-y_2$ and denote by $G_*,Z_*$ the right sides of \eqref{gc:normg}, \eqref{gc:Z} divided by $D_0$, respectively. As in the proof of \eqref{gc:correct}, the vector and matrix coefficients for $J_a$ are, up to signs,
\[
 \operatorname{diag}(-a,2-a)p-\eta g,\qquad B=\eta G-(a-d)I .
\]
Here $p$ is the vector $-\nabla\log u$. As $(I,G)_S=2D_0C$ by \eqref{gc:cross}, the improved dual estimate gives
\begin{align*}
 \frac{\mathcal R_a}{D_0}
 &\le a^2 X/D_0+(2-a)^2 r+(a-d)^2\\
 &\quad-4\eta(r-y_2)+2\eta d C+
             \eta^2\big(G_*+Z_*/4+C^2/2\big).
\end{align*}
The matrix contribution alone is $(a-d)^2-2\eta(a-d)C+\eta^2(Z_*/4+C^2/2)$.

Define the lower bound used for the curvature of $a_Z$ in Section~\ref{wa:cancel} by
\[
 \Phi_\eta=\Phi(r)+8\eta(r-y_2)-2\eta^2(G_*+Z_*/2).
\]
The calculation in Sections~\ref{wa:cancel}--\ref{wa:margin} gives
\begin{equation}\label{art:surplus}
 \Phi_\eta\ge\eta^2 r\,M(e),\qquad
 M(e)=\frac{288+807e+98e^2-743e^3-288e^4}{64(3+2e)^2}>0.
\end{equation}
Here $\Phi_\eta$ is the estimate for $N$ immediately before linearizing $r^2$ in \eqref{wa:H}. The proof of positivity after that linearization still leaves $2(a_*B_*-B_0)r/(1+e)$, which is the displayed right side. Substitution into \eqref{art:curvcount} as in \eqref{art:plain} yields
\begin{equation}\label{art:newlower}
 \mathcal L_a\ge \Phi_\eta+\frac{8(a-r)}c(2r-a-\eta C)
                     +\eta^2(Z_*/2-C^2).
\end{equation}

\paragraph{Bounds on the geometric factors.}
Cauchy--Schwarz gives $C^2\le G_*$ since $\int P|p|^2\le D_0$. From the formulas for $G_*,Z_*$,
\[
 Z_*/2-G_*\ge(17e/64)r+2e y_2+(4/5-e)y_4\ge0 .
\]
Thus we can assume $2r-a<\eta C$. Put $x=-w\in[0,1/2]$, so $e=(1-x)/(1+x)$. Since $\Phi(r)\le0$, we have
\[
 r\ge\frac{133+96x}{1000},\qquad
 a\le\frac{182+224x}{1000}<\frac3{10}.
\]
Indeed, $\Phi$ decreases on $[0,3/10]$, and at the proposed lower bound $10^6\Phi=6756+68144x-155136x^2>0$. For $a$ we use convexity in $w$ and the values at $0,-1/2$, with $\pi<22/7$, $\sqrt3>1.73$. Hence
\begin{equation}\label{art:geo}
 \frac ar\le\frac74-\frac{3e}8,\qquad
 f_0:=\frac{a-r}{\eta}\le\frac{6(49+128x)}{1000(1+x)}<\frac{11}{24}.
\end{equation}
For the first inequality, clearing denominators leaves $7+69x-160x^2>0$.

The first component of $g$ is at most $p_2/t$ by \eqref{gc:g}. Hence, with $v=k/r$,
\[
 0\le k\le \min\{E_0/(2D_0),\sqrt{e r(1-r)}\},\qquad
 v^2\le e(1/r-1)\le e(4+3e-2(1+e)r).
\]
The last step is $\Phi(r)\le0$ in terms of $e$. As $r\ge1/8$, we get
\[
 v^2\le e(15+11e)/4,\qquad v\le1/2+9e/4
\]
by $4-24e+37e^2>0$. The assumption $2r-a<\eta C$ now implies
\[
 f_0>r(1/\eta-1-v)\ge\frac{3/2+3e/4}{5+3e}>\frac14,
\]
since $1/r\le5+3e$.

\paragraph{Completion of the estimate.}
We replace $c$ by one in the negative term of \eqref{art:newlower}. Use $C=r(1+v)-y_2$ in its linear term and $C^2\le r^2(1+v)^2$ in the square. In $Z_*/2$ we use $E_0/D_0\ge2k$ and $81/64\ge5/4$. The coefficient of $y_2$ after division by $\eta^2$ is $8 f_0-2\ge0$. Thus
\begin{align*}
 \frac{\mathcal L_a}{\eta^2 r}
 &\ge M(e)+1+\tfrac54e+\tfrac54(1+e)v-r(1+v)^2\\
 &\qquad+8f_0\big[3(1+e)(2-a/r)-1-v\big].
\end{align*}
The bracket is negative. We use \eqref{art:geo}, $r v^2\le e(1-r)$ and $r\le3/10$. We obtain the lower bound
\[
 M(e)+\tfrac7{10}+\tfrac{11}{20}e+
 \left(\tfrac54(1+e)-\tfrac35\right)v
 +\tfrac{11}3\big[3(1+e)(1/4+3e/8)-1-v\big].
\]
The coefficient of $v$ is negative. Substitution of $1/2+9e/4$ leaves
\[
 M(e)+111 e^2/16+101 e/80-69/40>0 .
\]
Multiplication by $320(3+2e)^2$ gives
$7440e^4+24541e^3+23110e^2+1047e-3528$, increasing and positive at $1/3$. This proves \eqref{art:loggoal}.

In particular, for either normalization the ratios $F(j)/F(j+1)$ strictly decrease with integer $j\ge3$. Multiplying the ratios from $k$ to $n-1$ gives \eqref{art:sharpcount}.

\subsection{The order of the gap for fewer sides}\label{hp:count}
We now estimate the effect of the side count by constants independent of the Robin parameter, the exponent and the area. Keep the same area in each comparison. Define
\[
 d_{k,n}=\inf_{\alpha>0,\ 1\le q\le2}
     \log\frac{\Lambda_{q,\alpha}(R_k)}{\Lambda_{q,\alpha}(R_n)} .
\]
By Theorem~\ref{art:A} at $k$ the infimum has the same value if one allows any simple polygon with at most $k$ sides in the numerator.

We prove \eqref{art:gap}. The two bounds require different choices of the parameters.

\paragraph{The lower bound.}
Let $P$ have $k<n$ sides. Put $\gamma=2\pi/n$, $t=\tan(\gamma/2)\le1$, $s=t^2$, and choose $Z$ and $b_*$ as for Theorem~\ref{art:A}. On every partition cell
\[
 \frac{a_Z(h_i)}{|V_i|}\ge\frac{K_\gamma(h_i)}{|V_i|}
 \ge\frac{2\pi-kb_*}{2\pi-nb_*}
 =1+\frac{n-k}{n}J,\qquad
 J=\frac{\gamma a'_Z(\gamma)}{a_Z(\gamma)}-1.
\]
Here $J=b_*/(\gamma-b_*)$, and $1+J=\gamma(1-2r)/\sin\gamma$ by \eqref{N}. Moreover, $\gamma=2t\int_0^1(1+sy^2)^{-1}\dd y$ and $\sin\gamma=2t/(1+s)$. By \eqref{hp:bound} and Jensen's inequality,
\begin{align*}
 1+J&\ge(1+s)\frac{3+L-2s}{3+L}\int_0^1\frac{\dd y}{1+sy^2}\\
 &\ge(1+s)\frac{3+L-2s}{3+L}\,\frac3{3+s}
   =1+\frac{2s(L-3s)}{(3+L)(3+s)} .
\end{align*}
Since $L\ge9s/2$ and $L\ge s+\delta$, we have $L-3s\ge\max\{3s/2,\delta-2s\}\ge3\delta/7$. With $b=\alpha\sqrt{a_Z(\gamma)/t}$ this gives
\begin{equation}\label{hp:J}
 J\ge c\,s\Big(t+\frac1{1+b}\Big)\ge c\tan^3(\pi/n).
\end{equation}
By \eqref{hp:scaling} and the summation in Section~\ref{part:cells},
\begin{equation}\label{hp:missing}
 \frac{\Lambda_{q,\alpha}(P)}{\Lambda_{q,\alpha}(R_n)}
    \ge\sqrt{1+\frac{n-k}{n}J} .
\end{equation}
We apply \eqref{hp:missing} at the successive indices $j=k+1,\ldots,n$ with $j-1$ in place of $k$. By \eqref{hp:J} each factor has logarithm at least $cj^{-4}$, and
\[
 \sum_{j=k+1}^nj^{-4}\ge c\sum_{j=k+1}^n\big((j-1)^{-3}-j^{-3}\big)=c\,(k^{-3}-n^{-3}).
\]

\paragraph{The upper bound.}
We take $q=1$ and let $\alpha\to\infty$ on each fixed polygon, using the compactness argument of Section~\ref{rg:limits}.

For $0<h\le2\pi/3$ we put $t=\tan(h/2)$ and $s=t^2\le3$. In the coordinates of Section~\ref{part:curvature}, on $T=\{0<y<x<1\}$ let $u$ solve
\[
 Q(u,v)=\int_T v,\qquad Q(v)=X(v)+Y(v)=\int_T(v_x^2+s^{-1}v_y^2)
\]
on functions of zero trace at $x=1$. Set $D=Q(u)=\int_T u$ and $r=Y(u)/D$. The mean torsion of the triangle of altitude one is $2D$. For $h=2\pi/j$, the regular $j$-gon of area $A$ has altitude squared $A/(jt)$ on each central triangle. Its mean Dirichlet minimum is $jt/(2AD)$ by reflection and homogeneity. At fixed area the integral quotient has the same ratios. Thus the regular values are proportional to
\[
 F(h)=\frac{t}{hD}.
\]
The form is coercive on the fixed trace space, so these values are differentiable for $t>0$. Differentiating the weak equation, or the maximum of $2\int_T v-Q(v)$, gives $\dd D/\dd\log t=2Y(u)$. Consequently,
\[
 h\,(\log F)'(h)=\frac h{\sin h}(1-2r)-1 .
\]

We use the radial polynomial $u_0=(1-x^2-s y^2)/4$, which solves the same equation with the same free ray conditions and base trace $-s y^2/4$. Hence $w=u-u_0$ minimizes the energy $Q$ with trace $s y^2/4$. Write $W=Q(w)$. As $u$ has zero trace, $Q(w,u)=0$ and $Q(w,u_0)=-W$. The horizontal cross term $X(w,u_0)$ vanishes, since the horizontal derivative of $u_0$ depends only on $x$ and $Q(w,v)=0$ for every $v=v(x)$ vanishing at $1$. In particular,
\[
 D=\frac1{16}+\frac{s}{48}-W,\qquad
 Y(u)=\frac{s}{48}-2W+Y(w).
\]
Since $Y(u)\ge0$ this implies $r\ge(s/3-32W)/(1+s/3)$ even if the numerator is negative. The competitor
\[
 \frac{s}{12}+\frac{s}4\left(y^2-\frac13\right)
             \left(1-\frac{2(1-x)}t\right)_+
\]
differs from a constant only in a layer of width $t/2$, where its derivatives in $x$ and $y$ are $O(t)$ and $O(s)$. Hence $W\le Ct^3$. Also
\[
 \frac h{\sin h}=(1+s)\int_0^1\frac{\dd y}{1+sy^2}\le1+\frac{2s}{3},
\]
by $1/(1+sy^2)\le1-sy^2/(1+s)$. Since $1-s/3\ge0$ and $(1+2s/3)(1-s/3)\le1+s/3$, the terms of order $s$ cancel, and
\[
 h\,(\log F)'(h)
 \le \frac{64(1+2s/3)}{1+s/3}\,W
 \le C\tan^3(h/2)\le Ch^3 .
\]
Integration from $2\pi/n$ to $2\pi/k$ yields
\[
 \log\frac{F(2\pi/k)}{F(2\pi/n)}
 \le C\left(k^{-3}-n^{-3}\right),
\]
which proves Theorem~\ref{art:C}. \hfill$\square$

\subsection{The gap to the disk}

Let $B$ be a disk and $R_j$ the regular $j$-gon of the same area. Bucur and Giacomini~\cite[Theorem 1.1]{BG} prove the ball comparison for the full range $1\le q\le2$. For simple polygons the preceding argument gives a uniform remainder in terms of the side count.

\begin{corollary}\label{art:disk}
With the constants of Theorem~\ref{art:C}, for $k\ge3$,
\[
 \frac{c}{k^3}\le
 \inf_{\alpha>0,\ 1\le q\le2}
 \log\frac{\Lambda_{q,\alpha}(R_k)}{\Lambda_{q,\alpha}(B)}
 \le\frac{C}{k^3}.
\]
In particular, every simple polygon with at most $k$ sides and area $|B|$ satisfies the lower bound for each $\alpha,q$.
\end{corollary}

\begin{proof}
Center $B$ and $R_n$ at zero. In each sector of $R_n$, if $\phi$ is the angle from the nearest side normal, the radial function relative to the disk radius is
\[
 \sigma_n(\phi)=\left(\frac{\pi}{n\tan(\pi/n)}\right)^{1/2}\sec\phi,
 \qquad |\phi|\le\pi/n .
\]
It tends uniformly to one and its angular derivative tends to zero in $L^\infty$. The radial map multiplying distances by this function is bi-Lipschitz, with derivative converging to the identity in $L^\infty$ and boundary length factor converging uniformly to one. Change variables in \eqref{art:quotient}. The two energies and the squared norm change by relative factors tending to one uniformly in the function, $\alpha$ and $q$. Thus the logarithms of the quotients of $R_n$ and $B$ differ by $o(1)$ uniformly. We take $n\to\infty$ in \eqref{art:gap} and apply Theorem~\ref{art:A}.
\end{proof}

\division{II}{Stability at fixed area and fixed perimeter}
\section{A lower bound for the area in terms of both base angles}\label{art:two}

The tangent line used with Theorem~\ref{art:B} depends only on the sum of the two base angles of a cell. For the stability estimate of Theorem~\ref{art:D} we must also control their difference. We first show that the mean energy of a triangle grows quadratically when its legs become unequal. We then add a quadratic term in the two base angles to the tangent line and show that the comparison with this larger area still holds on all convex cells. If the coefficient of this term is small, the prescribed area remains a convex and decreasing function of the two angles, so Lemma~\ref{art:prescribed} applies. To obtain constants that do not depend on the Robin parameter, even as it tends to infinity, we need a lower bound, away from the vertices, for the difference between the minimizer and its reflection.

In this section and the next we scale the polygon to area one, replacing the Robin parameter by $\alpha\sqrt A$ and denoting it again by $\alpha$. The relative deficit is unchanged by \eqref{art:scale}. Put $\gamma=2\pi/n$ and $\theta_*=(\pi-\gamma)/2$.

For a convex polygonal cell $V$ let $\theta_1,\theta_2$ be its two interior angles at the designated base $\Gamma$. Assume the opening $h=\pi-\theta_1-\theta_2$ is positive. We use the mixed mean energy
\[
 H(V)=\min_{\av_V|u|^q=1}|V|^{-1}\left(\int_V|\nabla u|^2+\alpha\int_\Gamma u^2\right).
\]
As in Section~\ref{part:foundations}, let $a_Z(h)$ be the area giving the value $Z$ on the isosceles triangle and choose $a_Z(\gamma)=1/n$. Then $Z=\Lambda_{q,\alpha}(R_n)$ and the tangent line at $\gamma$ is
\[
 K(h)=\frac{h-b_*}{2\pi-n b_*},\qquad b_*=\gamma-\frac{a_Z(\gamma)}{a'_Z(\gamma)}.
\]
Define the angle error
\[
 D=(h-\gamma)^2+(\theta_1-\theta_2)^2
 =2\big((\theta_1-\theta_*)^2+(\theta_2-\theta_*)^2\big).
\]
\begin{theorem}\label{rg:angles}
There is $\kappa_n>0$ depending only on $n$ such that, with $U=K(h)+\kappa_n D$,
\[
 0<|V|\le U\quad\Longrightarrow\quad
 H(V)\ \ge\ Z\sqrt{U/|V|}.
\]
Equality requires the isosceles reference triangle of opening $\gamma$ and area $1/n$.
\end{theorem}

\paragraph{Uniform bounds.}
The inequalities $0<b_*\le\gamma-\sin\gamma$ and $a'_Z(t)/a_Z(t)\le1/\sin t$ are in Sections~\ref{part:foundations} and~\ref{part:curvature}. The intercept also has a positive lower bound depending only on $n$. Indeed,
\[
 a_Z(t)\ge\frac{\tan(t/2)}{n\tan(\gamma/2)}\quad(0<t\le\gamma),\qquad
 b_*a'_Z(\gamma)\ge\int_{\gamma/2}^{\gamma}t\,a_Z''(t)\dd t ,
\]
by integration and convexity with $a_Z(0+)=0$. By \eqref{art:curv} and the first of these inequalities $a_Z''$ is bounded below on $[\gamma/2,\gamma]$ by a positive constant that depends only on $n$, and $a_Z'(\gamma)\le1/(n\sin\gamma)$. This proves the claim. Hence $K'$ is bounded above and away from zero.

Let $\chi=\alpha/(1+\alpha)$, $\widehat H=H/\chi$ and $\widehat Z=Z/\chi$. We always use the same $\alpha$ on subdomains of the unit-area polygon. We pass to subsequences with $q\to q_\infty\in[1,2]$, $\chi\to\chi_\infty\in[0,1]$. At either endpoint the limiting mean energy will be denoted by the corresponding hat with a subscript $\infty$. With this convention $\widehat Z$ stays bounded above and away from zero.

\subsection{Limiting energies and a reduction to nearly equal legs}\label{rg:limits}
For $\chi\to0$ the limit of $\widehat H$ at a fixed cell is its base length divided by its area. For $\chi\to1$ the limit is the mean energy with the Dirichlet condition on the base and Neumann conditions elsewhere. Indeed, the constant test function in the first case gives bounded normalized energies, hence convergence to the constant function, including convergence of the trace. In the second case we use any fixed test function with zero trace for the upper bound and weak $H^1$ compactness for the lower bound, since the trace tends to zero. The varying masses pass to the limit by compactness in $L^p$ for fixed finite $p>2$.

The positive minimizer with zero trace is unique with this normalization. For $q<2$ we apply the energy inequality for $((u^2+v^2)/2)^{1/2}$ and strict concavity of $t^{q/2}$ to two nonnegative minimizers, and for $q=2$ we use simplicity on a connected domain. Thus the gradients of the minimizers converge strongly in the second case, and the boundary energy tends to zero by convergence of the total energy. In the first case the gradient energy divided by $\chi$ tends to zero by the same argument. In particular, $\widehat Z$ is bounded above and away from zero uniformly. The proof also works on a fixed connected bounded Lipschitz domain, including a disk, when the Robin condition is imposed on a fixed part of positive boundary measure or on the entire boundary. Nondegenerate affine changes converging to the identity are allowed.

When the limiting Robin parameter is positive and finite, the same argument gives convergence to the ordinary Robin problem with the limiting parameters. In particular, these statements hold for nondegenerate convergent triangles. When the Robin parameters are bounded, the normalized minimizers then converge uniformly up to their vertices, by Section~\ref{part:foundations}. The local sector estimates there are uniform, since the vectors $a$ used there are bounded and the source is bounded in $L^2$ by the $H^1$ bounds. Strict positivity includes every vertex. When $\chi\to0$ the limiting minimizer is the constant one.

\paragraph{The energy increase for triangles with unequal legs.}
To prove Theorem~\ref{rg:angles} on triangles it suffices to prove strict comparison at area $U$ except at the reference. The required inverse length factor then follows by shrinking the shape. By \eqref{hp:margin} there is $c_0>0$ depending only on $n$ such that
\[
 a_Z(h)\ge K(h)+c_0(h-\gamma)^2.
\]
Outside any fixed neighborhood of $\gamma$ in $h$, we can choose $\kappa_n$ small enough that $K+\kappa_n D<a_Z(h)$, since $D\le2\pi^2$. Apply the fixed-opening comparison of Theorem~\ref{sk:main} and scaling.

In a sufficiently small closed neighborhood of $\gamma$, $K(h)$ is bounded above and away from zero uniformly. On any triangle $T$ with opening $h$ in this neighborhood and area $K(h)$, let $I$ be the isosceles member of the same opening and area. It remains to show that
\begin{equation}\label{rg:gap}
 \widehat H(T)-\widehat H(I)\ge c\,(\theta_1-\theta_2)^2 .
\end{equation}
By \eqref{hp:scaling} we have
\[
 \widehat H(I)-\widehat Z\ge \widehat Z\left(
 \sqrt{1+c_0(h-\gamma)^2/K(h)}-1\right)\ge c'(h-\gamma)^2 .
\]
Increasing area from $K$ to $K+\kappa_nD$ multiplies $H$ by at least $K/(K+\kappa_n D)$. Since $\widehat Z$ is bounded, these estimates give strictness for $D>0$ by decreasing $\kappa_n$.

Write $\xi\ge0$ for the logarithm of the ratio of the longer leg to the shorter one. By the law of sines,
\[
 \tan(|\theta_1-\theta_2|/2)=\cot(h/2)\tanh(\xi/2).
\]
In particular, $|\theta_1-\theta_2|\le\cot(h/2)\xi$. We will prove \eqref{rg:gap} by a single argument valid on a compact opening range contained in $(0,\pi)$, including across a right angle.

\subsection{The derivative in the logarithm of the leg ratio}
We first consider a small fixed interval $0<\xi\le\xi_0$ on which the foot of the altitude lies in the open base. In current altitude units the apex is the origin, base endpoints are $(1,a),(1,b)$ with $a<0<b$, $m=(a+b)/2=\sinh(\xi)/\sin h$, $l=(b-a)/2$. Write $\beta$ for the scaled Robin parameter, $u$ for the positive minimizer normalized by $\av u^q=1$ and $f(y)=u(1,y)$. A dot on the mixed mean energy $\Lambda$ denotes differentiation in $\xi$ at fixed area and $\alpha$, using the current altitude as a fixed unit in this derivative. All these altitudes are bounded above and away from zero.

For any bounded sequence of Robin parameters, \eqref{derivative} gives $l\dot\Lambda\ge\beta m f(b)^2$, since $l$ is the area of the triangle in these units. The preceding continuity and $\beta/\chi$ bounded below give $\dot\Lambda/\chi\ge c m$ along it. We claim this last bound also holds uniformly for Robin parameters tending to infinity, on a possibly shorter fixed interval. Otherwise, there would be a sequence $\xi\to0$, $\beta\to\infty$, with $\dot\Lambda/m\to0$. We work on this sequence, with a limiting opening and exponent after extraction.

\paragraph{A lower bound for the derivative on a free side.}
In the cap $y>m$ we put $w=u(x,2m-y)-u(x,y)$. Sections~\ref{mc:ref}--\ref{mc:forward} give $w\ge0$, $-\Delta w\ge0$, and the homogeneous Robin condition on the portion of the base in the cap. We claim that on the upper leg $y=bx$ we have $\partial_\nu w\ge c_1 m$ on a fixed compact segment away from the cut and the base, for all sufficiently large indices. We work with $x$ in a closed interval of positive length strictly inside $(0,1)$.

Let $t>0$ be the limit of $b$ and of $-a$, and let $U$ be the limiting Dirichlet minimizer on the isosceles triangle with legs $y=\pm tx$. The minimizers converge in $C^2$ near compact portions of the lower leg, after even reflection in the respective moving lines, since the reflected functions are locally bounded in $H^1$. The equation gives uniform local $H^2$ bounds because the Lagrange multipliers are bounded. Compactness and positivity of the limit near this free side then give the assertion by interior estimates. This applies even when the exponents vary to one.

At $(x,bx)$ the reflected argument has ordinate $2m-bx=ax+2m(1-x)$. On $y=ax$ we have $u_y=a u_x$. The fundamental theorem of calculus now gives
\begin{align*}
 \frac{\sqrt{1+b^2}}{2m}\partial_\nu w(x,bx)
 &=-\frac{(b u_x+u_y)(x,2m-bx)}{2m}\\
 &\longrightarrow -U_x(x,-tx)-(1-x)(t U_{xy}+U_{yy})(x,-tx)
\end{align*}
uniformly on the chosen interval. The last combination in parentheses equals $U_{\nu\nu}$ on the lower leg by $U_{\nu\tau}=0$, with tangent $\tau=(1,-t)/\sqrt{1+t^2}$.

On this leg $U_x<0$ and $U_{\nu\nu}<0$. The direction inequalities \eqref{sign} pass to the limit from symmetric triangles with finite Robin parameter in the upper half, and reflect into the lower half. Thus $U_x\le0$, $U_y\ge0$ in the lower half. The derivative $-U_\tau$ is nonnegative and superharmonic there and has zero normal derivative on the open lower leg, and it is nontrivial since otherwise both coordinate derivatives would vanish in the lower half. The minimum principle and reflection give $-U_\tau>0$ on the leg, hence $U_x<0$. The angular derivative $U_\phi=xU_y-yU_x$ is nonpositive in the lower half and zero on the lower leg. Differentiation into the triangle at fixed radius $R$ gives $U_{\phi\phi}\le0$, i.e.
\[
 U_{\nu\nu}\le U_R/R<0 .
\]
This proves the claim. The argument only uses the derivatives of the limiting minimizer on the isosceles triangle, so it allows a change in direction on a leg of the approximating triangles.

\paragraph{A lower bound inside the reflected region.}
We compare $w$ on an interior square of fixed small size with one side along the chosen interval. In tangential and inward coordinates $0<s<d$, $0<t<d$ we use a sufficiently small fixed multiple of
\[
 m\sin(\pi s/d)\sinh(\pi(1-t/d)).
\]
This harmonic function vanishes on the three other sides and its outward derivative on the chosen side is at most $c_1m$. The negative-part test proves the comparison. Hence $w\ge c_2m$ on a disk strictly inside the limiting cap, and the same bound holds with a different constant on each compact subset of its interior. For the latter assertion we use finitely many overlapping disks and harmonic comparison on annuli with values one and zero on the inner and outer circles. Choose successive centers less than one inner radius apart and take the outer radius to be four times the inner radius.

\paragraph{Extending the lower bound to the base.}
We choose a fixed interval $[y_0,y_1]$ inside the upper half of the base of the limiting triangle, separated from its midpoint and endpoint. For some fixed $x_0<1$ the rectangle $[x_0,1]\times[y_0,y_1]$ lies in the closed cap and on its left side $u\ge c_3$ and $w\ge c_3m$. For $k_0=\pi/(y_1-y_0)$ the harmonic function
\[
 \sin(k_0(y-y_0))\,
 \frac{\cosh(k_0(1-x))+(\beta/k_0)\sinh(k_0(1-x))}{1+\beta}
\]
is uniformly bounded, satisfies the Robin condition at $x=1$ and vanishes on both horizontal sides. We compare with multiples of it to obtain on the middle half of the base interval, writing $s=y-m$,
\[
 z=f(m-s)+f(m+s)\ge c_4/(1+\beta),\qquad
 d=f(m-s)-f(m+s)\ge c_4m/(1+\beta).
\]

By \eqref{shape}, \eqref{sk:Kbase} and the proof of Lemma~\ref{sk:compare},
\begin{equation}\label{rg:pair}
 2l^2\dot\Lambda\ge\int_0^lzd\,(s\,v_{xx}+v_y)(1,m-s)\dd s,\qquad v=-\log u .
\end{equation}
The integrand is nonnegative by \eqref{mc:cap} and \eqref{src:K}, and by \eqref{src:tr}
\begin{equation}\label{rg:brack}
 s\,v_{xx}+v_y\ge\frac s2(v_y^2+\beta^2)+v_y\ge\frac s2\Big(\beta^2-\frac1{s^2}\Big).
\end{equation}
On the indicated middle half $s$ stays bounded away from zero. The integral there is at least $c_5 m$, a contradiction. Thus on some fixed small interval $\dot\Lambda/\chi\ge c m$ uniformly.

\paragraph{Integrating the derivative for a compact interval of opening angles.}
Returning to physical units multiplies the estimate by a factor bounded above and away from zero. Integration in $\xi$ gives a lower bound $c\xi^2$ for the left side of \eqref{rg:gap} for small $\xi$. Here $|\theta_1-\theta_2|\le\cot(h/2)\xi$ by the law of sines.

If the ratios tend to infinity, a base angle tends to zero and forces the area for a base of length one, $S=\sin\theta_1\sin\theta_2/(2\sin h)$, to tend to zero. The fiber estimate of Section~\ref{art:variation} yields
\[
 \widehat H(T)\ \ge\
 c\chi^{-1}\min\{1/(K S),\alpha/\sqrt{KS}\}\longrightarrow\infty.
\]
Indeed, large ratio forces a small sine and the sum of the angles stays in a compact subinterval of $(0,\pi)$. Meanwhile $\widehat H(I)$ remains bounded. On any compact range of $\xi$ away from zero, a finite limiting Robin parameter gives a strict gap by Theorem~\ref{sk:main}. The same holds as the Robin parameter tends to zero, where the base length squared is $4K(\cosh\xi-\cos h)/\sin h$. For Robin parameters tending to infinity, we integrate first on the fixed small interval. By Theorem~\ref{sk:main} the derivative is positive along the rest of the path. This proves \eqref{rg:gap} by subsequences and finishes the triangle case.

\paragraph{An energy bound in terms of the difference of the base angles.}
The argument proves more generally that for any compact interval $J\subset(0,\pi)$ there is a constant $c_J>0$ such that
\[
 \frac{H(T)}{H(I)}\ge 1+c_J(\theta_1-\theta_2)^2
 \qquad(h\in J).
\]
Here $I$ is isosceles with the same opening and area as $T$, and the Robin parameter on the base and the exponent are the same. To see this, scale the common area to one, allowing the new Robin parameter to range over $(0,\infty)$. The proof of \eqref{rg:gap} only needs a positive lower and a finite upper bound on the common area, and compact containment of $h$ in $(0,\pi)$. The normalized comparison value is bounded above by the same compactness argument and test function as for $\widehat Z$. The two limiting problems, with the base length and with zero base trace, follow by passing to the limit at fixed shape.

\subsection{Transfer to convex cells}
We decrease $\kappa_n$ if necessary. On $\theta_1,\theta_2>0$ with $\theta_1+\theta_2<\pi$ the function $U$ is then strictly decreasing in each angle, since
\[
 U_i=-K'+4\kappa_n(\theta_i-\theta_*),\qquad
 (U_{ij})=4\kappa_n I .
\]
Also $U>0$ forces $h>b_*/2$ by the uniform intercept and slope bounds and $D\le2\pi^2$.

The function $U$ is bounded above and convex. Lemma~\ref{art:prescribed} therefore applies with $b_0=b_*/2$ for each fixed choice of the parameters. Its minimum is $Z$, by the triangle case and the admissibility of the reference triangle. For $|V|\le U$ we obtain the factor $\sqrt{U/|V|}$ as in \eqref{hp:scaling}. The factor is strict under a nontrivial shrinking, since a positive minimizer for a finite positive Robin parameter has nonzero gradient energy. This proves Theorem~\ref{rg:angles}.

\subsection{Strictness in the two limiting cell problems}\label{art:limits}
We pass to a sequence of parameters as in Section~\ref{art:two} with $K\to K_\infty$ and $\widehat Z\to\widehat Z_\infty$. The slopes are bounded and the intercepts retain the stated uniform bounds. We claim that on a \emph{fixed} convex cell
\[
 0<|V|\le K_\infty(h)\quad\Longrightarrow\quad
 \widehat H_\infty(V)\ge\widehat Z_\infty ,
\]
with equality only for the isosceles reference. When the limiting Robin parameter is positive and finite, $\widehat H_\infty$ is the ordinary quotient divided by the limiting $\chi$.

To see this, apply Theorem~\ref{rg:angles} to homothetic copies at areas $\min(|V|,K(h))$, positive eventually, and pass to the limit. Equality already requires $|V|=K_\infty(h)$ and $D=0$, hence both angles equal $\theta_*$ and $|V|=1/n$. For triangles this suffices. When the limiting Robin parameter is positive and finite, strictness follows by applying Theorem~\ref{art:B} with that parameter, opening $\gamma$ and area $1/n$. When it is zero the limiting base length must be the reference length, so the containing triangle with these angles has area $1/n$ and coincides with the cell.

\paragraph{The Dirichlet case.}
We repeat the joint variation in the proof of Lemma~\ref{art:prescribed} using $U=K_\infty(h)$ and zero trace on the base. The preceding inequality gives a maximum over both the shape and the function at any cell where equality holds. The base term is absent and $U_0=zS$ with $z$ the limiting minimum. Near all moving vertices the data are Neumann and the solution is positive by reflection or the sector argument of Section~\ref{part:foundations}. The last variations of the function are supported away from the base.

The fixed base endpoints now carry mixed boundary conditions. Differentiability there follows from the next local estimate. By the equality consequences above each angle there is $\theta_*<\pi/2$. We reflect the minimizer oddly across the Dirichlet base. The resulting sector has angle $2\theta_*<\pi$ and homogeneous Neumann data on its rays. Testing against the odd part gives the Poisson equation with the odd extension of the old source, in every finite $L^p$ by the plane Sobolev embeddings. The sector argument of Section~\ref{art:regularity} gives $H^2$ and a gradient of order $O(r^\eta)$ for some $0<\eta<1$. The reflected function vanishes at the vertex, so it is $O(r^{1+\eta})$.

Along the moving flank we also have $|D^2 u|=O(r^{\eta-1})$. To see this, reflect evenly across that flank and work on disks of size proportional to $r$, away from the Dirichlet line. We rescale by $r^{-1-\eta}u(rX)$ about the vertex. The rescaled function and gradient are bounded. Its equation coefficient has the additional factor $r^{2-(1+\eta)(2-q)}$, bounded since $\eta<1$. The right side is uniformly H\"older for the fixed limiting $q>1$, and constant for $q=1$. The assertion now follows from interior estimates. Here the odd source may be discontinuous across the base.

Consequently, the integrand and its first derivatives along the flank admit the bounds used for the joint variation of Section~\ref{art:variation}. The velocity at a fixed base endpoint vanishes and the nearby velocity is $O(r)$. The minimizer has zero trace on the unchanged base. The differentiations of integrals over the moving cell are therefore justified, and the endpoint terms in the mixed variation vanish. The contradiction for two or more free vertices is unchanged, which proves the strict limiting comparison.

\section{Uniform stability at fixed area}\label{art:vertices}
We prove Theorem~\ref{art:D}. First we estimate the quotient of a nearby polygon by transporting the minimizer on the regular polygon. We then prove compactness, including as the Robin parameter tends to zero or infinity. In the limit each cell of positive mass is the reference triangle, and the relative position of these triangles follows from the equality of the traces on the two sides of each cut. The last step recovers the vertices from the two angles of each cell.

\subsection{An upper estimate by a central triangulation}\label{art:transport}
Let $r,L,R$ be the inradius, side length and circumradius of the unit-area regular polygon, centered at zero. Denote averages over the $n$ sides by a bar. We first assume $P$ has a triangulation from zero to its sides, all triangles of positive area and in counterclockwise order. With $v_i^*=R u_i$ and $|u_i|=1$, let $\nu_i,\tau_i$ be the outward normal and forward tangent to the regular side $i$. On the $i$-th regular triangle let $M_i$ send its vertices to the corresponding three vertices of the triangulation by a linear map. Thus
\[
 a_i=M_i\nu_i=\frac{v_i+v_{i+1}}{2r},\qquad
 b_i=M_i\tau_i=\frac{v_{i+1}-v_i}{L},\qquad J_i=\det M_i>0,\qquad\bar J=1.
\]
We transport the normalized minimizer on the regular polygon by these maps. The traces coincide on each common radius. Each triangle originally has mass $1/n$, so the total mass remains one. On each original triangle the integral of the product of the normal and tangential derivatives vanishes by symmetry. In two dimensions $J_i|M_i^{-T}\nu_i|^2=|b_i|^2/J_i$, with the corresponding identity for $\tau_i$. Hence $1+\Delta(P)$ is bounded above by a convex combination of
\[
 \overline{|b|^2/J},\qquad \overline{|a|^2/J},\qquad
 \overline{|b|}=\frac{\operatorname{Per}(P)}{\operatorname{Per}(R_n)}.
\]
The weights are the fractions of the energy on $R_n$ that come from the derivative in the direction $\nu_i$, the derivative in the direction $\tau_i$ and the boundary term, in this order. The last value is at least one by polygonal isoperimetry and at most the first by Cauchy--Schwarz and $\bar J=1$.

\paragraph{Cancellation of the linear terms.}
Write $W_i=M_i-I$, $\delta_i=J_i-1$ and $\eta_i=\|W_i\|_F^2$, with the Frobenius norm. Since each vertex belongs to two sides, summation gives
\[
 \overline{\nu\cdot a}=\overline{\tau\cdot b}
    =\overline{u\cdot v}/R.
\]
Indeed, $\nu_{i-1}+\nu_i=2ru_i/R$ and $\tau_{i-1}-\tau_i=Lu_i/R$. In the respective frames let $e_i=\nu_i$ or $e_i=\tau_i$ throughout. For a unit vector $e$ and $M=I+W$ with determinant $J=1+\delta$ one checks directly that
\[
 \frac{|Me|^2}J-1=2e\cdot We-\delta+\frac{|We-\delta e|^2}J .
\]
By the preceding identity the averages of $\nu\cdot W\nu$ and $\tau\cdot W\tau$ are equal, so each is half the average of $\tr W$. Since $\delta_i=\tr W_i+\det W_i$ and $\bar\delta=0$, expansion gives
\begin{equation}\label{rg:transport}
 \overline{|Me|^2/J}-1
 =-\overline{\det W}+\overline{|W e-\delta e|^2/J}.
\end{equation}
The pointwise linear part is $2e_i\cdot W_i e_i-\delta_i$. Likewise, $\sqrt{1+x}\le1+x/2$ gives
$\overline{|b|}-1\le-\overline{\det W}/2+\bar\eta/2\le 3\bar\eta/4$.

We now assume the distance is in the stated small range and align optimally. For $w_i=v_i-v_i^*$,
\[
 \eta_i\le C_n(|w_i|^2+|w_{i+1}|^2)/2,\qquad
 C_n=r^{-2}+4/L^2=2n/\sin\gamma .
\]
Thus $\bar\eta\le C_n d(P)^2$ and $\sqrt{\eta_i}\le1/8$. All $J_i\ge49/64$ and the triangulation exists. During straight interpolation from the regular vertices all determinants stay positive. The successive central angles in $(0,\pi)$ sum to $2\pi$ by continuity. As $|W_i e_i-\delta_i e_i|\le\sqrt{\eta_i}+|\det W_i|\le(17/16)\sqrt{\eta_i}$ by cancellation of one diagonal entry, \eqref{rg:transport} gives the upper bound using $1/2+(17/14)^2<2$.

\subsection{Compactness of nearly minimizing polygons}\label{art:compact}

Let $P_j$ be an arbitrary sequence with deficit tending to zero. We prove $d(P_j)\to0$. Use subsequences as above and fix the number of sides $k\le n$.

Write $u_j$ for the nonnegative minimizer on $P_j$ normalized by $\int_{P_j}u_j^{q_j}=1$. Its gradient norm is $O(\sqrt{\chi_j})$ and its boundary trace is bounded in $L^2$, since the normalized energy stays bounded and $\chi_j/\alpha_j\le1$. We also have a uniform bound in $L^4$. To see this, extend $u_j^2$ by zero. In each coordinate direction its total variation is bounded by
\[
 2\|u_j\|_2\|\nabla u_j\|_2+\int_{\partial P_j}u_j^2 .
\]
The $L^2$ norm of this extension is at most the geometric mean of the two variation bounds. On almost every coordinate line the absolute value is bounded by the variation along the line, including the jumps at the endpoints. We multiply the horizontal and vertical bounds and integrate by Fubini. This holds first for smooth functions on the closed polygon and then by approximation in $H^1$ and trace convergence. Since $\|u_j\|_2\le\|u_j\|_4$, the resulting quadratic inequality proves the bound. Thus no sets of area tending to zero can carry nonvanishing $L^2$ mass.

We apply Lemma~\ref{partition} at $b_{*,j}$. The bound is $|V|\le(g(V)-b_*)/(2\pi-kb_*)$, where $g(V)$ is its opening. The lemma gives at most $n(n+1)$ cells with at most $2n$ sides each. We pass to a subsequence with fixed counts and with limits for the masses $M_{ij}=\int_{V_{ij}}u_j^{q_j}$ and areas $a_{ij}=|V_{ij}|$. Let $E_{ij}$ be the gradient energy in $V_{ij}$ plus the trace energy on its base. The two inequalities in the summation proof imply
\begin{equation}\label{stab:vanish}
 E_{ij}/\chi_j-\widehat Z_j a_{ij}(M_{ij}/a_{ij})^{2/q_j}\longrightarrow0,\qquad
 \int_{\partial P_j\setminus\{\text{bases}\}} u_j^2\longrightarrow0.
\end{equation}
Indeed, each discarded term is nonnegative and the total deficit tends to zero.

Call a cell active if its limiting $q_j$-mass is positive. At least one is active and each active cell has area bounded away from zero. On an inactive cell $\int u_j\to0$ by H\"older, hence $\int u_j^2\to0$ by the $L^4$ bound. Its energy $E_{ij}/\chi_j$ tends to zero by \eqref{stab:vanish} and Jensen's inequality.

\paragraph{Active cells.} Each active cell has $\widehat H(V_{ij})-\widehat Z_j\to0$. For its area $S$ after scaling the base to length one, Section~\ref{art:variation} gives $\widehat H\ge c\chi_j^{-1}\min\{1/(a_{ij}S),\alpha_j/\sqrt{a_{ij}S}\}$, so $S$ stays away from zero. The upper bound for $S$ follows from the triangle containing the cell and the uniform lower bound for $b_{*,j}$. The base lengths in the original units are consequently bounded above and below. The normalized cells have bounded diameter and a subsequential convex limit, with a common interior ball eventually. The limiting opening is at least the limit of the old openings, after taking a subsequence. The area bound passes to the limit, so Section~\ref{art:limits} gives $\widehat H_\infty\ge\widehat Z_\infty$.

Uniform extensions, compactness in $L^p$ for $p>2$ and compactness of the trace onto the fixed base apply as in Section~\ref{art:variation}. The limit of the restrictions is nonzero. At $\chi_j\to1$ it has zero trace on the base, and at $\chi_j\to0$ it is constant since the gradient tends to zero. Lower semicontinuity of the appropriate limiting energy, using $\alpha_j/\chi_j\to1$ when $\chi_j\to0$, shows that it attains this bound, possibly with mass different from one. By \eqref{stab:vanish} and strict limiting comparison the cell is the reference triangle. This also forces $k=n$, since $a_{ij}\le (g(V_{ij})-b_{*,j})/(2\pi-kb_{*,j})$ and the positive intercept is bounded away from zero. When $\chi_j\to1$ this forces the Robin trace energy to tend to zero as well. The gradients multiplied by the domain indicators converge weakly by interior testing, convergence in measure of the domains and boundedness. Since the norms converge, the convergence is strong. Thus every active cell has limiting area $1/n$.

\paragraph{Matching the legs.}
We keep one active cell in a fixed frame by rigid motions. Each other active cell either converges in this frame or escapes every compact set, along a further subsequence. Denote the finite limiting family by $T_i$ and the limiting minimizers by $U_i$. The interiors of the $T_i$ are disjoint by convex convergence. For every smooth compactly supported vector field $F$ in the plane,
\[
 \int_{P_j}\big(u_j^2\operatorname{div}F+2u_j\nabla u_j\cdot F\big)
       =\int_{\partial P_j}u_j^2 F\cdot\nu .
\]
In the limit the inactive contributions vanish by Cauchy--Schwarz and \eqref{stab:vanish}. On the right only the bases of the finite limiting family can remain, since the integral of $u_j^2$ over the base of an inactive cell is at most $E_{ij}/\alpha_j\le E_{ij}/\chi_j$. The normal to each base agrees with the polygon normal almost everywhere there. We apply the same identity on the $T_i$ and cancel the bases to find
\begin{equation}\label{stab:balance}
 \sum_i\int_{\text{two legs of }T_i} U_i^2 F\cdot\nu_i=0 .
\end{equation}

Here the normals of the bases converge in the fixed frame and the traces of the minimizers converge strongly in $L^2$ after rescaling to a fixed interval. These statements also hold for cells whose vertices coalesce away from the base, since the extensions use a common interior ball and the base endpoints converge.

\begin{figure}[htbp]
\centering
\begin{tikzpicture}[x=1cm,y=1cm,line join=round,
  every node/.style={font=\small},edge/.style={draw=sea,line width=1.25pt},
  guide/.style={draw=grayblue,thin,dashed}]
  \begin{scope}
    \foreach \i in {0,...,6}{
      \coordinate (P\i) at ({90+360*\i/7}:1.8);
      \draw[grayblue!70] (0,0)--(P\i);
    }
    \fill[sea!8] (0,0)--(P6)--(P0)--cycle;
    \fill[navy!8] (0,0)--(P0)--(P1)--cycle;
    \draw[edge] (P0)--(P1)--(P2)--(P3)--(P4)--(P5)--(P6)--cycle;
    \draw[navy,thick] (0,0)--(P0);
    \draw[navy,->,thick] (-.35,.94)--(-.015,.94);
    \draw[navy,->,thick] (.35,.77)--(.015,.77);
    \node[navy] at (-.54,1.17) {$T_i$};
    \node[navy] at (.54,1.17) {$T_j$};
    \draw[grayblue] (-1,-1.94)--(-1,1.58);
    \fill[sea] (-1,1.3184) circle (1.9pt);
    \fill[sea] (-1,-1.3471) circle (1.9pt);
    \draw[guide] (P2)--(-1.75487,-1.94);
    \draw[guide] (P5)--(1.75487,-1.94);
    \draw[navy,<->] (-1.75487,-1.94)--(1.75487,-1.94)
      node[midway,fill=white,inner sep=2pt] {width};
    \node[navy] at (1.55,-1.12) {$L$};
    \node[sea,below] at (0,-2.18) {A component with paired legs};
  \end{scope}
  \begin{scope}[shift={(7.05,1.64)}]
    \coordinate (O) at (0,0);
    \coordinate (F) at (-2.30,-3.44);
    \coordinate (G) at (2.47,-3.44);
    \coordinate (I) at (-.50814,-.76);
    \coordinate (J) at (-.054,-.565);
    \coordinate (K) at (.48826,-.68);
    \fill[sea!8] (F)--(I)--(J)--(K)--(G)--cycle;
    \draw[navy,thick] (F)--(I)--(J)--(K)--(G);
    \draw[edge] (F)--(G) node[midway,below,sea] {base of length $L_i$};
    \draw[guide] (I)--(O)--(K);
    \fill[navy] (O) circle (1.45pt) node[above] {$O$};
    \draw[sea] (-1.71,-3.44) arc[start angle=0,end angle=56.23,radius=.59cm];
    \draw[sea] (1.88,-3.44) arc[start angle=180,end angle=125.68,radius=.59cm];
    \node[navy] at (-1.39,-3.05) {$\theta_{i1}$};
    \node[navy] at (1.52,-3.05) {$\theta_{i2}$};
    \node[navy] at (.045,-2.02) {$V_i$};
    \draw[grayblue,->] (1.18,-.19) -- (.33,-.19);
    \node[right,grayblue] at (1.19,-.19) {$h_i$};
    \draw[sea] (-123.766:.31) arc (-123.766:-54.32:.31);
    \node[sea,below] at (0,-3.82) {A cell and its containing triangle};
  \end{scope}\end{tikzpicture}
\caption{Left, shared legs carry opposite normals. A typical slice has its two extreme points on bases. Right, the two flanks determine an enclosing triangle. Its area gives a lower bound for the base length $L_i$ in terms of the area and two base angles of $V_i$.}\label{art:fig-legs}
\end{figure}
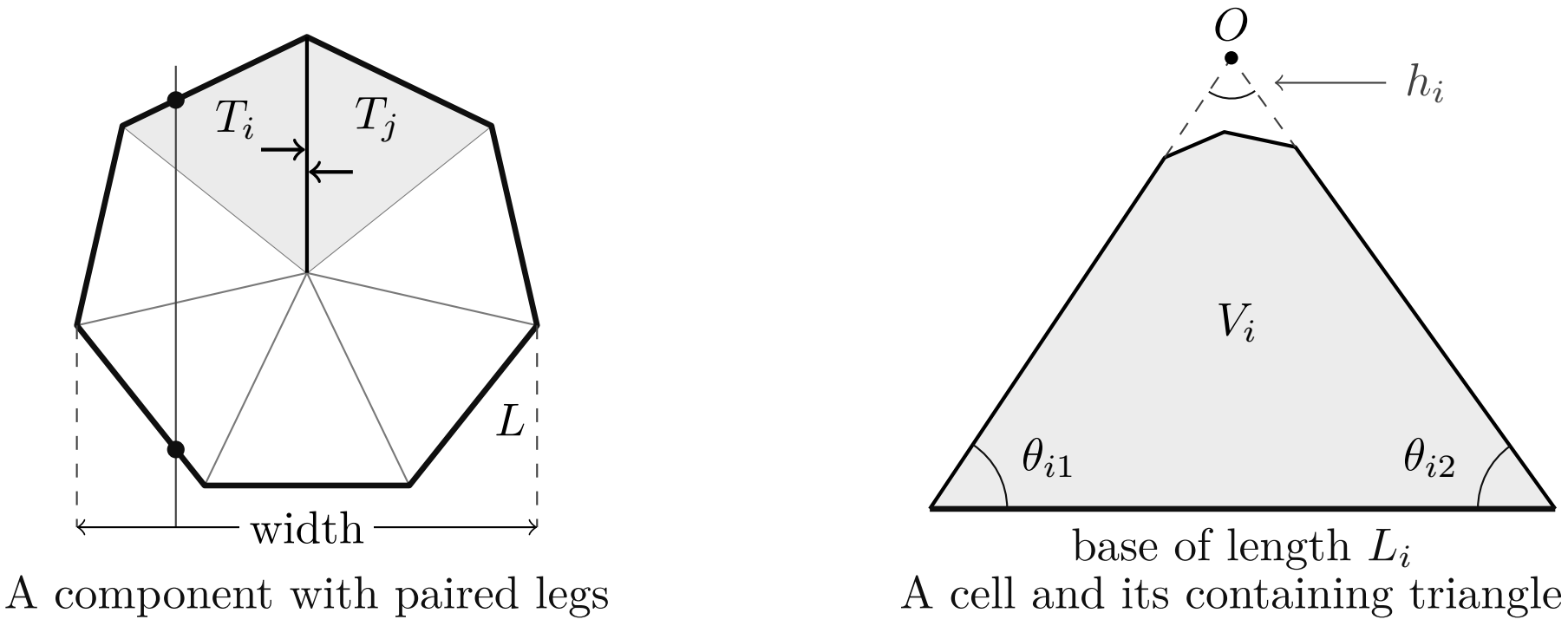

As illustrated in Figure~\ref{art:fig-legs}, every open leg is therefore paired with a leg on the opposite side, apart from finitely many endpoints and crossings. On an unpaired interval one could test \eqref{stab:balance} locally in the normal direction. The limiting traces are strictly positive on the open legs for all Robin parameters, including the two limiting problems. In the Dirichlet case we use even reflection on the open leg. At most one triangle on each side of a line can occupy an open interval there. This argument also applies when the minimizers tend to constants.

We consider a component of triangles connected by intervals of shared legs. Denote their number by $m$, their common base length by $L$, their closed union by $U$, and its convex hull by $H_c$. Every leg is paired within the component. Each vertex of $H_c$ is incident to at least two base ends. Indeed, the incident triangle rays at this point lie in a cone of angle strictly less than $\pi$. Their two extreme directions cannot be legs. A leg at an extreme direction would require a neighboring triangle across an initial segment, and that triangle must have an endpoint here since an extreme point cannot be interior to a segment. It would then give a ray outside the extreme direction. The two extreme rays are distinct since at least one nondegenerate triangle meets the point. Thus $H_c$ has at most $m$ vertices.

Moreover, the perimeter of $H_c$ is at most $mL$. Indeed, the projection of the connected $U$ onto any line fills the projection of $H_c$. For almost every projected coordinate in its interior the perpendicular slice through $U$ contains an interval and its two extreme points are on bases, because all legs are paired. Thus twice the width is bounded by the sum of the absolute projected lengths of the bases. We integrate in direction over a half circle. Each segment contributes twice its length and the width integral of a convex polygon is its perimeter, as one sees by projecting its two boundary chains.

The polygonal perimeter inequality in Section~\ref{art:sum} gives
\[
 \frac{m L^2}{4\tan(\pi/n)}=\frac mn=|U|
 \ \le\ |H_c|\ \le\ \frac{m L^2}{4\tan(\pi/m)}.
\]
We used the unit area normalization to express the base length. Since the total limiting area is at most one, $3\le m\le n$. Hence $m=n$ and all inequalities are equalities. The hull is regular and its area is one. The converging cells alone already fill that area in the limit, so $|P_j\mathbin{\triangle} R_n|\to0$ in this frame.

\subsection{From convergence in area to the vertices}
Each small disk about a vertex of $R_n$ eventually contains a polygon vertex. Otherwise, inside that disk the polygon boundary is a union of at most $n$ disjoint straight chords. We take subsequential limits of their supporting lines, discarding any chords absent along the subsequence. The regular boundary in the disk must lie in the union of these lines, since a smaller disk missing them would eventually be entirely inside or outside $P_j$. Both noncollinear incident edges must therefore occur, requiring two lines that cross strictly inside the disk. The approximating chords would cross there as well, which contradicts simplicity. Taking disjoint disks and then shrinking them gives convergence of all $n$ vertices. Points this close to the regular vertices are in strictly convex position, and a simple cycle through all of them must follow hull order. Indeed, a diagonal would leave vertices on both sides that cannot be joined in the remaining path without crossing it. This proves the asserted sequential compactness.

\paragraph{The masses of the cells.}
The $n$ limiting active triangles are the regular central triangles and each limiting mass is $1/n$. In the equality argument above their closed union is all of $R_n$ since its complement there is relatively open and has zero area. The paired legs leave only bases on the regular boundary, apart from finitely many points. The sum of all base lengths is the regular perimeter. There can be no overlap of positive length or interior base segment. Each base therefore occupies a whole side, since it is straight and has length $L$. The isosceles triangles are then the central ones.

By uniqueness each limiting minimizer on such a triangle is a positive multiple of the corresponding normalized reference minimizer. On every common radius \eqref{stab:balance} makes the two traces agree, since they are nonnegative. The normalized minimizers agree there by reflection and are strictly positive on the open radius. Hence the multiples are equal all around the polygon, and the mass normalization makes their common value one, which recovers the masses even at $q_\infty=2$.

\subsection{Recovering the sides from the two angles}\label{art:recovery}
Suppose the lower bound of Theorem~\ref{art:D} fails. There exists a sequence with $d(P_j)>0$ and $\Delta(P_j)/d(P_j)^2\to0$. In particular, $\Delta(P_j)\to0$. We use the same sequence, subsequence and partitions as in Section~\ref{art:compact}. Eventually the polygons are strictly convex $n$-gons, so only the first weighted distance diagram in Section~\ref{art:partition} is used, with no vertex cuts. There are exactly $n$ cells with the polygon sides as bases. All are active by the preceding argument. Their areas tend to $1/n$, their masses have positive limits, and the weight stationarity equation gives $a_i=K(h_i)$ exactly. We suppress the sequence index and set $E^2=\sum_i D_i$ with $D_i$ as in Section~\ref{art:two}.

By restriction and Jensen as in Section~\ref{art:sum}, Theorem~\ref{rg:angles} gives
\[
 \Delta(P)
 \ \ge\ \sum_i a_i (M_i/a_i)^{2/q}
      \left(\sqrt{1+\kappa_n D_i/a_i}-1\right)
 \ \ge\ c E^2
\]
along the subsequence, so $E=o(d(P))$. Write $L_i$ for the length of side $i$ and $\theta_{i1},\theta_{i2}$ for its cell angles. The two flanks bound a containing triangle, so
\[
 L_i^2\ \ge\
 \frac{2K(h_i)\sin h_i}{\sin\theta_{i1}\sin\theta_{i2}}
 \ \ge\ L^2-C E .
\]
The middle expression equals $L^2$ at the regular angles, with derivatives bounded uniformly there since $K'$ is bounded. This controls all the negative deviations of side length. The perimeter estimate of Section~\ref{art:transport} gives
\[
 0\le\sum_i(L_i-L)\le C d(P)^2,\qquad
 |L_i-L|\le C(E+d(P)^2).
\]
Each vertex angle is the sum of two incident cell angles and thus differs from the regular angle by at most $2E$. Align one vertex and its outgoing side direction. Summing first the errors of the exterior angles and then the errors of the edge vectors gives
\[
 d(P)\le C(E+d(P)^2)=o(d(P)),
\]
a contradiction. The argument uses only that the cell is contained between its two flanks.

The endpoint assertions follow at fixed polygon by the two limiting problems of Section~\ref{art:two}. Area-preserving linear stretches of the regular polygon give strictly positive distances tending to zero, which proves optimality of the power and completes Theorem~\ref{art:D}. \hfill$\square$

\paragraph{Consequences.}
The truncated relative deficits $\min(1,\Delta(P))$ for any two choices of exponents and Robin parameters, including perimeter and the full Dirichlet problem, are comparable by constants depending only on $n$, since each is comparable to $d(P)^2$. Each is also bounded below by a positive constant times $\min(1,d_H^2/A)$, where $d_H$ is the least Hausdorff distance of the closed polygons over rigid alignments. Near the regular polygon we take convex combinations of the aligned vertices to see $d_H\le\sqrt{nA}\,d(P)$, and elsewhere we use truncation.

\section{A bound independent of the number of sides at fixed perimeter}\label{art:perimeter}

At fixed perimeter a dilation reduces the analytic problem to an estimate of the area deficit, which is purely geometric. Indrei and Nurbekyan~\cite{IN} bound the polygonal isoperimetric deficit from below by the variances of the side lengths and of the radii and by the deviation from convexity. Here we need the Hausdorff distance and a constant independent of the number of sides. We follow the comparison by support functions and the homotopy in \cite[\S6.3.5]{Wang}. Keeping the losses in the successive comparisons separate and estimating a remainder for the secant improves the factor $2$ in \cite[(18)]{Wang} to $1$.

\begin{lemma}\label{art:iso}
Let $P$ be a simple polygon of perimeter $L$ with at most $n$ sides, $R=R_{n,L}$ the regular $n$-gon of perimeter $L$, and $A_*=|R|$. Then
\[
 \mathfrak h(P,R)^2\le L^2\left(1-\frac{|P|}{A_*}\right),
\]
where $\mathfrak h$ denotes Hausdorff distance of the closed regions minimized over rigid motions.
\end{lemma}

\begin{proof}
Let $K$ be the convex hull of the closed polygon and $\ell$ its perimeter. Write $y=\pi/n$, $\sigma=n\tan y$, so $A_*=L^2/(4\sigma)$. We use all outward normals to $K$, repeating normals if necessary to have $n$ of them. Write $\theta_i$ for their successive angular gaps and put
\[
 s=\sum_i\tan(\theta_i/2)\ge\sigma,\qquad
 r=\ell/(2s),\qquad r_0=L/(2\sigma).
\]
Let $W$ have these normals and inradius one, centered at the origin. Let $W_0$ be its regular counterpart. Thus $|W|=s$, its perimeter is $2s$, and $R=r_0W_0$. We use the decomposition
\begin{align}
 \delta=1-|P|/A_* &= d_1+d_2+d_3+d_4,\label{art:split}\\
 d_1=1-\ell^2/L^2,\qquad d_2&=(\ell/L)^2(1-\sigma/s),\notag\\
 d_3=(sr^2-|K|)/A_*,\qquad d_4&=(|K|-|P|)/A_*.\notag
\end{align}
All terms are nonnegative, as will also follow below. We use $d_1$ to bound the distance from $P$ to $K$, $d_3$ for the distance from $K$ to $rW$, and $d_2$ together with $\delta$ for the distance from $rW$ to $R$.

\paragraph{The hull and its side normals.}
The hull vertices occur in cyclic order on the polygon, since disjoint arcs in a closed disk cannot connect alternating boundary points. We pair each arc between successive hull vertices with its chord at equal fractions $v$ of their lengths $b$ and $d$. If $X$ is the point on the arc with endpoints $A,B$, then
\[
 |X-(1-v)A-vB|^2
 =(1-v)|X-A|^2+v|X-B|^2-v(1-v)d^2
 \le v(1-v)(b^2-d^2)\le (L^2-\ell^2)/4 .
\]
Indeed, $b-d\le L-\ell$ and $b+d\le L+\ell$. The straight homotopy between the two curves misses every point at distance greater than $L\sqrt{d_1}/2$ from the polygon boundary. For an interior point of $K$ missed by this homotopy the winding numbers agree, so it belongs to $P$. Taking closures gives $d_H(\overline P,K)\le L\sqrt{d_1}/2$, with $d_H$ the ordinary Hausdorff distance.

For a convex polygon with support function $p$ in the angle variable, $p+p''$ is a sum of point masses at its normals, of weights equal to the side lengths. Between normals $p$ is a vertex projection and the derivative jumps by the side length. Thus the perimeter is $\int p$ and the area is $\frac12\int(p^2-p'^2)$, by summing oriented triangle areas. Set $H=p_K-p_{rW}$. The perimeters agree, so $\int H=0$. The mixed area term $\int p_{rW}(p_K+p_K'')$ equals $r\ell=2sr^2$, since $p_{rW}=r$ at each side normal of $K$. It therefore equals $\int p_{rW}(p_{rW}+p_{rW}'')=2|rW|$. Inserting $p_K=p_{rW}+H$ in the area formula, we find that the terms linear in $H$ cancel and $|K|=sr^2+\frac12\int(H^2-H'^2)$. Hence
\[
 2A_*d_3=\int_0^{2\pi}(H'^2-H^2).
\]
We translate $K$ and $\overline P$ together to remove the first harmonics of $H$. Then $H(\phi)=\sum_{j\ge2}\rho_j\cos(j\phi-\phi_j)$ with $\rho_j\ge0$, so $2A_*d_3=\pi\sum_{j\ge2}(j^2-1)\rho_j^2$ and $\|H\|_\infty\le\sum_{j\ge2}\rho_j$. By Parseval and Cauchy--Schwarz, using $\sum_{j\ge2}1/(j^2-1)=3/4$ and $A_*\le L^2/(4\pi)$,
\[
 d_3\ge0,\qquad d_H(K,rW)^2=\|H\|_\infty^2
 \le\frac{3A_*}{2\pi}d_3\le\frac{L^2}{24}d_3.
\]
The distance identity follows from the supporting half-planes, since adding a disk adds its radius to every support value.

\paragraph{Matching the normals.}
Write $E=s-\sigma$, $a=2y$, $w=\tan y$. For $F(v)=\tan(v/2)$ the second derivative is increasing on $[0,\pi)$. Its tangent remainder at $a$ divided by $(v-a)^2$ is therefore minimized at zero, by the integral remainder formula. This gives
\[
 \sum_i(\theta_i-a)^2\le E/c,\qquad
 c=\frac{y\sec^2 y-\tan y}{4y^2}.
\]
Each difference of two partial sums of $\theta_i-a$ is the inner product of this vector with a block indicator minus its mean. The latter has norm at most $\sqrt n/2$. We rotate $W_0$ to center the range of partial sums. The angular error in each pair of matched normals is then at most
\[
 \eta=\frac14\sqrt{n E/c}.
\]
On any ray the angular distances $v,v_0$ to the nearest respective normal satisfy $|v-v_0|\le\eta$ and $v_0\le y$. The radial functions are $\sec v,\sec v_0$. With $p=\sec y\tan y$ and $z=\sigma/s$ one has
\begin{equation}\label{art:linear}
 \frac{rp\eta}{L}=C_y\sqrt{z d_2},\qquad
 C_y^2=\frac{y^2\tan y}{16(y-\sin y\cos y)}<\frac15 .
\end{equation}
Indeed, $\tan y/y$ increases and $(y-\sin y\cos y)/y^3=2\int_0^1 t^2(\sin(ty)/(ty))^2\dd t$ decreases. At $y=\pi/3$ the bound follows from $157/50<\pi<22/7$ and $\sqrt3<1733/1000$.

\paragraph{The remainder on a ray.}
Let $x=\max_i\theta_i/2$, $T=\tan x$. Up to $y$ the derivative of the secant is at most $p$. For larger angles we use
\[
 B=\sec x-\sec y-p(x-y)
   =\int_w^T\frac{t\sqrt{1+t^2}-w\sqrt{1+w^2}}{1+t^2}\dd t .
\]
For $t\ge w$ the numerator is nonnegative. Dividing it by $\sqrt{1+t^2}$ gives
\[
 t-w\sqrt{\frac{1+w^2}{1+t^2}}\le t-\frac{w^2}{t}\le\sqrt{t^2-w^2}.
\]
By Cauchy--Schwarz and the tangent remainder for the largest gap,
\begin{equation}\label{art:secant}
 B^2\le (T-w)\int_w^T\frac{t^2-w^2}{1+t^2}\dd t
 =(T-w)\big(T-w-(x-y)\sec^2 y\big)\le (T-w)E .
\end{equation}
Also $s-T\ge\pi-x\ge\pi/2$ and $(n-2)\tan y\le\pi$ by $\sin y\le y$, $\cos y\ge1-2y/\pi$. Hence $T-w\le s-\sigma/2$.

If the radial value of $rW$ is larger, its excess over that of $R$ is at most $r(p\eta+B)$ since $r\le r_0$. By \eqref{art:linear}--\eqref{art:secant}, after division by $L$ this is at most
\[
 \left(C_y\sqrt z+\tfrac12\sqrt{1-z/2}\right)\sqrt{d_2}
 \le \sqrt{2C_y^2+1/4}\,\sqrt{d_2}
 \le \sqrt{13/20}\,\sqrt{d_2}.
\]
In the opposite direction the excess is at most $rp\eta+(r_0-r)\sec y$. Here $r/r_0\ge1-\delta$ by \eqref{art:split} and $r_0\sec y/L=1/(2n\sin y)<1/5$. Thus the normalized excess is at most $\sqrt{d_2/5}+\delta/5$.

Matching along rays bounds the Hausdorff distance of the two centered polygons. We add the hull and support function estimates. By Cauchy--Schwarz, $\mathfrak h(P,R)/L$ is at most
\[
 \max\left\{\sqrt{1/4+1/24+13/20},\
              \sqrt{1/4+1/24+1/5}+1/5\right\}\sqrt\delta
 \le\sqrt\delta ,
\]
as claimed.
\end{proof}

\paragraph{Proof of the fixed-perimeter assertion.}
Let $\mu=\sqrt{1-\delta}$, so $\mu R$ has the area of $P$ and $\mu\le1$. When a function on $R$ is transplanted to $\mu R$, its $q$-mean does not change, and the two terms of its energy per unit area are multiplied by $\mu^{-2}$ and $\mu^{-1}$. Hence $\overline\Lambda_{q,\alpha}(\mu R)\ge\mu^{-1}\overline\Lambda_{q,\alpha}(R)$ for $-\infty\le q\le2$. Theorem~\ref{art:A} and Lemma~\ref{art:iso} give
\[
 \frac{\overline\Lambda_{q,\alpha}(P)}{\overline\Lambda_{q,\alpha}(R)}
 \ge(1-\delta)^{-1/2}\ge1+\frac\delta2\ge1+\frac{\mathfrak h(P,R)^2}{2L^2}.
\]
For $1\le q\le2$ we multiply by $(|P|/|R|)^{1-2/q}$ and get
\[
 \frac{\Lambda_{q,\alpha}(P)}{\Lambda_{q,\alpha}(R)}
 \ge (1-\delta)^{-(2/q-1/2)}
 \ge 1+(2/q-1/2)\,\frac{\mathfrak h(P,R)^2}{L^2}.
\]
The equality case follows from Theorem~\ref{art:A}. For the Dirichlet problem the same proof gives the exponent $2/q$ by using only the gradient term and the fixed-area limit.

To see that the power of the distance is optimal, we center $R$ at the origin and apply the stretch $\operatorname{diag}(e^\epsilon,e^{-\epsilon})$ with $\epsilon>0$ and the first axis along a diameter. We transplant the minimizer $u$ on $R$. The stretch preserves areas and hence the $q$-mean. By symmetry $\int_Ru_x^2=\int_Ru_y^2$, so the gradient term is multiplied by $\cosh2\epsilon$. A side with unit tangent $\tau$ is stretched by the factor $1+\epsilon(\tau_x^2-\tau_y^2)+O(\epsilon^2)$. The integral of $u^2$ is the same over all sides, and the sum of $\tau_x^2-\tau_y^2$ over the sides is zero, so the boundary term and the perimeter are multiplied by $1+O(\epsilon^2)$. Scaling back to perimeter $L$, we get a quotient deficit $O(\epsilon^2)$. The diameter increases by $\epsilon\operatorname{diam}R+O(\epsilon^2)$, and the difference in diameters is at most twice the Hausdorff distance. \hfill$\square$

\section{Simultaneous energy comparison}\label{new:paired}
In this section we prove Theorem~\ref{art:F} on the simultaneous comparison of the gradient energy and the boundary energy. It replaces the Robin parameter by a constraint on one of the two energies.

For a polygon $P$ and $\|u\|_{L^q(P)}=1$ we put
\[
 G(u)=\int_P|\nabla u|^2,\qquad B(u)=\int_{\partial P} u^2,\qquad
 m_P(e)=\min_{G(u)\le e} B(u)\quad(e\ge0).
\]
Throughout this section the functions are normalized by $\|u\|_{L^q}=1$. The normalization makes $m_P(0)=|P|^{-2/q}\operatorname{Per}(P)$, and its first zero is $\Lambda_q^{\mathrm D}(P)$. With $R=R_n$ of the same area as $P$, we use the factor $K=1+c_n d(P)^2$ of Theorem~\ref{art:D}. The quotients $\Lambda_{q,\alpha}(P)$ for $\alpha>0$ determine the supporting lines of the graph of $m_P$. Once $m_P$ is shown to be convex, the comparison of these quotients for all $\alpha$ is equivalent to a comparison of the functions $m_P$ and $m_R$.

\begin{mainthm}[Simultaneous comparison]\label{art:F}
Under the assumptions of Theorem~\ref{art:A} and for $1\le q\le2$,
\begin{equation}\label{new:profile}
 m_P(e)\ge K m_R(e/K)\qquad(e\ge0).
\end{equation}
For every $u\in H^1(P)$ with $\|u\|_{L^q(P)}=1$ there is a $v\in H^1(R)$ with $\|v\|_{L^q(R)}=1$ such that
\[
 K G(v)\le G(u),\qquad K B(v)\le B(u).
\]
In particular, for every coordinatewise nondecreasing $F:[0,\infty)^2\to[0,\infty)$,
\begin{equation}\label{new:joint}
 \inf_{u\ {\rm on}\ P} F(G(u),B(u))
 \ \ge\ \inf_{v\ {\rm on}\ R} F(KG(v),KB(v)).
\end{equation}
\end{mainthm}

\begin{proof}
For fixed $e$ the feasible class is nonempty and bounded in $H^1(P)$ by the Poincar\'e inequality and the mass constraint. Weak compactness, strong $L^q$ convergence and lower semicontinuity of the two energies give existence and lower semicontinuity in $e$. To see convexity, given competitors $u,v$ we put $w=((1-t)u^2+tv^2)^{1/2}$ for $0\le t\le1$. The gradient bound for the Euclidean norm gives $G(w)\le(1-t)G(u)+tG(v)$, and the boundary integral is the weighted mean. Concavity of $s^{q/2}$ gives $\int w^q\ge1$. Normalizing $w$ can only lower both energies.

Consequently,
\begin{equation}\label{new:dual}
 \Lambda_{q,\alpha}(P)=\inf_{e\ge0}\{e+\alpha m_P(e)\},\qquad
 m_P(e)=\sup_{\alpha>0}\frac{\Lambda_{q,\alpha}(P)-e}{\alpha}.
\end{equation}
The first identity follows by testing in both directions, and implies the inequality $\ge$ in the second. At an interior point with positive value, the nonincreasing convex function $m_P$ has a supporting line of negative slope $-1/\alpha$ since it eventually vanishes. We use this value of $\alpha$. At a zero send $\alpha\to\infty$, and at $e=0$ we use right continuity and the bound $G(u_\alpha)\le\alpha m_P(0)$ for a minimizer $u_\alpha$.

We insert Theorem~\ref{art:D} in \eqref{new:dual} and take the supremum to obtain \eqref{new:profile}. Take $v$ to attain $m_R(G(u)/K)$ and then apply monotonicity of $F$.
\end{proof}

\begin{corollary}[Nonlinear boundary terms]\label{new:nonlinear}
For $\tau>0$ and $s>0$ define
\[
 M_{\tau,s}(P)=\inf_{\|u\|_q=1}\big\{G(u)+\tau B(u)^s\big\}.
\]
Then $M_{\tau,s}(P)\ge K^{\min(1,s)} M_{\tau,s}(R)$, with strict shape comparison $M_{\tau,s}(P)>M_{\tau,s}(R)$ if $P$ is not congruent to $R$.
\end{corollary}
\begin{proof}
We use \eqref{new:joint} and $K\ge1$. The infimum on $R$ is attained by the same compactness argument as above and is positive, since the only constant with zero trace is zero.
\end{proof}

The power here acts on the total trace integral. For arbitrary nondecreasing $F$ equality need not be rigid. Both profiles in \eqref{new:profile} vanish for large $e$. The proof uses only the uniform quotient comparison in $\alpha$, so it also applies at fixed perimeter using the lower factor of Theorem~\ref{art:E}, and to mixed cells of fixed area and opening with $K=1$ and boundary integral on the base alone.

\section{The order of the stability constant and estimates on thin cells}\label{un:thin}

For the truncated vertex distance \eqref{art:distance} let
\[
 c_n^{\rm opt}=\inf\frac{\Lambda_{q,\alpha}(P)/\Lambda_{q,\alpha}(R_n)-1}{d(P)^2},
\]
where the infimum is over the class in Theorem~\ref{art:A} with $d(P)>0$ and over all $\alpha>0$ and $1\le q\le2$. In particular, a polygon missing a side has distance one. In the next three sections $c,C$ are positive absolute constants which can change from line to line. The notation $X\lesssim Y$ means $X\le CY$, and $X\asymp Y$ denotes the two inequalities.

\begin{mainthm}[Dependence on the side count]\label{art:G}
For every $n\ge3$,
\[
 c n^{-4}\le c_n^{\rm opt}\le C n^{-4}.
\]
More precisely, write
\[
 \gamma=2\pi/n,\qquad \omega=\gamma+(1+\alpha\sqrt A)^{-1},
 \qquad \varrho=\gamma\omega .
\]
Then $\Delta(P)\ge c\gamma^2\varrho$ for polygons with fewer than $n$ sides or with a reflex vertex. For convex $n$-gons,
\begin{equation}\label{un:conv}
 \Delta(P)\ \ge\ c\varrho\min\{\gamma^2,\gamma d(P)^2\}.
\end{equation}
The lower bounds pass to the perimeter and Dirichlet limits of Theorem~\ref{art:D}.
\end{mainthm}

The upper bound and the $n^{-4}$ lower bound for fewer sides follow from Theorem~\ref{art:C} applied at $k=n-1$ for $n\ge4$. For $n=3$ a fixed nonregular triangle gives a finite upper bound. We need a lower bound for exactly $n$ sides as $n\to\infty$. For the finitely many small indices, Theorem~\ref{art:D} suffices, since a sufficiently small neighborhood of the regular vertex tuple, at fixed $n$, consists of strictly convex polygons.

The quantity $\gamma^2\varrho$ is the order of the intercept $b_*$, see \eqref{un:margin}.

We first estimate how much the mean energy of a thin cell increases when its two base angles differ. We then choose a partition in which the opening of each cell depends on both its area and its share of the energy of a test function. Finally, we prove that a polygon with $\Delta=o(\gamma^2\varrho)$ must be convex and estimate its vertices. The last step needs the order of the sides and control of narrow protrusions, since the distance in the theorem uses the individual vertices.

\subsection{A sector comparison and its remainders}\label{un:sector}
We compare a cell with the circular sector of the same opening by rearrangement. The support function of the sector vanishes on the normals of the free sides, so the anisotropic isoperimetric inequality involves only the part of the level lines inside the cell and the base.

We work in a convex cell of opening $0<h<\pi$ scaled to area $h/2$ and write $b$ for the Robin parameter in these units. The two flanks determine a containing triangle. We point the $x$-axis from its apex toward the base along the bisector. Let $W$ be the closed sector of radius one and angle $h$ centered on that direction, with vertex zero. Its support function is $j_W$. On a free side $j_W(\nu)=0$, since the outward normals along the free chain lie between the two flank normals along the arc of length $\pi-h$. Write $X$ for the signed difference of the two base angles. The base normal makes angle $|X|/2$ with the axis. Thus
\[
 \sigma=j_W(\nu_{\rm base})=\cos\big((|X|-h)_+/2\big)>0.
\]
Let $D(b)$ be the minimum mean energy on the unit disk with Robin parameter $b$ on the full circle, and $v=v_b$ its positive radial minimizer with $2\int_0^1 r v^q\,\dd r=1$. Radiality follows from uniqueness. Put
\[
 g=-v'/v,\qquad g(0)=0,\quad g(1)=b,\qquad
 g'+g/r=g^2+D(b)v^{q-2}.
\]
Then $g$ is strictly increasing. Indeed, $v'<0$ at positive radii by radial integration, $g'(0)>0$, and at a first zero of $g'$ the differentiated equation gives $g''>0$. Also $g(r)/r$ is nondecreasing, by integration since the right side is increasing.

Here and below, with $\chi=b/(1+b)$, we use
\begin{equation}\label{un:diskbd}
 D(b)\asymp\chi,\quad v(0)\asymp1,\quad
 -v'(r)\asymp\chi r,\quad |v''|\le C\chi,\quad
 v(r)\asymp (1+b)^{-1}+1-r .
\end{equation}
For the first bound we compare with the coercive quadratic form at $b=1$ and use a constant and a fixed smooth compactly supported test function. For the upper bound on $v(0)$, $-v'(r)\le D(b)r v(0)^{q-1}/2$ and $v(0)\ge1$ give $v\ge v(0)/2$ on a fixed central interval, so normalization suffices. The same interval and the radial equation give the lower derivative bound. The remaining assertions follow from the equation and $bv(1)=-v'(1)$. Testing the problem at $b$ by the minimizer at $b'\in[b,2b]$ gives
\begin{equation}\label{un:gainb}
 D(b')-D(b)\ge 2(b'-b)v_{b'}(1)^2\gtrsim(b'-b)/(1+b)^2.
\end{equation}

For a nonnegative function $u$ on the cell $V$, normalized by $\av_V u^q=1$, we set
\[
 {\cal E}(u)=\frac1h\left(\int_V|\nabla u|^2+b\int_{\Gamma}u^2\right),
 \qquad |\{u>t\}|=\tfrac h2 r(t)^2 .
\]
Let $f$ denote its decreasing rearrangement on the radius with measure $r\,\dd r$ for area divided by $h$. We first take $u$ positive and piecewise affine with distinct nodal values. Then $f(r(t))=t$ at interior levels. We use the Wulff inequality (the anisotropic isoperimetric inequality)
\begin{equation}\label{un:wulff}
 \int_{\partial\{u>t\}}j_W(\nu)\,\dd s\ge h r(t).
\end{equation}
For polygonal sets this follows by taking the right derivative at zero of the Brunn--Minkowski inequality for addition of $\epsilon W$. Edge strips contribute the support functions and the vertex errors are $O(\epsilon^2)$ for each $t$ that is not a nodal value. This argument also applies to the unit disk as $W$, with $h=2\pi$, when the whole boundary carries the Robin condition and $V$ need not be convex.

We use $u\,l(u)$ as a comparison value for $|\nabla u|$. Since $j_W(\xi)\le|\xi|$, we have $|\nabla u|^2\ge2p\,j_W(-\nabla u)-p^2$ with $p=u\,l(u)$. By the coarea formula the integral of $2p\,j_W(-\nabla u)$ is the integral over $t$ of $2t\,l(t)$ times the weighted length of the level line $\{u=t\}$ inside $V$. The rest of $\partial\{u>t\}$ lies on the free sides, where $j_W(\nu)=0$, or on the base, where $j_W(\nu)=\sigma$ and $\sigma l(t)\le b$. The boundary energy covers the contribution of the base, and \eqref{un:wulff} applies to the whole boundary of $\{u>t\}$. Completing a square on the interior level curves in this way gives, for any bounded measurable $0\le l(t)\le b/\sigma$,
\begin{equation}\label{un:co}
 {\cal E}(u)\ge
 \int_0^\infty 2t l(t) r(t)\,\dd t
 -\int_0^1 f^2 l(f)^2 r\,\dd r .
\end{equation}
The full boundary contribution is obtained by integrating $2bt$ on the part of $\Gamma$ above level $t$. The omitted terms include
\begin{equation}\label{un:coerrors}
 \begin{split}
 &\frac1h\int_V \left(|\nabla u|^2+p^2-2p j_W(-\nabla u)\right),\quad p=u\,l(u),\\
 &\frac1h\int_0^\infty 2t l(t)
       \left(\int_{\partial\{u>t\}}j_W(\nu)\,\dd s-h r(t)\right)\dd t ,
 \end{split}
\end{equation}
both nonnegative. This follows by the coarea formula and \eqref{un:wulff}.

We take $l(t)=g(r(t))$. Since $g(0)=0$, the layer formula and Fubini give
\[
 \int_0^\infty 2t\,r(t) g(r(t))\,\dd t=\int_0^1 f(r)^2(rg(r))'\,\dd r .
\]
This identity also holds for disconnected sets and gaps in the range of $u$. The right side of \eqref{un:co} consequently equals
\[
 \int_0^1 f^2\big((rg)'-rg^2\big)\,\dd r
 = D(b)\int_0^1 f^2 v^{q-2}r\,\dd r\ \ge\ D(b)/2 .
\]
The equality uses $(rg)'=r(g^2+D(b)v^{q-2})$, which is the equation for $g$. The last step is Jensen's inequality for the probability $2v^q r\,\dd r$ and the function $(f/v)^q$, whose mean is $2\int_0^1f^qr\,\dd r=1$. Using $v_{b/\sigma}$ in the same argument proves
\begin{equation}\label{un:sectorlb}
 H(V)\ge D(b/\sigma).
\end{equation}
For the disk with the Robin condition on the whole boundary we use the same proof with $\sigma=1$. The inequalities extend by approximation. For use of the remainders on a positive minimizer in $V$, the distribution has no atoms. On interior compact sets the solution is smooth with strictly negative Laplacian, whereas on a level set of positive measure the first and second derivatives would vanish almost everywhere. Approximation uniformly and in $H^1$ by positive piecewise affine functions is possible by extension, smoothing and interpolation. Distribution functions then converge uniformly and the first integral in \eqref{un:coerrors} converges. Alternatively all the coarea estimates below may be applied to the approximants first.

\paragraph{An upper bound for the reference triangle.}
With $I=I(h,h/2)$ in the present units, uniformly as $h\to0$,
\begin{equation}\label{un:sectorup}
 H(I)\le D(b)\left(1+C\left(\frac{h^2}{1+b}+h^3\right)\right).
\end{equation}
In polar coordinates let its radial boundary be $1+\delta(\phi)=
\sqrt{h/(2\tan(h/2))}\sec\phi$, $|\phi|\le h/2$. With angular averages denoted by bars, $\|\delta\|_\infty\le Ch^2$, $\|\delta'\|_\infty\le Ch$ and $2\bar\delta=-\overline{\delta^2}$. We transport $v$ by the radial map
$\rho=r+\delta(\phi)(1-(1-r)/h)_+$, keeping $\phi$ fixed. On $1-h<r<1$ the mass weight is $\rho\rho_r$ and the gradient weight for $v'^2$ is
$\rho(1+\rho_\phi^2/\rho^2)/\rho_r$. Each has angular mean $r+O(h^2)$ by expansion, since $\rho_r=1+\delta/h$ there. Elsewhere both weights are $r$, so the error in the average of the $q$th power is $O(h^3)$ and the bulk energy error is $O(h^3\chi^2)$. The trace is constant on the base and the relative length error is $O(h^2)$, so \eqref{un:diskbd} gives \eqref{un:sectorup}.

\subsection{Control of the base angles for large Robin parameters}\label{un:trans}
We prove the following uniform implication. The implied constant in the conclusion may depend on the fixed constant in the hypothesis.
\begin{lemma}\label{un:tilt}
For a convex mixed cell of opening $h\downarrow0$ of arbitrary area, with $I$ the isosceles triangle of the same opening and area,
\[
 H(V)/H(I)\le1+C_0 \left(h^3+\frac{h^2}{1+b}\right)\quad\Longrightarrow\quad |X|\le C_1 h .
\]
Here $b$ is the Robin parameter after rescaling to area $h/2$. The Robin parameter and the exponent may vary with the cell.
\end{lemma}
\begin{proof}
We rescale to the units of Section~\ref{un:sector}. If $b\le h^{-1}$, \eqref{un:sectorlb}, \eqref{un:gainb} at $b'=\min(2b,b/\sigma)$, and \eqref{un:sectorup} give
\[
 \frac{(|X|-h)_+^2}{1+b}\lesssim
 \frac{h^2}{1+b}+h^3 ,
\]
which suffices. Suppose $b\ge h^{-1}$, so a normalized minimizer satisfies
$0\le{\cal E}(u)-D(b)/2\le C h^3$.

\paragraph{The shape in stretched coordinates.}
We use coordinates $(x,Y)$ with $y=hY$ and translate the origin. The cell has the form
\[
 0<Y<L,\qquad \phi(Y)<x<F(Y)=a+tY,\quad
 |t|=h|\tan(X/2)| .
\]
The negative $x$-component of every free normal bounds the absolute value of its $y$-component times $\tan(h/2)$. Thus the free chain is a convex graph with $|\phi'|\le h\cot(h/2)\le2$ and the base joins its endpoints, so $|t|\le2$. The area in these coordinates is $1/2$. For $d=\max(F-\phi)$ concavity gives $1/2\le Ld\le1$. Integrating on the horizontal segments from the base gives
\[
 \int u^2\,\dd x\,\dd Y
 \le 2d\int_0^L u(F(Y),Y)^2\,\dd Y+2d^2\int u_x^2\,\dd x\,\dd Y
 \lesssim d/b+d^2.
\]
In this formula and below we write $u$ also for its pullback. The left side is at least $1/2$, which proves $d\gtrsim1$, and $d\le4L$ gives upper and lower bounds for both $L$ and $d$. The stretched convex domains have a uniform diameter bound and contain a ball of fixed radius, since they contain the triangle from the base to a point of maximal horizontal thickness. In the rest of the proof, norms over these domains use $\dd x\,\dd Y$. Then the energy bound gives uniform $H^1$ and $L^4$ bounds in stretched coordinates by the extension argument in Section~\ref{art:variation}.

\paragraph{Closeness of the radial profile.}
For fixed $h,b,q$ we approximate the continuous minimizer uniformly and in $H^1$, first by smooth functions and then by piecewise affine functions with distinct nodal values. We may contract the argument towards an interior point before smoothing. After normalizing each approximant $u_j$ by $\av_V u_j^q=1$, trace convergence gives $0\le{\cal E}(u_j)-D(b)/2\le Ch^3$ for all sufficiently large $j$. Write $z=-f'$. In \eqref{un:co}, we take $l(f)=\min(b,z/f)$ on the interior range and $l=b$ below it. This gives
\[
 {\cal E}(u)\ge b f(1)^2+\int_0^1\big(z^2-(z-bf)_+^2\big)r\,\dd r.
\]
The rearrangement of each approximant is absolutely continuous by the piecewise quadratic area distribution, with positive density on the open intervals between consecutive nodal values. The difference in the integrand is understood as $2bfz-b^2 f^2$ when $z>bf$. Subtracting the previous bound with $l=g(r(t))$, we put
\[
 e=\min(z,bf)-gf,\qquad j=(z-bf)_+,\qquad T=f/v .
\]
The identity $(z-gf)^2-j^2=e^2+2(b-g)f j$ gives
\begin{equation}\label{un:raderr}
 \int_0^1\big(e^2+2(b-g)f j\big)r\,\dd r\le C h^3,\qquad
 T'=-(e+j)/v .
\end{equation}
We choose a fixed sufficiently small $r_0>0$. The uniform fourth moment and unit $q$-mass give $c\le f(r_0)\le C$ by H\"older and monotonicity. Put $T_0=T(r_0)\asymp1$. We claim that
\begin{equation}\label{un:Hardy}
 \int_{r_0}^1|T-T_0|^2\,\dd r\le C h^3.
\end{equation}
Indeed, $J(s)=\int_{r_0}^s |e|/v$ has $L^2$ norm $O(h^{3/2})$ by integration by parts in $\int J^2$ using $(1-r)/v\le C$. This controls the positive deviation. For the lower deviation, on a fixed interval near $1$ and for $b$ sufficiently large, $g\asymp 1/v$ and $g'\ge g^2/2$ by \eqref{un:diskbd}. Integration gives
\[
 b-g(r)\gtrsim\frac{b(1-r)}{b^{-1}+1-r}.
\]
Away from this interval we use monotonicity. In particular, $(b-g)v^2\gtrsim1-r$ on $[r_0,1]$. Differentiating $(T_0^2-T^2)_+$ gives
\[
 (T_0^2-T(s)^2)_+\le 2T_0 J(s)+2\int_{r_0}^s T j/v .
\]
The second term on the right has $L^1$ norm at most $C h^3$ by Fubini and \eqref{un:raderr}, and it can be truncated at $T_0^2$, after which its squared $L^2$ norm is $O(h^3)$. Since $T_0\gtrsim1$, this proves \eqref{un:Hardy}.

Uniform convergence of the approximants implies uniform convergence of their decreasing rearrangements, since pointwise order and addition of constants are preserved by rearrangement. Thus the estimate passes to the minimizer. The distribution of the minimizer has no atoms by Section~\ref{un:sector}. At each point we put $\rho=r(u)$ and $p=u g(\rho)$. In the stretched coordinates the set where $\rho<s$ has area $s^2/2$ for $0<s<1$, so integrals of functions of $\rho$ alone use the measure $\rho\,\dd\rho$. Thus, for $J_*=T_0|v'(1)|\asymp1$,
\begin{equation}\label{un:px}
 |p-J_*|\le C u+E,\qquad \|E\|_2\le C h^{3/2}.
\end{equation}
When $\rho\ge r_0$, we use $p=T(\rho)|v'(\rho)|$,
$|v'(\rho)-v'(1)|\le C(1-\rho)$, and
$1-\rho\lesssim v(\rho)\lesssim u+|T(\rho)-T_0|$. At $\rho<r_0$ we use $u\ge c$ and bounded $g$. Hence $\|p\|_2\le C$.

\paragraph{A bound for the difference of the base angles.}
Write $u_y=h^{-1}u_Y$. The first remainder in \eqref{un:coerrors} gives
\begin{equation}\label{un:bulk}
 |u_x+p|\le Ch^2 p+E_1,\qquad |u_y|\le Chp+E_1,\qquad
 \|E_1\|_2\le C h^{3/2}.
\end{equation}
Where the support is positive the integrand is the squared distance from $-\nabla u$ to a vector $p(\cos\theta,\sin\theta)$ with $|\theta|\le h/2$. Where the support is zero it controls $|\nabla u|^2+p^2$.

We first show that $t\to0$. Otherwise, we pass to a subsequence with $|t|\ge c>0$. On a strip of positive area near the middle of the base we integrate in $Y$ at fixed $x$. We take $Y\in[L/3,2L/3]$ and $0<F(Y)-x<\epsilon$ with $\epsilon$ small and fixed. The point $Y'$ with $F(Y')=x$ stays in $[L/4,3L/4]$, and concavity of $F-\phi$ gives a uniform lower bound there. The segment lies in the closure by convexity. The trace has squared $L^2(\dd Y)$ norm $O(1/b)$ and $\|u_Y\|_2\le Ch$. Changing variables at the base by $\dd x=|t|\,\dd Y'$ and integrating on the segments gives $\int_{\rm strip}u^2\,\dd x\,\dd Y\le C(b^{-1}+h^2)$. This contradicts \eqref{un:Hardy}, since for any fixed $r_1<1$ one has $f\ge c(r_1)>0$ on $[0,r_1]$ outside a set of radial measure tending to zero.

We will use the pointwise estimate
\begin{equation}\label{un:smallu}
 u(x,Y)\le C(\max F-x+b^{-1}).
\end{equation}
Indeed, $\|u\|_\infty\le C$. To see this, test the stretched weak equation by $u^{s-1}$, $s\ge2$, dropping the positive boundary term and using $h^{-2}\ge1$. The uniform $H^1$ to $L^4$ inequality applied to $u^{s/2}$ gives
$\|u\|_{2s}^s\le Cs^2(1+\|u\|_s^s)$, since $H(V)$ is bounded and $q\le2$. Iterating at $s=2^j$ proves the assertion, so the source is bounded. With $z_0=\max F-x$, we compare to $C_2(b^{-1}+z_0)-C_3 z_0^2$. We first choose $2C_3$ above the source, then $C_2$ so that the derivative in $z_0$ is positive. The free outward derivative is nonnegative and on the base the outward derivative is at least $-C_2$ while the boundary term is at least $C_2$. This proves \eqref{un:smallu} by testing with the positive part.

Put $d_0=h+|t|$. On the window $\max F-x\le C_4 d_0$ with $C_4$ large and fixed, \eqref{un:smallu} gives $u=O(d_0)$. From \eqref{un:px} and \eqref{un:bulk}, on that window,
\[
 \|u_x+J_*\|_2\le C d_0^{3/2},\qquad
 \|u_y\|_2\le C h\sqrt{d_0}.
\]
We choose a smooth nonnegative function $\psi$ supported in the middle third of $(0,L)$, obtained by scaling a fixed nonzero test function. Put $\eta=\psi'$, so $\int\eta=0$ and $|\int Y\eta|\gtrsim1$. Throughout this middle third the whole vertical range in $x$ from $\min F-3d_0$ to $F(Y)$ belongs to the cell for small $h$, by the thickness bound. We take a cutoff $\zeta(x)$ equal to zero for $x\le\min F-2d_0$ and one for $x\ge\min F-d_0$ with $|\zeta'|\le C/d_0$. In the weak equation we use $\zeta(x)\eta(Y)$. The constant $-J_*$ contributes zero against $\zeta'\eta$ by the zero mean, the remaining $x$-term is $O(d_0)$ by Cauchy--Schwarz, and so are the $Y$-term and the source. As $b\ge h^{-1}$, this gives
\[
 b\sqrt{1+t^2/h^2}\left|\int u(F(Y),Y)\eta(Y)\,\dd Y\right|\le C d_0 .
\]
There is a slice $x_0\in[\min F-3d_0,\min F-2d_0]$ with $\|u_Y(x_0,\cdot)\|_{L^2(L/3,2L/3)}\le C h^2$. Integrating $u_x$ from that slice yields
\[
 \int u(F(Y),Y)\eta(Y)\,\dd Y=-J_* t\int Y\eta(Y)\,\dd Y+O(d_0^2).
\]
Here the error uses the slice estimate and the window $L^2$ bound times $O(\sqrt{d_0})$, so $|t|\lesssim d_0^2$. Since $t\to0$, this proves $t=O(h^2)$ and the claim follows.
\end{proof}

\subsection{A uniform remainder for unequal angles}\label{un:skew}
\begin{lemma}\label{un:triskew}
Fix $K_0<\infty$. For a mixed triangle $T$ of opening $h$ and $|X|\le K_0 h$, as $h\to0$,
\begin{equation}\label{un:tri}
 H(T)\ge H(I)\left(1+c(K_0)\big(h+(1+b_0)^{-1}\big) X^2\right),
\end{equation}
where $I$ has the same opening and area, and $b_0$ is the Robin parameter in units of area $h/2$. The estimate is uniform in the Robin parameter and exponent.
\end{lemma}
\begin{proof}
We use the notation of Section~\ref{mc:shape}, measuring lengths in current altitude units. Work first on the interval $0<\xi\le c_0h^2$, where $c_0$ is a small absolute constant. Here $l\asymp h$, $m\asymp \xi/h$, $a<0<b$, $|a|,b\asymp h$ and $m\le l/4$. We prove
\begin{equation}\label{un:dr}
 \dot\Lambda/\Lambda\ge c m\big(1+(h(1+\beta))^{-1}\big)
\end{equation}
there. We normalize the minimizer by mean $q$-mass one. Its mean energy $\Lambda\asymp\min(\beta,1)$ by a compactly supported axial test function, a constant test function and integration along segments ending at $x=1$. In the last estimate we use the horizontal segments, since the foot of the altitude lies in the open base.

The minimizer is uniformly bounded by the iteration in the preceding proof, stretching the transverse coordinate by $1/h$, and it is bounded below by a positive constant on the arc of radius $1/2$. For the lower bound, note that under the stretching the triangles form a nondegenerate compact family. The minimizers are bounded in $H^1$ with transverse derivatives $O(h)$ in $L^2$, hence have subsequential nonnegative axial limits of mean $q$-mass one. On annuli $0<r_1<r<r_2<1$, even reflection in the legs gives solutions on disks of fixed radius. For many reflections one uses polar angle as a real variable and extends periodically, so there is no requirement that $2\pi/h$ be integral. Interior estimates for the uniformly bounded sources give local uniform convergence along subsequences to the axial limit in radial coordinates. This limit is superharmonic and nonzero on the connected open annulus $0<r<1$, and hence strictly positive there.

On the part with $r\ge1/2$ a sufficiently small absolute multiple of
\[
 \min(\beta,1)\left(-\log r+\frac1{2\beta}\right)
\]
is a lower barrier. It is harmonic, the free data are homogeneous, and on the base the Robin expression in parentheses is
$-r^{-2}-\beta\log r+1/2<0$. For any sequence with $\beta h$ bounded it follows that $f(a), f(b)\gtrsim (1+\beta)^{-1}$ for large indices since $\log r=O(h^2)$ on the base. Since $l$ is the area of the triangle in these units, \eqref{derivative} gives $l\dot\Lambda\ge\beta mf(b)^2$ and hence $\dot\Lambda/\Lambda\gtrsim m/(h(1+\beta))$, which proves \eqref{un:dr} along that sequence. The Robin parameter in current altitude units satisfies $\beta\asymp b_0$ throughout the interval.

Suppose instead $\beta h\to\infty$. In the coordinates
\[
 z=(1-x)/h,\qquad Y=y/h
\]
consider $u/h$. After extraction the scaled domain near the base converges to the half-strip $z>0$, $a_*<Y<b_*$, with endpoints the limits of $a/h,b/h$ in this paragraph. Every subsequential limit is $J z$ for a constant $J>0$. For the lower bound, $-\log r=hz+O(h^2)$ on bounded strips, so the preceding barrier gives $cz$ in the limit. For the upper bound we repeat the proof of \eqref{un:smallu} in the present coordinates. Set $s=1-x$ and use $C_2(\beta^{-1}+s)-C_3s^2$, where $2C_3$ dominates the source and $C_2>2C_3$. Its Robin expression vanishes on the base and its outer normal derivative is nonnegative on both legs since $a<0<b$. Thus $u/h\le C_2((\beta h)^{-1}+z)$. The scaled source is $h\Lambda u^{q-1}=O(h)$. Testing on a bounded strip with a squared cutoff times the scaled function bounds its local $H^1$ norm up to the boundary and the integral of its squared base trace times $\beta h$. These estimates pass to a fixed strip by the affine interpolation of the two lateral endpoints at each $z$. The limit is harmonic with Neumann sides and zero base value. Odd reflection in the base and repeated even reflection in the sides give an entire harmonic function of at most linear growth, hence the asserted form. On compact subintervals of $z>0$, convergence is $C^2$ up to either lateral edge after even reflection. There the scaled minimizer is bounded above and away from zero, so the scaled nonlinearity has uniformly bounded derivative in its argument. Interior gradient estimates and then the interior Schauder estimate apply.

We use $w(x,y)=u(x,2m-y)-u(x,y)$ on $y>m$. As in Section~\ref{art:two} it is nonnegative and superharmonic, with homogeneous Robin condition on the base. For $1\le z\le2$ on $y=bx$, the reflected ordinate is $ax+2m(1-x)$. At $y=ax$ one has $u_y=a u_x$. Consequently,
\[
 \frac{\sqrt{1+b^2}}{2m}\partial_\nu w
 =-\frac{(b u_x+u_y)(x,ax+2m(1-x))}{2m}\ \longrightarrow\ J .
\]
The displacement divided by $2m$ is $1-x=O(h)$, and $hD^2u\to0$ in this strip, whether or not $m/h$ is bounded below.

In $(z,Y)$ coordinates the function $w/(hm)$ has outward derivative bounded below on this lateral segment. Comparing on a square and then on overlapping disks as in Section~\ref{art:two} gives a uniform positive lower bound on an interior rectangle there. We choose a closed interval for $(y-m)/h$ strictly inside $(0,\lim l/h)$ and a fixed positive value of $z$ so the bound holds there, after shrinking the interval. The same is true for $u/h$ by the strip limit. We propagate both bounds to the base by the sine and hyperbolic function comparison of that section with Robin parameter $\beta h$. On the middle half of the interval, writing $s=y-m$, we get
\[
 f(m+s)\gtrsim 1/\beta,\qquad f(m-s)-f(m+s)\gtrsim m/\beta .
\]
By \eqref{rg:pair} and \eqref{rg:brack} we get $2l^2\dot\Lambda\ge ch^2m$, since $s\asymp h$ and $\beta h\to\infty$. This proves \eqref{un:dr}. The two alternatives rule out any sequence along which the ratio of the two sides tends to zero.

The logarithmic derivative is unchanged by the choice of length units. Integrating gives a relative gain at least $c(\xi^2/h)(1+(h(1+b_0))^{-1})$ up to $c_0h^2$, which controls $(h+(1+b_0)^{-1})X^2$ by the law of sines, as in Section~\ref{art:two}. At the end of the interval the gain is at least $c h^2(h+(1+b_0)^{-1})$. Until $|X|=K_0h$ the base in current altitude units has length $O_{K_0}(h)$. The derivative stays positive by Theorem~\ref{sk:main}, which proves \eqref{un:tri}.
\end{proof}

\paragraph{Varying the free vertices near the regular configuration.}
We return to unit polygon area and the notation $\gamma=2\pi/n$, $Z$, $K(h)=(h-b_*)/(2\pi-nb_*)$ in Section~\ref{art:two}. For all sufficiently large $n$ we claim, uniformly for $0<h<\pi$,
\begin{equation}\label{un:margin}
 a_Z(h)\ge K(h)+c\varrho(h-\gamma)^2,\qquad
 b_*\asymp\gamma^2\varrho .
\end{equation}
To see this, let $b=\alpha\sqrt{a_Z(h)/t}$ with $t=\tan(h/2)$. For $h\ge\gamma/2$ we have $b\lesssim\alpha$, since $a_Z(h)/t$ is nonincreasing by \eqref{N} and $a_Z(\gamma/2)\le1/n$. Also $a_Z(h)\gtrsim\gamma$ by the proof of \eqref{hp:margin}. Hence \eqref{hp:thincurv} gives $a_Z''(h)\gtrsim\varrho$ for $\gamma/2\le h\le\pi/2$, and for larger openings we use \eqref{wa:all}. The integration in the proof of \eqref{hp:margin} gives the first assertion. Sending $h$ to zero gives $b_*\gtrsim\gamma^2\varrho$, since $a_Z(0+)=0$ by Section~\ref{part:foundations}.

Conversely, at opening $2\gamma$ and area $2/n$, the triangle mean is at most $Z(1+C\gamma\varrho)$ by \eqref{un:sectorup} and \eqref{un:sectorlb} at $\gamma$ in the same radial units. Scaling gives $a_Z(2\gamma)\le(2/n)(1+C'\gamma\varrho)$. Since $K(2\gamma)= (2+J)/n$ with $J$ as in Section~\ref{hp:count}, $b_*=\gamma J/(1+J)\lesssim\gamma^2\varrho$. This proves \eqref{un:margin}. Since $J\gtrsim\gamma\varrho$ by \eqref{hp:J}, the stronger lower bound in Theorem~\ref{art:G} for missing sides follows from \eqref{hp:missing}.

\begin{lemma}\label{un:angles}
For each fixed $M_0<\infty$ there is $\kappa>0$ such that for all large $n$, all $q,\alpha$ and every convex mixed cell of opening $3\gamma/4\le h\le5\gamma/4$, $|X|\le M_0\gamma$, its mean energy at the area
\begin{equation}\label{un:gain}
 U=K(h)+\kappa\varrho\big((h-\gamma)^2+X^2\big)
\end{equation}
is at least $Z$.
\end{lemma}

\begin{proof}
We work on the larger closed box
$\gamma/2\le h\le2\gamma,\ |X|\le M\gamma$,
where $M>M_0$ is fixed below, before choosing $\kappa$. Require $\kappa(1+M^2)\le1$, so $K\asymp\gamma$ there and $U\le K+4\gamma^2\varrho$. Allow an assigned pair of base angles in the box that dominate the actual base angles componentwise. Then $h_{\rm act}\ge h$ and $|X_{\rm act}-X|\le h_{\rm act}-h$.

If the energy at $U$ is at most $Z$, Theorem~\ref{art:B} and strict scaling imply $a_Z(h_{\rm act})\le U$. Hence $h_{\rm act}-h\le C\gamma^2\varrho$. Moreover, at the same area the isosceles value for $h_{\rm act}$ is at least $Z K(h)/U$, by the two scaling exponents. The Robin parameter in units of area $h_{\rm act}/2$ is comparable to $\alpha$ since $U\asymp\gamma$. Lemma~\ref{un:tilt} therefore gives $|X_{\rm act}|\le C\gamma$ with an absolute constant independent of $M$. We choose $M$ so large that equality with either of the two $X$-faces is excluded. On either $h$-face, $|h_{\rm act}-\gamma|\ge\gamma/3$ for large $n$. Taking $\kappa(1+M^2)$ sufficiently small now excludes those faces by \eqref{un:margin}. Also, for triangles with actual angles in the box, \eqref{un:tri}, \eqref{un:margin} and scaling give the asserted inequality. Indeed, at area $K$ the scaling bound with exponent $1/2$ gives a lower bound of $c\omega((h-\gamma)^2+X^2)$ for the energy divided by $Z$ minus one. Increasing area to $U$ loses a relative amount at most $(U-K)/K$. We decrease $\kappa$ once more if necessary.

If the conclusion fails, we minimize at the assigned area over this box and convex cells with at most as many vertices as a counterexample. The compactness proof of Lemma~\ref{art:prescribed} applies with the assigned angles retained in the limit. The estimates there only require the containing triangle, now given by the assigned angles. By the preceding estimates a minimum below $Z$ does not lie on these faces. Since $U$ is strictly decreasing in each assigned angle, an assigned angle that exceeds the actual one can be decreased a little, increasing the area and lowering the energy. Thus both angles are actual. In the interior of the box the joint second variation of Lemma~\ref{art:prescribed} applies without change, since $U$ is convex in the two angles and all small variations are allowed. It forces a triangle, which was excluded.
\end{proof}

\section{A subdivision using both energy and area}\label{un:sub}
We continue in the normalization $|P|=1$, with $n$ equal to the actual side count. Li~\cite[Lemma~5.1]{Li} uses area in the opening bound. In \cite[Lemma~4.3]{Wang} we used a probability measure with density positive almost everywhere. Here we also allow a small nonlinear correction in the cell mass. We include the construction, because the extra terms in the angle equations \eqref{un:balance1}--\eqref{un:balance2} are needed below, as well as the fact that certain rays leaving the cells do not meet.

\subsection{A concave function prescribing the openings}
By \eqref{un:margin} the function $a_Z$ exceeds its tangent line by at least a multiple of $\varrho(h-\gamma)^2$. The opening assigned to a cell of mass $x$ can therefore be smaller than the affine value by a small multiple of $\varrho(x-1/n)^2$. Since the openings have total $2\pi$, this leaves an additional opening, which controls the deviations of the masses from $1/n$, see \eqref{un:balance2}.

Put $a_*=1/n$, $c_*=2\pi-nb_*$. For sufficiently small absolute $\eta>0$, we set
\[
 f(x)=b_*+c_*x-\eta\varrho(x-a_*)^2,\qquad
 \Phi(M,l)=l f(M/l),\qquad 0\le M\le1,\quad 1\le l\le n .
\]
We have $f(0)\gtrsim\gamma^2\varrho$, $f'\asymp1$, and
$\partial_l\Phi=f(0)+\eta\varrho(M/l)^2\ge f(0)$.
For $0<h<\pi$ let $A_0(h)=K(h)+c_0\varrho(h-\gamma)^2$ with $c_0>0$ chosen by \eqref{un:margin}. Thus $A_0'\asymp1$ and, reducing $\eta$ if necessary,
\begin{equation}\label{un:anglealloc}
 h\ge f(x)\quad\Longrightarrow\quad
 a_Z(h)\ge A_0(h)\ge x+c(h-f(x)).
\end{equation}
Indeed, $f(a_*)=\gamma$ and $K(f(x))=x-(\eta/c_*)\varrho(x-a_*)^2$. Only values $f(x)<\pi$ occur here.

\begin{lemma}\label{un:redistribute}
Let $\mu$ be an absolutely continuous probability measure on $P$. For all sufficiently large $n$ there is a subdivision of its convex hull into convex cells $Q_j$, each on a subsegment of a hull side and in a triangle of angle $\theta_j$ on that subsegment. Write $M_j=\mu(P\cap Q_j)$. There are real numbers $l_j\ge1$, $0\le s_j\le C$ such that
\begin{align}
 \theta_j&=\Phi(M_j,l_j)+s_j M_j,\qquad
 \sum_j l_j=n,\qquad \sum_j\theta_j=2\pi,\label{un:balance1}\\
 \sum_j s_jM_j&=\eta\varrho\sum_j l_j(M_j/l_j-a_*)^2.\label{un:balance2}
\end{align}
In each $Q_j$ the pieces of $P$ of positive area are convex and have bases on $\partial P$ as in Lemma~\ref{partition}, with containing triangles of the same directions and opening at least $\theta_j$ for each piece.

The intervals of directions of width $\theta_j$ from the triangle apex toward the base partition the direction circle up to endpoints. Rays from points in the interiors of distinct $Q_j$, each pointing in its respective open interval, are disjoint for their entire lengths. If $P$ is convex, the $Q_j$ have the whole sides of $P$ as bases, and their actual openings equal $\theta_j$.
\end{lemma}

\begin{proof}
We begin with the weighted affine distances in Lemma~\ref{partition}. For the initial hull cells $Q_i(t)$ let $M_i(t)=\mu(Q_i(t)\cap P)$. These are continuous by the zero mass of ties. Allocate one unit of count to each cell and distribute one further unit for each vertex other than a hull vertex. On an open hull side we use only its own index. For an interior vertex $Y$, temporarily distribute its unit in proportion to
$\exp(-(t_i+\log h_i(Y))/\varepsilon)$,
where $\varepsilon>0$ and $h_i$ is the distance to the $i$th hull support. Denote the resulting counts by $l_i(t)$, of sum $n$. The desired openings at this step are
\[
 F_i=\Phi(M_i,l_i)+sM_i,\qquad
 s=2\pi-\sum_i\Phi(M_i,l_i)
   =\eta\varrho\sum_i l_i(M_i/l_i-a_*)^2 .
\]
Here $0\le s\lesssim\varrho$ since $\sum M_i^2/l_i\le1$.

There is a choice of $t$ giving actual openings $\alpha_i(t)=F_i(t)$. We find it by a fixed point argument. Normalize by $\sum t_i=0$ and write $T=\max t_i-\min t_i$. As $T\to\infty$, for the fixed polygon and measure, uniformly in $\varepsilon$,
\[
 \sum_i(t_i-\min t)\alpha_i\ge \pi T-O(1),\qquad
 \sum_i(t_i-\min t)F_i\le nb_* T+o(T).
\]
For the first inequality we use $\nabla A=\alpha$ and convexity with the lower bound on $A$ in Lemma~\ref{partition}. For the second, the counts contribute at most $nb_*T$. At a fixed interior point a minimizing index satisfies
$t_i-\min t\le \max_j\log h_j-\min_j\log h_j$.
Thus $\sum(t_i-\min t)M_i=o(T)$ by bounded convergence after division by $T$. Since $nb_*<\pi$, the vector $\alpha-F$ points strictly outward on a sufficiently large sphere in the normalized hyperplane. We apply Brouwer's theorem to the projection of $t-\alpha+F$ onto the corresponding closed ball. A fixed point must be interior and solve the equations. Passing to a subsequence as $\varepsilon\downarrow0$ now gives full count at each strictly assigned vertex and possible fractional counts only on ties.

For each current cell $Q$ with parameters $M,l,s$ we retain the inequality $l\ge1+d$, with $d$ counting vertices in the interior and on the open base as in Lemma~\ref{partition}. When $d>0$, we cut through one such vertex as there. Distribute the two new counts with $l_1+l_2=l$, $l_i\ge1+d_i$. To do this, use one unit on each new base, split the surplus $l-1-d$ equally, and assign each of the $d-1$ remaining vertices to its side, allowing its unit to be divided between the two sides in case of a tie. Write
\[
 s'=s+\frac{\Phi(M,l)-\Phi(M_1,l_1)-\Phi(M_2,l_2)}M
\]
if $M>0$, and $s'=s$ otherwise. The increase lies between zero and $\eta\varrho M$, by Cauchy--Schwarz and $\sum M_i^2/l_i\le M^2$. The desired angles $\Phi(M_i,l_i)+s'M_i$ sum to the old angle and are positive. For a cut direction $\tau$ we temporarily assign the fraction $(1+e^{-d_Y/\varepsilon})^{-1}$ of the unit at each remaining vertex $Y$ to the first side, with $d_Y$ the signed distance to the cutting line, positive on that side. Give the rest to the second side. The two masses are continuous in $\tau$ by absolute continuity of $\mu$. The first prescribed angle is now continuous, also when $M=0$ since then $M_1=M_2=0$. Its difference from $\tau$ is positive near zero and negative near the old opening. Choose a zero and pass to a subsequential limit of the directions and allocations as $\varepsilon\downarrow0$. A vertex on the limiting line may receive any split of its unit. Neither endpoint of the direction interval can be a limit since both angles are at least $f(0)$. Each vertex counted after a cut is strictly assigned, so the count inequality persists. There are at most $n$ cuts and hence $s_j\lesssim n\varrho\lesssim1$. At termination the chord argument of Lemma~\ref{partition} gives the indicated inside pieces. We obtain \eqref{un:balance2} by summing the equations.

To check directions, we extend the initial affine functions $e^{t_i}h_i$ to the whole plane. Their negative gradients $p_i=e^{t_i}\nu_i$, for outward hull normals $\nu_i$, form a simple polygon in cyclic order since their successive polar gaps lie in $(0,\pi)$. At $p_i$ its exterior angle is $\alpha_i$. The perpendiculars to $p_i-p_{i-1}$ and $p_{i+1}-p_i$ pointing out of this polygon are exactly the directions of the two flank lines pointing toward the hull base. The signed angle from the first to the second is $\pi-\beta_{i+1}-x_i+x_{i+1}$ in the notation of Lemma~\ref{partition}. All these angles are positive, so the polygon of gradients is convex. Each direction interval is its outer normal cone at $p_i$. Along a ray from a strict minimum in this cone the same affine function remains strictly minimal. Every later line cut divides one such interval at the cutting direction, and rays in the two subintervals stay on their respective sides of the extended line. This proves disjointness and the circle partition. For convex $P$ the initial construction has no extra vertices and makes no further cuts.
\end{proof}

\subsection{Using the two scaling exponents}
Let $u$ be a positive continuous piecewise affine test function on $P$, with $\int_P u^q=1$. Write
\[
 E=\int_P|\nabla u|^2+\alpha\int_{\partial P} u^2=Z(1+\delta),
 \qquad W=\int_P|\nabla u|^2+\tfrac12\alpha\int_{\partial P}u^2 .
\]
The factor $1/2$ is the exponent of area in the scaling of the boundary integral. We spread the measure $\alpha u^2\,\dd s$ inward by a small thickness $\epsilon$, preserving its mass. More precisely, at almost every point of each side we average along the inward normal segment whose length is the smaller of $\epsilon$ and half the distance to the next intersection with the boundary. This defines a measure $\sigma_\epsilon$ absolutely continuous with respect to area by Fubini. We apply Lemma~\ref{un:redistribute} with
\begin{equation}\label{un:mu}
 \dd\mu=\tfrac12\left(\dd X+\frac{|\nabla u|^2\,\dd X+\dd\sigma_\epsilon/2}{W}\right).
\end{equation}
The weights below refer to the convex pieces $V_i$ inside $P$ in the final subdivision of the convex hull. Put
\[
 a_i=|V_i|,\quad G_i=\int_{V_i}|\nabla u|^2,\quad B_i=\sigma_\epsilon(V_i),
 \quad w_i=\frac{G_i+B_i/2}{W},\quad \mu_i=\frac{a_i+w_i}{2},
 \quad m_i=\frac1{a_i}\int_{V_i}u^q .
\]
Thus $\sum_i a_i=\sum_i w_i=\sum_i\mu_i=\sum_i a_i m_i=1$.
We choose any comparison area $A_i\ge\mu_i$ at which the homothetic copy of $V_i$ with its chosen base has mean energy at least $Z$.

\begin{lemma}\label{un:deficit}
For fixed polygon, Robin parameter, exponent and test function, the following estimate holds as $\epsilon\downarrow0$, uniformly in the indicated choices:
\begin{equation}\label{un:deficitineq}
 \sum_i\frac{(w_i-a_i)^2}{a_i+w_i}
 +\sum_i\min\{\mu_i,A_i-\mu_i\}\ \le\ C\delta+o(1).
\end{equation}
In addition, for the same subdivision, the positive parts
\begin{equation}\label{un:localerr}
 \left(\frac{a_i}{A_i}G_i+
       \sqrt{a_i/A_i}\, B_i-Z a_i m_i^{2/q}\right)_+
\end{equation}
sum to at most $Z\delta+o(1)$.
\end{lemma}
\begin{proof}
With $B_i$ replaced by the true boundary energy on the chosen base, the expression in parentheses in \eqref{un:localerr} is nonnegative by scaling and restriction. With $B_i$ itself, the negative parts sum to $o(1)$. To verify uniformity, we take any sequence of subdivisions. The number of pieces is bounded for fixed $n$. We pass to subsequences with limiting areas and base endpoints on fixed sides. On a piece of vanishing area the negative part is at most $Za_i\|u\|_\infty^2$, and for a vanishing base the error is bounded by $\sqrt2$ times the true base energy. Otherwise, convexity gives an inward collar over every compact subinterval of the limiting open base, of thickness bounded below eventually. Indeed, the convex pieces have a uniform diameter bound and contain a point at a fixed positive distance from the base line. We use the triangles from these points to the bases. Thus $\liminf B_i$ dominates the limiting true base energy by exhaustion, which proves the claim since $a_i/A_i\le2$.

For $r>0$, $1-\sqrt r\ge(1-r)/2$. By Jensen, $\sum a_i m_i^{2/q}\ge1$, so
\[
 Z\delta+o(1)\ge W\sum_i w_i(1-a_i/A_i)
   +\sum_i\left(\frac{a_i}{A_i}G_i+\sqrt{a_i/A_i}\, B_i-Z a_i m_i^{2/q}\right)_+ .
\]
The first sum on the right after division by $W$ equals
\[
 \sum_i\frac{(w_i-a_i)^2}{2(a_i+w_i)}
   +\sum_i\frac{w_i a_i}{\mu_i}\frac{A_i-\mu_i}{A_i}.
\]
To see this, use $(w_i-a_i)^2+4a_iw_i=4\mu_i^2$ and subtract $\sum(w_i-a_i)/2=0$. If $a_i,w_i$ are within a factor two of each other, the second term controls $\min(\mu_i,A_i-\mu_i)$ up to a fixed factor. Otherwise, the first term controls $\mu_i$. Since $W\ge Z/2$, both conclusions follow.
\end{proof}

\subsection{Consequences of a small deficit}\label{un:concentrate}
We consider a sequence $n\to\infty$ with $0<\Delta=o(\gamma^2\varrho)$. By density on each fixed polygon we choose the test functions above with distinct positive nodal values and $\delta\le2\Delta$, then the thickness so small that the relative errors in Lemma~\ref{un:deficit} are at most $\Delta$. The thickness of the collars may thus depend on the polygon. We will use the same choices for all comparison areas. The estimates following \eqref{un:diskbd} and \eqref{un:sectorup} at the reference opening give
$Z\asymp\alpha/(1+\alpha)$.

For an inside piece indexed by $i$ in $Q_j$, we take $A_i=A_0(h_i)$, where $h_i$ is the opening, by Theorem~\ref{art:B} and \eqref{un:anglealloc}. Since $\theta_j\ge f(M_j)$ we have
\begin{equation}\label{un:piecegain}
 A_i-\mu_i\ \gtrsim\
 (M_j-\mu_i)+(l_j-1)\gamma^2\varrho+s_j M_j+(h_i-\theta_j).
\end{equation}
The minimum in \eqref{un:deficitineq} therefore controls $\mu_i s_j$ since $s_j\le C$. We sum first in $Q_j$ and then over all $j$. Equations \eqref{un:balance1}--\eqref{un:balance2} give
\[
 \sum_j l_j(M_j/l_j-a_*)^2\lesssim\varrho^{-1}\Delta=o(\gamma^2).
\]
Every $M_j/l_j=a_*+o(\gamma)$, uniformly, including any cell initially allowed zero mass, so there are no empty cells. Each $Q_j$ contains a piece inside $P$ with $\mu_i>M_j/2$. Otherwise, \eqref{un:piecegain} would contribute at least $cM_j$ to \eqref{un:deficitineq}. Call this piece the principal piece. On it $A_i-\mu_i=O(\Delta)$ as $\mu_i\gtrsim\gamma$. Now \eqref{un:piecegain} summed over principal pieces gives
\[
 \sum_j(l_j-1)\lesssim(\gamma^2\varrho)^{-1}\Delta=o(1).
\]
This sum is an integer, so there are exactly $n$ cells $Q_j$, all with $l_j=1$. The sum of the masses of the other inside pieces is $O(\Delta)$.

We index the principal pieces by $i=1,\ldots,n$ in direction order, with the same index for $Q_i$. Then
\begin{equation}\label{un:principal}
 \begin{split}
 &\theta_i=\gamma+o(\gamma),\qquad 0\le h_i-\theta_i\lesssim\Delta,\\
 &a_i,\ w_i,\ \mu_i=a_*+o(\gamma)\quad\text{each},\qquad
 \sum_{i=1}^n |a_i-a_*|\lesssim \sqrt{n\Delta/\varrho} .
 \end{split}
\end{equation}
Indeed, $M_i-a_*$ has sum of squares $O(\varrho^{-1}\Delta)$, $\theta_i=f(M_i)+s_i M_i$ and $\sum s_iM_i\lesssim\Delta$. The estimates for $a_i,w_i$ follow by Cauchy--Schwarz from \eqref{un:deficitineq}. Also $m_i\gtrsim1$ on the principal pieces by \eqref{un:localerr} since $A_i/\mu_i\to1$, $a_i/\mu_i\to1$, and $G_i+B_i\ge Ww_i\gtrsim Z a_i$.

We can use $A_i=a_Z(h_i)$ instead, yielding $a_Z(h_i)=\mu_i+O(\Delta)$ on each principal piece. The area giving mean energy $Z$ on that piece is at least $a_Z(h_i)$, and may itself be used as $A_i$, again giving $\mu_i+O(\Delta)$. The ratio of these two areas is $1+O(\Delta/\gamma)=1+o(\gamma\varrho)$. Thus at common area $a_Z(h_i)$ the ratio of the two mean energies satisfies the hypothesis of Lemma~\ref{un:tilt}, by scaling, since $a_Z(h_i)\asymp h_i$ and the Robin parameter in those units is comparable to $\alpha$. Writing $X_i$ for the signed base angle difference gives $|X_i|\le M_0\gamma$ for an absolute $M_0$.

Finally, we use the area in Lemma~\ref{un:angles}, taking its maximum with $A_0(h_i)$. The tangent $K(h_i)$ can be below $\mu_i$, but
\[
 \sum_i(\mu_i-K(h_i))_+\le
 \frac{\eta\varrho}{c_*}\sum_i (M_i-a_*)^2\lesssim\Delta .
\]
The minimum in \eqref{un:deficitineq} is again the second entry on all principal pieces. Consequently,
\begin{equation}\label{un:sum}
 \sum_{i=1}^n\big((h_i-\gamma)^2+X_i^2\big)\lesssim\varrho^{-1}\Delta=o(\gamma^2).
\end{equation}
Both angles at every principal base equal $(\pi-\gamma)/2+o(\gamma)$. Moreover, the two angles of its enclosing triangle, with the directions from $Q_i$, are at least as large, and the sum of the two increases is $h_i-\theta_i=O(\Delta)$. These angles too are acute, so the outward base normal is strictly inside the direction interval of $Q_i$. The $n$ principal bases are on distinct sides of $P$ and exhaust the side labels.

\section{The order of the sides and the positions of the vertices}\label{un:recover}
We finish the proof of Theorem~\ref{art:G}. We continue with a sequence as in Section~\ref{un:concentrate} and keep the test functions chosen there. All statements about individual principal pieces are uniform in their indices.

\subsection{Thickness and mass of each principal piece}
Write $L_i'$ for the length of the chosen base of $V_i$ and $H_i$ for its maximum distance from that base line. Since both base angles are acute, all perpendicular projections lie in the base. The one-dimensional fundamental theorem and Cauchy--Schwarz, integrated on normals to the base, give
\[
 \int_{V_i}v^2\le 2H_i\int_{\Gamma_i}v^2+2H_i^2\int_{V_i}|\nabla v|^2 .
\]
Thus $H(V_i)\gtrsim (H_i/\alpha+H_i^2)^{-1}$ by Jensen's inequality. But $H(V_i)\asymp Z$ by scaling from the area giving $Z$, which is asymptotic to $a_i$ by Section~\ref{un:concentrate}. Hence $H_i\gtrsim1$. Convexity and the containing triangle give
\[
 \tfrac12 L_i'H_i\le a_i\le \tfrac14(L_i')^2\cot(h_i/2).
\]
The last bound uses $\sin\theta_1\sin\theta_2\le\cos^2(h_i/2)$ at the two base angles. It follows that
\begin{equation}\label{un:shapes}
 L_i'\asymp\gamma,\qquad H_i\asymp1 .
\end{equation}

Stretch $V_i$ parallel to the base by $1/\gamma$. After a rigid motion these are bounded convex sets containing disks of fixed radius, by the triangle from the base to a point at maximum distance. Also $m_i\asymp1$, since the upper bound follows from the negative-part estimate in Lemma~\ref{un:deficit} and $G_i+B_i\le2Ww_i\lesssim Z\gamma$. In stretched coordinates the $L^1$ norms are bounded and the squared gradient integrals are at most $G_i/\gamma\lesssim 1$. The $L^4$ norms are therefore bounded by the Sobolev and Poincar\'e inequalities, uniformly by the radial maps used in Lemma~\ref{art:prescribed}. By H\"older's inequality and $m_i\gtrsim1$, for all $t=o(1)$,
\begin{equation}\label{un:meet}
 |V_i\cap E_t|\gtrsim\gamma,\qquad E_t=\{u>t\}\subset P .
\end{equation}
On $u\le t$ the mean $q$-mass is at most $t^q$ and on the complement it is at most a constant times the square root of the area fraction.

\subsection{A large inscribed disk}
Write $R=\pi^{-1/2}$ and let $B_R$ have area one. From \eqref{un:sectorup} with Robin parameter $b=\alpha R$ and the reference triangle for $R_n$ we have
\[
 1\le E/\Lambda_{q,\alpha}(B_R)\le1+C\gamma^2.
\]
For every $t$ in $\sqrt\gamma\le t\le 2\sqrt\gamma$ that is not a nodal value,
\[
 E\ge (1-t)^2\Lambda_{q,\alpha}(B_R)|E_t|^{1/2-2/q}.
\]
Indeed, $(u-t)_+$ on $E_t$ has norm at least $1-t$, and its trace vanishes on the new cuts. We apply the version of \eqref{un:sectorlb} with the Robin condition on the whole boundary to this polygonal set and scale the disk. The proof by coarea works on a finite union of components, which may have holes. Thus $|E_t|=1-o(1)$ uniformly. In the length units $R$ of \eqref{un:coerrors}, the function has mean $q$-mass one, $r(t)=\sqrt{|E_t|}$ and $g(r(t))\gtrsim b/(1+b)$ by \eqref{un:diskbd}. The second remainder there is bounded by $C\gamma^2D(b)$, giving
\[
 \int_{\sqrt\gamma}^{2\sqrt\gamma} t
 \big(\operatorname{Per}(E_t)-2\sqrt{\pi|E_t|}\big)\dd t
 \le C\gamma^2 .
\]
We choose such a $t$, different from all nodal values, for which the perimeter excess $\operatorname{Per}(E_t)-2\sqrt{\pi|E_t|}$ is $O(\gamma)$.

Let $A_1\ge A_2\ge\cdots$ denote the component areas at this level. Then
$\sum\sqrt{A_j}\le\sqrt{|E_t|}+C\gamma$
by isoperimetry. Since $\sum A_j\le\sqrt{A_1}\sum\sqrt{A_j}$, we have $A_1\to1$, and hence $\sum_{j>1}A_j=O(\gamma^2)$ by subtracting $\sqrt{A_1}$ and using $\sum_{j>1}\sqrt{A_j}\ge\sqrt{|E_t|-A_1}$. The outer boundary of the first component is a polygonal Jordan curve, as one also sees by clipping the triangles of the mesh at this level. Its interior is contained in $P$, because its curve lies in $\overline P$ and the exterior of $\overline P$ is connected and unbounded. The enclosed area tends to one and the length tends to $2\sqrt\pi$.

After translations these curves converge uniformly to a circle of radius $R$ in the sense that they lie in an annulus of radii $R\pm o(1)$ and enclose its inner disk. To see this, parametrize positively on $[0,1]$ with constant speed, subtract the curve mean and pass to any uniformly convergent subsequence. Derivatives converge weakly along a further subsequence, so the signed area passes to the limit and equals one. The limit loop $z$ satisfies
\[
 1\le\tfrac12\|z\|_2\|z'\|_2
   \le(4\pi)^{-1}\|z'\|_2^2\le1 .
\]
Equality in Wirtinger's and Cauchy--Schwarz inequalities gives the once traversed circle centered at zero. Uniform convergence preserves winding on each smaller disk, proving the assertion by subsequences. We use the resulting centers as origins from now on. Hence $B_{R-o(1)}\subset P$, and every principal $V_i$ meets $B_{R+o(1)}$ in area at least $c\gamma$ by \eqref{un:meet} and the bound on all small components.

\subsection{Exclusion of reflex vertices}
The intersection just obtained is convex of width $O(\gamma)$ parallel to the base, and it contains two interior points a fixed distance apart, by slicing parallel to the normal. Their midpoint $z_i$ satisfies $|z_i|\le R-c$ with $c>0$ independent of $i$, by the parallelogram identity. We project it along the outward normal $\nu_i$ to the open base at $Y_i$. Since $Y_i\in\partial P$ is outside $B_{R-o(1)}$, we have
\[
 |Y_i-z_i|\gtrsim1,\qquad p_i:=Y_i\cdot\nu_i\gtrsim1 .
\]
For the second inequality we use that the component of $Y_i$ perpendicular to $\nu_i$ has length at most $R-c$ and the ray exits the disk in the positive direction.

This accounts for every side of $P$, so $P$ is star-shaped with respect to a fixed disk about zero. From each point in a sufficiently small disk every transversal crossing of an edge by an outgoing ray is an exit, by the positive supports. No ray from this disk can be collinear with an edge. At a vertex the direction has positive scalar product with both outward normals. Immediately before contact the ray lies in both interior half-planes and immediately afterwards in neither, so even at a reflex vertex the crossing is an exit. The convex hull of the small disk and any point of $P$ has area at most one, so $P$ is uniformly bounded. Its radial function is uniformly Lipschitz, since on the angular interval of an edge it is $p_i/(\nu_i\cdot e)$ for the unit radial direction $e$, with denominator bounded below. The inner disk of radius $R-o(1)$ and unit area thus give uniform radial convergence to $R$. Every entire side has length $o(1)$ by applying the parallelogram identity to its endpoints and midpoint.

The open rays
\[
 Y_i+\tau\nu_i,\qquad -c_1<\tau<\infty
\]
are disjoint for some fixed $c_1>0$. One can start them on the open segments from $z_i$ to $Y_i$ inside the respective hull cells. The direction conclusion of Lemma~\ref{un:redistribute} applies by the last paragraph of Section~\ref{un:concentrate}. It follows that
\begin{equation}\label{un:near}
 |Y_i-Y_j|=o(1)\quad\Longrightarrow\quad|\nu_i-\nu_j|=o(1).
\end{equation}
Otherwise, we pass to limits with distinct normals, which cannot be opposite by the common strictly positive support. The two lines would then meet at signed distances $o(1)$, contradicting disjointness.

The positive parts $\tau>0$ of the rays stay exterior to $\overline P$. Any further boundary contact must be at distance $o(1)$ from $Y_i$ since $|Y_i+\tau\nu_i|^2=|Y_i|^2+2p_i\tau+\tau^2$ and the boundary is in the shrinking annulus. All sides at that contact have normals at distance $o(1)$ from $\nu_i$ by \eqref{un:near} and the side length bound. Thus the crossing is strictly from inside to outside, and this is also true at a vertex, where both scalar products are positive. This is impossible at the first further contact.

The cyclic order of the $Y_i$ along the positively oriented polygon is now their direction order. To see this, truncate the disjoint exterior rays on a large circle. Disjoint arcs joining the two boundary curves of an annulus preserve cyclic order, by cutting at one of them and applying the Jordan curve theorem in the resulting disk. The order on a sufficiently large circle is that of the distinct normals. The intervals of directions have lengths $\gamma+o(\gamma)$, so each exterior angle in this order is positive and less than $\pi$. Hence $P$ is convex for all sufficiently large indices in the sequence.

\subsection{Summing the length errors}
Since $P$ is convex, the principal pieces are the original hull cells and their bases are the whole sides. Denote their lengths by $L_i$ and the regular side length by $L=2\sqrt{a_*\tan(\gamma/2)}$. Set $\varepsilon_n=\sqrt{n\Delta/\varrho}$. By \eqref{un:principal} and \eqref{un:sum},
\[
 \sum_i(|a_i-a_*|+|h_i-\gamma|+|X_i|)\lesssim\varepsilon_n .
\]
The polygon angle at a vertex is the sum of the two incident base angles. The sum of the absolute deviations of the exterior angles from $\gamma$ is therefore $O(\varepsilon_n)$. After one rotation, the regular normals $\nu_i^*$ satisfy $\max_i|\nu_i-\nu_i^*|\lesssim\varepsilon_n$. Moreover,
\[
 L_i\ge 2\sqrt{a_i\tan(h_i/2)},\qquad
 \sum_i(L-L_i)_+\lesssim\varepsilon_n .
\]
Both partial derivatives of the displayed length function are bounded where $a_i,h_i\asymp\gamma$.

Let $p$ be the support function of $P$, bounded above and below by positive constants on the unit circle and uniformly Lipschitz. Brunn--Minkowski gives $\sum_i Lp(\nu_i^*)\ge2$ by taking the first variation of $|R_n+tP|$ at $t=0+$, using strips on the sides of $R_n$. The area identity for $P$ now yields
\[
 2=\sum_i L_i p(\nu_i)
 \ge 2-C\varepsilon_n+c\sum_i(L_i-L)_+,
\]
since $nL$ is bounded. We obtain $\sum_i|L_i-L|\lesssim\varepsilon_n$. Align one pair of vertices by translation and sum the differences of the successive side vectors. All vertex errors are $O(\varepsilon_n)$, so
\[
 d(P)^2+\min(1,\mathfrak h(P,R_n)^2)\lesssim n\Delta/\varrho .
\]

If the asserted uniform nonconvex bound failed, by Theorems~\ref{art:C} and \ref{art:D} there would be a sequence of $n$-gons with $n\to\infty$, $\Delta=o(\gamma^2\varrho)$ and a reflex vertex, contradicting the ray argument. Failure of \eqref{un:conv} would likewise give a sequence with $\Delta=o(\gamma^2\varrho)$ and $n\Delta/\varrho=o(d(P)^2)$, contradicting the last estimate. The zero deficit case follows from Theorem~\ref{art:A}. The perimeter and Dirichlet limits follow for each fixed polygon by the convergence used in Theorem~\ref{art:D}. This completes the proof of Theorem~\ref{art:G}.\qed

In particular, Theorem~\ref{art:F} holds with $K=1+c n^{-4}d(P)^2$, uniformly in the exponent and the number of sides. The upper bound in Theorem~\ref{art:G} uses the convention that a polygon with a missing side has distance one. A different distance or a restriction to well separated vertex tuples can change the optimal scale.

\division{III}{Side counts and the disk limit}
\section{Trace comparison and the transverse energy}\label{tr:state}
We turn to the exact size of the gap in \eqref{art:gap} for large $k$ and to the optimizing parameters. In the next sections we use a mixed isosceles triangle $\Omega_t=\{0<x<1,\ |y|<tx\}$ and its upper half $T_t$, where $0<t\le1$. The Robin condition with parameter $b>0$ is imposed on the base $x=1$, and the Neumann condition on the other sides. Write $M(t,b)$ for the mean energy at exponent $q$, and use
\[
 \rho=q-1,\qquad \theta=\arctan t,\qquad
 -\Delta u=\lambda u^\rho,\qquad f(y)=u(1,y).
\]
Here $u$ is the positive symmetric minimizer, with $\lambda=M(t,b)$ if $\av u^q=1$. On the half triangle the median is a Neumann side. As $t\to0$ the minimizer tends to a function of $x$ alone, and the limit is the radial problem on the unit disk. The difference between the regular polygon and the disk is governed by the energy of the derivative in $y$. We first estimate this energy. We also compare the normalized trace and gradient with those for torsion.

\subsection{Concavity and the energy estimate in the transverse direction}\label{tr:conc}
In these variables \eqref{sign} reads
\begin{equation}\label{tr:directions}
 0\le -u_x\le bxu,\qquad 0\le -u_y\le byu,\qquad
 x u_y-y u_x\ge0 .
\end{equation}
In the interior of the half triangle, $-u_x$ and $-u_y$ are strictly positive by the minimum principle. The first is nontrivial by the Robin data and vanishing of the second would force the first to vanish by the condition on the sloping side.

\begin{theorem}\label{tr:trans}
For every $0<t\le1$, $b>0$, $1\le q\le2$ we have
\[
 u_{yy}<0\quad\text{in }\Omega_t\ \text{and on the open base}.
\]
Write $s=t^2$, $U(x,Y)=u(x,tY)$ on $T_1$, $m(x)=-x^{-1}\int_0^x U_x(x,Y)\dd Y$, $\zeta=Y/x$. Then
\begin{equation}\label{tr:energy}
 \int_{T_1} U_Y^2+\int_{T_1}(U_Y+s\zeta m)^2
 \le \frac{s^2}{3}\int_0^1 x m(x)^2\dd x
 \le \frac{s^2}{3}\int_{T_1} U_x^2 .
\end{equation}
In particular, $\int U_Y^2<(s^2/3)\int U_x^2$.
\end{theorem}
\begin{proof}
Transverse concavity, including the median by reflection, follows from Section~\ref{ra:slice}. In the notation of \eqref{hp:defect}, $M=xm$, $I_0=\int_0^1 xm^2\dd x$ and $E_0=\int_{T_1}(U_Y+s\zeta m)^2$. Multiplication of that homogeneous estimate by $s^2/3$ gives the first inequality of \eqref{tr:energy} with an additional $sW$ on the left, where $W\ge W_b>0$ since the strictly concave base trace has positive variance and $b>0$. The second inequality is Jensen's.
\end{proof}

\subsection{Ordering the traces by comparison with linear problems}\label{tr:trace}

Let $\mu=M(t,b)$ at exponent two, and put $\nu_*=\rho\lambda u(0,0)^{\rho-1}$. Then $0\le\nu_*\le\mu$ by \eqref{gst} and the maximum at the apex. For $0\le\nu<\mu$ let $v_\nu$ solve $-\Delta v_\nu=1+\nu v_\nu$ on $T_t$ with the same homogeneous boundary conditions as $u$. Existence and positivity follow from coercivity, the negative-part test and the minimum principle. At $\nu=\mu$ we use the positive first eigenfunction. The corner arguments of Section~\ref{art:regularity} apply. Set $F_\nu(y)=v_\nu(1,y)$.

\begin{theorem}\label{tr:order}
For each $0\le\nu\le\nu_*$, throughout the half triangle one has
\begin{equation}\label{tr:gradient}
 \frac{-\nabla u}{f(t)}\ge\frac{-\nabla v_\nu}{F_\nu(t)}
 \quad\text{componentwise},\qquad
 \frac{u}{f(t)}\ge\frac{v_\nu}{F_\nu(t)} .
\end{equation}
In particular, for every $p>0$,
\[
 \frac{t f(t)^p}{\int_0^t f^p}\ \le\
 \frac{t F_\nu(t)^p}{\int_0^t F_\nu^p}.
\]
For $\nu=0$ this integral inequality is strict if $q>1$, with equality at $q=1$.
\end{theorem}
\begin{proof}
Let $c=\min_{[0,t]} f/F_\nu>0$. On the rays $Z=-\nabla u+c\nabla v_\nu$ is tangent with normal derivative normal to the edge. Its first component is nonnegative on the base by the choice of $c$, and the second has homogeneous Robin data. Moreover,
\[
 (-\Delta-\nu)Z=(\rho\lambda u^{\rho-1}-\nu)(-\nabla u)\ge0 .
\]
The form for this operator is nonnegative, with a possible null vector only at $\nu=\mu$. In that case the base and median traces exclude nonzero null multiples for the respective negative parts. As in Section~\ref{ra:slice} we conclude $Z\ge0$.

Thus $f-cF_\nu$ is nonnegative, nonincreasing and vanishes somewhere, so it vanishes at $t$, giving $c=f(t)/F_\nu(t)$. Integration from $(1,t)$ to $(1,y)$ and then to $(x,y)$ proves the comparison of the functions. For $\nu=0$, $q>1$, the second component of the displayed source is strictly positive in the open half triangle. The second component of $Z$ is positive there and on the open upper base by the boundary point lemma, which gives strictness. The case $q=1$ uses proportionality to the torsion solution $v_0$.
\end{proof}

The same proof orders the normalized traces of $v_\nu$ among themselves as $\nu$ increases up to $\mu$. Indeed, the gradient signs follow from the first positive-part test with $-\Delta-\nu$, and the proof uses only the order of the two coefficients in the differentiated equations. In particular, $f(y)/f(t)\ge F_0(y)/F_0(t)$ for $0\le y\le t$ and all $1\le q\le2$. No monotonicity in $q$ between arbitrary pairs of exponents is assumed.

\subsection{A harmonic moment gives an explicit bound}

Write
\[
 P=\int_0^t(f')^2,\qquad B_f=\int_0^t f^2,\qquad J_f=tf(t)^2 .
\]
The upper gradient estimate in \eqref{tr:directions} gives
$P\le b\int_0^t y f(-f')=b(B_f-J_f)/2$.
Set
\[
 m=\pi/\theta,\qquad Q_*=(1+t^2)^{m/2},\qquad
 d_*=\frac{b Q_* m}{(m+2)\{(m+1)(m+b)+b Q_*\}} .
\]
\begin{theorem}\label{tr:harmonic}
For all $0<t\le1$, $b>0$, $1\le q\le2$,
\begin{equation}\label{tr:d}
 \frac{J_f}{B_f}<(1-d_*)^2,\qquad
 \frac{P+bJ_f}{bB_f}<\frac{1+(1-d_*)^2}{2},
 \qquad
 d_*>\frac{b t^2}{\pi^2(1+bt/2)} .
\end{equation}
\end{theorem}
\begin{proof}
By Theorem~\ref{tr:order} we need only the torsion function $v_0$, with trace $F=F_0$. Then $\bar F=t^{-1}\int_0^t F=1/(2b)$ by flux balance. We use the harmonic function $H=\operatorname{Re}(x+\mathrm i y)^m$ on the sector, with the argument ranging from zero to $\theta$. It has zero normal derivative on both rays. Direct integration yields
\[
 \int_0^t H_x(1,y)\dd y=0,\qquad
 \int_0^t H(1,y)\dd y=-\frac{t Q_*}{m+1},
 \qquad
 \int_{T_t} H=-\frac{t Q_*}{(m+1)(m+2)}.
\]
The first two follow from $(1+\mathrm i t)^m=-Q_*$ and the last by homogeneity. Since $m\ge4$, there is no tip term. Both $H(1,y)$ and $H_x(1,y)$ strictly decrease on $[0,t]$ by the signs of the imaginary parts of the powers $m-1,m-2$. Green's identity and the strict decrease of $F$ give, with $c=F(t)$,
\[
 \frac{t Q_*}{m+1}\left(bc-\frac1{m+2}\right)
 =\int_0^t(F-c)(H_x+bH)(1,y)\dd y
 < (m+b)t(\bar F-c).
\]
Substitution gives $1-c/\bar F>d_*$. We apply Cauchy--Schwarz and the estimate for $P$.

For the simpler expression for $d_*$ we prove
\[
 Q_*>\frac{(m+2)(m+1)t^2}{\pi^2},\qquad
 1+\frac{Q_*}{m+1}\le\frac{mt}{2}.
\]
For the first, we put $z=\pi/m$. The inequalities $-\log\cos z\ge z^2/2$ and $\log(z/\sin z)\ge z^2/6$ follow by differentiation, using $\tan z\ge z$ and $\cot z\le1/z-z/3$. For the latter we differentiate $(1-z^2/3)\sin z-z\cos z$. Hence
\[
 \log\frac{Q_*z^2}{t^2}\ge
 \left(\frac m2-\frac23\right)z^2\ge\frac{\pi^2}{3m}>
 \frac3m\ge\log\big((1+2/m)(1+1/m)\big).
\]
Both $\sec^m(\pi/m)$ and $m\tan(\pi/m)$ decrease in $m$ by differentiation. For $4\le m\le5$ we use $Q_*\le4$ and $mt\ge5\tan(\pi/5)>18/5$. For $m\ge5$ we use $Q_*\le\sec^5(\pi/5)<3$, $mt\ge\pi$. The exact value $\cos(\pi/5)=(1+\sqrt5)/4$ suffices. This proves both assertions and gives \eqref{tr:d}.
\end{proof}

\section{A sharp scaling law from the disk to the square}\label{tr:scale}

We compare the mixed triangles $\Omega_t$ with the unit disk, which corresponds to $t\to0$, and with the square, which corresponds to $t=1$. Define $m(s,b)=M(\sqrt s,b)$, $0<s\le1$. Write $D(b)$ for the mean quotient on the unit disk, with Robin parameter $b$ on its entire boundary. Set $m(0,b)=D(b)$. The other endpoint $m(1,b)$ equals the mean quotient on the square $[-1,1]^2$ with the Robin condition on its whole boundary. Restriction to $T_1$ and reflection in the diagonal and the coordinate axes identify the positive minimizers, with the same mean energy and mass. The minimizer on the disk is radial by uniqueness and invariance under rotations.

\begin{theorem}\label{tr:mono}
For fixed $b>0$, $m(s,b)$ is strictly decreasing in $s$ on $[0,1]$. For each $B>0$,
\[
 s\longmapsto (3+s)m(s,B/(3+s))
\]
is strictly increasing there. For $0<s<1$ this gives
\[
 \max\left\{m(1,b),\frac{3D(b(1+s/3))}{3+s}\right\}<m(s,b)
 <\min\left\{D(b),\frac{4m(1,b(3+s)/4)}{3+s}\right\}.
\]
The second monotonicity fails for any constant larger than 3 in place of 3, already near zero.
\end{theorem}
\begin{proof}
We use the fixed domain $T_1$ and normalize $2\int U^q=1$. Set
\[
 \mathcal X=2\int_{T_1} U_x^2,\qquad \mathcal Y=\frac2s\int_{T_1}U_Y^2,
 \qquad C=2b\int_0^1 U(1,Y)^2\dd Y.
\]
Then $m=\mathcal X+\mathcal Y+C$. For $s,b>0$, the pulled-back form is locally uniformly coercive, so compactness, positivity and uniqueness give strong $H^1$ continuity of normalized positive minimizers by convergence of the energies. Testing each nearby form with the other minimizer gives the first derivatives
\[
 \partial_s m=-\mathcal Y/s<0,\qquad b\,\partial_b m=C .
\]
For a positive differentiable function $c(s)$ these formulas give
\[
 \frac{d}{ds}\big(c(s)\,m(s,B/c(s))\big)
 =c'(s)(\mathcal X+\mathcal Y)-\frac{c(s)}{s}\,\mathcal Y ,
\]
because the two contributions of $C$ cancel. For $c(s)=3+s$ the right side is $\mathcal X-3\mathcal Y/s$. Theorem~\ref{tr:trans} now gives
\[
 \frac{d}{ds}\big((3+s)m(s,B/(3+s))\big)=\mathcal X-3\mathcal Y/s>0.
\]

At $s\downarrow0$, allow $b$ to tend to any positive value. We test with the radial disk minimizer written as a function only of $x$. It has the disk mass and the corresponding energy because the mean measure is $2x\dd x$ and the boundary factor is 2. For the reverse limit the minimizers stay bounded in $H^1(T_1)$ and $\int U_Y^2\to0$. The limit depends only on $x$ and has mass one. Its finite weighted energy equals that of a radial $H^1$ function on the disk. This identification also follows by first restricting to annuli, then removing the origin by truncation and logarithmic cutoffs. Continuity at zero follows from lower semicontinuity. This proves both comparisons. Sharpness follows from the expansion below.
\end{proof}

\subsection{Expansion as the width tends to zero}

Let $w(x)$ be the positive radial disk minimizer normalized by $2\int_0^1 xw^q=1$. In the notation
\[
 E(b)=2\int_0^1 x(w')^2,\qquad C(b)=2b w(1)^2,\qquad D=E+C ,
\]
we have $bD'(b)=C(b)$ by the same first-variation proof. A constant test function gives $D\le2b$ and $(1-x^2)/4$ gives $D\le8$ by using its mean. The radial equation, boundary data and two useful estimates are
\begin{align}
 -(xw')'&=Dxw^\rho,\qquad w'(0)=0,\quad w'(1)=-bw(1),\notag\\
 |w'|&\le D/2,\qquad
 \int_0^1 x(w'')^2\dd x+\int_0^1(w')^2/x\dd x\le D^2/2.\label{tr:radial}
\end{align}
Indeed, $2\int_0^1 x w^{2\rho}\le1$ by $2\rho\le q$. We integrate the equation and use Cauchy--Schwarz for the first bound, in the form
\[
 -xw'(x)=D\int_0^xyw^\rho\dd y
 \le D\Big(\frac{x^2}2\Big)^{1/2}\Big(\int_0^1yw^{2\rho}\dd y\Big)^{1/2}\le\frac{Dx}2 .
\]
For the second one expand
\[
 D^2\int_0^1xw^{2\rho}\dd x=\int_0^1x\Big(w''+\frac{w'}x\Big)^2\dd x
 =\int_0^1x(w'')^2\dd x+\int_0^1\frac{(w')^2}x\dd x+w'(1)^2
\]
and discard the last term.

For a function $v$ of $x$ only, use the test function
\[
 U(x,Y)=w(x)+s\,\phi(x,Y),\qquad
 \phi=\frac{xv(x)}2\left((Y/x)^2-\frac13\right).
\]
For $v=w'$ this is the expansion of the radial function $w(\sqrt{x^2+sY^2})$ to first order in $s$, with the correction replaced by its deviation from the slice mean. The slice mean of $\phi$ is zero, so the mean $q$-mass of the test function is at least one by Jensen, including for a signed test function. The perturbations used below have $v(0)=0$ and are $C^1$. At fixed $Y$ one has, with $\zeta=Y/x$,
\[
 \phi_x=\tfrac12(xv'-v)(\zeta^2-1/3)-v/3,\qquad
 \phi_Y=\zeta v.
\]
The base cross term vanishes. The mean of $\phi_x$ over a slice is $-v/3$, and the mean of $\phi_Y^2$ is $v^2/3$. The terms of first order in $s$ are therefore
\[
 -\frac{4s}3\int_0^1xw'v\dd x+\frac{2s}3\int_0^1xv^2\dd x
 =-\frac s3E(b)+\frac{2s}3\int_0^1x(v-w')^2\dd x .
\]
Since $\av_{[0,1]}(\zeta^2-1/3)^2=4/45$, substitution and one integration by parts give
\begin{align}
 m(s,b)&\le D-\frac{s}{3}E(b)+\frac{2s}{3}\int_0^1 x(v-w')^2\dd x\notag\\
 &\hspace{6mm}+\frac{2s^2}{45}
 \left(\int_0^1 (x^3(v')^2+8xv^2)\dd x+(b-1)v(1)^2\right).
 \label{tr:trial}
\end{align}
Here $\int x(xv'-v)^2=\int x^3(v')^2+3\int xv^2-v(1)^2$. With $v=w'$ the third term on the first line is zero. We use the lower bound from Theorem~\ref{tr:mono} and $bD'=C$ for the other direction. Thus
\[
 m(s,b)=D(b)-sE(b)/3+o(s).
\]
For $c>0$, along $b=B/(c+s)$ we use this same test function with the varying Robin parameter or apply it at $B/c$ and change the boundary term. The lower bound uses differentiability of $D$ at $B/c$. The right derivative at zero of $(c+s)m(s,B/(c+s))$ is $(1-c/3)E(B/c)$, negative for $c>3$, which proves sharpness in Theorem~\ref{tr:mono}.

\subsection{A uniform upper bound for the remainder}

For large $b$ the term $b v(1)^2$ in \eqref{tr:trial} can be removed by putting
\[
 p=\sqrt{15/s},\qquad \chi=1-x^p,\qquad v=\chi w'.
\]
Indeed,
\begin{align*}
 \int_0^1 x(v-w')^2\dd x &\le \frac{D^2}{8(p+1)},\\
 \int_0^1 x^3(v')^2\dd x
 &=\int_0^1 x^3\chi^2(w'')^2\dd x
   +p(p+2)\int_0^1 x^{p+1}(1-x^p)(w')^2\dd x\\
 &\le \frac{D^2}2+\frac{p^2D^2}{8(p+1)}.
\end{align*}
The middle equality integrates the cross term containing $w'' w'$ by parts. The coefficient of $(w')^2$ after cancellation is $-\chi(x^3\chi')'$. Equations \eqref{tr:radial} and \eqref{tr:trial} yield
\begin{equation}\label{tr:uniform}
 m(s,b)\le D-\frac{sE}3+\frac{sD^2}{6(p+1)}
                   +\frac{s^2}{45}(D^2+8E).
\end{equation}
This uses the same $p$ for all Robin parameters and exponents.

\subsection{Control of the disk boundary energy}

Denote the normalized minimizer on the disk by $w_b$, and put $p_b=w_b'(1)$ and $\eta(b)=C(b)/D(b)$. Integrating $(xw_b')'(xw_b')=-D(b)x^2(w_b^q)'/q$ gives
\begin{equation}\label{tr:diskflux}
 p_b^2=\frac{2D(b)}q(1-w_b(1)^q),\qquad
 \eta(b)=\frac{2p_b^2}{bD(b)}.
\end{equation}
As an infimum of affine functions $D$ is concave, so $D'(b)=2w_b(1)^2>0$ is nonincreasing. By strict radial decrease and normalization, $w_b(1)<1$. Thus $b^2D'(b)=2p_b^2$ increases strictly by \eqref{tr:diskflux}, and so does $b w_b(1)$. Integration gives the lower bound below and testing with the fixed function $w_b$ gives the upper bound.
\begin{equation}\label{tr:change}
 1+\eta(b)(1-b/a)\le\frac{D(a)}{D(b)}
 \le1+\eta(b)(a/b-1),\qquad
 \eta(b)=\frac{C(b)}{D(b)}\in(0,1).
\end{equation}
For example, if $a<b$, we integrate $D'(v)\le b^2D'(b)/v^2$ from $a$ to $b$ for the lower bound. The reverse order uses the reverse derivative inequality.

\section{Equal-area regular polygons and the disk}\label{tr:limit}
We now compare the regular $n$-gon with the disk of the same area.

For a domain $G$ let $\Lambda_{q,\alpha}(G)$ be the quotient with the Robin condition on the whole boundary and denominator $(\int_G |v|^q)^{2/q}$. At equal areas its ratios are the same as for mean quotients. Let $R_n$ be the regular $n$-gon of the area of the disk $D_R$ of radius $R$. Put
\[
 h=\pi/n,\qquad t=\tan h,\quad s=t^2,\quad
 z=t/h,\quad u_0=1+s/3,\qquad B=\alpha R,\quad \eta=\eta(B).
\]
Here $2h$ is the central opening. The number $\eta$ is the fraction of the disk energy carried by its Robin term.

\begin{theorem}\label{tr:ratio}
For $n\ge4$, $R,\alpha>0$, $1\le q\le2$,
\begin{equation}\label{tr:ratioeq}
 1+\frac{\eta s}{6}-\frac{3s^2}{20}
 \ <\ \frac{\Lambda_{q,\alpha}(R_n)}{\Lambda_{q,\alpha}(D_R)}
 \ <\ 1+\frac{\eta s}{6}+s^{3/2}.
\end{equation}
In particular, the correction to one is $\eta\pi^2/(6n^2)+O(n^{-3})$ uniformly in the Robin parameter, area and exponent. At fixed $B$ the remainder is $O_B(n^{-4})$ uniformly in $q$.
\end{theorem}
\begin{proof}
The inradius is $R/\sqrt z$. Restricting to a central sector and using the symmetries, or gluing reflected copies of the minimizer, gives
\begin{equation}\label{tr:id}
 \frac{\Lambda_{q,\alpha}(R_n)}{\Lambda_{q,\alpha}(D_R)}
 =\frac{z\,m(s,B/\sqrt z)}{D(B)} .
\end{equation}
Also $z$ is the harmonic mean of $X=1+s y^2$ on $0\le y\le1$, since $\int_0^1 X^{-1}=h/t$. Its arithmetic mean is $u_0$. Thus
\[
 1\le z\le u_0,\qquad
 u_0-z=\min_c\int_0^1\frac{(X-c)^2}{X}\dd y\le\frac{4s^2}{45}
\]
by taking $c=u_0$. The second monotonicity in Theorem~\ref{tr:mono} gives $m(s,b)>D(bu_0)/u_0$. We take $b=B/\sqrt z$ and put $v_0=u_0/\sqrt z\ge1$. By \eqref{tr:change}, $D(Bv_0)\ge D(B)\big(1+\eta(1-1/v_0)\big)$. Hence the ratio in \eqref{tr:id} is bounded strictly below by
\[
 \frac z{u_0}\left(1+\eta\left(1-\frac{\sqrt z}{u_0}\right)\right)
 \ge\left(1-\frac{4s^2}{45}\right)
      \left(1+\eta\left(\frac s6-\frac{s^2}{24}\right)\right),
\]
using $1-u_0^{-1/2}\ge s/6-s^2/24$. Since $1/24+(4/45)(7/6)<3/20$ this proves the lower inequality.

For the upper bound we apply \eqref{tr:uniform} with $b=B/\sqrt z$. By \eqref{tr:change}, $D(b)/D(B)\le1+\eta(1/\sqrt z-1)$. By monotonicity of $v^2D'(v)$ we have $C(b)\le\sqrt z\, C(B)$. Thus the contribution in \eqref{tr:id} of $D(b)-sE(b)/3$ is at most
\[
 z\left[(1-s/3)(1+\eta(1/\sqrt z-1))+\frac{s\eta}3\sqrt z\right]
 \ \le\ 1+\eta s/6+7s^2/54.
\]
To verify the latter, we interpolate affinely in $\eta$. At zero we use $z(1-s/3)\le1$. At one the expression is $\sqrt z(1+(z-1)s/3)$, bounded by $(1+s/6)(1+s^2/9)$.

The remaining terms of \eqref{tr:uniform} contribute at most
\[
 z\left(\frac{4s}{3(p+1)}+\frac{16s^2}{45}\right)
 \le \frac{10}{27}s^{3/2}+\frac{64}{135}s^2
\]
by $D(b)\le\min(8,D(B))$, $z\le1+t^2/3$ and $0<t\le1$. Indeed, $(1+t/3)/(\sqrt{15}+t)$ increases and $\sqrt{15}>19/5$. Now $7/54+10/27+64/135<1$, which proves the upper inequality. When $B$ stays bounded one may instead take $v=w'$ in \eqref{tr:trial}. Its last line is at most
\[
 \frac{2s^2}{45}\left(\frac{D(b)^2}{2}+4E(b)+
                  \frac{B D(b)^2}{4}\right)
\]
by \eqref{tr:radial}, which proves the improved remainder. Finally, $s=(\pi/n)^2+O(n^{-4})$.
\end{proof}

\paragraph{The endpoints.}
At $q=1$ the unit disk torsion solution is $(1-x^2)/4+1/(2B)$. Therefore $D(B)=(1/8+1/(2B))^{-1}$ and $\eta=4/(4+B)$. At $q=2$ the disk frequency $k$ satisfies $B=-kJ_0'(k)/J_0(k)$ and $D(B)=k^2$. The radial equation yields $B'(k)=(B^2+k^2)/k$, hence $\eta=2B/(B^2+D(B))$. In both cases $\eta$ tends to one as the Robin parameter tends to zero, and to zero as it tends to infinity.

\paragraph{Other polygons.}
Equation \eqref{tr:ratioeq} gives a lower estimate with the same disk and $\eta$ for every simple polygon with at most $n$ sides upon application of Theorem~\ref{art:A}. Formula \eqref{tr:ratioeq} uses $n\ge4$ because it derives from transverse concavity up to the right angle.

\section{Expansion uniform in the Robin parameter}\label{tr:cubic}

The order $n^{-3}$ in Section~\ref{tr:limit} is attained when $B$ grows at least linearly in $n$, with a coefficient that depends on $B/n$. To determine it we split the minimizer into its average over segments parallel to the base and a remainder, and we prove matching upper and lower bounds for the energy of the remainder. Write
\[
 \mathcal S(\beta)=\sum_{k=1}^\infty
        \frac{\beta}{\beta+k\pi}\frac1{(k\pi)^3}\quad (0\le\beta\le\infty).
\]
At $\infty$ the first factor is one. Here and below constants in the $O$ notation are absolute, uniform over $1\le q\le2$ and all positive Robin parameters, unless otherwise stated.

\begin{theorem}\label{tr:cubicthm}
As $t\downarrow0$, the mean quotient on the mixed triangle satisfies
\begin{equation}\label{tr:cubictri}
 M(t,b)=D(b)-\frac{t^2}3E(b)+4t^3p_b^2\mathcal S(bt)+O(t^4D(b)).
\end{equation}
Consequently, with $h=\pi/n$ and $B=\alpha R$, the equal-area ratio satisfies
\begin{equation}\label{tr:cubicpoly}
 \frac{\Lambda_{q,\alpha}(R_n)}{\Lambda_{q,\alpha}(D_R)}
 =1+\frac{\eta(B)h^2}6
   +4h^3\frac{p_B^2}{D(B)}\mathcal S(Bh)+O(h^4).
\end{equation}
By a limit, these statements also hold with the Dirichlet condition in place of the Robin condition. The cubic correction in \eqref{tr:cubicpoly} then equals $8\zeta(3)/(qn^3)$, where $\zeta(3)=\sum_{k\ge1} k^{-3}$.
\end{theorem}

\paragraph{Comparison with the Dirichlet torsion expansion.}
In contemporaneous work on mixed torsion on right triangles, Gui, Hu, Li and Zhang~\cite[Theorems~1.3--1.4]{GHLZ} obtain the expansion for the regular polygon through order $n^{-4}$. At area $\pi$ and $q=1$, the Dirichlet quotient is the reciprocal of torsional rigidity and the disk has torsion $\pi/8$. Inverting \eqref{tr:cubicpoly} in the Dirichlet case therefore gives
\[
 T^{\mathrm D}(R_n)=\frac{\pi}{8}-\frac{\pi\zeta(3)}{n^3}+O(n^{-4}).
\]
The cubic coefficient agrees with theirs. Their next term is $\pi^5/(45n^4)$. Our derivation below uses the strip energy for the Robin problem and is independent of their expansion.

For $v=w'$ the test function of Section~\ref{tr:scale} has a correction of size $t^2p_b$ on the base, and its boundary energy is of size $bt^4p_b^2$, which is not bounded uniformly in $b$. For the upper bound we therefore add to it a harmonic function in a strip of width $t$ along the base. In the variables $r=(1-x)/t$ and $z$ this function is the decaying minimizer of the energy in \eqref{tr:stripvalue}. For the lower bound we use the same harmonic function as a test function against the remainder of the true minimizer. The resulting error is uniform in $bt$.

We will need a comparison of the integrated flux on the mixed triangle with $-p_b$, including when the minimizer on the disk tends to zero on the circle.

\subsection{Flux on each cross section}\label{tr:flux}

We use $0<t\le1/2$, $s=t^2$, $\lambda=M(t,b)$, and abbreviate $D=D(b)$. Theorem~\ref{tr:mono} and the bounds preceding \eqref{tr:radial} give
\[
 D/(1+s/3)\le\lambda\le D\le\min(2b,8).
\]
Let $U(x,Y)=u(x,tY)$ be normalized by $2\int_{T_1}U^q=1$. Change variables again, to $x$ and $z=Y/x\in[0,1]$. Let brackets denote the mean in $z$ and write
\[
 A(x,z)=U(x,xz)=a(x)+d(x,z),\qquad a=\langle A\rangle,\qquad
 j(x)=-\langle U_x(x,xz)\rangle,\qquad J=j(1).
\]
Here $U_x$ is taken at fixed $Y$. The equation and the edge conditions give
\[
 (xj)'=\lambda x\langle A^\rho\rangle,\qquad
 J=b\,a(1),\qquad j(0)=0 .
\]
Cauchy--Schwarz and the normalization give $0\le j(x)\le\lambda/2$, since $2\int_0^1 x\langle A^{2\rho}\rangle\dd x\le1$. With $W=-U_x$ and $V=-U_Y/s$, we have $0\le V\le zW$ and $\langle zV\rangle\le j/3$ by the signed moment in Lemma~\ref{moment}, applied to $z^2-1/3$. Thus
\begin{equation}\label{tr:slices}
 j\le -a'=j+s\langle zV\rangle\le(1+s/3)j,\qquad
 \|d(x,\cdot)\|_\infty\le\langle |d_z|\rangle\le s x j(x).
\end{equation}
The maximum of $A$ is $a(0)$. Since this maximum is at least one, $a(1)\le1$ and $a(0)-a(1)\le(1+s/3)\lambda/2$, we have $a(0)\le7$. Here $a(1)\le1$ uses monotonicity and Jensen's inequality. Also $A^\rho\ge A^q/7$. Since $A$ decreases along each ray, $j(x)/x$ is nonincreasing and
\[
 j(x)\ge xJ\ge \lambda x/14.
\]
Hence $a(x)\ge c(1-x)$ with an absolute $c>0$. For $\lambda\ge1$ we integrate $-a'\ge j$ to 1, and for $\lambda<1$ we use $a(0)\ge1$ and the bound on $-a'$.

\paragraph{Two mean estimates.}
We claim
\begin{equation}\label{tr:means}
 0\le1-2\int_0^1 xa^q\dd x=O(s^2D^2),\qquad
\int_0^1\langle |A^\rho-a^\rho|\rangle\dd x=O(s).
\end{equation}
Both errors vanish for $\rho=0$. For $\rho>0$, $y\ge0$ and $a>0$ we have
\[
 0\le y^q-a^q-q a^\rho(y-a)\le\rho a^{\rho-1}(y-a)^2 .
\]
In the integral remainder for the second derivative, we bound $((1-v)a+vy)^{\rho-1}$ by $((1-v)a)^{\rho-1}$ and integrate with weight $1-v$.

For the first estimate we average this inequality and use \eqref{tr:slices} and
$\rho\int_0^1(1-x)^{\rho-1}\dd x=1$. For the second estimate, outside an interval of length $C s$ at $x=1$ we have $A\ge a/2$ by \eqref{tr:slices} and $a\ge c(1-x)$, for $C$ an absolute constant. There the mean value theorem gives
\[
 |A^\rho-a^\rho|\le C_1 \rho(1-x)^{\rho-1}sD.
\]
On the omitted interval both powers are bounded by 7, which proves \eqref{tr:means} uniformly as $q\downarrow1$.

\paragraph{The flux at the base.}
We multiply the flux equation by $xj$. Replacing $\langle A^\rho\rangle$ by $a^\rho$ and $j$ by $-a'$ in the integral changes it by $O(sD^2)$, by \eqref{tr:slices}--\eqref{tr:means}. Thus
\begin{align*}
 J^2&=2\lambda\int_0^1 x^2 j\langle A^\rho\rangle\dd x
   =-\frac{2\lambda}{q}\int_0^1 x^2(a^q)'\dd x+O(sD^2)\\
 &=\frac{2D}q\big(1-(J/b)^q\big)+O(sD^2).
\end{align*}
We used $|\lambda-D|=O(sD)$ and $0\le1-a(1)^q\le 2(a(0)-a(1))=O(D)$. The function $r\mapsto (2D/q)(1-(r/b)^q)$ decreases on $r\ge0$. Comparing with \eqref{tr:diskflux} at $r=-p_b$ yields
\begin{equation}\label{tr:edgeflux}
 |J^2-p_b^2|\le C s D^2 .
\end{equation}

\subsection{Splitting off the radial energy}\label{tr:split}

For any slice decomposition $A=a+d$ with $\langle d\rangle=0$, we put
\[
 Ld=d_x-(z/x)d_z,\quad
 \mathcal F_a(d)=
 \int_0^1\left(x\langle(Ld)^2\rangle+
       \frac1{s x}\langle(d_z-s x a' z)^2\rangle\right)\dd x+
       b\langle d(1,\cdot)^2\rangle .
\]
Here $d_x$ is taken at fixed $z$. Since $U_x=a'+Ld$ and $U_Y=d_z/x$, the mean energy before division by the squared mean $L^q$ norm is exactly
\begin{equation}\label{tr:energydecomp}
 (1-s/3)\,2\int_0^1 x(a')^2\dd x + 2b\, a(1)^2 + 2\mathcal F_a(d).
\end{equation}
The cross term $-4\int a'\langle z d_z\rangle\dd x$ is included in the completed square. This identity applies directly to the minimizer and to the finite-energy test functions below.

For the true solution, we put $c_0=1-s/3$. The first two terms of \eqref{tr:energydecomp} are bounded below by
\[
 c_0D(b/c_0)\left(2\int_0^1 xa^q\dd x\right)^{2/q}
 \ge D-\frac{s}3E(b)-O(s^2D).
\]
Indeed, \eqref{tr:change} gives $c_0D(b/c_0)\ge c_0[D+(s/3)C(b)]$, and \eqref{tr:means} applies since $D\le8$. For a test function with $a=w_b$ those first two terms equal $D-sE(b)/3$, and the mean $q$-mass is at least one by Jensen.

\subsection{The harmonic correction on the strip}\label{tr:strip}

Let $\beta=bt$, let $p$ be real, and put
\[
 \Phi_p(z)=\frac p2(z^2-1/3),\qquad
 \omega_k=k\pi,\qquad
 c_k=\frac{2p(-1)^k}{\omega_k^2}.
\]
These are the cosine coefficients of $\Phi_p$ with zero constant coefficient. On $r>0$, $0<z<1$ we set
\[
 Z(r,z)=-\sum_{k=1}^\infty c_k
         \frac{\beta}{\beta+\omega_k}e^{-\omega_k r}\cos(\omega_k z).
\]
This is a decaying harmonic function, with $Z_z=0$ on both sides, $\langle Z\rangle=0$ and
\[
 Z_r(0,z)=\beta(\Phi_p(z)+Z(0,z)).
\]
The trace identity holds in $L^2$, by the coefficients. Orthogonality or integration by parts gives
\begin{align}
 \mathcal I_\beta(p)&=
 \int_0^\infty\langle |\nabla Z|^2\rangle\dd r+
       \beta\langle(\Phi_p+Z(0,\cdot))^2\rangle \notag\\
 &=\langle \Phi_p Z_r(0,\cdot)\rangle=2p^2\mathcal S(\beta).
 \label{tr:stripvalue}
\end{align}
For every $r>0$ we have the uniform bound
\[
 |Z|+|\nabla Z|\le C |p| G(r),\qquad
 G(r)=\sum_{k\ge1} e^{-k\pi r}/k=-\log(1-e^{-\pi r}).
\]
Both $G$ and $G^2$ are integrable with weight $1+r$ and decay exponentially. These estimates justify the following operations also by truncating the Fourier series. For instance, to integrate against a function up to $r=0$, we use the $L^2$ convergence of both boundary traces $Z,Z_r$ and the finite gradient integral. A second identity, by pairing the gradient with that of $\Phi_p$ extended constantly in $r$, is
\begin{equation}\label{tr:stripcross}
 -\int_0^\infty\langle Z_z\,p z\rangle\dd r=\mathcal I_\beta(p).
\end{equation}

\subsection{Matching upper and lower bounds}\label{tr:match}

\paragraph{Upper bound.}
We take $a=w_b$, $p=p_b$, and a smooth cutoff $\chi$ equal to zero on $x\le1/2$ and one on $x\ge3/4$. With $r=(1-x)/t$ we use
\[
 d=s\left[xw_b'(x)\Phi_1(z)+\chi(x)Z(r,z)\right].
\]
It has zero mean and is admissible. The squared term involving the transverse derivative and the last term in $\mathcal F_a(d)$ are
\[
 s\int_{1/2}^1\frac{\chi^2}{x}\langle Z_z^2\rangle\dd x
     =t^3\int_0^\infty\langle Z_z^2\rangle\dd r+O(t^4D^2),
 \qquad t^3\beta\langle (\Phi_p+Z(0,\cdot))^2\rangle ,
\]
respectively. Indeed, $1/x-1=O(tr)$ in this integral, and changes where $r\ge1/(4t)$ have exponentially small effect. For the other square
\[
 Ld=-t\chi Z_r+s\,H,\qquad
 H=(xw_b')'\Phi_1-w_b' z^2+\chi' Z-\chi z Z_z/x .
\]
The radial minimizer satisfies $w_b(0)\le1+D/2\le5$ by \eqref{tr:radial} and $w_b(1)\le1$. Thus $|(xw_b')'|+|w_b'|\le C D$. By the strip estimates $|H|\le C D(1+G(r))$. We get
\[
 \int_0^1 x\langle(Ld)^2\rangle\dd x
 =t^3\int_0^\infty\langle Z_r^2\rangle\dd r+O(t^4D^2).
\]
Here the cross term is bounded by $CtsD^2\int_0^1 (G+G^2)\dd x=O(t^4D^2)$, and the term in $s^2$ has the same bound. Hence
\[
 \mathcal F_{w_b}(d)=t^3\mathcal I_\beta(p_b)+O(t^4D^2).
\]
This proves the upper estimate of \eqref{tr:cubictri} by \eqref{tr:energydecomp} and \eqref{tr:stripvalue}.

\paragraph{Lower bound.}
We use the true $a,d$ and now set $p=-J$. Then $|p|\le D/2$ and
\[
 |x a'(x)-p|\le C D(1-x+s)
\]
by \eqref{tr:slices} and $(xj)'=\lambda x\langle A^\rho\rangle\le7 D$. In the integral defining $\mathcal F_a$ we keep $1/2\le x\le1$, writing $\int_*$ for this integration in $x$. Use the dual variables $-t Z_r$ and $Z_z$ for the two squares respectively. This gives
\begin{align}
 \mathcal F_a(d)\ \ge\ &
 2\int_*\langle -t Z_r Ld+Z_z(d_z-s x a' z)\rangle\dd x
       +b\langle d(1,\cdot)^2\rangle \notag\\
 &-t^2\int_* \langle Z_r^2/x+x Z_z^2\rangle\dd x .
 \label{tr:dual}
\end{align}

The last integral including its prefactor equals $t^3\int_0^\infty\langle|\nabla Z|^2\rangle\dd r+O(t^4D^2)$ before subtraction. Replacing $Ld$ by $d_x$ in the first line changes it by at most
\[
 C tD\int_*G(r)\langle |d_z|\rangle\dd x=O(t^4D^2)
\]
by \eqref{tr:slices}. Replacing $x a'$ by $p$ there changes it by at most
\[
 C sD^2\int_*G(r)(t r+s)\dd x=O(t^4D^2).
\]
Thus \eqref{tr:stripcross} contributes $2t^3\mathcal I_\beta(p)$ up to this error. To handle the remaining pairing, $\partial_x(-t Z_r)+\partial_z Z_z=0$ in the $(x,z)$ variables. Therefore
\[
 2\int_*\langle -t Z_r d_x+ Z_z d_z\rangle\dd x
 =-2t\langle Z_r(0,\cdot)\,d(1,\cdot)\rangle+O(t^4D^2).
\]
The term at $x=1/2$ has the stated bound by exponential decay and \eqref{tr:slices}. Together with the base energy the pairing at $x=1$ is bounded below by
\[
 -\frac{t^2}{b}\langle Z_r(0,\cdot)^2\rangle
 =-t^3\beta\langle(\Phi_p+Z(0,\cdot))^2\rangle .
\]
All estimates are uniform also for $b$ close to zero, since the last expression is bounded in magnitude by $t^3\mathcal I_\beta(p)$. Thus \eqref{tr:dual} and \eqref{tr:stripvalue} imply
\[
 \mathcal F_a(d)\ge t^3\mathcal I_\beta(-J)-O(t^4D^2)
              = t^3\mathcal I_\beta(p_b)-O(t^4D^2)
\]
by \eqref{tr:edgeflux}, which proves the reverse estimate in \eqref{tr:cubictri}.

\subsection{Return to fixed area}\label{tr:rescale}

Write $z_0=t/h=1+h^2/3+O(h^4)$ and $b=B/\sqrt{z_0}$. From \eqref{tr:change},
\[
 D(b)/D(B)=1-\eta(B)h^2/6+O(h^4).
\]
The concavity of $D$ (an infimum of affine functions), and monotonicity of $v^2D'(v)$ from Section~\ref{tr:scale}, give
\[
 D'(B)\le D'(b)\le z_0D'(B),\qquad
 p_B^2/z_0\le p_b^2\le p_B^2 .
\]
Consequently, $E(b)/D(B)=1-\eta(B)+O(h^2)$. Also $bt=Bh\sqrt{z_0}$, and
$\mathcal S(Bh)\le\mathcal S(bt)\le\sqrt{z_0}\mathcal S(Bh)$ term by term. Inserting \eqref{tr:cubictri} into \eqref{tr:id}, with $t=h+O(h^3)$, proves \eqref{tr:cubicpoly}. We used $p_B^2/D(B)\le2$ from \eqref{tr:diskflux}.

\paragraph{Dirichlet limit.}
For the disk, a fixed mixed triangle or a fixed polygon, we use the Dirichlet limit of Section~\ref{rg:limits}. On the disk $w_B(1)\le 4/B$ by \eqref{tr:radial}, so $p_B^2/D(B)\to 2/q$ and $\eta(B)\to0$ by \eqref{tr:diskflux}, uniformly in $q$. Passing to the limit with the same remainder proves the Dirichlet assertions of Theorem~\ref{tr:cubicthm}.

\section{Optimizing the uniform comparison with the disk}\label{tr:sharp}
We minimize the relative gap between the regular $n$-gon and the disk over the Robin parameter. The scale suggested by \eqref{tr:cubicpoly} is $a=B/n$.

For $a>0$ we define
\[
 F(a)=\frac{\pi^2}{12a}+\sum_{k=1}^\infty\frac{a}{a+k}\,\frac1{k^3},
 \qquad F(\infty)=\zeta(3).
\]
The function has a unique minimum, at the positive solution $a_*$ of
\begin{equation}\label{tr:opt}
 \sum_{k=1}^\infty\frac1{k^2}\left(\frac{a_*}{a_*+k}\right)^2=\frac{\pi^2}{12}.
\end{equation}
Indeed, $a^2 F'(a)$ is the difference between the two sides at $a$. The sum increases strictly from zero to $\pi^2/6$. In particular, $F(a_*)<\zeta(3)$.

\paragraph{Bounds for the minimizing parameter in the disk comparison.}
Set $P_0(a)=a^2F'(a)$ and $H_m^{(k)}=\sum_{j=1}^m j^{-k}$, with $H_m=H_m^{(1)}$. For each positive integer $m$,
\begin{align}
 P_0(m)&=\sum_{j\ge1}\left(\frac1j-\frac1{j+m}\right)^2-\frac{\pi^2}{12}
        =\frac{\pi^2}{4}-H_m^{(2)}-\frac{2H_m}{m},\label{opt:harmonic}\\
 F(m)&=\zeta(3)-\frac{\pi^2}{12m}+\frac{H_m}{m^2}.\notag
\end{align}
For the second identity we use $m/[(m+j)j^3]=j^{-3}-(mj^2)^{-1}+[mj(j+m)]^{-1}$. In both formulas we use $\sum_{j\ge1}1/[j(j+m)]=H_m/m$. The value $\zeta(2)=\pi^2/6$ satisfies
\begin{equation}\label{tr:zeta}
 \frac{355}{216}<\zeta(2)<\frac{31}{18}.
\end{equation}
For the upper bound we compare the terms with $j\ge4$ with the integral of $x^{-2}$ over $(3,\infty)$, which gives $\zeta(2)<\frac{49}{36}+\frac13$. For the lower bound we use the trapezoid rule for the convex function $x^{-2}$ on $(5,\infty)$, which gives $\zeta(2)>\frac{205}{144}+\frac15+\frac1{50}$. Therefore
\[
 P_0(3)=\frac32\zeta(2)-\frac{31}{12}<0,\qquad
 P_0(4)=\frac32\zeta(2)-\frac{355}{144}>0.
\]
Strict increase of $P_0$ gives $3<a_*<4$. Since $0<P_0(a)<P_0(4)$ for $a_*<a<4$, integration of $F'=P_0/a^2$ and $1/a_*-1/4<1/12$ give
\[
 F(4)-P_0(4)/12<F(a_*)<F(4),\qquad F(4)=\zeta(3)-\pi^2/48+25/192 .
\]
\begin{theorem}\label{tr:optthm}
For every $R>0$ and $1\le q\le2$ one has, with an absolute remainder as $n\to\infty$,
\begin{equation}\label{tr:optinf}
 \inf_{\alpha>0}
 \frac{\Lambda_{q,\alpha}(R_n)}{\Lambda_{q,\alpha}(D_R)}
 =1+\frac{8 F(a_*)}{q\,n^3}+O(n^{-4}).
\end{equation}
Minimizing also over $q$ gives the coefficient $4F(a_*)$. The ratio at $(q_n,\alpha_n)$ differs from its joint infimum by $o(n^{-3})$ if and only if $q_n\to2$ and $\alpha_n R/n\to a_*$. The minimizer satisfies $3<a_*<4$.
By Theorem~\ref{art:A}, all these infima and estimates are unchanged on including a further infimum over simple polygons of the same area with at most $n$ sides.
\end{theorem}

We prove Theorem~\ref{tr:optthm} together with Theorem~\ref{art:H} in Section~\ref{ag:min}. For the disk comparison we put $L_q(B)=p_B^2/D(B)$ and write $\mathcal Q$ for the ratio $\Lambda_{q,\alpha}(R_n)/\Lambda_{q,\alpha}(D_R)$. Substitution of \eqref{tr:diskflux} into \eqref{tr:cubicpoly} gives
\begin{equation}\label{tr:master}
 n^3(\mathcal Q-1)=4L_q(B) F(B/n)+O(n^{-1}).
\end{equation}

\section{Optimizing the difference between two side counts}\label{ag:intro}
Let $R_j$ be the regular $j$-gon of area $\pi R^2$ and put $R_\infty=D_R$, the disk of radius $R$. For \eqref{art:quotient} we take $1\le q\le2$ and $B=\alpha R>0$. For $3\le k<n\le\infty$ let
\[
 \mathcal D_{k,n}(q,B)=\inf_P
      \frac{\Lambda_{q,\alpha}(P)}{\Lambda_{q,\alpha}(R_n)}-1,
\]
where $P$ ranges over all simple polygons of this area with at most $k$ sides. By Theorem~\ref{art:A} the infimum is attained precisely by $R_k$ up to congruence. Write $\xi=k/n$, with $\xi=0$ when $n=\infty$. The endpoint $\xi=1$ describes the limit as $k/n\to1$.

For $F$ as in Section~\ref{tr:sharp} and $T_j(a)=a/(a+j)$ set
\begin{align}
 G(a)&=3F(a)+a F'(a),\label{ag:FG}\\
 F_\xi(a)&=\frac{F(a)-\xi^3 F(\xi a)}{1-\xi}
             \quad(0<\xi<1),\qquad F_0=F,\quad F_1=G .\notag
\end{align}

For finite $n$ and $a=B/k$, the leading terms of the relative gaps of $R_k$ and $R_n$ to the disk are $4L_q(B)k^{-3}F(a)$ and $4L_q(B)n^{-3}F(\xi a)$, respectively. Their difference is $4L_q(B)k^{-3}(1-\xi)F_\xi(a)$.

\begin{mainthm}[Sharp asymptotics for two numbers of sides]\label{art:H}
Each $F_\xi$ for $0\le\xi\le1$ has a unique minimizer $a_\xi>0$. As $k\to\infty$, uniformly for $k<n\le\infty$, $R>0$ and $1\le q\le2$,
\[
 \inf_{\alpha>0}\mathcal D_{k,n}(q,\alpha R)
 =\frac{1-\xi}{k^3}\left(\frac8q F_\xi(a_\xi)+O(k^{-1})\right).
\]
In particular,
\[
 \inf_{\alpha>0,\ 1\le q\le2}\mathcal D_{k,k+1}(q,\alpha R)
       =\frac{4G(a_1)}{k^4}+O(k^{-5}).
\]
\end{mainthm}

The endpoint minimizers satisfy $2<a_1<3<a_0<4$. The bounds follow from Section~\ref{ag:harmonic} and identity~\eqref{opt:harmonic}.

The factor $1-\xi$ also multiplies the error. For adjacent side counts we need this factor, because subtracting the two comparisons with a disk leaves an error $O(k^{-4})$, which is as large as the difference itself. We use a second strip equation to estimate the derivative of the energy.

\subsection{Normalization on a thin triangle}
We collect the consequences of Sections~\ref{tr:scale}--\ref{tr:cubic} needed in the differentiated expansion. All big-$O$ constants will be absolute. Let $D(b)$ be the mean quotient on the unit disk with Robin parameter $b$ on the whole circle, and $w_b$ the positive radial minimizer normalized by $2\int_0^1 x w_b^q\,\dd x=1$. Write
\begin{equation}\label{ag:disk}
 p_b=w_b'(1),\quad C(b)=bD'(b)=2p_b^2/b,\quad
 E(b)=D(b)-C(b),\quad L_q(b)=p_b^2/D(b).
\end{equation}
Here $D(b)\le\min(2b,8)$, $|p_b|\le D(b)/2$, $D'$ is nonincreasing, and $b^2D'(b)$ is nondecreasing. We have
\[
 L_q(b)=\frac2q(1-w_b(1)^q),\qquad 0<w_b(1)\le4/b.
\]

We take $0<t\le1/2$, $s=t^2$. On $\{0<x<1,\ |y|<tx\}$ impose the Robin condition with parameter $b>0$ on $x=1$ and the Neumann condition on the other two sides. Let $\lambda=m(s,b)$ be the mean quotient (the energy divided by the area at mean $q$-mass one). For the positive normalized minimizer we put
\[
 U(x,Y)=u(x,tY),\quad A(x,z)=U(x,xz)=a(x)+d(x,z),\quad 0<z<1 .
\]
We use $\langle\,\cdot\,\rangle$ for integration in $z$ from $0$ to $1$ and take $a=\langle A\rangle$. Integrals in $x$ run from zero to one unless marked otherwise. By symmetry $2\int x\langle A^q\rangle\dd x=1$. With $D=D(b)$, $\rho=q-1$ and $p=-b a(1)$, the flux estimates of Section~\ref{tr:cubic} give
\begin{align}
 &|p|\le D/2,\quad |p^2-p_b^2|=O(sD^2),\quad
 |x a'(x)-p|\le C_0D(1-x+s),\label{ag:flux}\\
 &\|d(x,\cdot)\|_\infty\le\langle|d_z|\rangle\le sxD/2,\qquad
 a(x)\ge c_0(1-x),\label{ag:state}\\
 &\int\langle |A^\rho-a^\rho|\rangle\dd x=O(s).\label{ag:source}
\end{align}
The last estimate is the second bound in \eqref{tr:means}.

Write $\mathcal F=\mathcal F_a(d)$ and $Ld$ as in Section~\ref{tr:split}, and abbreviate $T=d_z-sxa'z$.
The exact splitting and energy estimates of Theorem~\ref{tr:cubicthm} and its proof imply
\begin{align}
 m(s,b)&=(1-s/3)E_a+2p^2/b+2\mathcal F,\qquad
          E_a=2\int x(a')^2\dd x,\label{ag:split}\\
 m(s,b)&=D-s E(b)/3+2t^3 I+O(t^4D),\qquad
 \mathcal F=t^3 I+O(t^4D).\label{ag:bounds}
\end{align}
The last relation follows by combining the strip lower bound for $\mathcal F$ with the radial lower bound $D-sE(b)/3-O(t^4D)$ and the upper bound for $m$. The strip energy $I$ is specified next.

\subsection{The second strip problem}
We use $Z=\sum_{j\ge1} Z_j$ from Section~\ref{tr:strip} with $p=-J=-ba(1)$, $\beta=bt$ and $\Phi=\Phi_p$. Here $Z_j$ is the $j$-th cosine term, $\omega_j=j\pi$, $c_j=2p(-1)^j/\omega_j^2$ and $A_j=\beta/(\beta+\omega_j)$. Define
\begin{equation}\label{ag:correct}
 \Psi=\sum_{j\ge1}\frac{\omega_j}{2}\left(r+\frac{1}{\omega_j+\beta}\right)Z_j .
\end{equation}
Both functions have zero mean in $z$ and homogeneous Neumann data at $z=0,1$. At $r=0$ and in the open strip,
\begin{align}
 Z_r(0)&=\beta(\Phi+Z(0)),\qquad \Delta Z=0,\notag\\
 \Psi_r(0)&=\beta\Psi(0),\qquad -\Delta\Psi=-Z_{zz} .
 \label{ag:adjoint}
\end{align}
These identities follow by differentiating the series term by term. The boundary values and first derivative traces converge in $L^2$. Both functions are bounded by $C|p|$. Each function and its gradient is also bounded for $r>0$ by $C|p|H(r)$, where
\[
 H(r)=\sum_{j\ge1}e^{-j\pi r/2}/j .
\]
Indeed, $(1+v)e^{-v}\le C e^{-v/2}$ for $v\ge0$. Both $H$ and $H^2$ are integrable against every fixed nonnegative power of $1+r$. All identities using second derivatives can first be applied to finite sums and then passed to the limit in the integrated first derivatives.

Write $\int_\infty=\int_0^\infty\langle\,\cdot\,\rangle\dd r$, $S=\mathcal S$ and $I=\mathcal I_\beta(p)=2p^2 S(\beta)$ as in \eqref{tr:stripvalue}. Put $I_z=\int_\infty Z_z^2$.
By orthogonality,
\begin{equation}\label{ag:modes}
 I_z=p^2(S-\beta S'),\qquad
 \int_\infty pz\, Z_z=-I,\qquad
 \int_\infty pz\,(\Psi_z-Z_z)=I_z .
\end{equation}
Indeed, $\Phi$ has cosine coefficients $c_j$. The $j$-th contribution to $I_z$ is $\omega_j c_j^2 A_j^2/4$, and that to $\int_\infty\Phi' Z_z$ is $-\omega_j c_j^2 A_j/2$. Integration of the multiplier in \eqref{ag:correct} against $e^{-\omega_j r}$ shows that the $j$-th contribution for $\Psi$ instead of $Z$ is multiplied by $1-A_j/2$. Also $\beta A_j'=A_j(1-A_j)$, proving all three identities.

The value of $\mathcal F$ gives the total strip energy, whereas the derivative of the minimum in the opening involves the transverse part $I_z$ alone. The function $\Psi$ is used to evaluate the cross term in this part up to $O(t^4D)$.

\section{Differentiating the expansion for a thin triangle}\label{ag:derivative}
To compare two adjacent side counts we need an expansion of the derivative of the mean energy with respect to the opening.
Write $\int_*$ for integration in $x$ from $1/2$ to $1$. In a strip function appearing under an $x$ integral we set $r=(1-x)/t$. We claim
\begin{equation}\label{ag:norm}
 \int \frac{\langle T^2\rangle}{s x}\,\dd x=t^3 I_z+O(t^4D).
\end{equation}

\subsection{Estimating the error in the transverse derivative}
We retain the squared error in \eqref{tr:dual}. Set
\begin{align*}
 \mathcal E={}&\int_*\left(x\langle(Ld+tZ_r/x)^2\rangle+
                 \frac{\langle(T-sxZ_z)^2\rangle}{sx}\right)\dd x\\
     &\quad+\int_0^{1/2}\left(x\langle(Ld)^2\rangle+
                 \frac{\langle T^2\rangle}{sx}\right)\dd x .
\end{align*}
Expanding shows that $\mathcal F-\mathcal E$ equals the right side of \eqref{tr:dual}. With $p=-J$ the estimates following that formula, before replacing $p$ by $p_b$, give $\mathcal F-\mathcal E\ge t^3 I-O(t^4D^2)$, so $\mathcal E=O(t^4D)$ by \eqref{ag:bounds} and $D\le8$.

\subsection{The remaining cross term}
For any test function $\phi$ of zero slice mean, the equation for the minimizer after the change to $x,z$ is
\begin{equation}\label{ag:test}
 \int\left(x\langle Ld L\phi\rangle+\frac{\langle T\phi_z\rangle}{sx}\right)\dd x
 +b\langle d(1)\phi(1)\rangle=\lambda\int x\langle A^\rho\phi\rangle\dd x.
\end{equation}
The term $-a'\langle z\phi_z\rangle$ from the axial derivative is included in the second term on the left. We take $\phi=s\chi(x)\Psi(r,z)$ with a smooth cutoff $\chi=0$ on $x\le1/2$ and $\chi=1$ on $x\ge3/4$. The right side is $O(t^4D^2)$ by \eqref{ag:source} after subtracting $a^\rho$.

On $1/2\le x\le1$ one has, with unweighted $L^2$ norms in $x,z$,
\[
 \|xL\phi+t\Psi_r\|_2=O(t^{5/2}D),\qquad
 \|\phi_z/(sx)-\Psi_z\|_2=O(t^{3/2}D).
\]
Changing $x$ to $1$ in a coefficient gives an error factor $tr$, the cutoff changes only at $r\ge1/(4t)$, and the term $s z\Psi_z$ in $xL\phi$ has norm $O(s\sqrt t\,D)$. These errors suffice since $\|Ld\|_2=O(t^{3/2}\sqrt D)$ and $\|T\|_2=O(t^{5/2}\sqrt D)$ by \eqref{ag:bounds}. We replace $Ld$ by $d_x$ and $sx a'z$ by $spz$ afterwards, by the estimates after \eqref{tr:dual} with $H(r)$ replacing $G(r)$, since both control the corresponding gradients and have finite first moments. In particular the error made in replacing $Ld$ by $d_x$ is bounded by
\[
 CtD\int_* H(r)\langle |d_z|\rangle\,\dd x
 \le Ct^2sD^2\int_0^\infty H(r)\,\dd r=O(t^4D^2)
\]
by $\langle|d_z|\rangle\le sxD/2$. Thus \eqref{ag:test} reads
\[
 \int_*\langle-t\Psi_r d_x+\Psi_z d_z\rangle\dd x+
       bs\langle d(1)\Psi(0)\rangle
   = t^3\int_\infty pz\,\Psi_z+O(t^4D).
\]
By \eqref{ag:adjoint}, integration by parts converts the left side to $\int_*\langle Z_z d_z\rangle\dd x+O(t^4D^2)$. The area term is $-\Delta\Psi=-Z_{zz}$, the boundary at $x=1$ cancels since $t\beta=bs$, and the term at $x=1/2$ has exponential decay. Subtracting the part with $sxa'z$ and applying \eqref{ag:modes} yields
\[
 \int_*\langle Z_z T\rangle\dd x
       = t^3\int_\infty pz(\Psi_z-Z_z)+O(t^4D)
       = t^3 I_z+O(t^4D).
\]
We expand the square involving $T-sxZ_z$ in $\mathcal E$, including the omitted interval in the norm of $T$. Since $s\int_*x\langle Z_z^2\rangle\dd x=t^3 I_z+O(t^4D^2)$, this proves \eqref{ag:norm}.

\subsection{Differentiating the minimum}
We use \eqref{ag:test} with $\phi=d$. It gives
\[
 \mathcal F+\int a'\langle zT\rangle\dd x
    =\lambda\int x\langle(A^\rho-a^\rho)d\rangle\dd x=O(t^4D)
\]
by \eqref{ag:state}--\eqref{ag:source}. By \eqref{ag:split}--\eqref{ag:bounds} and \eqref{ag:flux} we have $E_a=E(b)+O(sD)$ since $D/b\le2$. Thus the transverse part of the mean energy is
\begin{align*}
 \mathcal Y&=2\int \frac{\langle d_z^2\rangle}{s x}\dd x
 =\frac{s}{3}E_a+4\int a'\langle z T\rangle\dd x
                         +2\int\frac{\langle T^2\rangle}{sx}\dd x\\
 &=\frac{s}{3}E(b)-2t^3p_b^2\big(3 S(\beta)+\beta S'(\beta)\big)+O(t^4D).
\end{align*}
Here we used $-4I+2I_z=-2p^2(3S+\beta S')$ and \eqref{ag:flux} to replace $p^2$ by $p_b^2$. The functions $S$ and $\beta S'$ are bounded uniformly by their convergent series.

By the first variation on the fixed domain in Section~\ref{tr:scale}, $-s\,m_s=\mathcal Y$ and $b m_b=2p^2/b+2b\langle d(1)^2\rangle$. Since the last term is at most $2\mathcal F$, this proves
\begin{equation}\label{ag:partials}
 \begin{split}
 s\,m_s&=-\tfrac{s}3 E(b)+2t^3p_b^2(3 S(\beta)+\beta S'(\beta))+O(t^4D),\\
 b\,m_b&=C(b)+O(t^2D).
 \end{split}
\end{equation}
These bounds come from the equation and not from differentiating a big-$O$ remainder.

\subsection{Area held fixed}
For $h>0$ small let
\[
 t=\tan h,\quad s=t^2,\quad z_0=t/h,\quad b=B/\sqrt{z_0},\qquad
 \mathcal Q(h)=\frac{z_0\,m(s,b)}{D(B)} .
\]
When $h=\pi/j$, $\mathcal Q$ is the quotient for $R_j$ divided by that for $D_R$, by restriction and gluing on the central triangles. We let $h$ vary continuously at fixed $B$. By \eqref{ag:disk} and the monotonicities following it,
\[
 |D(b)-D(B)|+|C(b)-C(B)|+|p_b^2-p_B^2|=O(h^2D(B)).
\]
This is the rescaling in Section~\ref{tr:rescale}. In the strip terms we replace $\beta=Bh\sqrt{z_0}$ by $Bh$ with error $O(h^2)$ in $3S+\beta S'$, because its derivative in $\log\beta$ is bounded term by term by a summable sequence.

Let $\eta(B)=C(B)/D(B)$. Using $h z_0'=2h^2/3+O(h^4)$ and $h s'/s=2+O(h^2)$, equations \eqref{ag:bounds} and \eqref{ag:partials} yield
\begin{align*}
 h\mathcal Q'(h)
 &=\frac{h z_0'(m-bm_b/2)+z_0(hs'/s)s m_s}{D(B)}\\
 &=\frac{\eta(B)h^2}{3}
   +4 h^3 L_q(B)\big(3S(Bh)+Bh S'(Bh)\big)+O(h^4).
\end{align*}
Write
\[
 P(h)=\frac{\eta(B)h^2}{6}+4h^3L_q(B)S(Bh).
\]
Then $\mathcal Q'(h)=P'(h)+O(h^3)$ uniformly. By \eqref{ag:disk}, $P(\pi/j)=4L_q(B)F(B/j)/j^3$.

\subsection{Two side counts}
Put $a=B/k$, $\xi=k/n$. Integrating from $\xi\pi/k$ to $\pi/k$ gives
\[
 \mathcal Q(\pi/k)-\mathcal Q(\pi/n)
     =\frac{4 L_q(B)}{k^3}(1-\xi)F_\xi(a)
                   + O\big((1-\xi)k^{-4}\big).
\]
The difference is $O((1-\xi)k^{-2})$ by the derivative bound. Since $\mathcal Q(\pi/n)=1+O(n^{-2})$ by Theorem~\ref{tr:ratio}, division by it preserves the error, which proves the uniform formula used below.

\section{The leading constant for each pair of side counts}\label{ag:min}
We prove Theorems~\ref{tr:optthm} and~\ref{art:H} by a single minimization. For $k<n\le\infty$ and $B>0$ we have, uniformly as $k\to\infty$,
\begin{equation}\label{ag:master}
 \frac{k^3}{1-\xi}\mathcal D_{k,n}(q,B)
       =4 L_q(B)F_\xi(B/k)+O(k^{-1}) .
\end{equation}
For finite $n$ this follows from the preceding section. For $n=\infty$ it is \eqref{tr:master} with $k$ in place of $n$, since $\mathcal D_{k,\infty}=\mathcal Q-1$ and $F_0=F$.

\subsection{The scalar minimum}
Differentiation of \eqref{ag:FG} gives
\begin{align}
 G(a)&=\frac{\pi^2}{6a}+
          \sum_{j\ge1}\frac{(4-T_j(a))T_j(a)}{j^3},\notag\\
 P_1(a):=a^2G'(a)&=-\frac{\pi^2}{6}+
          \sum_{j\ge1}\frac{(4-2T_j(a))T_j(a)^2}{j^2} .\label{ag:opt1}
\end{align}
The series and their first derivatives are locally uniformly convergent on $a>0$. Since $(4-2t)t^2$ increases strictly from zero to two on $0\le t\le1$, $P_1$ increases from $-\pi^2/6$ to $\pi^2/6$ with positive derivative. Here we used $\sum j^{-2}=\pi^2/6$.

For $\xi<1$ integration of the derivative of $v^3 F(va)$ gives
\begin{equation}\label{ag:int}
 F_\xi(a)=\frac1{1-\xi}\int_\xi^1 v^2 G(va)\dd v,\qquad
 a^2F_\xi'(a)=\frac1{1-\xi}\int_\xi^1 v P_1(va)\dd v .
\end{equation}
These identities include $\xi=0$ by the integrable behavior there, and $\xi=1$ by limits. Thus $a^2 F_\xi'$ has a unique zero $a_\xi$, the strict global minimum point of $F_\xi$. The zero depends continuously on $\xi$, including both endpoints, by strict increase and continuity of the weighted averages. As $\xi$ increases, $a_\xi$ decreases strictly. For $\xi<\eta<1$, the factor $P_1(va_\xi)$ is strictly increasing in $v$ and has weighted mean zero on $[\xi,1]$ with weight $v$. Its weighted mean on $[\eta,1]$ is therefore positive, so $a_\eta<a_\xi$. At the endpoint, $P_1(a_1)=0$ gives $P_1(va_1)<0$ for $0<v<1$, hence $a_1<a_\xi$ whenever $\xi<1$. Thus $a_1\le a_\xi\le a_0$, where $a_0=a_*$ by \eqref{tr:opt}.

\subsection{Uniformity of the optimization}
By \eqref{ag:int}, $F_\xi(a)\ge(1+\xi)\pi^2/(12a)$. If $w_B(1)\ge1/2$, then $L_q(B)=B^2 w_B(1)^2/D(B)\ge B/8$ since $D(B)\le2B$. Otherwise, \eqref{tr:diskflux} gives $L_q(B)\ge1/2$. Thus $L_q(B)F_\xi(B/k)\to\infty$ uniformly in $q,\xi$ whenever $B/k\to0$.

For $B/k\ge c>0$ we have $L_q(B)=2/q+O_c(k^{-1})$ by the disk identity and trace bound. Moreover, $F_\xi(B/k)$ is bounded in terms of $c$ by \eqref{ag:int}. Comparing with $B=k a_\xi$ in \eqref{ag:master} therefore gives the main formula uniformly in $\xi$. In the adjacent case $1-\xi=1/(k+1)$ and
\[
 F_\xi(a_\xi)=G(a_1)+O(1-\xi).
\]
Indeed, \eqref{ag:int} gives the approximation with $G(a)$ uniformly for $a\in[a_1,a_0]$, by bounded derivatives on a fixed compact interval. Taking the minimum over this interval yields the claim. Minimizing $8/q$ now gives the asserted adjacent formula.

\paragraph{Parameters approaching the infimum.}
The choice $B/k-a_\xi\to0$ is necessary and sufficient to achieve the infimum over $B$ up to $o((1-\xi)k^{-3})$ at prescribed, possibly varying $q$. For the additional infimum over the exponent one must also have $q\to2$, and the two conditions suffice. The necessity at unbounded $B/k$ follows from \eqref{ag:int}, which gives
\[
 F_\xi(\infty)=(1+\xi+\xi^2)\zeta(3)>F_\xi(a_\xi).
\]
Continuity at infinity is uniform in $\xi$. For $\xi\ge1/2$ we use uniform convergence of $G(va)$ for $v\ge1/2$, and for $\xi<1/2$ we use dominated convergence on $(0,1)$ with $v^2G(va)\le C(v^2+v)$ for $a\ge1$. Compactness and uniqueness exclude every subsequence separated from the minimizing scale, including the endpoint at infinity. The positive minimum of $F_\xi(a_\xi)$ on $[0,1]$ enforces the claim about $q$.

At $\xi=0$ we have $a_0=a_*$ and the error scale for minimizing sequences is $o(k^{-3})$. Adding one to the optimized gap yields \eqref{tr:optinf}, with joint coefficient $4F(a_*)$ and the criterion $q\to2$, $B/k\to a_*$. Theorem~\ref{art:A} identifies the minimizing shape in both comparisons.

\subsection{An optimal common leading constant}
By \eqref{ag:int}, $F_\xi(a)\ge \frac{1+\xi+\xi^2}{3}G(a_1)$. The inequality is strict for $\xi<1$ since $G$ has only one minimum point. Thus uniformly for $n>k$ and all $\alpha,R>0$, $1\le q\le2$,
\begin{equation}\label{ag:common}
 \mathcal D_{k,n}(q,\alpha R)\ge
   \left(\frac{4G(a_1)}3-O(k^{-1})\right)(k^{-3}-n^{-3}) .
\end{equation}
No larger common limiting coefficient is possible, by the adjacent case. In fact, $q\to2$, $k/n\to1$ and $B/k\to a_1$ are together necessary and sufficient for attainment of this coefficient in the limit, by compactness in $\xi$ and the preceding parameter criterion.

For all $n>k\ge3$ a lower bound of the same form, with some absolute constant, is \eqref{art:gap}.

\Needspace{34\baselineskip}
\subsection{Bounds for the limiting minimizer for consecutive numbers of sides}\label{ag:harmonic}
Recall $P_0=a^2F'$ from \eqref{opt:harmonic}. By \eqref{ag:FG},
$P_1(a)=2P_0(a)+aP_0'(a)$. Differentiating the series in \eqref{tr:opt} at a positive integer $m$ yields
\[
 mP_0'(m)=2m^2\sum_{j\ge1}\frac{1}{j(j+m)^3}.
\]
We use the identity
\[
 \frac{m^2}{j(j+m)^3}=\frac1{j(j+m)}-\frac1{(j+m)^2}-\frac{m}{(j+m)^3}
\]
and \eqref{opt:harmonic} to obtain
\[
 P_1(m)=\zeta(2)-\frac{2H_m}{m}
       -2m\big(\zeta(3)-H_m^{(3)}\big).
\]
By comparison with the integral of $x^{-3}$, the parenthesis lies strictly between $1/[2(m+1)^2]$ and $1/(2m^2)$. Hence
\[
 P_1(2)<\frac{\pi^2}6-\frac32-\frac29<0,\qquad
 P_1(3)>\frac{\pi^2}6-\frac{11}9-\frac13>0 .
\]
The signs follow from \eqref{tr:zeta}, so $2<a_1<3$. As $P_1$ increases strictly and $1/a_1-1/3<1/6$, integrating $G'=P_1/a^2$ on $[a_1,3]$ gives
\[
 G(3)-P_1(3)/6<G(a_1)<G(3),\qquad
 G(3)=3\zeta(3)+H_3/9-H_3^{(2)}/3 .
\]

\paragraph{Fixed $B$ and the Dirichlet problem.}
At fixed $B>0$, $F(a)=\pi^2/(12a)+O(a)$ at zero. In this range \eqref{ag:master} gives
\[
 \mathcal D_{k,n}
 =\frac{\pi^2\eta(B)}6 (k^{-2}-n^{-2})+O_B((1-\xi)k^{-4}).
\]
The error follows from \eqref{ag:int} with $G(a)=\pi^2/(6a)+O(a)$. In the Dirichlet limit, first send $B$ to infinity at fixed $k,n$, using the convergence of the two regular quotients from Section~\ref{tr:cubic}. Then the leading difference is
\[
 \frac{8\zeta(3)}q(k^{-3}-n^{-3})+O((1-\xi)k^{-4}).
\]
This limit concerns only the two regular Dirichlet quotients. The minimization and polygon comparison use $0<\alpha<\infty$.

\division{IV}{Simultaneous comparison and nonlinear sources}
\section{Varying the common area and partitioning by energy}\label{bal:sec}

To prove Theorem~\ref{bal:main} we first fix the source and vary the common area of $P$ and $R$. If the comparison fails, we want to choose an area at which the difference of the normalized energies has a positive maximum. The derivatives then agree, and we can use one Lagrange multiplier for all the cells. To ensure that the maximum occurs at a finite area, we first approximate the source by one with bounded primitive.

\subsection{The minimizer on a fixed shape}\label{ps:states}
Throughout this subsection $f$ is positive on $[0,\infty)$, of class $C^2$, bounded with its first two derivatives, and satisfies $rf'(r)<f(r)$ for $r>0$ and \eqref{src:cond}. Put $F(r)=\int_0^r f$. The Robin term is taken over the whole boundary of a polygon and over the base of a mixed cell.

\begin{auxlemma}[The minimizer under an affine change of variables]\label{rev:state}
Let $V$ be a bounded simple polygon with Robin condition on its boundary, or a convex polygonal cell with Robin condition on its base and Neumann condition elsewhere. Denote the Robin part by $\Gamma$. Fix $\alpha>0$ and $f$ as above. Let $T_s x=M_sx+a_s$ be a $C^2$ family of nonsingular affine maps and put $V_s=T_sV$, where each side of $V_s$ carries the boundary condition of the corresponding side of $V$. Then
\[
  \min_{0\le w\in H^1(V_s)}
   \left(\int_{V_s}(|\nabla w|^2-2F(w))+\alpha\int_{T_s\Gamma} w^2\right)
\]
has a unique minimizer $u_s$ with positive essential infimum. The pullback $U_s=u_s\circ T_s$ is a $C^1$ function of $s$ with values in $H^1(V)$, and the minimum is a $C^2$ function of $s$. The linearization of the Euler equation at $U_s$ is coercive, locally uniformly in $s$. In particular all this applies to dilations and to triangles with varying altitude and opening.
\end{auxlemma}

\begin{proof}
For the minimization we extend $F$ linearly below zero. Put $j_s=|\det M_s|$ and let $b_{s,e}=|M_s\tau_e|$ for a unit tangent $\tau_e$ on an edge $e$. The pulled-back quadratic form is
\[
 Q_s(U,W)=j_s\int_V (M_s^{-T}\nabla U)\cdot(M_s^{-T}\nabla W)
    +\alpha\sum_{e\subset\Gamma} b_{s,e}\int_e UW .
\]
The coefficients are $C^2$ in $s$. Since $|\Gamma|>0$, the Poincar\'e inequality with a boundary term shows that $Q_s(U,U)$ is equivalent to the squared $H^1$ norm, locally uniformly in $s$. The functional to be minimized is $Q_s(U,U)-2j_s\int_V F(U)$. Since $F$ is Lipschitz, a minimizer exists by weak compactness in $H^1$ and compactness in $L^2$. Replacing $U$ by its positive part does not increase the quadratic term, and it strictly decreases the term $-2j_s\int_VF(U)$ if $U$ is negative on a set of positive area. A small positive constant has negative energy, so the minimum is negative. Hence the minimizer is nonnegative, not identically zero, and satisfies the Euler equation without a constraint,
\[
                  Q_s(U_s,W)=j_s\int_V f(U_s)W .
\]
On $V_s$ this is a Poisson equation for $u_s$ whose right-hand side $f(u_s)$ is bounded and positive. Hence $u_s$ is positive in the interior and on the open edges, by the minimum principle and the boundary point lemma. In the argument on small sectors that precedes \eqref{gst}, the right-hand side after the change of the unknown function is now $e^{-2a\cdot x}(|a|^2 V_*+e^{a\cdot x}f(u_s))$, where $V_*=e^{a\cdot x}u_s$. It is nonnegative, so the same comparison with the minimum on the arc gives a positive lower bound near each vertex. Since the rest of $\overline{V_s}$ is compact, we obtain $\operatorname*{ess\,inf}u_s>0$. The derivative of $F(\sqrt{x})$ is $f(\sqrt{x})/(2\sqrt{x})$, strictly decreasing for $x>0$. Uniqueness follows: if $w_0,w_1$ were two minimizers, then $((w_0^2+w_1^2)/2)^{1/2}$ would have smaller energy, by the gradient inequality used in Section~\ref{joint:proof}.

Let $s_i\to s$. Comparing with the zero function and using the local coercivity, we see that $U_{s_i}$ is bounded in $H^1$. Along any weakly converging subsequence the potential integrals converge by strong $L^2$ convergence. Since $Q_{s_i}\to Q_s$ in operator norm, lower semicontinuity and comparison with $U_s$ show that the weak limit is $U_s$ and that the minimum values converge. Thus $Q_s(U_{s_i},U_{s_i})\to Q_s(U_s,U_s)$, which proves strong convergence, first along the subsequence and then for the whole sequence.

For fixed $s$ put $\mathcal L_s(Z,W)=Q_s(Z,W)-j_s\int_V f'(U_s)ZW$. For a bounded $Z\in H^1$ we test the equation with $Z^2/U_s$. Completing the square gives
\[
 \mathcal L_s(Z,Z)\ge j_s\int_V
               \big(f(U_s)/U_s-f'(U_s)\big)Z^2 .
\]
Both coefficients on the right are bounded, so truncation extends the inequality to every $Z$. The weight is positive almost everywhere. Suppose that $Z_k$ are unit vectors in $H^1$ with $\mathcal L_s(Z_k,Z_k)\to0$. A subsequence converges in $L^2$, and by the inequality its limit is zero. Since $f'$ is bounded, $Q_s(Z_k,Z_k)$ then tends to zero as well, a contradiction.

To differentiate we use a different extension of $f$ below zero, namely a bounded $C^2$ extension with bounded derivatives. It is obtained by cutting off the quadratic Taylor polynomial of $f$ at zero on the negative half-line. The positive minimizers are not affected. The map
\[
 (s,U)\longmapsto Q_s(U,\cdot)-j_s\int_V f(U)(\cdot)
\]
is $C^1$ into $H^1(V)^*$. Indeed the nonlinear remainder tested against $W$ is bounded by $C\|Z\|_4^2\|W\|_2$, and the difference of the derivatives at $U$ and $\widetilde U$ applied to $Z,W$ by $C\|U-\widetilde U\|_2\|Z\|_4\|W\|_4$. Here we use the Sobolev embedding of $H^1$ into $L^4$ in the plane. In particular the coercivity just proved holds in a neighborhood of $(s,U_s)$. By the Lax--Milgram theorem the implicit function theorem applies. The solution that it gives is $U_s$, because $U_s$ depends continuously on $s$. Its derivative in the $i$th parameter satisfies
\[
 \mathcal L_s(\partial_i U_s,W)
 =(\partial_i j_s)\int_V f(U_s)W-(\partial_i Q_s)(U_s,W).
\]
Finally the derivative of the minimum is
$(\partial_i Q_s)(U_s,U_s)-2(\partial_i j_s)\int_V F(U_s)$
because $U_s$ is a critical point. This expression is $C^1$ in $s$, which proves the assertion. On triangles Section~\ref{art:regularity} applies to the minimizer, since $f$ is bounded and $C^2$.
\end{proof}

In particular, on triangles of fixed area and opening the minimum of $G+\alpha B-2\int F$ is least for the isosceles triangle and only for it. Indeed, we take $\Psi=2F$ in the proof of Proposition~\ref{src:skew}. Strict positivity, uniqueness, continuity in the shape and the first variation have just been justified. The gradient inequalities and the base comparison in Section~\ref{part:skew} use \eqref{sk:class}, which holds for $f$ and for the positive multiples of $f$ that arise when the triangle is rescaled. In the continuation in the two base angles the triangle has altitude one, and we keep the correspondingly rescaled $f$ fixed. Thus the derivative with respect to the logarithm of the leg ratio, with the longer leg in the numerator, is again strictly positive for unequal legs.

\subsection{Choosing the common area}
Let $f$ be as in Section~\ref{ps:states}, with primitive $F$, and fix the Robin parameter $\alpha>0$. For a polygon or cell $V$ of area $S$ let $G$ be the gradient integral and $B$ the integral of the square over the boundary, or over the base if $V$ is a cell. Write
\begin{equation}\label{bal:C}
 \mathcal C_V(a)=\sup_{v\ge0}\left\{\av_V 2F(v)-G(v)/a-\alpha B(v)/\sqrt{aS}\right\}.
\end{equation}
If $V_a$ is the dilate of $V$ of area $a$, then $\mathcal C_V(a)=-J_f(V_a)/a$, with the boundary integral restricted to the base for a cell. Let $u$ be the minimizer on that dilate and put
\[
 \mathfrak d_V(a)=G(u)+\alpha B(u)/2
\]
where $G(u)$ and $B(u)$ are computed on the dilate. Then $\partial_{\log a}\mathcal C_V(a)=\mathfrak d_V(a)/a$. To see this, we insert the maximizer for one value of $a$ in \eqref{bal:C} for a nearby value, in both directions. The derivative is continuous, because the maximizer is unique and depends continuously on $a$ in the energy norm, by Section~\ref{ps:states}. On a simple polygon the same facts also follow from the trace inequality, the boundedness of $f$ and the strict concavity of $x\mapsto F(\sqrt{x})$. The minimizer has positive trace almost everywhere on every open edge, by interior positivity, local regularity and the boundary point lemma.

It suffices to prove $\mathcal C_P(A)\le \mathcal C_R(A)$ whenever
\begin{equation}\label{bal:stationary}
 \mathfrak d_P(A)=\mathfrak d_R(A)=Ad,\qquad c=\mathcal C_R(A).
\end{equation}
Here $P$ and $R$ are both dilated to area $A$, and $c,d>0$. Indeed, we first replace $f(r)$ by $e^{-\epsilon r}f(r)$ with $\epsilon>0$. By the computation for products in Section~\ref{joint:proof} the new function satisfies the same conditions, and its primitive is bounded. Then $\mathcal C_V(a)\to0$ as $a\downarrow0$, by the trace inequality on $V$ and the linear growth of $F$. As $a\to\infty$ it tends to $2\sup F$, as one sees by inserting constants in \eqref{bal:C}. If $\mathcal C_P-\mathcal C_R$ were positive somewhere, it would have a positive maximum at some finite $A>0$, and \eqref{bal:stationary} would hold there. As $\epsilon\downarrow0$ the suprema converge monotonically, which gives the inequality for the original $f$ at every scale. If equality holds for the original $f$ at some scale, then \eqref{bal:stationary} holds at that scale as well.

\paragraph{A partition weighted by the energy.}
We record the precise limiting argument needed in Section~\ref{polar:sec}.
\begin{lemma}\label{weighted:part}
Fix $\alpha>0$. Let $P$ have $j$ sides and $u\in H^1(P)$. Write $\mathfrak M=G_P(u)+\alpha B_P(u)/2$ and assume $\mathfrak M>0$. For $b>0$ and $(j-1)b<\pi$, there are convex cells $V_i$ with bases on $\partial P$, with disjoint interiors, covering $P$ up to a set of measure zero, and numbers $B_i^*\ge0$ such that
\begin{align*}
 g(V_i)&\ge b+\frac{2\pi-jb}{\mathfrak M}
                 \left(\int_{V_i}|\nabla u|^2+\tfrac12B_i^*\right),\\
 B_i^*&\ge\alpha\int_{\mathrm{base}_i}u^2,\qquad
 \sum_i B_i^*=\alpha B_P(u).
\end{align*}
The sum includes the pieces of zero area, if any. The two inequalities for the individual cells are asserted only for the pieces of positive area.
\end{lemma}
\begin{proof}
We replace the boundary measure $\alpha u^2\dd s$ by an absolutely continuous measure $\sigma_\epsilon$ on $P$ of the same total mass, by spreading the mass at each boundary point uniformly along an inward normal segment. For almost every point of an open side, the length of this segment is the smaller of $\epsilon$ and half the distance along the normal to the next point of $\partial P$. By Fubini's theorem in normal coordinates on each side, $\sigma_\epsilon$ is absolutely continuous. Put
\[
 \dd\omega_\epsilon=\frac{\mathfrak M}{\mathfrak M+\epsilon |P|}
      \left((|\nabla u|^2+\epsilon)\dd X+\tfrac12\dd\sigma_\epsilon\right).
\]
This measure has total mass $\mathfrak M$ and strictly positive density.
Lemma~\ref{partition} holds with this measure in place of the area. In its proof we replace the integral with respect to area by the integral with respect to $\omega_\epsilon$, and we subtract $\min_i\log h_i(X)$ from the integrand to make it integrable. The new integrand lies between $\min t_i$ and $\max t_i$. After the normalization $\min t_i=0$, the integral is $o(\max t_i)$, by bounded convergence along a subsequence on which the minimizing index is fixed. This is enough for coercivity. The set where two of the weighted distances are equal still has measure zero, and the measure of each part of a cut cell is still continuous in the direction of the cut.
We therefore obtain $g(V_{i,\epsilon})\ge b+(2\pi-jb)\omega_\epsilon(V_{i,\epsilon})/\mathfrak M$.
The number of cells and the numbers of their vertices are bounded. We let $\epsilon\downarrow0$ along a subsequence for which the cells, their bases and the numbers $\sigma_\epsilon(V_{i,\epsilon})$ converge, and we put $B_i^*=\lim\sigma_\epsilon(V_{i,\epsilon})$. A limit of positive area is a convex cell. Its base has positive length, because the cell lies in a triangle on its base with apex angle $g\ge b>0$, and the area of such a triangle is bounded in terms of the base. The opening can only increase in the limit, by the argument on the flanks in Lemma~\ref{art:prescribed}.
The cells converge in measure, so the gradient integrals converge by absolute continuity. For each $\epsilon$ the cells account for the entire measure $\sigma_\epsilon$. Passing to the limit in this finite sum, we find that the $B_i^*$ sum to $\alpha B_P(u)$, even if some cells collapse. The bounds for the openings follow in the limit. For the bound on the base, fix a compact subsegment of the open base of a limiting cell. The approximating cells contain a common collar along this subsegment, as one sees by taking triangles with vertices at a fixed distance from the base. Hence, for small $\epsilon$, they contain the normal segments that carry the mass of the subsegment. Exhausting the open base by such subsegments gives the asserted bound for the boundary density $\alpha u^2$.
\end{proof}

\Needspace{10\baselineskip}
\subsection{Order on two boundary paths}
\begin{lemma}[Order of the boundary values on two paths]\label{lem:planar-order}
Let the boundary of a triangle be divided into two paths with the same initial point and the same final point, and let each path be subdivided into finitely many open segments, all vertices being subdivision points. On each segment we prescribe either the trace of $h$ (a Dirichlet segment) or the datum $\partial_\nu h+\sigma h$, where $\sigma$ is a nonnegative constant on that segment. Write $\Gamma$ for the union of the segments of the second type, including those with $\sigma=0$.
Let $U,V\in H^1$ solve $-\Delta h=V_0h$ with real bounded $V_0$. Suppose they are continuous in the interior and continuously differentiable up to open segments. Assume
\[
 \mathfrak a(z,z)=\int(|\nabla z|^2-V_0 z^2)+\int_\Gamma\sigma z^2>0
\]
for every nonzero $z$ with zero trace on the Dirichlet segments. There may be no Dirichlet segments.

Orient both paths from their common initial point to their common final point. Denote the prescribed datum by $\mathcal B h$. Assume the following conditions on the open segments.
\begin{enumerate}
\item On the first path $\mathcal B U,\mathcal B V\ge0$. For every $\lambda>0$, all points with $\mathcal B(U-\lambda V)<0$ precede all points with $\mathcal B(U-\lambda V)>0$.
\item On the second path $\mathcal B U=\mathcal B V=0$.
\end{enumerate}
On the second path define $\mathcal O h=-\partial_\nu h$ on Dirichlet segments and $\mathcal O h=h$ elsewhere.

Then $\mathcal O U,\mathcal O V\ge0$. For every $\lambda>0$ all negative values of $\mathcal O(U-\lambda V)$ precede all positive values. In particular $\mathcal O U/\mathcal O V$ is nondecreasing on the set where $\mathcal O V>0$.

\end{lemma}
\begin{proof}
Testing the equation with the negative part shows that each solution is nonnegative; the cut-off near the subdivision points is described below. A nonnegative solution with zero Dirichlet data has nonnegative inward derivative. Fix $\lambda$ and write $h=U-\lambda V$. Suppose that on the second path a point with $\mathcal O h>0$ precedes a point with $\mathcal O h<0$. Then short inward normal segments at these two points lie in a component of $\{h>0\}$ and in a component of $\{h<0\}$, respectively. This follows from the inward derivative on a Dirichlet segment and continuity elsewhere.

Let $C$ be the component of $\{h>0\}$ so obtained, and set $h_C=h\mathbf 1_C$. Then $h_C\in H^1$ with gradient $\mathbf 1_C\nabla h$. Indeed on almost every coordinate line we keep the absolutely continuous representative on a union of intervals and set it equal to zero elsewhere, with value zero at each interior endpoint. At any point of an open side where $h>0$ a sufficiently small interior half-disk lies in a single component of $\{h>0\}$.

If $C$ reaches no point of the first path with both positive trace and positive datum, then $h_C$ has zero trace on the Dirichlet segments and the Robin datum of $h$ is nonpositive wherever the trace of $h_C$ is positive. We test with $\chi^2\min(h_C,k)$ for $k>0$, where $\chi$ cuts off near the finitely many subdivision points. Integration by parts gives
\[
 \int_{C\cap\{h<k\}}\chi^2|\nabla h|^2
 +\int_\Gamma\sigma\chi^2 h_C\min(h_C,k)
 \le\int_C V_0 h\chi^2\min(h,k)+2k\|\nabla h\|_2\|\nabla\chi\|_2 .
\]
We take for $\chi$ a logarithmic cut-off between the radii $\epsilon^2$ and $\epsilon$ at each of these points, with $0\le\chi\le1$. We let $\epsilon$ tend to zero, using $\|\nabla\chi\|_2\to0$, and then $k$ to infinity. The term with $V_0$ converges by dominated convergence, and the boundary term because the trace of $h_C$ is square integrable. This gives $\mathfrak a(h_C,h_C)\le0$, a contradiction. The same computation for the negative part of $U$ or of $V$ proves the first assertion.

Consequently $C$ reaches a point of the first path at which the datum is positive. The same argument for $-h$ shows that the component of $\{h<0\}$ reaches a point of the first path at which the datum is negative. We join each of these points to the corresponding short normal segment inside its component. By the first hypothesis this gives two disjoint simple arcs in the closed triangle whose endpoints alternate on its boundary, which is impossible. This proves the lemma.
\end{proof}

\section{The simultaneous comparison for every side count}\label{polar:sec}

We prove Theorem~\ref{bal:main} for all $n\ge3$. Lemma~\ref{weighted:part} bounds each opening from below in terms of the gradient integral on the cell and the share of the boundary integral assigned to it. On each cell we add $\mu$ times the area to the least energy and maximize over dilations. For an isosceles triangle the result is a function $k$ of the opening, and \eqref{polar:strict} expresses $k''$ through the second derivatives of the energy in the altitude and the opening. We prove that $k''>0$ by comparing normal derivatives along the two sides through the apex of a half triangle, using Lemma~\ref{lem:planar-order}. The difficulty is on the Robin base, where the derivative of the solution in the direction of the base does not vanish.

\paragraph{Optimizing the size of a cell for fixed $\mu$.}
In this section $\alpha>0$, and $f$ is a positive bounded $C^2$ function on $[0,\infty)$ with bounded first two derivatives which satisfies $rf'(r)<f(r)$ for $r>0$ and \eqref{src:cond}. We write $F(r)=\int_0^rf$ and fix $0<\mu<2\sup F$. For a cell $V$ with distinguished base define
\begin{equation}\label{polar:price}
 \begin{split}
 E_\mu(V)&=\max_{w\ge0}\left\{\int_V(2F(w)-\mu-|\nabla w|^2)
                                 -\alpha\int_{\rm base} w^2\right\},\\
 K_\mu(V)&=-\min_{\ell>0}E_\mu(\ell V).
 \end{split}
\end{equation}
For a polygon the boundary integral is taken over the whole boundary. The number $K_\mu(V)$ is positive and invariant under dilation. To see this, write $a=\ell^2$. After a change of variables, $E_\mu(\ell V)$ is the maximum over $w\ge0$ on the fixed cell $V$ of
\begin{equation}\label{polar:scale}
     a\int_V(2F(w)-\mu)-G_V(w)-\alpha\sqrt a\,B_V(w).
\end{equation}
For fixed $w$ this expression is convex in $a>0$, and strictly convex if $B_V(w)>0$. Let $a_0<a<a_1$ and take the maximizing $w$ at $a$. Its trace on the base is nonzero. Strict convexity for this fixed $w$, followed by maximization at $a_0$ and $a_1$, proves strict convexity of the maximum. Existence, positivity and uniqueness of the maximizer follow as in Section~\ref{ps:states}. As $a\downarrow0$ the maximum is $-\mu a|V|+o(a)$, by the Poincar\'e inequality with a boundary term and the linear growth of $F$. As $a\to\infty$ it tends to $+\infty$, as one sees by inserting a constant $r$ with $2F(r)>\mu$. Let $u$ be the maximizer at the unique minimum over $a$, regarded as a function on the dilated cell $D=\ell V$. Differentiating \eqref{polar:scale} gives
\begin{equation}\label{polar:normal}
       \int_D(2F(u)-\mu)=\alpha B_D(u)/2,\qquad
             K_\mu(V)=G_D(u)+\alpha B_D(u)/2 .
\end{equation}
The derivative in $a$ is continuous, because the maximizer is unique and depends continuously on $a$ in $H^1$. For a triangle the maximizer is differentiable in the parameters of the triangle, since the linearization is coercive, as in Section~\ref{ps:states}. In particular the second derivative in $a$ is strictly positive wherever it is used below, since it is at least the second derivative of \eqref{polar:scale} with $w$ fixed equal to the maximizer.

\begin{theorem}[Convexity in the opening]\label{polar:angle}
Let $I_h$ be an isosceles triangle of opening $0<h<\pi$ opposite its base. Then $k(h)=K_\mu(I_h)$ has $k''(h)>0$ throughout this interval, $k(0+)=0$ and $k(h)/\tan(h/2)$ is nonincreasing.
\end{theorem}

\paragraph{The half triangle and four derivatives of the solution.}
Put $\beta=h/2$, $t=\tan\beta$, $S=\sin\beta$, $C=\cos\beta$, $L=1/C$. Write $\mathcal E(\ell,\beta)$ for $E_\mu$ on the half triangle $0<X<\ell$, $0<Y<tX$, with the boundary integral taken over the base $X=\ell$. Thus the maximizer satisfies the Robin condition on the base and the Neumann condition on the two sides through the apex, which we call the rays. By uniqueness and reflection, the value for the full triangle is twice this. To differentiate at a given $\beta$, we rescale so that the minimizing altitude is one. This replaces $\alpha$ by $\ell\alpha$ and $F,f,\mu$ by $\ell^2F,\ell^2f,\ell^2\mu$. We keep the notation $\alpha,F,f,\mu$ for the rescaled quantities and hold them fixed when we differentiate. We write $\Lambda$ for the median $Y=0$, $\Sigma$ for the sloping side $Y=tX$ and $\Gamma$ for the Robin base. The integral over $\Gamma$ is the term $B_V$ in \eqref{polar:scale}. Let $u$ be the maximizer at this point. On the two rays let $r$ be the arclength from the apex, and put
\[
 g=-u_r,\quad P_i=-u_{\nu\nu},\qquad
        b_{\Sigma}=rP_{\Sigma}-g,\quad b_{\Lambda}=g-rP_{\Lambda} .
\]
The subscript $i=\Sigma,\Lambda$ indicates the ray. Set
\[
 \xi=-u_X,\qquad \eta=-u_Y,\qquad W=Y\xi-X\eta,\qquad Q=S\xi-C\eta .
\]
These four functions solve $(-\Delta-f'(u))z=0$. They are nonnegative, by \eqref{sk:grad} and by the argument for the rotation derivative that gave \eqref{src:signs}. That argument applies to the present $f$ because the form \eqref{polar:coercive} below is coercive. In particular
\begin{equation}\label{polar:cone}
            0\le\eta\le(Y/X)\xi,\qquad 0\le W\le (X/C)Q .
\end{equation}
On $\Gamma$ put
\[
 A=\alpha^2 u-u_{XX},\qquad J_\Gamma=Y A-\eta .
\]
On the open base, $\phi=-\log u$ satisfies $\phi_X=\alpha$. Since $\phi_X\le\alpha X$ up to that base by \eqref{sk:grad}, the one-sided derivative gives $\phi_{XX}\ge\alpha$. Hence $A=u\phi_{XX}\ge\alpha u>0$. Also $0\le\eta\le\alpha Yu$ by \eqref{sk:grad}, so $0\le J_\Gamma\le YA\le tA$. The boundary data of $\xi$, $\eta$ and $W$ are as follows.
\begin{equation}\label{polar:table}
\begin{array}{c|ccc}
       &\xi&\eta&W\\ \hline
 \partial_\nu\text{ on } \Sigma &-S P_{\Sigma}&C P_{\Sigma}&-b_{\Sigma}\\
 \partial_\nu\text{ on } \Lambda &0&-P_{\Lambda}&-b_{\Lambda}\\
 \partial_\nu+\alpha\text{ on }\Gamma & A&0&J_\Gamma .
\end{array}
\end{equation}
Indeed the mixed derivative $u_{r\nu}$ vanishes on each ray. On $\Sigma$ the outward normal derivative of $W$ is $ru_{\nu\nu}-u_r$, and on $\Lambda$ it is $u_r-ru_{\nu\nu}$. The entries for $\Gamma$ are obtained by differentiating the Robin condition along the base.

All four functions are positive in the interior, by the strong maximum principle. Indeed none of them vanishes identically: $\xi$ has positive trace on the base, $\eta\equiv0$ would contradict the condition on the sloping side, $Q$ is positive on the open median, and $W\equiv0$ would make $u$ radial. A radial $u$ would satisfy $-(\log u)_r=\alpha r$ for $1<r<L$, by the Robin condition on the base, and hence $f(u)/u=2\alpha-\alpha^2r^2$ there, contrary to the assumption $rf'(r)<f(r)$. On each open ray the derivative $-u_r$ is strictly positive, by the boundary point lemma applied to the corresponding fixed component of $-\nabla u$, which has zero normal derivative there. On the open base $\eta>0$, because $\eta$ satisfies the homogeneous Robin condition. The boundary point lemma applied to $\eta$ on $\Lambda$, to $Q$ on $\Sigma$ and to $W$ on both rays gives $P_{\Lambda},P_{\Sigma},b_{\Lambda},b_{\Sigma}>0$ on the open rays. On compact parts of the open sides all differentiations below are classical. By the regularity at the corners in Section~\ref{art:regularity}, the second derivatives are bounded and the first derivatives have limits at the corners, since the two corners that are not right angles are acute and the solution can be reflected at the right corner.

\paragraph{Two monotone ratios on the rays.}
We apply Lemma~\ref{lem:planar-order} with $V_0=f'(u)$ and with $\sigma=\alpha$ on $\Gamma$. The positivity required there follows from
\begin{equation}\label{polar:coercive}
  \mathcal L(z,z):=\int\big(|\nabla z|^2-f'(u)z^2\big)+\alpha\int_{\Gamma} z^2
     =\int u^2|\nabla(z/u)|^2+\int(f(u)/u-f'(u))z^2 .
\end{equation}
This form is coercive, since $u$ has a positive minimum and bounded gradient, and $f(r)/r-f'(r)$ is strictly positive on the compact range of $u$. Prescribing zero trace on some of the segments only makes the class of test functions smaller. Since the form is coercive, the proof of Lemma~\ref{lem:planar-order} also applies when there are no Dirichlet segments.

First, $b_{\Lambda}/P_{\Lambda}$ is nondecreasing along $\Lambda$. To see this we apply the lemma to $W$ and $\eta$, with $\Lambda$ as the second path and with $\Sigma$ from the apex followed by $\Gamma$ down to the median as the first path. On $\Sigma$ we prescribe the traces, which are $0$ and $\eta$, and on $\Gamma$ the Robin data, which are $J_\Gamma$ and $0$. Both functions vanish on $\Lambda$, so the lemma gives the asserted order for $-\partial_\nu W=b_\Lambda$ and $-\partial_\nu\eta=P_\Lambda$.

We next prove that $b_{\Sigma}/P_{\Sigma}$ is nondecreasing along $\Sigma$. Here one cannot simply replace the Robin data of the two functions on $\Gamma$ by their traces. Consider
\[
                      W_\lambda=W-\lambda Q,\qquad \lambda>0 .
\]
If $\lambda\ge1/C$, then \eqref{polar:cone} gives $W_\lambda\le (X/C-\lambda)Q\le0$. Since $W_\lambda=0$ on $\Sigma$, we have $b_\Sigma-\lambda P_\Sigma=-\partial_\nu W_\lambda\le0$ there. Suppose that $0<\lambda<1/C$. On the open median $W_\lambda=-\lambda Q<0$, and in the interior with $X<\lambda C$ we have $W_\lambda\le(X/C-\lambda)Q<0$. On $\Sigma$ it vanishes. We claim that every component of $\{W_\lambda<0\}$ reaches the open median, in the sense that it contains an interior path ending at a point of the median where the trace is strictly negative. A neighborhood of the median in the triangle lies in a single component of $\{W_\lambda<0\}$. This includes a neighborhood of the endpoint of the median on the base, where $W_\lambda$ is negative by continuity. On $\Gamma$, with $\phi=-\log u$,
\begin{equation}\label{polar:ratio}
       W_\lambda/\eta=\frac{\alpha(Y-\lambda S)}{\phi_Y}-(1-\lambda C).
\end{equation}
In particular the trace is strictly negative on the segment $0<Y\le\lambda S$ of $\Gamma$, and this segment is adjacent to the same component.

Suppose that there is another component of $\{W_\lambda<0\}$. Its closure does not meet the apex or the closed median, because near these the set $\{W_\lambda<0\}$ is connected. The function $\eta$ is strictly positive on this closure, including the upper endpoint of the base, where $\eta=\alpha tu$. The negative minimum of $W_\lambda/\eta$ over this closure must be attained on the open base at a point with $Y>\lambda S$. Indeed, the quotient solves $\operatorname{div}(\eta^2\nabla(W_\lambda/\eta))=0$, and it vanishes on $\Sigma$ and at the upper corner. It cannot be a negative constant on the component, since it vanishes on the part of the boundary of the component that lies inside the triangle. At the minimum on the base $\phi_Y=\eta/u>0$. Setting the tangential derivative of the quotient to zero in \eqref{polar:ratio} gives
\[
               (Y-\lambda S)\phi_{YY}=\phi_Y .
\]
But $\eta$ satisfies the homogeneous Robin condition on $\Gamma$, and $A=u \phi_{XX}$ there. Thus
\begin{equation}\label{polar:hopf}
       \partial_\nu(W_\lambda/\eta)=
        \frac{(Y-\lambda S)A-\eta}{\eta}
           =\frac{u(Y-\lambda S)}{\eta}(\phi_{XX}-\phi_{YY})>0
\end{equation}
by Theorem~\ref{tb:main}, applied with $a=-t$, $b=t$ and Robin parameter $\alpha$ to the even reflection of $u$ across the median. The reflected function is a weak solution, because $u$ has zero normal derivative on the median. The function $f$ satisfies \eqref{sk:class}, and the range of $u$ is compact in $(0,\infty)$, by positivity and the regularity on triangles. At a minimum on the boundary the outward normal derivative is nonpositive, which contradicts \eqref{polar:hopf} and proves the claim.

Every component of $\{W_\lambda>0\}$ must reach a point of the open base where the trace is positive. Otherwise the restriction of $W_\lambda$ to this component would have zero trace on all three sides, and testing with it as in the proof of Lemma~\ref{lem:planar-order} would contradict the coercivity of $\mathcal L$. Now suppose that $b_{\Sigma}-\lambda P_{\Sigma}$ is positive at some point of $\Sigma$ and negative at a later point. Then $W_\lambda$ is positive inside the triangle near the first point and negative near the second. Hence the first point is joined to the base inside $\{W_\lambda>0\}$, and the second to the median inside $\{W_\lambda<0\}$. The endpoints of these two disjoint paths alternate on the boundary of the triangle, which is impossible. This proves
\begin{equation}\label{polar:order}
        b_{\Sigma}/P_{\Sigma}\ \text{and}\ b_{\Lambda}/P_{\Lambda}
                  \quad\text{are nondecreasing from the apex.}
\end{equation}

\paragraph{Two auxiliary solutions.}
We write $\mathcal L(\cdot,\cdot)$ also for the bilinear form associated with \eqref{polar:coercive}, and put $q_0=S P_{\Sigma}$ on the sloping side. Define $v$ and $Z$ by
\[
 \mathcal L(v,\varphi)=\int_{\Sigma} b_{\Sigma}\varphi,\qquad
 \mathcal L(Z,\varphi)=\int_{\Sigma} q_0\varphi .
\]
Thus both have zero normal derivative on $\Lambda$ and satisfy the homogeneous Robin condition on $\Gamma$. On compact subsegments of the open edges the data are locally H\"older continuous by the regularity of $u$, so $v,Z$ are $C^1$ up to these subsegments. Coercivity gives nonnegativity. Since $b_\Sigma$ and $q_0$ are positive on the open side $\Sigma$, the strong minimum principle and the boundary point lemma give positivity in the interior and on the open median and base. We apply Lemma~\ref{lem:planar-order} with $\Sigma$ as the first path and $\Lambda$ followed by $\Gamma$ as the second path. By \eqref{polar:order} it shows that $v/Z$ is nondecreasing on the second path. For $U=v,Z$ define
\[
 \mathfrak m_U=\int_{\Lambda} P_{\Lambda} U,\qquad I_U=\int_{\Lambda} b_{\Lambda} U+\int_{\Gamma} (t A-J_\Gamma)U .
\]
Then
\begin{equation}\label{polar:cheb}
                     I_v \mathfrak m_Z\ge I_Z \mathfrak m_v .
\end{equation}
Indeed, for the integrals over the median this is Chebyshev's integral inequality for the nondecreasing functions $b_{\Lambda}/P_{\Lambda}$ and $v/Z$ with weight $ZP_{\Lambda}$. For the integrals over the base we use $tA-J_\Gamma\ge0$ and the fact that $v/Z$ is at least as large at each point of $\Gamma$ as at each point of $\Lambda$. These inequalities can be written without quotients before integrating, so no bounds on the ratios at the endpoints are needed. All the integrals converge, since the normal derivatives are bounded and the traces are square integrable.

By \eqref{polar:table}, the solution of $\mathcal L(Z_\Gamma,\varphi)=\int_\Gamma A\varphi$ for all $\varphi\in H^1$ is $Z_\Gamma=Z+\xi$. Set
\[
 \begin{array}{lll}
  a=\int_{\Sigma} q_0 Z,& e=\int_{\Sigma} b_{\Sigma} Z=\int_{\Sigma} q_0 v,& d=\int_{\Sigma} b_{\Sigma} v,\\
  p_0=\int_{\Sigma} q_0\xi,& \rho_0=\int_{\Sigma} b_{\Sigma}\xi,&
                       K_0=\alpha u_c^2/2 ,
 \end{array}
\]
where $u_c=u(1,t)$. Let $\psi_U$ denote the normal derivative of $U=v,Z$ on $\Sigma$, that is, $\psi_v=b_\Sigma$ and $\psi_Z=q_0$. Green's formula with $\eta$, $W$ and $Z_\Gamma$ gives
\[
  \mathfrak m_U=t^{-1}\int_{\Sigma} q_0 U-t\int_{\Sigma} \xi\psi_U,\qquad
  I_U=t\int_{\Sigma} Z_\Gamma\psi_U-\int_{\Sigma} b_{\Sigma} U .
\]
Here we use that $\eta=t\xi$ and $W=0$ on $\Sigma$. The first equality follows from the $\eta$ column of \eqref{polar:table}, and the second from the $W$ column and $\int_{\Gamma} AU=\int_{\Sigma} Z_\Gamma\psi_U$. Expanding gives
\begin{equation}\label{polar:moments}
 \begin{array}{ll}
 t \mathfrak m_v=e-t^2 \rho_0,& t \mathfrak m_Z=a-t^2 p_0,\\
 I_v=t(e+\rho_0)-d,& I_Z=t(a+p_0)-e .
 \end{array}
\end{equation}
We also have
\begin{equation}\label{polar:edge}
          \int_{\Gamma} J_\Gamma\eta=t \rho_0,\qquad t \rho_0\le L^2 p_0 .
\end{equation}
For the first equality we apply Green's formula to $W$ and $\eta$, using \eqref{polar:table}. For the second we use $b_{\Sigma}\le rP_{\Sigma}$ and $r\le L$, so that $t b_{\Sigma}\le L^2 q_0$.

\begin{auxlemma}[Second derivatives in the altitude and the opening]\label{rev:hess}
For the half triangle above, $\mathcal E$ is $C^2$ in $(\ell,\beta)$. At any $(\ell,\beta)$ with $\ell>0$ and $0<\beta<\pi/2$ let $u_c=u(\ell,\ell t)$ and put
$\mathcal H=2F(u)-\mu+\alpha^2u^2-u_Y^2$ on the base. Then
\begin{equation}\label{polar:first}
\begin{aligned}
 \mathcal E_\ell&=\int_0^{t\ell}\mathcal H\,\dd Y-\alpha t u_c^2,\\
 \mathcal E_\beta&=\int_0^{L\ell}r(2F(u)-\mu-g^2)\dd r-\alpha\ell L^2u_c^2 .
\end{aligned}
\end{equation}
At an altitude where $\mathcal E_\ell=0$, normalized to $\ell=1$, let
$C_0=2F(u_c)-\mu+\alpha^2 L^2u_c^2$. In the notation of \eqref{polar:moments},
\begin{equation}\label{polar:hess}
\begin{aligned}
 \mathcal E_{\ell\ell}/2
   &=\int_{\Gamma} A(Z_\Gamma-\xi)+t C_0/2=a+p_0-t \rho_0+t K_0=:A_0,\\
 \mathcal E_{\ell\beta}/2
   &=\int_{\Gamma} A v+L^2(C_0-\alpha u_c^2)/2=e-t^2 \rho_0=:B_0,\\
 \mathcal E_{\beta\beta}/2
   &=\int_{\Sigma} b_{\Sigma} v+t L^2(C_0-2\alpha u_c^2)/2
                         =d-t L^2 \rho_0-t L^2 K_0=:C_1 .
\end{aligned}
\end{equation}
\end{auxlemma}

\begin{proof}
\emph{Pull-back to a reference triangle.}
Fix the reference pair $s_*=(\ell_*,\beta_*)$ and denote the reference half triangle by $T_*$. For $s=(\ell,\beta)$ map $T_*$ to $T_s$ by
\[
 R_s(X,Y)=\left(\frac{\ell}{\ell_*}X,
             \frac{\ell\tan\beta}{\ell_*\tan\beta_*}Y\right).
\]
Write $\mathcal J(s,w)$ for the expression maximized in \eqref{polar:price} on $T_s$, evaluated at $w\circ R_s^{-1}$. By Lemma~\ref{rev:state} its maximizer $w_s$ is a $C^1$ function of $s$ with values in $H^1(T_*)$, and $\mathcal E$ is $C^2$. The term $-\mu|T_s|$ does not affect the maximizer. The second derivative of $\mathcal J(s_*,\cdot)$ at $w_{s_*}$ is $-2\mathcal L$.

Write $u=w_{s_*}$. The interior angles at the apex and at the upper endpoint of the base are $\beta_*$ and $\pi/2-\beta_*$, both acute. At the foot of the median we reflect evenly across the median, which makes the foot an interior point of a straight Robin side. Thus Section~\ref{art:regularity} gives $u\in C^2(\overline T_*)$. We fix a $C^2$ extension of $u$ to a neighborhood of $\overline T_*$. For example, in affine coordinates in which the triangle is a quadrant near a given vertex, one extends across each axis in turn by $\sum_{j=1}^3 a_j u(-jx,y)$ for $x<0$, where $\sum_j a_j(-j)^k=1$ for $k=0,1,2$, and uses a partition of unity. For the variations we use the extension of $f$ from the proof of Lemma~\ref{rev:state}.

Set $b_s=u\circ R_s$, $z_s=w_s-b_s$, and $J(s,z)=\mathcal J(s,b_s+z)$. Here $b_s$ is a $C^1$ function of $s$ with values in $H^1$, and $z_{s_*}=0$. Let $j(s)=J(s,0)$. This is the value of the functional on $T_s$ at the fixed function $u$. We compute $j$ by integrating over the moving domain $T_s$, which requires only two derivatives of $u$. For $i=\ell,\beta$ put
\[
 2l_i(\varphi)=\left.\partial_i D_zJ(s,0)[\varphi]\right|_{s_*},
 \qquad z_i=\partial_i z_s|_{s_*}.
\]
These derivatives exist and are continuous, by the formula for the forms on the fixed domain $T_*$ and the estimates in Lemma~\ref{rev:state}. Differentiating $D_zJ(s,z_s)=0$ gives $\mathcal L(z_i,\varphi)=l_i(\varphi)$. Moreover, for an increment $\delta$ of the parameters and $z=z_{s_*+\delta}=O(|\delta|)$, Taylor expansion in $z$ gives
\[
 \mathcal E(s_*+\delta)=j(s_*+\delta)
 +2\sum_i\delta_i l_i(z)-\mathcal L(z,z)+o(|\delta|^2).
\]
The remainder is estimated by the continuity of $D_z^2J$ and the differentiability of $D_zJ(s,0)$. Substituting $z=\sum_i\delta_i z_i+o(|\delta|)$ and comparing the quadratic terms yields
\[
 \mathcal E_i=j_i,\qquad
 \mathcal E_{ij}=j_{ij}+2l_i(z_j)
 \quad\text{at }s_* .
\]
In particular we need neither second derivatives of $w_s$ with respect to $s$ nor values of $z_i$ at the corners.

\emph{First derivatives for a fixed function.}
For a $C^2$ function $w$ defined near $\overline T_*$ write $j(s;w)$ for the value of the functional on $T_s$ at $w$, so that $j(s)=j(s;u)$. When $\ell$ increases, the base is translated with unit speed and its length increases at the rate $t$. When $\beta$ increases, the sloping side rotates with normal speed $r$ and the length of the base increases at the rate $\ell L^2$. Differentiating the integrals over the triangle and over the base gives, with $c=(\ell,t\ell)$,
\[
\begin{aligned}
 j_\ell(s;w)
 &=\int_{\Gamma}(2F(w)-\mu-|\nabla w|^2-2\alpha w w_X)-\alpha t w(c)^2\\
 &=\int_{\Gamma}\big(2F(w)-\mu+\alpha^2w^2-w_Y^2-(w_X+\alpha w)^2\big)
     -\alpha t w(c)^2,\\
 j_\beta(s;w)
 &=\int_{\Sigma} r\big(2F(w)-\mu-w_r^2-w_\nu^2\big)-\alpha\ell L^2 w(c)^2 .
\end{aligned}
\]
These formulas hold for $C^2$ functions $w$ and show that $j$ is $C^2$. For $w=u$ the squares $(w_X+\alpha w)^2$ on $\Gamma$ and $w_\nu^2$ on $\Sigma$ vanish together with their first derivatives. This proves \eqref{polar:first}. At the corner $c$ the two boundary conditions give
\[
 u_X(c)=-\alpha u_c,\qquad
 u_Y(c)=-t\alpha u_c,\qquad
 u_r(c)=-\alpha L u_c .
\]

\emph{Mixed derivatives.}
Let $\varphi$ be a smooth function near $\overline T_*$. In $2l_i(\varphi)$ we may replace the fixed function $\varphi$ by $\varphi\circ R_s$, because the additional term is $D_zJ(s_*,0)$ applied to the derivative of $\varphi\circ R_s$, and $D_zJ(s_*,0)=0$. Thus $2l_i(\varphi)$ is the derivative of $j_i(s_*;u+\varepsilon\varphi)$ in $\varepsilon$ at $\varepsilon=0$. From now on $\ell_*=1$. Integration by parts yields
\[
\begin{aligned}
 l_\ell(\varphi)
 &=\int_{\Gamma}\big((f(u)+\alpha^2u)\varphi-u_Y\varphi_Y\big)
                  -\alpha t u_c\varphi(c)\\
 &=\int_{\Gamma} A\varphi-[u_Y\varphi]_0^t-\alpha t u_c\varphi(c)
   =\int_{\Gamma} A\varphi,\\
 l_\beta(\varphi)
 &=\int_{\Sigma} r\big(f(u)\varphi-u_r\varphi_r\big)-\alpha L^2u_c\varphi(c)\\
 &=\int_{\Sigma} \big(r(f(u)+u_{rr})+u_r\big)\varphi
    -[r u_r\varphi]_0^L-\alpha L^2u_c\varphi(c)
   =\int_{\Sigma} b_{\Sigma}\varphi .
\end{aligned}
\]
Here $u_Y(1,0)=0$, $f(u)+u_{YY}=-u_{XX}$ and $f(u)+u_{rr}=-u_{\nu\nu}$ on $\Gamma$ and on $\Sigma$, respectively. The terms at the corner cancel for smooth $\varphi$. The remaining expressions are continuous on $H^1$ by the trace theorem, so the formulas extend to all $\varphi\in H^1$ by density. Since $\mathcal L$ is coercive, comparison with the equations that define $Z_\Gamma$ and $v$ gives $z_\ell=Z_\Gamma$ and $z_\beta=v$.

\emph{Second derivatives for a fixed function.}
In this paragraph the extended function $u$ is fixed and only the triangle varies. Write $U_c=2F(u_c)-\mu$. The corner moves with the velocities $c_\ell=(1,t)$ and $c_\beta=(0,L^2)$, which gives $\partial_\ell u(c)=-\alpha L^2u_c$ and $\partial_\beta u(c)=-\alpha t L^2u_c$. Since $\mathcal H(c)=U_c+\alpha^2(1-t^2)u_c^2$, differentiation of $j_\ell$ gives
\[
\begin{aligned}
 j_{\ell\ell}
 &=2\int_{\Gamma}\big((f(u)+\alpha^2u)u_X-u_Yu_{XY}\big)
       +t\mathcal H(c)+2\alpha^2t L^2u_c^2\\
 &=-2\int_{\Gamma} A\xi-2[u_Yu_X]_0^t+t\mathcal H(c)+2\alpha^2t L^2u_c^2
   =-2\int_{\Gamma} A\xi+tC_0,\\
 j_{\ell\beta}
 &=L^2\mathcal H(c)-\alpha L^2 u_c^2+2\alpha^2 t^2L^2u_c^2
   =L^2(C_0-\alpha u_c^2).
\end{aligned}
\]
For $j_{\beta\beta}$ we keep the function $u$ fixed and vary the point $(r\cos\beta,r\sin\beta)$ on the sloping side. The derivative with respect to $\beta$ is $r u_\nu$, which vanishes identically on $\Sigma$. Its derivative in $r$ vanishes as well. The upper limit of the integral over $r$ moves at the speed $tL$, and $\partial_\beta L^2=2tL^2$. Hence
\[
 j_{\beta\beta}=tL^2(U_c-\alpha^2 L^2u_c^2)
       -2\alpha t L^2u_c^2+2\alpha^2 tL^4u_c^2
       =tL^2(C_0-2\alpha u_c^2).
\]
Adding $2l_i(z_j)$ proves the integral expressions in \eqref{polar:hess}.

\emph{Simplification when $\mathcal E_\ell=0$.}
Because $\mathcal H_Y=2(A-2u_{YY})u_Y$, a final integration by parts gives
\[
 \int_{\Gamma}\mathcal H=t\mathcal H(c)+2\int_{\Gamma} YA\eta
     +2t u_Y(c)^2-2\int_{\Gamma}\eta^2=t C_0+2\int_{\Gamma} J_\Gamma\eta .
\]
Thus \eqref{polar:first}, the equation $\mathcal E_\ell=0$ and \eqref{polar:edge} give $C_0=\alpha u_c^2-2\rho_0$. Finally, the symmetry of $\mathcal L$ gives
$\int_{\Gamma} A Z=\int_{\Sigma} q_0 Z_\Gamma=a+p_0$ and $\int_{\Gamma} A v=\int_{\Sigma} b_{\Sigma} Z_\Gamma=e+\rho_0$.
Substituting these and using $L^2=1+t^2$, we obtain the three expressions on the right of \eqref{polar:hess}.
\end{proof}

\begin{proof}[Conclusion of Theorem~\ref{polar:angle}]
Equations \eqref{polar:moments}--\eqref{polar:hess} give
\begin{align*}
 A_0-t\mathfrak m_Z&=L^2p_0-t\rho_0+tK_0>0,& B_0&=t \mathfrak m_v>0,\\
 t A_0-B_0&=I_Z+t^2 K_0,&
 C_1&=tB_0-I_v-tL^2 K_0 .
\end{align*}
We have $I_v>0$ because $b_{\Lambda}>0$ on the open median and $tA-J_\Gamma=(t-Y)A+\eta\ge0$ on the base. Thus \eqref{polar:cheb} gives
\[
 A_0 I_v-B_0 I_Z
 =(A_0-t\mathfrak m_Z) I_v
   +t(\mathfrak m_Z I_v-\mathfrak m_v I_Z)\ge0 .
\]
Consequently
\begin{align}
 A_0 C_1-B_0^2
   &= B_0 I_Z-A_0 I_v+t K_0(t B_0-L^2 A_0)
                    \le -t K_0 A_0<0 .\label{polar:det}
\end{align}
Here we used $B_0<tA_0$ and $L^2=1+t^2$. By the implicit function theorem, the second derivative of $\min_\ell\mathcal E(\ell,\beta)$ in $\beta$ is $2(C_1-B_0^2/A_0)$. Since $k(h)=-2\min_\ell\mathcal E(\ell,h/2)$, we obtain
\begin{equation}\label{polar:strict}
               k''(h)= B_0^2/A_0-C_1\ge tK_0>0 .
\end{equation}
Here $t$ and $K_0$ are computed in the unit of length fixed above, for which the minimizing altitude is one.

For fixed $\ell$ we divide $\mathcal E$ by $t$ and use the coordinates $(X,Y/t)$. Then $t$ enters only through the factor $t^{-2}$ in front of the negative term containing the derivative in the second variable. Hence $\mathcal E/t$ is nondecreasing in $t$, and $k(h)/t$ is nonincreasing. Finally, inserting a constant $w=r$ with $2F(r)>\mu$ in \eqref{polar:scale} bounds $k(h)$ above by a fixed multiple of $t$. Since $k>0$, this gives $k(0+)=0$ and concludes the proof.
\end{proof}

\paragraph{A supporting line on arbitrary convex cells.}
Let $\gamma=2\pi/n$. The tangent to $k$ at $\gamma$ is
\begin{equation}\label{polar:line}
 U(g)=p(g-b_*),\quad p=k'(\gamma)>0,\quad
 b_*=\gamma-k(\gamma)/p,\qquad 0<b_*\le\gamma-\sin\gamma .
\end{equation}
Indeed strict convexity gives $p>k(\gamma)/\gamma$, and monotonicity of $k/t$ gives $p\le k(\gamma)/\sin\gamma$.

\begin{lemma}\label{polar:cap}
For every convex cell $V$ with $g(V)>b_*$,
\[
                  K_\mu(V)\ge U(g(V)).
\]
Equality requires an isosceles triangle with opening $\gamma$, up to similarity.
\end{lemma}
\begin{proof}
For triangles we use Theorem~\ref{polar:angle} and the comparison of triangles of fixed area and opening at the end of Section~\ref{ps:states}, which requires exactly \eqref{sk:class}. Consider the isosceles triangle of a given opening at the size that minimizes $E_\mu$. A triangle of the same opening and area with unequal legs has a strictly smaller value of $E_\mu$, hence a strictly larger $K_\mu$.

Fix a bound $N\ge3$ on the number of vertices and normalize the base to have length one. We minimize $K_\mu(V)/U(g(V))$ over these cells. The infimum is at most one, and we show that it is attained. Write $S=|V|$. In the minimum over dilations that defines $K_\mu$ we take the dilate of area $a=c_0/S$, with $c_0>0$ small. By the estimate along the fibers in the proof of Lemma~\ref{art:prescribed},
\[
 \av_V w^2\le C(B_V(w)+S G_V(w))
 \le C(\sqrt{c_0}/\alpha+c_0)
       \big(G_V(w)/a+\alpha B_V(w)/\sqrt{aS}\big).
\]
Since $F(w)\le\|f\|_\infty w$, maximizing an expression of the form $C'\sqrt x-x$ gives $\mathcal C_V(a)\le\mu/2$ in \eqref{bal:C} if $c_0$ is sufficiently small, independently of $V$. Thus $K_\mu(V)\ge\mu c_0/(2S)$. Since $g>b_*>0$, the cells lie in triangles on the base with apex angle at least $b_*$, so their diameters are uniformly bounded. Since $U$ is bounded above, both $S$ and $U$ are bounded away from zero along a minimizing sequence. As in Lemma~\ref{art:prescribed}, a subsequence converges, and the opening can only increase in the limit. For each fixed dilation, $E_\mu$ is upper semicontinuous along the sequence, by the uniform extension operators, the compactness of the traces and the lower semicontinuity of the gradient integral used there. Here the maximizers are bounded in $H^1$, by the estimate above applied with the actual area of the dilate and by the linear growth of $F$. Since $K_\mu$ is the supremum of $-E_\mu$ over dilations, it is lower semicontinuous. Hence the minimum is attained.

Let $\tau$ be the minimum of the ratio. For cells on the fixed base consider
\[
 \mathcal D(V,w,\ell)=\ell^2\int_V(2F(w)-\mu)-G_V(w)-\alpha\ell B_V(w)
                                      +\tau U(g(V)).
\]
For every $w$ the infimum over $\ell$ is at most $-K_\mu(V)+\tau U(g(V))\le0$. Consider a minimizing cell, the minimizing $\ell$ and the corresponding maximizer $u$, pulled back to $V$. There the value is zero and the derivative in $\ell$ vanishes, so that $\int_V(2F(u)-\mu)=\alpha B_V(u)/(2\ell)>0$. Thus $\mathcal D$ is a quadratic polynomial in $\ell$ with positive leading coefficient, and this $\ell$ minimizes it also when $u$ is fixed. After minimization over $\ell$ we obtain a functional of the cell and the function which has a local maximum there. Its second derivative is the second derivative of $\mathcal D$ at fixed $\ell$, minus the square of the mixed derivative in $\ell$ and the other variables divided by $\mathcal D_{\ell\ell}>0$.

Suppose that the cell is not a triangle after redundant vertices are removed. We move the vertices off the base as in the proof of Lemma~\ref{art:prescribed}, with $u$ extended as there. We apply the calculation of that proof to the integrand $\ell^2(2F(u)-\mu)-|\nabla u|^2$, in which $u$ and $\ell$ are kept fixed, and to the term $\tau U(g(V))$. The boundary integral does not change, since the base is fixed. The normal derivative of the integrand vanishes on the open free edges. Since $\mathcal D$ is stationary and the gradient of the angle term with respect to a vertex next to the base is normal to the corresponding flank, the integrand has zero moments against both hat functions on every edge with two free endpoints. Hence, at fixed $\ell$, the second derivative with respect to the positions of the free vertices is a sum of quadratic forms of zero trace, one in the velocity of each free vertex. The term $\tau U(g(V))$ does not change this, because $U$ is affine and a direction angle is a harmonic function of the moving endpoint of the flank. The regularity near the moving vertices and the extension of $u$ are justified as in Lemma~\ref{art:prescribed}. Thus there is a subspace of dimension at least two, with one direction for each free vertex, on which this second derivative is nonnegative. We impose the single linear condition that the derivative of $\partial_\ell\mathcal D$ along the motion vanishes. A nonzero motion remains, and the second derivative of the functional obtained after minimization over $\ell$ must vanish along it. Since that functional has a local maximum, its mixed second derivative in this motion and in any variation of the function supported near an open free edge vanishes as well. Indeed, if $a$ denotes this motion and $z$ a test variation, the mixed derivative after minimization is $\mathcal D_{az}-\mathcal D_{a\ell}\mathcal D_{\ell z}/\mathcal D_{\ell\ell}$. The second term vanishes by our choice of $a$. The first must therefore vanish, since the Hessian at a maximum is negative semidefinite and its quadratic form is zero on $a$. Hence on such an edge, with tangential coordinate $s$ and normal velocity $V_\nu$,
\[
            \partial_s(V_\nu u_s)=-\ell^2 f(u)V_\nu .
\]
At least one normal velocity is not identically zero, since the normals of adjacent edges are independent. On a maximal interval on which $V_\nu$ has a strict sign, the product $V_\nu u_s$ vanishes at both endpoints: either $V_\nu=0$ there, or the endpoint is a free vertex, where two Neumann edges meet and $\nabla u=0$. Integrating over this interval contradicts $f(u)>0$. Hence every minimizing cell is a triangle. This proves the lemma for every $N$, together with the statement on equality.
\end{proof}

\begin{proof}[Proof of Theorem~\ref{bal:main} for all $n\ge3$]
We first compare the numbers $\mathcal C_P(A)$ and $\mathcal C_R(A)$ defined in \eqref{bal:C}. By the maximization over the common area in Section~\ref{bal:sec} we may assume \eqref{bal:stationary}, that is, $\mathfrak d_P(A)=\mathfrak d_R(A)=Ad$ and $c=\mathcal C_R(A)$. Choose
\begin{equation}\label{polar:mult}
        \mu=c+d=\av_R 2F(u_R)-\frac{\alpha B_R(u_R)}{2A},
\end{equation}
where $u_R$ is the maximizer on $R$. Thus $0<\mu<2\sup F$. Consider the $n$ triangles that join the center of $R$ to its sides. On each of them $u_R$ is the maximizer for the triangle with the Neumann condition on its legs, by symmetry and reflection. By \eqref{polar:mult} the first identity in \eqref{polar:normal} holds on each of these triangles at its actual size. Since \eqref{polar:scale} is strictly convex in $a$, this size is the minimizing one, and therefore
\[
                  k(\gamma)=Ad/n,\qquad p(2\pi-nb_*)=Ad .
\]

Let $u$ be the maximizer on $P$, and let $P$ have $j\le n$ sides. We apply Lemma~\ref{weighted:part} with $\mathfrak M=Ad$ and $b=b_*$. The condition $(j-1)b_*<\pi$ holds by Section~\ref{art:partition}, also for $n=3$. With $G_i=\int_{V_i}|\nabla u|^2$, each cell of positive area satisfies

\[
   g(V_i)\ge b_*+\frac{2\pi-jb_*}{Ad}(G_i+B_i^*/2)
        \ge b_*+(G_i+B_i^*/2)/p .
\]
Consequently
\begin{equation}\label{polar:assign}
       U(g(V_i))\ge G_i+B_i^*/2,\qquad
       B_i^*\ge\alpha\int_{{\rm base}_i}u^2 .
\end{equation}
Here $G_i>0$ since $-\Delta u=f(u)>0$ on the interior. In particular $g(V_i)>b_*$, as needed in Lemma~\ref{polar:cap}.

For each such cell let $\ell_i$ be the dilation factor, relative to its actual size, that minimizes $E_\mu(\ell V_i)$. Inserting the restriction of $u$ in \eqref{polar:scale} and then using Lemma~\ref{polar:cap} and \eqref{polar:assign}, we obtain
\[
 \ell_i^2\int_{V_i}(2F(u)-\mu)-G_i-\ell_i B_i^*
         \le -K_\mu(V_i)\le -G_i-B_i^*/2 .
\]
In particular
\begin{equation}\label{polar:sum}
 \int_{V_i}(2F(u)-\mu)
     \le \frac{B_i^*}{2}\left(1-\frac{(\ell_i-1)^2}{\ell_i^2}\right)
     \le \frac{B_i^*}{2}.
\end{equation}
The inequality between the first and the last term also holds for every piece of zero area. Summing over the pieces yields $\mathcal C_P(A)\le\mu-\mathfrak d_P(A)/A=c$. By the argument following \eqref{bal:stationary}, this proves $\mathcal C_P\le\mathcal C_R$ at every scale.

Suppose that equality holds. Then $B_i^*=0$ for all pieces of zero area, and for every piece of positive area there is equality in Lemma~\ref{polar:cap} and in the bound for $B_i^*$ in \eqref{polar:assign}. Each of these pieces is therefore an isosceles triangle of opening $\gamma$. Since the trace of $u$ is positive, $B_i^*>0$, and hence $\ell_i=1$ in \eqref{polar:sum}. The minimizing size is unique, so each triangle has area $A/n$, and there are $n$ of them. Their bases have disjoint relative interiors, up to sets of zero length, and carry the whole boundary density $\alpha u^2$, which is positive almost everywhere. Hence they cover $\partial P$ up to a set of zero length. Their total length is the perimeter of $R$. The polygonal isoperimetric inequality, used as in Section~\ref{art:sum}, shows that $P$ is congruent to $R$.

Finally, the reduction (b) in Section~\ref{joint:proof} passes from the inequalities just proved, for smooth $f$ and every $\alpha>0$, to a single comparison function for the whole class $\mathcal F_*$. The smoothing and the separation argument come after the inequality for polygons, so the multiplier $\mu$ and the partition may depend on $f$. The statements on power means, on functions with zero trace and on the factors at equal perimeter follow by the limiting and dilation arguments of Section~\ref{joint:proof}. It remains to prove that the inequality between the minima is strict at equal perimeter when $|P|<|R|$. For this it suffices that $-J_f$ is strictly larger for $R$ than for the regular polygon of area $|P|$. Indeed, under a dilation by $\ell>1$ the positive integral of $2F$ is multiplied by $\ell^2$ and the two energy terms by at most $\ell$. The maximum on the smaller polygon is positive, as a small positive constant shows. Together with the polygonal isoperimetric inequality this proves the remaining statement on equality.
\end{proof}

\subsection{Resolvents and logistic sources}\label{polar:shiftsec}
For $\tau>-\lambda_\alpha(P)$ put
$D^\alpha(P,\tau)=\langle1,(-\Delta_{\alpha,P}+\tau)^{-1}1\rangle$,
where $-\Delta_{\alpha,P}$ is the Robin Laplacian. Write $Q_P=G_P+\alpha B_P$ and put
\[
 H_\theta^{\rm mix}(P)=\inf_{0\ne u\ge0}
 \frac{Q_P(u)}{|P|\left((1-\theta)(\av_Pu)^2+\theta\av_P u^2\right)}
 \qquad (u\in H^1(P),\ 0\le\theta\le1).
\]
\begin{corollary}[Strict inequalities for the resolvent and the logistic source]\label{polar:strictsources}
Let $P,R$ be as in Theorem~\ref{bal:main} and not congruent, and let $0<\alpha<\infty$. Then
\begin{equation}\label{win:affine}
 \begin{aligned}
 D^\alpha(P,-k)&<D^\alpha(R,-k)
                   &&(0\le k<\lambda_\alpha(R)),\\
 J_{r(a-r)_+}(P)&>J_{r(a-r)_+}(R)
                   &&(a>\lambda_\alpha(R)).
 \end{aligned}
\end{equation}
We also have $H_\theta^{\rm mix}(P)>H_\theta^{\rm mix}(R)$ for every $0\le\theta\le1$.
\end{corollary}
\begin{proof}
Here the subscript $r(a-r)_+$ stands for the source $\psi(r)=r(a-r)_+$. The strict inequalities require an argument, since a limit of strict inequalities need not be strict.

It suffices to find a bounded positive $C^2$ function which satisfies the assumptions of Section~\ref{ps:states} and coincides with the given source on an interval containing the ranges of the two minimizers, on $P$ and on $R$. Then the two minimizers solve the equation for the new function, and the old and the new primitives differ by the same constant on both ranges. Indeed, every solution that is bounded away from zero minimizes the new functional, by the ground state representation and the tangent inequality for the concave function $x\mapsto F(\sqrt x)$ formed with the new primitive $F$. At equal perimeter we first dilate $P$ to the area of $R$. Under dilation by $\ell>1$ the gradient, boundary and potential terms acquire factors $1,\ell,\ell^2$, respectively. Testing with a dilated minimizer therefore multiplies a negative minimum by at least $\ell^2$ in absolute value. We may thus compare polygons of equal area, for which the additive constants in the primitives cancel.

For the source $1+kr$ both minimizers are positive and bounded, by elliptic regularity and because $k$ is smaller than the first eigenvalue of each of the two polygons. Take $M$ larger than both maxima and replace $r$ by $\varphi(r)$, where $\varphi(0)=0$ and
\[
 \varphi'(r)=\exp\big(-(\log(r/M))_+^2\big).
\]
Then $\varphi$ is bounded, concave, $C^2$, and $-r\varphi''\le1$. For $r\ge M$, with $y=\log(r/M)$, one has $\varphi(r)/r\ge\max(e^{-y},\varphi'(r))$. Thus $r\varphi''-4\varphi'+8\varphi/r\ge 4e^{-y}-2y e^{-y^2}\ge0$, since $y e^{y-y^2}\le 1$ for $y\ge0$ (the maximum is at one). Below $M$ nothing has changed. The modified source $1+k\varphi$ has all the required properties.

For the logistic source the minimum on $R$ is negative, as one sees by inserting a small multiple of the first eigenfunction. If the minimum on $P$ is zero, the claim follows. Otherwise both minimizers exist, since the primitive is bounded, and they may be truncated at $a$. They solve the equation, since the primitive has an even $C^1$ extension. As in Lemma~\ref{crit:basic}, the maximum principle shows that each minimizer has a positive minimum on the closed polygon. Both maxima are strictly less than $a$. In the interior this follows from the strong maximum principle applied to $w=a-u$, which satisfies $-\Delta w+u w=0$ and $\partial_\nu w+\alpha w=\alpha a$. Up to the boundary we use a positive lower bound for $w$. The function $c_0\exp(\sqrt a\,x_1)$ is a subsolution of this Robin problem on both polygons if $c_0>0$ is sufficiently small, and testing with the positive part of the difference shows that $w$ lies above it.

Take $d_0>0$ smaller than both minima and $d_1<a$ larger than both maxima. Let $D$ be a random variable with smooth density supported in $[d_1,\infty)$, positive on $(d_1,\infty)$, with exponential decay and mean $a$. Such a density is obtained by rescaling a positive variable of density proportional to $e^{-x-1/x}$ and adding $d_1$. We use the source
\[
           r\,\mathbb E[(D-r)_+]+(d_0-r)_+^3 .
\]
It coincides with $r(a-r)$ on $[d_0,d_1]$, and its primitive differs from that of $r(a-r)$ by a constant there. The new source has value $d_0^3>0$ at zero. For $r>0$ its ratio to $r$ has strictly negative derivative. Condition \eqref{src:cond} follows by averaging the inequalities for the truncated logistic sources $r(D-r)_+$, whose second derivatives contain positive point masses, and adding the convex decreasing term $(d_0-r)_+^3$. The source is bounded together with its first two derivatives. This proves \eqref{win:affine}. When $a\le\lambda_\alpha(R)$ all the logistic minima vanish by Theorems~\ref{art:A} and~\ref{art:E}.

For the quotient $H_\theta^{\rm mix}$ let $0<\theta<1$, $z=H_\theta^{\rm mix}(R)$ and $k=z\theta$. Then $k<\lambda_\alpha(R)$, as one sees by inserting a first eigenfunction. The Cauchy--Schwarz inequality for the form $Q_P(w)-k\|w\|_2^2$ gives
\[
   \left(\int_P w\right)^2
      \le D^\alpha(P,-k)\big(Q_P(w)-k\|w\|_2^2\big)
\]
with the best constant, and $z(1-\theta)D^\alpha(R,-k)=|R|$ by the definition of $z$. Since the infimum defining $H_\theta^{\rm mix}(P)$ is attained, the strict inequality in \eqref{win:affine} gives $H_\theta^{\rm mix}(P)>H_\theta^{\rm mix}(R)$ at equal area. At equal perimeter we first enlarge $P$ to the area of $R$ and use that the quotient decreases strictly under enlargement. The cases $\theta=0$ and $\theta=1$ follow from Theorems~\ref{art:A} and~\ref{art:E}. Moreover, Theorem~\ref{bal:main} gives one function $v$ for which the bounds on $\int v$, on $\int v^2$ and on the two energies hold together, since both $r$ and $r^2$ belong to $\mathcal F_*$.
\end{proof}

\subsection{Prescribed $L^2$ norm and two ranges of power means}\label{mass:means}
Corollary~\ref{polar:strictsources} involves weighted combinations of $\int u$ and $\int u^2$. We can also prescribe $\int u^2$ itself, by using a different family of functions in the separation argument.

\begin{theorem}[Equal $L^2$ norms and two ranges of power means]\label{mass:exact}
Let $P,R$ be as in Theorem~\ref{bal:main} and put $\ell=(|R|/|P|)^{1/2}$. For every nonnegative $u\in H^1(P)$ there exists a single nonnegative $v\in H^1(R)$ such that
\begin{align*}
 \int_R v^2&=\int_P u^2,\qquad
 G_R(v)\le\ell^{-2}G_P(u),\qquad B_R(v)\le\ell^{-1}B_P(u),\\
 \ell \langle v\rangle_q&\ge \langle u\rangle_q &&(-\infty\le q<2),\\
 \ell \langle v\rangle_q&\le \langle u\rangle_q &&(2<q\le5).
\end{align*}
Moreover,
\[
 \int_R v^2\log v^2+2\log\ell\int_Pu^2\le\int_Pu^2\log u^2
 \qquad(0\log0=0).
\]
At equal area, if equality holds in the inequality for one exponent $q$ with $0<q<5$, $q\ne2$, then $u$ and $v$ have the same distribution function.
\end{theorem}
\begin{proof}
First let the areas be equal. We use the separation argument of Section~\ref{joint:proof} for the family that consists of $r^2/2$, $-r^2/2$ and all the functions
\[
 F_s(r)=\int_0^r t(s-t^3)_+\dd t,\qquad s>0 .
\]
Each $F_s(\sqrt x)$ is concave in $x$ since its derivative is $(s-x^{3/2})_+/2$. The function $f_s(r)=r(s-r^3)_+$ belongs to the class of sources in Theorem~\ref{bal:main}, since $f_s/r$ is nonincreasing and
$r^2 f_s''-4r f_s'+8f_s=4f_s$ where $f_s>0$. For a finite nonnegative combination $F$ of functions of the family, including $\pm r^2/2$, write
\[
 F'(r)=r h(r^3),\qquad h(x)=b+\sum_i a_i(s_i-x)_+,\quad b\in\mathbb R,\quad a_i\ge0.
\]
Then $h_+$ is convex, nonincreasing and piecewise affine, eventually constant. Summing the nonnegative jumps of its slope gives $h_+(x)=b_++\sum_j d_j(t_j-x)_+$ with $d_j\ge0$. Thus the primitive $\widehat F$ of $r h_+(r^3)$ vanishing at zero is a nonnegative combination of $r^2/2$ and the $F_{t_j}$. Theorem~\ref{bal:main} therefore gives the inequality between the infima of $G_V+\alpha B_V-2\int_V\widehat F$ for $V=R$ and $V=P$, for every finite $\alpha>0$.

\paragraph{Preserving the $L^2$ norm.}
On either polygon this infimum does not change when $\widehat F$ is replaced by $F$. Indeed $\widehat F\ge F$. If $h$ changes sign, then truncating a function at the first maximum point of $F$ decreases neither $\int F$ nor $\int\widehat F$ and increases neither energy, and the two primitives agree up to that point. If $h\le0$, both infima are attained by the zero function, and if $h\ge0$ then $\widehat F=F$.

All functions of the family are continuous, grow at most quadratically and are concave as functions of $r^2$. The separation argument of Section~\ref{joint:proof} therefore gives the two energy bounds, the equality $\int_Rv^2=\int_Pu^2$ and
\begin{equation}\label{mass:kern}
 \Delta(s)=\int_R F_s(v)-\int_P F_s(u)\ge0\qquad(s>0)
\end{equation}
for one function $v$. In particular $v$ has zero trace if $u$ has. The equality of the integrals of the squares comes from using both $r^2/2$ and $-r^2/2$.

\paragraph{Exponents below two.}
If $h$ is nonnegative, nonincreasing and convex on $(0,\infty)$, then
\[
 h(x)=h(\infty)+\int_{(0,\infty)}(s-x)_+\dd h''(s).
\]
Here $h''$ is the second derivative of $h$ in the sense of distributions, a nonnegative measure. The formula follows by integrating the right derivative of $h$, which is nondecreasing and tends to zero at infinity. By Tonelli's theorem and \eqref{mass:kern}, the integral over $R$ of $\int_0^{v} t h(t^3)\dd t$ is at least the integral over $P$ of $\int_0^{u} t h(t^3)\dd t$, whenever both are finite. For $q<2$ take
$h(x)=(x^{2/3}+\varepsilon)^{q/2-1}$. The inner function $x^{2/3}+\varepsilon$ is increasing and concave. The outer function $y^{q/2-1}$ is decreasing and convex, so the composition is decreasing and convex. The corresponding integral $\int_0^r t h(t^3)\dd t$ is
\[
 \frac{(r^2+\varepsilon)^{q/2}-\varepsilon^{q/2}}q
 \quad(q\ne0),\qquad \frac12\log\frac{r^2+\varepsilon}{\varepsilon}\quad(q=0).
\]
The constants cancel because the areas are equal. We let $\varepsilon\downarrow0$, using monotone convergence for the negative powers and for the negative part of the logarithm, and dominated convergence for the other terms. The limit $q\to-\infty$ gives the comparison of the essential infima.

\paragraph{Exponents above two and the case of equality.}
For $2<q<5$ put $\eta=(q-2)/3$. In the identity
\[
 x^\eta=\eta(1-\eta)\int_0^\infty \min(x,s)s^{\eta-2}\dd s
\]
take $x=t^3$, multiply by $t$ and integrate from zero to $r$. The inner integral of $t\min(t^3,s)$ is $sr^2/2-F_s(r)$. Hence
\[
 \frac1q\left(\int_Pu^q-\int_Rv^q\right)
 =\eta(1-\eta)\int_0^\infty\Delta(s)s^{\eta-2}\dd s\ge0 .
\]
The integrals of all positive powers are finite, by the Sobolev embedding in the plane. We let $q\uparrow5$ to obtain the endpoint. The inequality for $\int v^2\log v^2$ follows by differentiating the difference of the integrals in $q$ from the right at $q=2$. For $0<q<2$ the function $h(x)=x^{(q-2)/3}$ similarly expresses the difference of the integrals of the $q$th powers as the integral of $\Delta$ against a strictly positive density. Thus equality for one exponent implies $\Delta\equiv0$, since $\Delta$ is continuous. Since $\partial_s F_s(r)=\tfrac12\min(r^2,s^{2/3})$, dominated convergence gives
\[
 2\Delta'(x^{3/2})=\int_R\min(v^2,x)-\int_P\min(u^2,x)=0\qquad(x>0).
\]
The right difference quotient of $\min(a,x)$ in $x$ lies in $[0,1]$ and tends to $\mathbf1_{\{a>x\}}$. Taking right derivatives gives $|\{v>\sqrt x\}|=|\{u>\sqrt x\}|$ even at levels of positive measure. The equality at level zero follows by monotone convergence.

Finally, in the general case we apply the result for equal areas to $P$ and $\ell^{-1}R$. This gives a function $w$ on $\ell^{-1}R$, and we put $v(x)=\ell^{-1} w(x/\ell)$. All the factors in the statement come from this change of variables.
\end{proof}

In particular, at equal area the integral comparison holds for primitives with $F'(r)=r h(r^3)$ and $h$ convex, nonnegative and nonincreasing, whenever the integrals are finite. Where $h$ is smooth,
\[
 r^2F'''(r)-4rF''(r)+4F'(r)=9r^7 h''(r^3).
\]
For nonnegative nonincreasing $h$, convexity of $h$ implies \eqref{src:cond} wherever the derivatives exist. To prescribe the $L^2$ norm we also used $-r^2/2$. This function corresponds to $h\equiv-1$ and lies outside the nonnegative class. The truncation argument above is what allows us to include it in the separation argument. Section~\ref{mass:sec} applies the bounds for $2<q\le5$ to nonlinear energies at fixed $L^2$ norm.

\section{A critical area without a supporting line}\label{corner:sec}

\subsection{An extension to sources integrable at zero}
\begin{corollary}\label{full:main}
For every $n\ge3$ the function $v$ in Theorem~\ref{bal:main} also satisfies the third bound in \eqref{bal:joint}, with the factor $\ell$ at equal perimeter, for every $F(r)=\int_0^r\psi(x)\dd x$ such that $\psi>0$ is of class $C^2$ on $(0,\infty)$, integrable at zero and satisfies \eqref{src:cond}, and $\psi(r)/r$ is nonincreasing. A finite limit of $\psi$ at zero is not required.
\end{corollary}
\begin{proof}
For $\epsilon>0$ set $\psi_\epsilon(r)=\psi(r+\epsilon)$ and $y=r+\epsilon$. Since $\psi(r)/r$ is nonincreasing, $\psi'(y)\le\psi(y)/y$, hence $r\psi_\epsilon'(r)<\psi_\epsilon(r)$. If $\psi''(y)\le0$, then
\[
 r\psi_\epsilon''(r)-4\psi_\epsilon'(r)+8\psi_\epsilon(r)/r
 \ge y\psi''(y)-4\psi'(y)+8\psi(y)/y\ge0.
\]
If $\psi''(y)>0$, the last two terms on the left alone are positive by the same inequality. Thus $F_\epsilon(r)=F(r+\epsilon)-F(\epsilon)$ belongs to $\mathcal F_*$. Moreover $\psi$ grows at most linearly at infinity, so the nonnegative functions $F_\epsilon$, $0<\epsilon<1$, are bounded by $C(1+r^2)$. We apply Theorem~\ref{bal:main} to $F_\epsilon$ and let $\epsilon\downarrow0$, using dominated convergence on both polygons. The function $v$ does not depend on $\psi$ or $\epsilon$.
\end{proof}

\subsection{A limit in which the critical area has a corner}
The critical area of isosceles triangles, as a function of the opening, need not have a supporting line at the opening of the regular polygon. This can happen even for smooth, bounded, strictly positive sources for which $\psi(v)/v$ is strictly decreasing. To describe the growth of the examples, consider the conditions
\begin{equation}\label{full:class}
 \frac{\psi(w)}{w}\le\frac{\psi(v)}{v},\qquad
 \psi(v)\le K(w/v)^\delta\psi(w)\quad(0<v\le w).
\end{equation}
Here $K\ge1$ and $\delta>1$. Set $F(v)=\int_0^v\psi$ and let $J_\psi$ be the minimum of $\int|\nabla u|^2+\alpha\int_\Gamma u^2-2\int F(u)$ over nonnegative functions. On an isosceles triangle the boundary integral is taken over the base $\Gamma$, and on a polygon over the whole boundary. The critical area at a given opening is the area of the isosceles triangle with this opening for which $J_\psi$ divided by the area is the same as for the reference polygon. Let $t=\tan(h/2)$ and $s=t^2$, let $\ell$ be the altitude and $\alpha$ the Robin parameter, and put $b=\alpha\ell$. On the half triangle $T=\{0<y<x<1\}$ write
\[
 X(u,v)=\int_T u_xv_x,\quad Y(u,v)=s^{-1}\int_T u_yv_y,\quad
 B(u,v)=\int_0^1u(1,y)v(1,y)\dd y.
\]
Set $Q=X+Y+bB$. We write $X(v)=X(v,v)$, and similarly for $Y$, $B$ and $Q$. Without an argument, $X$, $Y$ and $B$ stand for their values at the minimizer $u$. Put $D=X+Y+bB/2$, $r=Y/D$ and
\begin{align*}
 L(v)&=Q(v)-\ell^2\int_T\psi'(u)v^2,\qquad
 J(v)=-2r X(u,v)+2(1-r)Y(u,v)-rbB(u,v),\\
 \mathcal R&=\sup_{0\ne v\in H^1(T)}J(v)^2/L(v).
\end{align*}
We also put
\begin{equation}\label{many:question}
 \mathcal C=\frac{4Y-r^2 bB/2-\mathcal R}{r^2D}.
\end{equation}

\begin{theorem}[A corner in the limiting critical area]\label{corner:main}
Fix $n\ge3$ and $\gamma=2\pi/n$. There are smooth bounded sources and finite positive Robin parameters for which the critical area, as a function of the opening, has no supporting line from below at $\gamma$. The sources can be chosen positive at zero, with bounded derivatives, and such that $\psi(v)/v$ is strictly decreasing and tends to zero at infinity. Their primitives lie in $\mathcal F_*$, and \eqref{full:class} holds with $K=1$, $\delta=3$. Here the reference polygon is a regular $n$-gon of inradius one. Even with this normalization, the number $\mathcal C$ in \eqref{many:question} is not bounded below for openings in any neighborhood of $\gamma$, as $\psi$ and $\alpha$ vary.
\end{theorem}

\paragraph{The examples.}
Let $\Omega$ be a fixed isosceles triangle with Robin base $\Gamma$ or a fixed simple polygon with $\Gamma=\partial\Omega$. We write $\lambda_D$ for the lowest eigenvalue of $-\Delta$ with the Dirichlet condition on $\Gamma$ and the Neumann condition on the rest of the boundary. For fixed $\lambda>0$ and for $a>0$, which will tend to zero, put
\begin{equation}\label{corner:params}\begin{aligned}
 b_a&=e^{1/a},\qquad \tau_a=e^{-2/a},\qquad
 \psi_a(r)=\frac{\lambda r}{1+ar}+\frac{a^2}{(r+\tau_a)^3},\\
 \Phi_a(r)&=2\lambda\int_0^r\frac{s}{1+as}\dd s.
\end{aligned}\end{equation}
For each $a>0$ the function $\psi_a$ has the regularity asserted in the theorem, and $\psi_a(r)/r$ is strictly decreasing, since this holds for both summands. Each summand becomes increasing when multiplied by $r^3$, which proves the second bound in \eqref{full:class}. The first summand satisfies \eqref{src:cond}, since the left side equals $\lambda(4+10ar+8a^2r^2)/(1+ar)^3$, and the second summand is decreasing and convex. Define
\begin{equation}\label{corner:energy}
 m_a(\Omega)=\min_{u\ge0}\left\{\int_\Omega
   \left[|\nabla u|^2+\frac{a^2}{(u+\tau_a)^2}-\Phi_a(u)\right]
           + b_a\int_\Gamma u^2\right\}.
\end{equation}
Thus $m_a=J_{\psi_a}+a^2|\Omega|/\tau_a^2$, where $J_{\psi_a}$ is taken with the Robin parameter $b_a$ on $\Gamma$ and the Neumann condition on the rest of the boundary. We claim
\begin{equation}\label{corner:limit}
 \lim_{a\downarrow0}m_a(\Omega)=
 \begin{cases}
 |\Gamma| & \lambda<\lambda_D,\\
 -\infty & \lambda>\lambda_D .
 \end{cases}
\end{equation}
We do not need the case $\lambda=\lambda_D$.

For the upper bound in the first case let $d$ be the distance to $\overline\Gamma$ and take $u_a=\sqrt{2a(d+b_a^{-1})}$ as a competitor. Then $|\nabla u_a|^2+a^2/(u_a+\tau_a)^2$ is at most $a/(d+b_a^{-1})$, and the boundary term equals $2a|\Gamma|$. The area of the set $\{d<r\}$ is $|\Gamma|r+O_\Omega(r^2)$ as $r\downarrow0$, as one sees by using rectangles on the open edges and a neighborhood of size $O(r)$ of each vertex. Integrating by parts, we find that the integral of $a/(d+b_a^{-1})$ is $a|\Gamma|\log b_a+O_\Omega(a)$. Since $a\log b_a=1$ and $\Phi_a\ge0$, this gives the upper bound.

For the lower bound let $u_a$ now denote a minimizer. As the Robin parameter $b_a$ tends to infinity, the first eigenvalue with the Robin condition on $\Gamma$ and the Neumann condition elsewhere converges to $\lambda_D$. This follows by inserting an eigenfunction for $\lambda_D$ and from the compactness of the normalized eigenfunctions. Together with $\Phi_a(u)\le\lambda u^2$ and $\lambda<\lambda_D$ it gives a bound, uniform in $a$, for $\int_\Omega|\nabla u_a|^2+b_a\int_\Gamma u_a^2$ and for $\int_\Omega a^2/(u_a+\tau_a)^2$. Along a subsequence $u_a$ converges weakly in $H^1$ and strongly in $L^2$ to a function $u$ with zero trace on $\Gamma$. On compact subsegments of the open edges in $\Gamma$ we take disjoint rectangles of width $\rho>0$ inside $\Omega$, with tangential coordinate $y$ and inward normal coordinate $s$. The bounds on the energy show that, outside a set of $y$ whose length tends to zero,
\[
 u_a(y,0)\le e^{-1/(2a)}/a,\qquad
 \max_{0\le s\le\rho}u_a(y,s)\ge a^2 .
\]
Indeed, the exceptional sets have length at most $Ca^2$, by the bound on the boundary term, and at most $C(a^2+\tau_a)^2/(\rho a^2)$, by the bound on $\int a^2/(u_a+\tau_a)^2$. On each of the remaining normal segments the integral of $|\partial_s u_a|^2+a^2/(u_a+\tau_a)^2$ is at least
\[
 2a\int_0^\rho \frac{|\partial_s u_a|}{u_a+\tau_a}\dd s
 \ \ge\ 2a\log\frac{a^2+\tau_a}{e^{-1/(2a)}/a+\tau_a}\ \longrightarrow\ 1 .
\]
Outside the rectangles we use the lower semicontinuity of the gradient integral, and for the term $-\int\Phi_a(u_a)\ge-\lambda\int u_a^2$ the strong convergence in $L^2$. Letting $\rho\downarrow0$ and exhausting the open edges, we find that the lower limit of $m_a(\Omega)$ is at least $|\Gamma|+\int_\Omega(|\nabla u|^2-\lambda u^2)\ge|\Gamma|$.

If $\lambda>\lambda_D$, we add $M\phi$ to the competitor $u_a$ used above, where $\phi$ is a nonnegative eigenfunction for $\lambda_D$ and $M>0$ is fixed. The term $a^2/(u+\tau_a)^2$ decreases and the boundary values do not change. The gradient of $u_a$ tends weakly to zero in $L^2$, since it is bounded in $L^2$ and $u_a$ tends to zero. The integrals of $\Phi_a$ converge to $\lambda M^2\int\phi^2$, by the bound $\Phi_a(r)\le\lambda r^2$ and dominated convergence. Thus the upper limit of $m_a(\Omega)$ is at most $|\Gamma|+(\lambda_D-\lambda) M^2\int\phi^2$. Letting $M\to\infty$ proves \eqref{corner:limit}.

\begin{proof}[Proof of Theorem~\ref{corner:main}]
Write $\mu(h)$ for the first eigenvalue of $-\Delta$ on the isosceles triangle of altitude one and opening $h$, with the Dirichlet condition on the base and the Neumann condition on the legs. It is continuously differentiable and $\mu'(h)<0$. Indeed, in the coordinates of $T$ the quadratic form is $X+Y$ with $Y=t^{-2}\int_T u_y^2$, and the $L^2$ norm does not depend on $t$. Since the first eigenvalue is simple, its derivative in $\log t$ is $-2Y$, computed for a normalized eigenfunction, and $Y>0$ by the boundary condition on the sloping side. Alternatively, the formula for the derivative follows by inserting the eigenfunction for one value of $t$ in the Rayleigh quotient for a nearby value, together with the compactness of the normalized eigenfunctions. On the regular polygon $R$ of inradius one the first Dirichlet eigenvalue is $\mu(\gamma)$, by symmetry and reflection.

First fix $0<\lambda<\mu(\gamma)$. Let $F_a(r)=\int_0^r\psi_a$ and $c_a=-J_{\psi_a}(R)/|R|$, so that the minimum of the energy with $2F_a$ replaced by $2F_a-c_a$ is zero on $R$. An isosceles triangle $\Omega$ of opening $h$ and altitude $l$ has the critical area if and only if $m_a(\Omega)/|\Omega|=m_a(R)/|R|$, because $m_a$ and $J_{\psi_a}$ differ by a constant multiple of the area. By \eqref{corner:limit}, $m_a(R)/|R|$ tends to $2$. Moreover $m_a(\Omega)/|\Omega|$ tends to $2/l$ if $l<\sqrt{\mu(h)/\lambda}$ and to $-\infty$ if $l>\sqrt{\mu(h)/\lambda}$. We apply this at fixed altitudes on both sides of $\min\{1,\sqrt{\mu(h)/\lambda}\}$ and use that the energy per unit area is strictly decreasing in the altitude. It follows that the critical area $A_{a,\lambda}(h)$ satisfies
\[
 \lim_{a\downarrow0} A_{a,\lambda}(h)
       =\tan(h/2)\min\{1,\mu(h)/\lambda\}.
\]
At $h=\gamma$ the critical area is exactly $\tan(\gamma/2)$ for every $a$, by the choice of $c_a$. Letting then $\lambda\uparrow\mu(\gamma)$, we obtain the limit
\begin{equation}\label{corner:envelope}
 A_*(h)=\tan(h/2)\min\{1,\mu(h)/\mu(\gamma)\}.
\end{equation}
Its right derivative at $\gamma$ is smaller than its left derivative by
$-\tan(\gamma/2)\mu'(\gamma)/\mu(\gamma)>0$. Thus for some $\kappa>0$ and all sufficiently small $\xi>0$,
\[
 A_*(\gamma-\xi)+A_*(\gamma+\xi)-2A_*(\gamma)\le-2\kappa\xi .
\]
Fix such a $\xi$. Choose first $\lambda$ sufficiently close to $\mu(\gamma)$ and then $a$ sufficiently small that the same second difference of $A_{a,\lambda}$ is at most $-\kappa\xi$. Then $A_{a,\lambda}$ has no supporting line from below at $\gamma$. In each example the Robin parameter $b_a$ is finite and positive.

It remains to justify the differentiability of the critical area in these examples and to compute its second derivative. A minimizer exists by the direct method, because $\psi_a$ is bounded. If we extend $\psi_a$ to the negative half-line by its value at zero, the minimizer over all of $H^1$ is nonnegative, so the nonnegative minimizer satisfies the Euler equation. Since $\psi_a(r)/r$ is strictly decreasing, two distinct minimizers $w_0,w_1$ would give a smaller value at $((w_0^2+w_1^2)/2)^{1/2}$. The minimizer is positive on the closure of each triangle. Indeed, the solution of the linear problem with right side $C=\sup\psi_a$ and the same boundary conditions is a bounded supersolution. On the range between zero and its maximum $\psi_a$ has a positive minimum, so the minimizer lies above a positive multiple of the solution with right side one, which is positive on the closure as in Section~\ref{part:foundations}. The minimum $J_{\psi_a}(\Omega)/|\Omega|$ decreases strictly with the altitude, because the gradient term and the boundary term are multiplied by $\ell^{-2}$ and $\ell^{-1}$. As $\ell\downarrow0$ it tends to zero, by coercivity and the linear growth of $F_a$. As $\ell\to\infty$ it tends to $-\infty$, as large constants show. It is continuous in $\ell$, by compactness on bounded intervals of altitudes. Thus the critical altitude exists and is unique.

At the critical altitude the minimum of $Q(u)-\ell^2\int_T(2F_a(u)-c_a)$ is zero. Its derivative in $\log\ell$ is $-2D$, since the functional is stationary at $u$. Half the second derivative of the functional with respect to $u$ is the quadratic form $L$, and
\[
 L(v)=\int_T u^2\left(|(v/u)_x|^2+s^{-1}|(v/u)_y|^2\right)
      +\ell^2\int_T\big(\psi_a(u)/u-\psi_a'(u)\big)v^2 .
\]
To see this, we test the equation with $v^2/u$ for bounded $v$ and then remove the boundedness by truncation. The coefficient $\psi_a(u)/u-\psi_a'(u)$ has a positive minimum on the range of $u$. Together with the boundedness of $\psi_a'$ this shows that $L$ is coercive. To differentiate, we extend $\psi_a$ smoothly across zero with bounded derivatives. By the Sobolev embedding of $H^1$ into every $L^p$ with $p<\infty$ in the plane, the Euler equation is a continuously differentiable map from $H^1$ to its dual. We apply the implicit function theorem to the system that consists of the Euler equation and the condition that the minimum is zero, with the unknowns $u$ and $\log\ell$. Its linearization is block triangular, with diagonal blocks given by $L$ and $-2D$, hence invertible. The solution so obtained is the minimizer, because the minimizer is unique and depends continuously on the parameters in $H^1$, by compactness.

Dots denote derivatives in $\log t$. Differentiating the condition that the minimum is zero gives $\dot\ell/\ell=-r$. Differentiating the Euler equation gives $L(\dot u,v)=J(v)$, where $L(\cdot,\cdot)$ is the bilinear form of $L$, and therefore $J(\dot u)=\mathcal R$. We have $0<r<1$. Indeed, if $u$ did not depend on $y$, it would be constant by the Neumann condition on the sloping side, which is impossible. Now $\dot Y=-2Y+2Y(u,\dot u)$ and $\dot D=-2Y-r bB/2+2Q(u,\dot u)-bB(u,\dot u)$. Hence
\[
 \dot r=-2r+2r^2+\frac{r^2 bB}{2D}+\frac{\mathcal R}{D}.
\]
The logarithmic derivative of $A_{a,\lambda}=t\ell^2$ in $\log t$ is $1-2r$. Its absolute value is at most one, so near $\gamma$ the function $A_{a,\lambda}$ is bounded above in terms of its value $\tan(\gamma/2)$ at $\gamma$, uniformly in $a$ and $\lambda$. The second difference above is the integral of $A_{a,\lambda}''$ against the piecewise linear function that equals $\xi$ at $\gamma$ and vanishes at $\gamma\pm\xi$, whose integral is $\xi^2$. Hence $A_{a,\lambda}''\le-\kappa/\xi$ at some angle between $\gamma-\xi$ and $\gamma+\xi$. Since $\dd h/\dd\log t=\sin h$, the formulas for $\dot\ell$ and $\dot r$ give
\[
 \frac{(1+s)\sin^2 h}{2}\frac{A_{a,\lambda}''}{A_{a,\lambda}}
               =s-(3+5s)r+\mathcal C(1+s)r^2 .
\]
Since $0<r<1$ and $h$ stays in a compact subinterval of $(0,\pi)$, the left side is not bounded below along these examples as $\xi\downarrow0$, and therefore neither is $\mathcal C$.
\end{proof}

\paragraph{Comparison on a fixed polygon.}
For the same family $\psi_a$ let $P$ be a polygon as in Theorem~\ref{art:A} of area $|R|$, not congruent to $R$, and take $\lambda<\mu(\gamma)$. Since the first Dirichlet eigenvalue is least for the regular polygon, $\lambda<\lambda_D(P)$. Hence
\[
       J_{\psi_a}(P)-J_{\psi_a}(R)\longrightarrow
                 |\partial P|-|\partial R|>0 .
\]
Thus, for each fixed $P$, the difference $J_{\psi_a}(P)-J_{\psi_a}(R)$ is positive for all sufficiently small $a$, in accordance with Theorem~\ref{bal:main}. The obstruction in Theorem~\ref{corner:main} concerns the supporting line for the critical area at $\gamma$. The proof for polygons instead uses the convexity of $K_\mu(I_h)$ in Theorem~\ref{polar:angle}. In the proof above one may also choose $a$ so small that this strict inequality holds for a given $P$.

\division{V}{Parallel sets, fractional powers and constrained energies}
\section{Inner parallel sets}\label{sec:offset}
Let $P$ be a simple polygon of area $A$ with at most $k$ strictly convex vertices. We put $d_P(x)=\operatorname{dist}(x,\partial P)$, $P_t=\{x\in P:d_P(x)>t\}$, $V_P(t)=|P_t|$ and $\eta_k=k\tan(\pi/k)$. Let $E_{\rm ref}$ consist of the points of $P$ whose unique nearest boundary point is a reflex vertex. With $\rho=r_{\rm in}(P)/\sqrt A$ define
\begin{equation}\label{offset:sigma}
 M_k=\tan^2(\pi/k)\frac{|E_{\rm ref}|}{A},\qquad
 \sigma_k=\frac{1+\eta_k\rho^2+M_k}{2\rho}.
\end{equation}
We use the regular $k$-gon $R_k$ of area $A$ in this section.

\begin{mainthm}[Quantitative inner parallel sets]\label{art:T}
One has $\eta_k\rho^2+M_k\le1$ and
\begin{equation}\label{offset:bound}
 V_P(t)\le(\sqrt A-\sigma_k t)_+^2
 \le(\sqrt A-\sqrt{\eta_k}\,t)_+^2=V_{R_k}(t)
 \qquad(t\ge0).
\end{equation}
More precisely,
\begin{equation}\label{offset:gap}
 \sigma_k\ge\frac{\sqrt{\eta_k}}{\sqrt{1-M_k}},\qquad
 \sigma_k-\sqrt{\eta_k}
 =\frac{(1-\sqrt{\eta_k}\,\rho)^2+M_k}{2\rho}.
\end{equation}
Unless $P$ is congruent to $R_k$, one has $\rho<1/\sqrt{\eta_k}$ and $V_P(t)<V_{R_k}(t)$ for $0<t<\sqrt{A/\eta_k}$. For $0<p\le\infty$,
\[
 \|d_P\|_{L^p(P)}
 \le\frac{\sqrt{\eta_k}}{\sigma_k}\,\|d_{R_k}\|_{L^p(R_k)} .
\]
For $p<1$ the notation $\|\cdot\|_{L^p}$ means $(\int|\cdot|^p)^{1/p}$. The number of reflex vertices is arbitrary.
\end{mainthm}
\begin{proof}
For almost every $t$ the derivative $-V_P'(t)$ is the perimeter of $\{d_P>t\}$. We show that the convex hull of each component of this set has at most $k$ vertices and apply the isoperimetric inequality for polygons.

Fix $0<t<r_{\rm in}(P)$ and a component $C$ of $\{d_P>t\}$. Its boundary consists of finitely many line segments and circular arcs. Indeed, the points of $P$ with $d_P\le t$ are those in the closed $t$-neighborhoods of the sides, and each such neighborhood is bounded by two parallel segments and two semicircles. Near each circular arc $C$ lies outside the circle. Hence no relative interior point of an arc lies on a supporting line of $\overline C$: the only candidate is the tangent, and near that point $C$ has points on both sides of the tangent. Relative interior points of the straight pieces are not extreme points, so the convex hull of $\overline C$ is a polygon.

\paragraph{Counting the vertices of the hull.} We show that this hull has at most $k$ vertices. Each vertex $x$ of the hull belongs to $\partial C$, satisfies $d_P(x)=t$, and has at least two distinct nearest points on $\partial P$. To verify the last assertion, suppose that $x$ has only one nearest point $a$, which may lie on several sides. The distance functions to these sides are then $C^1$ near $x$, with the same gradient $(x-a)/t$ at $x$. In a small box around $x$, each of the sets $\{\operatorname{dist}(\cdot,E)>t\}$ for these sides $E$ is the region above a $C^1$ graph in the direction $x-a$, and all these graphs have the same tangent at $x$. The other sides impose no condition near $x$. Hence near $x$ the set $\{d_P>t\}$ is connected and is the region above a graph that is differentiable at $x$. Thus $\overline C$ has only one supporting line at $x$, whereas the supporting lines at a vertex of the hull fill an angle.

In fact the count applies to any finite collection of points $x\in\partial C$ with two distinct nearest points on $\partial P$, whether or not they are vertices of the hull. For each such $x$ choose two distinct nearest points $a_x,b_x$. The arc $[a_x,x]\cup[x,b_x]$ is a crosscut of the Jordan domain $P$. Apart from $x$, its interior points satisfy $d_P<t$. Each point between $x$ and $a_x$ has $a_x$ as its unique nearest point on $\partial P$, by the case of equality in the triangle inequality, and likewise for $b_x$. Hence the crosscuts of two distinct points of the collection have disjoint interiors. Indeed, if two of the open segments met, they would have the same endpoint on $\partial P$ and lie on the same ray from it, and then their endpoints at distance $t$ would coincide. The crosscuts may have common endpoints on $\partial P$.

Each crosscut divides $P$ into two components, and the connected open set $C$ lies in one of them. Let $G_x$ be the other component, and call the part of $\partial G_x$ on $\partial P$ its outer arc. Different sets $G_x$ are disjoint. To see this, let $x\ne y$. The interior of the crosscut of $y$ lies on the same side of the crosscut of $x$ as $C$, since it does not meet that crosscut and contains $y\in\overline C\cap P$. The same holds with $x$ and $y$ interchanged. By the Jordan curve theorem, $G_x$ and $G_y$ are disjoint: a point of $G_x$ close to $x$ lies on the same side of the crosscut of $y$ as $C$, and so does the whole connected set $G_x$. Consequently the outer arcs have disjoint relative interiors.

Each outer arc contains a convex vertex of $P$ strictly between its endpoints. Indeed, at $a_x$ the outer arc makes an angle of at least $\pi/2$ with the segment towards $x$, because $a_x$ is the nearest point to $x$ on the side that contains this part of the arc. Hence the exterior angle of the polygon $G_x$ at $a_x$ is at most $\pi/2$, and the same holds at $b_x$. At $x$ the exterior angle of $G_x$ is strictly less than $\pi$; it is zero if the two segments are opposite. These three exterior angles add up to less than $2\pi$. The exterior angles of the simple polygon $G_x$ add up to $2\pi$, so the exterior angle is positive at some vertex in the relative interior of the outer arc. Near this vertex $G_x$ and $P$ lie on the same side of the boundary, so it is a convex vertex of $P$. Since the outer arcs have disjoint relative interiors, the collection has at most $k$ points. This applies to the vertices of the hull, and also to all the strictly convex corners of $\partial C$ when $t$ is a regular value in the sense defined below.

\paragraph{Integration in $t$.} The perimeter of such a component, whose boundary is piecewise smooth, is at least the perimeter of its convex hull. For example, the projection of $C$ on each line is an interval, the same as for its hull, and almost every line orthogonal to it through a point of this interval meets $\partial C$ at least twice. The inequality then follows from the Cauchy--Crofton formula. Applying the polygonal isoperimetric inequality to the hull gives
\[
 \operatorname{Per}(C)\ge2\sqrt{\eta_k\,|\operatorname{conv} C|}
 \ge 2\sqrt{\eta_k\,|C|}.
\]
For almost every $t$, two different components have no common boundary of positive length. Indeed, $d_P$ is not differentiable at a point with more than one nearest point on $\partial P$. Since $d_P$ is differentiable almost everywhere, the coarea formula shows that for almost every $t$ the set of such points on the level $\{d_P=t\}$ has length zero. Near a point with a unique nearest point, the argument with graphs given above shows that the level lies on the boundary of only one component. Summing the bounds for the components and using $|\nabla d_P|=1$ almost everywhere, we obtain
\begin{equation}\label{eq:peroffset}
 -V_P'(t)\ge2\sqrt{\eta_k}\sum_C\sqrt{|C|}
 \ge2\sqrt{\eta_k V_P(t)}
\end{equation}
for almost every $0<t<r_{\rm in}(P)$. Integrating the resulting inequality for $\sqrt{V_P}$ proves $V_P(t)\le(\sqrt A-\sqrt{\eta_k}\,t)_+^2$ and the upper bound $\rho\le1/\sqrt{\eta_k}$ for the inradius.

For the strict inequalities, note that $\operatorname{Per}(P)\ge\operatorname{Per}(\operatorname{conv}P)\ge2\sqrt{\eta_k A}$ because every vertex of the hull is a convex vertex of $P$. If equality holds, then $P$ is its hull and has $k$ equal sides and equal angles. Otherwise, since $\{d_P>t\}$ converges to $P$ in measure as $t\downarrow0$ and the perimeter is lower semicontinuous, the left side of \eqref{eq:peroffset} exceeds the right side by a fixed positive amount for almost every sufficiently small $t>0$. After integration, $\sqrt{V_P(t)}$ stays below $\sqrt A-\sqrt{\eta_k}\,t$ by a positive amount for all larger $t$ until $P_t$ is empty. This proves the strict inequality for the inradius. For the areas it proves strictness on $0<t<\sqrt{A/\eta_k}$, since after $P_t$ becomes empty the regular polygon still has a nonempty inner parallel set up to its own inradius. Here we used that $\eta_k$ is strictly decreasing in $k\ge3$, so that the argument also applies when $P$ has fewer than $k$ convex vertices.

\paragraph{The derivative of the length of the level.}
For a reflex vertex $O$ let $\omega_O(t)$ be the angular measure of the directions $e$ for which $O+te\in P$ has $O$ as its unique nearest point on $\partial P$. Put $\omega(t)=\sum_O\omega_O(t)$. If $O$ is the unique nearest point for $O+te$, then it is also the unique nearest point for $O+t'e$ with $0<t'<t$, by the triangle inequality. Hence $\omega$ is nonincreasing, and integration in polar coordinates gives
\begin{equation}\label{offset:polar}
 \int_0^{r_{\rm in}(P)} t\omega(t)\,\dd t=|E_{\rm ref}|.
\end{equation}
The topology of $P_t$ may change with $t$. Outside the exceptional values of $t$ defined below, the boundary of $P_t$ consists of segments parallel to the sides and of circular arcs of radius $t$ about reflex vertices. The segments consist of the points whose nearest point lies in an open side, and the arcs of the points whose nearest point is a reflex vertex; along an arc $P_t$ is locally the outside of the circle. A point of $\partial P_t$ with two distinct nearest points on $\partial P$ is a convex corner of $P_t$, since near it $P_t$ is the intersection of two sets of the kind just described. Where a segment meets the arc about an endpoint of its side, the two have a common tangent.

We call a value $t>0$ regular if for all $t'$ near $t$ the boundary of $P_{t'}$ consists of the same segments and arcs, meeting in the same order, with endpoints that depend smoothly on $t'$. We also exclude radii at which a point of $P$ at distance $t$ from $\partial P$ has nearest points in three distinct directions or in two opposite directions. These radii and all other values of $t$ that are not regular are called exceptional. There are only finitely many exceptional values. Indeed, the segments, the arcs, the inequalities between distances that decide which of their points lie on $\partial P_t$, and the conditions that two pieces meet are all semialgebraic in the position and $t$. The possible endpoints are intersections of lines and circles, or ends of the parallel segments and of the arcs, so they are algebraic functions of $t$, and the selection among them is made by finitely many algebraic inequalities. Since a semialgebraic subset of the line is a finite union of points and intervals, there are finitely many values of $t$ outside which the same pieces meet in the same order and their endpoints depend smoothly on $t$. If two sides lie on the same line and have the same inward normal, the corresponding parallel segments project onto disjoint open segments of that line.

A point $z(t)$ with nearest points in three distinct directions $\nu_i$ cannot persist on an interval of values of $t$, since differentiating the distances would give $\nu_i\cdot z'(t)=1$ for three points $\nu_i$ of the unit circle. The equations for two opposite directions are likewise inconsistent. Here one can choose $z(t)$ differentiably on a subinterval if the exceptional configuration persists. For three directions choose two nonparallel ones and follow the intersection of the corresponding offset curves. For opposite directions the two curves are tangent or are coincident parallel lines. A tangency gives an algebraic point as above, and two parallel lines with opposite normals coincide at only one radius. Two nearest points in the same direction coincide. Hence at regular values the only corners and points of tangency are those described above. At a regular radius the local descriptions give disjoint simple closed boundary curves. No component can have a hole, since the complement of $P_t$ is the closed $t$-neighborhood of the connected complement of $P$. Thus each component has one boundary curve.

Let $t$ be regular. At a corner with exterior angle $\psi\in(0,\pi)$ the two curves that meet there move in the normal direction with unit speed, and each of them is shortened at the rate $\tan(\psi/2)$. Indeed, the corner moves along the bisector with speed $\sec(\psi/2)$, and we project this velocity on the tangent. Apart from the motion of its endpoints, the length of a circular arc increases at a rate equal to its angle. Where a segment and an arc meet tangentially, the contributions of the common endpoint cancel. For a component $C$ let $L_C$ be its perimeter and $\omega_C$ the sum of the angles of its circular arcs. Let $\psi_i\in(0,\pi)$, $i=1,\dots,m$, be the exterior angles at its strictly convex corners. By the argument with crosscuts, $m\le k$. The total turning of the boundary curve is $2\pi$, and the rates just described give the derivative of the length. Thus
\[
 \sum_{i=1}^m\psi_i=2\pi+\omega_C,\qquad
 -L_C'=2\sum_{i=1}^m\tan(\psi_i/2)-\omega_C
 \ge 2k\tan\frac{2\pi+\omega_C}{2k}-\omega_C .
\]
The inequality follows from Jensen's inequality and from the fact that $x\tan(c/x)$ is decreasing for $0<c/x<\pi/2$. The right side is convex in $\omega_C$, so it is at least its tangent at $\omega_C=0$, which is $2\eta_k+\tan^2(\pi/k)\omega_C$. At regular values of $t$ the numbers $\omega_C$ add up to $\omega(t)$.

Write $L=\sum_C L_C$. To compare its one-sided limits, for each open side $E$ with inward normal $n_E$ set
\[
 S_E(t)=\{a\in E:\ a+tn_E\in P,\ a\text{ is the unique nearest point on }\partial P
                 \text{ to }a+tn_E\}.
\]
If $a\in S_E(t)$, the open segment from $a$ to $a+tn_E$ lies in $P$, and the triangle inequality gives $a\in S_E(s)$ for every $0<s<t$. Thus $a_P(t)=\sum_E\mathcal H^1(S_E(t))$ is nonincreasing, as is $\omega(t)$ by its definition. At each regular radius the open segments and arcs of $\partial P_t$ give
\[
 L(t)=a_P(t)+t\omega(t).
\]
Indeed, each point with a unique nearest point lies on the boundary of the strict superlevel set at that distance, by the local graph argument above. Conversely, at a regular radius only finitely many points of the boundary have more than one nearest point. The normal translation preserves length on each side, and the length element on an arc is $t$ times the angle element.

At an exceptional radius $t_0$ we use the formula only on either side. It gives $L(t_0+)\le L(t_0-)$, and also $L(0+)\le\operatorname{Per}(P)$. By coarea $V_P'=-L$ almost everywhere. Since $L$ is smooth between the finitely many exceptional values, its downward jumps contribute nonnegative atoms to $V_P''$. Summing the estimates over the components therefore gives, in distributions on $(0,r_{\rm in}(P))$,
\begin{equation}\label{offset:second}
 V_P''(t)\ge 2\eta_k N(t)+\tan^2(\pi/k)\,\omega(t),
\end{equation}
where $N(t)$ counts the components of $P_t$.

\paragraph{A bound for every $t$.}
By scaling we may assume $A=1$ for the rest of the proof, so that $r_{\rm in}(P)=\rho$ and $P_t$ is empty for $t\ge\rho$. Put $V=V_P$ and $F(t)=\tan^2(\pi/k)\omega(t)$. By \eqref{offset:polar}, $M_k=\int_0^\rho xF(x)\,\dd x$. Integrating \eqref{offset:second} with weight $x$ gives
\[
 \eta_k\rho^2+M_k\le \int_{(0,\rho)} x\,\dd V'(x)
      =1+\rho V'(\rho-)\le1 .
\]
Here $V(0)=1$, $V(\rho)=0$ and $V'$ has bounded one-sided limits. Set $D(t)=(1-\sqrt{\eta_k}\,t)^2-V(t)$. Then $-D''\ge F$ on $(0,\rho)$, and Green's function for this interval gives
\[
 D(t)\ge\frac{t}{\rho}(1-\sqrt{\eta_k}\,\rho)^2+
       \int_0^\rho G_t(x)F(x)\,\dd x,\qquad
 G_t(x)=\frac{\min(t,x)(\rho-\max(t,x))}{\rho}.
\]
Both $G_t(x)/x$ and $F(x)$ are nonincreasing. Hence, by Chebyshev's integral inequality for the measure $x\,\dd x$ on $(0,\rho)$, the integral does not increase if $F$ is replaced by its mean $2M_k/\rho^2$ with respect to this measure. Since $\int_0^\rho G_t(x)\,\dd x=t(\rho-t)/2$, we obtain
\[
 V(t)\le 1-2\sigma_k t+(\eta_k+M_k/\rho^2)t^2
       \le (1-\sigma_k t)^2\qquad(0\le t\le\rho).
\]
The last step uses $4\rho^2(\sigma_k^2-\eta_k-M_k/\rho^2)=(1-\eta_k\rho^2-M_k)^2$. Moreover $\sigma_k\rho\le1$, so the bound $V(t)\le(1-\sigma_k t)_+^2$ also holds for $t\ge\rho$, where $V=0$. For fixed $M_k$ the expression for $\sigma_k$ is decreasing in $\rho$ on $0<\rho\le\sqrt{(1-M_k)/\eta_k}$. Its value at the right endpoint gives the inequality in \eqref{offset:gap}, and the identity there is verified by subtraction.

Returning to a general area $A$, we obtain \eqref{offset:bound}. The middle term there equals $V_{R_k}(\sigma_k t/\sqrt{\eta_k})$. Integrating against $p t^{p-1}\,\dd t$ gives the estimates for finite $p$, and comparing the values of $t$ at which the two sides vanish gives the case $p=\infty$.
\end{proof}

\section{The Cheeger constant}\label{sec:limits}
For a bounded polygon $P$ let $h(P)=\inf_{E\subset P,\ |E|>0}\operatorname{Per}(E)/|E|$ where $\operatorname{Per}(E)$ is the perimeter of $E$ in the plane. Equivalently, $h(P)$ is the infimum of $\|\nabla v\|_1/\|v\|_1$ over nonzero smooth functions with compact support in $P$. One inequality follows from the coarea formula. For the other we extend $\mathbf1_E$ by zero and use a smooth partition of unity subordinate to charts in which $\partial P$ is a Lipschitz graph. We translate each piece supported near the boundary by a distance $\delta$ in the inward direction of its chart and leave the interior pieces fixed. The translated parts of the gradient measure have total variation at most $\operatorname{Per}(E)$ in sum. The terms that contain the gradients of the partition tend to zero in $L^1$ in sum, because before the translation they cancel. Mollifying at a scale smaller than the distance of the translated supports to $\partial P$ gives smooth functions with compact support in $P$ whose integrals tend to $|E|$.

\begin{theorem}[Quantitative Cheeger comparison]\label{pq:cheeger}
If a simple polygon $P$ of area $A$ has at most $N$ convex vertices, then with $\sigma_N$ as in \eqref{offset:sigma},
\[
 h(P)\ge\frac{\sigma_N+\sqrt\pi}{\sqrt A}
 \ge h(R_N)=\frac{\sqrt{\eta_N}+\sqrt\pi}{\sqrt A}.
\]
Equality $h(P)=h(R_N)$ holds only if $P$ is congruent to $R_N$. The number of reflex vertices is arbitrary.
\end{theorem}
\begin{proof}
We first prove an estimate for the inner parallel sets of a simple polygon $E$. Put $E_t=\{x\in E:d_E(x)>t\}$ and let $L(t)$ be the length of $\partial E_t$ at a regular value $t$. Then
\begin{equation}\label{pq:steiner}
 |E_t|\ge |E|-t\,\operatorname{Per}(E)+\pi t^2
 \qquad (0\le t\le r_{\rm in}(E)).
\end{equation}
Indeed, we apply \eqref{offset:second} to $E$, with $k$ equal to the number of convex vertices of $E$. On $(0,r_{\rm in}(E))$ this gives $V_E''\ge2\eta_k\ge2\pi$. Since $L(0+)\le\operatorname{Per}(E)$, integration gives $L(t)\le\operatorname{Per}(E)-2\pi t$ at each regular value. By the coarea formula we obtain \eqref{pq:steiner} for $t<r_{\rm in}(E)$, and for $t=r_{\rm in}(E)$ by continuity.

To compute $h(P)$ it suffices to consider simple polygons $E$ with closure in $P$. Indeed, we apply the coarea formula to a nonnegative smooth function $v$ with compact support in $P$ and choose a regular value whose superlevel set has ratio of perimeter to area at most $\|\nabla v\|_1/\|v\|_1+\varepsilon$. One of its components has no larger ratio, and filling its holes does not increase the ratio. The filled set lies in $P$, because $P$ is simply connected. Its boundary is a smooth Jordan curve, and polygons inscribed in this curve approximate its length and the enclosed area while remaining inside $P$.

For such $E$ let $r=|E|/\operatorname{Per}(E)$. Inequality \eqref{pq:steiner} at $t=r_{\rm in}(E)$, where $E_t$ is empty, implies $r< r_{\rm in}(E)$. At $t=r$ we apply \eqref{pq:steiner} and Theorem~\ref{art:T} to get
\[
 \pi r^2\le |E_r|\le V_P(r)\le (\sqrt A-\sigma_N r)_+^2 .
\]
Thus $1/r\ge(\sigma_N+\sqrt\pi)/\sqrt A$. Taking the infimum over $E$ and using \eqref{offset:gap}, we obtain the two inequalities. Unless $P$ is congruent to $R_N$, Theorem~\ref{art:T} gives $\sigma_N>\sqrt{\eta_N}$. To see that $h(R_N)$ has the stated value, put $r_0=\sqrt A/(\sqrt{\eta_N}+\sqrt\pi)$. The closure $K$ of the inner parallel set of $R_N$ at distance $r_0$ is a regular polygon of area $\pi r_0^2$. The interior of $K+\overline B(0,r_0)$ lies in $R_N$. Up to boundaries the sum consists of $K$, rectangles of width $r_0$ on the sides of $K$ and of circular sectors at its vertices. Hence its area is $|K|+r_0\operatorname{Per}(K)+\pi r_0^2$ and its perimeter is $\operatorname{Per}(K)+2\pi r_0$. The ratio of area to perimeter is $r_0$.
\end{proof}

\section{Fractional powers and the resolvent of the Robin Laplacian}\label{fr:spec}

Let $A_{\alpha,P}$ denote the Robin Laplacian $-\Delta$ on $P$ with parameter $\alpha$, a positive self-adjoint operator. For $\alpha=\infty$ it is the Dirichlet Laplacian. For $s>0$ and $\tau>-\lambda_1^\alpha(P)$ we put
\begin{align*}
 T_s^\alpha(P)&=\langle 1,A_{\alpha,P}^{-s}1\rangle
 =\sum_{j\ge1}(\lambda_j^\alpha(P))^{-s}\left|\int_P e_j\right|^2,\\
 D^\alpha(P,\tau)&=\langle1,(A_{\alpha,P}+\tau)^{-1}1\rangle .
\end{align*}
Here $\lambda_j^\alpha(P)$ are the eigenvalues in increasing order, repeated according to multiplicity, and the $e_j$ form a corresponding orthonormal basis of $L^2(P)$. Thus $T_1^\alpha(P)=D^\alpha(P,0)$ is the torsional rigidity, and we call $T_s^\alpha(P)$ the torsional rigidity of $A_{\alpha,P}^s$. The first eigenvalue of $A_{\alpha,P}^s$ is $(\lambda_1^\alpha(P))^s$, so the regular polygon minimizes it for every $s>0$ by Theorems~\ref{art:A}, \ref{art:D} and~\ref{art:E}. The quantity $T_s^\alpha(P)$ involves precisely the eigenspaces on which the constant function has nonzero projection. For $0<s<1$ it is an integral of $D^\alpha(P,\tau)$ over $\tau>0$ against a positive weight, see \eqref{fr:stieltjes}. We first prove the inequality for $D^\alpha(P,\tau)$, with the case of equality, for all real $\tau>-\lambda_1^\alpha(R)$.

\begin{mainthm}[Torsional rigidity of fractional powers]\label{art:O}
Let $n\ge3$, let $P$ be a simple polygon with at most $n$ sides and let $R$ be the regular $n$-gon of the same area or the same perimeter. There is a $\delta_n>0$ depending only on $n$ such that for all $0<\alpha\le\infty$ and $0<s\le1+\delta_n$,
\begin{equation}\label{fr:main}
 T_s^\alpha(P)\le T_s^\alpha(R)
\end{equation}
with equality precisely for congruent polygons. At fixed area, for all such $s$,
\begin{equation}\label{fr:stable}
 1-\frac{T_s^\alpha(P)}{T_s^\alpha(R)}\ge c_n s\,d(P)^2 .
\end{equation}
At fixed perimeter the left side of \eqref{fr:stable} is at least $c_n s\,\mathfrak h(P,R)^2/|R|$ for the same $s$. For $0<s\le1$ we also have
\begin{equation}\label{fr:per}
 \frac{T_s^\alpha(P)}{T_s^\alpha(R)}
 \le\left(\frac{|P|}{|R|}\right)^{1+s/2}.
\end{equation}
In the Dirichlet case the exponent in \eqref{fr:per} can be increased to $1+s$.
The constants $c_n$ depend only on $n$.
\end{mainthm}

\begin{theorem}[Comparison for the resolvent]\label{fr:pot}
Let $P$ and $R$ be as in Theorem~\ref{art:O}, with equal area or equal perimeter, and let $0<\alpha\le\infty$. Then
\[
 D^\alpha(P,\tau)\le D^\alpha(R,\tau)
       \qquad\bigl(\tau>-\lambda_1^\alpha(R)\bigr).
\]
Equality for one such $\tau$ holds if and only if $P$ and $R$ are congruent.
\end{theorem}

Since $\lambda_1^\alpha(P)\ge\lambda_1^\alpha(R)$, both operators $A_{\alpha,P}+\tau$ and $A_{\alpha,R}+\tau$ are positive. For finite $\alpha$ and $\tau\ge0$ the source $(1-\tau v)_+$ is nonincreasing and Theorem~\ref{src:main} applies, while the case $\tau<0$ is covered by Corollary~\ref{polar:strictsources}. In the Dirichlet case we let the Robin parameter tend to infinity in the supporting lines for the cells, and we prove the statement on equality directly from the partition.

\subsection{The resolvent and integration over the spectral parameter}\label{fr:integration}

\begin{proof}[Proof of Theorem~\ref{fr:pot}]
For finite $\alpha$ the assertion for $-\lambda_1^\alpha(R)<\tau<0$ follows from \eqref{win:affine}. For $\tau\ge0$ and $\alpha<\infty$ set $\psi(v)=(1-\tau v)_+$. This is an admissible source, with $\bar v=1/\tau$ if $\tau>0$. By Lemma~\ref{crit:basic} the minimizer $u$ in \eqref{src:J} satisfies $\tau u<1$ in $P$, so $-\Delta u+\tau u=1$ and $u=(A_{\alpha,P}+\tau)^{-1}1$. Since $2F(u)=2u-\tau u^2$, testing the equation with $u$ gives
\[
 J_\psi(P)=\int_P|\nabla u|^2+\alpha\int_{\partial P}u^2+\tau\int_Pu^2-2\int_Pu=-\int_Pu=-D^\alpha(P,\tau).
\]
Theorem~\ref{src:main} gives the inequality and the equality case under both constraints.

\paragraph{A constrained problem in the Dirichlet case.} For a polygon $V$ let $X_V$ be the space of functions in $H^1(V)$ with zero trace on $\partial V$, and for a convex cell $V$ the space of those with zero trace on the base. Let $A_V$ be the corresponding realization of $-\Delta$, and put $G_V(w)=\int_V|\nabla w|^2$. For $\tau\in\mathbb R$ set $\Phi_\tau(r)=2\int_0^r(1-\tau t)_+\dd t$ and define
\[
 K(V)=\inf\{G_V(w):0\le w\in X_V,\ \av_V\Phi_\tau(w)\ge\mu\},
 \qquad 0<\mu<\sup_{r\ge0}\Phi_\tau(r).
\]
The supremum equals $1/\tau$ for $\tau>0$ and is infinite otherwise. For fixed $\mu$ and $\tau$ the number $K(V)$ is invariant under dilation, since the gradient integral is invariant in two dimensions. We will prove
\begin{equation}\label{fr:dirmin}
 K(P)\ge K(R),\qquad
 K(P)=K(R)\ \Longrightarrow\ P\ \text{is similar to }R .
\end{equation}
The comparison of the resolvents will follow by choosing $\mu$ in terms of the solution on $P$.

\paragraph{The Lagrange multiplier on a fixed polygon or cell.} In this paragraph $|V|=1$. For $a>0$ such that $A_V+a\tau$ is positive, put $v_a=a(A_V+a\tau)^{-1}1$. Then $v_a>0$ in the interior, as one sees by testing with the negative part and then using the maximum principle. For $\tau>0$ we have $v_a<1/\tau$ in the interior, by truncation and the strong maximum principle. Thus $v_a$ is the unique minimizer of
\[
 G_V(w)-a\int_V\Phi_\tau(w),\qquad 0\le w\in X_V .
\]
Indeed, if $\tau>0$, truncating $w$ at $1/\tau$ does not increase this functional, and on functions bounded by $1/\tau$ it is a coercive quadratic functional. If the truncation does not change the value, then $(w-1/\tau)_+$ has zero gradient and zero trace on the Dirichlet part of the boundary, so it vanishes.

With $q_a=1-\tau v_a$ we have $\partial_a v_a=(A_V+a\tau)^{-1}q_a$. Thus the derivative of $\int_V\Phi_\tau(v_a)$ in $a$ is
$2\langle q_a,(A_V+a\tau)^{-1}q_a\rangle>0$. This integral tends to zero as $a\downarrow0$ and to $\sup\Phi_\tau$ at the upper end of the range of $a$. For $\tau>0$ this follows from $v_a\to1/\tau$ in $L^2$ as $a\to\infty$, by the spectral theorem. For $\tau<0$ the first eigenfunction has nonzero integral, so the coefficient of $v_a$ along it tends to infinity as $a|\tau|$ increases to the first eigenvalue of $A_V$. For $\tau=0$ the integral is linear in $a$. Consequently there is a unique $a=a_V$ for which $\av_V\Phi_\tau(v_a)=\mu$. The minimization above shows that the minimizer for $K(V)$ is unique and that
\begin{equation}\label{fr:dirdual}
 K(V)=G_V(v_a)
   =\sup_{l>0}\inf_{0\le w\in X_V}
   \left\{G_V(w)+l\left(\mu-\int_V\Phi_\tau(w)\right)\right\}.
\end{equation}
Indeed, inserting $w=v_a$ shows that every inner infimum is at most $G_V(v_a)$, also when it is $-\infty$, and for $l=a$ the infimum is attained at $v_a$.

\paragraph{The supporting line in the Dirichlet case.} For a cell, $g$ denotes the opening, that is, $\pi$ minus the sum of the two interior angles at the endpoints of the base. Set $\gamma=2\pi/n$, and write $k(h)=K(I_h)$ for the isosceles triangle of opening $h$ opposite the base. We claim
\begin{equation}\label{fr:dirsupport}
 K(V)\ge p(g(V)-b)\quad(g(V)>b),\qquad
 p=k'(\gamma),\quad b=\gamma-k(\gamma)/p,\quad 0<b\le\gamma-\sin\gamma .
\end{equation}
Let $V$ be a cell or polygon of area one. For a polygon we take the entire boundary as the base. For a finite Robin parameter $\beta>0$ we replace the functional inside the infimum in \eqref{fr:dirdual} by
\[
 G_V(w)+\beta\sqrt l\int_{\rm base} w^2+
 l\left(\mu-\int_V 2F_j(w)\right),\qquad 0\le w\in H^1(V),
\]
where $F_j(r)=\int_0^rf_j$ for a bounded positive function $f_j$. Let $K_{\beta,j}(V)$ be the supremum over $l>0$ of the infima. This is the quantity $K_\mu(V)$ of \eqref{polar:price}--\eqref{polar:scale} for the Robin parameter $\beta$ and the source $f_j$, with dilation factor $\sqrt l$. We take, for $r\ge0$,
\[
 f_j(r)=
 \begin{cases}
 (1-\tau r+\sqrt{(1-\tau r)^2+j^{-2}})/2,&\tau>0,\\
 1,&\tau=0,\\
 1+|\tau|j(1-e^{-r/j}),&\tau<0 .
 \end{cases}
\]
These functions satisfy the hypotheses of Section~\ref{ps:states}. For $\tau>0$ this holds because $f_j$ is convex and decreasing. For $\tau<0$ we have $rf'_j<f_j$ by concavity, and the contribution of the nonconstant term of $f_j$ to $rf_j''-4f_j'+8f_j/r$ is nonnegative, since $8(e^x-1)\ge x^2+4x$ for $x=r/j\ge0$. For all sufficiently large $j$ we have $\mu<2\sup F_j$.

For each fixed polygon or cell $V$ we have
\[
                 \lim_{j\to\infty}\lim_{\beta\to\infty}K_{\beta,j}(V)=K(V).
\]
For fixed $j$ the numbers $K_{\beta,j}(V)$ are nondecreasing in $\beta$. They are bounded above by $G_V(w)$ for any $w\in X_V$ with $\int_V 2F_j(w)>\mu$. Such a $w$ exists. Choose $r$ with $2F_j(r)>\mu$ and approximate the constant $r$ in $L^2(V)$ by nonnegative smooth functions with compact support. Since $f_j$ is bounded, the integrals of $F_j$ converge. For the upper bound we take $w=(1+\delta)v_a$ with $\delta>0$. Since $v_a$ is positive and, for $\tau>0$, strictly less than $1/\tau$ in the interior, $\int_V\Phi_\tau((1+\delta)v_a)>\mu$. For large $j$ the same strict inequality holds with $2F_j$ in place of $\Phi_\tau$, by dominated convergence and a common bound $C(1+r^2)$ for these functions. Since the trace of $w$ on the base vanishes, the functional is at most $(1+\delta)^2K(V)$ at $w$ for every $l$ and $\beta$. We then let $\delta\downarrow0$.

For the lower bound we fix $l=a$. For fixed $j$, since $f_j$ is bounded, the Poincar\'e inequality with a boundary term bounds the minimizers in $H^1$ uniformly for $\beta\ge1$, and their traces on the base tend to zero in $L^2$ as $\beta\to\infty$. By compactness in $L^2$, the lower limit of the infima is at least the infimum over $X_V$. For $\tau\le0$ we have $2F_j\le\Phi_\tau$, which gives the lower bound at once. For $\tau>0$ we have
$0\le 2F_j(r)-\Phi_\tau(r)\le r/j$. Since $\Phi_\tau$ is bounded, the Poincar\'e inequality gives coercivity uniformly in $j$, and the infima converge.

By Theorem~\ref{polar:angle} and Lemma~\ref{polar:cap}, the functions $h\mapsto K_{\beta,j}(I_h)$ are convex, their quotients by $\tan(h/2)$ are nonincreasing, and their tangent lines at $\gamma$ are lower bounds for $K_{\beta,j}$ on every cell. Where the tangent line is nonpositive, the last assertion follows from $K_{\beta,j}\ge0$. Moreover, on triangles of fixed opening and area, $K_{\beta,j}$ is a nondecreasing function of the absolute value of the logarithm of the leg ratio. This follows from the last paragraph of Section~\ref{ps:states}, applied for each $l$ before the supremum is taken. These weak inequalities pass to the limit. Strictness in the limit will follow from analyticity. For the supporting line, fix $0<d<\min(\gamma,\pi-\gamma)$. If $g(V)\ge\gamma$, decreasing the slope to the secant slope on $[\gamma-d,\gamma]$ preserves the lower bound at $g(V)$. If $g(V)<\gamma$, increase it to the secant slope on $[\gamma,\gamma+d]$. For either bound we can pass to the limit first in $\beta$ and then in $j$ using only the values at the endpoints of the secant. Once differentiability of $k$ at $\gamma$ is proved below, letting $d\downarrow0$ gives the slope $k'(\gamma)$ in both cases.

\paragraph{Strict inequalities on triangles.} On nondegenerate triangles of area one, $K$ is a real analytic function of the opening and of the logarithm of the leg ratio. Indeed, we pull the problem back to a fixed triangle by a linear map that takes base to base. The coefficients of the transformed form are analytic in the parameters, and the inverse of the coercive operator $A_V+a\tau$ is locally analytic in the parameters and in $a$, by the Neumann series. For the minimizer $v_a$ the constraint is $\int_V(2v_a-\tau v_a^2)=\mu$. Its derivative in $a$ is strictly positive, so $a_V$ is analytic by the implicit function theorem, and so is $K(V)=G_V(v_a)$.

Every admissible $w$ on a cell of area one satisfies $\int w^2\ge c(\mu,\tau)>0$, because $\Phi_\tau(r)\le 2r+|\tau|r^2$. On an isosceles triangle of altitude $H$, the one-dimensional Poincar\'e inequality on the segments orthogonal to the base gives $\int w^2\le H^2 G_V(w)$. Thus $k(h)\to\infty$ as $h\uparrow\pi$. For a fixed opening we use instead the segments parallel to the shorter leg, almost all of which have one endpoint on the base. This gives the same estimate with the length of the shorter leg in place of $H$, and this length tends to zero as the leg ratio tends to infinity. Hence $K\to\infty$ in this limit as well. An analytic convex function that is affine on an interval is affine everywhere, and an analytic monotone function that takes the same value twice is constant. Since both functions are unbounded, $k$ is strictly convex and, for fixed opening and area, $K$ is strictly smallest for equal legs.

Finally $k(0+)=0$. To see this we use triangles of altitude one and a function $w$ of the distance to the base alone, which vanishes on the base and equals a constant $c$ with $\Phi_\tau(c)>\mu$ outside a sufficiently thin layer along the base. The average of $\Phi_\tau(w)$ does not depend on $h$, and the gradient integral is $O(\tan(h/2))$. Since $k$ is strictly convex with $k(0+)=0$, we get $p>k(\gamma)/\gamma$, and since $k(h)/\tan(h/2)$ is nonincreasing, $p\le k(\gamma)/\sin\gamma$. This proves \eqref{fr:dirsupport}, with strict inequality for every triangle other than the isosceles triangle of opening $\gamma$.

\paragraph{Summation over the cells.} By uniqueness, the minimizer on $R$ is invariant under all the symmetries of $R$. Hence on each of the $n$ triangles that join the center to a side, the average of $\Phi_\tau$ of the minimizer is $\mu$ and the gradient integral is exactly $1/n$ of the total. Conversely, the minimizer on the isosceles triangle $I_\gamma$ is symmetric about the median, and its copies on these $n$ triangles form an admissible function on $R$. Hence $K(R)=nk(\gamma)=p(2\pi-nb)$. Suppose that $K(P)\le K(R)$, and let $u$ be the minimizer on $P$. If $P$ has $j\le n$ sides, then $(j-1)b<\pi$. For $n=3$ this follows from $2(\gamma-\sin\gamma)<\pi$, and otherwise from $n(\gamma-\sin\gamma)\le4\pi^3/(3n^2)<\pi$.

We apply Lemma~\ref{weighted:part} to $u$ with any finite $\alpha>0$. Since $u$ has zero trace, all the numbers $B_i^*$ vanish. For each cell $V_i$ of positive area write $g_i=g(V_i)$ and $G_i=\int_{V_i}|\nabla u|^2$. We have $G_i>0$, because after rescaling $-\Delta u$ is a positive multiple of $q_a>0$, so $u$ is not constant on any open set. The partition gives
\[
 g_i\ge b+\frac{2\pi-jb}{K(P)}G_i\ge b+G_i/p,\qquad
                  G_i\le p(g_i-b)\le K(V_i).
\]
The restriction of $u$ to $V_i$ has zero trace on the base. Therefore $\av_{V_i}\Phi_\tau(u)\le\mu$. Otherwise $(1-\varepsilon)u$ with a small $\varepsilon>0$ would be admissible on $V_i$ with gradient integral strictly less than $G_i\le K(V_i)$. The average of $\Phi_\tau(u)$ over $P$ is $\mu$, so equality holds on every cell. Consequently the restriction of $u$ is admissible on each $V_i$, all the inequalities for $G_i$ are equalities, and the restriction of $u$ is the minimizer for $K(V_i)$. Since $G_i>0$ and $b>0$, this is impossible if $K(P)<K(R)$ or $j<n$. Hence $K(P)=K(R)$ and $j=n$.

\paragraph{The cells are triangles.} On every open edge of a cell other than its base, $u$ has zero normal derivative, because its restriction is the minimizer of the mixed problem on the cell. If this edge contained a segment of $\partial P$ of positive length, we could choose a smaller open subsegment away from all vertices. There $u$ vanishes and has strictly negative outward derivative by the boundary point lemma, a contradiction. Hence the edge contains a segment in the interior of $P$ on which the normal derivative of $u$ vanishes.

Let $\rho$ be the reflection in the line of this segment. The difference $u-u\circ\rho$ solves a homogeneous elliptic equation with constant coefficients and has zero Cauchy data on the segment. By the equation all its derivatives vanish there, and since it is real analytic it vanishes on the component $O$ of $P\cap\rho P$ that contains the segment. A boundary point of $O$ inside $P$ must lie on $\partial(\rho P)$, since a small ball in $P\cap\rho P$ that meets $O$ lies in $O$. At such a point $u\circ\rho$ would vanish, and hence $u$ would vanish at an interior point of $P$, because $u$ is continuous up to $\partial P$. To see the continuity, note that the right side of the Poisson equation for $u$ lies in $L^p(P)$ for $p>2$, by the Sobolev embedding in the plane. We subtract its Newtonian potential, which is continuous, and use the exterior cone condition for the remaining harmonic function. Since $u>0$ in $P$, we conclude that $O=P$ by connectedness, and then $P=\rho P$ by reflection.

Thus the line of every edge of a cell other than its base is an axis of symmetry of $P$, and therefore passes through the centroid $z$ of $P$. The lines of the two flanks of a cell meet at $z$ and, since $g_i>0$, they bound with the base a triangle on the side of the cell. The half-plane of the cell at each of its remaining edges contains the endpoints of the base and $z$, hence the whole triangle. Thus each cell is this triangle. By \eqref{fr:dirsupport} and the strict inequalities on triangles, all the cells are isosceles triangles of opening $\gamma$.

The interiors of these triangles are disjoint and they all have their apex at $z$, so their number $m$ is at most $2\pi/\gamma=n$. They are finitely many closed sets whose union has full measure in $P$, so they cover $\overline P$. Their bases therefore cover $\partial P$ up to a set of zero length, since no other edge of a cell contains a segment of $\partial P$. If their areas are $A_i$, then
\[
 \operatorname{Per}(P)\le 2\sqrt{\tan(\gamma/2)}\sum_i\sqrt{A_i}
 \le 2\sqrt{n\tan(\pi/n)|P|}.
\]
By the polygonal isoperimetric inequality $P$ is regular, which proves \eqref{fr:dirmin}.

\paragraph{Return to the resolvent.}
Suppose first that $|P|=|R|$ and $\alpha=\infty$. By Corollary~\ref{art:dirichlet-endpoints} both operators $A_P+\tau$ and $A_R+\tau$ are positive. On $P$ let $u=(A_P+\tau)^{-1}1$. It is the maximizer of
\[
       \int_P (2w-\tau w^2)-G_P(w),\qquad w\in H^1_0(P).
\]
The maximum is $D^\infty(P,\tau)$. Put $\mu=\av_P\Phi_\tau(u)$. By the positivity and truncation arguments above, $0<\mu<\sup\Phi_\tau$. After rescaling $P$ to area one, $u$ corresponds to $v_a$ with $a=|P|$, so $G_P(u)=K(P)$. On $R$ we insert the minimizer $w$ for $K(R)$. It satisfies $\av_R\Phi_\tau(w)=\mu$, and $\Phi_\tau(w)=2w-\tau w^2$ on its range. Hence
\[
 D^\infty(R,\tau)\ge |R|\mu-K(R)\ge |P|\mu-K(P)=D^\infty(P,\tau).
\]
By \eqref{fr:dirmin}, equality implies that $P$ is similar to $R$, hence congruent to it, since the areas are equal.

For equal perimeters set $l=(|R|/|P|)^{1/2}\ge1$. The result for equal areas applies to $lP$ and $R$. On $lP$ we insert the dilate $u(\cdot/l)$. Its Dirichlet integral is that of $u$, and $\int_P(2u-\tau u^2)>0$ is multiplied by $l^2$. Thus $D^\infty(R,\tau)\ge D^\infty(lP,\tau)>D^\infty(P,\tau)$ if $l>1$. If $l=1$, then $P$ is congruent to $R$ by the polygonal isoperimetric inequality.

\paragraph{The effect of a dilation.}
For $\tau\ge0$ and $0<\alpha\le\infty$, the proof of Theorem~\ref{art:O} requires a more precise factor at equal perimeter. Writing the quadratic form on $lP$ in the coordinates of $P$, we obtain
\begin{equation}\label{fr:dilate}
 D^\alpha(R,\tau)\ge D^\alpha(lP,\tau)\ge l^3 D^\alpha(P,l\tau).
\end{equation}
Indeed, $D^\alpha(V,\tau)$ is the supremum of $(\int_Vw)^2$ divided by $\int_V|\nabla w|^2+\alpha\int_{\partial V}w^2+\tau\int_Vw^2$. Under the dilation the square of the integral is multiplied by $l^4$, and the three terms of the denominator by $1$, $l$ and $l^2$, respectively. The new denominator is at most $l$ times the denominator for $P$ with $l\tau$ in place of $\tau$, and also at most $l^2$ times the denominator for $P$ with the same $\tau$, so that $D^\alpha(lP,\tau)\ge l^2 D^\alpha(P,\tau)$. The polygonal isoperimetric inequality gives $l>1$, and hence $D^\alpha(R,\tau)>D^\alpha(P,\tau)$, unless $P$ is congruent to $R$. In the Dirichlet case one has the identity $D^\infty(lP,\tau)=l^4D^\infty(P,l^2\tau)$.
\end{proof}

\begin{proof}[Proof of Theorem~\ref{art:O} for $0<s\le1$]
For $0<s<1$ and $x>0$ we have $x^{-s}=\frac{\sin(\pi s)}{\pi}\int_0^\infty\tau^{-s}(x+\tau)^{-1}\,\dd\tau$, since the substitution $\tau=xz$ reduces the integral to $\int_0^\infty z^{-s}/(1+z)\,\dd z=\pi/\sin(\pi s)$. We apply this with $x=\lambda_j^\alpha(P)$, multiply by $|\int_Pe_j|^2$ and sum over $j$. This gives
\begin{equation}\label{fr:stieltjes}
 T_s^\alpha(P)=\frac{\sin(\pi s)}{\pi}\int_0^\infty
     \tau^{-s}D^\alpha(P,\tau)\,\dd\tau .
\end{equation}
All terms are nonnegative, so the sum and the integral may be interchanged. Theorem~\ref{fr:pot} now proves \eqref{fr:main}. If $P$ is not congruent to $R$, the difference $D^\alpha(R,\tau)-D^\alpha(P,\tau)$ is strictly positive for every $\tau>0$ in \eqref{fr:stieltjes}, also in the Dirichlet case. Inserting \eqref{fr:dilate} in \eqref{fr:stieltjes} gives the factor $l^{2+s}$, or $l^{2+2s}$ in the Dirichlet case, which proves \eqref{fr:per}. For $s=1$ the same assertions follow directly from the case $\tau=0$.

\paragraph{Uniform estimates for small $t$.}
We rescale both polygons so that $|R|=1$, which replaces $\alpha$ by $\alpha\sqrt{|R|}$. Set
\[
 \chi=\alpha/(1+\alpha),\qquad H_P=A_{\alpha,P}/\chi,\qquad
 C_s(P)=\chi^s T_s^\alpha(P),\qquad
 D_t(P)=\chi D^\alpha(P,\chi t),
\]
with $\chi=1$ in the Dirichlet case. Thus $D_t(P)=\langle1,(H_P+t)^{-1}1\rangle$.
Write $\rho=d(P)$ at fixed area and $\rho=\mathfrak h(P,R)$ at fixed perimeter. By Theorems~\ref{art:D} and~\ref{art:E}, the spectrum of $H_P$ is bounded below by $c_n>0$. Indeed, this is true for $R$, by the Poincar\'e inequality with a boundary term and, in the Dirichlet case, by the Poincar\'e inequality for functions with zero trace. Also $c_n\le D_0(R)\le C(n)$. For the lower bound we use a constant test function for small $\alpha$ and a fixed test function with compact support for large $\alpha$. The same theorems for $q=1$ imply
\[
 D_0(R)-D_0(P)\ge c_n\rho^2 .
\]
Here we use that for $q=1$ the quotient is the reciprocal of the torsional rigidity, and that $\rho$ is bounded under both constraints. For $0\le t\le1$ we have $|D_t(P)-D_0(P)|\le C(n)t$ for all the polygons considered, since $|P|\le1$ and the spectrum of $H_P$ is bounded below by $c_n$.

Near $R$ we parametrize the polygons as follows. In the Euclidean space $\mathbb R^{2n}$ of lists of $n$ vertices let $V$ be the orthogonal complement, at the list of vertices of $R$, of the tangent vectors of the two translations, the rotation and the dilation. We add $h\in V$ to the vertices of $R$ and dilate the resulting polygon to the area or the perimeter of $R$, according to the constraint. Since the area and the perimeter have nonzero derivative under dilation, the inverse function theorem shows that $h\mapsto P_h$ is a local analytic parametrization of nearby vertex lists, with the labeling fixed, after translations and rotations have been removed. A symmetry of $R$ acts on the displacements by the corresponding orthogonal map and permutation of the labels. The parametrization commutes with this action. A displacement of the vertices that is invariant under this group is a dilation. Hence $V$ contains no nonzero invariant vector, and every differentiable function of $h$ that is invariant under the group has zero derivative at $h=0$.

All polygons with small $\rho$ are of the form $P_h$, with $|h|\asymp\rho$. At fixed area this follows from \eqref{art:distance} and the construction. At fixed perimeter we place $P$ so that the Hausdorff distance to $R$ is attained, and for each vertex $v$ of $R$ we choose a direction strictly inside the normal cone of $R$ at $v$. For a point of $R$, the support function of $R$ in this direction exceeds the value of the corresponding linear function at the point by at least a positive constant times the distance to $v$. A vertex of $P$ that maximizes this linear function over $\overline P$ is within $\rho$ of $R$, and its value is within $\rho$ of the support function of $R$. Thus $P$ has a vertex within $O_n(\rho)$ of every vertex of $R$. Since $P$ has at most $n$ vertices, it has no others, and for small $\rho$ they are in convex position, so $P$ is convex with the corresponding cyclic order. The reverse estimate follows by linear interpolation along corresponding edges.

We transfer the problem on $P_h$ to $R$ by the piecewise affine map that takes each of the $n$ triangles joining the center of $R$ to a side onto the corresponding triangle of $P_h$, using the average of its vertices as the common apex. For small $h$ this point is interior, and it depends analytically on $h$. Let $a_h$ be the quadratic form of $H_{P_h}$ in these coordinates, $m_h$ the form of the inner product of $L^2(P_h)$, and $\ell_h=m_h(1,\cdot)$. On $H^1(R)$, or on $H^1_0(R)$ in the Dirichlet case, we use the norm whose square is $a_0+tm_0$. For $t\ge0$ the form $a_h+t m_h$ is bounded and coercive with respect to this norm, uniformly in $h$, $t$ and $\alpha$. Its first two derivatives in $h$ are bounded in the same sense, because the coefficients of the affine maps, their Jacobians and the factors by which the edges are stretched have bounded derivatives, and each term of the form is positive. The functional $\ell_h$ and its first two derivatives in $h$ have dual norm at most $C(1+t)^{-1/2}$. Differentiating the equation $(a_h+t m_h)(v_h,\cdot)=\ell_h$, we find that its solution $v_h$ and the first two derivatives of $v_h$ in $h$ have norm at most $C(1+t)^{-1/2}$. The spectral lower bound at $R$ gives $m_0(w,w)\le C(a_0(w,w)+tm_0(w,w))/(1+t)$. Thus $v_h$ and its first two derivatives in $h$ are $O((1+t)^{-1})$ in $L^2(R)$. From $D_t=\ell_h(v_h)$ and $\partial_tD_t=-m_h(v_h,v_h)$ we get
\begin{equation}\label{fr:uniform}
 \|D_t\|_{C^2_h}\le C/(1+t),\qquad
 \|\partial_tD_t\|_{C^2_h}\le C/(1+t)^2 .
\end{equation}
All the bounds are uniform in $\alpha$. The function $D_t-D_0$ of $h$ is invariant under the symmetry group, so its derivative vanishes at $h=0$. By Taylor's formula and the bound for $\partial_tD_t$, its values at $P_h$ and at $R$ differ by at most $Ct\rho^2$. For the polygons that are not of the form $P_h$ with small $h$, $\rho$ is bounded below, and we use $|D_t-D_0|\le C(n)t$. Together these estimates give
\begin{equation}\label{fr:small}
 D_t(R)-D_t(P)\ge c_n\rho^2\qquad (0\le t\le t_n)
\end{equation}
for some $0<t_n\le1$ depending only on $n$.

In the formula \eqref{fr:stieltjes} for $C_s$ we use \eqref{fr:small} on $(0,t_n)$ and the nonnegativity of $D_t(R)-D_t(P)$ on the rest of the half-line. This yields
\[
 C_s(R)-C_s(P)\ge c_n\rho^2
       \frac{\sin(\pi s)}{\pi(1-s)}t_n^{1-s}\ge c_n' s\rho^2 ,
\]
since $\sin(\pi s)/(s(1-s))$ extends to a positive continuous function on $[0,1]$. As $C_s(R)$ is bounded above uniformly for $0<s\le1$, we obtain $1-T_s^\alpha(P)/T_s^\alpha(R)\ge c_n s\rho^2$ under either constraint. At fixed area this is \eqref{fr:stable}.

\end{proof}

For $0<s\le1$ the inequality \eqref{fr:main} thus follows from a formula for $x^{-s}$ as an integral of $(x+\tau)^{-1}$ against a positive weight. We first record two consequences. The extension to $1<s\le1+\delta_n$ is proved in Section~\ref{fr:past} by differentiating a different integral formula.

\begin{corollary}[Complete Bernstein functions]\label{fr:stj}
Let $\varphi$ be a nonconstant complete Bernstein function, for example $x^s$ with $0<s\le1$, $\log(1+x)$, or $(x+m)^s-m^s$ with $0<s<1$ and $m>0$. For $P,R$ as in Theorem~\ref{art:O} and $0<\alpha\le\infty$,
\[
 \langle1,\varphi(A_{\alpha,P})^{-1}1\rangle\le\langle1,\varphi(A_{\alpha,R})^{-1}1\rangle .
\]
Equality holds only for congruent polygons, including at $\alpha=\infty$.
\end{corollary}
\begin{proof}
The function $1/\varphi$ is a Stieltjes function \cite[Theorem~7.3]{SSV}. Thus there are $a,b\ge0$ and a positive measure $\mu$ on $(0,\infty)$ such that
\[
 \frac1{\varphi(x)}=\frac ax+b+\int_{(0,\infty)}\frac{\dd\mu(\tau)}{x+\tau}\qquad(x>0).
\]
We apply this with $x=\lambda_j^\alpha(P)$, multiply by $|\int_Pe_j|^2$ and sum over $j$. All terms are nonnegative, so
\[
 \langle1,\varphi(A_{\alpha,P})^{-1}1\rangle
 =a\,D^\alpha(P,0)+b\,|P|+\int_{(0,\infty)}D^\alpha(P,\tau)\,\dd\mu(\tau).
\]
Under either constraint $|P|\le|R|$, and Theorem~\ref{fr:pot} gives the inequality for the other two terms. Since $\varphi$ is not constant, $a>0$ or $\mu\ne0$. If $P$ and $R$ are not congruent, the inequality in Theorem~\ref{fr:pot} is strict for every $\tau\ge0$. Hence the statement on equality holds for every such $\mu$, in particular for a measure concentrated at one point, and also in the Dirichlet case.
\end{proof}

\begin{corollary}[The logarithmic limit]\label{fr:log}
At fixed area, for $0<\alpha\le\infty$, write
\[
 \mathcal L^\alpha(P)=\frac{1}{|P|}\sum_{j\ge1}
      \log\big(|P|\lambda_j^\alpha(P)\big)\left|\int_P e_j\right|^2 .
\]
Then $\mathcal L^\alpha(P)-\mathcal L^\alpha(R)\ge c_n d(P)^2$. For each fixed $\alpha$ and each fixed polygon not congruent to $R$, the left side of \eqref{fr:stable} is bounded above and below by positive multiples of $s$ as $s\downarrow0$.
\end{corollary}
\begin{proof}
Fix a polygon and rescale it to area one. Put $A=A_{\alpha,P}$ and let $Q$ be its quadratic form. For $t\ge1$,
\[
 \sum_j\frac{\lambda_j^\alpha}{t+\lambda_j^\alpha}
       \left|\int_P e_j\right|^2
 =\min_v\{\|1-v\|_2^2+t^{-1}Q(v)\}\le C_P t^{-1/2}.
\]
The equality follows by minimizing separately in each coefficient of $v$ in the basis $(e_j)$. For the inequality we take $v=\min(1,\sqrt t\,\operatorname{dist}(\cdot,\partial P))$ and use that the set of points within $t^{-1/2}$ of $\partial P$ has area $O_P(t^{-1/2})$. Integrating against $\dd t/t$ from one to infinity, we see that $\sum_j\log(1+\lambda_j^\alpha)|\int_Pe_j|^2$ is finite. Since the eigenvalues are bounded below by a positive constant, the same holds with $\log\lambda_j^\alpha$ in place of $\log(1+\lambda_j^\alpha)$. For $\lambda\ge1$ we have $0\le(1-\lambda^{-s})/s\le\log\lambda$, and only finitely many eigenvalues lie below one. Dominated convergence therefore shows that the right derivative of $T_s^\alpha(P)$ in $s$ at $s=0$ is $-\mathcal L^\alpha(P)$ when the area is one. We subtract the corresponding expansion for $R$, use \eqref{fr:stable} and divide by $s$. The statement for general area follows by scaling.
\end{proof}

\subsection{Stability for exponents slightly above one}\label{fr:past}

We rescale so that $|R|=1$, write $\chi=\alpha/(1+\alpha)$, with $\chi=1$ in the Dirichlet case, and define
\[
 T_s^\alpha(V,z)=\langle1,(A_{\alpha,V}+z)^{-s}1\rangle,\qquad V=P,R .
\]
Before the rescaling, the parameter used in $\chi$ is $\alpha\sqrt{|R|}$, and $z$ is $|R|$ times its original value. Let $\rho=d(P)$ at fixed area and $\rho=\mathfrak h(P,R)$ at fixed perimeter, both after the rescaling.

\begin{theorem}[Powers of $A_{\alpha,V}+z$ for small $z$]\label{fr:shifts}
Under either constraint of Theorem~\ref{art:O} there are constants $\delta_n,\varepsilon_n,c_n>0$ depending only on $n$ such that for every $0<\alpha\le\infty$,
\begin{equation}\label{fr:neargap}
 1-\frac{T_s^\alpha(P,z)}{T_s^\alpha(R,z)}
 \ge c_n s\,\rho^2
 \qquad(0<s\le1+\delta_n,\quad |z|\le\varepsilon_n\chi).
\end{equation}
In particular $T_s^\alpha(P,z)<T_s^\alpha(R,z)$ if $P$ and $R$ are not congruent.
\end{theorem}

\begin{proof}
We use the operator $H_V=A_{\alpha,V}/\chi$ and the function $D_t(V)$ of Section~\ref{fr:integration}. Put $F_t(V)=-\partial_tD_t(V)=\langle1,(H_V+t)^{-2}1\rangle$. The spectra of $H_V$ are bounded below by $\sigma_n>0$, and $D_0(R)-D_0(P)\ge c\rho^2$. We claim
\begin{equation}\label{fr:second}
 |F_t(R)-F_t(P)|\le C\rho^2(1+t_+)^{-2}\qquad(t\ge-\sigma_n/2).
\end{equation}
For polygons of the form $P_h$ with small $h$, the proof of \eqref{fr:uniform} extends to this range of $t$. Indeed, with respect to the norm whose square is $a_0+t_+m_0$ the form $a_h+tm_h$ remains uniformly coercive, because for $-\sigma_n/2\le t<0$ the term $tm_h$ is at most half of $a_h$ in absolute value. The solution $v_h$ and its derivatives in $h$ up to order two have norm $O((1+t_+)^{-1/2})$, and their $L^2$ norms are $O((1+t_+)^{-1})$. Now $F_t(P_h)=m_h(v_h,v_h)$ is invariant under the symmetry group, so its derivative at $h=0$ vanishes, and Taylor's formula gives \eqref{fr:second}. For the remaining polygons $\rho$ is bounded below and $|V|\le1$, so \eqref{fr:second} follows from the lower bound $\sigma_n$ for the spectrum.

Integrating \eqref{fr:second} from $0$ to $t$ shows that $D_t(R)-D_t(P)\ge c'\rho^2$ for $|t|\le2\varepsilon_n$, if $0<\varepsilon_n\le\sigma_n/4$ is sufficiently small. This gives \eqref{fr:neargap} for $s=1$, since $D_t(R)$ is bounded above. Put $y=z/\chi$. For $0<s<1$ we integrate $D_{y+u}(R)-D_{y+u}(P)$ against $(\sin\pi s/\pi)u^{-s}\dd u$ over $u>0$. The integrand is nonnegative by Theorem~\ref{fr:pot}, and the interval $(0,\varepsilon_n)$ alone gives
\[
 \chi^s\big(T_s^\alpha(R,z)-T_s^\alpha(P,z)\big)
 \ge c'\rho^2\frac{\sin(\pi s)}{\pi(1-s)}\varepsilon_n^{1-s}
 \ge c''s\rho^2 .
\]

For $1\le s\le3/2$ and $x>0$ the beta integral gives $x^{-s}=\frac1{\Gamma(s)\Gamma(2-s)}\int_0^\infty u^{1-s}(x+u)^{-2}\dd u$. Applying this to each eigenvalue, we obtain
\[
 \chi^s T_s^\alpha(V,z)
 =\frac1{\Gamma(s)\Gamma(2-s)}
   \int_0^\infty u^{1-s} F_{y+u}(V)\dd u .
\]
By \eqref{fr:second}, the derivative in $s$ of $\chi^s\big(T_s^\alpha(R,z)-T_s^\alpha(P,z)\big)$ is at most $C'\rho^2$ in absolute value. Indeed, for the difference of the two integrals, the derivative in $s$ of the full integrand, including the gamma factors, is bounded by a constant times $\rho^2(1+|\log u|)(1+u^{-1/2})(1+u)^{-2}$, which is integrable. Hence the lower bound at $s=1$ remains valid, with a smaller constant, for $1\le s\le1+\delta_n$, if $\delta_n>0$ is sufficiently small, depending only on $n$. Since the spectrum of $H_R$ is bounded below, $\chi^sT_s^\alpha(R,z)$ is bounded above uniformly for these $s$ and $z$, which proves \eqref{fr:neargap}.
\end{proof}

Taking $z=0$ completes the proof of Theorem~\ref{art:O}. The left side of \eqref{fr:neargap} is invariant under rescaling, and at fixed perimeter $\rho^2$ equals $\mathfrak h(P,R)^2/|R|$ before the rescaling.

\subsection{\texorpdfstring{Fractional powers of $A_{\alpha,P}+\tau$}{Fractional powers of the Robin Laplacian plus a constant}}\label{fr:allsec}

For $0<s\le1$ the inequality holds for all $\tau>-\lambda_1^\alpha(R)$. Without any normalization of the area, write $T_s^\alpha(V,\tau)=\langle1,(A_{\alpha,V}+\tau)^{-s}1\rangle$.

\begin{corollary}[Fractional powers of $A_{\alpha,P}+\tau$]\label{fr:all}
Let $n\ge3$ and let $P$ be a simple polygon with at most $n$ sides. Let $R$ be the regular $n$-gon of the same area or the same perimeter. For all $0<\alpha\le\infty$,
\begin{equation}\label{fr:allbound}
 T_s^\alpha(P,\tau)\le T_s^\alpha(R,\tau)
 \qquad\big(0<s\le1,\quad \tau>-\lambda_1^\alpha(R)\big).
\end{equation}
Equality for one such pair $(s,\tau)$ holds if and only if $P$ and $R$ are congruent.
\end{corollary}
\begin{proof}
By Corollaries~\ref{art:robin-endpoints} and~\ref{art:dirichlet-endpoints}, both operators $A_{\alpha,P}+\tau$ and $A_{\alpha,R}+\tau$ are strictly positive. For $s=1$ the statement is Theorem~\ref{fr:pot}. For $0<s<1$ we use the formula for $x^{-s}$ from the proof of \eqref{fr:stieltjes}, with $x+\tau$ in place of $x$, in the same way as there. For $V=P,R$, Tonelli's theorem gives
\[
 T_s^\alpha(V,\tau)=\frac{\sin(\pi s)}{\pi}
             \int_0^\infty t^{-s}D^\alpha(V,\tau+t)\dd t .
\]
The integral converges at both ends, since $D^\alpha(V,\tau+t)\le |V|/(\lambda_1^\alpha(R)+\tau+t)$. By Theorem~\ref{fr:pot} the integrand for $P$ is at most that for $R$ for every $t>0$, with strict inequality if the polygons are not congruent. If they are congruent, the two sides of \eqref{fr:allbound} are equal.
\end{proof}

\Needspace{13\baselineskip}
\section{Constrained energies and nonlinear potentials}\label{mass:sec}

Let $n\ge3$ and let $R$ be the regular $n$-gon of the same area or the same perimeter as the simple polygon $P$ with at most $n$ sides. Set $\ell=(|R|/|P|)^{1/2}\ge1$. We first minimize the Robin energy among nonnegative functions $w$ with $\int w^2=1$ and with a prescribed lower bound for $|V|^{-1/2}\int_V w$. We then add the integral of a polynomial $W(w)$ with nonnegative coefficients to the energy and minimize for a fixed value of $\int w^2$. Finally, for noncongruent polygons and nonconstant $w$ we decrease the gradient integral and the integrals of the third, fourth and fifth powers simultaneously and strictly. We decrease the boundary integral strictly when it is positive and preserve zero trace otherwise.

For a polygon $V$ write $A_V=A_{\alpha,V}$, $\lambda_V=\lambda_1^\alpha(V)$ and $D_V(z)=D^\alpha(V,z)$ as in Section~\ref{fr:spec}. For $0<\alpha<\infty$ set $X_V=H^1(V)$ and $Q_V=G_V+\alpha B_V$. At $\alpha=\infty$ set $X_V=H^1_0(V)$ and $Q_V=G_V$.

\subsection{Least energy with a lower bound on the mean}\label{mass:lower}

For $0\le c\le1$ set
\[
 E_V(c)=\min\left\{Q_V(w):w\in X_V,\ w\ge0,\ \|w\|_2=1,\ \int_Vw\ge c\sqrt{|V|}\right\}.
\]
In the Dirichlet case we exclude $c=1$. For finite $\alpha$ the normalized constant is admissible. For $c<1$ we can also approximate this constant in $L^2(V)$ by nonnegative compactly supported smooth functions and normalize them in $L^2$. The constraint then holds for all sufficiently good approximations. Compactness gives a minimizer.
\begin{theorem}[Least energy with a lower bound for the mean]\label{mass:profile}
For $0<\alpha\le\infty$ and every $c$ as above we have $E_P(c)\ge E_R(c)$, with equality if and only if $P$ and $R$ are congruent. For $0\le c<1$ one has
\begin{equation}\label{mass:sup}
 E_V(c)=\sup_{z>-\lambda_V}\left(\frac{c^2|V|}{D_V(z)}-z\right).
\end{equation}
\end{theorem}
\begin{proof}
For each admissible $w$ and each $z>-\lambda_V$, the Cauchy--Schwarz inequality for the form $Q_V+z\|\cdot\|_2^2$ gives
\[
 c^2|V|\le\left(\int_V w\right)^2\le D_V(z)\big(Q_V(w)+z\big).
\]
Hence $E_V(c)$ is at least the right side of \eqref{mass:sup}. Let $\phi_V$ be the positive first eigenfunction with $\|\phi_V\|_2=1$, and put $c_V=|V|^{-1/2}\int_V\phi_V$. For $c\le c_V$ the minimum is $\lambda_V$, and this is the limit of the expression in \eqref{mass:sup} as $z\downarrow-\lambda_V$. For $c_V<c<1$ let $w_z$ be the multiple of $(A_V+z)^{-1}1$ with $\|w_z\|_2=1$. It is nonnegative, as one sees by testing with the negative part. The number $|V|^{-1/2}\int_Vw_z$ depends continuously on $z$. It tends to $c_V$ as $z\downarrow-\lambda_V$, because the first eigenvalue is simple, and to $1$ as $z\to\infty$, because $z(A_V+z)^{-1}1\to1$ in $L^2$. By continuity we can choose $z$ with $|V|^{-1/2}\int_Vw_z=c$. For $w=w_z$ there is equality in the Cauchy--Schwarz inequality.

Let the areas be equal and the polygons not congruent. For $c\le c_R$ we use $\lambda_P>\lambda_R$, which holds by Corollaries~\ref{art:robin-endpoints} and~\ref{art:dirichlet-endpoints}. For $c_R<c<1$ let $z$ be the value at which the supremum in \eqref{mass:sup} is attained for $R$. By Theorem~\ref{fr:pot},
\[
 E_P(c)-E_R(c)\ \ge\ c^2|R|\left(\frac1{D_P(z)}-\frac1{D_R(z)}\right)>0.
\]
For $c=1$ only constants are admissible, and the strict inequality is the polygonal isoperimetric inequality. At equal perimeter we pass from $P$ to $\ell P$ by $w(x)\mapsto \ell^{-1} w(x/\ell)$. This preserves both constraints and multiplies the gradient integral by $\ell^{-2}$ and the boundary integral by $\ell^{-1}$. If $\ell P$ is congruent to $R$, then $\ell=1$, because $P$ and $R$ have the same perimeter.
\end{proof}
\begin{corollary}[Quotients weighted by a function of the mean]\label{mass:weight}
Let $\Psi:[0,1]\to[0,\infty)$ be continuous and nondecreasing, with $\Psi(1)>0$. Under either constraint, $R$ is the unique minimizer of
\[
 V\longmapsto \inf_{\substack{0\ne w\in X_V,\ w\ge0\\\Psi(\xi_V(w))>0}}
 \frac{Q_V(w)}{\|w\|_2^2\Psi(\xi_V(w))},
 \qquad \xi_V(w)=\frac{(\int_Vw)^2}{|V|\int_Vw^2}.
\]
\end{corollary}
\begin{proof}
We normalize $\|w\|_2=1$. The admissible set is not empty, also in the Dirichlet case, since a constant can be approximated by functions with compact support. Along a minimizing sequence $Q_V$ is bounded, and $\Psi(\xi_V(w))$ is bounded away from zero, because $Q_V(w)\ge\lambda_V>0$. By compactness there is a minimizer $u$ on $P$. Put $c=\sqrt{\xi_P(u)}$ and let $v$ be a minimizer for $E_R(c)$. If the polygons are not congruent, Theorem~\ref{mass:profile} gives $Q_R(v)<Q_P(u)$, while $\xi_R(v)\ge c^2$ implies $\Psi(\xi_R(v))\ge\Psi(\xi_P(u))>0$.
\end{proof}

For $0\le\theta\le1$ this extends the inequality for $H_\theta^{\rm mix}$ in Corollary~\ref{polar:strictsources} to the Dirichlet case. With $\Psi(x)=(\theta+(1-\theta)x)_+$ we obtain it for every $\theta\le1$, where the infimum is taken over the functions for which the denominator is positive. With $\Psi(x)=x^\gamma$, $\gamma>0$, the weight is a power of $\xi_V(w)$.

\subsection{Energies with a nonlinear term at a fixed $L^2$ norm}\label{mass:nonlinear}
For a finite set $I\subset(2,5]$ and $W(r)=\sum_{p\in I} b_p r^p$ with $b_p\ge0$ define
\[
 \mathcal E_V(m)=
 \min_{\substack{w\in X_V,\ w\ge0\\ \int_V w^2=m}}
       \left(Q_V(w)+\int_V W(w)\right),\qquad m>0.
\]
The minimum exists by compactness. Theorem~\ref{mass:exact} gives $\mathcal E_P(m)\ge\mathcal E_R(m)$, since $\int_R v^p\le\ell^{2-p}\int_P u^p$ for $2<p\le5$. We next prove the strict inequality for certain polynomials $W$, including $W(r)=br^4$.

\begin{theorem}[Cubic, quartic and quintic terms]\label{mass:poly}
Let
\[
 H(r)=\sum_{i=1}^3 c_i r^i,\qquad W(r)=\sum_{i=1}^3\frac{2c_i}{i+2}r^{i+2},
 \qquad c_i\ge0,\quad \sum_i c_i>0 .
\]
If $P$ and $R$ are not congruent, then under either constraint and for every $0<\alpha\le\infty$ we have
\[
 \mathcal E_P(m)>\mathcal E_R(m)\qquad(m>0).
\]
Moreover, for $a>0$ and $J_{a,W}(V)=\inf_{0\le w\in X_V}\big(Q_V(w)+\int_V(W(w)-aw^2)\big)$,
\[
 J_{a,W}(P)>J_{a,W}(R)\quad(a>\lambda_R),\qquad
 J_{a,W}(P)=J_{a,W}(R)=0\quad(0<a\le\lambda_R).
\]
For $c_1=1$ and $c_2=c_3=0$ this gives, after truncation, the inequality for the logistic source $r(a-r)_+$ in \eqref{win:affine} also in the Dirichlet case.
\end{theorem}
\begin{proof}
We first reduce the inequality for $\mathcal E_V(m)$ to the inequality for $J_{a,W}$. If $0<a\le\lambda_R$, then $J_{a,W}(V)=0$ for $V=P,R$, because $Q_V(w)\ge\lambda_V\int_Vw^2$, $\lambda_P\ge\lambda_R$ and $W\ge0$. If $a>\lambda_V$, inserting a small multiple of the positive first eigenfunction gives $J_{a,W}(V)<0$. Let $u$ be a minimizer for $\mathcal E_R(m)$. The minimum without the sign constraint, with $W(|r|)$ in place of $W(r)$, has the same value. Hence $u$ satisfies the Euler equation with a Lagrange multiplier $a$,
\[
 A_Ru=(a-H(u))u,\qquad
 am=Q_R(u)+\int_R H(u)u^2>\lambda_Rm.
\]
Testing with $(u-d)_+$, where $d=H^{-1}(a)$, gives $u\le d$. Since $u$ is positive in the interior, it is a first eigenfunction of $A_R+H(u)$, with eigenvalue $a$. This also follows by taking the inner product of the equation with a positive first eigenfunction. Thus $Q_R(z)\ge\int_R(a-H(u))z^2$ for all $z$. The function $x\mapsto W(\sqrt x)$ is convex, and its derivative at $u^2$ is $H(u)$. The tangent inequality therefore gives
\[
 Q_R(z)+\int_R(W(z)-az^2)\ge\int_R\big(W(u)-H(u)u^2\big)
                         =\mathcal E_R(m)-am
\]
for nonnegative $z$, with equality at $u$. Hence $J_{a,W}(R)=\mathcal E_R(m)-am$. Consequently
\[
 \mathcal E_P(m)\ge J_{a,W}(P)+am>J_{a,W}(R)+am=\mathcal E_R(m)
\]
once the strict inequality $J_{a,W}(P)>J_{a,W}(R)$ is proved. The map $w(x)\mapsto\ell^{-1}w(x/\ell)$ from $P$ to $\ell P$ used in Theorem~\ref{mass:profile} preserves $\int w^2$ and multiplies the other terms by factors at most one. In particular $J_{a,W}(P)\ge J_{a,W}(\ell P)$. Hence it suffices to treat the case of equal area.

\paragraph{A truncated problem.}
Set
\[
 f(r)=r(a-H(r))_+,\qquad \Phi(r)=2\int_0^r f(t)\dd t .
\]
Truncating at $d$ shows that $J_{a,W}(V)=\min(Q_V-\int_V\Phi)$, since $\Phi(r)=ar^2-W(r)$ for $0\le r\le d$, and $ar^2-W(r)$ is decreasing for $r\ge d$. A minimizer exists, by compactness and because $\Phi$ is bounded. The same argument applies when $\Phi$ is multiplied by any $l>0$, and on a cell with zero trace on its base and the Neumann condition on its other sides.

The nonnegative minimizer is unique. Indeed, for two nonnegative functions $w_0,w_1$ the function $w=((w_0^2+w_1^2)/2)^{1/2}$ satisfies $|\nabla w|^2\le(|\nabla w_0|^2+|\nabla w_1|^2)/2$, and $x\mapsto\Phi(\sqrt{x})$ is strictly concave for $0\le x\le d^2$. Moreover, if truncation at $d$ does not change the value of the functional, then $(w-d)_+$ has zero gradient and zero trace on the part of the boundary that carries the Robin or Dirichlet condition, so it vanishes. With the even extension of $\Phi$ the functional is $C^1$. Each nonzero minimizer solves $-\Delta u=l f(u)$ and satisfies $0<u<d$ in the interior. For the upper bound we apply the strong maximum principle to $d-u$, which satisfies an equation with the bounded nonnegative potential
\[
 C(x)=l u(x)\frac{H(d)-H(u(x))}{d-u(x)}
\]
where the quotient is extended continuously to $u=d$. The constant $d$ is excluded by the boundary condition.

\paragraph{Finite Robin parameter.}
We may assume that $J_{a,W}(P)$ and $J_{a,W}(R)$ are both negative. For $l=1$ the two minimizers take values in a common interval $[d_0,d_1]\subset(0,d)$. The positive lower bound follows from the argument on sectors at the vertices used for Corollary~\ref{polar:strictsources}, applied to the positive function $u$, which satisfies $-\Delta u\ge0$. For the upper bound, note that $d-u$ satisfies the Robin condition with right side $\alpha d$. We compare it with $\varepsilon e^{kx_1}$, where $k^2\ge\|C\|_\infty$ and $\varepsilon>0$ is sufficiently small. This function is a subsolution in the polygon and on every open edge.

Let $D$ be a random variable with mean $a$ whose density is smooth, positive on $(H(d_1),\infty)$, zero on $(-\infty,H(d_1)]$ and exponentially decaying. For example, one may translate and rescale a positive variable with density proportional to $e^{-x-1/x}$. Put
\[
 g(r)=r\mathbb E[(D-H(r))_+]+(d_0-r)_+^3 .
\]
This function is positive and $C^2$ on $[0,\infty)$, bounded together with its first two derivatives, and $rg'<g$ on $(0,\infty)$. Write $\mathcal L g=r^2g''-4rg'+8g$. Where $g_D=r(D-H(r))_+$ is positive, it satisfies
\[
 (\mathcal L-4)g_D=\sum_{i=1}^3 i(3-i)c_i r^{i+1}\ge0 .
\]
At the point where $g_D$ becomes zero its derivative jumps upward, which gives a positive point mass in the second derivative in the sense of distributions. Taking the expectation and adding the decreasing convex term $(d_0-r)_+^3$, we obtain $\mathcal Lg\ge0$. On $[d_0,d_1]$ we have $g=f$. Both minimizers also minimize the functional with $g$ in place of $f$, by the tangent inequality for the corresponding concave function of $r^2$ and the argument with the first eigenfunction given above, now with the bounded potential $g(u)/u$. On $[d_0,d_1]$ the primitives of $2g$ and $2f$ differ by a constant, which cancels because the areas are equal. The strict inequality in the last assertion of Theorem~\ref{bal:main} now proves the claim for finite $\alpha$.

\paragraph{The Dirichlet case.}
It remains to prove $J_{a,W}(P)>J_{a,W}(R)$ for $\alpha=\infty$. We adapt the argument with supporting lines from the proof of Theorem~\ref{fr:pot}. Before the partition of the polygon can be used, we must determine the Lagrange multiplier and prove the strict inequalities on triangles for the present $\Phi$.

\paragraph{A constrained problem and its Lagrange multiplier.}
As in the proof of Theorem~\ref{fr:pot}, $X_V$ now consists of the functions in $H^1(V)$ with zero trace on the whole boundary of a polygon $V$, or on the base of a convex cell $V$, and $A_V$ is the corresponding realization of $-\Delta$. For $0<\mu<\Phi(d)$ put
\[
 K(V)=\inf\left\{G_V(w):0\le w\in X_V,\quad\av_V\Phi(w)\ge\mu\right\}.
\]
This number is invariant under dilation. Let $V$ have area one, and let $\lambda$ be the first eigenvalue of $A_V$. For $l>\lambda/a$ let $u_l$ be the minimizer of $G_V-l\int_V\Phi$. It is not zero, as one sees by inserting a small multiple of the first eigenfunction. The linearization of the Euler equation at $u_l$ is
\[
 L_l=A_V-l(a-H(u_l))+l u_l H'(u_l).
\]
The operator $A_V-l(a-H(u_l))$ has the positive eigenfunction $u_l$ with eigenvalue zero, and is therefore nonnegative. The remaining term $lu_lH'(u_l)$ is positive almost everywhere. Since the potentials are bounded, the quadratic form of $L_l$ is coercive on $X_V$, by the compactness of the embedding into $L^2$.

In the Euler equation we use the polynomial $r(a-H(r))$ for all real $r$. The corresponding map from $X_V$ to its dual is analytic, by the Sobolev embedding in the plane. Hence, by the implicit function theorem, $u_l$ depends real analytically on $l$ and, on triangles, on the opening and the logarithm of the leg ratio, after a linear change of variables to a fixed triangle. The solution given by the implicit function theorem is the minimizer. Indeed, minimizers for convergent parameters are bounded in $H^1$, their weak limits are minimizers, by compactness and comparison, and the convergence of the gradient integrals gives strong convergence. The same argument shows continuity at $l=\lambda/a$, where zero is the only minimizer.

Since $u_l$ takes values in $[0,d]$, the integral $\int_V\Phi(u_l)$ is the integral of a polynomial in $u_l$. In particular
\[
 \frac{\dd}{\dd l}\int_V\Phi(u_l)
    =2\langle f(u_l), L_l^{-1} f(u_l)\rangle>0 .
\]
The integral tends to zero as $l\downarrow\lambda/a$ by the continuity just proved, and increases to $\Phi(d)$. To see the limit as $l\to\infty$, let $w\in X_V$ take values in $[0,d]$. Then $\int_V\Phi(u_l)\ge\int_V\Phi(w)-G_V(w)/l$. We let $l\to\infty$ and then let $w$ approximate the constant $d$. Thus there is a unique $l_*$ with $\int_V\Phi(u_{l_*})=\mu$, and on nondegenerate triangles it is analytic in the parameters. Inserting $u_{l_*}$ for every $l$, and using that $u_{l_*}$ is the minimizer for $l=l_*$, we obtain
\[
 K(V)=G_V(u_{l_*})=\sup_{l>0}\ \inf_{0\le w\in X_V}
       \left[G_V(w)+l\left(\mu-\int_V\Phi(w)\right)\right].
\]
The minimizer for $K(V)$ is unique, and on triangles $K$ is analytic in the parameters.

\paragraph{Approximation by admissible sources.}
For integers $j\ge3$ let $D_j$ be a random variable with the gamma density proportional to $x^{j-1}e^{-jx/a}$ on $x>0$. Its mean is $a$ and its variance $a^2/j$. Define
\[
 f_j(r)=r\mathbb E[(D_j-H(r))_+]+1/j,\qquad
 \Phi_j(r)=2\int_0^r f_j(t)\dd t .
\]
By the computation of $\mathcal L$ above, $f_j$ satisfies the conditions of Section~\ref{ps:states}, including $rf_j'<f_j$. For each $j$ the exponential decay of the density shows that $f_j$ is bounded together with its first two derivatives. Since $x\mapsto(x-H(r))_+$ is convex with Lipschitz constant one, Jensen's inequality and the standard deviation $a/\sqrt j$ of $D_j$ yield
\[
 0\le\Phi_j(r)-\Phi(r)\le 2r/j+ar^2/\sqrt j .
\]

\paragraph{The supporting lines in the limit.}
Normalize $|V|=1$. In the next formula the base denotes the Dirichlet side for a cell and the entire boundary for a polygon. Consider
\[
 K_{\beta,j}(V)=\sup_{l>0}\ \inf_{0\le w\in H^1(V)}
 \left[G_V(w)+\beta\sqrt l\int_{\rm base}w^2+
           l\left(\mu-\int_V\Phi_j(w)\right)\right].
\]
This is the quantity $K_\mu(V)$ of \eqref{polar:price}--\eqref{polar:scale} for the source $f_j$ and the Robin parameter $\beta$. Indeed, under a dilation by $\sqrt l$ the Dirichlet integral is unchanged, the boundary integral is multiplied by $\sqrt l$ and the integral over $V$ by $l$. For each fixed polygon or cell $V$,
\[
 \lim_{j\to\infty}\lim_{\beta\to\infty} K_{\beta,j}(V)=K(V).
\]
Indeed, these numbers are nondecreasing in $\beta$, and they are at most $K(V)$, as one sees by inserting $u_{l_*}$ and using $\Phi_j\ge\Phi$. For the lower bound we fix $l=l_*$. For fixed $j$ the function $f_j$ is bounded, so the minimizers for $\beta\ge1$ are bounded in $H^1$, by the Poincar\'e inequality with a boundary term, and their traces on the base tend to zero in $L^2$ as $\beta\to\infty$. By compactness, the lower limit of the infima is at least the infimum over $X_V$. By the bound for $\Phi_j-\Phi$ and the Poincar\'e inequality, the term $ar^2/\sqrt j$ is controlled by the gradient integral for all large $j$. This gives coercivity uniformly in $j$ and the convergence of these infima to $K(V)$.

Let $\gamma=2\pi/n$ and $k(h)=K(I_h)$ for the isosceles triangle $I_h$ of opening $h$, and let $g(V)$ be the opening of a cell $V$. By Theorem~\ref{polar:angle} and Lemma~\ref{polar:cap}, the functions $h\mapsto K_{\beta,j}(I_h)$ are convex, their quotients by $\tan(h/2)$ are nonincreasing, and the value at $g(V)$ of their tangent line at $\gamma$ is a lower bound for $K_{\beta,j}(V)$ on every cell. Where the tangent line is nonpositive this follows from $K_{\beta,j}\ge0$. Convexity and the monotonicity of the quotients pass to the two successive limits. As in the proof of Theorem~\ref{fr:pot}, use the left secant at $\gamma$ for $g(V)\ge\gamma$ and the right secant for $g(V)<\gamma$. Send $\beta$ and then $j$ to infinity before shrinking the secant intervals. Differentiability of $k$ gives the limiting slope $k'(\gamma)$. For a fixed opening and area, the values on triangles are nondecreasing in the absolute value of the logarithm of the leg ratio. This follows from the last paragraph of Section~\ref{ps:states} for each $l$, and is preserved by the supremum over $l$ and by the limits.

\paragraph{Strict inequalities on triangles.}
On cells of area one, every admissible $w$ satisfies $\int w^2\ge\mu/a$, since $\Phi(r)\le ar^2$. On an isosceles triangle of altitude $H_0$, the one-dimensional Poincar\'e inequality on the segments orthogonal to the base gives $\int w^2\le H_0^2 G_V(w)$. Hence $k(h)\to\infty$ as $h\uparrow\pi$. For a fixed opening we use the segments parallel to the shorter leg, which have one endpoint on the base, and obtain the same estimate with the length of the shorter leg in place of $H_0$. This length tends to zero as the leg ratio tends to infinity. Since $k$ and $K$ are analytic, it follows as in the proof of Theorem~\ref{fr:pot} that $k$ is not affine on any interval and that, for a fixed opening and area, $K$ is not constant on any interval of leg ratios.

Also $k(0+)=0$. To see this we use, on triangles of altitude one, a function of the distance to the base that equals $d$ outside a thin layer along the base and is linear in the layer. The average of $\Phi$ of this function does not depend on the opening and exceeds $\mu$ if the layer is thin, while the gradient integral is $O(\tan(h/2))$. Since $k$ is strictly convex and $k(h)/\tan(h/2)$ is nonincreasing, we get $k(\gamma)/\gamma<p=k'(\gamma)\le k(\gamma)/\sin\gamma$. Consequently
\[
 K(V)\ge p(g(V)-b),\qquad b=\gamma-k(\gamma)/p\in(0,\gamma-\sin\gamma] .
\]
For a triangle, equality holds only if it is isosceles with opening $\gamma$.

\paragraph{Summation over the cells.}
By symmetry and uniqueness on $R$ we have $K(R)=nk(\gamma)=p(2\pi-nb)$. Indeed, on each of the $n$ triangles that join the center of $R$ to a side, the minimizer has average of $\Phi$ equal to $\mu$ and $1/n$ of the gradient integral. Conversely, copies of the minimizer on $I_\gamma$, which is symmetric about the median, form an admissible function on $R$. Assume that $K(P)\le K(R)$ and let $u$ be the minimizer on $P$. If $P$ has $j\le n$ sides, then $(j-1)b<\pi$, since $2(\gamma-\sin\gamma)<\pi$ for $n=3$ and $n(\gamma-\sin\gamma)\le4\pi^3/(3n^2)<\pi$ otherwise.

We apply Lemma~\ref{weighted:part} to $u$ with any finite $\alpha>0$. Since $u$ has zero trace, all the numbers $B_i^*$ vanish. For each cell $V_i$ of positive area put $G_i=\int_{V_i}|\nabla u|^2$. This is positive, since $-\Delta u$ is a positive multiple of $f(u)>0$ in the interior. With $g_i=g(V_i)$,
\[
 g_i\ge b+\frac{2\pi-jb}{K(P)}G_i\ge b+G_i/p,\qquad
 G_i\le p(g_i-b)\le K(V_i).
\]
The restriction of $u$ to $V_i$ has zero trace on the base. Its average of $\Phi$ over $V_i$ is at most $\mu$. Otherwise $(1-\varepsilon)u$ with a small $\varepsilon>0$ would be admissible on $V_i$ with gradient integral less than $G_i\le K(V_i)$. Since the average over $P$ is $\mu$, the averages over all the cells equal $\mu$. Hence the restriction of $u$ is admissible on $V_i$, and $G_i\ge K(V_i)$. Thus all the inequalities in the display are equalities, and the restriction of $u$ is the minimizer of the mixed problem on each cell. In particular
\[
 \frac{2\pi-jb}{K(P)}=\frac1p=\frac{2\pi-nb}{K(R)}.
\]
Since $b>0$, $j\le n$ and $K(P)\le K(R)$, this forces $j=n$ and $K(P)=K(R)$.

\paragraph{Reflection.}
On each edge of a cell other than its base, $u$ has zero normal derivative. Such an edge has no open segment in common with $\partial P$, by the boundary point lemma. Hence it contains a segment in the interior of $P$. On this segment $u$ and its reflection in the line of the segment have the same Cauchy data, and they solve the same equation. In coordinates $(x,y)$ along and across the segment the equation reads
\[
 \partial_{yy}u=-\partial_{xx}u-\kappa u(a-H(u))
\]
with a positive constant $\kappa$, the same on the whole polygon. By this equation and its derivatives, all the derivatives of $u$ on the segment are determined by $u$ and $\partial_yu$ there.

The bounded solution $u$ is smooth in the interior, by local elliptic regularity. The equation has the Laplacian as its principal part and a lower order term that is a polynomial in $u$, so $u$ is real analytic in $P$ by Morrey's theorem on interior analyticity~\cite{Morrey}. Analyticity up to the boundary is not needed.

Let $\sigma$ be the reflection in the line of the segment. By analyticity, $u=u\circ\sigma$ on the component of $P\cap\sigma P$ that contains the segment. A boundary point of this component inside $P$ would lie on $\partial(\sigma P)$, since every ball in $P\cap\sigma P$ that meets the component lies in it. At such a point $u$ would vanish, because $u$ is continuous up to $\partial P$, where it is zero. The continuity follows as in the proof of Theorem~\ref{fr:pot}, since the right side of the equation is bounded. This contradicts $u>0$ in $P$. Hence the component is $P$, and $P$ is invariant under $\sigma$. Consequently the line of every edge of a cell other than its base passes through the centroid $z$ of $P$.

\paragraph{Conclusion.}
The lines of the two flanks of a cell meet at $z$ and, since $g_i>0$, they bound with the base a triangle on the side of the cell. The half-plane of the cell at each of its other edges contains the endpoints of the base and $z$, hence this triangle. Each cell is therefore a triangle, and since equality holds in $K(V_i)\ge p(g_i-b)$, it is isosceles with opening $\gamma$. There are at most $n$ such triangles, because their interiors are disjoint and they have the common apex $z$. Their bases cover $\partial P$ up to a set of zero length. For their areas $S_i$ we obtain
\[
 \operatorname{Per}(P)\le 2\sqrt{\tan(\gamma/2)}\sum_i\sqrt{S_i}
       \le 2\sqrt{n\tan(\pi/n)|P|}.
\]
By the polygonal isoperimetric inequality $P$ is regular. We have proved that $K(P)>K(R)$ for every $0<\mu<\Phi(d)$ if $P$ and $R$ have equal area and are not congruent.

If $J_{a,W}(P)<0$, let $w$ be a minimizer for $J_{a,W}(P)$ and put $\mu=\av_P\Phi(w)\in(0,\Phi(d))$. Then
\[
 J_{a,W}(R)\le K(R)-|R|\mu<K(P)-|P|\mu\le G_P(w)-\int_P\Phi(w)=J_{a,W}(P).
\]
If $J_{a,W}(P)=0$ and $a>\lambda_R$, then $J_{a,W}(R)<0$, as was shown at the beginning of the proof. This proves the inequality for $J_{a,W}$ and hence the inequality for $\mathcal E_V(m)$.
\end{proof}

\Needspace{8\baselineskip}
\paragraph{The quartic energy.}
Theorem~\ref{mass:exact} applies to all finite combinations, with nonnegative coefficients, of powers with exponents in $(2,5]$. Theorem~\ref{mass:poly} gives the strict inequality for the exponents $3$, $4$ and $5$. In particular,
\[
 \min_{\int_P u^2=m}\left(Q_P(u)+\kappa\int_P u^4\right)
 >
 \min_{\int_R v^2=m}\left(Q_R(v)+\kappa\int_R v^4\right)
 \qquad(m,\kappa>0)
\]
if $P$ and $R$ are not congruent, both for the Robin and for the Dirichlet condition.

\subsection{Simultaneous strict decrease of five integrals}\label{joint5:sec}

In Theorem~\ref{mass:poly} the coefficients of the three powers and the Robin parameter are arbitrary. We use this to find a single function that serves for all these coefficients at once. For $m>0$ write
\[
 \mathcal U_V(m)=\{w\in H^1(V): w\ge0,\ \int_V w^2=m\},\qquad
 C_{p,V}(w)=\int_V w^p .
\]
Write $\mathcal U_V^0(m)=\mathcal U_V(m)\cap H^1_0(V)$ and put
\[
 Y_V(w)=\big(G_V(w),B_V(w),C_{3,V}(w),C_{4,V}(w),C_{5,V}(w)\big).
\]

\begin{theorem}[Two energies and three power integrals]\label{joint5:main}
Let $P$ be a simple polygon with at most $n$ sides, $n\ge3$, and $R$ the regular $n$-gon of the same area or the same perimeter. Suppose $P$ and $R$ are not congruent, and set $\ell=(|R|/|P|)^{1/2}$. For each nonconstant $u\in\mathcal U_P(m)$ there are $v\in\mathcal U_R(m)$ and $0<\theta<1$ such that
\begin{equation}\label{joint5:bounds}
 \begin{aligned}
 G_R(v)&\le\theta\ell^{-2}G_P(u),&
 B_R(v)&\le\theta\ell^{-1}B_P(u),\\
 C_{p,R}(v)&\le\theta\ell^{2-p} C_{p,P}(u)
                  &&(p=3,4,5).
 \end{aligned}
\end{equation}
Thus the boundary integral decreases strictly if it is positive, and $v$ has zero trace if $u$ has. The factor $\theta$ may depend on $u$. If $u$ is constant, the constant $v$ on $R$ with $\int_Rv^2=m$ gives equality in the bounds for $G$ and $C_p$ with $\theta=1$, and strict inequality in the bound for $B$.
\end{theorem}

\begin{proof}
First suppose that $|P|=|R|=A$ and that $u$ is not constant. We distinguish two cases. If $B_P(u)>0$, set $\mathcal X_V=\mathcal U_V(m)$ and $Y_V^*=Y_V$. If $B_P(u)=0$, set $\mathcal X_V=\mathcal U_V^0(m)$ and let $Y_V^*$ be $Y_V$ without the component $B_V$. In the second case $u\in\mathcal X_P$, since on a Lipschitz domain $H^1_0$ consists of the functions in $H^1$ with zero trace. Put $y=Y_P^*(u)$ and let $d$ be the number of components of $Y_V^*$. Since $m>0$ and $u$ is not constant on the connected set $P$, we have $G_P(u)>0$. Hence all components of $y$ are positive.

\paragraph{A formula for the best factor.}
Consider the set
\[
 \mathcal C=\{x\in\mathbb R^d:\ Y_R^*(w)\le x
                  \text{ coordinatewise for some }w\in\mathcal X_R\}.
\]
It is nonempty, closed and convex. For the convexity we use, as in Section~\ref{joint:proof}, the functions
$w_t=((1-t)w_0^2+tw_1^2)^{1/2}$. They satisfy $\int w_t^2=m$, and they have zero trace if both $w_0$ and $w_1$ have zero trace. The trace of $w_t$ is given by the same formula in terms of the traces of $w_0$ and $w_1$, since the formula is a Lipschitz function of $(w_0,w_1)$. Hence the boundary integral is affine in $t$, and the chain rule gives
\[
 |\nabla w_t|^2\le(1-t)|\nabla w_0|^2+t|\nabla w_1|^2
 \quad\text{almost everywhere}.
\] Each $C_{p,R}(w_t)$ is convex in $t$, since $x\mapsto x^{p/2}$ is convex. To prove that $\mathcal C$ is closed, let $x_k\to x$ with $x_k\in\mathcal C$, and choose $w_k\in\mathcal X_R$ with $Y_R^*(w_k)\le x_k$. The gradients are bounded in $L^2$ and $\int w_k^2=m$, so a subsequence converges weakly in $H^1$ and strongly in $L^2$, $L^3$, $L^4$ and $L^5$, by the compact embeddings in the plane. The boundary integral and the gradient integral are weakly lower semicontinuous. Hence the limit $w$ belongs to $\mathcal X_R$ and satisfies $Y_R^*(w)\le x$.

The first point of the ray $\{t y:t\ge0\}$ that lies in $\mathcal C$ is $\theta_*y$, where
\begin{equation}\label{joint5:dual}
 \theta_*=\min_{w\in\mathcal X_R}\ \max_{1\le i\le d}\frac{Y_{R,i}^*(w)}{y_i}
 =\max_{\substack{\omega\ge0\\ \omega\cdot y=1}}\
      \inf_{w\in\mathcal X_R}\omega\cdot Y_R^*(w).
\end{equation}
Indeed, the ray meets $\mathcal C$ because $y_i>0$ for all $i$, and a first point exists because $\mathcal C$ is closed. We have $\theta_*>0$ by the lower bound $C_{3,R}\ge m^{3/2}A^{-1/2}$. A function $w\in\mathcal X_R$ with $Y_R^*(w)\le\theta_*y$ attains the minimum in \eqref{joint5:dual}. Since $ty\notin\mathcal C$ for $0<t<\theta_*$, the point $\theta_*y$ lies on the boundary of $\mathcal C$, and by the supporting hyperplane theorem there is a vector $\omega\ne0$ with $\omega\cdot x\ge\omega\cdot(\theta_* y)$ for all $x\in\mathcal C$. All components of $\omega$ are nonnegative, because $\mathcal C$ contains $x+z$ for every $x\in\mathcal C$ and every $z\ge0$. We normalize $\omega\cdot y=1$. Then the infimum of $\omega\cdot Y_R^*(w)$ is $\theta_*$, and for every other $\omega'\ge0$ with $\omega'\cdot y=1$ the infimum is at most $\theta_*$, as the same function $w$ shows. This proves \eqref{joint5:dual}.

\paragraph{The strict inequality for every weight.}
For weights $a,b,d_p\ge0$ put
\[
 L_V(w)=aG_V(w)+bB_V(w)+\sum_{p=3}^5 d_p C_{p,V}(w),
 \qquad a,b,d_p\ge0 ,
\]
with $b=0$ in the case $B_P(u)=0$. We prove
\begin{equation}\label{joint5:strict}
       \inf_{w\in\mathcal X_R} L_R(w)< L_P(u)
\end{equation}
for every choice of the weights, not all zero. Put $j_p=m^{p/2}A^{1-p/2}$. Since $u$ is not constant, Jensen's inequality for $u^2$ is strict and gives $C_{p,P}(u)>j_p$ for $p=3,4,5$.

Suppose that $a>0$ and that either $b>0$ or $\mathcal X_V=\mathcal U_V^0(m)$. We divide by $a$ and take $\alpha=b/a$ in the first case and $\alpha=\infty$ in the second. If some $d_p>0$, we apply Theorem~\ref{mass:poly} with $c_{p-2}=p d_p/(2a)$. It shows that the infimum of $L_R$ is strictly smaller than the infimum of $L_P$, which is at most $L_P(u)$. If all $d_p=0$, the infimum on each polygon is $am$ times its first eigenvalue, and the strict inequality follows from Corollaries~\ref{art:robin-endpoints} and~\ref{art:dirichlet-endpoints}.

Suppose that $a>0$, $b=0$ and $\mathcal X_V=\mathcal U_V(m)$. On $R$ we take the constant $\sqrt{m/A}$. Its gradient vanishes, whereas $G_P(u)>0$, and its integrals $C_{p,R}$ are $j_p<C_{p,P}(u)$.

Finally let $a=0$. On $R$ we take the multiples $w_k$ of $\min(1,k\,\operatorname{dist}(x,\partial R))$ with $\int_Rw_k^2=m$. They have zero trace, and $C_{p,R}(w_k)\to j_p$ by dominated convergence. Together with Jensen's inequality this shows that the infimum of $L_R$ is $\sum_p d_p j_p$. It is strictly less than $L_P(u)$ if some $d_p>0$. Otherwise $b>0$, so that we are in the case $B_P(u)>0$, and $L_P(u)=bB_P(u)>0$ while the infimum of $L_R$ is zero. If we had kept the component $B_V$ when $B_P(u)=0$, the choice $a=d_p=0$, $b>0$ would give zero on both sides.

We apply \eqref{joint5:strict} to a weight $\omega$ for which the maximum in \eqref{joint5:dual} is attained. Since $\omega\cdot y=1$, this gives $\theta_*<1$. A function $v\in\mathcal X_R$ with $Y_R^*(v)\le\theta_*y$ satisfies all the bounds in \eqref{joint5:bounds} with $\theta=\theta_*$. In general no $\theta<1$ serves for all $u$. Indeed, if nonconstant functions $u\in\mathcal U_P(m)$ tend in $H^1(P)$ to the constant $\sqrt{m/A}$, then $\theta_*\ge j_3/C_{3,P}(u)\to1$.

\paragraph{Constant functions and equal perimeter.}
At equal area, for the constant function $w$ with $\int_Vw^2=m$ the boundary integral is $m\operatorname{Per}(V)/A$. By the polygonal isoperimetric inequality it is strictly smaller on $R$ than on $P$, and the other four quantities are the same. At equal perimeter we apply the result for equal areas to $P$ and $R_0=\ell^{-1}R$. Here $\ell\ge1$, and $R_0$ is not congruent to $P$, since otherwise $\ell=1$ and $P$ would be congruent to $R$. Let $w$ be the function obtained on $R_0$, and put $v(x)=\ell^{-1}w(x/\ell)$ on $R$. Then $\int_Rv^2=\int_{R_0}w^2$, and the gradient integral, the boundary integral and the integral of the $p$th power are multiplied by $\ell^{-2}$, $\ell^{-1}$ and $\ell^{2-p}$, respectively.
\end{proof}

\Needspace{20\baselineskip}
\begin{corollary}[Increasing functions of the five quantities]\label{joint5:cost}
Let $P$ and $R$ be as in Section~\ref{mass:sec} and fix $m>0$. Choose either $\mathcal X_V=\mathcal U_V(m)$ on both polygons or $\mathcal X_V=\mathcal U_V^0(m)$ on both. For a continuous function $\Phi:[0,\infty)^5\to\mathbb R$ that is nondecreasing in each variable define
\[
 I_\Phi(V)=\inf_{w\in\mathcal X_V}\Phi(Y_V(w)).
\]
Under either constraint $I_\Phi(P)\ge I_\Phi(R)$. If $\Phi$ is strictly increasing in each variable and the infimum on $P$ is attained, then equality holds if and only if $P$ and $R$ are congruent. The infimum on $P$ is attained if
\begin{equation}\label{joint5:growth}
             \lim_{g\to\infty}\Phi(g,0,0,0,0)=+\infty .
\end{equation}
\end{corollary}
\begin{proof}
If $P$ and $R$ are not congruent, we apply Theorem~\ref{joint5:main} to each $w\in\mathcal X_P$. Taking infima gives the comparison. At least one coordinate decreases strictly, even for constant $w$. Thus if $\Phi$ is strictly increasing in each variable and the infimum on $P$ is attained, then $I_\Phi(R)<I_\Phi(P)$. Under \eqref{joint5:growth} the gradients of a minimizing sequence are bounded in $L^2$. The compactness argument in the proof of Theorem~\ref{joint5:main} gives a limit in $\mathcal X_P$, and $\Phi(Y_P(\cdot))$ is lower semicontinuous along the sequence, because $\Phi$ is continuous and nondecreasing in each variable.
\end{proof}

\paragraph{The assumption that the infimum is attained.}
Take noncongruent $P,R$ of area one and $m=1$. We construct a smooth $\Phi$, strictly increasing in each variable, with equal, unattained infima. For $V=P,R$ and $w\in\mathcal U_V(1)$ put $G=G_V(w)$, $B=B_V(w)$, $\delta=\|w-1\|_2$ and $D=B+C_{3,V}(w)-1$. Then
\[
 C_{3,V}(w)-1=\int_V (w-1)^2(w+\tfrac12)\ge\tfrac12\delta^2 .
\]
Choose a subsegment $J$ of a side with inward rectangle $J\times(0,h)\subset V$. Absolute continuity on almost every normal segment gives, for $0<t<h$,
\[
 |w(x,0)-1|^2
 \le |w(x,t)-1|^2+2\int_0^h |w(x,y)-1|\,|\partial_y w(x,y)|\dd y .
\]
Averaging in $t$, integrating over $J$ and using the Cauchy--Schwarz inequality, we obtain
\[
 |J|\le 2B+2\int_J (w-1)^2
      \le 2B+2h^{-1}\delta^2+4\delta\sqrt G .
\]
It follows that $D\ge c_V/(1+G)$ for some $c_V>0$. Indeed, if $D\le1$, the right side is at most $(2+4/h+4\sqrt2)\sqrt{D(1+G)}$, and if $D>1$ there is nothing to prove. One can take $c_V=\min\{1,|J|^2/(2+4/h+4\sqrt2)^2\}$. Let $0<\epsilon<\min(c_P,c_R)$ and
\[
 \Phi(g,b,x_3,x_4,x_5)=\epsilon\frac{g}{1+g}+b+x_3+x_4+x_5 .
\]
By Jensen's inequality $C_{4,V},C_{5,V}\ge1$, so that for every $w$ the value $\Phi(Y_V(w))$ is at least
$3+\epsilon+(c_V-\epsilon)/(1+G)>3+\epsilon$.
Normalize $w_k(x)=c_k\min\{1,k\,\operatorname{dist}(x,\partial V)\}$ in $L^2(V)$. Then $B=0$ and $C_{p,V}(w_k)\to1$, so $D\to0$ forces $G\to\infty$. Thus $I_\Phi(P)=I_\Phi(R)=3+\epsilon$ for either choice of $\mathcal X_V$, with neither infimum attained.

\division{VI}{The Dirichlet problem for general gradient exponents}
\section{The Dirichlet comparison for all gradient exponents}\label{pq:first}
This section and Sections~\ref{sec:small}--\ref{sec:disk-limit} treat the Dirichlet problem for the $p$-Laplacian and prove Theorems~\ref{art:Q}, \ref{art:R} and~\ref{art:S}. The argument starts from the geometric construction in Lemma~\ref{partition}. We first keep $p,q$ fixed, then obtain estimates uniform on compact ranges.
Let $\mathcal P_n(A)$ denote the class of interiors of simple polygons of area $A$ with at most $n$ sides after joining consecutive collinear edges. Write $R_n$ for the regular polygon of the same area. For comparison with the unit disk $B$ we take $A=\pi$ and denote the convex subclass of $\mathcal P_n(\pi)$ by $\mathcal C_n$. For $1<p<\infty$ and $1\le q\le p$ we set
\[
 \Sfun(P)=\inf_{0\ne u\in W^{1,p}_0(P)}
 \frac{\int_P|\nabla u|^p}{(\int_P|u|^q)^{p/q}},
 \quad p'=\frac{p}{p-1},\quad \kappa=p+\frac{2p}{q}-2,
 \quad b_n=\frac{\Sfun(R_n)}{\Sfun(B)}\quad(A=\pi).
\]
Then $\Sfun(tP)=t^{-\kappa}\Sfun(P)$. A positive extremal normalized by $\int_Pu^q=1$ satisfies
$-\Delta_pu=\Sfun(P)u^{q-1}$. For $q=p$ the quotient gives the first Dirichlet eigenvalue. For $q=1$ let $w$ solve $-\Delta_p w=1$ with zero trace. Testing with $w$ gives $T_p(P)=\int_P w=\int_P|\nabla w|^p$. Testing with $|u|$ and applying H\"older, with equality at $w$, gives $S_{p,1}(P)=T_p(P)^{1-p}$.

\begin{mainthm}[Polygonal Dirichlet Sobolev inequality]\label{art:Q}
Let $1<p<\infty$, $1\le q\le p$, $n\ge3$ and $A>0$. For every simple polygon $P$ of area $A$ with at most $n$ sides,
\[
 \Sfun(P)\ge \Sfun(R_n),
 \qquad |R_n|=A .
\]
Equality holds if and only if $P$ is congruent to $R_n$. In particular,
\[
 \lambda_{1,p}(P)\ge\lambda_{1,p}(R_n),
 \qquad T_p(P)\le T_p(R_n),
\]
with the same equality condition in each comparison. At fixed area the Sobolev constants of the regular polygons decrease strictly in $n$.
\end{mainthm}

\paragraph{Distances to the regular polygon.}
In comparisons at area $A$ the reference $R_n$ always has area $A$. Put
\[
 D_{n,p,q}(P)=\frac{\Sfun(P)}{\Sfun(R_n)}-1,\qquad
 \mathcal A_n(P)=\inf_\gamma\frac{|P\triangle\gamma R_n|}{A},\qquad
 \mathcal H_n(P)=\inf_\gamma\frac{d_H(\partial P,\gamma\partial R_n)}{\sqrt A}.
\]
Here $\gamma$ ranges over Euclidean isometries. For polygons with exactly $n$ vertices, not counting flat ones, we put
\[
 \rho_n(P)=\min\left\{1,\inf_{\gamma,\sigma}
       \max_{1\le i\le n}\frac{|P_i-\gamma V_{\sigma(i)}|}{\sqrt A}\right\},
\]
where $P_i,V_i$ are the cyclic vertex lists of $P,R_n$ and $\sigma$ allows cyclic shifts and reversal. Put $\rho_n=1$ for fewer vertices.

\begin{mainthm}[Global quadratic stability]\label{art:R}
Fix $n\ge3$ and $1<p_-\le p_+<\infty$. There are $c,C,\eta>0$ depending only on $n,p_-,p_+$ such that, for every $p_-\le p\le p_+$, $1\le q\le p$, $A>0$ and $P\in\mathcal P_n(A)$,
\begin{equation}\label{eq:stability-main}
 D_{n,p,q}(P)\ge c\left(\rho_n(P)^2+\mathcal A_n(P)^2+
                   \min\{1,\mathcal H_n(P)^2\}\right).
\end{equation}
If $\mathcal A_n(P)<\eta$, then $P$ is convex with exactly $n$ sides, counted after collinear adjacent sides are merged, and
\begin{equation}\label{eq:stability-upper}
                    D_{n,p,q}(P)\le C\mathcal A_n(P)^2 .
\end{equation}
The power two in the lower bound for $\mathcal A_n$ is optimal even for each fixed $n,p,q$. The same statements hold for $1-T_p(P)/T_p(R_n)$ and for $\lambda_{1,p}(P)/\lambda_{1,p}(R_n)-1$. After changing $c,C$, the bounded deficit satisfies a two-sided estimate on the whole class,
\begin{equation}\label{eq:stability-bounded}
 c\mathcal A_n(P)^2\le 1-\frac{\Sfun(R_n)}{\Sfun(P)}
                       \le C\mathcal A_n(P)^2 .
\end{equation}
Both bounds in \eqref{eq:stability-bounded} also hold for $1-T_p(P)/T_p(R_n)$.
\end{mainthm}

\begin{corollary}[Prescribed perimeter]\label{pq:perimeter}
For each $P$ as in Theorem~\ref{art:R}, let $R^L$ be regular with $n$ sides and the same perimeter as $P$. Then
\[
 \frac{S_{p,q}(P)}{S_{p,q}(R^L)}
 \ge \left(\frac{|R^L|}{|P|}\right)^{\kappa/2}
          \big(1+c\rho_n(P)^2\big)\ge1 .
\]
Equality with one holds precisely for the regular $n$-gon.
\end{corollary}
\begin{proof}
We apply Theorem~\ref{art:R} at area $|P|$, and dilate the reference polygon to area $|R^L|$. The polygonal isoperimetric inequality gives $|P|\le |R^L|$ and $\kappa\ge p>0$.
\end{proof}
\subsection{Mixed triangles and the polygonal inequality}
For a convex polygon $Q$ with a designated base, let $s_{p,q}(Q)$ be the same infimum with zero trace required only on the base. An isosceles triangle $I(h)$ has opening $h$ opposite its base. Put
\[
 \mathcal J_{p,q}(Q)=|Q|^{\kappa/p}s_{p,q}(Q)^{2/p},
 \qquad j_q(x)=\mathcal J_{p,q}(I(2x)).
\]
The constant $\mathcal J_{p,q}$ is scale invariant. If $\mathcal J_{p,q}(Q)\ge K|Q|$, a function of $q$-mass $\mu$ on the cell has gradient energy at least $K^{p/2}|Q|(\mu/|Q|)^{p/q}$. Jensen's inequality then gives a lower bound for the total energy, including the linear case $q=p$.

For $n\ge5$ we obtain the required bound from the tangent $m(h-b)$ to $j_q(h/2)$ at $h=\omega_n=2\pi/n$. Proposition~\ref{prop:leg-comparison} compares triangles of a fixed opening. Theorem~\ref{thm:angular-convexity} gives strict convexity, by comparing boundary values of solutions of a linearized equation. The lower bound for the second derivative passes to the limit $q\uparrow p$ because it is expressed in terms of normalized extremals. Section~\ref{sec:all-caps} extends the tangent inequality to cells with several free sides. Lemma~\ref{partition} then arranges that a cell of area $S$ has opening at least $b+(2\pi-nb)S/A$. For $n=3,4$ a strict Steiner comparison suffices.

\subsection{Previous work}
For $p=2$ we proved the polygonal comparison and quantitative stability for the full interval $1\le q\le2$ in \cite[Theorems~1.1, 6.1 and~6.4]{Wang}. Theorem~A there establishes positive curvature of the mixed profile, written here as $h\mapsto j_q(h/2)$. Bogosel, Bucur and Fragal\`a \cite{BBF} prove the torsion inequality, and Li \cite{Li} proves the eigenvalue inequality with a sharp correction for missing sides. We refer to the preprint versions listed in the references.

The mixed comparison in \cite[Lemma~2.1 and Proposition~2.2]{Wang} uses rearrangements in strip coordinates. Here we vary the free vertices as in \cite[Sections~5.2--5.4]{BBF}, deriving a second variation for regularized integrands and treating any number of vertices simultaneously. Lemma~\ref{partition} adds the size and adjacency estimates needed for stability to the partition of Li~\cite[Lemma~5.1]{Li}. The nonlinear part of the proof combines a comparison for triangles with unequal legs, a variation of the opening, and a compactness argument that recovers the polygon from traces even when $q=p$. The regularity results used include \cite{DiB,Lieberman} and \cite[Theorems~1.1--1.3]{Antonini}.

Earlier approaches include the local analyses in \cite{BB,BBFlocal}, the results for tangential polygons in \cite{GHL}, and the large side count theorem for convex polygons in \cite{Cheng}. For general $p$, Fragal\`a, Gazzola and Lamboley \cite{FGL} compare torsion under a perimeter condition.

\par\smallskip\noindent\begin{minipage}{\linewidth}
\textbf{Notation.} We suppress $p$ in $j_q$ when the gradient exponent is fixed.\par\smallskip
\small
\begin{tabular*}{\linewidth}{@{}l@{\extracolsep{\fill}}p{.625\linewidth}@{}}
\toprule
$A,\ R_n,\ B$ & Area of the polygon, regular $n$-gon of area $A$, unit disk.\\
$\omega_n,\ \vartheta_n$ & Full and half openings $2\pi/n$ and $\pi/n$.\\
$b_n,\ D_{n,p,q}$ & Ratio $\Sfun(R_n)/\Sfun(B)$ at area $\pi$ and deficit relative to $R_n$.\\
$S,\ s_{p,q},\ \mathcal J_{p,q}$ & Cell area, mixed quotient and its scale-invariant form.\\
$g,\ h,\ m,\ b$ & Actual and assigned openings, slope and horizontal intercept of the supporting line.\\
$\mathfrak s,\ \sigma$ & $pq/(p-q)$ and $p/(p-q)$ for $q<p$.\\
$J_\delta,\ \mathbf A_0,\ V_0,\ \mathcal E$ & Regularized maximum, flux, potential and bilinear form in the linearized problem.\\
$\alpha_{p,q}$ & Inward slope of the normalized disk extremal in Section~\ref{sec:disk-limit}.\\
$\mathcal I$ & Compact range of exponent pairs in the stability estimates.\\
\bottomrule
\end{tabular*}
\end{minipage}\par

\section{Steiner comparison for affine images and small polygons}\label{sec:small}
For triangles, quadrilaterals and affine images of regular polygons the comparison follows from Steiner symmetrization. For $p=2$ and $n=3,4$ this is the argument of P\'olya and Szeg\H{o}~\cite{PS}. We also need the quantitative estimate \eqref{eq:stability-slope}.
\begin{theorem}\label{thm:finite}
For every $p,q$ under consideration, the regular polygon uniquely minimizes $\Sfun$ among simple polygons of a fixed area with at most three sides, and separately among those with at most four sides. For every $N\ge3$, the same conclusion holds within the area-preserving affine images of $R_N$.
\end{theorem}
\begin{proof}
Steiner symmetrization centers each line section about a fixed axis. Steiner rearrangement of a nonnegative Dirichlet function preserves its $L^q$ norm and does not increase its $p$-energy \cite{CFSteiner}. We include the argument for strictness in the case of the polygonal sections used here.

\paragraph{Strictness and its quantitative form.}
Assume that each nonempty vertical section of the polygon is an interval and that its endpoints are continuous piecewise affine functions on the open projection interval. Fix a closed subinterval $I$ of positive length where both endpoints are affine and lie on open sides. Let $\ell$ be the slope of their midpoint and $P^*$ the Steiner symmetral. We show
\begin{equation}\label{eq:stability-slope}
 \Sfun(P)-\Sfun(P^*)\ge c\ell^2 .
\end{equation}
A positive extremal $u$ with $\|u\|_q=1$ is $C^1$ up to those sides \cite{Lieberman}, with positive inward derivative by comparison with a radial $p$-harmonic barrier in an interior tangent annulus. Thus $|u_y|$ is bounded away from zero near the two endpoints of each vertical segment, while $u$ has a positive minimum between them. For $0<t<t_0$ small, the fiber of $\{u>t\}$ has endpoints $a(x,t),b(x,t)$ of class $C^1$ up to $t=0$. Put $A_1=a_t$, $B_1=-b_t$ and
\[
 X=(-a_x,1)/A_1,\qquad Y=(b_x,1)/B_1 .
\]
These weights are bounded above and below by positive constants. Changing variables on both branches gives the energy density $A_1|X|^p+B_1|Y|^p$ per $dx\,dt$, compared with $(A_1+B_1)^{1-p}|A_1X+B_1Y|^p$ after centering. The segment $[X,Y]$ stays in a compact set of positive second coordinate. There the Hessian of $|\cdot|^p$ is uniformly positive.

We next show that the rest of the energy does not increase. Split the zero extension into $\min(u,t_0)$ and $(u-t_0)_+$. These operations commute with rearrangement and the energies add. We apply the Steiner inequality~\cite{CFSteiner} on the plane to the upper part. For the lower part, consider each of the two half-planes outside $I\times\mathbb R$ separately. Reflect evenly across its vertical boundary and apply the same inequality on the plane. Reflection commutes with centering the vertical sections and doubles both energies. Dividing by two gives the inequality on each half-plane without a condition on the trace along its vertical boundary. Hence
\[
 \Sfun(P)-\Sfun(P^*)\ge c\int_{I\times(0,t_0)}|X-Y|^2
 \ge c'\int_{I\times(0,t_0)}|\nabla(a+b)|^2 ,
\]
since $(a+b)_t=A_1B_1(Y_2-X_2)$ and $(a+b)_x=B_1Y_1-A_1X_1$. The trace and Poincar\'e inequalities control $\inf_z\int_I|(a+b)(x,0)-z|^2\,dx=\ell^2|I|^3/3$ by the last integral, proving \eqref{eq:stability-slope}. The constant is uniform for fixed $I,t_0$, common positive lower and upper bounds for $A_1,B_1$, bounded endpoint derivatives and $p$ in a compact subinterval of $(1,\infty)$. Thus equality forces a constant midpoint whenever the section endpoints are continuous piecewise affine throughout the projection interior. Then the symmetral is a translate.

\paragraph{Affine images.} Write an area-preserving affine image of $R_N$, up to translation and reflection, as $M R_N$ with $\det M=1$. We choose a unit vector $e$ perpendicular to a reflection axis of $R_N$, and write $v$ for a unit vector along that axis. The chords parallel to $Me$ have their midpoints on $Mv$. Symmetrizing along $Me$ produces $M'R_N$, where
\[
 M'e=Me,\quad M'v=\operatorname{proj}_{(Me)^\perp}Mv,\quad
 \|M\|_{\rm F}^2-\|M'\|_{\rm F}^2
 =\frac{(Me\cdot Mv)^2}{|Me|^2}.
\]
The sign of $\det M'$ is positive and its value is one. At each step we maximize this decrease over the reflection axes. If $M^TM$ is not a multiple of the identity, at least one axis gives a positive decrease, since the two principal axes of such a symmetric matrix cannot contain all $N$ reflection axes. The decrease is continuous as a function of $M$. The iterates lie in a compact set of matrices of determinant one and their squared norms decrease to a limit. Every cluster point therefore has $M^TM=I$. The domain constants converge to that of $R_N$ by the change of variables under matrices converging to orthogonal matrices. The first decrease in the domain constant is strict whenever $M$ is nonorthogonal, by the varying midpoint argument. Every triangle is an affine image of an equilateral triangle and every parallelogram an affine image of a square.

\paragraph{Four sides, including a reflex angle.} A simple quadrilateral admits an internal diagonal with the two remaining vertices in opposite half-planes. For a concave quadrilateral we take the diagonal from the reflex vertex to its opposite vertex. Put the diagonal horizontally at height zero, with length $d$, and denote the other heights by $h$ and $-k$. The two triangles on the diagonal have horizontal section lengths $d(1-y/h)$ and $d(1+y/k)$, respectively. Horizontal symmetrization gives the convex kite with vertices $(\pm d/2,0),(0,h),(0,-k)$. Vertical symmetrization then gives a rhombus, to which the parallelogram result applies. The midpoint functions used at both steps are continuous and piecewise affine. Equality propagates back by translations, giving only a square. A triangle can be treated as a quadrilateral by introducing a collinear point in a side and using the segment to its opposite vertex as diagonal. Since a triangle is not congruent to a square, this also proves $\Sfun(R_3)>\Sfun(R_4)$ at equal area.
\end{proof}

\section{Mixed comparison on convex cells}\label{sec:all-caps}
We reduce the comparison on convex cells to a comparison of triangles.

A \emph{cap} is a convex polygon $Q$ with a whole side $\Gamma=[A_0,B_0]$ as its Dirichlet base and natural Neumann conditions on the remaining sides. Let $S=|Q|$ and let $\alpha,\beta$ be the interior angles at $A_0,B_0$. We require $g=\pi-\alpha-\beta>0$. The two free sides incident to $\Gamma$ will be called the flanks. Their supporting rays enclose $Q$ in a triangle of opening $g$. For any assigned angles $\widehat\alpha\ge\alpha$, $\widehat\beta\ge\beta$ with $h=\pi-\widehat\alpha-\widehat\beta>0$, the triangle with the assigned angles and base $\Gamma$ also contains $Q$. Thus $g$ is the opening of the cell and $h$ is the assigned opening, with $h\le g$. Keeping $h$ separate from $g$ allows a flank to shrink to zero in a limit. For shape comparisons we fix $\Gamma=[0,1]\times\{0\}$ and place $Q$ above it.

\paragraph{Mixed constants.}
For $1<r<\infty$ we put $X_r(Q)=\{v\in W^{1,r}(Q):\operatorname{Tr}_{\Gamma}v=0\}$. Denote by $s_{p,q}(Q)$ the minimum of the Sobolev quotient on $X_p(Q)\setminus\{0\}$ and write
\[
 J=\mathcal J_{p,q}(Q)=S^{\kappa/p}s_{p,q}(Q)^{2/p},\qquad
 \kappa/p=1+2/q-2/p.
\]
This quantity is dilation invariant and equals $S\lambda_{1,p}^{\rm mix}(Q)^{2/p}$ when $q=p$. For $q<p$ we set $\mathfrak s=pq/(p-q)$ and $d=1+\mathfrak s/2$. Optimization in the amplitude gives
\[
 F_{p,q}=s_{p,q}^{-q/(p-q)}
 =\mathfrak s\max_{v\in X_p(Q)}\int_Q\left(\frac{(v_+)^q}{q}-\frac{|\nabla v|^p}{p}\right),
 \qquad J=S(F_{p,q}/S)^{-2/\mathfrak s}.
\]
At $q=1$ one may use the linear term $v$ instead of $v_+$ by truncation. The nonnegative maximizer satisfies $-\Delta_p w=w^{q-1}$ and $F_{p,q}=\int_Q w^q=\int_Q|\nabla w|^p$. In particular, writing $J_p=\mathcal J_{p,1}$ and $\mathfrak s=p'$ gives
\[
 F(Q)=F_{p,1}(Q)=T_{p,\mathrm{mix}}(Q,\Gamma)
 =\max_{0\ne v\in X_p(Q)}\frac{(\int_Q |v|)^{p'}}{(\int_Q |\nabla v|^p)^{p'-1}} .
\]

The Poincar\'e inequality for functions vanishing on the fixed base and compactness in $L^q$ give existence. A nonnegative minimizer with $L^q$ norm one is unique. The $p$-mean of two minimizers, $((u^p+v^p)/2)^{1/p}$, has at most their mean energy by H\"older and at least their mean $q$-mass by concavity. For $q<p$ the latter inequality is strict unless $u=v$. For $q=p$ equality in the gradient bound gives $\nabla\log u=\nabla\log v$ since both are positive in the connected interior by the strong minimum principle. Hence $u=v$ by the normalization. This argument also applies to connected Dirichlet polygons and implies invariance under symmetries of the boundary value problem.

\subsection{Supporting lines for the mixed constants}
\begin{prop}[Affine support for all caps]\label{prop:allcap-support}
For torsion let $d=1+p'/2$ and $L(h)=b+mh$ with $b,m>0$. If
\[
 (h/2)^d F(T)/|T|^d\le L(h)
\]
for each triangle $T$ with opening $0<h<\pi$, the same inequality holds for each cap and each assigned opening $h$. If the only triangular equality, up to scaling and rigid motion, is the isosceles triangle of one opening $h_*$, the same is true among all caps, and equality requires $h=g=h_*$.
\end{prop}

\begin{lemma}[Transfer of a supporting line]\label{lem:cap-transfer}
Let $n\ge 3$, $\omega_n=2\pi/n$, $m>0$, $0<b<\omega_n$ and $(n-1)b<\pi$. Suppose all triangles $T$ satisfy
\begin{equation}\label{eq:eigen-triangle-line}
       \mathcal J_{p,q}(T)\ge m(h-b)\qquad(0<h<\pi)
\end{equation}
at the angle $h$ opposite the base, with equality for the isosceles triangle at $\omega_n$. This bound holds for every cap for every assigned opening. For every simple polygon $P$ of area $A$ with $k\le n$ sides and $|R_n|=A$,
\begin{equation}\label{eq:angular-side-gap}
 A^{\kappa/p}\Sfun(P)^{2/p}
  \ge m(2\pi-kb)
  = A^{\kappa/p}\Sfun(R_n)^{2/p}+(n-k)mb .
\end{equation}
If the triangular equality is unique up to similarity, equality on a cap forces $h=g=\omega_n$ and the cap to be the isosceles triangle. Equality with the regular polygon then requires congruence.
\end{lemma}

Both assertions require comparing a cap with triangles whose base angles may differ from its own. We maximize a weighted quotient over the two assigned angles and all intermediate vertices. The same comparison with a different weight yields the quadratic estimate in Section~\ref{sec:stability-global}.

\paragraph{Cone comparison.}
Rearrangement in the enclosing cone gives $J\ge \frac{g}{2\pi}\pi^{\kappa/p}\Sfun(B)^{2/p}$ for the unit disk $B$. In particular, with $s=p'$, $d=1+s/2$ and $L_s=2^{-s}/(s+2)$,
\begin{equation}\label{eq:cap-cone}
 \frac{F(Q)}{S^d}\le 2^d L_s g^{1-d},
 \qquad
 S\lambda_{1,p}^{\mathrm{mix}}(Q)^{2/p}\ge\tfrac{g}{2}\lambda_{1,p}(B)^{2/p}.
\end{equation}
We take the unit sector $W$ about the enclosing apex, translated to have apex zero. On any free side its support function $j_W(\nu)$ vanishes at the outer normal. Otherwise, the exposed face of the enclosing triangle in direction $\nu$ would be a single base endpoint or the base, since a generator would have positive scalar product with $\nu$. Since the cap contains both endpoints of the base, no free side can lie in this face. As $j_W\le1$ on unit vectors, the interior perimeter of a positive superlevel set $E$ with zero base trace dominates its full anisotropic perimeter after zero extension. The planar Wulff inequality \cite{FMP} bounds this below by $2\sqrt{|W||E|}=\sqrt{2g|E|}$. Translating $W$ to put zero in its interior leaves the integrated support function unchanged by the divergence theorem.

For the rearrangement inequality in isoperimetric cones, see Pacella and Tralli~\cite[Theorem~3.7]{PT}. Here we start with continuous piecewise affine $v$ on a triangulation of $Q$, zero on the base and positive with distinct values at the other nodes. Then $v$ is not constant on any triangle, and $m(t)=|\{v>t\}|$ decreases strictly and absolutely continuously up to the maximum. Off the finitely many nodal levels, coarea and H\"older give
\[
 \int_{\{v=t\}\cap Q}|\nabla v|^{p-1}\,d\mathcal H^1
 \ge \frac{\operatorname{Per}(\{v>t\};Q)^p}{(-m'(t))^{p-1}}
 \ge \frac{(2g m(t))^{p/2}}{(-m'(t))^{p-1}} .
\]
The last term is the energy per level of the radial rearrangement on the sector of angle $g$ and area $S$, with level radius $\sqrt{2m(t)/g}$. Its inverse profile is continuous and piecewise smooth off finitely many radii. Integration gives finite energy and zero trace on the circular arc. For density we use approximation by smooth functions vanishing on the base, as proved below, a smooth positive-part approximation preserving zero, and nodal interpolation on similar subdivisions with arbitrarily small perturbations at free nodes. The sector integrals of radial functions are $g/(2\pi)$ times those on the disk of the same radius, whose normalized extremal is radial by uniqueness. The comparison follows by scaling. The unit sector has torsion $L_s g$ by integration of $(1-r^s)/(s\,2^{s-1})$.

\paragraph{Compact families of caps.}
At unit base length, for $h\ge h_0>0$ and $1\le q\le p$, we have
\[
 S\le\tfrac14\cot(h/2),\qquad
 J\ge S\lambda_{1,p}^{\rm mix}(Q)^{2/p}\ge c_{h_0}/S.
\]
The area bound follows from the cosine rule applied to the containing triangle, with equality only for the full isosceles triangle. The first lower bound follows by H\"older. For the second, when $h\ge\pi/2$, perpendicular sections end on the base. Their lengths are concave on the unit projection interval, hence at most $2S$. For $h_0\le h<\pi/2$ we use sections parallel to the shorter leg of the containing triangle. They end on the base and their lengths are concave on a projection interval of length $a_1\sin h$, where the longer leg $a_1\ge1/2$. Their maximum is at most $2S/(a_1\sin h)$. In both cases the bound follows by integrating from the base.

Fix the base, the half-plane containing the cap and an upper bound $M\ge3$ on the number of vertices. With $h\ge h_0$ and $S\ge\sigma>0$ the caps together with their assigned angles form a compact family. Here $h$ stays away from $\pi$ by the area bound, the sine rule bounds both legs, and the area excludes collapse. Passing to Hausdorff limits preserves the vertex bound and inclusion in the limiting assigned triangle. Retaining the assigned directions allows a flank to disappear in the limit.

\subsection{Maximization over the free vertices}

For a positive $C^2$ weight $K=K(\widehat\alpha,\widehat\beta)$ with positive semidefinite Hessian and both first partial derivatives strictly negative, we set
\[
 \mathcal R(Q,\widehat\alpha,\widehat\beta)
     =\frac{K(\widehat\alpha,\widehat\beta)}{S^{1-\tau}J^\tau},
 \qquad \tau>0.
\]
Let $\mathcal C$ consist of all caps with assigned angles subject to the unit base and half-plane convention, the bound of $M$ vertices, the lower bounds on $h$ and $S$, and possibly finitely many further closed cutoff inequalities in the assigned angles and area given by continuous functions. Assume $\mathcal C$ is nonempty. The weight conditions hold on a neighborhood of the retained angle pairs. Let $\mathcal B$ be the union of the faces where a cutoff is attained, including the lower cutoffs on $h$ and $S$. The containment constraints $\widehat\alpha\ge\alpha,\widehat\beta\ge\beta$ and the vertex bound do not enter $\mathcal B$.

We claim that whenever $\max_{\mathcal B}\mathcal R<\max_{\mathcal C}\mathcal R$, with the condition vacuous for $\mathcal B=\varnothing$, the subfamily $\mathcal T$ of triangles satisfies
\begin{equation}\label{eq:cap-reduction}
     \max_{\mathcal C} \mathcal R=\max_{\mathcal T} \mathcal R .
\end{equation}
At any maximizer the assigned angles equal the base angles of the cap. Otherwise, slightly decreasing an assigned angle that exceeds the actual one increases $K$ with $Q$ fixed, since every cutoff is strict there. For $q<p$ we put $\omega_\tau=1+\mathfrak s/(2\tau)$, so
\[
  \mathcal R^{\omega_\tau-1}=K^{\omega_\tau-1}F_{p,q}(Q)/S^{\omega_\tau}.
\]

For linear torsion, Bogosel, Bucur and Fragal\`a \cite[Sections 5.2--5.4]{BBF} derive the corner forms of the second variation, reduce the number of vertices to five and analyze three nontriangular configurations. We use their endpoint moments and the argument for nonvanishing of a boundary variation \cite[Lemma 15 and Propositions 18, 21]{BBF}. Here we vary a fixed test function independently of the vertices in a regularized integral, which gives a direct second-order test for every vertex count without differentiating a family of nonlinear maximizers.

\paragraph{Regularization of the gradient term.}
Let $H(z)=|z|^p/p$. We choose smooth isotropic $H_j^0(z)=f_j(|z|)$, with $f_j(0)=f'_j(0)=0$, satisfying
\[
 0<\ell_j I\le D^2 H_j^0\le \Lambda_j I,\qquad
 H_j^0(z)=\Lambda_j|z|^2/2\text{ near zero},\qquad
 H_j^0\longrightarrow H\text{ locally uniformly}.
\]
They may be chosen with $H_j^0(z)\ge c_p|z|^{r}-C_p$ uniformly for $r=\min(p,2)>1$. For example, take $\Lambda_j\uparrow\infty$, $\ell_j\downarrow0$, smoothly clamp the radial second derivative $(p-1)t^{p-2}$ between $\ell_j$ and $\Lambda_j$, and join to $\Lambda_j$ on an interval at zero of length $o(1/\Lambda_j)$. Double integration gives the asserted convergence, including when $p<2$ since $t^{p-2}$ is integrable at zero. For $t\ge1$ and large $j$ the clamped derivative is bounded below by $c_p t^{r-2}$, giving uniform coercivity. With smooth clamping taking values between the bounds, the tangential eigenvalue $f_j'(t)/t$ obeys the same bounds.

We take a smooth nonincreasing radial cutoff about each base endpoint $A_0,B_0$, respectively, one up to radius $r_j$, zero beyond $2r_j$, with $\Lambda_j r_j^2\to0$. Call them $\chi_{A_0},\chi_{B_0}$, write $\chi=1-(1-\chi_{A_0})(1-\chi_{B_0})$ and put
\[
 H_j(x,z)=H_j^0(z)+\chi(x)\big[\Lambda_j|z|^2/2-H_j^0(z)\big].
\]
Integration of the Hessian upper bound makes the bracket nonnegative. At a free edge with outward normal $\nu$, both $(x-A_0)\cdot\nu$ and $(x-B_0)\cdot\nu$ are nonnegative by convexity. Thus
\begin{equation}\label{eq:normal-reg}
 \partial^x_\nu H_j(x,z)\le0\qquad\text{at fixed }z .
\end{equation}
Every $H_j$ is exactly $\Lambda_j|z|^2/2$ near the endpoints in space, and also whenever $|z|$ is sufficiently small, at all spatial points.

\paragraph{The regularized variational problem.}
Let $G$ be smooth with $G(0)=0$, $G'>0$, bounded derivatives of positive order and linear near zero. Put
\[
 \Phi_{j,G}(Q)=\max_{v\in X_2(Q)}
                 \int_Q \big(G(v)-H_j(x,\nabla v)\big).
\]
The quadratic lower bound, the Poincar\'e inequality for functions vanishing on the base and the Lipschitz bound for $G$ control maximizing sequences in $H^1$ at fixed $j,G$. Compactness in $L^2$ and weak lower semicontinuity give a maximizer, nonnegative by truncation. Its value is positive, as is seen by testing with a small positive multiple of a nonzero nonnegative interior test function.

The use of $X_2$ allows singular gradients. For example, with $G(v)=v$ and a mixed corner of angle $\varpi=3\pi/4$ the equation near the vertex is $-\Lambda_j\Delta w=1$. We measure $\theta$ from the Dirichlet ray, let $\mu=\pi/(2\varpi)=2/3$ and project onto $\sin(\mu\theta)$. The coefficient $z(r)=(2/\varpi)\int_0^\varpi w(r,\theta)\sin(\mu\theta)\,d\theta$ satisfies
\[
 -z''-r^{-1}z'+\mu^2r^{-2}z=\frac{2}{\Lambda_j\varpi\mu}=:d_j,
 \qquad z(r)=C r^\mu-\frac{d_j r^2}{4-\mu^2}.
\]
The negative power is excluded because the energy is finite. The solution is positive, so $C>0$ and $\int_0^\rho |z'|^6 r\,dr=\infty$. By H\"older, $w\notin X_6(Q)$. For $p=6$ density would still give the same supremum on $X_p$, but strict concavity of the functional for linear $G$ precludes attainment there.

\paragraph{Convergence on the compact family.}
Write $\Phi_G$ for the corresponding maximum with $H(z)=|z|^p/p$ and $X_p$ in place of $H_j$ and $X_2$. For fixed $G$ we claim
\[
 \Phi_{j,G}(Q_j)\longrightarrow\Phi_G(Q)
 \qquad\text{if }Q_j\longrightarrow Q
 \text{ in the compact family above}.
\]
The convex polygons have uniformly bounded diameter and area bounded below, hence a uniform interior cone condition and bounded extension operators to a fixed box. For each fixed $1<r<\infty$ the Poincar\'e constants for functions vanishing on the base are uniformly bounded. Otherwise, we extend a sequence of unit $L^r$ norm with gradients tending to zero on the respective caps. A weak $W^{1,r}$ limit is constant on the limiting interior. The extensions have zero trace on the fixed segment, by agreement on its interior side. Weak trace convergence forces the constant to be zero, contradicting strong $L^r$ convergence on the box and convergence of the characteristic functions. For the present approximation we take $r=\min(p,2)$.

Comparison with zero and the uniform growth bound give
\[
 c_p\|\nabla w_j\|_r^r\le C_p|Q_j|+\|G'\|_\infty\|w_j\|_1
        \le C_G(1+\|\nabla w_j\|_r).
\]
This bounds the chosen maximizers in $W^{1,r}$ uniformly in $j$. After extension and extraction the limit $w$ has zero trace on the base, and the integrals of $G$ converge by the Lipschitz bound and strong $L^1$ convergence. On every $U\Subset Q$ we test
\[
 H_j(x,\nabla w_j)\ge H_j^0(\nabla w_j)
 \ge \nabla w_j\cdot Z-(H_j^0)^*(Z)
\]
with bounded smooth vector fields $Z$ on $U$. The conjugates converge locally uniformly by the common superlinear lower bound. Taking the supremum after passage to the limit and exhausting $Q$ yields $\int_Q|\nabla w|^p/p\le\liminf_j\int_{Q_j} H_j(x,\nabla w_j)$, so $w\in X_p(Q)$, by Poincar\'e applied first to truncations.

Conversely, we restrict a test function smooth in a neighborhood of $\overline Q$ and vanishing on the base to $Q_j$. The two spatial cutoffs contribute at most $O(\Lambda_j r_j^2)$ on this test function. Such test functions are dense in $X_u(Q)$ for $1<u<\infty$. We contract the argument slightly toward the midpoint of the base. The contracted closure lies in the interior except on the relative interior of the base, where odd extension across the base line is available. Mollification with a radial kernel then preserves the trace. Convergence of the contractions in $W^{1,u}(Q)$ follows by applying them to a Sobolev extension, which completes the approximation argument. The same argument for each fixed integrand and its own growth exponent proves continuity in the cap. By compactness the values converge uniformly.

For $1<q<p$ we choose $G_l$ by smoothing and truncating $v^{q-1}$ at both ends of the positive half-line and then integrating from zero. We take the derivative of $G_l$ equal to a positive constant near zero and on the negative half-line. We may arrange $G_l(v)\to v^q/q$ locally uniformly for $v\ge0$, with $0\le G_l(v)\le C_q(v+v^q)$ there. Set $G_l(v)=v$ if $q=1$. With the power gradient, Poincar\'e and $q<p$ bound the nonnegative maximizers in $W^{1,p}$ independently of $l$ and $Q$. The extensions are precompact in $L^q$ and the growth bound gives uniform integrability of the lower-order terms. The same lower semicontinuity and smooth test functions as above yield the second convergence in
\[
       \mathfrak s\Phi_{j,G_l}\ \xrightarrow[j\to\infty]{}\ \mathfrak s\Phi_{G_l}
          \ \xrightarrow[l\to\infty]{}\ F_{p,q},
\]
both limits being uniform on $\mathcal C$, the first for each fixed $l$.

\paragraph{Excluding maximizers on the cutoff boundaries.}
For $q<p$ we write $\omega=\omega_\tau$, $U=\mathcal R^{\omega-1}$ and $U_{j,l}=K^{\omega-1}\mathfrak s\Phi_{j,G_l}/S^\omega$. If $\mathcal B\ne\varnothing$ we choose $4\eta=\max_{\mathcal C} U-\max_{\mathcal B} U>0$. The factor $K^{\omega-1}/S^\omega$ is bounded on $\mathcal C$. We choose $l_0$ so that for every $l\ge l_0$ the change from $F_{p,q}$ to $\mathfrak s\Phi_{G_l}$ alters $U$ by less than $\eta/2$ uniformly. For each such $l$ we choose $j_0(l)$ so that replacing $\Phi_{G_l}$ by $\Phi_{j,G_l}$ changes the value by less than another $\eta/2$. Then
\[
 \max_{\mathcal C}U_{j,l}-\max_{\mathcal B}U_{j,l}\ge2\eta,\qquad j\ge j_0(l).
\]
The regularized maximum is attained by compactness, and the preceding argument for the assigned angles still applies. In the following variations $j,l$ and a maximizing cap are fixed.

\subsection{Regularity at the cap vertices}

\paragraph{Mixed corners.}
Write $G=G_l$. A maximizing function $w$ solves $-\operatorname{div}D_zH_j(x,\nabla w)=G'(w)$ and satisfies $\partial_\nu w=0$ on free edges by isotropy. The flux satisfies \cite[Theorems 1.1--1.3]{Antonini} with growth factor $a(t)=1$, since its gradient derivative has eigenvalues in $[\ell_j,\Lambda_j]$ and $|D_xD_zH_j(x,z)|\le C_j|z|$. Thus the gradient is locally H\"older continuous in the interior and up to each open edge. Smoothness there follows by elliptic regularity.

At either mixed corner of angle $\varpi<\pi$ the operator is $-\Lambda_j\Delta$. For $1/2<\zeta<\min(1,\pi/(2\varpi))$, even reflection across the Neumann ray and comparison with $Cr^\zeta\cos(\ell\theta)$, $\zeta<\ell<\pi/(2\varpi)$, give $w=O(r^\zeta)$. Here $\theta$ is measured from the reflection axis and $C$ dominates the bounded outer trace and forcing. Thus $G'(w)$ is constant near the tip. The comparison follows by testing with the positive part of the difference, since the even extension solves the equation weakly on the doubled sector and the comparison function has vanishing flux integral on circles shrinking to the tip. On rescaled annuli we reflect evenly at the Neumann edge. At the Dirichlet edge we subtract $-G'(0)\operatorname{dist}(x,A_0B_0)^2/(2\Lambda_j)$, using distance to the base line, and reflect the harmonic remainder oddly. Interior estimates give $|\nabla w|=O(r^{\zeta-1})$, $|D^2w|=O(r^{\zeta-2})$.

\paragraph{Free corners.}\label{par:neumann-sector}
At a Neumann--Neumann corner $Z$ we prove that $\nabla w$ tends to zero. The proof is local and also applies to the modified triangles in Section~\ref{sec:leg-comparison}. We take a small sector $U=Q\cap B_R(Z)$ of angle less than $\pi$ bounded by two straight Neumann edges and an outer arc $\Sigma$. Fix the source $F_0(x)=G'(w(x))$. The restriction of $w$ is the unique minimizer of
\[
        \int_U \big(H_j(x,\nabla v)-F_0(x)v\big),
        \qquad v\in H^1(U),\quad v|_\Sigma=w|_\Sigma .
\]
Tests vanishing on $\Sigma$ extend by zero across the arc, and this functional is strictly convex. The argument through the vanishing of the gradient also applies with any bounded source of either sign.

Round $Z$ inward by a smooth convex curve tangent to the rays and unchanged outside $B_\rho(Z)$, obtaining $U_\rho$. We use the same outer trace and homogeneous Neumann data elsewhere. Extend $F_0$ by zero and convolve it with smooth mollifiers of radius $\rho$. The resulting $F_\rho$ are smooth on a neighborhood of $\overline U$, uniformly bounded, and converge in $L^2(U)$ to $F_0$. We restrict them to $U_\rho$. Write $w_\rho$ for the unique minimizer on $U_\rho$ with this source. The domains have a common outer collar, a uniform cone condition and a uniform Poincar\'e inequality for functions vanishing on $\Sigma$, by the same extension argument as above. Comparison with $w|_{U_\rho}$ bounds $w_\rho$ in $H^1$ uniformly in $\rho$. A weak limit after extension has the prescribed trace on $\Sigma$. Strong $L^2$ convergence passes the source term, interior exhaustion gives the lower energy bound, and the competitor $w|_{U_\rho}$ gives the reverse bound. Since the solution with the prescribed source is unique, the limit is $w$.

For each fixed $\rho$ the solution is smooth up to the rounded boundary away from $\Sigma$, by the preceding local regularity and smooth data. We multiply $w_\rho$ by a fixed radial cutoff equal to one on $B_{R/3}(Z)$ and zero outside $B_{2R/3}(Z)$. For $\rho<R/3$ the product $v$ has zero normal derivative, since the cutoff is constant on the rounded part and radial on the rays. Put $A_\rho=D^2_{zz}H_j(x,\nabla w_\rho)$. The equation, the spatial derivative bound and the cutoff derivatives give $\|A_\rho:D^2v\|_2\le C_j(1+\|w_\rho\|_{H^1(U_\rho)})$, independently of $\rho$. In two dimensions $|I-\xi A_\rho|_{\rm F}\le\rho_j<1$ for $\xi=\operatorname{tr}A_\rho/|A_\rho|_{\rm F}^2$, by fixed ellipticity. The boundary identity for $\partial_\nu v=0$ on the convex sector with rounded tip gives $\int_{U_\rho}[(\Delta v)^2-|D^2v|^2]=\int_{\partial U_\rho}{\rm curvature}\,|\partial_\tau v|^2\ge0$. The cutoff vanishes near both ends of $\Sigma$. Consequently,
\[
 \|D^2v\|_2\le\|\Delta v\|_2
 \le\rho_j\|D^2v\|_2+C_j\|A_\rho:D^2v\|_2 .
\]
The uniform bound and interior exhaustion give $w\in H^2(U\cap B_{R/3}(Z))$. The estimate depends on the local sector, the $H^1$ norm of $w$, the bounded source, ellipticity and the spatial derivative bound.

Set $x_0=Z$. On a rescaled annular sector about this corner, the $L^2$ norm of the derivative of the vector field $\nabla w(x_0+r\,\cdot)$ tends to zero by square integrability of $D^2w$ in two dimensions. Its traces have zero normal component on two nonparallel rays. Poincar\'e and the trace estimate on the fixed annular sector therefore force the field to tend to zero in $W^{1,2}$ there, hence in each finite $L^u$.

The convergence is uniform on a smaller annular sector. To see this, we evenly reflect $w$ on patches meeting a flat Neumann ray, reflecting the spatial scalar coefficients as well. In scaled coordinates $v_r=(w(x_0+r y)-w(x_0))/r$ (a mean value can equally be subtracted), the gradient components satisfy a divergence-form uniformly elliptic equation with divergence data bounded in $L^u$ by $C_j r(1+\|\nabla v_r\|_{L^u})$. Differentiating the rescaled equation writes the bounded right side times $r$ as one component of the divergence data, and the differentiated spatial flux coefficient is bounded by $C_j r|\nabla v_r|$. For the reflected Lipschitz coefficients this is proved with difference quotients. The local boundedness estimate for a scalar divergence equation with divergence data in $L^u$, $u>2$, bounds each component's supremum by its $L^2$ norm plus the $L^u$ norm of that data on a larger patch. The assertion follows by a finite covering. Consequently, $H_j(x,\nabla w)=\Lambda_j|\nabla w|^2/2$ in a neighborhood of this corner, with the corresponding linear flux.

For the resulting Poisson equation on a sector of angle $\varpi$, let $o(R)$ denote the oscillation of $w$ up to radius $R$. We subtract the solution for its bounded forcing with zero outer value and Neumann conditions on the rays. The radial barrier $C(R^2-r^2)$ bounds the subtracted term by $CR^2$. The harmonic remainder has a cosine expansion with first positive exponent $\mu=\pi/\varpi>1$. Bounding the coefficients by the oscillation of its outer trace and summing the geometric series gives $o(\theta R)\le C\theta^\mu o(R)+C R^2$ for $0<\theta\le1/2$. We choose $1<1+\gamma_*<\min(2,\mu)$ and $C\theta^\mu<\theta^{1+\gamma_*}/2$. Iteration gives $o(R)=O(R^{1+\gamma_*})$. On rescaled annuli, Poisson estimates after even reflection give $|\nabla w|=O(r^{\gamma_*})$ and $|D^2w|=O(r^{\gamma_*-1})$ since the bounded gradient makes $G'(w)$ Lipschitz.

\subsection{Second variation at a maximizing cap}

\paragraph{A fixed extension of the maximizing function.}
Suppose the free chain, oriented counterclockwise, has successive vertices
$B_0=Z_0,Z_1,\ldots,Z_m,Z_{m+1}=A_0$ with $m\ge2$. Flat vertices are not counted. We move $Z_i$ to $Z_i+\varepsilon v_i$ with arbitrary $v_1,\ldots,v_m\in\mathbb R^2$ and $v_0=v_{m+1}=0$. The resulting $Q_\varepsilon$ is strictly convex at each vertex for small $|\varepsilon|$. We assign its actual base angles. All cutoff inequalities remain strict, so this is an admissible variation in both directions. On each edge let $V$ interpolate the velocities affinely.

We extend $w$ evenly across every open free edge, which gives a $C^2$ extension locally across the edge since $w_\nu=w_{t\nu}=0$ there, with $t$ the unit tangent. At a fixed endpoint the moving flank stays within the union of the old sector and a narrow reflected strip about the Neumann ray. The extension has finite energy there by $\int_0^\rho r^{2\zeta-1}\,dr<\infty$, and its base trace is unchanged.

At a moving vertex $Z$ of angle $\varpi$ we take two exterior angular strips adjacent to its rays, each of width less than $\min(\varpi,2\pi-\varpi)/4$. In each strip we multiply the even reflection of $w-w(Z)$ by a smooth angular cutoff equal to one on the inner third and zero on the outer third. Extend by zero on the rest of the exterior sector and add $w(Z)$. These definitions agree with the edge reflections on narrower collars, which can be chosen to overlap the vertex neighborhoods only there. Since the first and second spatial derivatives of the cutoffs are $O(r^{-1})$ and $O(r^{-2})$, the extension $\widetilde w$ satisfies
\[
 |\widetilde w-w(Z)|+r|\nabla\widetilde w|+r^2|D^2\widetilde w|
       \le C r^{1+\gamma_*}
\]
throughout the punctured neighborhood. It is $C^1$ at $Z$ with zero gradient, and belongs to $X_2(Q_\varepsilon)$ for all sufficiently small $|\varepsilon|$.

Write $S(\varepsilon)=|Q_\varepsilon|$ and let $K(\varepsilon)$ be the weight at the new angles. For
\[
 T(\varepsilon)=\mathfrak s\int_{Q_\varepsilon}
       \big(G(\widetilde w)-H_j(x,\nabla\widetilde w)\big),\qquad
 \mathcal L(\varepsilon)=
      \log\big(K(\varepsilon)^{\omega-1}T(\varepsilon)/S(\varepsilon)^\omega\big)
\]
we have $T(0)=\mathfrak s\Phi_{j,G}(Q)>0$. The integral is continuous, and $\mathcal L$ has a local maximum at zero since the extension is an admissible test function with equality there.

\paragraph{Differentiation through the vertices.}
Unmarked quantities and primes below denote values and derivatives at zero. Put
\[
 c_*=\omega T/S,\qquad I(\varepsilon)=T(\varepsilon)-c_*S(\varepsilon),
 \qquad f=\mathfrak s\big[G(\widetilde w)-H_j(x,\nabla\widetilde w)\big]-c_* .
\]
On each free edge $e$ let $t$ be the counterclockwise unit tangent and $\nu=\mathsf R t$, where $\mathsf R$ denotes clockwise rotation by $\pi/2$, and set $V_t=V\cdot t$, $V_\nu=V\cdot\nu$. The change in the integral of $f$ is
\begin{equation}\label{eq:cap-sweep}
 I(\varepsilon)-I(0)=\int_0^\varepsilon\sum_e\int_e
  f(x+\xi V(x))\,V(x)\cdot(\nu+\xi\mathsf R\,\partial_t V(x))
       \,d\ell\,d\xi .
\end{equation}
For smooth densities this follows by differentiating on a triangulation transported affinely, using the divergence theorem and canceling the two contributions on each internal edge. The vector factor in parentheses is the outward normal times the arclength ratio. Continuous densities follow by uniform approximation on the swept region. For the present $f$ one can first cut off at the two fixed tips, then remove the cutoffs by dominated convergence. At each such tip $r$ and $|x+\xi V(x)-Z_i|$ are comparable because $V=O(r)$, and
\[
 f=O(1+r^{2\zeta-2}),\qquad |\nabla f|=O(1+r^{2\zeta-3}).
\]
Both the edge integrand of \eqref{eq:cap-sweep} and its $\xi$ derivative for the original density are $O(r+r^{2\zeta-1})$.

At each moving tip $Z$ the extension gives, with $\delta=\min(1,2\gamma_*)>0$,
\[
 |f(x)-f(Z)|\le C r^\delta,\qquad |\nabla f(x)|\le C r^{\delta-1}.
\]
The difference quotient of $f(x+\xi V(x))$ at $\xi=0$ is bounded by $C r^{\delta-1}$ uniformly for bounded velocities. For $r>2|\xi|\|V\|_\infty$ we use the gradient bound on the segment. Otherwise, we compare both values with $f(Z)$, obtaining $O(|\xi|^{\delta-1})=O(r^{\delta-1})$. These integrable estimates justify differentiation twice at zero. They also apply along convergent sequences of unit velocity vectors, giving a second-order expansion with remainder $o(\sum_i|\varepsilon v_i|^2)$ for arbitrary small vertex displacements by compactness of the unit sphere.

The first derivative and stationarity give
\begin{equation}\label{eq:cap-moment}
 I'=\sum_e\int_e f V_\nu=-(\omega-1)T K'/K.
\end{equation}
Differentiating the edge integral gives
\[
 I''=\sum_e\int_e
 \Big((\partial_t f\, V_t+\partial_\nu f\, V_\nu)V_\nu+
       f(V_\nu\partial_t V_t-V_t\partial_t V_\nu)\Big).
\]
Integration by parts in the first tangential term yields
\begin{equation}\label{eq:cap-second}
 I''=\sum_e\left([fV_tV_\nu]_{\partial e}
    -2\int_e fV_t\partial_t V_\nu+\int_e(\partial_\nu f)V_\nu^2\right).
\end{equation}
Each bracket is the terminal value minus the initial value. At a fixed tip its contribution is $O(r^2+r^{2\zeta})\to0$. At $Z_i$ the incoming and outgoing edges contribute in total
\[
 \big(\mathfrak s G(w(Z_i))-c_*\big)
 \big[(v_i\cdot t_-)(v_i\cdot\nu_-)
       -(v_i\cdot t_+)(v_i\cdot\nu_+)\big].
\]
Here the subscripts $-,+$ refer to the incoming and outgoing edges. The corresponding symmetric matrix has trace zero because each tangent is orthogonal to its normal.

\paragraph{Sign of the second variation.}
On each open free edge, isotropy and $w_\nu=w_{t\nu}=0$ give
$\partial_\nu f=-\mathfrak s\,\partial_\nu^x H_j(x,\nabla w)\ge0$
by \eqref{eq:normal-reg}. For the middle term of \eqref{eq:cap-second} let $\eta_i$ be affine on the two edges incident at $Z_i$, one there and zero at their opposite endpoints. Taking only $v_i$ nonzero in \eqref{eq:cap-moment} gives
\[
 \sum_{e\ni Z_i}\nu_e\int_e f\eta_i
       =-(\omega-1)(T/K)\nabla_{Z_i}K .
\]
Only $Z_1$ and $Z_m$ affect the base angles, and at each of these vertices the right side is parallel to the corresponding flank normal. The incident normals are linearly independent. Hence both endpoint moments vanish on every edge joining two moving vertices, including the single such edge for $m=2$. On these edges $\int_e f V_t=0$ and $\partial_t V_\nu$ is constant. On a flank, $V=\eta_i v_i$, and its middle term is
\[
 -2(\partial_t\eta_i)\left(\int_e f\eta_i\right)
      (v_i\cdot t_e)(v_i\cdot\nu_e),
\]
again a quadratic form of trace zero in the two coordinates of $v_i$.

Write $X=S'/S$, $Y=K'/K$. Since $T'/T=\omega X-(\omega-1)Y$, differentiation gives
\begin{equation}\label{eq:stability-log-variation}
 \mathcal L''=I''/T+(\omega-1)K''/K-\omega(\omega-1)(X-Y)^2 .
\end{equation}
The angle Hessian of $K$ contributes a nonnegative form in the two angle derivatives. Each remaining term of $K''$ is a first partial derivative times the second variation of one angle, a constant plus a signed argument of its flank vector. The argument is harmonic away from zero, so this second variation acts on a single end vertex and has trace zero.

Consequently, the sum of the first two terms of \eqref{eq:stability-log-variation} is a nonnegative quadratic form plus $\sum_{i=1}^m v_i^\top M_i v_i$, where each $M_i$ is a symmetric traceless $2\times2$ matrix. After summing all contributions to each $M_i$, we choose an eigenvector with nonnegative eigenvalue in its coordinate plane. Their direct sum has dimension $m$, and imposing the single linear condition $X=Y$ leaves dimension at least $m-1>0$. We choose a nonzero $V$ in that intersection, so $\mathcal L''\ge0$.

\paragraph{Strict improvement by varying the function.}
We replace $\widetilde w$ by $\widetilde w+\xi v$, where $v$ is a smooth test function supported in a neighborhood of a compact subinterval of one open free edge, disjoint from all other edges. In the resulting function $\mathcal L(\varepsilon,\xi)$ the first derivative in $\xi$ vanishes at $(0,0)$ by the weak equation. All terms involving the change of function are integrated away from the corners, so they admit ordinary differentiation. Using \eqref{eq:cap-sweep} and the zero normal flux gives
\[
 \partial_{\varepsilon\xi}\mathcal L(0,0)
      =\frac{\mathfrak s}{T} B(V,v),\qquad
 B(V,v)=\sum_e\int_e V_\nu
     \left[G'(w)v-b_t\partial_t v\right],\qquad
 b_t=D_z H_j(x,\nabla w)\cdot t .
\]
If this vanishes for every such test function, integration by parts gives
$\partial_t(V_\nu b_t)=-G'(w)V_\nu$ on every open free edge. The product tends to zero at a moving tip by $\nabla w\to0$, and at a fixed tip by $V_\nu b_t=O(r^\zeta)$, and it also vanishes at any interior zero of $V_\nu$. At least one edge has $V_\nu\not\equiv0$ by independence of incident normals. Integration over a maximal interval of strict sign on this edge contradicts $G'(w)>0$. We choose a test function with $B(V,v)\ne0$. Along $\xi=\lambda\varepsilon$ the second derivative at zero is
\[
 \mathcal L'' + 2\lambda\mathfrak s\,B(V,v)/T+O(\lambda^2)>0
\]
for sufficiently small $\lambda$ of the appropriate sign, which contradicts maximality and excludes all $m\ge2$.

\paragraph{Limits of the maxima.}
For each $l\ge l_0$ and $j\ge j_0(l)$ the maximum of $U_{j,l}$ on $\mathcal C$ is therefore attained in $\mathcal T$. Passing to the limit first in $j$ and then in $l$ preserves equality of the maxima, since each change of maximum on either set is bounded by the uniform error. Taking the positive $(\omega-1)$-st root proves \eqref{eq:cap-reduction} for $q<p$.

\paragraph{Compactness of the minimizers.}
Let $(p_j,q_j)\to(p,q)$ with $1<p_-\le p_j\le p_+<\infty$ and $1\le q_j\le p_j$. We choose $1<r<\min(p,2)$ with $2r/(2-r)>2p+\delta$ for some $\delta>0$. Such an $r$ exists since $p>1$. Eventually $r<p_j$, and bounded $W^{1,r}$ extensions are locally precompact in $L^{2p+\delta}$, so the $q_j$-masses pass to the limit on bounded sets converging in measure. For the energy lower bound, integrate
\[
 |z|^{p_j}/p_j\ge z\cdot Z-|Z|^{p_j'}/p_j'
\]
on compact interior subdomains, pass to the limit, take the supremum over smooth bounded vector fields $Z$ and exhaust the interior.

On the compact families of caps considered above, smooth test functions bound the energies of the positive minimizers normalized in $L^q$. H\"older's inequality and the Poincar\'e inequality with exponent $r$ bound their $W^{1,r}$ extensions. The limit has zero trace on the base, and the lower bound and the upper bound obtained with smooth test functions give convergence of the mixed constants. The same proof uses zero extensions and interior test functions on fixed Dirichlet polygons and on convex domains with nondegenerate convex limit. Compact interior sets are eventually inside, and the limit vanishes off the limiting closure, hence has zero trace by the characterization of $W^{1,p}_0$ by zero extension on Lipschitz domains. By uniqueness the limit is the normalized positive minimizer. On converging nondegenerate triangles at fixed $p$, affine identification gives weak $W^{1,p}$ convergence and convergence of gradient norms, hence strong convergence.

We also have $C^1$ convergence on compact interior patches and, after alignment, on smaller patches meeting just one open edge of fixed boundary type, away from the vertices. Reflect evenly at Neumann edges and oddly at Dirichlet edges, with the same convention for the source. Since $2(p-1)<2p+\delta$, we can fix $d>2$ so close to two that $d(p_j-1)<2p+\delta$ for all large $j$. Before reflection the source is $s_{p_j,q_j}(Q_j)u_j^{q_j-1}$ in the mixed problem. For the Dirichlet problem we use the corresponding Dirichlet quotient in place of $s_{p_j,q_j}(Q_j)$. The quotients are bounded by convergence of the minima, and $|u_j|^{d(q_j-1)}\le1+|u_j|^{2p+\delta}$, with the source power interpreted as one for $q_j=1$. This gives a common $L^d$ bound. To apply \cite[Theorem~1.1]{Antonini} we take $a(t)=t^{p_j-2}$, $i_a=p_--2>-1$, $s_a=p_+-2$ and $B(t)=t^{p_j}/p_j$. The flux derivative divided by $a$ has eigenvalues $1,p_j-1$, so in dimension two \cite[(1.9)]{Antonini} allows $\lambda=\min(1,p_--1)$ and $\Lambda=4\max(1,p_+-1)$. Spatial independence gives $\alpha=\Lambda_h=1$. The energy and $L^1$ bounds thus give uniform $C^{1,\beta}$ bounds on smaller patches, yielding the convergence even as $q_j\to1$.

On an edge patch the reflection is a weak solution on a full ball. For odd reflection we subtract the reflected test function from the original one to get zero trace, and for even reflection we add the test functions. The bounds for the reflected energy and source are increased by fixed factors only.

For $q\uparrow p$ we compare $\mathcal R$ itself, with $\mathcal C$, $K$ and $\tau$ fixed. The preceding compactness gives $s_{p,q_i}(Q_i)\to s_{p,p}(Q)$ whenever $Q_i\to Q$ and $q_i\uparrow p$. Positivity and compactness give uniform convergence of $\mathcal R$ to its value at $q=p$. If the gap between the maxima on $\mathcal C$ and $\mathcal B$ at $q=p$ is $4\eta>0$, the gap for $q<p$ is at least $2\eta$ as soon as the uniform error is below $\eta$. Applying \eqref{eq:cap-reduction} separately at each such $q$ and passing to the limit gives the same conclusion at $q=p$.

\subsection{Supporting inequalities and rigidity for caps}
\begin{proof}[Proof for convex cells in Proposition~\ref{prop:allcap-support} and Lemma~\ref{lem:cap-transfer}]
We use $\tau=1$ and let $K$ depend on the assigned angles through $h=\pi-\widehat\alpha-\widehat\beta$. For the lemma we take $K=h-b$ on $h>b$. For the proposition we use $q=1$, $d=1+p'/2$ and
\[
 K=(h/2)^{d/(d-1)}L(h)^{-1/(d-1)},\qquad
 (K/J)^{d-1}=(h/2)^d F(Q)/(S^d L(h)).
\]
Both functions increase strictly with $h$ and are convex. For the second, $d/h>L'/L$ and $K=L(h)\,[h/(2L(h))]^{d/(d-1)}$ is the perspective of a convex power evaluated on an affine pair.

For the lemma, positivity suffices at $h\le b$, and the fiber bounds send $K/J$ uniformly to zero as $h\downarrow b$. For the proposition, \eqref{eq:cap-cone} bounds $(K/J)^{d-1}$ by $L_s h/L(h)$ as $h\downarrow0$. Away from these lower endpoints the fiber bounds give $K/J=O(S)$ uniformly, which also tends to zero as $h\uparrow\pi$. Thus for each vertex bound we may cut off both ends of the angle range and small areas, keeping all excluded values strictly below a fixed positive triangular test function. Equation~\eqref{eq:cap-reduction} proves both comparisons since the vertex bound was arbitrary.

Suppose equality among triangles holds only for the isosceles triangle of opening $h_*$. For any cap attaining equality, we choose the vertex bound large enough to include it and the cutoffs as above. Its assigned angles equal its base angles. On the same compact family let $K$ vary to $K+\delta$ and $\tau$ vary near one. Both signs of each perturbation preserve positivity and the gap at the cutoffs by uniform continuity, and the angle derivatives of the weight do not change. The maxima still agree by \eqref{eq:cap-reduction}.

At $(\delta,\tau)=(0,1)$ the logarithm of the triangular maximum has partial derivatives equal to those of the logarithmic ratio at its unique maximizing triangle. To see this, bound each change of maximum between the changes of the logarithmic ratio at the old and new maximizing triangles. By compactness the new maximizing triangles converge to the unique maximizer at $(0,1)$, and the partial derivatives are continuous. For a fixed cap attaining equality at $(0,1)$, the logarithm of its ratio is bounded above by the logarithm of the maximum over triangles, with equality at $(0,1)$. Its two partial derivatives therefore agree with those of the triangle. They are
\[
         1/K(h),\qquad \log S-\log J .
\]
The first forces $h=h_*$ by strict increase of $K$, so $J$ has the same value for the cap and the triangle. The second gives $S=\frac14\cot(h_*/2)$, the maximal area at that opening, which forces the cap and its enclosing triangle to coincide with the isosceles triangle.
\end{proof}

\subsection{From the cell bound to the Dirichlet inequality}

The partition in \cite[Lemma~4.3 and Proposition~4.9]{Wang} uses both area and the mass of the extremal. Lemma~\ref{partition} uses only the polygon and $b$. The mass enters when we sum the energies.

\begin{proof}[Polygonal assertion of Lemma~\ref{lem:cap-transfer}]
Lemma~\ref{partition} gives convex cells $V$ of positive area, each with a base on $\partial P$ and opening
$g\ge b+(2\pi-kb)|V|/A$, since $(k-1)b<\pi$. Each chosen base is a whole side of its cell and can be a subsegment of a side of $P$. For $u\in W^{1,p}_0(P)$, restriction of a $C_c^\infty(P)$ approximation to each cell gives $u|_V\in X_p(V)$ for that base. Put $z_V=|V|^{-1}\int_V|u|^q$. Applying the cap bound to the restrictions separately, without requiring the cell minimizers to agree across the cuts, gives
\[
 \int_P |\nabla u|^p\ge
   \left(\frac{m(2\pi-kb)}A\right)^{p/2}
       \sum_V |V|z_V^{p/q}
 \ge \left(\frac{m(2\pi-kb)}A\right)^{p/2}
        A^{1-p/q}\left(\int_P|u|^q\right)^{p/q}.
\]
The last step is Jensen's inequality, an identity at $q=p$. For $R_n$, we divide the polygon into the $n$ triangles from its center. The normalized mixed minimizer is symmetric in the bisector by uniqueness. Its rotated copies have identical traces on shared rays, including the last interface when $n$ is odd, and hence glue to a function of $W_0^{1,p}(R_n)$. They have equal $z_V$ and attain the stated constant, which proves \eqref{eq:angular-side-gap}.

Equality with $R_n$ forces $k=n$. Since the positive global minimizer has positive mass in each cell, equality must hold both in the support comparison and in the angle bound on every cell. Under unique triangular contact each cell is isosceles of opening $\omega_n$ and area $A/n$, so there are $n$ cells. An open free side cannot contain an exterior boundary segment, since even reflection and the strong minimum principle give positivity across the open side. Hence the $n$ bases cover the $n$ sides of the polygon, and each base lies in just one side. Each side is therefore an entire base. At a polygon vertex the two adjacent base angles have sum $\pi-\omega_n$ and disjoint interiors, so the interior angle is at least $\pi-\omega_n$. These bounds sum to $(n-2)\pi$, forcing equality at every vertex. The equal base lengths and equal angles give regularity.
\end{proof}

\section{Regularization and angle derivatives on triangles}\label{sec:triangle-derivatives}
For $1\le q<p$ we regularize the mixed problem on triangles with Dirichlet base $D_0$, two Neumann sides and both base angles at most $\pi/2$. The angle derivative will be taken on the half of an isosceles triangle of altitude one,
\[
 K_t=\{(X,Y):0<X<1,\ 0<Y<tX\},\qquad t=\tan x,\quad 0<x<\pi/2.
\]
Its Dirichlet side is $X=1$ and its base angles are $\pi/2$ and $\pi/2-x$. The two rays are the sloping side $B$ and the horizontal median $M$.

At fixed $p,q$ the bounds \eqref{eq:angular-bounds}, the comparison and coercivity estimates \eqref{eq:angular-comparison}--\eqref{eq:angular-coercivity}, and convergence in \eqref{eq:angular-limit} hold uniformly on compact families of nondegenerate triangles of this kind. For $K_t$ we take $x$ in compact subintervals of $(0,\pi/2)$. We derive corner expansions at fixed regularization on each triangle. Their decay exponents depend on the angles.

Write $\mathcal H=X_2(T)$ for the $H^1$ space with zero trace on the base. For a radial energy $H$ with radial derivative $h$, we put $a=DH$, $g=|\nabla w|$, $\mathbf A_0=a(\nabla w)$ and $A=Da(\nabla w)$. We also write $H(g)$ for the radial profile.

For $p\ne2$ the equation degenerates at the critical points of $w$. We therefore differentiate in the opening for uniformly elliptic approximations and pass to the limit in \eqref{eq:angular-limit}.

\subsection{Regularized source and flux}
We take two fixed large constants $R_0,K_0$, chosen below in this order. For $0<\delta<1/4$ we choose a smooth cutoff $0\le\chi_\delta\le1$, equal to one on $[\delta,R_0]$, zero on $[0,\delta/2]$ and on $[2R_0,\infty)$. Put
\[
 f(w)=(2\delta)^{q-1}
 \exp\left((q-1)\int_\delta^w \frac{\chi_\delta(r)}{r+\delta}\,dr\right)
 \quad(w\ge0),\qquad G(w)=\int_0^w f(r)\,dr ,
\]
extending $f$ constantly to negative arguments. For $q=1$ this means $f\equiv1$. The function $f$ is smooth, positive, bounded and nondecreasing. For $W=w+\delta$, $w\ge0$, it obeys $0\le W f'(w)\le(q-1)f(w)$. On $0\le w\le R_0$ we have $W^{q-1}\le f(w)\le 2^{q-1}W^{q-1}$, with $f(w)=W^{q-1}$ for $w\ge\delta$ in this range.

Set $\epsilon=\delta$. We choose a smooth $d_\epsilon$ between $\min(1,p-1)$ and $\max(1,p-1)$, equal to $1$ on $[0,\epsilon]$ and $[2K_0,\infty)$ and to $p-1$ on $[2\epsilon,K_0]$. Define
\[
 h(g)=(2\epsilon)^{p-1}
  \exp\left(\int_{2\epsilon}^g d_\epsilon(r)\,\frac{dr}{r}\right),
 \qquad H(\zeta)=\int_0^{|\zeta|}h(r)\,dr,\qquad h(0)=0.
\]
Then $h(g)=g^{p-1}$ for $2\epsilon\le g\le K_0$. The Hessian eigenvalues $h'(g)=d_\epsilon(g)h(g)/g$ and $h(g)/g$ are bounded between positive constants for each fixed smoothing. Both are comparable to $\epsilon^{p-2}$ on $0\le g\le2\epsilon$. The energy is exactly quadratic near zero. As $\delta\downarrow0$, $G$ and $H$ converge in $C^1$ on $[0,R_0]$ and $[0,K_0]$ to $w^q/q$ and $g^p/p$, respectively. The ellipticity constants depend on the regularization.

The maximum
\[
             J_\delta=\max_{w\in\mathcal H}\int_T\big(G(w)-H(\nabla w)\big)
\]
exists by coercivity at fixed smoothing, weak lower semicontinuity of the gradient integral and compactness in $L^2$. Its equation is $-\operatorname{div}a(\nabla w)=f(w)$ with the stated mixed conditions. Testing with the negative part and using the strong maximum principle gives positivity in the interior.

\subsection{Regularity at the mixed corners}
At fixed regularization the solution is smooth up to each open edge by local boundary regularity and elliptic bootstrapping, as in Section~\ref{sec:all-caps}. At the vertex between the two Neumann sides the sector estimate on page~\pageref{par:neumann-sector} gives $H^2$ regularity and vanishing gradient.

We consider a mixed corner, translated to the origin, of angle $\omega<\pi/2$. Let $U$ be the intersection with a small disk, $R$ reflection across the base line, and $\widetilde U$ the sector obtained by adjoining $RU$ across that line. On $U$ we put $\widetilde w=w$ and $\widetilde f=f(w)$. On $RU$ set
\[
 \widetilde w(Rz)=-w(z),\qquad
 \widetilde f(Rz)=-f(w(z)).
\]
The two traces agree by the Dirichlet condition, so $\widetilde w\in H^1(\widetilde U)$. For any $\phi\in H^1(\widetilde U)$ vanishing on the outer arc, $\phi-\phi\circ R$ on $U$ vanishes on the base and extends by zero beyond the arc. Since $a(-R\zeta)=-R\,a(\zeta)$, changing variables on $RU$ gives
\[
 \int_{\widetilde U}a(\nabla\widetilde w)\cdot\nabla\phi
 =\int_U a(\nabla w)\cdot\nabla(\phi-\phi\circ R)
 =\int_{\widetilde U}\widetilde f\phi.
\]
Both radial sides therefore carry homogeneous Neumann data. The angle is $2\omega<\pi$ and $\widetilde f$ is bounded, even though it may jump across the original base. We apply the Neumann sector estimate with this prescribed right side. The estimate on the sector with rounded corners gives $\widetilde w\in H^2$ near the vertex and the annular estimate gives $\nabla\widetilde w\to0$. At a right mixed corner, even reflection across the Neumann ray instead gives a half disk with zero Dirichlet trace on its diameter. Here the test function is $\phi+\phi\circ R$ for reflection $R$ across that ray, and the extended source is $f$ of the extended solution. Flat boundary regularity applies. We conclude that $w\in H^2(T)$ with continuous gradient on $\overline T$.

Where the gradient vanishes at a vertex, the flux is linear in a neighborhood of it and $-k\Delta w=f(w)$ there for a positive constant $k$. For a Neumann corner of angle $\omega$ let $\mu=\pi/\omega$. At a mixed corner of angle $\omega<\pi/2$ we reflect evenly across the free ray to obtain a Dirichlet sector and put $\mu=\pi/(2\omega)$. In both cases for $0<\alpha<\min(1,\mu-1)$,
\[
             |\nabla w|=O(r^\alpha),\qquad |D^2w|=O(r^{\alpha-1}).
\]
In the Neumann case this is the sector oscillation estimate of Section~\ref{sec:all-caps}. In the reflected Dirichlet sector let $m(r)=\sup_{|z|\le r}|w(z)|$. We subtract the solution with the same bounded source and zero trace on the entire sector of radius $r$. Its absolute value is bounded by $Cr^2$ by comparison with $C(r^2-|z|^2)$. The sine expansion of the harmonic remainder starts at exponent $\mu$, giving $m(\vartheta r)\le C\vartheta^\mu m(r)+Cr^2$ for $0<\vartheta<1/2$. Fix $C\vartheta^\mu<\vartheta^{1+\alpha}/2$ and iterate. The resulting bound $m(r)=O(r^{1+\alpha})$ gives the derivative estimates by rescaled Poisson estimates up to the rays, since $f(w)$ is Lipschitz. In particular, the tangential derivative of the flux on each free edge lies in $L^{1+\sigma_0}$ for some $\sigma_0>0$, and it acts continuously on traces of $H^1(T)$, which belong to all finite $L^r$ on the edges.

\subsection{Uniform bounds on the solution and its gradient} We now choose $R_0,K_0$ independently of $\delta$. Write $D$ for a common upper bound on the altitudes and $d$ for inward distance from the base line. Let $L=(2R_0+1)^{q-1}\ge\sup f$. The barrier
\[
             U(d)=\int_0^d h^{-1}(L(D-r))\,dr
\]
has negative flux divergence $L$ and nonnegative outward conormal at the free edges, by the base angle condition. Monotonicity of the flux gives $w\le U$ by testing against $(w-U)_+$. If $K_0>2+(LD)^{1/(p-1)}$, then $U\le D(1+(LD)^{1/(p-1)})$. We choose $R_0$ so large that this last bound is less than $R_0/2$, possible since $q<p$. On the base $g\le h^{-1}(LD)$.

For an interior gradient estimate we consider
\[
       \mathcal P=gh(g)-H(g)+G(w)+\eta w,\qquad 0<\eta\le1.
\]
At a critical point with $g>0$, we take the first coordinate in the gradient direction and write $A_1=h'(g)$, $A_2=h(g)/g$. Then
\[
 w_{11}=-(f+\eta)/A_1,\qquad w_{12}=0,\qquad w_{22}=\eta/A_2.
\]
Differentiating $A:D^2w=-f(w)$ in that direction gives
\[
 A_1 w_{111}+A_2 w_{122}
   =-f'(w)g-A_1' w_{11}^2-A_2'w_{11}w_{22}.
\]
Since $g_{11}=w_{111}$, $g_{22}=w_{122}+w_{22}^2/g$ and $gA_2'=A_1-A_2$, we get
\[
 \begin{aligned}
 A:D^2\mathcal P
 &=A_1^2 w_{11}^2-A_1g A_2'w_{11}w_{22}+A_1A_2w_{22}^2-(f+\eta)f\\
 &=(A_1/A_2)\eta(f+2\eta)>0.
 \end{aligned}
\]
Hence a maximum of $\mathcal P$ at a point where $\nabla w\ne0$ cannot lie in the interior, nor, by even reflection, on an open free edge. The base and corner bounds therefore bound $\mathcal P$ independently of $\delta,K_0$. Since $gh(g)-H(g)$ increases and equals $(1-1/p)g^p+O(\epsilon^p)$ on $[2\epsilon,K_0]$, we may choose $K_0$ so large that
\begin{equation}\label{eq:angular-bounds}
                 0\le w\le R_0/2,\qquad g\le K_0/2 .
\end{equation}
These estimates hold for every solution, with the same $R_0$ and $K_0$.

\subsection{Comparison, uniqueness and coercivity}
We choose $q<\ell<p$ and $0<\theta<1$ so small that $(\ell-1)/(1-\theta)<p-1$. Along affine interpolation in $W^\ell=(w+\delta)^\ell$ one has $\ddot w=-(\ell-1)\dot w^2/W$. Pointwise $g$ along this path is at most the larger endpoint gradient magnitude, by H\"older's inequality in the interpolation formula. For endpoints between $0$ and $R_0$ with gradient at most $K_0$ we obtain, writing $\phi=\dot w$,
\begin{align}
 \frac{d^2}{d\tau^2}(H(\nabla w)-G(w))
 &=\nabla\phi\cdot A\nabla\phi
    -2(\ell-1)\frac{\phi}{W}\mathbf A_0\cdot\nabla\phi \notag\\
 &\quad+\big((\ell-1)gh(g)+(\ell-1)Wf-W^2 f'\big)\frac{\phi^2}{W^2}\notag\\
 &\ge\theta\nabla\phi\cdot A\nabla\phi+
          \frac{\ell-q}{2}\frac{f(w)}{W}\phi^2 .
 \label{eq:angular-comparison}
\end{align}
Indeed, $\mathbf A_0\cdot A^{-1}\mathbf A_0=gh(g)/d_\epsilon(g)$. Completing the square in $(1-\theta)A$ leaves a coefficient of $(\phi/W)^2$ at least
\[
 (\ell-q)Wf+(\ell-1)\left(1-\frac{\ell-1}{(1-\theta)d_\epsilon(g)}\right)gh(g).
\]
For $2\epsilon\le g\le K_0$ the second term is nonnegative since $d_\epsilon=p-1$. If $p\le2$, $d_\epsilon\ge p-1$ also for $g<2\epsilon$. For $p>2$ the possible negative part in that region is bounded by $C\epsilon^p$. Since $Wf\ge\delta^q$ and $\epsilon=\delta$, the desired estimate follows for $C\delta^{p-q}\le(\ell-q)/2$. In the sequel we take $\delta$ small enough for this bound at the chosen $q<p$.

For comparison on a subdomain, let $u,v$ be a subsolution and a supersolution in these ranges with $u\le v$ on its Dirichlet part and $a(\nabla u)\cdot\nu\le0\le a(\nabla v)\cdot\nu$ on the remaining boundary. We interpolate as above from $u$ to $\min(u,v)$. The velocities at both endpoints are negative on $\{u>v\}$ and zero elsewhere. Their negatives are admissible nonnegative test functions. The subsolution inequality gives a nonnegative initial derivative of the integral of $H-G$. The final derivative is nonpositive by the supersolution inequality, since the final function equals $v$ on $\{u>v\}$. Strict convexity forces $u\le v$. Applying comparison in both directions gives uniqueness on $T$.

Let $\mathcal E$ be the polarization on $H^1(T)$ of the quadratic form below. At a solution the term from $\ddot w$ integrates to zero by stationarity. To see this, for bounded $\phi\in\mathcal H$ we add the weak equation tested with $-(\ell-1)\phi^2/W$ to the quadratic form and use \eqref{eq:angular-comparison}. Density gives, for all $\phi\in\mathcal H$,
\begin{equation}\label{eq:angular-coercivity}
 \mathcal E(\phi,\phi):=\int_T\big(\nabla\phi\cdot A\nabla\phi-f'(w)\phi^2\big)
 \ \ge\ \theta\int_T\nabla\phi\cdot A\nabla\phi+
              \frac{\ell-q}{2}\int_T\frac{f(w)}{W}\phi^2 .
\end{equation}
At fixed regularization, Poincar\'e's inequality and ellipticity make $\|\phi\|_{\mathcal E}=\mathcal E(\phi,\phi)^{1/2}$ a norm on $\mathcal H$ equivalent to the $H^1$ norm. At fixed $q<p$ the coefficients $\theta$ and $(\ell-q)/2$ in \eqref{eq:angular-coercivity} are independent of all sufficiently small $\delta$. The norm equivalence can depend on $\delta$. Testing with the negative part gives the mixed maximum principle for $-\operatorname{div}(A\nabla\,\cdot\,)-f'(w)$ also when further Dirichlet conditions are imposed. Nonnegative homogeneous solutions are supersolutions for the principal part because $f'\ge0$, so the strong minimum principle and the boundary point lemma apply on smooth open arcs.

\paragraph{The gradient cone.}
For an apex angle at most $\pi/2$ let $\mathcal K$ be the cone generated by the unit directions from the base endpoints to the apex and the inward base normal. Projection onto the line of either free side preserves this cone, since all the generators have nonnegative scalar products with the corresponding direction toward the apex. Set $E=\nabla w-\Pi_{\mathcal K}\nabla w$. This vector field belongs to $H^1$, vanishes on the base and is tangent to both free sides. Projecting a competitor in the cone onto the free line decreases its distance to a tangent vector. Each derivative $w_i$ solves the homogeneous linearized equation. On a free edge their vector of conormals is normal to the edge since $D^2w\,\nu$ is normal and $A\nu$ is parallel to $\nu$. Consequently, $\sum_i\mathcal E(w_i,E_i)=0$, first with cutoffs near the vertices and then without them by boundedness of $E$ and logarithmic cutoffs of vanishing Dirichlet energy.

The map $I-\Pi_{\mathcal K}$ is firmly nonexpansive. Its increments have squared norm at most their scalar product with the corresponding input increments, by the projection inequality. Passing to directional derivatives and diagonalizing $A$ gives
$\sum_i\nabla E_i\cdot A\nabla E_i\le\sum_i\nabla w_i\cdot A\nabla E_i$ almost everywhere. This follows first in a countable dense set of constant directions by absolute continuity on lines, then in all directions at almost every point. Since $\nabla w\cdot E=|E|^2$, coercivity yields $E=0$. On $K_t$ this gives
\begin{equation}\label{eq:angular-cone}
               \nabla w\in\operatorname{cone}\{(-1,0),(-1,-t)\}.
\end{equation}

\subsection{Differentiation on the reference triangle}
We consider a smooth affine deformation with velocity $V$ preserving the boundary designations and base angle restriction. The bounds \eqref{eq:angular-bounds} give subsequential uniform and weak $H^1$ convergence of the pulled-back solutions. Testing the transformed equation by the difference from the weak limit yields strong $H^1$ convergence by fixed ellipticity and convergence of the coefficients at the limiting gradient. By uniqueness the limit is the solution for the limiting coefficients. In the variational problem for $J_\delta$, using each solution as a test function on the other triangle gives matching upper and lower derivatives,
\begin{equation}\label{eq:angular-variation}
      J_\delta'=\int_T\mathcal S:DV,\qquad
      \mathcal S=(G(w)-H(\nabla w))I+\nabla w\otimes \mathbf A_0.
\end{equation}
The tensor $\mathcal S$ is the energy--momentum tensor of the functional. We have $\mathcal S\in W^{1,1}$ and $\operatorname{div}\mathcal S=0$ by the equation for $w$, so $J_\delta'=\int_{\partial T} V\cdot\mathcal S\nu$.

\paragraph{Material derivative.}
On $K_t$ we set $F_\tau(X,Y)=(X,Y\tan(x+\tau)/t)$, $P_\tau=DF_\tau$, $d_\tau=\det P_\tau$ and $W_\tau=w_{x+\tau}\circ F_\tau$. At $\tau=0$ we have $W_0=w$. Write
\[
 a_\tau(z)=d_\tau P_\tau^{-1}a(P_\tau^{-T}z),\quad
 \mathcal R_\tau(u)[\phi]=
 \int_{K_t}\big(a_\tau(\nabla u)\cdot\nabla\phi-d_\tau f(u)\phi\big).
\]
We subtract $\mathcal R_0(w)=0$ from $\mathcal R_\tau(W_\tau)=0$ and put $u_\theta=w+\theta(W_\tau-w)$ for $0\le\theta\le1$. Then $z_\tau=(W_\tau-w)/\tau$ satisfies
\[
 \int_{K_t}\big(A_\tau\nabla z_\tau\cdot\nabla\phi-V_\tau z_\tau\phi\big)
 =-\frac{\mathcal R_\tau(w)[\phi]-\mathcal R_0(w)[\phi]}{\tau},
\]
where the coefficients are the averages
\[
 A_\tau=\int_0^1 Da_\tau(\nabla u_\theta)\,d\theta,\qquad
 V_\tau=d_\tau\int_0^1 f'(u_\theta)\,d\theta.
\]
The coefficients are uniformly bounded for small $\tau$ at fixed regularization. The matrices have a common ellipticity constant $\lambda_*>0$, and $A_\tau,V_\tau$ converge in measure to $A,f'(w)$. To prove uniform coercivity, we suppose a sequence $\tau_j\to0$ admitted test functions $\phi_j\in\mathcal H$ with $\|\nabla\phi_j\|_2=1$ and limsup of the quadratic forms at most zero. Pass to a weak $H^1$ and strong $L^2$ limit $\phi$. The potential integrals converge. Expanding $\nabla\phi_j=\nabla\phi+\nabla(\phi_j-\phi)$, the cross term vanishes since $A_{\tau_j}\nabla\phi\to A\nabla\phi$ in $L^2$. The lower limit is at least
\[
 \mathcal E(\phi,\phi)+\lambda_*(1-\|\nabla\phi\|_2^2)>0
\]
by \eqref{eq:angular-coercivity}, a contradiction.

The right side converges strongly in $\mathcal H^*$ to $-\partial_\tau\mathcal R_\tau(w)|_{\tau=0}$ by ordinary differentiation at fixed $w$. We have $|\partial_\tau a_\tau(z)|\le C|z|$ and $f$ is bounded. Let $\dot W_0$ solve the limiting equation with form $\mathcal E$. The action of the left hand form on this fixed function converges to $\mathcal E(\dot W_0,\cdot)$ in $\mathcal H^*$, since $(A_\tau-A)\nabla\dot W_0$ and $(V_\tau-f'(w))\dot W_0$ tend to zero in $L^2$. Subtraction and testing with $z_\tau-\dot W_0$ now give strong convergence in $\mathcal H$.

At any nearby parameter $\tau$ the same difference argument gives
\[
 \int_{K_t}\!\big(Da_\tau(\nabla W_\tau)\nabla\dot W_\tau\cdot\nabla\phi
       -d_\tau f'(W_\tau)\dot W_\tau\phi\big)
 =-\left.\partial_\eta\mathcal R_\eta(W_\tau)[\phi]\right|_{\eta=\tau}.
\]
The coefficients on the left obey the same convergence and coercivity estimates. On the right, strong $H^1$ convergence of $W_\tau$ and the linear growth of $\partial_\eta a_\eta$ give strong convergence in the dual space by uniform integrability of $|\nabla W_\tau|^2$. Testing the difference as above yields $\dot W_\tau\to\dot W_0$ in $\mathcal H$, which proves $C^1$ dependence on the angle in a common chart.

\paragraph{Equation for the Eulerian derivative.}

Write $r$ for distance from the origin and $c_x=\sin x\cos x$. On both rays the gradient cone gives $g=-w_r$ and $\mathbf A_0=-h(g)e_r$. A prime on a function of $r$ denotes differentiation along the ray. Put
\[
 P_i=f(w)-(h(g))'\quad(i=B,M),\qquad
 f_B=rP_B-h(g),\qquad f_M=h(g)-rP_M .
\]
For $V=(0,Y/c_x)$, the Eulerian derivative $v=\dot W_0-V\cdot\nabla w$ belongs to $\mathcal H$ by $H^2$ regularity and tangency of $V$ to the base. We have
\begin{equation}\label{eq:angular-shape}
 \mathcal E(v,\phi)=\int_B f_B\phi\quad(\phi\in\mathcal H),\qquad
 J_\delta'=\int_B r(G(w)-H(g)),\qquad
 J_\delta''=\int_B f_Bv=\mathcal E(v,v).
\end{equation}
\paragraph{Conormal data on the sloping side.} The first derivative of $J_\delta$ follows from the formula $J_\delta'=\int_{\partial T}V\cdot\mathcal S\nu$, using $V\cdot\nu=r$ on $B$ and zero on the other sides. To identify the equation for $v$, we differentiate the pulled-back equation for $w$ with a test function $\phi$ in the reference space $\mathcal H$. Substituting $\dot W_0=v+V\cdot\nabla w$ gives
\begin{equation}\label{eq:fixed-chart}
 \begin{aligned}
 \mathcal E(v,\phi)
    &=\int_{K_t}\big(\phi\operatorname{div}(f(w)V)+C_0\cdot\nabla\phi\big),\\
 C_0&=DV\,\mathbf A_0-(\operatorname{div}V)\mathbf A_0-(D \mathbf A_0)V ,
 \qquad D \mathbf A_0=A D^2w .
 \end{aligned}
\end{equation}
The derivative of the transported gradient is $\nabla\dot W_0-DV^T\nabla w=\nabla v+D^2w\,V$. For a smooth test function vanishing on the base set
\[
 Z_\phi=\phi f(w)V+(V\cdot\nabla\phi)\mathbf A_0-(\mathbf A_0\cdot\nabla\phi)V .
\]
The product rule and $\operatorname{div}\mathbf A_0=-f(w)$ give
$\operatorname{div} Z_\phi=\phi\operatorname{div}(f(w)V)+C_0\cdot\nabla\phi$.
The two terms in $D^2\phi$ cancel. The vector field belongs to $W^{1,1}$, vanishes on $M$, and has zero normal component on the base because $V$ is tangent there and $\phi=V\cdot\nabla\phi=0$. On $B$ one has $\mathbf A_0=-h(g)e_r$ and $\mathbf A_0\cdot\nu=0$. Thus
\[
 \mathcal E(v,\phi)=\int_B r\big(f(w)\phi+h(g)\phi_r\big)
                  =\int_B f_B\phi .
\]
The endpoint product $rh(g)\phi$ vanishes at both ends. The trace estimate above and density extend this identity to $\mathcal H$.

\paragraph{Second derivative of the optimal value.} The Eulerian derivative of the tensor $\mathcal S$ is
\[
 \mathcal S'_v=(f(w)v-\mathbf A_0\cdot\nabla v)I
             +\nabla v\otimes \mathbf A_0+\nabla w\otimes A\nabla v .
\]
With $\psi=V\cdot\nabla w\in\mathcal H$, expansion of $\nabla\psi=DV^T\nabla w+D^2w\,V$ gives the pointwise identity
\[
 \mathcal S'_v:DV-\big(\nabla v\cdot A\nabla\psi-f'(w)v\psi\big)
       =v\operatorname{div}(f(w)V)+C_0\cdot\nabla v .
\]
Integrating and using \eqref{eq:fixed-chart} with $\phi=v$ gives
\[
 \int_{K_t}\mathcal S'_v:DV
 =\mathcal E(v,V\cdot\nabla w)+\mathcal E(v,v)
 =\int_B f_B(rt w_r+v).
\]
For the energy--momentum tensor on the moving triangle we write $\mathcal S_\tau$. In physical coordinates the velocity is
\[
 \mathcal V_\tau=\partial_\tau F_\tau\circ F_\tau^{-1}=(0,Y/c_{x+\tau}),\qquad
 \left.\partial_\tau D\mathcal V_\tau\right|_{\tau=0}
       =-\frac{\cos(2x)}{c_x}DV.
\]
By \eqref{eq:angular-variation},
$J_\delta'(x+\tau)=\int_{K_t}d_\tau(\mathcal S_\tau\circ F_\tau):D\mathcal V_\tau$,
since $D\mathcal V_\tau$ is constant in space. The pair $(W_\tau,P_\tau^{-T}\nabla W_\tau)$ has strong $L^2$ derivative $(v+V\cdot\nabla w,\nabla v+D^2w\,V)$ at zero. In the difference quotient for $\mathcal S_\tau$, the first derivatives of $\mathcal S$ as a function of the pair, averaged between these pairs, are uniformly bounded by \eqref{eq:angular-bounds} and converge in measure. Multiplication by the convergent difference quotients gives the $L^1$ derivative
\[
 \left.\frac{d}{d\tau}\right|_0(\mathcal S_\tau\circ F_\tau)
       =\mathcal S'_v+(V\cdot\nabla)\mathcal S .
\]
The same argument at nearby parameters, using continuity of the material derivative, gives $J_\delta\in C^2$. Since $d'_0=\operatorname{div}V$, the transport and Jacobian terms combine to $\operatorname{div}((\mathcal S:DV)V)$. Integration on $K_t$ yields
\[
 J_\delta''=\int_{K_t}\mathcal S'_v:DV+\int_B r\,\mathcal S:DV
       -\frac{\cos(2x)}{c_x}J_\delta'.
\]
On $B$ we put $\mathcal D=G(w)-H(g)$ and $Q=\mathcal D-h(g)w_r$. Substitution of $\nabla w=w_r e_r$ gives $c_x\mathcal S:DV=\mathcal D-\sin^2 x\,h(g)w_r$. The terms containing $w_{rr}$ in $Q'$ cancel since $g=-w_r$, leaving $Q'=(f(w)-(h(g))')w_r=P_Bw_r$. Thus $Q$ is absolutely continuous up to both endpoints by the corner estimates. Now $(1-\cos(2x))/c_x=2t$ and $\sin^2 x/c_x=t$, whence
\[
 \begin{aligned}
 J_\delta''-\int_B f_Bv
 &=t\int_0^{\sec x}r\big[w_r f_B+2\mathcal D-h(g)w_r\big]\,dr\\
 &=t\int_0^{\sec x}(2rQ+r^2P_Bw_r)\,dr
   =t\big[r^2Q\big]_0^{\sec x}=0.
 \end{aligned}
\]
At the origin $Q$ is bounded. At the other endpoint $w=g=0$ by the acute mixed corner estimate, so $Q=0$. Testing the equation for $v$ with $v$ completes \eqref{eq:angular-shape}.

\subsection{Scaling and removal of the regularization}
Let $\sigma=p/(p-q)$, $\mathfrak s=q\sigma$, $\mathbf X=(X,Y)$ and $H_0=\sigma w-\mathbf X\cdot\nabla w$. For every $\phi\in\mathcal H$ on $K_t$ one has
\begin{equation}\label{eq:angular-scale}
 \begin{aligned}\mathcal E(H_0,\phi)&=
 \int_{K_t}\big(e\cdot\nabla\phi+
               \sigma((q-1)f(w)-w f'(w))\phi\big)
             =o(1)\|\phi\|_{\mathcal E},\\
 e&=(\sigma-1)(A\nabla w-(p-1)\mathbf A_0).\end{aligned}
\end{equation}
To see this, expand $A\nabla H_0=(\sigma-1)(p-1)\mathbf A_0-(D \mathbf A_0)\mathbf X+e$. The first two terms have zero normal component on the rays by tangential differentiation of $\mathbf A_0\cdot\nu=0$. Since $\operatorname{div}\mathbf A_0=-f(w)$,
\[
 \operatorname{div}((D\mathbf A_0)\mathbf X)
       =-f(w)-f'(w)\mathbf X\cdot\nabla w.
\]
Integrating first off the corners, then using logarithmic cutoffs on bounded test functions and density, gives the formula because $(\sigma-1)(p-1)-1=\sigma(q-1)$.

The flux error vanishes for $g\ge2\epsilon$ on the attained range and $e\cdot A^{-1}e\le C\epsilon^p$ elsewhere. Here $W=w+\delta$. For $w\ge\delta$ the source error without the factor $\sigma$ equals $(q-1)\delta f(w)/W$. For $0\le w<\delta$ it is bounded by $(q-1)f(w)$. Consequently, its square times $W/f(w)$ is $O(\delta^{\min(q,2)})$ everywhere. Weighted Cauchy and \eqref{eq:angular-coercivity} prove the bound uniformly on compact angular intervals.

\paragraph{Limit of the values.}
The regularized optimal values satisfy
\begin{equation}\label{eq:angular-limit}
             \mathfrak s J_\delta\longrightarrow
             s_{p,q}(T)^{-q/(p-q)} .
\end{equation}
The uniform Lipschitz bound gives a subsequential uniform limit with weakly converging gradients. The weak equation tested against the difference from that limit, uniform convergence of the regularized flux functions on the range of the gradients and strict monotonicity of the power flux on a compact ball give convergence in measure of the gradients, hence strong $L^p$ convergence. In particular, the limit of the maximal value on this subsequence is the integral of $w^q/q-|\nabla w|^p/p$ at the limiting function.

For the matching lower bound we take any smooth nonnegative test function $\psi$ with zero trace on the base. We choose larger upper cutoffs $R_0',K_0'$ satisfying the same estimates and exceeding the ranges of $\psi$ and $|\nabla\psi|$, respectively. Keep the regularizations near zero unchanged, and keep the source and the flux function unchanged on the ranges in \eqref{eq:angular-bounds}. The old solution still solves the equation. By uniqueness it maximizes the enlarged problem for all sufficiently small $\delta$. Both primitives vanish at zero and agree on the attained ranges, so the two maximal values agree. Testing and passing to the limit bounds the limiting value below by $\int_T(\psi^q/q-|\nabla\psi|^p/p)$. Nonnegative test functions are dense among nonnegative mixed functions by smooth approximation with zero trace on the base followed by smooth approximations of the positive part vanishing at zero. Maximizing over scalar multiples gives \eqref{eq:angular-limit} and positivity of the limit. For converging triangles in the stated compact family the same argument applies under affine pullbacks.

\section{Leg ratios in triangles of fixed opening}\label{sec:leg-comparison}
Among triangles with a given area and opening we show that the isosceles one has the smallest mixed constant.

\begin{prop}[Variation of the leg ratio]\label{prop:leg-comparison}
Let $1<p<\infty$, $1\le q\le p$. Fix the area of $T=OAB$ and its opening $h=\angle AOB\in(0,\pi)$. Impose zero Dirichlet data on $AB$ and leave the legs free. For $OA=\ell e^{-\xi}$ and $OB=\ell e^\xi$ the mixed constant $s_{p,q}(T)$ is nondecreasing in $\xi\ge0$. At $h=\omega_n=2\pi/n$, $n\ge5$, it strictly exceeds the isosceles value whenever $\xi>0$. More precisely, for triangles of area one,
\[
 \partial_\xi s_{p,q}(T)\ge c\xi
 \qquad \bigl(|h-\omega_n|+\xi<\rho,\ \xi>0\bigr),
\]
where $c,\rho>0$ may be chosen uniformly for $p$ in a compact subinterval of $(1,\infty)$ and $1\le q\le p$, at fixed $n\ge5$.
\end{prop}

\begin{proof}
We pair the contributions of the two halves of the base to the shape derivative, following the quadratic comparison of Bogosel, Bucur and Fragal\`a \cite[Section 5]{BBFlocal}. At $h\le\pi/2$ projection onto either leg preserves a cone of gradients. A modification of the base deals with the possible obtuse angle there. For $h>\pi/2$ the projection property fails, while both base angles are acute. This geometry allows us to apply the regularization of Section~\ref{sec:triangle-derivatives} and move a reflecting line from the longer leg.

\paragraph{Reflection and the boundary derivative on the base.}
Put $A=(0,0)$, $B=(L_T,0)$ and $O$ above $AB$. Let $n_0$ be the inward normal on $AB$, $\tau_i=(O-i)/|O-i|$ for $i=A,B$, and $\alpha,\beta$ the angles at $A,B$. For $\xi>0$ we have $\alpha>\beta$ and $O_x<L_T/2$. The midpoint of a horizontal section has abscissa between $O_x$ and $L_T/2$, so the reflection $(X,Y)\mapsto(2m-X,Y)$ sends $W_m=T\cap\{X>m\}$ inside $T$ for $L_T/2\le m<L_T$. The outward normal on $BO$ reflects to $n=(-\sin\beta,\cos\beta)$. Write $W=W_{L_T/2}$ and use a star for reflection in the perpendicular bisector. The linear map about $O$ scaling the rays $OA,OB$ by $e^{-\eta},e^\eta$ increases $\xi$ by $\eta$ and has determinant one. Its velocity $V$ is tangent to both legs. The outward normal speed on the base varies affinely between the opposite endpoint speeds, giving $V\cdot\nu=H_T(2X/L_T-1)$ for altitude $H_T$.

For a smooth uniformly convex radial energy $H$ with $H(0)=0$, we write $a=DH$. For a solution of $-\operatorname{div}a(\nabla w)=f$ with the mixed data we set
\[
 \mathcal B_{H,f,w}(Z)=
 \int_T \big[(\nabla w\otimes a(\nabla w)):DZ-H(\nabla w)\operatorname{div}Z
                         - f\nabla w\cdot Z\big].
\]
Here $f$ is the prescribed source or the source evaluated at $w$. The tensor $\nabla w\otimes a(\nabla w)-H(\nabla w)I$ has row divergence $-f\nabla w$. For $Z=V$ or $Z=\chi V$, where $0\le\chi\le1$ is smooth, supported away from the legs and has symmetric trace on the base, its boundary pairing vanishes on the legs and equals $(Z\cdot\nu)[rH'(r)-H(r)]$ on the base, $r=|\nabla w|$.

When $w^*\ge w$ on $W$ and $w\ge0$, the inward derivative on the left half of the base dominates its reflection on the right. The quantity $rH'(r)-H(r)$ increases with $r$, so pairing opposite speeds gives
\begin{equation}\label{eq:angular-local-pressure}
       \mathcal B_{H,f,w}(V)\le\mathcal B_{H,f,w}(\chi V)\le0 .
\end{equation}
For the regularization of Section~\ref{sec:triangle-derivatives}, \eqref{eq:angular-variation} gives $J_\delta'=\mathcal B_{H,G'(w),w}(V)$, by integration of $V\cdot\nabla G(w)$ and $G(0)=0$. When a base angle is obtuse we derive \eqref{eq:angular-local-pressure} by removing equal lengths at both endpoints and estimating the arc terms.

\subsection{Gradient order at a nonobtuse opening}

Let $h\le\pi/2$ and $\mathcal K=\operatorname{cone}\{n_0,\tau_A,\tau_B\}$. For a nonnegative $f\in L^{p'}(T)$ we suppose that
\begin{equation}\label{eq:angular-orders}
 \nabla f\in\mathcal K\quad\text{in distributions},\qquad f^*\ge f\quad\text{on }W .
\end{equation}
The first condition means $\partial_e f\ge0$ whenever $e$ has nonnegative scalar product with each generator. We prove that the mixed solution of $-\Delta_p w=f$ inherits the cone condition and, for $\xi>0$, the reflection order and \eqref{eq:angular-local-pressure} with $H(z)=|z|^p/p$.

\paragraph{A base orthogonal to the rays.}
First let $f$ be smooth, with $f\ge0$ and $\nabla f\in\mathcal K$ in a neighborhood of $\overline T$. We take $H$ as above with bounded Hessian, quadratic near zero and $a(z)=kz+O(1)$ at infinity for some $k>0$. The functional $\int_T(H(\nabla v)-fv)$ has a unique nonnegative minimizer $w$ on $X_2(T)$. We show
\begin{equation}\label{eq:acute-gradient-cone}
                 \nabla w\in\mathcal K .
\end{equation}

In polar coordinates centered at $O$ we write the base as $r=\rho(\theta)$, $0\le\theta\le h$. The positive function $\rho$ is smooth on the closed interval, since no ray is parallel to the base. We choose a smooth $0\le\chi_\epsilon\le1$ vanishing near both ends and equal to one at distance at least $\epsilon$ from them. Define $\rho_\epsilon$ by
\[
 (\log\rho_\epsilon)'=\chi_\epsilon(\log\rho)',\qquad
 \rho_\epsilon(h/2)=\rho(h/2).
\]
The domain $T_\epsilon$ with outer boundary $r=\rho_\epsilon$ has circular arcs at the two mixed corners. The inward normal along this boundary is parallel to
\[
 (1-\chi_\epsilon)(-e_r)
          +\chi_\epsilon[-e_r+(\log\rho)'e_\theta].
\]
It belongs to $\mathcal K$, since $-e_r$ lies between $\tau_A,\tau_B$ and the bracket points along $n_0$.

Since $(\log\rho)'$ is bounded and $1-\chi_\epsilon$ is supported on intervals of total length at most $2\epsilon$, we have $\|\log(\rho_\epsilon/\rho)\|_\infty=O(\epsilon)$. The prescribed neighborhood on which $f$ is smooth thus contains $\overline{T_\epsilon}$ for all sufficiently small $\epsilon$. Let $w_\epsilon$ minimize the same functional there with zero outer trace. Even reflection across a free ray near a mixed corner gives a smooth Dirichlet boundary with Lipschitz source. At $O$ the sector argument of Section~\ref{sec:all-caps} with prescribed bounded source gives $H^2$ regularity and $\nabla w_\epsilon\to0$ at the vertex. The field $E=\nabla w_\epsilon-\Pi_{\mathcal K}\nabla w_\epsilon$ belongs to $H^1$ and vanishes along the modified base by nonnegativity of $w_\epsilon$ and the normal calculation. On a free side $\nabla w_\epsilon$ is tangent. Its projection onto $\mathcal K$ is tangent as well, since projection onto the line of the side preserves $\mathcal K$ and decreases distance to a tangent vector. Here the two leg directions have scalar product $\cos h\ge0$ and $n_0\cdot\tau_i>0$.

Write $\mathsf A_\epsilon=Da(\nabla w_\epsilon)$. As in the proof of \eqref{eq:angular-cone}, firm nonexpansiveness of $I-\Pi_{\mathcal K}$ and the differentiated equations tested by the components of $E$ give
\[
 \sum_i\int_{T_\epsilon}\nabla E_i\cdot\mathsf A_\epsilon\nabla E_i
 \le \sum_i\int_{T_\epsilon}\nabla(\partial_i w_\epsilon)\cdot\mathsf A_\epsilon\nabla E_i
 =\int_{T_\epsilon} E\cdot\nabla f\le0 .
\]
The vector of conormals is normal to each straight ray, so its pairing with $E$ vanishes. Logarithmic cutoffs of vanishing Dirichlet energy remove the vertices since $E$ is bounded. The last inequality holds because the projection residual pairs nonpositively with $\mathcal K$. Ellipticity and the zero trace give $E=0$.

\paragraph{Convergence on the original triangle.}
Set $d_\epsilon=\rho_\epsilon/\rho$ and $\Phi_\epsilon(r e_r)=r d_\epsilon(\theta)e_r$ in coordinates about $O$. Then $\|\log d_\epsilon\|_\infty\le 2\epsilon\|(\log\rho)'\|_\infty$, and $(\log d_\epsilon)'$ is uniformly bounded and supported in the two angular strips of width $\epsilon$. In the polar orthonormal frame,
\[
 M_\epsilon=D\Phi_\epsilon=
 \begin{pmatrix}d_\epsilon&d_\epsilon'\\0&d_\epsilon\end{pmatrix},
 \qquad J_\epsilon=\det M_\epsilon=d_\epsilon^2 .
\]
The radial maps and inverses are uniformly Lipschitz by the formula and the positivity of $d_\epsilon$ (the inverse formula extends to the entire wedge). Both $M_\epsilon$ and its inverse tend to the identity almost everywhere.

The pullback $v_\epsilon=w_\epsilon\circ\Phi_\epsilon$ has zero trace on the base on $T$. Its equation on this fixed space has flux and source
\[
 \mathcal A_\epsilon(x,z)=J_\epsilon M_\epsilon^{-1}a(M_\epsilon^{-T}z),
 \qquad f_\epsilon=J_\epsilon f\circ\Phi_\epsilon .
\]
The fluxes are uniformly strongly monotone, with constant $\lambda_*>0$ depending only on the fixed smoothing and triangle. We subtract the original equation and test with $v_\epsilon-w$. Poincar\'e gives
\[
 \lambda_*\|\nabla(v_\epsilon-w)\|_2
 \le C_T\|f_\epsilon-f\|_2+
          \|\mathcal A_\epsilon(\cdot,\nabla w)-a(\nabla w)\|_2 .
\]
Both terms tend to zero by dominated convergence, using the linear growth of $a$. Hence
$M_\epsilon^{-T}\nabla v_\epsilon=(\nabla w_\epsilon)\circ\Phi_\epsilon$
converges strongly in $L^2$ to $\nabla w$. Each of these physical gradients takes values in the same closed cone, proving \eqref{eq:acute-gradient-cone} for every base angle. The reflection comparison below takes place entirely on $T$.

\paragraph{Reflection and the mixed corners.}
For $\xi>0$ assume also $f^*\ge f$ on $W$. The scalar products of $n$ with $n_0,\tau_A,\tau_B$ are respectively $\cos\beta,\sin(\alpha-\beta),\sin(2\beta)$, all positive. The cone property gives nonnegative exterior conormal for $w^*$ on the sloping side of $W$, where that of $w$ vanishes. The two traces agree on the base and the cut. Testing the difference by $(w-w^*)_+$ gives $w^*\ge w$ by monotonicity. This test function can first be truncated at a fixed height and cut off logarithmically at the vertices, then recovered by letting the cutoff energy tend to zero and the height to infinity.

To prove \eqref{eq:angular-local-pressure}, we compare $w$ near a mixed corner of angle $\omega<\pi$ with the harmonic function having its trace on the arc of radius $R$ and homogeneous mixed data on the rays. Since $a(\nabla w)-k\nabla w$ and $f$ are bounded, testing the difference of the two equations by the difference of their solutions and using Poincar\'e for functions vanishing on the arc bounds the $L^2$ norm of the gradient difference by $CR$. The harmonic gradient norm on the smaller sector of radius $\theta R$ is at most $\theta^{\pi/(2\omega)}$ times its norm on the larger one by orthogonal sine expansion. The latter norm is at most that of $\nabla w$ by minimality. Iterating this estimate at fixed small $\theta$ gives $\|\nabla w\|_{L^2(B_R\cap T)}=O(R^\gamma)$ for $1/2<\gamma<\min\{1,\pi/(2\omega)\}$. We choose such a $\gamma$ common to both corners. Averaging over $R<r<2R$ gives a common radius with
\[
 \sum_{Z=A,B}\int_{T\cap\partial B_r(Z)}|\nabla w|^2\,d\mathcal H^1
       \le C R^{2\gamma-1}\longrightarrow0 .
\]
This tensor is bounded by a constant times $|\nabla w|^2$ and the gradient stays bounded at $O$. Equal cutoffs preserve the base pairing, proving \eqref{eq:angular-local-pressure} at each fixed smoothing.

\paragraph{The power law and nonsmooth sources.}
We choose smooth radial energies $H_j$ by prescribing the logarithmic derivative $t b_j'(t)/b_j(t)$ of the flux magnitude, with $b_j(1)=1$ and $H_j(0)=0$. Set the derivative to $p-1$ on $[1/j,j]$, to one on $(0,1/(2j)]\cup[2j,\infty)$ and interpolate smoothly between these values. Integration gives local $C^1$ convergence to $H=|\cdot|^p/p$, as well as $H_j(z)\ge c_p|z|^{\min(p,2)}-C_p$ and $|z|\,|DH_j(z)|\le C_pH_j(z)$, the latter by integrating $b_j$ on $[|z|/2,|z|]$. For fixed smooth $f$ the minimizers $w_j$ converge weakly in $W^{1,\min(2,p)}$ to the mixed solution $w$ for $H$, with $\int H_j(\nabla w_j)\to\int H(\nabla w)$. The growth bound and zero trace give compactness in $L^1$. Fenchel's inequality tested against bounded fields gives the lower bound, since $H_j^*$ converge uniformly on bounded sets by common superlinear growth. Taking the supremum over the fields gives the power energy, and smooth test functions vanishing on the base give the matching upper bound.

To pass to the limit in these tensors, we truncate $DH(\nabla w)$ radially at size $M$ to obtain $Z_M$. The nonnegative defects
\[
 \int_T \big[H_j(\nabla w_j)+H_j^*(Z_M)-Z_M\cdot\nabla w_j\big]
\]
converge to the corresponding defect for $H,w$, tending to zero as $M\to\infty$ by dominated convergence. On $\{|\nabla w|\le R,\ |\nabla w_j-\nabla w|\ge\delta\}$ with $M>R^{p-1}$ the integrand is bounded below by a positive constant independent of $M$ and large $j$, by strict convexity of the limiting energy on bounded ranges and uniform coercivity at infinity. First letting $j$ and then $M$ tend to infinity proves convergence of gradients in measure on $\{|\nabla w|\le R\}$ for every $R$, and therefore on $T$. Hence the cone condition holds in the limit. Nonnegative energies converge in measure and integral, hence in $L^1$. The growth bound on the flux gives convergence of the tensors in $L^1$ by uniform integrability, while the source term in $\mathcal B$ passes weakly. The reflection order passes by $L^1$ convergence of the solutions.

For $f\in L^{p'}(T)$ as in \eqref{eq:angular-orders}, contract the argument about an interior point of the perpendicular bisector by $1-\epsilon$. Convexity gives a neighborhood of $\overline T$ on which the contracted argument lies in $T$. We mollify there with a nonnegative radial nonincreasing kernel of sufficiently small radius, which approximates $f$ in $L^{p'}$. Contraction commutes with reflection, and positive convolution preserves the cone condition. For the reflection inequality we pair the points in the union of the two reflected mollifying balls. The kernel centered on the right gives each right-hand point at least the weight of its reflection. For the power energy the approximating solutions converge strongly in $W^{1,p}$ by uniqueness and convergence of gradient norms. The cone and reflection inequalities and \eqref{eq:angular-local-pressure} therefore hold for the original source.

\paragraph{Inverse iteration.}
For $q>1$ we start with $u_0=|T|^{-1/q}$ and iterate
\[
 -\Delta_p v_{j+1}=u_j^{q-1},\quad u_{j+1}=v_{j+1}/\|v_{j+1}\|_q,\quad
 c_{j+1}=\|v_{j+1}\|_q^{1-p}.
\]
Since $q\le p$, the sources lie in $L^{p'}$. Each iterate inherits the cone and reflection inequalities. For the power $u_j^{q-1}$, compose with bounded nondecreasing Lipschitz approximations of $r^{q-1}$ converging from below and then pass to the distributional limit. For $j\ge1$ we write $\lambda_j=\int_T|\nabla u_j|^p$. Testing the normalized equation by $u_{j+1}$ and $u_j$ gives
\[
 s_{p,q}(T)\le\lambda_{j+1}
 =c_{j+1}\int_T u_j^{q-1}u_{j+1}
 \le c_{j+1}\le\lambda_{j+1}^{(p-1)/p}\lambda_j^{1/p}.
\]
By these inequalities $\lambda_j$ decreases and $\lambda_{j+1}\le c_{j+1}\le\lambda_j$, so both scalar sequences converge to the same $\lambda>0$. Along a subsequence $u_j,u_{j+1}$ converge in $L^p$ to a common $u$ by compactness, since the first integral in the chain tends to one and the limiting pair attains equality in H\"older. Since $(q-1)p'\le p$, the sources $c_{j+1}u_j^{q-1}$ converge in $L^{p'}$ to $\lambda u^{q-1}$. Continuous dependence of the mixed solution on its source gives $-\Delta_p u=\lambda u^{q-1}$. The normalization $\int_T u^q=1$ and the two inequalities in \eqref{eq:angular-orders} pass to the limit, the latter with $u$ in place of $f$.

By the strong minimum principle $u>0$ inside. For a smooth nonnegative $\phi$ vanishing on the base with $\int_T\phi^q=1$ we test by $\phi^p/(u+\epsilon)^{p-1}$. Young's inequality and $\epsilon\downarrow0$ give
$\int_T|\nabla\phi|^p\ge\lambda\int_T u^{q-p}\phi^p\ge\lambda$,
the last step by Jensen for $(\phi/u)^q$ under $u^q\,dx$. Density gives $\lambda=s_{p,q}(T)$ and $u$ is the unique nonnegative normalized minimizer. For $q=1$ we normalize the solution with right side one.

For $f=\lambda u^{q-1}$ the source contribution to $\mathcal B(V)$ vanishes by integration of $V\cdot\nabla u^q$, since $u=0$ on $AB$, $V$ is tangent to the legs and $\operatorname{div}V=0$. Pulling the normalized minimizers in both directions between neighboring triangles and differentiating the inverse transpose on gradients gives
\[
 \partial_\xi s_{p,q}(T)=-p\,\mathcal B_{H,\lambda u^{q-1},u}(V)\ge0
\]
by \eqref{eq:angular-local-pressure}. The two test functions have matching derivatives by strong $W^{1,p}$ convergence of the pullbacks, from compactness in $L^q$, uniqueness and convergence of the gradient norms. The same convergence gives continuity at $\xi=0$.

\paragraph{Quadratic comparison near a regular opening.}
Set $\omega_n=2\pi/n$, $n\ge5$, and use area one. It suffices by compactness to bound $\partial_\xi\lambda_T/\xi$ away from zero along the tail of every sequence with $(h,\xi)\to(\omega_n,0)$, $\xi>0$, and converging admissible exponent pairs in the stated range, where $\lambda_T=s_{p,q}(T)$. By Section~\ref{sec:all-caps}, the normalized minimizers converge in $C^1$ on compact sets in the interior and up to each open edge. By reflection and uniqueness of the normalized nonnegative minimizer, the limit is a multiple of the restriction of the regular polygon's positive Dirichlet minimizer.

To locate the critical points, exhaust the regular polygon by smooth convex domains from within. Section~\ref{sec:all-caps} gives local $C^1$ convergence. To bound the solutions with $L^q$ norm one uniformly, we test by $u\min(u,M)^{r-p}$, $r\ge p$, apply Sobolev embedding into $L^{p\theta}$ for some $\theta>1$ to $u\min(u,M)^{(r-p)/p}$ after zero extension, and let $M\to\infty$. Since $u^{q+r-p}\le1+u^r$ and the quotients are bounded, $\|u\|_{r\theta}^r\le Cr^p(1+\|u\|_r^r)$. Iteration from $p$ gives the bound.

On each smooth domain we extend $f_i(r)=\lambda_i r^{q-1}$ constantly above $M_i>\max(1,\|u_i\|_\infty)$, with $\lambda_i$ the corresponding quotient. For this globally H\"older source $\mathcal F_i(r)=\int_0^r f_i$ has concave $p$-th root with matching derivatives at $M_i$, and $\mathcal F_i/f_i$ is continuous with successive slopes $1/q$ and $1$. The concavity transform of \cite[Theorem 1.2]{BMS} gives concavity of $u_i^{1-q/p}$ for $q<p$ or $\log u_i$ for $q=p$, up to positive affine rescaling on the attained range \cite{BMS,Saka}. Passing to interior segments gives the same on the polygon. Every interior critical point is a maximum. The rotations of any maximum off the center would span a positive-area convex hull of maxima, contradicting positive forcing. On the open base the gradient is nonzero by interior ball comparison.

Set $d=u^*-u\ge0$ on $W$. In the limiting right half we choose a thin quadrilateral joining segments $\Gamma_N,\Gamma_D$ of positive length on the sloping leg and base, away from vertices and the vertical bisector. Transport it to $U\subset W$ by matching the vertices of the right halves affinely. The maps tend to the identity. The limiting gradients agree by symmetry and are nonzero on this closed patch. By $C^1$ compactness, including even reflection at the opposite leg, the segments joining $\nabla u$ and $\nabla u^*$ remain in a fixed annulus. For $A_p(z)=|z|^{p-2}z$ the matrix
\[
 A_*=\int_0^1 DA_p(\nabla u+\theta\nabla d)\,d\theta
\]
is uniformly elliptic there, and $-\operatorname{div}(A_*\nabla d)=\lambda_T((u^*)^{q-1}-u^{q-1})\ge0$, with zero source at $q=1$. On $\Gamma_N$ we have
\[
 \nu\cdot A_*\nabla d=\nu\cdot A_p(\nabla u^*)\ge c\xi .
\]
For base angles $\alpha,\beta$ at $A,B$, the reflected normal has scalar products $\cos\beta,\sin(\alpha-\beta),\sin(2\beta)$ with the three unit cone generators. The first and third stay uniformly positive and the second is at least $c\xi$ by the sine rule
\[
 \tan((\alpha-\beta)/2)=\cot(h/2)\tanh\xi .
\]
If $\mathsf R=\operatorname{diag}(-1,1)$ is the linear part of the reflection, then
\[
 \nu\cdot A_p(\nabla u^*(X))=(\mathsf R\nu)\cdot A_p(\nabla u(X^*))
                =n\cdot A_p(\nabla u(X^*)).
\]
The vector $\nabla u(X^*)$ belongs to $\mathcal K$. Its norm is bounded below and is at most the sum of the nonnegative coefficients in its representation by the three unit generators. The lower bounds on the scalar products therefore give the stated flux estimate, since $u$ has zero conormal on the leg.

\paragraph{A lower bound for the derivative.}
We transport a smooth nonzero $0\le\chi_N\le1$ supported inside $\Gamma_N$ and solve
\[
 -\operatorname{div}(A_*\nabla\psi)=0\ \text{in }U,\quad
 \nu\cdot A_*\nabla\psi=\chi_N\ \text{on }\Gamma_N,\quad
 \psi=0\ \text{elsewhere on }\partial U .
\]
Comparison gives $d\ge c\xi\psi$. On pulling back, the coefficients converge uniformly with common H\"older bounds, and the Neumann loads including arclength factors converge in $L^2$. Testing the difference of equations gives strong $H^1$ convergence by coercivity and the trace inequality. Boundary Schauder estimates give $C^1$ convergence on any closed interior subsegment of $\Gamma_D$. The limit is positive inside by the nonzero load and the maximum principle. On this part of the base the limiting gradient is bounded away from zero. The limiting equation for the extremal is therefore uniformly elliptic there with H\"older continuous source, and the limiting coefficient matrix in the equation for $\psi$ is $C^1$. The boundary point lemma gives a strictly positive minimum of the inward derivative of the limiting $\psi$ on the chosen subsegment. Since $d=0$ there, $\partial_{\rm in}d\ge c\xi$ on a segment of fixed positive length.

The paired inward derivatives lie in a compact positive interval. On a fixed subsegment of $\Gamma_D$ the paired normal speeds have magnitude bounded below. There the values of $(1-1/p)|\nabla u|^p$ at paired points differ by at least $c\xi$. We use a smooth cutoff $\chi$ near these two segments with symmetric base trace equal to one on smaller paired segments. Integrating by parts there in \eqref{eq:angular-local-pressure} yields
\[
 \partial_\xi\lambda_T=-p\,\mathcal B_{H,\lambda_T u^{q-1},u}(V)
 \ge-p\,\mathcal B_{H,\lambda_T u^{q-1},u}(\chi V)\ge c\xi .
\]
Integrating and using monotonicity gives strict comparison at $h=\omega_n$ for every $\xi>0$.

\subsection{Reflection at an obtuse opening}

Write $\gamma=h>\pi/2$. Now $\alpha\ge\beta$, $\alpha+\beta=\pi-\gamma<\pi/2$ and $\beta<\pi/4$. Fix $1\le q<p$ and use Section~\ref{sec:triangle-derivatives} on a compact interval of values of the logarithmic leg ratio $\xi$ starting at zero. At fixed smoothing we put $f=G'$, $\mathsf A=D^2H(\nabla w)$ and
\[
 \mathcal L v=-\operatorname{div}(\mathsf A\nabla v)-f'(w)v .
\]
Translation and rotation derivatives solve $\mathcal L v=0$. On subregions the linear maximum principle follows from \eqref{eq:angular-coercivity} by extending the negative part by zero across cuts. A nonnegative solution is superharmonic for the principal part since $f'\ge0$. For the nonlinear comparisons below, the reflected functions satisfy the bounds in \eqref{eq:angular-bounds} and radiality identifies the sign of each normal derivative with its conormal sign. Hence \eqref{eq:angular-comparison} applies. Once the two functions are ordered, their difference is a supersolution for the principal part averaged along the gradient segment. We use rotation derivatives as in Li and Yao \cite[Section 5]{LiYao}.

\paragraph{Monotonicity along the shorter leg.}
We temporarily put $O=0$, $A=(\ell_-,0)$ and $B=\ell_+(\cos\gamma,\sin\gamma)$ with $\ell_\pm=\ell e^{\pm\xi}$. The exterior base normal is $(\sin\alpha,\cos\alpha)$. We prove $w_x\le0$ on $OA$ by continuation in $\xi$. At equal legs we use symmetry on the half adjacent to $OA$. Its opening is $\gamma/2<\pi/2$ and its base angles are at most right angles. The cone proof of \eqref{eq:angular-cone} applies with coercivity by even extension. All generators have negative horizontal component, so $w_x\le0$. On the open base $w_x<0$, and the strong maximum principle after even reflection gives strict negativity along the open leg.

The set of $\xi$ satisfying the side condition is closed. For a convergent sequence of $\xi$ the solutions converge strongly in $H^1$ after linear transport by Section~\ref{sec:triangle-derivatives}. On each compact subsegment of the open leg in the limiting triangle, a common neighborhood is available after even reflection. Interior regularity at fixed smoothing, \eqref{eq:angular-bounds} and uniqueness of the limit give local $C^1$ convergence there, hence convergence of the derivatives at points with fixed $x/\ell_-\in(0,1)$.

Assume the side condition holds. The derivative along $e_\theta(\gamma)=(-\sin\gamma,\cos\gamma)$ is nonnegative throughout $T$ by the maximum principle. It vanishes on $OB$, equals $-\sin\gamma\,w_x\ge0$ on $OA$, tends to zero at the vertices and is positive on the open base by the boundary point lemma and $\cos(\alpha+\gamma)=-\cos\beta<0$.

At $P=(\lambda,0)$, $0<\lambda<\ell_-$, we measure polar angles counterclockwise from the positive horizontal axis and put $\theta_0=\pi/2-\alpha$. For $0\le\theta\le\gamma$ the rays stay in the half-plane bounded by $OB$ and containing $A$, the last ray parallel to $OB$. They meet the base at $r\sin(\alpha+\theta)=(\ell_- -\lambda)\sin\alpha$. We claim
\begin{equation}\label{eq:wide-angular-P}
 R_P=-y w_x+(x-\lambda)w_y>0
             \qquad(\theta_0<\theta<\gamma\text{ in the interior}).
\end{equation}
We have $R_P=0$ at $\theta=0$, $R_P\ge0$ at $\theta=\gamma$ by the previous derivative, and on the base $R_P\ge0$ for $\theta\ge\theta_0$, strictly for $\theta>\theta_0$.

For $\theta_0\le\phi\le\gamma/2$, nonnegativity on the ray $2\phi$ implies it on $\phi$. We reflect $0\le\theta\le\phi$ to $2\phi-\theta$. The image stays inside $T$ since
\[
 \sin(\alpha+2\phi-\theta)-\sin(\alpha+\theta)
       =2\cos(\alpha+\phi)\sin(\phi-\theta)\le0 .
\]
The reflected value dominates on the base and agrees at $\phi$. The initial outward normal $-e_\theta(0)$ reflects to $e_\theta(2\phi)$, giving nonnegative reflected conormal on the initial ray where the original conormal is zero. Comparison followed by differentiation at $\phi$ gives the sign. Since $\gamma/2\ge\theta_0$ by $\alpha\ge\beta$, successively halve the angle starting at $\gamma$ while the next angle is at least $\theta_0$. After each step the linear maximum principle fills the sector up to $\gamma$. If the last ray exceeds $\theta_0$, the ray $2\theta_0$ is covered, so a final reflection reaches $\theta_0$. By the strong maximum principle and the strict inequality on the base we obtain \eqref{eq:wide-angular-P}.

\paragraph{Excluding a stationary point on the leg.}
At a zero of $w_x$ on the open leg, $\nabla w(P)=0$. Even reflection and exact quadratic behavior near zero give $-k\Delta w=f(w)$ in a disk about $P$, $k>0$. The function $R_P$ is odd across $OA$, solves $-k\Delta R_P=f'(w)R_P$ and vanishes to order at least two. On a closed subinterval $[\theta_1,\theta_1+\omega]\subset(\theta_0,\gamma)$ of length $\omega>\pi/4$, possible since $\gamma-\theta_0=\pi/2-\beta$, superharmonicity gives
\[
 R_P\ge c r^{\pi/\omega}\sin\big(\pi(\theta-\theta_1)/\omega\big)
\]
by taking $c>0$ small on an outer arc, which excludes $O(r^4)$. The leading Taylor term is harmonic by the equation, hence $C r^m\sin(m\theta)$ with $m=2$ or $3$. It must be nonnegative on $(\theta_0,\gamma)$, which contains $\pi/2$, excluding $m=2$. For $m=3$ the interval would lie in $[\pi/3,2\pi/3]$, so $\alpha\le\pi/6$ and $\gamma\le2\pi/3$. As $\beta\le\alpha$, this forces $\alpha=\beta=\pi/6$, the isosceles case already considered. Consequently, $w_x<0$ on the open leg.

\paragraph{The endpoint at the base.}
For $\ell_-/2\le\lambda<\ell_-$, we reflect $T\cap\{x>\lambda\}$ in $x=\lambda$. The reflected abscissa $2\lambda-x$ is nonnegative, so the image lies on the interior side of the line $OB$. The reflection preserves the bottom Neumann side and decreases the scalar product with the exterior base normal, strictly on the open portion of the base. Hence the reflected function is the larger one by \eqref{eq:angular-comparison}, independently of the side condition. Their difference is positive in the interior by the strict inequality on the base. Even extension across $OA$ makes $(\lambda,0)$ a smooth boundary point of the reflected comparison region. The boundary point lemma on the cut gives $-2w_x(\lambda,0)>0$, throughout the stated half of the leg for every $\xi$.

\paragraph{Uniform gradient decay at the apex.}
We keep the two rays fixed. The triangle contains a common sector $S_{2R}=\{0<r<2R,\ 0<\theta<\gamma\}$ for all $\xi$ in the compact interval. We obtain a radius independent of $\xi$ on which $a(\nabla w)=k\nabla w$ for a fixed $k>0$. Write $S_r$ for the smaller concentric sector and $U_r=S_{2r}\setminus\overline{S_r}$. On $U_r$,
\[
 \int_{U_r}|\nabla w|^2\le C_\gamma r^2\int_{U_r}|D^2w|^2 .
\]
After scaling to $U_1$ this is Poincar\'e for vector fields with zero normal component on both rays. Otherwise, a normalized sequence with derivatives tending to zero would converge in $H^1$ to a nonzero constant vector tangent to two nonparallel lines.

Let $\zeta$ be a radial cutoff equal to one on $S_r$ and zero outside $S_{2r}$, with $|\nabla\zeta|\le C/r$. We test $\mathcal L(\partial_i w)=0$ by $\zeta^2\partial_i w$ and sum over $i$. The conormal vector of the derivatives is normal to each free ray and $\nabla w$ is tangent there. The test functions extend to the apex by $H^2$ regularity, bounded gradients and logarithmic cutoffs as in Section~\ref{sec:triangle-derivatives}. Ellipticity and Young's inequality, with $f'$ bounded at fixed smoothing, give
\[
 E(r):=\int_{S_r}|D^2w|^2
 \le C\int_{S_{2r}}|\nabla w|^2+C r^{-2}\int_{U_r}|\nabla w|^2
 \le C r^2+C_1\big(E(2r)-E(r)\big).
\]
The first inequality and \eqref{eq:angular-bounds} bound $E(R)$ uniformly. The second gives $E(r)\le\vartheta E(2r)+Cr^2$ with $\vartheta=C_1/(1+C_1)<1$. Dyadic iteration yields $E(r)=O(r^{2\delta_*})$ for any $0<\delta_*<1$ with $2^{2\delta_*}\vartheta<1$.

On dilating an annulus to unit size, each derivative solves a uniformly elliptic divergence equation with zero-order coefficient bounded by $r^2\|f'\|_\infty$. On patches reaching a ray we use the derivative of the evenly reflected solution. Interior local boundedness on a finite cover and the preceding Poincar\'e estimate on three annuli yield
\[
 \sup_{U_r}|\nabla w|
 \le C r^{-1}\|\nabla w\|_{L^2(S_{4r}\setminus S_{r/2})}
 \le C E(4r)^{1/2}.
\]
All constants here are common to all $\xi$ in the interval. At fixed smoothing $H$ is quadratic in a fixed neighborhood of zero. It follows that $-k\Delta w=f(w)$ in a common smaller sector for some $k>0$.

\paragraph{The radial derivative on the short ray.}
Put $\mu=\pi/\gamma\in(1,2)$. On the smaller sector, uniformly for $\xi$ in the compact interval,
\[
 w=w(O)+c_1r^\mu\cos(\mu\theta)-\frac{f(w(O))}{4k}r^2+O(r^{2+\eta}),
 \qquad 0<\eta<\min(1,2\mu-2),
\]
with remainder $O(r^{1+\eta})$ after radial differentiation. To verify this, use $f(w)-f(w(O))=O(r)$ by the gradient bound. For the angular mean $\bar w$, integration of $(r\bar w')'=-r f(w(O))/k+O(r^2)$ gives the displayed quadratic term with error $O(r^3)$. For the first cosine coefficient $u_1$,
\[
 (r^{2\mu+1}(u_1/r^\mu)')'=O(r^{\mu+2}).
\]
The terms with a logarithm or a negative power in the two equations vanish because the functions are bounded. Integration therefore gives $(u_1/r^\mu)'=O(r^{2-\mu})$ and $u_1=c_1 r^\mu+O(r^3)$, with derivative error $O(r^2)$. The coefficient $c_1$ is bounded by evaluation at a fixed radius.

After removing the entire mean and first modes, let $M(t)$ be the supremum norm of the remainder on $S_t$. Its harmonic extension from the outer arc with Neumann ray data starts at frequency $2\mu$. The remaining forcing is $O(t)$ on $S_t$, so its solution with zero outer value is bounded by $Ct^3$ by comparison with $Ct(t^2-r^2)$. On the arc of radius $t$ each remaining cosine coefficient is bounded by $2M(t)$. Summing the geometric series $\sum_{j\ge2}\tau^{j\mu}$ gives
$M(\tau t)\le C\tau^{2\mu}M(t)+Ct^3$ for $0<\tau\le1/2$. We choose $\tau$ so that $C\tau^{2\mu}<\tau^{2+\eta}/2$ and iterate. Rescaled Poisson gradient estimates on annuli, with even reflection at the rays, give the derivative error.

Reflection in the apex bisector sends the short half into the long half by the sine comparison at $\lambda=0$, $\phi=\gamma/2$. Both ray conormals vanish, so comparison for every $\xi$ gives
\[
 0\ge w(r,0)-w(r,\gamma)=2c_1r^\mu+O(r^{2+\eta}),\qquad c_1\le0 .
\]
Consequently, $w_r(r,0)\le-f(w(O))r/(2k)+O(r^{1+\eta})<0$ on a common interval near the apex, because $\min_{[0,R_0]} f>0$ at fixed smoothing. Together with the result near the base, this leaves only a compact subinterval of $0<\lambda/\ell_-<1$. For any $\xi$ satisfying the side condition, strict negativity there persists under small changes of $\xi$ by the local $C^1$ convergence. The side condition is open as well as closed and holds at $\xi=0$, hence holds throughout the interval.

\paragraph{Reflection in a line perpendicular to the base.}
We return to $A=(0,0)$, $B=(L_T,0)$ with $OA<OB$. For $L_T/2<m<L_T$ the triangle $W_m$ has sloping edge $BN$, reflected to $A'N$, where
\[
 N=(m,(L_T-m)\tan\beta),\qquad A'=(2m-L_T,0).
\]
We prove $n\cdot\nabla w\ge0$ on $[A',N]$. Near $B$ we have $-k\Delta w=f(0)>0$ because $w,\nabla w$ vanish at $B$ and $f$ is constant near zero. With $\zeta=L_T-x$ and $r$ the distance to $B$,
\[
 w=f(0)\big(C\zeta y-y^2/(2k)\big)+O(r^{\pi/(2\beta)}),\qquad
 C=\frac{\sin\beta\cos\beta}{k\cos(2\beta)}>\frac{\tan\beta}{k}.
\]
The quadratic satisfies the mixed data, leaving a harmonic remainder with homogeneous mixed conditions and gradient $O(r^{\pi/(2\beta)-1})=o(r)$. As $n\cdot\nabla w$ has leading term $f(0)[C\sin\beta\,y+\cos\beta(C\zeta-y/k)]$, it is positive near $B$ throughout $0\le y\le\zeta\tan\beta$ except at $B$. This starts the argument near $m=L_T$.

The condition is closed in $(L_T/2,L_T)$. Whenever it holds, $w(2m-x,y)\ge w(x,y)$ on $W_m$ by comparison, since the reflected conormal on $BN$ is nonnegative. Hence $w_x\le0$ on the open cut. To its left we consider the clockwise rotation derivative
\[
             D_N=(y-N_y)w_x+(m-x)w_y .
\]
It vanishes on $ON$, is positive on the open base left of the cut, and nonnegative on the cut. On $AO$ it equals the derivative toward $O$ times $m\sin\alpha-N_y\cos\alpha>0$, hence is nonnegative by monotonicity along the shorter leg. The strong maximum principle gives $D_N>0$ in the interior. On the open segment $A'N$, $D_N=|X-N|\,n\cdot\nabla w(X)$, and at $A'$ the derivative along $n$ is positive by the boundary point lemma.

If $\nabla w(N)=0$, even continuation across $BO$ gives $D_N=O(r^2)$ near $N$ with $-k\Delta D_N=f'(w)D_N$. But $D_N>0$ in the sector $\pi-\beta<\theta<3\pi/2$ between $NO$ and the downward cut. Its width $\pi/2+\beta$ permits the preceding harmonic barrier on a closed interior subsector of width $>\pi/2$, contradicting $O(r^2)$. Consequently, $\nabla w(N)$ is nonzero and tangent to $BO$. Since $n\cdot\tau_B=\sin(2\beta)>0$, the inequality is strict at $N$ as well. By compactness of the segment the strict inequality persists for slightly smaller $m$. Letting $m\downarrow L_T/2$ now gives $w^*\ge w$ on $W$.

Inequality \eqref{eq:angular-local-pressure} now gives $J_\delta'\le0$. By \eqref{eq:angular-limit}, $s_{p,q}(T)^{-q/(p-q)}$ is nonincreasing, proving the assertion for $1\le q<p$. Let $q\uparrow p$ on each fixed triangle by the compactness argument of Section~\ref{sec:all-caps}.
\end{proof}

\section{Strict convexity in the opening and the eigenvalue limit}\label{sec:convexity}
We prove that the mixed constant of an isosceles triangle is a strictly convex function of its opening. The proof compares boundary values of solutions of a linear equation.
\subsection{Order of boundary values for a planar linear equation}

Write $\partial_{\nu,A}h=\nu\cdot A\nabla h$ for the outward conormal derivative. The next comparison allows a change of boundary condition along either path.

\begin{lemma}[Order of the boundary values for variable coefficients]\label{lem:planar-order-A}
Let $\Omega$ be a triangle. Suppose $A$ is bounded, symmetric, uniformly positive definite and continuous up to each open boundary arc. Let $V_0$ be bounded and nonnegative, and let $U,V\in H^1(\Omega)$ solve $-\operatorname{div}(A\nabla h)=V_0 h$. Assume they are continuous in the interior and continuously differentiable up to each open boundary arc, with Green's formula locally up to those arcs.

Split the boundary into two paths, both traversed from the same initial point to the same final point. Subdivide each path at the triangle vertices and at finitely many additional points if needed. Designate each open arc as Dirichlet or Neumann, with at least one Dirichlet arc. Assume that $\int_\Omega(\nabla z\cdot A\nabla z-V_0 z^2)>0$ for every nonzero $z\in H^1(\Omega)$ vanishing on all Dirichlet arcs.

On the first path prescribe $h$ on Dirichlet arcs and $\partial_{\nu,A}h$ on Neumann arcs. On the second path the corresponding data of both solutions vanish. For $h=U,V$ define on the second path
\[
       \mathcal R h=
       \begin{cases}
           -\partial_{\nu,A}h &\text{on a Dirichlet arc},\\
           h &\text{on a Neumann arc}.
       \end{cases}
\]
Suppose the data of $U,V$ on the first path are nonnegative and ordered in the following sense. For each $\lambda>0$, every strictly negative datum of $U-\lambda V$ precedes every strictly positive one. Then $\mathcal R U$ and $\mathcal R V$ are nonnegative on the second path and have the same order. Hence $\mathcal R U/\mathcal R V$ is nondecreasing wherever its denominator is positive, including between distinct arcs.
\end{lemma}
\begin{proof}
The maximum principle gives nonnegativity of the two solutions. For a zero Dirichlet trace, nonnegativity gives a nonnegative inward conormal derivative since the tangential derivative vanishes.

Fix $\lambda>0$ and write $h=U-\lambda V$. If the claimed order fails, a point with $\mathcal R h>0$ precedes a point with $\mathcal R h<0$ on the second path. Each of the two corresponding boundary points can be joined by a short inward normal segment to the open set of the indicated sign, keeping this sign along the open segment. This follows by continuity on a Neumann arc and by the sign of the normal derivative on a Dirichlet arc, since there $\partial_{\nu,A}h=(\nu\cdot A\nu)\partial_\nu h$.

Let $C$ be the component of $\{h>0\}$ in $\Omega$ containing the first segment. It must reach a point of the first path with strictly positive datum and strictly positive value of $h$. To verify this, let $h_C$ equal $h$ on $C$ and zero elsewhere. It belongs to $H^1(\Omega)$ with gradient $\mathbf1_C\nabla h$. On almost every coordinate line the absolutely continuous representative has been kept on a union of component intervals and set to zero elsewhere, and it vanishes at every interior endpoint of these intervals. On any open boundary arc a point with positive value of $h$ has a connected positive interior neighborhood after shrinking, so that either the entire neighborhood belongs to $C$ or none of it does. Thus, if the asserted point did not exist, $h_C$ would have zero trace on the Dirichlet arcs and nonpositive outward conormal data for $h$ wherever the trace of $h_C$ is positive on the Neumann arcs.

We test the equation by $\chi^2\min(h_C,k)$ with $k>0$ and with $\chi$ zero near all vertices and subdivision points. The boundary contribution is nonpositive. Consequently,
\[
 \int_{C\cap\{h<k\}}\chi^2 A\nabla h\cdot\nabla h
     \le \int_C V_0 h\min(h,k)\chi^2 + 2 k\|A\|_\infty\|\nabla h\|_2\|\nabla\chi\|_2 .
\]
We use $0\le\chi\le1$ tending to one off the exceptional points with $\|\nabla\chi\|_2\to0$. Such cutoffs are obtained by interpolation linear in the logarithm of distance between radii $\epsilon^2$ and $\epsilon$. This argument also justifies the preceding maximum principle by using the negative part of each solution. We first pass in the cutoffs, using $h\in L^2$ for the potential term. Then let $k\to\infty$ to obtain $\int_\Omega(\nabla h_C\cdot A\nabla h_C-V_0 h_C^2)\le0$, contradicting the assumed positivity. Applying the argument to $-h$ gives a negative point with strictly negative datum of $h$ on the first path accessible from the second segment.

Inside each component join the two short boundary segments by a polygonal path, removing loops to obtain a simple arc with only its endpoints on the boundary. The two arcs are disjoint since their interiors have opposite signs. In the common orientation the positive point comes first on the second path and the negative one comes first on the first path. Thus their endpoints alternate around the boundary, which contradicts separation by a simple arc joining two boundary points of a disk. The order follows.
\end{proof}

\subsection{The isosceles mixed constant}
For $p=2$ we proved pointwise positivity of the second derivative with respect to the full opening in \cite[Theorem~A]{Wang}. For acute openings in the upper range of $q$, the proof in \cite[Section~11]{Wang} estimates the angular Fourier modes after a conformal change of coordinates. Here we apply Lemma~\ref{lem:planar-order-A} on the half triangle, which gives a distributional lower bound that is strictly positive on compact interior intervals.

Set $t=\tan x$, $S_x=\sin x$, $C_x=\cos x$, $c_x=S_xC_x$ and $y=S_x^2$. On $K_t$ we use the sides $B,M,D_0$ of Section~\ref{sec:triangle-derivatives}. For $q<p$ we recall $\sigma=p/(p-q)$ and $\mathfrak s=q\sigma$.

For $q<p$ we write $F=F_{p,q}(K_t)$ and $w_*$ for the maximizer, so that
$-\Delta_p w_*=w_*^{q-1}$ and $F=\int_{K_t} w_*^q=\int_{K_t}|\nabla w_*|^p$. Restriction to the two halves gives $F_{p,q}(I(2x))\le2F$ for the isosceles triangle of altitude one, with equality by even reflection. Hence
\begin{equation}\label{eq:angular-normalization}
 j_q(x)=\mathcal J_{p,q}(I(2x))
       =t^{1+2/\mathfrak s}(2F)^{-2/\mathfrak s}
       =2^{-2/\mathfrak s}t^{1+2/\mathfrak s}s_{p,q}(K_t)^{2/p}.
\end{equation}
The final expression also applies at $q=p$ with $1/\mathfrak s=0$, by reflection or by the first eigenvalue quotient on each half.

\begin{theorem}[Strict convexity in the opening]\label{thm:angular-convexity}
For every $1<p<\infty$ and $1\le q\le p$, $j_q$ extends continuously to $j_q(0)=0$. On $(0,\pi/2)$ it is continuously differentiable and strictly convex. On every compact subinterval its distributional second derivative has a strictly positive constant lower bound.
\end{theorem}
\begin{proof}
By \eqref{eq:angular-normalization} we need an upper bound for the second derivative of $F_{p,q}(K_t)$ in $x$. After regularization this derivative is a multiple of $\|v\|_{\mathcal E}^2$, where $v$ is the derivative of the maximizer. We compare $v$ with the fields obtained from translations, rotations and dilations by Lemma~\ref{lem:planar-order-A}.

Fix $q<p$. Until the passage to the eigenvalue limit, $o(1)$ refers to removal of the regularization, locally uniformly in $x$.

\paragraph{The linearized fields.}
We use the regularized solution $w$, the form $\mathcal E$ of \eqref{eq:angular-coercivity} and the boundary quantities $P_i$, $f_B=rP_B-h$, $f_M=h-rP_M$ of Section~\ref{sec:triangle-derivatives}, where $h=h(g)$ and $g=-w_r$ on the rays. With $F_{\rm reg}=\mathfrak s J_\delta$, equation \eqref{eq:angular-shape} gives
\begin{equation}\label{eq:angular-green-shape}
 F_{\rm reg}'=\mathfrak s \int_B r(G(w)-H(g)),\qquad
 F_{\rm reg}''=\mathfrak s \int_B vf_B=\mathfrak s \|v\|_{\mathcal E}^2 .
\end{equation}

Define translation, rotation and scaling fields by
\begin{align*}
 &\xi=-w_X,\qquad \eta=-w_Y,\qquad R=-Yw_X+Xw_Y,\\
 &H_0=\sigma w-Xw_X-Yw_Y,\qquad Z=H_0-\xi,\qquad \Psi=tH_0-R .
\end{align*}
By translation and rotation invariance $\xi,\eta,R$ satisfy the homogeneous linearized equation. Their conormals and those of $H_0,v$ are
\[
\begin{array}{c|ccccc}
     &\xi&\eta&R&H_0&v\\ \hline
 B&-S_xP_B&C_xP_B&-f_B&0&f_B\\
 M&0&-P_M&-f_M&0&0
\end{array}
\]
since $A_{\nu\nu}w_{\nu\nu}=-P_i$ and $w_{r\nu}=0$ on a ray. The functions $v,Z,\eta$ vanish on the base, and there $\Psi=(t-Y)\xi\ge0$.

At fixed regularization the coefficients and data on each open edge are smooth. Local elliptic regularity for the linearized Dirichlet or conormal problem gives smoothness of the auxiliary solutions up to every compact subarc. For example, on $B$ the conormal of $R$ is $r A_{\nu\nu}w_{\nu\nu}-A_{\nu\nu}w_r=-rP_B+h(g)$, since $A_{\nu\nu}=h(g)/g$ with its continuous extension at zero. The opposite orientation on $M$ gives $rP_M-h(g)$. The trace integrability in Section~\ref{sec:triangle-derivatives} gives Green's formula for these ray data against test functions with zero trace on the base, first using logarithmic cutoffs at the vertices on bounded test functions and then density. We apply Lemma~\ref{lem:planar-order-A} with $V_0=f'(w)$. In every application the Dirichlet arcs include the base, so \eqref{eq:angular-coercivity} gives positivity of the quadratic form.

\paragraph{Conormal derivatives on the rays.}
First designate every arc Dirichlet. The cone \eqref{eq:angular-cone} gives nonnegative boundary values for $R,\eta,S_x\xi-C_x\eta$. The first and third functions are strictly positive on the open base by the boundary point lemma for $w$. On $B$, $\eta=S_xg$ is positive somewhere, since $w$ decreases from its positive maximum at the origin to zero there. By the strong minimum principle and the boundary point lemma all three functions have strictly negative outward conormal on any open edge where their trace is zero.

For $R,\eta$ we take the first path from the origin along $B$ and down the base. Here $R=0$ on $B$ and $\eta=0$ on the base, so the sign order holds. The second path is $M$, where both vanish. Their negative conormals are $f_M,P_M$. For $R,S_x\xi-C_x\eta$ we take the first path from the origin along $M$ and up the base. Here $R=0$ on $M$ and the trace ratio on the base is $Y/S_x$, increasing from bottom to top. Both functions vanish on $B$, where the negative conormals are $f_B,P_B$. The lemma gives nondecreasing ratios $f_M/P_M$ and $f_B/P_B$ from the origin, with all four factors positive on the open rays.

\paragraph{Comparison on the median and base.}
Let $Z_0\in\mathcal H$ solve $\mathcal E(Z_0,\varphi)=S_x\int_B P_B\varphi$ for all $\varphi\in\mathcal H$. Existence and uniqueness follow from \eqref{eq:angular-coercivity} and the trace estimate. Since $Z=H_0-\xi$ also vanishes on the base, the conormal of $\xi$ and \eqref{eq:angular-scale} give
\[
 \mathcal E(Z-Z_0,\varphi)=\mathcal E(H_0,\varphi)=o(1)\|\varphi\|_{\mathcal E},
 \qquad \|Z-Z_0\|_{\mathcal E}=o(1).
\]
For $U=v,Z_0$ the respective conormal data on $B$ are $\psi_v=f_B$ and $\psi_{Z_0}=S_xP_B$. The maximum principle gives positivity of both solutions in the interior, since their data are nonnegative and nontrivial. A zero on the open median would contradict the boundary point lemma and the vanishing conormal. We use Lemma~\ref{lem:planar-order-A} with $B$ as the first path and the second path running from the origin along $M$ (zero Neumann data) and up $D_0$ (zero Dirichlet data). The ratio $\psi_v/\psi_{Z_0}$ is nondecreasing. It follows that $v/Z_0$ is nondecreasing on $M$ and bounded there by the ratio of the negative conormals at every open base point. Put
\[
 \mathcal B_U=\int_B \Psi\psi_U-\mathcal E(U,\Psi),\qquad
 M_U=\int_M U P_M,\qquad I_U=\int_M U f_M+\mathcal B_U .
\]
Replacing $\Psi$ by any function with zero trace on the base gives zero in the definition of $\mathcal B_U$, so $\mathcal B_U$ pairs the negative base conormal of $U$ with the nonnegative trace of $\Psi$. We multiply $\Psi$ by the logarithmic cutoffs of Lemma~\ref{lem:planar-order-A}. The products converge to $\Psi$ in $H^1$ since $\Psi$ is bounded and in $H^1$ at fixed regularization. Their base traces are nonnegative and supported on the open base, where both negative conormals are positive by the boundary point lemma. By continuity of both terms of the pairing on $H^1$, the conormal comparison gives $v\mathcal B_{Z_0}\le Z_0\mathcal B_v$ pointwise on $M$. Integration against $P_M$ gives $\mathcal B_v M_{Z_0}\ge\mathcal B_{Z_0}M_v$. We add Chebyshev's integral inequality on $M$ with measure $Z_0P_M\,dr$ and nondecreasing functions $v/Z_0,f_M/P_M$ to obtain
\begin{equation}\label{eq:angular-chebyshev}
                 I_vM_{Z_0}\ge M_v I_{Z_0}.
\end{equation}
For the median moments, $\mathcal E(\eta,U)=C_x\int_B UP_B-M_U$ and $\mathcal E(U,\eta)=S_x\int_B g\psi_U$. For the remaining terms,
\[
 \mathcal E(\Psi,U)=t\mathcal E(H_0,U)+\int_B U f_B+\int_M U f_M,
 \qquad \Psi|_B=tH_0.
\]
Using symmetry, the definition of $\mathcal B_U$ and \eqref{eq:angular-scale} gives
\begin{equation}\label{eq:angular-balances}
 \begin{aligned}
 M_U&=C_x\int_B U P_B-S_x\int_B g \psi_U,\\
 I_U&=t\int_B H_0 \psi_U-\int_B U f_B+o(1)\|U\|_{\mathcal E}.
 \end{aligned}
\end{equation}

For the sign in \eqref{eq:angular-chebyshev}, the difference of the two products involving only $M$ equals
\[
 \frac12\int_M\!\int_M
   \left(\frac{v}{Z_0}(r)-\frac{v}{Z_0}(s)\right)
   \left(\frac{f_M}{P_M}(r)-\frac{f_M}{P_M}(s)\right)
   \,d\mu(r)\,d\mu(s),\qquad d\mu=Z_0P_M\,dr .
\]
Both differences have the same sign. The four products are integrable by the ray trace bounds and H\"older's inequality, which also justifies the use of the ratios without a positive lower bound on $Z_0$ at a vertex.

\paragraph{Boundary moments and two identities from the energy--momentum tensor.}
Define
\[
 D_B=\int_B(G(w)-H(g)),\qquad m_0=G(w(0)),\qquad C_B=\int_B H_0 f_B .
\]
The tensor $(G(w)-H(g))I+\nabla w\otimes\mathbf A_0$ has zero divergence, and its normal components are $(G(w)-H(g))\nu$ on the two rays and $(gh-H(g))\nu$ on the base. Constant vector fields give the median identity and $\int_{D_0}(gh-H(g))=S_xD_B$. Testing against the position vector then gives the second identity below, since its normal component is zero on the rays and one on the base.
\begin{equation}\label{eq:angular-green-stress}
 C_xD_B=\int_M(G(w)-H(g)),\qquad
 S_xD_B=\frac{2F_{\rm reg}}{\mathfrak s}+\int_{K_t}gh
     =\frac{\mathfrak s+2}{\mathfrak s}F_{\rm reg}+o(1).
\end{equation}
For the last step, $gh=pH(g)+o(1)$ and $w f(w)=qG(w)+o(1)$ uniformly on the attained ranges. Testing the equation by $w$ gives $\int gh=\int w f(w)$, and these integrals equal $F_{\rm reg}+o(1)$ since $\mathfrak s (1/q-1/p)=1$.

On $B$ we have $(G(w))'=-gf(w)$, $h g'=(H(g))'$ and $g=0$ at both endpoints. Thus $gP_B=-(G(w)-H(g)+gh)'$, so integration and a second integration with weight $r$ give $\int_B gP_B=m_0$ and $\int_B g f_B=D_B$. For $H_0=\sigma w+rg$ we use $H_0'=-(\sigma-1)g+rg'$ to obtain, for $k=0,1$,
\begin{align*}
 \int_B H_0\left(r^k f(w)-(r^kh)'\right)
 &=\int_B r^k\left(\sigma w f(w)+(k+1)G(w)
                   -(\sigma-1)gh-(k+1)H(g)\right)\\
 &=(\mathfrak s+k+1)\int_B r^k(G(w)-H(g))+o(1),
\end{align*}
since $q\sigma=p(\sigma-1)=\mathfrak s$. This yields
\[
 \int_B H_0P_B=(\mathfrak s+1)D_B+o(1),\qquad
 C_B=(\mathfrak s+2)F_{\rm reg}'/\mathfrak s+o(1).
\]
The bounds \eqref{eq:angular-bounds} on $w,g$ and the first variation in \eqref{eq:angular-green-shape} bound $D_B,m_0,F_{\rm reg}'$, hence $C_B$, on each compact angular interval. Also $\mathcal E(Z_0,Z)=S_x\int_B(H_0-C_xg)P_B=O(1)$ by the first moment above and $\int_B gP_B=m_0$. Hence
\[
 \|Z_0\|_{\mathcal E}^2\le |\mathcal E(Z_0,Z)|+
                   o(1)\|Z_0\|_{\mathcal E},
\]
so $\|Z_0\|_{\mathcal E}=O(1)$. By $I_v\ge0$ and \eqref{eq:angular-balances}, $\|v\|_{\mathcal E}^2\le tC_B+o(1)\|v\|_{\mathcal E}$, hence $\|v\|_{\mathcal E}=O(1)$. We may thus replace $Z_0$ by $Z$ in pairings against $f_B,P_B$ with errors $o(1)$, by testing the equations of $v,Z_0$ against the difference. Reciprocity gives $S_x\int_B vP_B=\int_B Z_0 f_B=C_B-C_xD_B+o(1)$. Substitution into \eqref{eq:angular-balances} yields the four moments
\begin{equation}\label{eq:angular-four}
 \begin{aligned}
 M_v&=\frac{C_x C_B-D_B}{S_x}+o(1),&
 M_{Z_0}&=(\mathfrak s+1)C_xD_B-m_0+o(1),\\
 I_v&=t C_B-\|v\|_{\mathcal E}^2+o(1),&
 I_{Z_0}&=\frac{1+\mathfrak s y}{C_x}D_B-C_B+o(1).
 \end{aligned}
\end{equation}

\paragraph{A lower bound for the second derivative in the opening.}
At fixed $q<p$ the convergence $F_{\rm reg}\to F$ is locally in $C^1$, by value convergence in \eqref{eq:angular-limit} and the local uniform bounds on $F_{\rm reg}',F_{\rm reg}''$ just obtained. Define
\[
 B_q(x)=\frac{\int_{K_t}|\nabla w_*|^{p-2}(\partial_Y w_*)^2}
                    {\int_{K_t}|\nabla w_*|^p},
 \qquad
 D_* =\frac{(\mathfrak s+2)F}{\mathfrak s S_x},\qquad L=C_xD_*=\frac{(\mathfrak s+2)F}{\mathfrak s t}.
\]
At zero gradient the transverse integrand is set to zero. Transport $w_*$ by the vertical stretch of factor $\tan(x+\theta)/t$. Its value in the maximization problem is a differentiable lower bound for $F(x+\theta)$, with equality at $\theta=0$. The two derivatives at zero therefore agree. The Jacobian contributes $F/c_x$ and the gradient change contributes $\mathfrak s B_q(x)F/c_x$. Thus
\[
 \frac{F'}{F}=\frac{1+\mathfrak s B_q(x)}{c_x},\qquad
 \frac{j_q'}{j_q}=\frac{1-2B_q(x)}{c_x}.
\]
By this formula $B_q$ is continuous. The gradient cone implies $0<B_q(x)<y$. If $w_*$ were independent of $Y$, its axial flux would have strictly negative derivative $-w_*^{q-1}$ in the interior and zero trace all along the sloping side. Equality $B_q=y$ would force $\partial_Yw_*=t\partial_Xw_*$ almost everywhere. Dependence only on $X+tY$ would force the function to vanish in the entire part of the triangle with $1<X+tY<1+t^2$ by its base trace, contrary to positivity. These arguments also hold for a positive eigenfunction with forcing $\lambda w_*^{p-1}$.

Equations \eqref{eq:angular-green-stress} and \eqref{eq:angular-four} give $D_B=D_*+o(1)$, $C_B=(1+\mathfrak s B_q)D_*/C_x+o(1)$ and
\[
 M_v=\frac{\mathfrak s B_qD_*}{S_x}+o(1),\qquad
 I_{Z_0}=\frac{\mathfrak s (y-B_q)D_*}{C_x}+o(1).
\]
The gradient cone makes $w(0)$ a maximum. Jensen's inequality on the median of length one gives
\[
 m_0-C_xD_B=\int_M\big(m_0-G(w)+H(g)\big)\ge H(w(0))
          \ge \frac{1}{p}\left(\frac{2F}{t}\right)^{p/q}+o(1).
\]
Here $\int_M g=w(0)\le K_0/2$ by \eqref{eq:angular-bounds}, so the approximation of $H(w(0))$ by $w(0)^p/p$ stays within the prescribed range. Also $w(0)^q\ge(2/t)\int_{K_t}w^q$ and $\int_{K_t}w^q=F_{\rm reg}+o(1)$ by the equation for $w$. Define $A_*=(2F/t)^{p/q}/p$. Then $0<M_{Z_0}\le \mathfrak s L-A_*+o(1)$. Applying $1/r\ge2-r$ at $r=M_{Z_0}/(\mathfrak s L)>0$ in \eqref{eq:angular-chebyshev} yields
\[
 I_v\ge Q_*\left(1+\frac{A_*}{\mathfrak s L}\right)+o(1),
 \qquad Q_* =\frac{\mathfrak s B_q(y-B_q)D_*}{S_xC_x^2}.
\]
Here positivity gives $I_v\ge [M_v I_{Z_0}/(\mathfrak s L)](2-M_{Z_0}/(\mathfrak s L))$ before substitution of the moment expansions. On compact angular intervals $\mathfrak s L$ is bounded away from zero, so all resulting additive errors are $o(1)$. From \eqref{eq:angular-green-shape} and \eqref{eq:angular-four} we obtain
\begin{align*}
 \frac{F_{\rm reg}''}{\mathfrak s}
 &\le t\frac{(1+\mathfrak s B_q)D_*}{C_x}-Q_*-Q_*\frac{A_*}{\mathfrak s L}+o(1)\\
 &=\frac{(\mathfrak s+2)F}{\mathfrak s c_x^2}(y+\mathfrak s B_q^2)-Q_*\frac{A_*}{\mathfrak s L}+o(1).
\end{align*}
Set $j_{\rm reg}=t^{1+2/\mathfrak s}(2F_{\rm reg})^{-2/\mathfrak s}$. Putting $\alpha=1+2/\mathfrak s$, $\beta=2/\mathfrak s$, and $D_1=F_{\rm reg}'/F_{\rm reg}$ gives
\begin{align*}
 \frac{j_{\rm reg}''}{j_{\rm reg}}
 &=\left(\frac{\alpha}{c_x}-\beta D_1\right)^2-\frac{\alpha(1-2y)}{c_x^2}
               +\beta D_1^2-\beta\frac{F_{\rm reg}''}{F_{\rm reg}}\\
 &=\frac{2}{\mathfrak s}\left(\frac{(\mathfrak s+2)(y+\mathfrak s B_q^2)}{c_x^2}
                       -\frac{F_{\rm reg}''}{F_{\rm reg}}\right)+o(1).
\end{align*}
Here $D_1=(1+\mathfrak s B_q)/c_x+o(1)$ by local $C^1$ convergence. Since $c_x^2Q_*/F=(\mathfrak s+2)B_q(y-B_q)$, the bound on $F_{\rm reg}''$ yields
\[
 \frac{c_x^2 j_{\rm reg}''}{2j_{\rm reg}}
 \ge (\mathfrak s+2)B_q(y-B_q)\frac{A_*}{\mathfrak s L}+o(1)
 =\frac{t(2/t)^{p/q}}{p\,s_{p,q}(K_t)}B_q(y-B_q)+o(1).
\]
The final equality is exact since $F^{p/q-1}=1/s_{p,q}(K_t)$. Multiplying by $2j_{\rm reg}/c_x^2$ and passing to the limit against nonnegative smooth test functions proves
\begin{equation}\label{eq:angular-curvature}
 j_q''\ \ge\ \frac{2j_q}{c_x^2}
       \frac{t(2/t)^{p/q}}{p\,s_{p,q}(K_t)} B_q(y-B_q)
\end{equation}
in distributions.

The passage to $q=p$ needs a separate argument. The bound just obtained involves only the quotient at unit $L^q$ norm, and the fraction of the energy of a normalized minimizer that comes from the derivative parallel to the base. No upper bound on $\mathfrak s$ or on the unnormalized $F$ is used when varying $q$. At each fixed $q<p$, the distributional passage just made follows from
$\int j_{\rm reg}\phi''=\int j_{\rm reg}''\phi$
for $\phi\in C^\infty_c(0,\pi/2)$, $\phi\ge0$. Thus the regularization is removed before taking an exponent limit.

\paragraph{The eigenvalue endpoint.} For $q_i\uparrow p$ and $x_i\to x\in(0,\pi/2)$ we take the nonnegative mixed minimizers on $K_{\tan x_i}$ with $\int u_i^{q_i}=1$. By Section~\ref{sec:all-caps}, vertical linear transport gives strong $W^{1,p}(K_t)$ convergence to the normalized positive first eigenfunction.

The transverse fraction is unchanged by amplitude normalization and its integrand is continuous with $p$-growth. Thus $B_{q_i}(x_i)\to B_p(x)$ computed using this eigenfunction. The cone passes by gradient convergence, and $0<B_p(x)<y$ follows as above. These sequential statements and the same argument at fixed exponent $p$ give locally uniform convergence of all coefficients in \eqref{eq:angular-curvature}, so $j_p$ is $C^1$ with $j_p'/j_p=(1-2B_p)/c_x$ by convergence of the functions and their derivatives. Taking the limit in \eqref{eq:angular-curvature} yields the following inequality in distributions, with $\lambda(x)=\lambda_{1,p}^{\rm mix}(K_{\tan x})$ and $j_p(x)=\tan x\,\lambda(x)^{2/p}$,
\begin{equation}\label{eq:curvature-endpoint}
 j_p''(x)\ge \frac{4j_p(x)}{p\sin^2 x\cos^2 x\,\lambda(x)}\,
                    B_p(x)\big(\sin^2 x-B_p(x)\big).
\end{equation}
In all cases the lower bound is continuous and positive on the open angle interval, giving strict convexity. Finally, the test function $1-X$ on the half triangle gives $s_{p,q}(K_t)\le (t/2)[(q+1)(q+2)/t]^{p/q}$ by direct integration. Inserting this bound into \eqref{eq:angular-normalization} gives $j_q(x)=O_{p,q}(t)$ at zero, including $q=p$.
\end{proof}

\subsection{The polygonal inequality and the number of sides}
\begin{proof}[Proof of Theorem~\ref{art:Q}]
Theorem~\ref{thm:finite} covers $n=3,4$. For $n\ge5$ we put $u=\vartheta_n=\pi/n$. Theorem~\ref{thm:angular-convexity} gives $j_q(0)=0$, strict convexity and hence $j_q'(u)>0$. By the derivative formula proved there,
\[
 m=\frac{j_q'(u)}2,\qquad
 b=2u-\frac{2j_q(u)}{j_q'(u)}
    = 2u-\frac{\sin(2u)}{1-2B_q(u)} .
\]
Strict convexity gives $b>0$. Since $B_q(u)\ge0$ and $\sin(2u)\ge 4u/\pi>u$, we have $b\le 2u-\sin(2u)<u$, so $(n-1)b<\pi$. Proposition~\ref{prop:leg-comparison} and the supporting tangent give, for any triangle of opening $h$,
\[
           \mathcal J_{p,q}(T)\ge j_q(h/2)\ge m(h-b).
\]
The second inequality is strict unless $h=2u$. At $2u$ the first is strict unless the two legs agree, by Proposition~\ref{prop:leg-comparison}. Thus the contact is unique. Lemma~\ref{lem:cap-transfer} proves the comparison and rigidity for every simple polygon with at most $n$ sides. Applying this result to $R_{n-1}$ proves the strict ordering, with the step from three to four given by Theorem~\ref{thm:finite}. The identities in Section~\ref{pq:first} give the eigenvalue and torsion statements, since $T_p=S_{p,1}^{-1/(p-1)}$ reverses the inequality and preserves equality.
\label{end:comparison}
\end{proof}

The next corollary extends the sharp correction of Li \cite[Theorem~1.1]{Li} for $p=q=2$ to $1\le q\le p$.

\begin{corollary}[Optimal linear correction for missing sides]\label{cor:missing-sides}
For a polygon $P$ with Dirichlet boundary conditions put $\Phi(P)=|P|^{\kappa/p}\Sfun(P)^{2/p}$ and $\Phi_k=\Phi(R_k)$. For $n\ge4$ and a simple polygon with $3\le k\le n$ sides, counted after flat vertices are removed,
\[
 \Phi(P)\ \ge\ \Phi_n+(n-k)(\Phi_{n-1}-\Phi_n).
\]
The coefficient is positive and optimal. Equality holds exactly for regular polygons with $n$ or $n-1$ sides, up to similarity.
\end{corollary}
\begin{proof}
Reflection on the congruent sectors gives $\Phi_k=k j_q(\pi/k)$ for every $k\ge3$. We reflect a mixed minimizer to get the upper bound, and apply Jensen's inequality on the equal sectors for the lower bound. The function $\mathcal L(r)=r j_q(\pi/r)$ for $r>2$ is strictly convex. For $r=\theta r_1+(1-\theta)r_2$, with $0<\theta<1$ and $r_1\ne r_2$, we apply strict convexity of $j_q$ at $\pi/r_1,\pi/r_2$ with weights $\theta r_1/r,(1-\theta)r_2/r$. Their weighted mean is $\pi/r$. Also $\mathcal L$ decreases strictly because $j_q(0)=0$ and $j_q(x)/x$ increases strictly. Thus $\Phi_{i-1}-\Phi_i$ is positive and strictly decreasing for $i\ge4$. We sum from $k+1$ to $n$ and use Theorem~\ref{art:Q} at the actual side count $k$. The two equality cases follow, and $R_{n-1}$ fixes the largest possible coefficient.
\end{proof}

\section{Global quadratic stability}\label{sec:stability-global}
Fix $n\ge3$. All estimates in this section are uniform for
\[
 \mathcal I=\{(p,q): p_-\le p\le p_+,\ 1\le q\le p\}.
\]
For the quadratic Dirichlet problem we obtained compactness from quantitative estimates in \cite[Section~6]{Wang}. The asymmetry $\mathcal A_n$ also occurs in the stability theorem for the first positive Neumann eigenvalue \cite[Theorem~1.1 and Proposition~33.9]{WangN}. In that problem the optimal power for triangles is one. Here the area-preserving stretches at the end of the proof force power two even for triangles. We first prove compactness, by comparing the boundary values of the limit functions on the two sides of each cut of a limiting partition. This argument covers $q=p$, when the energy bound is linear in the cell masses. Once the vertices are close to the regular configuration, the Steiner estimate for $n=3,4$ and the cap estimate for $n\ge5$ give quadratic growth.

\subsection{Distances and vertex coordinates}
\begin{lemma}\label{lem:stability-geometry}
For $P\in\mathcal P_n(A)$ we have
\[
 C_n^{-1}\rho_n(P)\le\mathcal A_n(P)\le C_n\rho_n(P),\qquad
 \min\{1,\mathcal H_n(P)\}\le C_n\rho_n(P).
\]
If $\mathcal A_n$ is small enough, $P$ is a convex $n$-gon. Both boundary and closure Hausdorff distances to $R_n$, minimized over rigid motions and divided by $\sqrt A$, are then comparable to $\rho_n$.
\end{lemma}
\begin{proof}
We scale to $A=1$. When $\rho_n$ is small, all exterior angles remain positive. Linear interpolation matches corresponding edges to within the vertex error, and the same holds for the convex hulls. Strips of this width along the sides and disks at the endpoints give the area bound. For larger $\rho_n$ we use $\mathcal A_n\le2$ and the truncation of $\mathcal H_n$.

For the reverse implication we choose rigid motions such that $|P_j\triangle R_n|\to0$ in a fixed frame. Each ball centered on an open side of $R_n$ meets both $R_n$ and its complement in positive area, so its center is approached by $\partial P_j$. We pass to a subsequence with constant side count and label the edges in cyclic order. Each extended side line has a limit or escapes to infinity. The finite limiting lines cover all open regular sides. Since a line distinct from a given side line meets that side in at most one point, all $n$ regular side lines must occur. This exhausts the allowed lines, even for a sequence of nonconvex polygons. Every open regular side is therefore approached pointwise by the corresponding segment.

If a segment extended a fixed distance past a regular endpoint, a subinterval of the excess would stay away from all other limiting lines and from $\overline R_n$. In a small fixed disk centered there, the segment would be the only part of $\partial P_j$ and its chord would approach a diameter. By the Jordan curve theorem one of the two pieces belongs to $P_j$, giving a fixed positive lower bound for $|P_j\setminus R_n|$. This contradiction proves convergence of the endpoints. Incidence now determines the cyclic matching up to reversal, and all exterior angles become positive.

We choose a rigid motion that minimizes the area of the symmetric difference. Such a motion exists by continuity and boundedness of translations giving positive overlap. On a fixed thin rectangle about the middle third of each regular side the corresponding edge is now a graph $y=f(x)$ over $y=0$, with both interiors on the same side of their graphs. The bound $\int |f|\le\mathcal A_n$ controls both affine coefficients on this fixed interval. Each vertex lies on two such extended lines with independent limiting normals, giving vertex error $O_n(\mathcal A_n)$. For larger asymmetry we use $\rho_n\le1$.

For either Hausdorff distance, minimizing frames also give close vertices modulo polygon symmetries. Along a sequence approaching $R_n$ the relative rigid motions are bounded and any limit preserves $R_n$. At each regular vertex we choose two independent directions strictly inside its normal cone. Both support values in these directions are attained at the corresponding vertices for all nearby polygons. Their errors are bounded by either Hausdorff distance, hence so is the vertex error up to a fixed factor.
\end{proof}

\paragraph{An equal-area chart.}
Center $V=(V_i)$ at zero and let $J$ be a quarter-turn. Let $Y$ be the orthogonal complement of the two translations, $V$ and $JV$ in the Euclidean space of vertex lists. The nearby shapes up to isometry have vertices
\begin{equation}\label{eq:vertex-chart}
 P_i(t)=a_\eta(t)(V_i+t\eta_i),\qquad
 \eta\in Y,\quad \|\eta\|=1,\quad |P(t)|=A,\quad a_\eta(t)>0 .
\end{equation}
The area formula gives a smooth factor with uniformly bounded first two derivatives at fixed $A,n$. To invert, we subtract the vertex mean, rotate to annihilate the pairing with $JV$, and rescale to set the pairing with $V$ equal to $\|V\|^2$. Subtracting $V$ recovers $t\eta$. These operations are smooth near $V$ and polygon symmetries preserve the resulting norm, so $|t|\asymp_n\sqrt A\,\rho_n(P(t))$ by comparison with a minimizing frame.

\paragraph{Uniform angular bounds.} We apply the compactness result of Section~\ref{sec:all-caps} on $\mathcal I$.
On nondegenerate triangles identified affinely, we use minimizers normalized by $\int u_j^{q_j}=1$. Their energy densities pulled back with Jacobians converge almost everywhere by interior convergence and in integral by convergence of the minima. Nonnegativity gives $L^1$ convergence. The transverse densities for $B_q$ converge almost everywhere, including at zero gradient, and are bounded by the energy densities. Hence $j_q,B_q,j_q'$ and the lower bound in \eqref{eq:angular-curvature}--\eqref{eq:curvature-endpoint} are jointly continuous in the angle and exponents. On compact interior angle intervals the curvature bound has positive minimum. For fixed $n\ge4$ the tangent parameters $m,b,\omega_n-b$ of Theorem~\ref{art:Q} are uniformly positive.

\subsection{Compactness of minimizing sequences}
\begin{prop}\label{prop:stability-global}
Fix $A>0$. If $P_j\in\mathcal P_n(A)$, $(p_j,q_j)\in\mathcal I$ and $D_{n,p_j,q_j}(P_j)\to0$, then after rigid motions
\[
 |P_j\triangle R_n|\to0,\qquad d_H(\partial P_j,\partial R_n)\to0 .
\]
Eventually $P_j$ is a convex $n$-gon and its vertices converge in cyclic order to those of $R_n$.
\end{prop}
\begin{proof}
Starting with any subsequence, extract converging exponents and suppress their indices in estimates. Continuity and the strict decrease of $\Sfun(R_n)$ with $n$ force exactly $n$ sides eventually. For $n=3$ the triangle lies in a strip of width $2A/D$ for diameter $D$. The one-dimensional Dirichlet estimate and H\"older give $\Sfun(P_j)\ge A^{1-p/q}(D/(2A))^p$. The vertices are bounded up to translation, and every vertex limit has area $A$ and is regular by continuity and Theorem~\ref{thm:finite}.

For $n\ge4$ we use the support $m(h-b)$ tangent at $\omega_n=2\pi/n$. For $n=4$ the same tangent formula at $x=\pi/4$ gives $0<b\le\pi/2-1$, so $3b<\pi$. Four reflected copies of a triangle of opening $\pi/2$ form a rhombus whose full quotient is $4^{1-p/q}$ times the mixed one by even extension and symmetry of the normalized positive minimizer. Theorem~\ref{thm:finite} gives strictness for unequal legs, so Lemma~\ref{lem:cap-transfer} gives a unique cap of equality in every case.

\paragraph{Cells with positive limiting mass.}
By Lemma~\ref{partition} there are at most $n(n+1)$ cells, each with at most $2n$ sides. We pass to a subsequence with a fixed cell count and denote the cells, areas, actual openings and mixed constants by $V_{ij}, A_{ij}, g_{ij}$ and $J_{ij}=\mathcal J_{p_j,q_j}(V_{ij})$.

Let $p$ now denote the limit of $p_j$. We choose $1<r<\min\{2,p\}$ with $2r/(2-r)>2p+\delta$ for some $\delta>0$. Such an $r$ exists since $p>1$. For the positive extremals normalized by $\int_{P_j}u_j^{q_j}=1$, H\"older gives, for large $j$,
\[
 \|\nabla u_j\|_r\le A^{1/r-1/p_j}S_{p_j,q_j}(P_j)^{1/p_j}\le C .
\]
The planar Sobolev inequality applied to the zero extensions, followed by H\"older on their supports of area $A$, bounds them in $W^{1,r}(\mathbb R^2)$. In cell estimates $p,q$ again stand for $p_j,q_j$. Put
\[
 \mu_{ij}=\int_{V_{ij}}u_j^q,\quad E_{ij}=\int_{V_{ij}}|\nabla u_j|^p,\quad
 r_0=p/q,\quad c_0=(2\pi-nb)/A,\quad K=mc_0.
\]
The cell comparison gives
\begin{align*}
 J_{ij}&\ge m(g_{ij}-b)\ge K A_{ij},\\
 E_{ij}&\ge (J_{ij}/A_{ij})^{p/2} A_{ij}^{1-r_0}\mu_{ij}^{r_0}
       \ge K^{p/2} A_{ij}^{1-r_0}\mu_{ij}^{r_0}.
\end{align*}
The final terms sum to at least $K^{p/2}A^{1-r_0}=\Sfun(R_n)$ by Jensen, including $r_0=1$, so each energy gap tends to zero. We extract convergent masses and call an index active when its limiting mass is positive. At least one is active. For such indices $A_{ij}^{1-r_0}\mu_{ij}^{r_0}$ stays positive uniformly, so
\[
 J_{ij}/A_{ij}-K\to0,\quad
 g_{ij}-b-c_0 A_{ij}\to0,\quad
 E_{ij}-s_{p,q}(V_{ij})\mu_{ij}^{r_0}\to0.
\]
We normalize each active base to length one. Since $g_{ij}\ge b$ and $J_{ij}$ is bounded, the fiber estimates of Section~\ref{sec:all-caps} bound normalized areas above and away from zero. They bound $J_{ij}$ below, hence also the original areas. We extract limits in the compact cap family, retaining the two enclosing rays. In the limit the assigned opening $\lim g_{ij}$ is at most the opening of the limiting cell. By continuity, equality in the supporting inequality holds at the assigned opening. Each limit must therefore be isosceles with opening $\omega_n$. The original areas tend to $(\omega_n-b)/c_0=A/n$, so at most $n$ indices are active.

\paragraph{Trace matching.}
Fix the base midpoint and direction of one active cell. After extraction each active cell either escapes bounded sets or converges to a triangle of area $A/n$ in this frame. These triangles have disjoint interiors. The zero extensions converge along a subsequence weakly in $W^{1,r}(\mathbb R^2)$ and strongly in $L^{2p+\delta}_{\rm loc}$ to a function $u$, where $p$ denotes the limit exponent. Duality on balls and exhaustion give finite $p$-energy. For any compact set $K'$ disjoint from the closed limiting triangles,
\[
 \int_{K'} u_j^{q_j}\le\sum_{i\ {\rm inactive}}\mu_{ij}\longrightarrow0
\]
for large $j$. Strong local convergence therefore gives $u=0$ almost everywhere outside these triangles.

On each limiting triangle $T$ the $q$-mass of $u$ is the positive limiting cell mass by strong local convergence and convergence of the cells in measure. To recover zero trace on the base, compose the extensions with similarities tending to the identity taking the limiting base to the moving bases. Testing against smooth functions shows that the weak local $W^{1,r}$ limit is unchanged. The traces on the fixed segment vanish and pass to the limit. Interior exhaustion, the vanishing cell gap and continuity now give
\[
 \int_T|\nabla u|^p\le s_{p,q}(T)\left(\int_T u^q\right)^{p/q}.
\]
Since $u$ vanishes on the base, we obtain the reverse bound by definition of $s_{p,q}(T)$. Uniqueness and reflection identify $u|_T$ with a positive multiple of the regular polygon minimizer on one sector.

On each leg its trace decreases strictly from the apex to zero at the base. The concave transform in Proposition~\ref{prop:leg-comparison} has a unique maximum at the center, since another maximum and its rotations would give an open set of constancy, contrary to the positive forcing. This gives strict decrease on radii. For the endpoint limit let $d$ be inward distance to a supporting line, $L$ the width in that direction and $M$ a bound on the source, available from the central maximum. The barrier
\[
 U(d)=\int_0^d [M(L-z)]^{1/(p-1)}\,dz
\]
satisfies $-\Delta_p U=M$ and is nonnegative on the boundary. By comparison the limit at every vertex is zero.

The two traces of a global $W^{1,r}$ function across a segment agree. Deleting finitely many endpoints and isolated intersections, each free leg must overlap an edge across it in positive length, or its positive trace would face zero. This edge cannot be a base. The traces agree almost everywhere on the overlap and hence everywhere there by continuity. Each decreases strictly from its own apex, so the two leg directions from the apices agree. The legs have equal lengths. A shift would put a zero endpoint inside the other leg, where its trace is positive, so the legs coincide with a common apex and the neighbor is the reflected sector.

To see this, parametrize a common line in the shared direction. The two open leg intervals have the same length. If their left endpoints differ and the overlap is nonempty, the smaller right endpoint is an interior point of the other interval. Equality of the two continuous traces up to that endpoint contradicts the barrier estimate. With identical intervals their interiors lie on opposite sides of the line by disjointness. Two different neighbors on that side would therefore have identical interiors, which is impossible.

Successive reflections produce all $n$ sectors about this apex, and these fill a regular polygon of area $A$, leaving no escaping active cell or residual area. Convergence of the cells in measure gives $|P_j\triangle R_n|\to0$, and Lemma~\ref{lem:stability-geometry} finishes the proof.
\end{proof}

\begin{corollary}\label{cor:stability-nonconvex}
For $P\in\mathcal P_n(A)$ and each $\eta>0$, $D_{n,p,q}(P)$ is bounded below by a positive constant depending only on $n,\eta,p_-,p_+$ outside the convex $n$-gons whose vertices can be matched to those of $R_n$ within $\eta\sqrt A$ by a rigid motion. In particular, for nonconvex polygons and for polygons with fewer than $n$ sides, the deficit has a positive lower bound independent of area.
\end{corollary}
\begin{proof}
We scale to area one. A sequence contradicting either assertion would contradict Proposition~\ref{prop:stability-global}.
\end{proof}

\subsection{A quadratic estimate by Steiner symmetrization}
\begin{prop}\label{prop:stability-small}
For $A=\pi$ let $P$ be a sufficiently small vertex perturbation of $R_n$. If $n=3,4$, or if $P$ is an affine image of $R_n$ for any $n\ge3$, then
\begin{equation}\label{eq:stability-small}
 D_{n,p,q}(P)\ge c\inf_\gamma\max_i|P_i-\gamma V_i|^2
\end{equation}
for corresponding cyclic vertex lists, with $\gamma$ ranging over rigid motions.
\end{prop}
\begin{proof}
We apply \eqref{eq:stability-slope} on a fixed interval $I$ whose fibers meet two open sides of the regular polygon transversely. For nearby polygons and directions, we rotate to keep the fibers vertical. The $C^1$ compactness of Section~\ref{sec:all-caps} and the boundary point lemma give a common positive lower bound for $|u_y|$ near the endpoints of the vertical segments and for $u$ between them. The implicit function theorem thus gives a common $t_0$ and uniform bounds in the strip estimate.

\paragraph{Affine images, including all triangles.}
Up to isometry let $P=MR_n$ with $\det M=1$ and $M$ close to the identity. For each unit reflection axis $v$ and perpendicular $e$ we take fibers along $Me$ over an interval away from projected vertices. Their midpoint line has direction $Mv$, hence $|\ell|=|Mv\cdot Me|/|\det(Mv,Me)|=|v\cdot M^TM e|$. The symmetral is again an affine image, so Theorem~\ref{thm:finite} bounds its quotient below by $\Sfun(R_n)$. For traceless symmetric $S$, $\max_v|v\cdot S e|$ is a norm since a nonzero matrix of this kind has only two principal axes. We apply \eqref{eq:stability-slope} over these finitely many axes with $S$ the traceless part of $M^TM$. Then
\[
 \Sfun(P)-\Sfun(R_n)\ge c\|S\|_{\rm F}^2\ge c'\|M^TM-I\|_{\rm F}^2.
\]
The eigenvalues of $M^TM$ are reciprocal and straddle one. Polar decomposition now bounds the vertex errors after rotation.

\paragraph{Quadrilaterals.}
Put a diagonal at $(\pm d/2,0)$ and the other vertices at $(a,h),(b,-k)$, $h,k>0$. For the square $d=d_0=\sqrt{2\pi}$ and $h=k=d_0/2$. We use the successive symmetrals of Theorem~\ref{thm:finite}. Horizontal midpoint slopes $a/h,-b/k$ above and below the diagonal contribute at least $c(a^2+b^2)$ in passing to the kite. Its vertical midpoint $(h-k)(1-2x/d)/2$ for $0<x<d/2$ contributes at least $c(h-k)^2$ in passing to the rhombus. In both applications of \eqref{eq:stability-slope} we use fixed intervals compactly inside $(0,d_0/2)$ or its negative. The rhombus is the affine image with diagonal factors $d/d_0,d_0/d$, since $d(h+k)=d_0^2$. For the rhombus the deficit is at least $c(d-d_0)^2$. Since $h+k=d_0^2/d$, we have $|h+k-d_0|\le C|d-d_0|$ for $d$ near $d_0$. Thus the three bounds control the sum of the squared vertex displacements, and $\Sfun(R_n)$ is uniformly bounded above.
\end{proof}

\subsection{A quadratic lower bound near the isosceles triangle}
\begin{lemma}[A quadratic lower bound for triangles with unequal legs]\label{lem:stability-skew}
Fix $n\ge5$, $\omega_n=2\pi/n$. For a triangle $T=OAB$ of opening $h$ at $O$ and base $AB$, set $\xi=\frac12|\log(OB/OA)|$. For some uniform $\rho,c_0,c_1>0$,
\begin{align}
 \mathcal J_{p,q}(T)-j_q(h/2)&\ge c_0\xi^2
          &&(|h-\omega_n|+\xi<\rho),\label{eq:stability-skew}\\
 \mathcal J_{p,q}(T)-m(h-b)&\ge c_1\big((h-\omega_n)^2+\min\{\xi^2,1\}\big)
          &&(0<h<\pi),\label{eq:stability-triangle}
\end{align}
where $m,b$ are the tangent parameters of Theorem~\ref{art:Q}.
\end{lemma}
\begin{proof}
At area one put $s=s_{p,q}(T)$. By Proposition~\ref{prop:leg-comparison}, $\partial_\xi s\ge c\xi$ uniformly near $(\omega_n,0)$. Since $\mathcal J_{p,q}=s^{2/p}$ and $s$ stays in a compact positive interval, integration proves \eqref{eq:stability-skew}.
By Theorem~\ref{thm:angular-convexity} the tangent gap for $j_q(h/2)$ dominates $c(h-\omega_n)^2$ locally and hence on $(0,\pi)$ by convexity and boundedness of the interval. For $|h-\omega_n|<\rho/3$ and $\xi\ge\rho/3$ we use monotonicity in $\xi$ at these acute openings to compare with $\xi=\rho/3$. Elsewhere outside the local range the tangent gap absorbs $c\min\{\xi^2,1\}$, which proves \eqref{eq:stability-triangle}.
\end{proof}

\subsection{A supporting bound in the two base angles and the area}
\begin{lemma}\label{lem:stability-double-support}
Fix $n\ge5$, $\omega_n=2\pi/n$ and the same $m,b$. In a convex cap $Q$ with base angles $\alpha,\beta$ put $g=\pi-\alpha-\beta>0$, $J=\mathcal J_{p,q}(Q)$ and let $S$ be its area after scaling the base to length one. Write
\[
 E=(g-\omega_n)^2+(\alpha-\beta)^2,\quad S_*=\tfrac14\cot(\omega_n/2),\quad
 J_*=m(\omega_n-b),\quad B_*=J_*\log(J_*/S_*).
\]
For some uniform $\rho,\varepsilon,C,\gamma>0$,
\begin{align}
 S^{1-\tau}J^\tau&\ge m(g-b)+\varepsilon E+(\tau-1)B_*-C(\tau-1)^2
          &&(|\tau-1|\le\rho),\label{eq:stability-tilted-support}\\
 J-m(g-b)&\ge\gamma\big(E+(S-S_*)^2\big)
          &&(g\ge b/2).\label{eq:stability-double-support}
\end{align}
\end{lemma}
\begin{proof}
We work with unit bases. For triangles \eqref{eq:stability-triangle} gives $J\ge m(g-b)+2\varepsilon E$ for some $\varepsilon>0$. Near $\omega_n$ the sine rule used above gives $|\alpha-\beta|\le C_1\min(\xi,1)$, and elsewhere $|\alpha-\beta|\le C_1|g-\omega_n|$.

\paragraph{Varying the exponent.}
Write $\ell=\tau-1$ and let $k(\alpha,\beta)$ denote the right side of \eqref{eq:stability-tilted-support}. We shrink $\varepsilon,\rho$ so that $\rho<1/4$, both partial derivatives of $k$ are negative and $k<0$ for $g\le b/2$. This works for all $C\ge0$ by uniform positivity of $m,b$ and boundedness of $B_*$. For $g\ge b/2$ the fiber bounds of Section~\ref{sec:all-caps} give
\[
 S\le\tfrac14\cot(b/4),\qquad J\ge C_2/S,\qquad
 S^{1-\tau}J^\tau\ge C_2^\tau S^{1-2\tau}
\]
with $C_2>0$. Hence small areas are excluded uniformly since $k$ is bounded above. On the remaining compact triangle family
\[
 |J\log(J/S)-B_*|\le C_3\sqrt E .
\]
The two base angles determine the triangle smoothly near contact. An affine transport fixing the base with linear part $I+O(\sqrt E)$ compares areas and mixed quotients in both directions up to factors $1+O(\sqrt E)$ uniformly for bounded exponents. Near the contact point this gives the following inequality, and elsewhere it follows by compactness:
\[
 S^{1-\tau}J^\tau\ge J+\ell J\log(J/S)
 \ge m(g-b)+2\varepsilon E+\ell B_*-C_3|\ell|\sqrt E .
\]
We take $C\ge C_3^2/(4\varepsilon)$, proving \eqref{eq:stability-tilted-support} for triangles.

\paragraph{Transfer to caps.}
We apply \eqref{eq:cap-reduction} with $K=k$ at fixed $p,q,\tau$. Its angle Hessian is $4\varepsilon I$ and its partial derivatives are negative. With $C$ now fixed shrink $\rho$ to keep the ratio at the reference triangle uniformly positive. Fix a vertex bound and allow assigned base angles at least as large as the actual angles. Wherever the numerator is positive, both assigned and actual openings exceed $b/2$. Thus the fiber bounds permit restriction to $S\ge\sigma_0>0$ and $k\ge\eta_0>0$ so that on either cutoff boundary the ratio is strictly below the maximum. These restrictions give the required compact family, including for exponents approaching $p$ from below with $k,\tau$ fixed. The maximum over caps therefore equals the maximum over triangles. Since the bound on the number of vertices was arbitrary, this holds for all caps.

\paragraph{Recovering the area.}
Since \eqref{eq:stability-tilted-support} holds for $\tau$ on both sides of one, it controls the derivative $J\log(J/S)$ of $S^{1-\tau}J^\tau$ at $\tau=1$.
Assume $g\ge b/2$ and put $D=J-m(g-b)$, $B=J\log(J/S)$. For $D\ge1$ boundedness of $E,S$ suffices. Otherwise, $S,J$ stay in compact positive intervals, so $S^{1-\tau}J^\tau\le J+\ell B+C_4\ell^2$. Together with \eqref{eq:stability-tilted-support} this gives
\[
 D\ge\varepsilon E+\ell(B_*-B)-(C+C_4)\ell^2 .
\]
We choose $\ell=\theta(B_*-B)$ with fixed $\theta>0$ so small that $|\ell|\le\rho$ and $(C+C_4)\theta\le1/2$. Then
\[
 D\ge\varepsilon E+\tfrac{\theta}{2}(B-B_*)^2,\qquad
 (J-J_*)^2=(D+m(g-\omega_n))^2\le C_5D .
\]
Since $S=J\exp(-B/J)$ has bounded derivatives on these ranges, \eqref{eq:stability-double-support} follows.
\end{proof}

\subsection{Quadratic bounds for the polygon}
\begin{proof}[Proof of Theorem~\ref{art:R}]
We scale to $A=\pi$ and put $D=D_{n,p,q}(P)$. By Corollary~\ref{cor:stability-nonconvex} and Lemma~\ref{lem:stability-geometry} it suffices for \eqref{eq:stability-main} to prove $\rho_n^2\le C D$ for small $D$. Proposition~\ref{prop:stability-small} handles $n=3,4$.

\paragraph{Lower bound for $n\ge5$.}
At small deficit $P$ is a convex $n$-gon. We use the convex case of Lemma~\ref{partition} with $c_0=(2\pi-nb)/A$. The cells $Q_i$ have the entire sides $P_iP_{i+1}$ as bases. At $P_i$ the cells $Q_{i-1}$ and $Q_i$ fill the interior angle. Writing $\alpha_i,\beta_i$ for the initial and terminal base angles, $g_i=\pi-\alpha_i-\beta_i$ and $A_i=|Q_i|$, we obtain
\[
 \angle P_i=\beta_{i-1}+\alpha_i,\qquad
 \sum_i g_i=2\pi,\qquad g_i=b+c_0A_i .
\]

Set $J_i=\mathcal J_{p,q}(Q_i)$, $S_i=A_i/\ell_i^2$ for side length $\ell_i$, and $\mu_i=\int_{Q_i}u^q$ for a minimizer with $\int_P u^q=1$. All areas and masses are uniformly bounded below and $J_i/A_i$ bounded above. For any sequence with $D\to0$ the proof of Proposition~\ref{prop:stability-global} gives, after extraction, $n$ active cells in this partition, areas tending to $A/n$ and ratios approaching $K=mc_0$.

We subtract the lower bound obtained by summing the energies of the cells. The derivative of $x^{p/2}$ is uniformly positive on the compact range of the ratios and $K$. With $r_0=p/q$, Lemma~\ref{lem:stability-double-support} gives
\begin{align*}
 D\,\Sfun(R_n)
 &\ge\sum_i A_i^{1-r_0}\mu_i^{r_0}\big[(J_i/A_i)^{p/2}-K^{p/2}\big]\\
 &\ge c\sum_i [J_i-m(g_i-b)]\\
 &\ge c'\sum_i\big[(g_i-\omega_n)^2+(\alpha_i-\beta_i)^2+(S_i-S_*)^2\big].
\end{align*}
By $A_i=(g_i-b)/c_0$ and $\ell_i=\sqrt{A_i/S_i}$, the side lengths and both base angles are within $O(\sqrt D)$ of their regular values. The same holds for the exterior angles of the polygon. Aligning the first vertex and the direction of the first side, and summing first the exterior angles and then the side vectors, we obtain vertex errors $O_n(\sqrt D)$.

\paragraph{Upper bound for every $n$.}
For small $\mathcal A_n$ we use \eqref{eq:vertex-chart} with $|t|\le C_n\mathcal A_n$. Transport the minimizer $u$ on $R_n$ with $\int_{R_n}u^q=1$ to $P(z)$ along the same chart direction by the linear map $M_i(z)$ on each triangle joining the center to a side. This map fixes the origin and sends the other vertices to $P_i(z),P_{i+1}(z)$. For small $|z|$ these maps fit to a homeomorphism. Their matrices and inverses have uniformly bounded derivatives through order two. The transported quotient divided by $\Sfun(R_n)$ defines $F(z)\ge1=F(0)$ by Theorem~\ref{art:Q}, so $F'(0)=0$. The first two derivatives of
\[
 \det M_i(z)\,|M_i(z)^{-T}\nabla u|^p
\]
are bounded by $C|\nabla u|^p$ by factoring out $|\nabla u|^p$ and using smoothness on the unit circle, with zero contribution at zero gradient even for $p<2$. The transported mass stays bounded away from zero with bounded derivatives by the determinant formula. Thus $|F''|\le C$, giving $D\le F(t)-1\le Ct^2$ and \eqref{eq:stability-upper}.

For $P_t=\operatorname{diag}(e^t,e^{-t})R_n$ the same test function gives $D_{n,p,q}(P_t)\le C_p t^2$ for small $|t|$, uniformly in $n,q$. A single matrix of determinant one acts on every sector, preserving the mass. Center $R_n$ at zero with one vertex on the positive horizontal axis. Matching error $r$ moves the vertex mean by at most $r$ and each distance to it by at most $2r$. The chosen distance is multiplied by $e^t$, so Lemma~\ref{lem:stability-geometry} gives $\mathcal A_n(P_t)\ge c_n|t|$, excluding any smaller power.

\paragraph{Bounded deficits and endpoints.}
The eigenvalue case is $q=p$. The transform $1-(1+D)^{-\nu}$ gives the bounded Sobolev deficit at $\nu=1$ and the relative torsion loss at $q=1$, $\nu=1/(p-1)$. For either choice this is uniformly comparable to $\min\{D,1\}$ by concavity on $[0,1]$ and monotonicity thereafter, which gives all lower estimates since the distances in \eqref{eq:stability-main} are bounded or truncated. The upper estimates follow from \eqref{eq:stability-upper} near equality and $1\le\mathcal A_n^2/\eta^2$ for $\mathcal A_n\ge\eta$, proving \eqref{eq:stability-bounded} and the torsion assertions.
\label{end:stability}
\end{proof}

\begin{corollary}[Hausdorff distance of the closures]\label{cor:closure-distance}
Fix $n\ge3$ and a compact interval $I\subset(1,\infty)$. Let
$d(P,R_n)=\inf_\gamma d_H(\overline P,\gamma\overline{R_n})$, where $\gamma$ ranges over rigid motions. For $p\in I$ and $P\in\mathcal P_n(A)$,
\[
 \min\left\{\frac{\lambda_{1,p}(P)}{\lambda_{1,p}(R_n)}-1,\
      1-\frac{T_p(P)}{T_p(R_n)}\right\}
 \ \ge\ c_{n,I}\min\{1,d(P,R_n)^2/A\}
\]
with $c_{n,I}>0$ independent of $A$.
\end{corollary}
\begin{proof}
For small $\rho_n(P)$, Lemma~\ref{lem:stability-geometry} gives $d(P,R_n)/\sqrt A\le C_n\rho_n(P)$.
For $\rho_n(P)$ bounded away from zero the truncated distance is at most one.
In both cases the result follows by applying Theorem~\ref{art:R} at $q=p$ and $q=1$.
\end{proof}
At $p=2$ we gave explicit constants in \cite[Theorem~6.1]{Wang}. In the normalization of that theorem,
\[
 \min\left\{\frac{T_2(R_n)-T_2(P)}{A^2},
        A\big(\lambda_{1,2}(P)-\lambda_{1,2}(R_n)\big)\right\}
 \ge c_n^{\rm W}\min\{1,d(P,R_n)^2/A\},
\]
where $c_n^{\rm W}=(18432\pi^6n^5)^{-1}$ for $n\ge5$ and $c_n^{\rm W}=10^{-18}$ for $n=3,4$. The relative deficits in Theorem~\ref{art:R} differ by factors determined by the regular polygon. Our constants are uniform on compact exponent ranges and are nonexplicit because the proof uses compactness.

\subsection{Adding a side at a convex corner}
\begin{prop}\label{prop:cut}
Let $P$ have area $A$ and a convex vertex of angle $\omega$. Cut off the triangle whose two adjacent legs have length $t$, and rescale the truncated polygon to area $A$, obtaining $\widehat P_t$. For fixed $P,p,q$,
\[
 \frac{\Sfun(\widehat P_t)}{\Sfun(P)}
 =1-\frac{\kappa\sin\omega}{4A}\,t^2+o(t^2).
\]
The new polygon is simple for sufficiently small $t$, and convex if $P$ is convex.
\end{prop}
\begin{proof}
We place the vertex at the origin and take the local wedge $|\theta|<\omega/2$. Choose $1<\ell<\pi/\omega$ and let $f(\theta)=\cos(\ell\theta)>0$ on the closed wedge. Direct differentiation gives
\[
 \Delta_p(rf)=r^{-1}(f+f'')(f^2+(p-1)f'^2)(f^2+f'^2)^{(p-4)/2}.
\]
Its angular factor is strictly negative. By continuity there is some $1<\gamma<p'$ near one with $-\Delta_p(r^\gamma f)\ge c r^{(\gamma-1)(p-1)-1}$ on the wedge. The exponent is negative. The bounded positive extremal has bounded right side $\Sfun(P)u^{q-1}$. A large multiple of $r^\gamma f$ dominates this right side under $-\Delta_p$ and dominates $u$ on the outer arc and wedge sides. Weak comparison gives $u=O(r^\gamma)$. The supersolution inequality through the tip also follows by removing a circle and passing to radius zero in the flux formula. Testing the equation with $u$ times a cutoff gives
\[
 \int_{P\cap B_t}|\nabla u|^p
 \le C\left(t^{-p}\int_{P\cap B_{2t}}u^p+\int_{P\cap B_{2t}}u\right)
 =O(t^{2+p(\gamma-1)}+t^{2+\gamma})=o(t^2).
\]
A cutoff vanishing in $B_t$ and identically one outside $B_{2t}$ with derivative $O(1/t)$ changes both the energy and $q$-mass by $o(t^2)$. The cutoff gradient contributes $O(t^{-p}\int_{B_{2t}\cap P}u^p)=o(t^2)$, and the removed triangle lies in $\overline B_t$, which gives the upper estimate $\Sfun(P)+o(t^2)$ for the unscaled truncated domain. The lower estimate $\Sfun(P)$ follows from domain monotonicity. The truncated domain has area $A-\tfrac12 t^2\sin\omega$, and scaling proves the formula.
\end{proof}

\section{Regular polygons and the gain from an additional side}\label{sec:disk-limit}
In this section $|P|=\pi$. Write $B_A$ for a disk of general area $A$ when scaling the conclusions. The inradius of $R_N$ is $\sqrt{(\pi/N)/\tan(\pi/N)}$, so rearrangement and domain monotonicity give only
\[
 1\le b_N\le\left(\frac{N\tan(\pi/N)}{\pi}\right)^{\kappa/2}
 =1+\frac{\kappa\pi^2}{6N^2}+O_{p,q}(N^{-4}).
\]
The actual deficit is one order smaller. We determine its leading coefficient and the difference between consecutive side counts.
For $p=2$ the endpoint expansions are studied in \cite{Berghaus,GHLZ}. Under the weaker constraint of at most $N$ convex vertices, the infimum of the relative torsion deficit at $p=2$ is $8\zeta(3)N^{-3}-16\zeta(4)N^{-4}+O(N^{-5})$ by \cite[Theorem~20.2]{Wang}. Our leading coefficient below reduces to $8\zeta(3)$ in this case. We use the nonlinear Kohler--Jobin inequality of Brasco~\cite[Theorem~1.1]{Brasco} for $q>1$. For $q=1$ the same formula is an identity. In our notation the torsion used there is $T_p^{p-1}$, and the power of $T_p$ after conversion is determined by dilation.
\begin{equation}\label{eq:KJ}
 \frac{\Sfun(P)}{\Sfun(B)}
 \ge \left(\frac{T_p(B)}{T_p(P)}\right)^{\kappa/(2+p')},\qquad |P|=|B|.
\end{equation}

\begin{mainthm}[Regular polygons and the disk]\label{art:S}
For fixed $1<p<\infty$ and $1\le q\le p$ put $C_{p,q}=p\kappa\zeta(3)/\sqrt{p-1}$ and $C_T(p)=p'(p'+2)\sqrt{p-1}\,\zeta(3)$. Then
\begin{align}
 b_N&=1+C_{p,q}N^{-3}+O_{p,q}(N^{-4}),\label{eq:mainreg}\\
 b_N-b_{N+1}&=3C_{p,q}N^{-4}+O_{p,q}(N^{-9/2}),\label{eq:maingap}\\
 1-T_p(R_N)/T_p(B)&=C_T(p)N^{-3}+O_p(N^{-4}).\label{eq:sharp-convex-T}
\end{align}
Both the simple and convex classes have the same sharp constants. In particular,
\begin{equation}\label{eq:mainconv}
 \inf_{P\in\mathcal P_N(A)}\frac{\Sfun(P)}{\Sfun(B_A)}
 =\inf_{P\in\mathcal C_N}\frac{\Sfun(P)}{\Sfun(B)}
 =b_N .
\end{equation}
\end{mainthm}
Equation~\eqref{eq:mainconv} and its torsion counterpart follow from Theorem~\ref{art:Q}. We prove the upper bound by a test function for every $q$ and the lower bound by a divergence constraint at $q=1$ followed by \eqref{eq:KJ}. Convexity in the side count then determines the first difference.

\subsection{A boundary layer test function for the disk extremal}\label{sec:regular}
\begin{prop}\label{prop:disk-trial}
For all $1\le q\le p$,
\[
 1-T_p(R_N)/T_p(B)\le C_T(p)N^{-3}+O_p(N^{-4}),\qquad
 b_N-1\le C_{p,q}N^{-3}+O_{p,q}(N^{-4}).
\]
\end{prop}
\begin{proof}
Let $U$ be the positive radial disk extremal with $\int_B U^q=1$, $\lambda=\Sfun(B)$ and $\alpha_{p,q}=-U'(1)>0$. We continue it across the circle using
\[
 -(r|U'|^{p-2}U')'=\lambda r f_q(U),\qquad
 f_q(z)=|z|^{q-2}z\ (q>1),\qquad f_1(z)=1 .
\]
The flux is nonzero near $1$ and the right side is continuous, so there is a local $C^2$ continuation. The supporting inequality $|w|^q\ge |U|^q+q f_q(U)(w-U)$ holds for $q>1$. For $q=1$ we use $|w|\ge w$, with equality on the disk at $w=U$.

Set $H(z)=|z|^p/p$, $L(z,h)=H(z+h)-H(z)-DH(z)\cdot h$. For $w=U+v$ with zero trace on $R_N$ and $M=\int_{R_N}|w|^q$, we apply the tangent inequality to $M^{p/q}$ at $1$ and integrate the flux equation against $w$. This gives
\begin{align*}
 \int_{R_N}|\nabla w|^p-\lambda M^{p/q}
 \le {}&p\int_{R_N}L(\nabla U,\nabla v)
 -(p-1)\int_{R_N}|\nabla U|^p\\
 &+p(1-1/q)\lambda\int_{R_N}|U|^q+(p/q-1)\lambda .
\end{align*}
The last three terms sum to zero on $B$. Their densities are Lipschitz near $r=1$. In a sector centered at a side normal the boundary is
\[
 \rho(\theta)=\sqrt{\frac{\pi/N}{\tan(\pi/N)}}\sec\theta,\qquad
 |\theta|\le\pi/N,\qquad \|\rho-1\|_\infty=O(N^{-2}).
\]
Subtracting each density's boundary value uses equal area and bounds the sum by $O_{p,q}(N^{-4})$.
\paragraph{A test function in the boundary layer.}
In each sector we introduce the coordinates
\[
 X=N\theta,\qquad Y=N\log(\rho(\theta)/r),\qquad v=N^{-2}V(X,Y).
\]
We extend $V$ periodically in $X$. Its boundary trace is $\psi_N(X)=-N^2U(\rho(X/N))$. Expanding the secant gives
\[
 \psi_N=b+O_{p,q}(N^{-2})\ \text{in }W^{1,\infty}(-\pi,\pi),\qquad
 b(X)=\alpha_{p,q}(X^2/2-\pi^2/6).
\]
The limiting trace $b$ has zero mean and Fourier coefficients $\widehat b(j)=\alpha_{p,q}(-1)^j/j^2$ for $j\ne0$. We use $h=\tan(X/N)$ and $r=\rho(X/N)e^{-Y/N}$. Express gradients in the tangential and outward radial frame. Changing variables in all $N$ sectors gives
\[
 N^3\int_{R_N} L(\nabla U,\nabla v)
 =\int_0^\infty\!\int_{-\pi}^{\pi}
 N^2r^2L\left((0,U'(r)),\frac{(V_X+hV_Y,-V_Y)}{Nr}\right)\,dX\,dY.
\]
The limiting integrand is $G(\xi)=\alpha_{p,q}^{p-2}(\xi_1^2+(p-1)\xi_2^2)/2$. The mode of trace $\widehat b(j) e^{ijX}$ minimizing $\int G$ on the half-cylinder is $\widehat b(j) e^{ijX-|j|Y/\sqrt{p-1}}$. Summing the mode energies gives
\begin{equation}\label{eq:cell-energy}
 \pi \alpha_{p,q}^{p-2}\sqrt{p-1}\sum_{j\ne0}|j||\widehat b(j)|^2
 =2\pi \alpha_{p,q}^p\sqrt{p-1}\,\zeta(3).
\end{equation}

To estimate the error in the upper bound, we retain the modes $1\le|j|\le N$ and cut their extensions off smoothly between heights $H_N=4(1+\sqrt{p-1})\log N$ and $H_N+1$. Write $b^{(N)}$ for their boundary sum. We add $\chi(Y)(\psi_N-b^{(N)})$ for a fixed compactly supported Lipschitz cutoff with $\chi(0)=1$, which restores the boundary trace and makes $v$ vanish near the center. The quadratic energy of this test function is bounded above by \eqref{eq:cell-energy} plus $O_{p,q}(1/N)$. The lift $\chi(b-b^{(N)})$ is orthogonal to the retained modes and has energy $O_{p,q}(\sum_{j>N}j^{-2})$. The lift $\chi(\psi_N-b)$ changes the energy by $O_{p,q}(N^{-2})$. The high-$Y$ cutoff contributes $O_{p,q}(N^{-2})$ by exponential decay.

For the resulting gradient $\xi=\nabla V$,
\[
 \|\xi\|_\infty\le C_{p,q}\log(2N),\qquad
 \int\big((1+Y)|\xi|^2+|\xi|^3\big)\,dX\,dY\le C_{p,q}.
\]
For the retained modes the derivative coefficients are bounded by
$C_{p,q} |j|^{-1}e^{-|j|Y/\sqrt{p-1}}$. The weighted quadratic bound follows from Parseval's identity. Hausdorff--Young from $\ell^{3/2}$ to $L^3$ and exponential decay for $Y\ge1$ give the cubic bound. For the lift, $b$ is Lipschitz and the same Fourier estimates bound the truncated derivatives on its fixed support. Since $|h|=O(1/N)$, $|r-1|=O_{p,q}((1+Y)/N)$ on the support and $U'(1)=-\alpha_{p,q}\ne0$, Taylor's formula bounds the error of the rescaled integrand from $G(\xi)$ by
\[
 \frac{C_{p,q}}{N}\big((1+Y)|\xi|^2+|\xi|^3\big).
\]
The test function has bounded $V$, so $M=1+O_{p,q}(N^{-2})$. We conclude that
\[
 b_N-1\le \frac{p}{\lambda}\,2\pi \alpha_{p,q}^p\sqrt{p-1}\,\zeta(3)N^{-3}
               +O_{p,q}(N^{-4}).
\]
Multiplying the radial equation by $rU'$ and integrating gives the Pohozaev identity $2\pi(p-1)\alpha_{p,q}^p=\kappa\lambda$, which yields $C_{p,q}$. At $q=1$, we use $b_N=(T_p(R_N)/T_p(B))^{1-p}$ and $C_{p,1}=(p-1)C_T(p)$.
\end{proof}

\subsection{A vector field giving the reverse bound for the regular polygon}\label{pq:solenoid}
It suffices to treat the reverse bound for torsion. The radial flux in the unit disk is $\sigma_0(z)=z/2$. For $d=p'$ and every vector field $\sigma\in L^d(R_N;\mathbb R^2)$ with distributional divergence one,
\[
 T_p(R_N)\le\int_{R_N}|\sigma|^d.
\]
We test the divergence equation against the torsion function with zero trace and use H\"older. On the disk the radial field gives equality and $T_p(B)=2\pi\,2^{-d}/(d+2)$. Hence equal area and $\|\rho-1\|_\infty=O(N^{-2})$ give
$\int_{R_N}|\sigma_0|^d=T_p(B)+O_p(N^{-4})$.

Put $a=\sqrt{d-1}$, $b_0(X)=X^2/2-\pi^2/6$, and use the same sector coordinates $X,Y$ as in the test function. On the half-cylinder let
\[
 U_N(X,Y)=\chi_N(Y)\sum_{1\le |j|\le N}
      \frac{\mathrm i\,\operatorname{sgn}(j)}{2a}\frac{(-1)^j}{j^2}
              e^{\mathrm i jX-a|j|Y},
\]
where $\chi_N$ cuts off between $4(1+a^{-1})\log N$ and one unit higher, with uniformly bounded derivative. Set $\phi=N^{-2}U_N$ on each sector. It vanishes near the center, and its two traces on each common radius agree by periodicity and continuity of $\rho$, so it is globally Sobolev. The clockwise quarter-turn of $\nabla\phi$, denoted by $\sigma_1$, has zero distributional divergence, including on the seams. In the tangential and radial frame,
\[
 (\sigma_{1,\theta},\sigma_{1,r})
     =\frac{1}{Nr}\big((U_N)_Y,(U_N)_X+\tan(X/N)(U_N)_Y\big).
\]
The dual bound imposes no boundary condition on the flux. We apply it with $\sigma=\sigma_0+\sigma_1$.

For the linear term, we put $W(r)=r^d/(d\,2^{d-1})$, so that $\nabla W=|\sigma_0|^{d-2}\sigma_0$. Integration by parts gives
\[
 d\int_{R_N}\nabla W\cdot\sigma_1
  =d\int_{\partial R_N}W\,\partial_{\rm ccw}\phi
  =\frac{d\,2^{1-d}}{N^3}\int_{-\pi}^\pi b_0(X)(U_N)_X(X,0)\,dX+O_p(N^{-5}).
\]
Here $\partial_{\rm ccw}$ is the unit tangential derivative in counterclockwise order and boundary integrals use arclength. The constant $W(1)$ cancels, $W(\rho)=W(1)+2^{1-d}N^{-2}b_0+O_p(N^{-4})$, and the trace derivative of $U_N$ has bounded $L^2$ norm. This argument can also be applied sector by sector, with cancellation of the two contributions on each seam.

In the quadratic term the Hessian of $|z|^d$ at a radial vector of length $1/2$ is $d\,2^{2-d}\operatorname{diag}(1,d-1)$ in this frame. The same Fourier estimates as for the test function give $\|\nabla U_N\|_\infty=O_p(\log N)$ and
$\int ((1+Y)|\nabla U_N|^2+|\nabla U_N|^3)=O_p(1)$.
Thus the values of the flux at which we expand lie in an annulus bounded away from zero. The changes from $r=1$ and from $\tan(X/N)=0$, together with the cubic Taylor remainder, contribute $O_p(N^{-4})$ after integration. We obtain
\begin{multline*}
 \int_{R_N}|\sigma|^d
 = T_p(B)+\frac{d\,2^{1-d}}{N^3}\\
 {}\times\left[\int_{-\pi}^\pi b_0(U_N)_X(X,0)\,dX+
       \int_0^\infty\!\int_{-\pi}^\pi \big((U_N)_Y^2+a^2(U_N)_X^2\big)\,dX\,dY\right]
       +O_p(N^{-4}).
\end{multline*}

To see the choice of coefficients, let $U$ denote the series without the cutoff and with all $j\ne0$. Since the nonzero Fourier coefficients of $b_0$ are $(-1)^j/j^2$, we have $U_{YY}+a^2U_{XX}=0$ and $2U_Y(\cdot,0)=-b_0^\prime$ in the trace sense. Integration by parts shows that replacing $U$ by $U+V$ in the bracket adds exactly $\int (V_Y^2+a^2V_X^2)$ for smooth periodic perturbations of compact support in $Y\ge0$. By density this identity extends to periodic $H^1$ perturbations, writing the boundary term as $-\int b_0^\prime V(\cdot,0)$. Thus $U$ minimizes the bracket in this class.
For $U_N$ the first integral in brackets is $-(\pi/a)\sum_{1\le|j|\le N}|j|^{-3}$. Without the cutoff the second equals $(\pi/(2a))\sum_{1\le|j|\le N}|j|^{-3}$, by integration of $e^{-2a|j|Y}$. The cutoff error and the tail of the sum are $O_p(N^{-2})$. The bracket is therefore $-\pi\zeta(3)/a+O_p(N^{-2})$. Dividing by $T_p(B)$ yields the reverse bound in \eqref{eq:sharp-convex-T}, since $1/a=\sqrt{p-1}$. Finally, \eqref{eq:KJ} gives the reverse bound in \eqref{eq:mainreg} because $\kappa C_T(p)/(2+p')=C_{p,q}$, where we use $p'\sqrt{p-1}=p/\sqrt{p-1}$.

\subsection{Asymptotic gain from an additional side}\label{sec:adj}
Direct subtraction of \eqref{eq:mainreg} loses the leading coefficient. Instead we use the strictly convex sequence $d_N=b_N^{2/p}-1$ from Corollary~\ref{cor:missing-sides}. By \eqref{eq:mainreg}, $d_N=DN^{-3}+O_{p,q}(N^{-4})$ with $D=2C_{p,q}/p$. For $k=\lfloor\sqrt N\rfloor$,
\[
 \frac{d_N-d_{N+k}}k\le d_N-d_{N+1}\le\frac{d_{N-k}-d_N}k .
\]
Both secants equal $3DN^{-4}+O_{p,q}(kN^{-5}+N^{-4}/k)$, by Taylor expansion of the leading term and division of the two errors by $k$. The derivative of $(1+d)^{p/2}$ between $d_{N+1}$ and $d_N$ is $p/2+O_{p,q}(N^{-3})$, which proves \eqref{eq:maingap}. Subtracting consecutive first differences gives
\begin{equation}\label{eq:secondupper}
 b_{N+1}-2b_N+b_{N-1}=O_{p,q}(N^{-9/2}).
\end{equation}

\begin{corollary}[Upper bound for the vertex stability coefficient]\label{pq:upper}
For fixed $p,q$, let $\mathfrak c_{N,p,q}$ be the greatest constant in $D_{N,p,q}\ge\mathfrak c_{N,p,q}\rho_N^2$ on the class with at most $N$ sides. Then
\[
 0<\mathfrak c_{N,p,q}\le 3C_{p,q}N^{-4}+O_{p,q}(N^{-9/2})
 \qquad(N\to\infty).
\]
The same bounds hold with $d(P)$ from \eqref{art:distance} in place of $\rho_N(P)$.
\end{corollary}
\begin{proof}
Theorem~\ref{art:R} gives positivity for $\rho_N$ and hence for $d$, since $d(P)\le\rho_N(P)$ by the root mean square bound. At $R_{N-1}$ both distances are one and the deficit is $(b_{N-1}-b_N)/b_N$. We apply \eqref{eq:mainreg} and \eqref{eq:maingap} with the indicated indices.
\end{proof}
\subsection{A cubic lower bound in terms of the convex vertex count}
When $p=2$, we proved a strict comparison with $R_N$ for polygons with at most $N-1$ convex vertices, $N\ge5$, in \cite[Theorem~15.1 and Corollary~15.3]{Wang}, and we treated the local problem with at most $N$ convex vertices in \cite[Theorem~18.4]{Wang}. Here we estimate, for all $p$, the deficit relative to the disk in terms of the number of convex vertices, allowing any number of reflex vertices.
\begin{theorem}[Deficit relative to the disk]\label{pq:turns}
Let $1<p<\infty$, $1\le q\le p$ and let $P$ be a simple polygon of area $\pi$ with $k$ convex vertices. There are positive constants depending only on the indicated exponents such that
\begin{equation}\label{eq:convex-vertex-floor}
 T_p(B)-T_p(P)\ge c_p k^{-3},\qquad
 \Sfun(P)/\Sfun(B)-1\ge c_{p,q} k^{-3}.
\end{equation}
In particular, if $S_{p,q}(P)\le S_{p,q}(R_N)$ then $k\ge c'_{p,q}N$. The power three in both estimates is optimal.
\end{theorem}
\begin{proof}
A competitor is a simple polygon of equal area satisfying $\Sfun(P)\le\Sfun(R_N)$, without a restriction on its total number of sides. Quantitative disk stability \cite{FZ} and \eqref{eq:mainreg} also give
\[
 D_{N,p,q}(P)\ge c_{p,q}\mathcal A_B(P)^2-C'_{p,q}N^{-3},
 \qquad \mathcal A_B(P)=\inf_z|P\triangle(z+B)|/\pi.
\]
Thus $\mathcal A_B(P)=O_{p,q}(N^{-3/2})$ for a competitor, but this does not control a narrow notch. To count convex vertices we instead estimate the energy near a short arc of the disk.

Write $\delta_T(P)=T_p(B)-T_p(P)$ and assume it is sufficiently small, as otherwise the first assertion is immediate after reducing the constant. Translate $P$ so that $B$ realizes its Fraenkel asymmetry. The construction in \cite[Lemma~4.4, (4.13)--(4.15)]{FZ} gives $E=s(P\cap B_{K+3})$ of area $\pi$ with $0\le K\le C_p$, $1\le s\le1+C_p\delta_T(P)$, and $\delta_T(E)\le C_p\delta_T(P)$. The minimum in equation (1.10) there equals $-T_p/p^\prime$ by testing the equation with the solution itself. Thus at fixed area the scale-invariant deficit there equals a positive multiple of $\delta_T$. Quantitative Saint--Venant stability \cite[(1.9)]{FZ} gives $|P\triangle B|\to0$ as $\delta_T(P)\to0$. Since $s\ge1$ and $B\subset B_{K+3}$,
\[
 |E\triangle B|\le s^2 |P\triangle B|+\pi(s^2-1)\longrightarrow0 .
\]
The sets $E$ lie in a fixed ball, so the barycenter of $E$ tends to zero. Recenter $E$ at its barycenter. The circular part of its boundary remains outside $B_2$. The weighted asymmetry $I(E)=\int_{E\triangle B}\big||z|-1\big|\,dz$ tends to zero, and \cite[Theorem~3.3]{FZ} gives $I(E)\le C_p\delta_T(E)$.
For this argument we use the torsion function of the disk (source one), extended radially by $U(z)=2^{-p'/p}(1-|z|^{p'})/p'$. Put $H(z)=|z|^p/p$, $\mathbf g=\nabla U$ and
\[
 L_0(\mathbf g,z)=H(z)-H(\mathbf g)-DH(\mathbf g)\cdot(z-\mathbf g),\qquad
 D(E)=\int_E L_0(\mathbf g,\nabla v),
\]
where $v$ solves the torsion problem on $E$ with the Dirichlet condition. As $DH(\mathbf g)=-z/2$ at the point $z$, integration against $\nabla v$ gives $\int_E DH(\mathbf g)\cdot\nabla v=T_p(E)$. Also $|\mathbf g|^p=2^{-p'}|z|^{p'}$. Consequently,
\[
 p'D(E)=\delta_T(E)+2^{-p'}\left(\int_E |z|^{p'}-\int_B |z|^{p'}\right).
\]
This yields
\begin{equation}\label{eq:turns-cost}
 I(E)+D(E)\le C_p\delta_T(E),
\end{equation}
since equal area and boundedness give $\int_E|z|^{p'}-\int_B|z|^{p'}\le C_p I(E)$.

\paragraph{Boundary graphs.}
At a transverse upward exit from the counterclockwise boundary of a polygonal domain, the oriented edge is leftward. On each chain between consecutive convex vertices the lifted tangent angle is nonincreasing. If $V$ is its total clockwise turn, the chain meets at most $2+V/(2\pi)$ leftward direction intervals $(\pi/2+2j\pi,3\pi/2+2j\pi)$. The sum of all $V$ is less than $k\pi$, by total signed turning. Thus fewer than $3k$ graph pieces account for all upward exits outside the finitely many vertical lines through vertices. Each piece is a convex graph because its slopes decrease as its oriented edges run from right to left. We apply this decomposition to the original polygon after the dilation and translations defining $E$. The transformed boundary agrees with that of $E$ near the upper disk arc under consideration.

Set $f(x)=\sqrt{1-x^2}$ for $|x|<1/8$. Fix an integer $M_0>36$ and divide this interval into $M_0k$ equal open columns $J$ of width $h=1/(4M_0k)$ and let $S_J=\{x\in J,\ |y-f(x)|<h\}$. For every exit graph $g$, we discard the columns containing an endpoint abscissa or an intersection of $g$ with $f-h$ or $f+h$. Since $g-f$ is strictly convex, this discards at most six columns per graph. In each remaining band the exit graphs span the entire interval $J$ and are strictly ordered. Their slopes on its middle three quarters have magnitude at most $20$, by convexity and the oscillation bound $(2+\|f'\|_\infty)h$. On the band $|\,|(x,y)|-1|$ is comparable to $|y-f(x)|$ and $\mathbf g_y\le-c_p<0$.

Denote the contributions to $I(E),D(E)$ from $S_J$ by $A_J,D_J$. Fenchel's inequality and Taylor's formula for $H^*(\xi)=|\xi|^{p'}/{p'}$ on a fixed annulus about the range of $DH(\mathbf g)=-(x,y)/2$ give
\begin{equation}\label{eq:turns-dual}
 L_0(\mathbf g,z)\ge e\cdot(z-\mathbf g)-C_p|e|^2\qquad (|e|\le c_p).
\end{equation}
We extend $v$ by zero. On almost every vertical line any occupied interval $(u,w)$ with both endpoints on actual boundary graphs has zero endpoint traces. Integrating \eqref{eq:turns-dual} with $e=\varepsilon(0,1)$ and $\varepsilon>0$ small gives $\int_u^wL_0(\mathbf g,\nabla v)\,dy\ge c_p(w-u)$ for such an interval inside the band.

\Needspace{31\baselineskip}
\paragraph{A lower bound for one column.}
For each retained column we will show $A_J+D_J\ge c_p h^4$. We first suppose that, for almost every $x$ in the middle half of $J$, no occupied component touching $f-h$ terminates in $[f-3h/4,f+3h/4]$. Here $f=f(x)$. If the bottom component reaches above $f+3h/4$, or the top component extends down to $f-h/4$, then $[f+h/4,f+h/2]$ is occupied and the weighted excess along the line is at least $c h^2$. Otherwise, the bottom component is absent or ends below $f-3h/4$ and all occupied portions of $[f-h/2,f-h/4]$ belong to intervals with both endpoints on actual boundary graphs. If half this test interval is missing, its weighted deficit is at least $c h^2$. If more than half is occupied, the preceding endpoint estimate gives energy at least $c_ph$. Integration over $x$ yields $A_J+D_J\ge c_ph^3$.

In the remaining case we choose a nonexceptional $x_*$ in the middle half where the bottom component ends in $[f-3h/4,f+3h/4]$. It ends on the lowest exit graph $g$. Put $d=\delta_0 h$ and $J_*=(x_*-d,x_*+d)$, where $\delta_0>0$ is fixed with $\delta_0(20+\|f'\|_\infty)<1/8$. The slope bounds imply $|g-f|\le7h/8$ throughout $J_*$. We consider the strip $V=\{x\in J_*,\ g(x)-d<y<g(x)\}$, which may meet the complement of $E$. Let $M$ be the set of $x\in J_*$ for which $(f(x)-h,g(x))$ contains a subset of positive length outside $E$ on the vertical line at $x$. For almost every $x\in M$, this interval has just one entry $b>f-h$ and the occupied interval below $g$ is $(b,g)$, since $g$ is the lowest exit. If $g-b\ge h/32$, the endpoint estimate gives energy at least $c_p h$ along the line. Otherwise, $b\ge f-29h/32$, so at least $h/16$ near the bottom is missing at distance comparable to $h$ from the circle. Integrating the two estimates over $M$ gives
\[
 h^2|M|\le C_p(A_J+hD_J),\qquad |V\setminus E|\le d|M|.
\]

We choose a nonnegative nonzero even smooth $\eta$ supported in $(-1/2,1/2)$ and a smooth cutoff $\zeta$ on $[0,\infty)$ with support in $[0,1)$ and $\zeta(0)=1$. With $t=x-x_*$ we put $s=t\eta(t/d)\zeta((g-y)/d)$ and $\Psi=(s_y,-s_x)$. This divergence-free field is uniformly bounded. Its normal component vanishes except on the graph of $g$, where $(\Psi\cdot\nu)\,\dd\mathcal H^1=-\frac{d}{dx}s(x,g(x))\,\dd x$. Integration by parts and the zero trace of $v$ on $g$ give
\[
 \int_V\Psi\cdot\nabla(v-U)=-\int_{J_*}(U(x,g(x)))'\,t\eta(t/d)\,dx\ge c_p d^3.
\]
On this band $-D^2U\ge c_p\,\mathrm{Id}$. At a corner of $g$ the derivative of its trace $U(x,g(x))$ jumps by $U_y[g']\le0$, so the trace is uniformly strongly concave. We subtract any supergradient at $x_*$ inside the last integral, using the oddness of $t\eta(t/d)$. Integration by parts may be performed piecewise across corners because the fluxes on internal vertical cuts cancel.

We integrate \eqref{eq:turns-dual} on $E\cap V$ with $e=\varepsilon d\Psi$. The zero extension has zero gradient almost everywhere outside $E$. The omitted flux is at most $C_p\varepsilon d|V\setminus E|\le C_p\varepsilon(A_J+hD_J)$, and the quadratic term is at most $C_p\varepsilon^2d^4$. Consequently, $A_J+D_J\ge c_p h^4$ after fixing $\varepsilon$ sufficiently small. At most $6\cdot3k$ columns were discarded, so more than half of the $M_0k$ disjoint bands remain. Summing and using \eqref{eq:turns-cost} gives $\delta_T(P)\ge c_p k h^4\ge c'_p k^{-3}$. Finally, the nonlinear Kohler--Jobin inequality \cite{Brasco} yields the Sobolev bound in \eqref{eq:convex-vertex-floor}.
Combining with Theorem~\ref{art:S} gives $k\ge c'_{p,q}N$ for large $N$, and decreasing the constant covers the remaining values since $k\ge3$. Taking $P=R_k$ proves sharpness of the order in both estimates.
\end{proof}

\division{VII}{Conformal geometry}
\section{Integral means of the conformal derivative}\label{conf:sec}

In this section $P$ is convex. We consider a conformal map of the unit disk $\mathbb D$ onto $P$ and compare the integral means of its normalized derivative on every circle $|z|=r<1$ with those for a regular polygon. For the regular polygon the map takes the origin to the center, while the map onto $P$ may take the origin to any point of $P$. The proof works with a probability measure on finitely many points of the unit circle and does not use the variational arguments of the preceding sections.

Let $f:\mathbb D\to P$ be a conformal bijection, where $P$ has $m\le n$ sides and $n\ge3$. We use the normalized measure $\dd\sigma=\dd\theta/(2\pi)$ on the unit circle and write $\zeta=e^{i\theta}$. Let $\xi_i$ be the prevertices, which are distinct, and let $2\pi p_i$ be the exterior angles of $P$ at the corresponding vertices. Thus $|\xi_i|=1$, $0<p_i<1/2$ and $\sum_i p_i=1$. The Schwarz--Christoffel formula on the disk \cite[Eq.~(1)]{TD} gives
\begin{equation}\label{conf:sc}
 \frac{f'(z)}{f'(0)}=e^{Z(z)},\qquad
 Z(z)=-2\sum_{i=1}^m p_i\log(1-z\overline{\xi_i})
     =2\sum_{j\ge1}\frac{c_j}{j}z^j,\qquad
 c_j=\sum_i p_i\overline{\xi_i}^{\,j}.
\end{equation}
Here the logarithms are the analytic branches that vanish at the origin. If $P$ is a regular $n$-gon and $f(0)$ is its center, then $f'(z)/f'(0)=(1-e^{i\varphi}z^n)^{-2/n}$ for some real $\varphi$. Indeed, $f^{-1}\circ\rho\circ f$, where $\rho$ is the rotation of the polygon through $2\pi/n$ about its center, is the rotation of the disk through the same angle. Hence the prevertices are equally spaced, and $p_i=1/n$. On $|z|=r$ the function $e^{i\varphi}\zeta^n$ is uniformly distributed on the unit circle with respect to $\sigma$.

\paragraph{Relation to earlier results on integral means.}
Barnard and Pearce~\cite[p.~2]{BP} attribute to Zheng (1991) a related comparison for the boundary integral means of $1/|f'|$.\footnote{Juneng Zheng, \emph{Some extremal problems involving $n$ points on the unit circle}, Ph.D. thesis, Washington University, St.~Louis, 1991, as cited in Barnard and Pearce~\cite[p.~5]{BP}.} Our comparison holds on every circle $0<r<1$, with equally spaced points of equal weight as the reference configuration.

\subsection{A comparison on every interior circle}\label{conf:meanssec}
\begin{theorem}[Integral means for positive and negative exponents]\label{conf:means}
For $0<r<1$ and $-n\le p\le n$, $p\ne0$, one has
\begin{equation}\label{conf:gap}
 S_p(r):=\int\left|\frac{f'(r\zeta)}{f'(0)}\right|^p\dd\sigma
       -\int |1-r^n\zeta|^{-2p/n}\dd\sigma\ \ge0 .
\end{equation}
Equality for a single such pair $(p,r)$ holds precisely when $P$ is regular with $n$ sides and $f(0)$ is its center. For $0<p\le n$ we have
\begin{equation}\label{conf:quant}
 S_p(r)\ge \frac{p^2}{2}(1+r)^{-2p} E_r,\qquad
 E_r=2\sum_{j\ge1}\frac{r^{2j}}{j^2}
           \big(|c_j|^2-\mathbf1_{n\mid j}\big)\ge0 .
\end{equation}
If $c_1=0$, the factor $(1+r)^{-2p}$ may be replaced by $(1+r^2)^{-p}$.

The same inequalities hold with $e^{Z}$ in place of $f'/f'(0)$, where $Z$ is defined by \eqref{conf:sc} for $m\le n$ distinct points $\xi_i$ on the unit circle and weights $p_i>0$ with $\sum_ip_i=1$, and $n\ge2$. In this setting equality in \eqref{conf:gap} holds exactly when $m=n$, the weights are equal and the points are equally spaced.
\end{theorem}

\noindent For $p<0$, \eqref{conf:gap} still compares the integrals in the displayed direction. Taking the $1/p$th power reverses the inequality for the power means.

\begin{proof}
We first prove the assertion for $m\le n$ distinct points $\xi_i$ on the unit circle, which we call nodes, with weights $p_i>0$, $\sum_ip_i=1$. All integrals over the circle are taken with respect to $\dd\sigma$.

\paragraph{Two inequalities for the nodes.}
For $0<s<1$, let
\[
 J(z)=\sum_i\frac{p_i}{1-z\overline{\xi_i}},\qquad
 H_i=\Re J(s\xi_i),\quad Y_i=\Im J(s\xi_i),\quad H_0=(1-s^n)^{-1}.
\]
We have
\begin{equation}\label{conf:nodes}
 1+\sum_{j\ge1}s^j|c_j|^2=\sum_i p_i H_i\ge H_0,\qquad
                \sum_i p_i/H_i\le1/H_0.
\end{equation}
\Needspace{7\baselineskip}
For the first bound we use the Hardy space $H^2(\mathbb D)$, with the inner product linear in the first argument, in which the squared norm is the sum of the squares of the moduli of the Taylor coefficients. By the geometric series, the inner product of a function $g$ with $k_w(z)=(1-z\overline w)^{-1}$ is $g(w)$. In particular $J(\sqrt s\,z)=\sum_i p_i k_{\sqrt s\,\xi_i}(z)$. The rational function
\[
 B_s(z)=\prod_i\frac{\sqrt s-\overline{\xi_i}z}{1-\sqrt s\,\overline{\xi_i}z}
\]
has modulus one on the unit circle, vanishes at the points $\sqrt s\,\xi_i$ and equals $s^{m/2}$ at zero. Hence the inner product of $1-s^{m/2}B_s(z)$ with $J(\sqrt s\,z)$ is $\sum_ip_i=1$, by the property of $k_w$ at the points $w=\sqrt s\,\xi_i$, and the squared norm of $1-s^{m/2}B_s$ is $1-s^m$. Since the squared norm of $J(\sqrt s\,z)$ is $\sum_ip_iH_i$, the Cauchy--Schwarz inequality gives $\sum_ip_iH_i\ge(1-s^m)^{-1}\ge H_0$. For the second bound let $K_{ij}=\Re(1-s\xi_i\overline{\xi_j})^{-1}>0$. We apply the first bound to the weights proportional to $p_i/H_i$. Then
\[
 H_0\left(\sum_i p_i/H_i\right)^2
 \le\sum_{i,j}\frac{p_i p_j K_{ij}}{H_iH_j}
 \le\frac12\sum_{i,j}p_i p_j K_{ij}(H_i^{-2}+H_j^{-2})=\sum_i p_i/H_i .
\]
By the first relation in \eqref{conf:nodes} and the geometric series for $H_0$,
\begin{equation}\label{conf:intEr}
 E_r=2\int_0^{r^2}\left(\sum_i p_iH_i-H_0\right)
                    \log(r^2/s)\frac{\dd s}{s}\ge0.
\end{equation}
Indeed, $\int_0^{r^2}s^{j-1}\log(r^2/s)\dd s=r^{2j}/j^2$, and after integration the series converges absolutely, also for $r=1$. If $E_r=0$, then $\sum_ip_iH_i=H_0$ for all $0<s<r^2$, and therefore $c_1=\cdots=c_{n-1}=0$. Thus the functions $1,\zeta,\ldots,\zeta^{n-1}$ are orthonormal in $L^2$ of the measure $\sum_ip_i\delta_{\xi_i}$, which is possible only if $m=n$. Then the $n\times n$ matrix with rows $\sqrt{p_i}(1,\xi_i,\ldots,\xi_i^{n-1})$ has orthonormal columns, so it is unitary. The norms of its rows give $p_i=1/n$, and the orthogonality of two different rows gives $\sum_{k=0}^{n-1}(\xi_i\overline{\xi_j})^k=0$. Hence the quotients $\xi_i/\xi_j$ are $n$th roots of unity, and the nodes are equally spaced.

\paragraph{A change of variable on the circle.}
Set
\[
 B=1-1/J,\quad a=r^n,\quad A=\Re Z(r\zeta),\quad
 A_*=-\frac2n\log|1-a B(\zeta)| .
\]
The function $B$ is analytic in the disk, since $\Re J>1/2$ there. It extends continuously to the nodes, with value one, and on the rest of the unit circle $\Re J=1/2$, so that $|B|=1$. Since $B(0)=0$, the mean over the circle of $B^k$ and of its conjugate is zero for every integer $k\ge1$. By approximation with trigonometric polynomials it follows that the image of the measure $\sigma$ under $B$ is $\sigma$. This choice of $B$ lets us compare both integrands at the same $\zeta$ while preserving the integral for the regular polygon. In particular $S_p=\int(e^{pA}-e^{pA_*})\dd\sigma$. Both $A$ and $A_*$ have mean zero. Parseval's identity, applied to \eqref{conf:sc} and to the series for $-\log(1-aB)$, gives
\[
 \int (A^2-A_*^2)\dd\sigma
 =2\sum_{j\ge1}|c_j|^2 r^{2j}/j^2
  -\frac{2}{n^2}\sum_{k\ge1}a^{2k}/k^2=E_r .
\]

Write $P_t(B)=(1-t^2)/|1-tB|^2$, $\Delta=A-A_*$ and $L(t)=\int\Delta P_t(B)\dd\sigma$. The main step of the proof is
\begin{equation}\label{conf:poisson}
 L(t)\ge0,\qquad \frac{L(t)}{t q(t)}\ \text{is nondecreasing},\qquad
 q(t)=\frac{1-t}{(1+t)^3},\quad 0<t<1.
\end{equation}
For $k\ge1$ the Taylor series of $B^k$ has no constant term. Since $B$ is rational and has no poles on the closed disk, this series converges absolutely on the unit circle. Pairing coefficients with \eqref{conf:sc} gives
$\int Z(r\zeta)\overline{B(\zeta)}^{\,k}\dd\sigma=
 2\sum_i p_i\int_0^r\overline{B(s\xi_i)}^{\,k}\dd s/s$.
We expand the Poisson kernel $P_t(B)$ in powers of $B$ and $\overline B$, and in the integral of $A_*P_t(B)$ we use that $B$ preserves $\sigma$. This gives
\[
 L(t)=2t\int_0^r U_s(t)\frac{\dd s}s,\quad
 U_s(t)=\sum_i p_i\Re\frac{X_i+\mathrm i Y_i}{1+u(X_i+\mathrm i Y_i)}
                  -\frac{X_0}{1+u X_0},
 \quad X_i=H_i-1,\quad u=1-t ,
\]
where $X_0=H_0-1$ and $\mathrm i^2=-1$. Indeed, $B/(1-tB)=(J-1)/(1+u(J-1))$, and $\int A_*P_t(B)\dd\sigma=-(2/n)\log(1-ta)=2t\int_0^r s^n(1-ts^n)^{-1}\dd s/s$. The series converge uniformly on $|z|\le r$, and $B(s\xi_i)=O(s)$ as $s\to0$.

Write $d_i=1+uX_i$ for $i\ge0$. Since $X_i\ge-1/2$, each $d_i$ is positive. In each term of the sum we first subtract $X_i/d_i$ from the real part. For the differences $X_i/d_i-X_0/d_0$ that remain we use
\[
 \frac{X_i}{d_i}-\frac{X_0}{d_0}
   =\frac{X_i-X_0}{d_0^2}-\frac{u(X_i-X_0)^2}{d_i d_0^2}.
\]
This gives
\[
 U_s(t)=
 \frac{\sum_i p_i X_i-X_0-u\sum_i p_i(X_i-X_0)^2/d_i}{d_0^2}
 +\sum_i p_i\frac{uY_i^2}{d_i(d_i^2+u^2Y_i^2)} .
\]
At $t=0$ the numerator of the first fraction is $H_0-H_0^2\sum_i p_i/H_i\ge0$, by \eqref{conf:nodes}. It is nondecreasing in $t$, since $\partial_u(u/d_i)=d_i^{-2}>0$ and $u=1-t$, and $d_0$ is decreasing in $t$. For the second sum, set $D_i=d_i/(1+t)$ and $U=u/(1+t)$. Dividing its $i$th term by $q(t)$ gives
\[
 \frac{p_iY_i^2}{D_i(D_i^2+U^2Y_i^2)} .
\]
This is nondecreasing in $t$ since both $D_i$ and $U$ are nonincreasing. Indeed, $\partial_t(d_i/(1+t))=-(1+2X_i)/(1+t)^2\le0$, as $X_i\ge-1/2$. Since $q$ is decreasing, this proves \eqref{conf:poisson}.

\paragraph{Positive exponents.}
By the series for the logarithm, $A_*=n^{-1}\int_0^a (P_t(B)-1)\dd t/t$. Since $\Delta$ has mean zero,
\[
 I:=\int A_*\Delta\dd\sigma=\frac1n\int_0^a L(t)\frac{\dd t}{t}\ge0 .
\] For $\beta=p/n$ with $0<\beta<1$ we use the identity
$X^{-\beta}=(\sin\pi\beta/\pi)\int_0^\infty v^{-\beta}(X+v)^{-1}\dd v$
with $X=|1-aB|^2$ and the substitution $v=(a-t)(1-at)/t$, for which $X+v=(a/t)|1-tB|^2$ and $-\dd v/(X+v)=P_t(B)\dd t/t$. Consequently
\begin{equation}\label{conf:stieltjes}
 \int e^{pA_*}\Delta\dd\sigma
 =\frac{\sin\pi\beta}{\pi}
   \int_0^a\left(\frac{t}{(a-t)(1-at)}\right)^\beta L(t)\frac{\dd t}t .
\end{equation}
The integral converges at both endpoints since $L(t)=O(t)$ near zero and $\beta<1$. The order of integration may be interchanged, because $\Delta$ is bounded and $X\ge(1-a)^2>0$. Put $y=t/(1+t)^2$, $y_a=a/(1+a)^2$. Then $\dd y=q(t)\dd t$ and
\[
             \frac{t}{(a-t)(1-at)}
                  =(1+a)^{-2}\frac{y}{y_a-y}.
\]
By \eqref{conf:poisson}, $L(t)/(tq(t))$ is a nonnegative nondecreasing function of $y$, and the weight $(y/(y_a-y))^\beta$ is increasing. By Chebyshev's integral inequality on $(0,y_a)$, the integral of their product is at least the integral of $L/(tq)$ times the mean of the weight over $(0,y_a)$, which is $\Gamma(1+\beta)\Gamma(1-\beta)=\pi\beta/\sin\pi\beta$. Thus
\begin{equation}\label{conf:tangent}
               \int e^{pA_*}\Delta\dd\sigma\ge p(1+a)^{-2\beta} I .
\end{equation}
For $\beta=1$ the left side equals $L(a)/(1-a^2)$. By \eqref{conf:poisson},
\[
 nI\le\frac{L(a)}{a q(a)}\int_0^a q(t)\dd t
     =\frac{1+a}{1-a}L(a),
\]
which gives \eqref{conf:tangent} also for $p=n$.

Let $b=(1+r)^{-2p}$. Both $e^{pA}$ and $e^{pA_*}$ are at least $b$, and $(1+a)^{-2\beta}\ge b$. If $c_1=0$, Jensen's inequality for $-\log$ gives $A\ge-\log(1+r^2)$, and $(1+r^n)^{2/n}\le1+r^2$, so one may take $b=(1+r^2)^{-p}$. By Taylor's formula, $e^{pA}-e^{pA_*}\ge pe^{pA_*}\Delta+\tfrac12p^2b\Delta^2$. We integrate and use \eqref{conf:tangent} together with $2I+\int\Delta^2\dd\sigma=\int(A^2-A_*^2)\dd\sigma=E_r$. This gives
\[
 S_p\ge p^2 b I+\tfrac12p^2 b\int\Delta^2\dd\sigma
      =\tfrac12 p^2 b E_r .
\]

\paragraph{Negative exponents.}
For $\beta=-p/n\in(0,1)$ we use instead
$X^\beta=(\sin\pi\beta/\pi)\int_0^\infty v^{\beta-1}X/(X+v)\dd v$.
The double integral converges absolutely, because $\Delta$ is bounded and $(1-a)^2\le X\le(1+a)^2$. The integral of $\Delta$ is zero, and for every $v>0$ the function $(X+v)^{-1}$ is a positive multiple of $P_t(B)$, by the same substitution as before. Writing $X/(X+v)=1-v/(X+v)$ and using $L(t)\ge0$, we obtain $\int X^\beta\Delta\dd\sigma\le0$. For $\beta=1$ we have $X=1+a^2-2a\Re B$, and the integral equals $-aL'(0)\le0$, since $L(0)=0$ and $L\ge0$. Now $e^{pA_*}=X^\beta$ and $p<0$, so the linear term in the tangent inequality $e^{pA}\ge e^{pA_*}+pe^{pA_*}\Delta$ has nonnegative integral. This proves \eqref{conf:gap}. Since the exponential function is strictly convex, the inequality is strict unless $\Delta=0$ almost everywhere, and then $E_r=0$. Conversely, for $n$ equally spaced nodes with equal weights equality holds, as one sees by substitution. If the nodes are the prevertices of $P$ and they are equally spaced with equal weights, then $f'/f'(0)$ coincides, after a rotation of the variable, with the corresponding function for a regular $n$-gon and a map that takes the origin to its center. Integrating, we see that $f$ is the composition of that map with a similarity. Hence $P$ is a regular $n$-gon and $f(0)$ is its center.
\end{proof}

\paragraph{The mean of $1/|f'|$ over the unit circle.}
For $p=-1$ the first integrand in \eqref{conf:gap} is $\prod_i|1-r\zeta\overline{\xi_i}|^{2p_i}\le4$ and the second is bounded by $2^{2/n}$. Dominated convergence as $r\uparrow1$ gives
\[
 \int\prod_i|1-\zeta\overline{\xi_i}|^{2p_i}\dd\sigma
       \ge \int|1-\zeta|^{2/n}\dd\sigma .
\]
The left side is the mean of $|f'(0)|/|f'|$ over the unit circle. The right side is the corresponding mean for the $n$th roots of unity with equal weights. This limiting argument alone gives no equality criterion on the boundary circle.

\Needspace{20\baselineskip}
\subsection{Area, perimeter and conformal radius}\label{conf:radsec}
The conformal radius of $P$ at $f(0)$ is $|f'(0)|$. It does not depend on the choice of the map $f$ with the given value $f(0)$, since the automorphisms of the disk that fix the origin are rotations.

\begin{corollary}[Conformal radius with explicit remainders]\label{conf:radius}
Let $P$ and $f$ be as in Theorem~\ref{conf:means}. Let $R$ be any regular $n$-gon and $g:\mathbb D\to R$ a conformal bijection such that $g(0)$ is the center of $R$. Then
\begin{align}
 \frac{|P|}{|f'(0)|^2}-\frac{|R|}{|g'(0)|^2}
    &\ge 4\pi\int_0^1\frac{r E_r}{(1+r)^4}\dd r,\label{conf:area}\\
 \frac{\operatorname{Per}(P)}{|f'(0)|}
 -\frac{\operatorname{Per}(R)}{|g'(0)|}
    &\ge \frac{\pi}{4} E_1 .\label{conf:per}
\end{align}
In particular, among convex polygons with at most $n$ sides of given area or given perimeter, the conformal radius is largest for the regular $n$-gon at its center, and only there.
\end{corollary}
\begin{proof}
Since $|P|=\int_{\mathbb D}|f'|^2$, the left side of \eqref{conf:area} is $2\pi\int_0^1 r S_2(r)\dd r$, and we apply \eqref{conf:quant} with $p=2$. For the perimeter we take the limit of $2\pi S_1(r)$ as $r\uparrow1$. Near each prevertex $\xi_i$ the other factors in \eqref{conf:sc} are bounded for $r$ near one. The identity
\[
 |1-r\zeta\overline{\xi_i}|^2=(1-r)^2+r|\zeta-\xi_i|^2
\]
gives an integrable majorant, because $2p_i<1$. The length of each open side of $P$ is the integral of $|f'|$ over the corresponding arc of the unit circle, so by dominated convergence the limit is the left side of \eqref{conf:per}. The series for $E_1$ converges absolutely, and \eqref{conf:quant} with $p=1$ gives the factor $\pi/4$. By \eqref{conf:intEr} and the discussion of equality that follows it, each remainder is positive unless the prevertices are equally spaced with equal weights. At equal area \eqref{conf:area} gives $|f'(0)|\le|g'(0)|$, and at equal perimeter \eqref{conf:per} does, with equality as stated.
\end{proof}

At given area the extremal property in Corollary~\ref{conf:radius} was proved by Solynin~\cite{Sol} for all $n$-gons. The case of given perimeter then follows from the isoperimetric inequality for polygons. Corollary~\ref{conf:radius} adds the remainders in \eqref{conf:area} and \eqref{conf:per} for convex polygons.

\Needspace{10\baselineskip}
\section*{AI use declaration}
\phantomsection\label{back:ai}\addcontentsline{toc}{section}{AI use declaration}
\noindent
The author used AI tools to suggest improvements and to help polish the exposition. The author is responsible for all content.\par

\par\bigskip\phantomsection\label{back:refs}
\end{document}